\documentclass[11pt,letterpaper,oneside,openany,notitlepage]{report}
\usepackage[T1]{fontenc}
\usepackage[margin=1.18in,top=1in,bottom=1in,headheight=15pt,headsep=15pt,footskip=29pt]{geometry}
\usepackage{amsmath,amssymb,amsthm}
\usepackage{mathpazo,microtype}
\usepackage{booktabs,enumitem,needspace,titlesec,fancyhdr}
\usepackage[hidelinks,pdfdisplaydoctitle=true,
 pdftitle={Categorical motivic integration},
 pdfauthor={Bo Zhang},
 pdfsubject={Categorical and derived motivic integration on arc spaces},
 pdfkeywords={motivic integration, arc spaces, birational geometry, K-theory of varieties, nearby cycles, ramification, endoscopy}]{hyperref}
\usepackage{bookmark}
\bookmarksetup{depth=2}
\renewcommand{\sectionmark}[1]{}

\titleformat{\chapter}[display]{\normalfont\centering}
  {\large\scshape\chaptertitlename\ \thechapter}{6pt}{\LARGE\bfseries}
\titleformat{name=\chapter,numberless}[block]
  {\normalfont\centering\LARGE\bfseries}{}{0pt}{}
\titlespacing*{\chapter}{0pt}{0pt}{18pt}
\titleformat{\section}{\large\bfseries}{\thesection}{0.75em}{}
\titleformat{\subsection}{\normalsize\bfseries}{\thesubsection}{0.7em}{}
\titlespacing*{\section}{0pt}{17pt plus 4pt minus 2pt}{8pt plus 2pt}
\titlespacing*{\subsection}{0pt}{12pt plus 2pt minus 1pt}{5pt plus 2pt}
\setlist{topsep=5pt,partopsep=1pt,itemsep=3pt,parsep=1pt,leftmargin=1.75em}
\makeatletter
\renewcommand*\l@section{\@dottedtocline{1}{1.35em}{2.95em}}
\makeatother
\numberwithin{equation}{section}
\newtheorem{theorem}{Theorem}[section]
\newtheorem{proposition}[theorem]{Proposition}
\newtheorem{corollary}[theorem]{Corollary}
\newtheorem{lemma}[theorem]{Lemma}
\newtheorem{conjecture}[theorem]{Conjecture}
\theoremstyle{definition}
\newtheorem{definition}[theorem]{Definition}
\newtheorem{example}[theorem]{Example}
\theoremstyle{remark}
\newtheorem{remark}[theorem]{Remark}

\title{Categorical motivic integration}
\author{Bo Zhang\thanks{Artificial intelligence contributed substantially to the research presented here and to the writing and revision of this manuscript.}}
\date{}

\begin{document}
\maketitle
\vspace{-1em}
\begin{abstract}
We categorify classical motivic integration on arc spaces and prove
a change of variables formula for proper birational morphisms between
smooth varieties. The measure records families of perfect complexes
on jet spaces, their direct images under truncation and their
restrictions to closed subsets. In positive characteristic our proof
of descent for singular varieties assumes resolution of singularities,
principalization and weak factorization.

We deduce a derived motivic integral with values in the \(K\)-theory
spectrum of varieties, localized at the class of the affine line
and completed with respect to dimension. The derived change of
variables formula holds over every perfect field independently of
these assumptions. It gives a homotopy of integration maps compatible
with composition. Taking connected components at each stage of the
completion and then passing to the limit recovers the classical integral.

As an application, we show that two proper birational morphisms
between smooth varieties with a common source have the same relative
canonical divisor if and only if the induced transport of bounded
densities preserves the derived integral.
\end{abstract}

\Needspace{6\baselineskip}
\phantomsection
\section*{\Large Introduction}
\markboth{Introduction}{}
\addcontentsline{toc}{chapter}{Introduction}

Kontsevich introduced motivic integration in his 1995 lecture at Orsay
to prove that birational smooth projective complex varieties with
trivial canonical bundle have the same Hodge numbers
\cite[\S4.7]{LoeserNotes}. Batyrev's proof of the corresponding
statement for Betti numbers uses \(p\)-adic integration
\cite{BatyrevBetti}. Both arguments reduce the problem to an equality
of volumes. The \(p\)-adic volumes determine point counts over
finite fields. Kontsevich's volumes take values in a ring of
classes of varieties to which one can apply the Hodge--Deligne
polynomial. Denef and Loeser developed the theory
of integration on arc spaces, extended it to singular varieties and
proved a general change of variables formula \cite{DL,DLangular}.

This paper asks how much of the geometry of a change of variables
can be recovered before passing to classes of varieties.
We construct a categorical measure on arcs and use it to define
an integral with values in the \(K\)-theory spectrum of varieties.
We call the latter \emph{derived motivic integration}. For two
successive birational morphisms there are two ways to compare the
integrals. One can change variables twice or use the composite
morphism. We construct a homotopy between the two comparisons and
prove the corresponding compatibility for arbitrary compositions.

Already for a single morphism the categorical measure gives more
information about the Jacobian. Its order along an arc, when finite,
is the sum of the exponents of the elementary divisors of the
differential. We recover each exponent from the cochains of jet
spaces, their traces and the incidences between cylinders. The
largest exponent is the precise number of additional coefficients
of the image arc needed to recover a sufficiently long jet of its lift.

\Needspace{10\baselineskip}
\phantomsection
\section*{Crepancy and preservation of the integral}
\addcontentsline{toc}{section}{Crepancy and preservation of the integral}

Consider a diagram of proper birational morphisms
\[
                         X\xleftarrow{\ f\ }Z\xrightarrow{\ g\ }Y
\]
between smooth irreducible varieties over a perfect field \(k\).
If the relative canonical divisors \(K_{Z/X}\) and \(K_{Z/Y}\)
are equal, the two Jacobian factors on \(Z\) agree. Integrating the
constant function then gives equality of the classes of \(X\) and
\(Y\) in the completed Grothendieck ring with the affine line inverted.
Over \(\mathbb C\) this gives the Hodge number theorem recalled above
(Corollaries~\ref{cor:crepantfibers} and~\ref{cor:crepantHodge}).
What can we deduce in the opposite direction if we know the integrals
of all cylinders?

A cylinder is a condition on arcs determined by finitely many
coefficients. Its indicator is an example of a density. On the
completed spectra of bounded densities the ordinary pullbacks \(f^*\) and
\(g^*\) are equivalences, whether or not the diagram is crepant
(Corollary~\ref{cor:Kspectralinverse}). We can thus transport a
density from \(X\) to \(Y\) by \(T_{f,g}=(g^*)^{-1}f^*\).

\medskip
\noindent\textbf{Theorem~\ref{thm:crepanttransport}.}
\emph{The divisors \(K_{Z/X}\) and \(K_{Z/Y}\) coincide if and only if
there is a homotopy of maps of spectra}
\[
                  \int_Y^K\circ T_{f,g}\simeq\int_X^K .
\]
\emph{In fact, equality of the classical values on all cylinder
indicators already implies crepancy. When the diagram is crepant
the homotopy is compatible with further proper birational
refinements of \(Z\) by smooth varieties.}

\medskip
The converse has a simple geometric explanation. Let \(D\) be a
prime divisor occurring in either Jacobian divisor. Take arcs on
\(Z\) transverse to \(D\) at a general smooth point, allowing the
center to vary in an open subset of \(D\). Their images on \(X\)
and \(Y\) are cylinders of codimensions
\[
         1+\operatorname{ord}_D K_{Z/X}
         \qquad\text{and}\qquad
         1+\operatorname{ord}_D K_{Z/Y}.
\]
Transport identifies the two indicators. The dimension filtration
detects the codimension of a cylinder from its classical volume,
so equality of the volumes forces equality of the two multiplicities.
The forward implication uses the change of variables homotopies
on the entire spectrum of densities.

\Needspace{6\baselineskip}
\phantomsection
\section*{The categorical measure}
\addcontentsline{toc}{section}{The categorical measure}

Let \(X\) be smooth of pure dimension \(d\) over \(k\). Write \(J_n(X)\)
for the scheme of jets modulo \(t^{n+1}\), and let
\(\pi_n:J_\infty(X)\to J_n(X)\) be truncation. The classical measure
of a cylinder \(A\) defined at level \(n\) is
\[
              \mu_X(A)=[\pi_n(A)]\,\mathbb L^{-(n+1)d},
              \qquad \mathbb L=[\mathbb A^1_k].
\]
Two geometric choices enter this formula.
One may increase \(n\), since every further coefficient contributes
an affine bundle of rank \(d\). One may also cut the constructible
set \(\pi_n(A)\) into locally closed pieces. The resulting
class is independent of both choices. To integrate a family of
complexes, however, we need to know how to push it forward by
truncation and how it restricts to the boundary of each piece.

Our categorical measure records both kinds of maps. To a locally
closed cylinder it assigns the tower of compactly supported cochains
on the varieties \(\pi_n(A)\), with direct image along truncation.
For a closed subcylinder we also have restriction maps. Thus a
filtration by closed sets gives a diagram whose successive fibers
are the cochains of the strata. We use such filtrations for
constructible conditions. Even when \(X\) is smooth a jet condition
can be singular. On these loci we define cochains by descent from
smooth varieties mapping properly to them
(Section~\ref{sec:probes}).

The numbering of this tower is essential. On the affine line,
multiplication by \(t^m\) identifies the \(n\)-jets of arbitrary arcs
with the \((n+m)\)-jets of arcs divisible by \(t^m\). These
isomorphisms commute with truncation and with the maps to a point.
The two inverse limits agree, although the volumes are \(1\) and
\(\mathbb L^{-m}\) (Proposition~\ref{prop:shift}).

The choice of coefficients is motivated by the problem of recovering
the variety whose class occurs in the measure. Zargar \cite{Za}
developed a theory of integration with values in categories of
motives and their realizations. Here we work in the category of
categorical motivic spectra \(\operatorname{CatSH}(k)\) of \cite{CMS}.
Our coefficient \(\mathrm{EKGL}_k\) keeps connective perfect complexes
under direct sum before group completion. For a smooth separated
variety \(W\) and a smooth test scheme \(B\), the compactly supported
cochains of \(W\), evaluated on \(B\), form the space of such
complexes on \(B\times W\) with support proper over \(B\)
(Theorem~\ref{thm:framed}).

Suppose now that \(W\) and \(B\) are affine. The trace sends such
a complex to its direct image on \(B\). Consider the fiber of this
map over \(\mathcal O_B\). Giving a complex with a specified
trivialization of its direct image amounts to giving an action of
the coordinate ring of \(W\) on \(\mathcal O_B\), hence a morphism
\(B\to W\). The complex is
the structure sheaf of its graph. In particular the fiber of the
trace over the unit represents \(W\) (Lemma~\ref{lem:unit}).

Applied to a smooth affine stratification of \(\pi_n(A)\), this
observation recovers the varieties in the classical formula
(Theorem~\ref{thm:reconstruct}). It also explains the role of the
coefficient before group completion. The reconstruction uses an
actual trivialization of a complex. An equality of classes in
algebraic \(K\)-theory provides no such trivialization.

\Needspace{6\baselineskip}
\phantomsection
\section*{The geometry of a change of variables}
\addcontentsline{toc}{section}{The geometry of a change of variables}

Let \(h:Y\to X\) be a proper birational morphism between smooth
irreducible varieties. The classical change of variables formula
can be written
\[
 \mu_X(A)=\sum_{e\geq0}\mathbb L^{-e}
    \mu_Y\bigl(J_\infty(h)^{-1}(A)\cap E_e\bigr),
 \qquad
 E_e=\{\gamma:\operatorname{ord}_\gamma\operatorname{Jac}_h=e\}.
\]
The jet lemma of Denef and Loeser \cite[Lemma~3.4]{DL} accounts
for the factor \(\mathbb L^{-e}\). At sufficiently high jet order
the map on the locus of Jacobian order \(e\) is a piecewise
trivial fibration over its image with fiber an affine space of dimension \(e\). To compare the towers of cochains
one must also determine what truncation does to those fibers.

For example, in the chart \(h(u,v)=(u,uv)\) of the blowup of the
plane, the arc \((t,0)\) has a unique lift. At order \(n\geq1\)
the equation \(tv=0\bmod t^{n+1}\) leaves the coefficient of
\(t^n\) in \(v\) arbitrary. One more coefficient on the target
determines it. The infinitesimal deformation \((t,\varepsilon)\)
with \(\varepsilon^2=0\) exhibits the other side of the same
calculation. The equation \(tv=\varepsilon\) has no solution.
Multiplication by \(t\) on the truncated disk has a one-dimensional
kernel and a one-dimensional cokernel.

In general, let \(t^{\lambda_1},\ldots,t^{\lambda_d}\) be the
elementary divisors of \(dh\) along an arc of finite Jacobian
order \(e\). Then \(e=\sum_i\lambda_i\). The incidences of
cylinders determine how many of the \(\lambda_i\) are at least
\(q\) for each \(q\geq1\) (Proposition~\ref{prop:incidencesmith}).
On a stratum where the exponents are fixed, and for \(n\)
sufficiently large, the possible
source \(n\)-jets above a given target \((n+a)\)-jet in the image
form an affine space of dimension
\[
                    \sum_{i=1}^d\max(\lambda_i-a,0).
\]
In particular the least number of additional coefficients required
to recover the source jet is \(\max_i\lambda_i\). The same bound
is optimal for recovery by a morphism of cochains
(Theorem~\ref{thm:delay}). For example, consider the blowup of
affine three-space at the origin and the blowup along a line.
An arc transverse to the exceptional divisor in the first blowup
has exponents \((0,1,1)\). An arc of contact order two with the
exceptional divisor in the second has exponents \((0,0,2)\).
The classical factor in both cases is \(\mathbb L^{-2}\), but the
number of additional coefficients needed is one in the first case
and two in the second. For deformations over local Artin rings,
Proposition~\ref{prop:poles} bounds the poles of the lift and the
loss of precision in terms of these exponents and the nilpotence
of the maximal ideal.

On each stratum a vector bundle acts by translation on the lifts.
Taking the quotient recovers the target cochains, and truncation
acts on the translation parameter by multiplication by \(t\)
(Theorem~\ref{thm:local}). Across strata, the graph of a recovered
lift can acquire additional points over the boundary. We take
proper closures of the graphs and use their intersections to
recover the restriction maps by descent
(Theorem~\ref{thm:global}). For the blowup of the plane the
intersection can contain the entire exceptional line.

For integration in families we normalize an affine bundle by its
rank and complete with respect to virtual dimension. The categorical
Jacobian is then the density of tangent vectors on finite disks
which lift through \(dh\). Its class on \(E_e\) is \(\mathbb L^{-e}\).
With this density the change of variables formula is an equivalence
of normalized geometric integrals (Theorem~\ref{thm:catinverse}).
We prove a Fubini theorem for families
(Theorems~\ref{thm:proper} and~\ref{thm:catfiber}).
For a measurable integer weight \(\alpha\), write \(c_j\) for the codimension
of the locus \(\alpha=j\). The integral of \(\mathbb L^{-\alpha}\)
converges precisely when \(c_j+j\) tends to infinity outside finite
sets of integers (Theorem~\ref{thm:catweighted}).

A related problem arises when one first takes direct image and then
restricts to a closed subscheme. For a map of smooth affine varieties
\(W\to V\) and a smooth closed \(F\subset V\), how much of the
original family on \(W\) determines its direct image on \(F\)?
Restriction to the scheme-theoretic inverse image of \(F\) suffices
exactly when that inverse image is regularly embedded in \(W\).
If \(F\) has pure codimension \(r\geq1\), then in characteristic
zero the subscheme defined by the \(r\)-th power of the inverse
image ideal always suffices. This bound is sharp even for radical
ideals (Theorems~\ref{thm:literal-criterion} and~\ref{thm:sharp-inf}).

\Needspace{6\baselineskip}
\phantomsection
\section*{From categorical to derived motivic integration}
\addcontentsline{toc}{section}{From categorical to derived motivic integration}

A decomposition \(W=U\amalg Z\) into an open subset and its closed
complement gives the relation \([W]=[U]+[Z]\) in the Grothendieck
ring. In the \(K\)-theory of varieties it gives a path between the
two sides. A refinement of the decomposition relates such paths.
The work of Zakharevich and Campbell
\cite{ZakAsm,Campbell,CZ,ZakMult} provides a setting in which to
keep these comparisons. Wolfson has described the problem of
lifting motivic integration to a map of spectra in an announcement
of joint work with Nanavaty \cite{Wolfson}.

We obtain this lift from the categorical measure. For each smooth
affine piece we retain its trace, the maps on the fibers over the
unit and the maps to the parameter space. By the graph description
above, these data recover the pieces and their incidences. Applying
scissors \(K\)-theory to their finite disjoint covers recovers the
relative \(K\)-theory spectrum of varieties, with its dimension
filtration (Theorem~\ref{thm:tracespectrum}). Together with the jet
indices and the maps defining the cylinders, this determines the
derived integral (Theorem~\ref{thm:cattoK})
\[
 \int_X^K:\widehat{\operatorname{Dens}^K(X)}
       \longrightarrow \widehat{K(\operatorname{Var}_k)[\mathbb L^{-1}]} .
\]
Here the source is the completed spectrum of bounded densities on
the jets of \(X\). A family \(P\to J_n(X)\) with weight
\(\mathbb L^{-j}\) contributes the point
\([P]\mathbb L^{-j-(n+1)d}\) in the target.

The main difficulty is already present when one increases the jet
order. For an affine bundle \(V\to W\) of rank \(r\) we need a path
from \([V]\mathbb L^{-r}\) to \([W]\). Given two successive bundles,
the path for their composite must agree up to homotopy with the two
successive paths. All these choices must be compatible with base
change and with longer sequences of bundles. We construct them
simultaneously for flags of affine bundles by passing to the torsor
of adapted frames (Theorem~\ref{thm:flagorientation}). Its normalized
class is invertible after completion. This reduces the construction
to the comparison for the affine line.

For a string of birational morphisms we fix the Jacobian orders
of the factors. At sufficiently high jet order the ambiguities in
lifting through the successive maps form just such a flag. This
gives the following change of variables theorem.

\medskip
\noindent\textbf{Theorem~\ref{thm:spectralchange}.}
\emph{For a proper birational morphism \(h:Y\to X\) of smooth
irreducible varieties over a perfect field, there is a homotopy}
\[
                \int_X^K b\simeq\int_Y^K h^*b\,\Delta_h^K ,
\]
\emph{where the Jacobian density \(\Delta_h^K\) has weight
\(\mathbb L^{-e}\) on \(E_e\). These homotopies define a natural
transformation of functors to complete filtered spectra, with
pullback corrected by the Jacobian on the source and constant
target.}

\medskip
In particular change of variables holds on every homotopy group.
Taking connected components modulo each step of the dimension
filtration and then passing to the inverse limit gives the classical
integral and its change of variables formula
(Theorem~\ref{thm:Ktoclassical}).

The order of the constructions matters. We apply scissors
\(K\)-theory to the varieties recovered from the traces, before
inverting normalized affine bundle projections. To see why, exchange
two rational points of the affine line and fix the complement.
Inverting the projection to a point contracts the loop given by
this piecewise automorphism. Over a finite field the corresponding
transposition can still be detected in the \(K\)-theory of varieties,
even after completion (Proposition~\ref{prop:swap}).

\Needspace{6\baselineskip}
\phantomsection
\section*{Further applications}
\addcontentsline{toc}{section}{Further applications}

The log canonical threshold gives a test of convergence before
passing to classical volumes. Let \(\mathfrak a\) be a nonzero proper
ideal on a smooth variety \(X\) and suppose it admits a log resolution.
Give an arc of finite contact order \(m\) the weight
\(\mathbb L^{\lfloor sm\rfloor}\), where \(s\geq0\). We prove that
the categorical integral converges precisely for
\(s<\operatorname{lct}_X(\mathfrak a)\). At the endpoint infinitely
many contact orders contribute already modulo the first step of
the dimension filtration (Theorem~\ref{thm:markedthreshold}).
This relates convergence to the geometry of contact loci studied
in \cite{ELM,Zhu}.

Another question is how much information survives passage to a
more familiar cohomology theory. For nearby cycles we compare
angular jets with the power maps used in Ayoub's construction
\cite{AyoubNearby}. Even for the function \(x\) on the affine line
in characteristic zero, the cofiber of the comparison after group
completion has first homotopy group
\[
                      \bigoplus_{\lambda\in\mathbb Q,\ 0<\lambda<1}k
\]
on sections from the unit. It vanishes upon imposing affine-line
invariance (Theorem~\ref{thm:log-full-contribution}).

For wild ramification we study how the lattices associated to
a fixed torsor change under successive Frobenius maps. Each
new equation contributes to the derived restriction through an
exterior algebra. We give a recursion for the maps of cochains
and a recursion for the equations in families where the ranks
can jump (Theorems~\ref{thm:wildtower} and~\ref{thm:familyphi}).

Over a local field, the Fourier transform of an orbital integral
depends on a choice of additive character. For matrix orbits we
give an explicit bound on the truncation needed to compute the
transform on a bounded regular semisimple set. The bound holds
before choosing a primitive character (Theorem~\ref{thm:orbital-cut}).
For a split regular orbit of \(\mathrm{GL}_2\) we compute the
transform and bound its integral near the discriminant
(Theorem~\ref{thm:orbital-split}).

The role of singular fibers is particularly apparent in endoscopy.
In a lattice incidence variety
formed by two projective lines meeting at two nodes, we must
identify complexes on the two branches at both nodes. After
group completion and inversion of \(2\), the anti-invariant part
contains a nonzero summand given by the reduced cochains of the
affine node (Theorem~\ref{thm:transfer-node}). It occurs again in the local factors at
auxiliary places in the product formula for Hitchin fibers
(Theorem~\ref{thm:auxiliary-places}). For Higgs bundles of rank two a
different contribution comes from the scheme structure of a twisted
sector over zero. Automorphisms of its structure sheaf that restrict
to the identity on the reduction carry a nontrivial character
(Theorem~\ref{thm:higgs-zero}).

\Needspace{10\baselineskip}
\phantomsection
\section*{Organization and hypotheses}
\addcontentsline{toc}{section}{Organization and hypotheses}

Chapter~\ref{part:general} constructs compactly supported cochains
over a quasi-compact quasi-separated base. The comparison for smooth
schemes is independent of the compactification conjecture
(Conjecture~\ref{conj:compactification}). Chapter~\ref{part:fields}
extends the cochains to singular varieties by descent and develops
categorical integration over a perfect field.

In characteristic zero, classical resolution of singularities and
principalization by blowups in smooth centers suffice
\cite[Theorems~1.0.1 and~1.0.3]{W}. Over perfect fields of positive
characteristic, the results that use resolution, principalization
or weak factorization are conditional on the corresponding statements
of Theorem~J in the overview of the \emph{Resolution} Lean~4 project
\cite[\S2.2.4]{Res}. We state the precise hypotheses at the beginning
of Chapter~\ref{part:fields}. The calculations on smooth jet strata
and the derived change of variables theorem
(Theorem~\ref{thm:spectralchange}) require none of these hypotheses.

Chapter~\ref{part:arithmetic} proves a relative change of variables
formula over finite-dimensional Noetherian bases and treats
arithmetic disks by Greenberg realization.
Chapter~\ref{sec:applications} contains the applications, including
the McKay correspondence, wild ramification, Fourier transforms
of orbital integrals and local and global endoscopy. The table on
page~\pageref{sec:applications} lists the seven groups of applications.

\clearpage
\pdfbookmark[0]{Contents}{contents}
\begingroup
\markboth{Contents}{}\tableofcontents
\endgroup
\clearpage
\chapter*{Notation}
\markboth{Notation}{}
\addcontentsline{toc}{chapter}{Notation}
\noindent We write \(S\) for the base scheme and \(B\) for a smooth test scheme over \(S\).
Over a field \(k\), the subscript \(k\) stands for \(\operatorname{Spec}k\).

\begin{center}
\small
\setlength{\tabcolsep}{5pt}
\renewcommand{\arraystretch}{1.13}
\begin{tabular*}{\linewidth}{@{\extracolsep{\fill}}lp{0.56\linewidth}r@{}}
\toprule
\textbf{Spectra and cochains} & \textbf{Meaning} & \textbf{Section}\\
\midrule
\(\Pi_S(X),\ \Pi_S^c(X)\) & Suspension spectrum and framed spectrum with compact support & \ref{sec:compact}\\
\(\mathrm{EKGL}_S\) & Connective perfect complexes under direct sum & \ref{sec:represent}\\
\(\mathrm{EKGL}_{c,S}(X)\) & Compactly supported cochains of \(X\) & \ref{sec:represent}\\
\(\mathrm{EKGL}_{c,S}^{\mathrm{pair}}(X)\) & Fiber of restriction to the boundary & \ref{sec:represent}\\
\(\mathrm{EKGL}^{\mathrm{rel}}_{c,S}(X)\) & Modules perfect over the parameter & \ref{sec:relmodules}\\
\(\Pi_k^{c,\mathrm{desc}}(X),\ \mathrm{EKGL}_{c,k}^{\mathrm{desc}}(X)\) & Spectrum and cochains defined by proper descent & \ref{sec:probes}\\
\midrule
\textbf{Jets and integration} & & \\
\midrule
\(J_n(X/S),\ J_\infty(X/S)\) & Relative jets of order \(n\) and relative arcs & \ref{sec:relativejets}\\
\(\pi_{n,m},\ \pi_n(A)\) & Truncation and the image of \(A\) at level \(n\) & \ref{sec:coeff}\\
\(\mu^{\mathrm{cat}}_{X,n},\ \mu^{\mathrm{cat}}_{X,\bullet},\ \mu^{\mathrm{cat}}_{X,\infty}\) & Cochains at level \(n\), the tower and its limit & \ref{sec:coeff}\\
\(\rho_F,\ \delta_\gamma,\ \epsilon_{A,n}\) & Restriction to \(F\), the Dirac section of an arc and the trace at a smooth affine level & \ref{sec:recovery}\\
\(\mu_X(A),\ \mathbb L\) & Motivic volume and the class of the affine line & \ref{sec:recovery}\\
\(\mathbb{L}_{Y/X},\ \lambda_{\max}\) & Relative cotangent complex and largest exponent of an elementary divisor along the arc & \ref{sec:jets}, \ref{sec:jac}\\
\midrule
\textbf{Change of variables} & & \\
\midrule
\(K_h,\ D_h\) & Translations of lifts and obstructions to lifting tangent vectors on a finite disk & \ref{sec:local}\\
\(V_m/K_h,\ P_{h;n,m}\) & Quotient of lifts and the incidence variety & \ref{sec:local}\\
\(\Gamma_i,\ \Gamma_I\) & Graph closures and their intersections & \ref{sec:global}\\
\(\operatorname{Dens}^{\mathrm{geom}}(X),\ \operatorname{Dens}^{\mathrm{scalar}}(X)\) & Normalized geometric families and scalar densities & \ref{sec:families}\\
\(\mathrm{EKGL}_{c,B}^{\mathrm{desc}/k}(W),\ u_c\) & Relative cochains and integration by proper support & \ref{sec:support}\\
\(\Delta_h^{\mathrm{geom}},\ Q_h\) & Density of liftable velocities and inverse to birational pullback & \ref{sec:bir}\\
\(\Lambda_{j,m}\) & Laurent coefficients in degrees \(j\) through \(m\) & \ref{sec:weight}\\
\midrule
\textbf{Spectral integration} & & \\
\midrule
\(K(\operatorname{Var}/T)\) & Scissors spectrum of varieties over \(T\) & \ref{sec:spectral}\\
\(\widehat K^{\mathrm{fib}}(\operatorname{Var}/T)\) & Completion for uniform bounds on fiber dimension & \ref{sec:spectral}\\
\(\widehat{\operatorname{Dens}^K(X)}\) & Completed spectrum of bounded densities & \ref{sec:spectralbounded}\\
\(\ell,\ f_!^{[r]}\) & Shift by one and direct image with shift by \(r\) & \ref{sec:spectral}\\
\(\Delta_h^K,\ h^\dagger\) & Jacobian density and corrected pullback & \ref{sec:spectralchange}\\
\(\int_X^K,\ \mu_X^K(A)\) & Derived integral and volume of \(A\) & \ref{sec:spectralintegral}\\
\bottomrule
\end{tabular*}
\end{center}

\clearpage
\chapter[Support and coefficients]{Compact support and categorical coefficients}
\label{part:general}
\section{Framed spectra with compact support}\label{sec:compact}

Throughout Chapter~\ref{part:general}, \(S\) is a classical quasi-compact quasi-separated scheme. The geometric variable \(X\) is separated of finite type over \(S\) unless specified otherwise. A smooth test means a smooth finitely presented \(S\)-scheme. Unadorned products are over \(S\). We work with actual scheme structures in this chapter. Products involving derived kernels are derived, and \(t_0\) denotes classical truncation. For the ordinary fiber product of a smooth test with an \(S\)-scheme there is no higher Tor by flatness. All limits, cofibers and mapping objects are homotopy coherent.

There are two distinct uses of compact support. A correspondence from a test to a nonproper \(X\) must be allowed to leave the test at the boundary of \(X\). A family of complexes on \(X\) that we intend to integrate must have support proper over its parameter. These conditions are complementary. Their composition has finite support over the test. We formulate the first condition geometrically and prove its relation to the second in Section~\ref{sec:framed}.

\subsection{Framed kernels and the Tate coordinate}

We use the following foundations of categorical motivic spectra \cite{CMS}. A framed correspondence \(B\leftarrow Z\to B'\) between smooth schemes has finite syntomic left leg \(p\) and a path from the class of its relative cotangent complex \(\mathbb{L}_{Z/B}\) to zero in the algebraic \(K\)-theory space of \(Z\). The right leg \(g\) is arbitrary. In degree \(j\geq0\) allow a derived support with quasi-smooth left leg, finite on classical truncations, and a path
\[
                    [\mathbb{L}_{Z/B}]+[\mathcal{O}_Z^{\oplus j}]\simeq0 .
\]
Quasi-smoothness means local finite presentation with cotangent complex perfect of Tor-amplitude in \([-1,0]\). Denote the resulting space by \(K_j(B,B')\). Degree zero recovers framed correspondences \cite[Lemma 2.2.1]{Cob}. Composition uses derived fiber product, cotangent transitivity and addition of the framing paths.

Let \(\mathcal{P}\) be the category of space-valued framed presheaves carrying disjoint unions to products. Disjoint union of correspondences gives addition \cite{EHKSY}. The Day product satisfies \(h(B)\otimes h(B')=h(B\times B')\) on representables. Set \(\kappa=K_1(-,S)\). The effective localization
\(L_D:\mathcal{P}\to\mathcal{E}_D(S)\) imposes Nisnevich descent, excision for blowups of affine spaces along zero sections over smooth bases, and the power relations
\[
       \kappa^{\otimes j}\otimes h(B')\longrightarrow K_j(-,B').
\]
All relations are imposed monoidally. In particular this definition does not impose affine-line invariance. With \(Q_D\) denoting localization followed by tensor inversion, the two factors are
\[
 \begin{aligned}
 \mathcal{G}&=\mathcal{E}_D(S)[(L_D\kappa)^{-1}],
 &m(B)&=Q_Dh(B),& \tau&=Q_D\kappa,\\
 \operatorname{CatSH}(S)&=\operatorname{CatSp}\otimes\mathcal{G},
 &\Pi_S(B)&=\mathbb{F}\boxtimes m(B),& T&=\mathbb{F}\boxtimes\tau .
 \end{aligned}
\]
The tensor of presentable categories uses colimit-preserving functors. The first factor consists of categorical spectra with Gray unit \(\mathbb{F}\) \cite{Mas}. One may view a categorical spectrum as a sequence of pointed higher categories, each identified with the endomorphism category of the next base object. Mapping out of \(\mathbb{F}\) gives the core of level zero. A core retains the objects, equivalences and all higher homotopies.

\begin{lemma}[Testing the Tate levels]\label{lem:tatelevels}
Write \(\Omega_{L_D\kappa}\) for the right adjoint of tensoring by \(L_D\kappa\). Objects of \(\mathcal{G}\) are systems \(H_n\simeq\Omega_{L_D\kappa}H_{n+1}\) of effective local objects for \(n\geq0\). In particular
\[
        \operatorname{Map}_{\mathcal{G}}(\tau^{-n}\otimes m(B),H)
                              \simeq H_n(B).
\]
These evaluations detect equivalences and compute limits.
\end{lemma}
\begin{proof}
The third power relation identifies the cyclic permutation of the factors with the cyclic permutation of the three framing lines. This permutation is trivial up to homotopy in \(K\)-theory. Indeed the three-cycle is in the commutator subgroup of the permutation group, and its loop maps to the abelian group \(K_1(\mathbb{Z})\). A choice of nullhomotopy pulls back to all supports. The symmetric-object description of tensor inversion \cite[Corollary 2.22]{Rob}, in the form of \cite[Appendix A]{CMS}, now gives a sequential colimit of left adjoints. Its description by right adjoints is exactly the indicated limit of categories. The left adjoint of projection to level \(n\) sends \(L_Dh(B)\) to \(\tau^{-n}\otimes m(B)\). Apply Yoneda and levelwise computation of limits.
\end{proof}

\subsection{Quasi-finite kernels}

Put \(T=\mathbf{1}_S(1)[2]\) and \(\Pi_S(B)=\Sigma^\infty_+B\) for smooth \(B\), as above. The tensor product of objects coming from the geometric factor is symmetric and these objects are central for the categorical tensor product.

\begin{definition}\label{def:compact}
Let \(K_j^c(B,X)\) be the space of diagrams of derived \(S\)-schemes
\[
                 B\xleftarrow{p}W\xrightarrow{g}X,\qquad
                 [\mathbb{L}_{W/B}]+[\mathcal{O}_W^{\oplus j}]\simeq0
                       \quad\text{in }K(W),
\]
where \(p\) is quasi-smooth, \(t_0p\) is quasi-finite, and
\begin{equation}\label{eq:joint}
        (t_0p,t_0g):t_0W\longrightarrow B\times_S X
                          \quad\text{is proper}.
\end{equation}
The \emph{categorical motivic spectrum with compact support} is
\begin{equation}\label{eq:compact}
 \boxed{\displaystyle
 \Pi_S^c(X)=\mathbb{F}\boxtimes
 \left(\operatorname*{colim}_{j\geq0}
       \tau^{-j}\otimes Q_D K_j^c(-,X)\right).}
\end{equation}
The \(j\)-th transition is adjoint, after tensor inversion, to exterior product
\(\kappa\otimes K_j^c(-,X)\to K_{j+1}^c(-,X)\).
\end{definition}

A finite left leg automatically satisfies \eqref{eq:joint}, by separatedness of \(X/S\). In particular the finite kernels give a map \(\Pi_S(X)\to\Pi_S^c(X)\) for smooth \(X\). The quasi-finite condition permits new kernels. If \(B\) is smooth and \(U\subset B\) is a quasi-compact open, the span \(B\leftarrow U\to U\) with right leg the identity satisfies \eqref{eq:joint} when \(B/S\) is separated. Its left leg need not be finite.

Precomposition with an ordinary framed span preserves these conditions. After base change of \eqref{eq:joint}, the new map to the test times \(X\) is the composite with a finite map. Quasi-finiteness follows by composition. Degrees add by cotangent transitivity. A decomposition of the test as a disjoint union decomposes the entire diagram, including its path of framings. This makes \(K_j^c(-,X)\) a framed presheaf of the required kind. Exterior product with a kernel of degree one has the indicated target by the same verification.

\begin{proposition}[Interpretation using a compactification]\label{prop:graphcompact}
Fix \(X\hookrightarrow P\) open with \(P\) proper over \(S\). For a separated quasi-finite left leg, condition \eqref{eq:joint} holds exactly when \(t_0W\) has a compactification \(\overline W\) over \(B\) and a map \(\overline W\to P\) extending \(t_0g\) with inverse image of \(X\) equal to \(t_0W\).
\end{proposition}
\begin{proof}
Choose a finite envelope \(t_0W\hookrightarrow H\to B\) by Zariski's main theorem \cite[Tag 05K0]{St}. The graph in \(H\times X\) is an immersion. It is proper by \eqref{eq:joint} and separatedness of \(H\) over \(B\), hence closed. Take its scheme-theoretic closure in \(H\times P\). This is proper over \(B\) and its part over \(X\) is the original graph, including its scheme structure. Conversely the graph map \(\overline W\to B\times P\) is proper, and restriction over \(B\times X\) gives \eqref{eq:joint}. In the definition itself separatedness of \(t_0p\) follows from \eqref{eq:joint}.
\end{proof}

The compactification in Proposition~\ref{prop:graphcompact} is an existence test. No choice of extension or of its framing at infinity is part of the kernel. Such a \(P\) always exists by Nagata compactification \cite[Tag 0F41]{St}.

\begin{proposition}[Functoriality and normalization]\label{prop:propercompact}
The assignment \(X\mapsto\Pi_S^c(X)\) is covariant for proper maps, contravariant for quasi-compact open immersions and compatible with Cartesian squares of these two types. For smooth proper \(P/S\), the map \(\Pi_S(P)\to\Pi_S^c(P)\) is an equivalence.
\end{proposition}
\begin{proof}
Compose labels with proper maps and restrict the support to the inverse image of an open for open immersions. The former composes proper maps in \eqref{eq:joint}, and the latter base changes that map. Both constructions preserve the framing, the latter by restriction. Pulling back an open through a composite gives the same open as iterated pullback, which gives base change with its coherences.

If \(P\) is proper, the projection \(B\times P\to B\) is proper. Thus \(t_0p\) is proper and quasi-finite, hence finite. For smooth proper \(P\) the power relations identify each term of the geometric telescope with \(m(P)\). Under these identifications all transitions are equivalences. The result follows.
\end{proof}

\subsection{The comparison map}

Let \(X\subset P\) be a dense quasi-compact open in a proper \(S\)-scheme. Put \(Z=(P\setminus X)_{\mathrm{red}}\). Restriction of any kernel labelled by \(Z\) to \(X\) has empty support. This gives a preferred nullhomotopy and a map
\begin{equation}\label{eq:comparison}
 \operatorname{cofib}\big(\Pi_S^c(Z)\longrightarrow\Pi_S^c(P)\big)
                      \longrightarrow \Pi_S^c(X).
\end{equation}
The cofiber is a pushout along the map to zero. The category \(\operatorname{CatSH}(S)\) is pointed and presentable. It is not assumed stable.

\begin{conjecture}[Compactification over a perfect field]\label{conj:compactification}
If \(S=\operatorname{Spec}k\) for a perfect field and \(X/k\) is smooth, \eqref{eq:comparison} is an equivalence for every proper compactification \(P\).
\end{conjecture}

It is already meaningful to ask this with \(P\) smooth and the boundary a divisor with simple normal crossings. For a refinement inducing the identity on \(X\) with inverse image exactly \(X\), the two comparison maps form a commutative triangle. The conjecture would identify both cofibers with the intrinsically defined \eqref{eq:compact}. Even the case
\[
        \Sigma^\infty(\mathbb{P}^1,\infty)\longrightarrow\Pi_k^c(\mathbb{A}^1)
\]
asks for a localization assertion about quasi-finite kernels. We distinguish it also from the map to \(T\) given by the derived zero of the affine coordinate. No such assertion is used to compute integrals below.

There is one elementary invariance check. Suppose that a smooth proper \(P\) has smooth boundary \(Z\) with a neighborhood isomorphic to a vector bundle on \(Z\), carrying \(Z\) to the zero section. Blowing up \(Z\) leaves the left side of \eqref{eq:comparison} unchanged. Indeed trivialize the bundle. The elementary blowup relation gives pushouts on these charts, and the square over \(P\setminus Z\) is trivial. Zariski descent glues the squares and colimits commute with cofibers. This argument uses the actual bundle neighborhood. A general resolution is insufficient by itself to give these pushouts. Section~\ref{sec:obstructions} gives a counterexample to extending the conjecture to arbitrary singular bases.

\section{Periodic cochains with proper support}\label{sec:represent}

\subsection{The periodic coefficient and its two comparisons}

For a smooth test \(B/S\) set
\[
 P_a(B)=\operatorname{Perf}^{[-a,0]}(B)^\simeq,\qquad
 P_\infty(B)=\bigcup_{a\geq0}P_a(B)=\operatorname{Perf}^{\leq0}(B)^\simeq .
\]
Intervals specify Tor-amplitude in cohomological indexing. The superscript \(\simeq\) retains objects and equivalences. A connective perfect complex has upper Tor bound zero and, on a quasi-compact test, a finite lower bound. Direct sum makes \(P_\infty(B)\) an \(E_\infty\)-space. Its zero has no nonzero additive summands. Finite syntomic transfers act by pullback followed by direct image. Exterior tensor product supplies multiplication.

\begin{definition}[The periodic coefficient]\label{def:ekgl}
Let \(\tau\) and \(Q_D\) be the geometric Tate object and localization of Section~\ref{sec:compact}. In \(\mathcal{G}\) form
\[
 \mathcal{T}_{\mathrm{per},S}
   =\operatorname*{colim}_{n\geq0}\tau^{-n}\otimes Q_D(P_\infty).
\]
The transition is adjoint to the degree-one kernel action. On a support \(p:Z\to B\) and a complex \(E\) on an independent test, the action is exterior tensor with \(\mathrm Rp_*\mathcal{O}_Z\). We define
\begin{equation}\label{eq:ekgldef}
 \boxed{\displaystyle \mathrm{EKGL}_S=\mathbb{F}\boxtimes\mathcal{T}_{\mathrm{per},S}
                   \quad\text{in }\operatorname{CatSH}(S).}
\end{equation}
The letter \(E\) refers to the \(E_\infty\)-space under direct sum. This definition retains the categorical Gray unit \(\mathbb{F}\).
\end{definition}

To compare with the bounded telescope of \cite[Definition 3.11]{CMS}, put
\[
 \mathcal{T}_S=\operatorname*{colim}_{n\geq0}\tau^{-n}\otimes Q_D(P_n),
 \qquad D_S=\mathbb{F}\boxtimes\mathcal{T}_S .
\]
There are two operations. The degree-one kernel action supplies the transitions in each telescope. The inclusions \(P_a\subset P_{a+1}\) induce \(\mathcal{T}_S\to\tau\otimes\mathcal{T}_S\) after deleting the initial term in the shifted telescope. Iterating the latter map and taking the colimit replaces \(P_n\) by \(\operatorname*{colim}_r P_{n+r}=P_\infty\). The operations commute. Let \(x:\tau^{-1}\to\mathcal{T}_S\) be the class of the trivial line in level one. Multiplication by \(x\) is adjoint to the map induced by the amplitude inclusions. This gives the localization description
\[
 \mathcal{T}_{\mathrm{per},S}\simeq\mathcal{T}_S[x^{-1}],\qquad
 \mathrm{EKGL}_S\simeq\operatorname*{colim}_{r\geq0} T^r\otimes D_S .
\]
In particular \(T\otimes\mathrm{EKGL}_S\simeq\mathrm{EKGL}_S\) by passage to the cofinal tail.

Let \(L_{\infty\text{-}\mathrm{adj}}\mathbb{F}\) denote the free completion of the Gray unit under left and right adjoints in every stable dimension. The framed coefficient and the sphere acting on the categorical factor are, respectively,
\[
 \mathrm{CatM}_S=(L_{\infty\text{-}\mathrm{adj}}\mathbb{F})\boxtimes m(S),
 \qquad \mathbb{S}\boxtimes m(S).
\]
Here \(m(S)\) is the geometric tensor unit. We write \(\otimes\mathbb{S}\) for tensoring with the second object. The unit maps induce the comparisons
\begin{equation}\label{eq:ekglchanges}
\begin{aligned}
 \mathrm{EKGL}_S\otimes\mathrm{CatM}_S &\simeq \mathrm{CatKGL}_S,\\
 \mathrm{EKGL}_S\otimes\mathbb{S} &\simeq \mathrm{KGL}_S .
\end{aligned}
\end{equation}
The first replaces \(\mathbb{F}\) by its free adjoint completion while leaving \(\mathcal{T}_{\mathrm{per},S}\) unchanged. The second implements additive group completion in \(\operatorname{CatSH}(S)\). The inclusions of successive amplitude intervals become equivalences after group completion, so the periodic telescope gives the same group completion as \(D_S\). Adjoining adjoints first gives the same result, \(\mathrm{CatKGL}_S\otimes\mathbb{S}\simeq\mathrm{KGL}_S\). See \cite[Definition 3.26, Theorem 3.27, Proposition 3.30 and Corollary 3.32]{CMS}. We use group completion on the motivic object and make no assumption that it commutes with taking sections.

The geometric right levels explain the role of \(\mathrm{EKGL}_S\) in integration. For a smooth test \(B\) and \(n\in\mathbb{Z}\) there is an equivalence of \(E_\infty\)-spaces
\[
   \operatorname{Map}_{\operatorname{CatSH}(S)}(T^{-n}\otimes\Pi_S(B),\mathrm{EKGL}_S)
        \simeq\operatorname{Perf}^{\leq0}(B)^\simeq .
\]
Thus a section specifies a complex together with its space of equivalences. In the geometric factor each right level of \(\mathcal{T}_{\mathrm{per},S}\) is \(P_\infty\) by \cite[Propositions 3.21, 3.22 and 3.30]{CMS}. A kernel \(B\xleftarrow{p}Z\xrightarrow{g}B'\) acts by
\begin{equation}\label{eq:kernelaction}
           E\longmapsto \mathrm Rp_*\mathrm Lg^*E .
\end{equation}
The bounded operation theorem of \cite{CMS} is a statement about spaces, including all higher homotopies. We recall how its periodic form follows.

\begin{lemma}[Uniformity in the parameter]\label{lem:uniform}
For a smooth auxiliary scheme \(V\), put \(P_{a,V}(B)=P_a(B\times V)\) and use the analogous notation for \(a=\infty\). The action \eqref{eq:kernelaction} induces an equivalence
\[
 P_{\infty,V}(B')\simeq
    \operatorname{Map}_{\mathcal{P}}\big(K_j(-,B'),P_{\infty,V}\big)
                \qquad (j\geq 0).
\]
\end{lemma}
\begin{proof}
We explain the uniformity step in \cite[Proposition 3.30]{CMS}, since it is essential when the parameter varies. Degree zero is Yoneda. In positive degree the bounded operation theorem \cite[Proposition 3.21]{CMS} identifies the space with target \(P_{a,V}\), for \(a\geq j\), with \(P_{a-j,V}(B')\) by the same formula. We must show that their union computes the space on the right.

Consider one operation \(\alpha\) and evaluate it at the simultaneous derived zero of the \(j\) coordinates on \(\mathbb{A}^j\times B'\) with the projection label. Choose \(a\geq j\) bounding the Tor-amplitude of that single value by \([-a,0]\). Locally in the \'etale topology, every degree-\(j\) kernel is in a component of a sum of precomposites of this zero by ordinary framed correspondences. Here is the geometric argument. Over a strictly henselian local base split the finite truncation into local factors. Embed a factor into a smooth relative \(r\)-fold, using a graph to retain the label. The quasi-smooth closed immersion is given near the support by \(r+j\) derived equations \cite[Proposition 2.3.8]{KR}. The zero in the closed fiber is isolated. In its regular local ring, choose \(r\) independent linear combinations successively avoiding the minimal primes of the preceding cuts. This is possible over the infinite residue field. Complete these rows to an invertible matrix. The first \(r\) equations cut out a quasi-finite neighborhood at the point. Its finite local summand is finite syntomic by the complete intersection criterion in relative dimension zero. The remaining \(j\) equations and the label give its map to \(\mathbb{A}^j\times B'\). The difference of framing components is a \(K_1\)-class on a local derived support. It is represented by a unit of the classical local ring, which lifts to a unit on the finite local summand. Adjust its framing by that unit and descend the finite data to an \'etale neighborhood.

Pullback, finite locally free direct image and finite sums preserve the bound, which can be checked \'etale locally. Hence all values of \(\alpha\) have this same bound. Each inclusion \(P_{a,V}\to P_{\infty,V}\) is objectwise a union of components. Consequently the factorization of the operation through \(P_{a,V}\), once possible, has contractible space of choices, and the corresponding operation spaces are themselves unions of components. Taking their union and applying the bounded theorem proves the claim on spaces.
\end{proof}

This argument uses bounded operations as the foundational input. It avoids commuting maps out of an arbitrary kernel with an unrestricted filtered colimit. In particular it explains why \eqref{eq:kernelaction} controls the maps of right levels even when the lower bounds vary from one family to another.

Exterior tensor gives the commutative geometric algebra structure, and \(\mathrm{EKGL}_S\) has the induced associative structure. The Tate period differs from shift of complexes. For example, if \(d:\mathbf{1}\to T\) is the split derived zero and \(\beta_{\mathrm{per}}:T\to \mathrm{EKGL}_S\) is the period identifying its degree with zero via the trivial line, then \([\beta_{\mathrm{per}}d]=1+[\mathcal{O}_S[1]]\). Indeed the split Koszul complex is \(\mathcal{O}_S\oplus\mathcal{O}_S[1]\).

\subsection{Limits and categorical mapping objects}

Write \(\operatorname{Map}\) for a mapping space and \(\operatorname{map}_{\operatorname{CatSH}(S)}\) for the mapping categorical spectrum. For the internal Hom we use \([M,N]=\underline{\operatorname{Hom}}(M,N)\), characterized by
\[
           \operatorname{Map}_{\operatorname{CatSH}(S)}(L,[M,N])
                  \simeq\operatorname{Map}_{\operatorname{CatSH}(S)}(L\otimes M,N).
\]
The following argument ensures that an internal Hom computed using the geometric factor still has its asserted meaning with arbitrary categorical coefficients.

\begin{lemma}\label{lem:catcoeff}
Let \(\mathcal{G}_0\subset\mathcal{G}\) consist of the \(H\) for which the space of additive units in \(H_n(B)\) is contractible at every test. It is closed under limits. The restriction of \(\mathbb{F}\boxtimes-\) to \(\mathcal{G}_0\) is fully faithful and preserves limits. For \(H\in\mathcal{G}_0\), \(K\in\operatorname{CatSp}\) and \(A\in\mathcal{G}\) one has
\begin{equation}\label{eq:catcoeff}
 \operatorname{Map}_{\operatorname{CatSH}(S)}(K\boxtimes A,\mathbb{F}\boxtimes H)
  \simeq
 \operatorname{Map}_{\operatorname{CatSp}}
       \big(K,B^\infty\operatorname{Map}_{\mathcal{G}}(A,H)\big).
\end{equation}
Here \(B^\infty N\) is categorical delooping of the commutative monoid in spaces \(N\). The based loop object at zero of \(\mathbb{F}\boxtimes H\) is zero.
\end{lemma}
\begin{proof}
The category \(\mathcal{G}\) is semiadditive, by the framed biproducts and preservation of products by the right adjoints in Lemma~\ref{lem:tatelevels}. Taking additive units is right adjoint to inclusion of grouplike monoids. Hence it commutes with limits. This proves the closure assertion and implies that \(N_A=\operatorname{Map}_{\mathcal{G}}(A,H)\) has contractible units for all \(A\), since the tests generate under colimits.

By categorical delooping \cite[Proposition 3.3.7 and Example 3.3.10]{Mas}, \(B^\infty N\) has level zero \(N\) and higher levels the iterated one-object deloopings \(B^rN\). It is left adjoint to taking the core of level zero with its addition. On monoids with contractible units it also preserves limits. In fact the core of \(BN\) is connected with loop space the units of \(N\), and the higher cores are contractible by induction. For \(r>0\) the comparison \(B^r(\lim N_i)\to\lim B^r N_i\) is therefore essentially surjective. It is fully faithful by the preceding level applied to endomorphisms. The initial case is the limit of groupoids.

Now realize \(\operatorname{CatSH}(S)\) as the functors \(\mathcal{G}^{\mathrm{op}}\to\operatorname{CatSp}\) carrying colimits in \(\mathcal{G}\) to limits. The calculation just made puts \(A\mapsto B^\infty N_A\) in that category. By adjunction, a transformation to another such functor \(H'\) amounts to a natural map \(N_A\to\operatorname{Map}_{\operatorname{CatSp}}(\mathbb{F},H'(A))\) respecting addition. The latter compatibility is automatic for product-preserving functors on a semiadditive category \cite[Corollary 2.5]{GGN}. By Yoneda the space is \(\operatorname{Map}_{\operatorname{CatSp}}(\mathbb{F},H'(H))\), as required for \(\mathbb{F}\boxtimes H\). This proves \eqref{eq:catcoeff}. Taking \(K=\mathbb{F}\) gives full faithfulness. Limits are now pointwise, and based loops vanish because the entire component of zero is contractible.
\end{proof}

In particular \(\mathcal{T}_{\mathrm{per},S}\in\mathcal{G}_0\). A direct summand of zero is zero, and the zero complex has contractible automorphism space. For any \(A\in\mathcal{G}\), the geometric internal Hom \([A,\mathcal{T}_{\mathrm{per},S}]\) is again in \(\mathcal{G}_0\), by testing with tensor products. Applying \eqref{eq:catcoeff} twice gives
\begin{equation}\label{eq:internalgeometric}
 [\mathbb{F}\boxtimes A,\mathrm{EKGL}_S]\simeq
            \mathbb{F}\boxtimes[A,\mathcal{T}_{\mathrm{per},S}].
\end{equation}
Indeed the two sides agree against all \(K\boxtimes A'\), which generate. Every \(\Pi_S^c(X)\) comes from \(\mathcal{G}\) by the colimit construction \eqref{eq:compact}.

\subsection{Evaluating over the scheme that carries the coefficient}

For \(u:S'\to S\) between classical qcqs schemes, write \(u^*\) for pullback of categorical motivic spectra and \(u_*\) for its right adjoint. We use two features of the construction in \cite[Section 4, especially Proposition 4.17]{CMS}. Pullback takes the geometric generators and Tate twists to their base changes. Derived pullback of perfect complexes gives a comparison
\begin{equation}\label{eq:coeffcomparison}
                 u^*\mathrm{EKGL}_S\xrightarrow{\ \sigma_u\ }\mathrm{EKGL}_{S'}.
\end{equation}
Indeed the comparison for the bounded telescope preserves the inclusions of amplitude intervals and the line used for periodization. Taking their colimit gives \eqref{eq:coeffcomparison}, compatibly with composition. We use the existence of this arrow. Its invertibility for all \(u\) would be a substantially stronger assumption.

For the following direct-image formula alone let \(f:X\to S\) be any
quasi-compact quasi-separated morphism between classical quasi-compact
quasi-separated schemes. Write \(X_B=B\times_S X\). Evaluation by adjunction gives, for \(q\in\mathbb{Z}\),
\begin{equation}\label{eq:ambient}
 \operatorname{Map}_{\operatorname{CatSH}(S)}(T^{-q}\otimes\Pi_S(B), f_*\mathrm{EKGL}_X)
                 \simeq\operatorname{Perf}^{\leq0}(X_B)^\simeq .
\end{equation}
The scheme \(X_B\) is smooth over \(X\), regardless of the singularities of \(X\). The enriched version is obtained by \(B^\infty\). Indeed we may tensor the testing object by any categorical spectrum \(K\) and apply Lemma~\ref{lem:catcoeff} over \(X\). Equivalently, the geometric right adjoint applied to \(\mathcal{T}_{\mathrm{per},X}\) has contractible additive units on the tests, and its exterior product with \(\mathbb{F}\) represents this same functor. These calculations are compatible with \eqref{eq:kernelaction} by the base change of framed kernels in \cite{CMS}. In a change of parameter through a derived support we base change that support in the derived sense.

From here on we again assume separatedness and finite type for
compactifications. The evaluation \eqref{eq:ambient} will also apply
to the nonseparated morphism in Proposition~\ref{prop:doubled-puncture}.

\begin{definition}[Cochains and compact support]\label{def:cochains}
For a smooth separated \(S\)-scheme \(X\) of finite presentation put
\[
    \mathrm{EKGL}_S(X)=[\Pi_S(X),\mathrm{EKGL}_S].
\]
For every separated \(X\) of finite type over \(S\), define its compactly supported cochains by
\begin{equation}\label{eq:compactcochains}
    \mathrm{EKGL}_{c,S}(X)=[\Pi_S^c(X),\mathrm{EKGL}_S].
\end{equation}
Restriction from all quasi-finite kernels to finite kernels induces a map from compactly supported to ordinary cochains for smooth \(X\).

For comparison, let \(\operatorname{Perf}^{\leq0}_c(X_B/B)\) be the full subcategory of connective perfect complexes on \(X_B\) with support proper over \(B\). Support is the closed set of nonzero derived residue fibers, with its reduced induced structure. For perfect complexes this description follows from derived Nakayama. It commutes with arbitrary base change as a set.

Given a compactification \(X\subset P\), write \(p:P\to S\), \(Z=(P\setminus X)_{\mathrm{red}}\), \(i:Z\to P\) and \(z=pi\). For this pair put
\begin{equation}\label{eq:literal}
 \mathrm{EKGL}^{\mathrm{pair}}_{c,S}(X,P)
  =\operatorname{fib}\left(p_*\mathrm{EKGL}_P\longrightarrow z_*\mathrm{EKGL}_Z\right).
\end{equation}
The arrow is induced by adjunction from \eqref{eq:coeffcomparison} for \(i\). The superscript records that we use the coefficient on the schemes of the compactifying pair, including when they are singular.
\end{definition}

\begin{proposition}[Independence of the compactification]\label{prop:support}
Restriction to \(X\) identifies \eqref{eq:literal} with a subobject of \(f_*\mathrm{EKGL}_X\) independent of \(P\). On the tests in \eqref{eq:ambient} it selects precisely \(\operatorname{Perf}^{\leq0}_c(X_B/B)^\simeq\). We denote the resulting object by \(\mathrm{EKGL}_{c,S}^{\mathrm{pair}}(X)\).
\end{proposition}
\begin{proof}
The arrow on tests is restriction of complexes from \(P_B\) to \(Z_B\). Its fiber over zero is the union of components of complexes supported away from \(Z_B\). Indeed the space of trivializations of a zero object is contractible. Conversely, vanishing of the restriction detects vanishing of every residue fiber along the boundary, including on a nonreduced ambient scheme.

The restricted support is proper over \(B\) because it is closed in \(P_B\). In the other direction a closed support proper over \(B\) in \(X_B\) remains closed in \(P_B\) by separatedness. Glue the complex to zero over the complement of that closed set. The overlap is a zero complex with contractible gluing data. This supplies an inverse to restriction on the full indicated subcategory. Equivalences and higher paths are included.

All the objects in question are in the image of the limit-closed subcategory in Lemma~\ref{lem:catcoeff}, by \eqref{eq:ambient}. The fiber at zero and the diagonal of its map into the ambient object can thus be tested on the same generators. The map is a monomorphism. For any two compactifications the pullback of their subobjects over \(f_*\mathrm{EKGL}_X\) maps equivalently to each, since both select the same components on all tests. The same reasoning for any finite collection gives the coherent identifications. Equivalently, inside a fixed object the space of comparisons of identical subobjects is contractible. This proof is independent of resolution and of Conjecture~\ref{conj:compactification}.
\end{proof}

\begin{theorem}[The supported section formulas]\label{thm:represent}
For every separated finite type \(X/S\), every smooth test \(B/S\) and every integer \(q\),
\begin{align}
 \operatorname{Map}_{\operatorname{CatSH}(S)}(T^{-q}\otimes\Pi_S(B),\mathrm{EKGL}_{c,S}^{\mathrm{pair}}(X))
          &\simeq\operatorname{Perf}^{\leq0}_c(X_B/B)^\simeq,\label{eq:represented}\\
 \operatorname{map}_{\operatorname{CatSH}(S)}(T^{-q}\otimes\Pi_S(B),\mathrm{EKGL}_{c,S}^{\mathrm{pair}}(X))
          &\simeq B^\infty\big(\operatorname{Perf}^{\leq0}_c(X_B/B)^\simeq\big).\label{eq:enriched}
\end{align}
The spectrum is Tate-periodic. For \(X\) smooth over \(S\), the ambient object \(f_*\mathrm{EKGL}_X\) identifies with \(\mathrm{EKGL}_S(X)\).
\end{theorem}
\begin{proof}
Proposition~\ref{prop:support} gives the first equivalence. Apply Lemma~\ref{lem:catcoeff} to the fiber to get the second. Tensoring with \(T\) commutes with limits and with the right adjoints here by adjunction and invertibility of the twist. Periodicity is compatible with the coefficient comparisons, so it restricts to the fiber. For \(X\) smooth the adjunction map for the ambient identification is induced by evaluating on the diagonal over \(X\) and by \eqref{eq:coeffcomparison}. On every test, including after tensoring by \(K\in\operatorname{CatSp}\), both sides compute sections of the periodic coefficient on \(X_B\) and the comparison is the identity on those complexes.
\end{proof}

\begin{proposition}[Localization of supported complexes]\label{prop:literalloc}
For a closed subscheme \(F\subset X\) with quasi-compact complement \(U\), there is a natural fiber sequence
\[
 \mathrm{EKGL}_{c,S}^{\mathrm{pair}}(U)\longrightarrow \mathrm{EKGL}_{c,S}^{\mathrm{pair}}(X)
                          \longrightarrow \mathrm{EKGL}_{c,S}^{\mathrm{pair}}(F).
\]
The first map is extension by zero and the second is derived pullback. The sequence is natural for proper inverse images.
\end{proposition}
\begin{proof}
A proper inverse image preserves the support condition. The adjoint of \eqref{eq:coeffcomparison} induces the map of ambient objects, which restricts to their support subobjects by the test criterion. For the open immersion take a common compactification of \(X\) and \(U\) (density is unnecessary for the fiber argument). Enlarging the boundary includes one fiber into the other. The calculation in Proposition~\ref{prop:support} gives the asserted fiber and naturality. In particular, changing only the nilpotent structure of \(F\) does not affect this fiber, even though it can change the target.
\end{proof}

For a cochain object \(H\) and a smooth test \(B\), write
\[
       \Gamma(B,H)=\operatorname{Map}_{\operatorname{CatSH}(S)}(\Pi_S(B),H).
\]
When the geometric variable is displayed, \(\mathrm{EKGL}_{c,S}(X)(B)\) means \(\Gamma(B,\mathrm{EKGL}_{c,S}(X))\). Thus \(\mathrm{EKGL}_S(B)\) denotes the object of ordinary cochains on \(B\), while \(\Gamma(B,\mathrm{EKGL}_S)\) denotes the space of sections of the coefficient. The next section compares \eqref{eq:compactcochains} and \eqref{eq:literal}.

\section{The framed comparison}\label{sec:framed}

Finite kernels already determine a perfect complex on a smooth target.
Allowing quasi-finite kernels puts a condition on this complex. If a
branch of the support disappears over a point of a test, the value of
the operation on that branch must vanish near the point. We prove that
this condition detects proper support and that restriction to finite
kernels recovers all the homotopies of the operation.

\begin{theorem}[Comparison on smooth schemes]\label{thm:framed}
Let \(S\) be a classical quasi-compact quasi-separated scheme and
\(X\to S\) smooth, separated and finitely presented. Restriction to
finite kernels identifies
\[
 \mathrm{EKGL}_{c,S}(X)
       \simeq \mathrm{EKGL}^{\mathrm{pair}}_{c,S}(X)
       \quad\text{inside }\mathrm{EKGL}_S(X).
\]
In particular its sections on \(T^{-q}\otimes\Pi_S(B)\) are
\(\operatorname{Perf}^{\leq0}_c(X_B/B)^\simeq\) for every smooth test \(B\) and every
\(q\in\mathbb{Z}\).
\end{theorem}

\subsection{Operations and empty fibers}

For clarity write \(\mathcal{P}(S)\) for the category of framed
presheaves on the base \(S\) and \(X_B=X\times_S B\).
By Lemmas~\ref{lem:tatelevels} and~\ref{lem:catcoeff}, the space of
sections of the left side of Theorem~\ref{thm:framed} on
\(T^{-q}\otimes\Pi_S(B)\) is
\begin{equation}\label{eq:framedoperations}
 \lim_{j\geq 0}
 \operatorname{Map}_{\mathcal{P}(S)}
        \big(K_j^c(-,X),P_{\infty,B}\big).
\end{equation}
Indeed mapping out of the defining telescope gives a limit, and the
right level of the coefficient at \(q+j\) is \(P_\infty\), with
structure map given by the kernel action. This calculation uses
periodicity for negative indices. Tensoring the source by the test
gives the parameter \(B\) by Day adjunction. With \(K_j\) in place
of \(K_j^c\), the power relations identify the telescope with
\(\Pi_S(X)\). Lemma~\ref{lem:uniform} identifies every finite-kernel
operation space with \(P_\infty(X_B)\). The transitions under this
identification are identities by composition of the actions.

We can absorb the parameter into the base in
\eqref{eq:framedoperations}. For \(f\colon B\to S\) smooth, pullback
on raw framed presheaves is restriction to the smooth \(B\)-tests
viewed over \(S\). This holds on representables since an \(S\)-label
and the given map of the support to \(B\) specify a \(B\)-label to
the base change. It follows in general by sifted generation.
In particular \(f^*K_j^c(-,X)=K_j^c(-,X_B)\) over \(B\).
For a \(B\)-test \(V\) the properness condition uses the same target
\(V\times_B X_B=V\times_S X\). The right adjoint to this pullback
takes the presheaf of connective perfect complexes over \(B\) to
\(P_{\infty,B}\), as is seen on representables. Thus the operation
spaces may be computed over \(B\) with no further parameter. This
argument only changes the indexing of operations. It makes no
base change assertion for the periodized coefficient.

Until the conclusion of the proof we denote this new base again by
\(S\) and the smooth target by \(X\). Write a kernel on \(V\) as
\(t=(V\xleftarrow{p}Z\xrightarrow{g}X)\). The transition takes an
operation in degree \(j+1\), precomposes it with
\(\kappa\otimes K_j^c(-,X)\to K_{j+1}^c(-,X)\) and applies adjunction.
Its target after adjunction is identified with \(P_\infty\) via
\[
 P_\infty\xrightarrow{\ \simeq\ }
 \underline{\operatorname{Hom}}_{\mathcal{P}(S)}(\kappa,P_\infty)
          \simeq\Omega_{L_D\kappa}P_\infty .
\]
The first equivalence is the one-equation action of
Lemma~\ref{lem:uniform}, tested with all auxiliary schemes. The
second holds since the localization is monoidal and the coefficient
is local.

For a single operation
\(\alpha\colon K_j^c(-,X)\to P_\infty\), consider the condition
\begin{equation}\label{eq:emptyfiber}
 (t_0Z)_v=\varnothing
       \quad\Longrightarrow\quad
 \alpha(t)\otimes^{\mathrm{L}}_{\mathcal{O}_V}\kappa(v)\simeq 0
       \qquad (v\in V).
\end{equation}
Here \(\kappa(v)\) is the residue field and the tensor product
denotes the derived fiber. This condition cuts out a union of
components of the operation space.

\begin{lemma}\label{lem:framedempty}
Every compatible family of operations in \eqref{eq:framedoperations}
satisfies \eqref{eq:emptyfiber} in each degree.
\end{lemma}
\begin{proof}
Write \(\alpha_j\) for its term in degree \(j\). For a tuple \(h\)
of \(s\) functions on \(V\), let \(Z(h)\) denote their simultaneous
derived zero and \(\operatorname{Kos}(h)\) their Koszul complex.
Apply the bonding identity \(s\) times, using the one-equation
kernels on independent copies of \(V\), then pull back by the
diagonal. The result is
\begin{equation}\label{eq:framedkoszul}
 \alpha_{j+s}\big(t\times_V^{\mathrm{R}}Z(h)\big)
        \simeq \alpha_j(t)\otimes^{\mathrm{L}}\operatorname{Kos}(h).
\end{equation}
The kernel on the left retains the label through \(Z\).

Suppose the fiber is empty at \(v\). Locally on \(V=\operatorname{Spec}R\)
one can choose \(h\) vanishing at \(v\) with common zero locus
disjoint from \(p(t_0Z)\). Indeed, for a finite affine cover of \(t_0Z\)
by \(\operatorname{Spec}A_i\), emptiness means
\(A_i\otimes_R\kappa(v)=0\). Some \(f_i\in R\setminus\mathfrak{p}_v\)
then lies in \(\mathfrak{p}_v A_i\). Take the finitely many coefficients
in \(\mathfrak{p}_v\) in expressions for the \(f_i\), and invert
\(\prod_i f_i\). These coefficients give the required tuple.
The left side of \eqref{eq:framedkoszul} is then zero. At \(v\) the
Koszul complex is a sum of shifts of the residue field including
the field in degree zero. This proves the implication.
\end{proof}

\subsection{Restriction on spaces of operations}

\begin{lemma}\label{lem:framedpaths}
For fixed \(j\), restriction from operations satisfying
\eqref{eq:emptyfiber} to operations on \(K_j(-,X)\) induces an
equivalence on the space of paths between any two such operations.
\end{lemma}
\begin{proof}
Put \(F=K_j^c(-,X)\) and \(F_0=K_j(-,X)\). Given two operations
\(\alpha,\beta\) as in the statement, let \(A\subset F\) be the full
subpresheaf on kernels where both values are zero, and put
\(A_0=A\cap F_0\). These are framed subpresheaves because the
operations preserve zero and addition.

At a henselian local base a separated quasi-finite scheme splits
canonically into a finite part and a part missing the closed fiber.
Indeed, in a finite envelope take the local factors through those
closed points lying in the given open. Each such factor lies entirely
in that open. The splitting descends to a Nisnevich neighborhood
by descent of the idempotents and closedness of the finite projection
\cite[Tags~05K0 and 04GJ]{St}. The finite part is intrinsic since
every nonempty finite summand over a local scheme meets the closed
fiber. Clopen decompositions lift uniquely to the derived support,
and both labels and framing spaces split over them. In particular,
at the Nisnevich stalk of a test at \(v\), addition gives
\[
 F_v\simeq (F_0)_v\times N_v,\qquad
 A_v\simeq (A_0)_v\times N_v ,
\]
where \(N_v\) denotes germs of kernels missing the fiber at \(v\).
For the second identity use \eqref{eq:emptyfiber}. A perfect
complex with zero fiber at \(v\) vanishes on a neighborhood, and a
sum is zero precisely when each summand is zero.

Consequently the comparison of cofibers in framed presheaves
\begin{equation}\label{eq:framedquotient}
 \operatorname{cofib}(A_0\longrightarrow F_0)
       \longrightarrow \operatorname{cofib}(A\longrightarrow F)
\end{equation}
is an equivalence on Nisnevich stalks. To see how the homotopies enter
this assertion, the cofiber on the right is the realization of the
two-sided bar construction with terms \(F\oplus A^{\oplus n}\).
Evaluation into commutative monoids in spaces and passage to a stalk
preserve finite biproducts and sifted colimits. At the stalk this bar
construction splits as the corresponding one for \(A_0\to F_0\)
and the bar construction for the identity of \(N_v\). The latter
has contractible realization.

We explain why the stalk computation suffices even on a base of
unbounded dimension. The two operations factor through a common
\(P_a\). On finite kernels this follows from Lemma~\ref{lem:uniform}
and its bounded version, since the two complexes on \(X\) have a
common finite lower Tor bound. At every point the preceding
Nisnevich decomposition reduces the same assertion for \(F\) to
that for \(F_0\), the remaining summand vanishing locally. Tor bounds
are local, and factorization through a union of components is unique
up to contractible choice.

The Nisnevich sheaf \(P_a\) is \((a+1)\)-truncated. In fact the
derived endomorphism complex of an object of amplitude \([-a,0]\)
has lower bound \(-a\), also after taking derived global sections.
Thus one may truncate \eqref{eq:framedquotient} objectwise through
\(a+1\) before mapping to \(P_a\). Such truncation preserves finite
products. The resulting map becomes an equivalence upon Nisnevich
sheafification, since henselian stalks detect equivalences of truncated
sheaves and restriction to graphs commutes with Nisnevich localization
\cite[Proposition~3.2.14]{EHKSY}. This avoids any hypercompleteness
assumption on the full site.

Mapping the two cofibers to \(P_a\) therefore gives equivalent
spaces. These are the fibers over zero of restriction to \(A\) and
\(A_0\), respectively. In each case the space of trivializations
of a zero restriction is contractible, since this holds pointwise
for the zero complex. Hence the fibers contain the full path spaces
between the indicated operations. Passing from \(P_a\) to
\(P_\infty\) preserves these path spaces, as required.
\end{proof}

\subsection{Detecting proper support}

\begin{lemma}\label{lem:framedimage}
For all sufficiently large \(j\), the image of the restriction in
Lemma~\ref{lem:framedpaths} consists precisely of the operations
associated by Lemma~\ref{lem:uniform} to complexes with support
proper over \(S\).
\end{lemma}
\begin{proof}
First let \(E\) on \(X\) have proper support. In every degree we
can use
\[
              \Phi_E(t)=\mathrm Rp_*\mathrm Lg^*E .
\]
In fact the inverse image of \(\operatorname{Supp}E\) in \(t_0Z\)
is proper over \(V\), by \eqref{eq:joint} and properness of
\(V\times_S\operatorname{Supp}E\) over \(V\). It is also quasi-finite
there, hence finite. To compute the displayed operation near \(v\),
apply the Nisnevich decomposition in Lemma~\ref{lem:framedpaths}.
The summand missing the fiber at \(v\) has its part of the pulled
support finite over the neighborhood, so its closed image misses
\(v\). After shrinking, the complex on that summand vanishes.
The remaining calculation is the finite-kernel operation
\eqref{eq:kernelaction}. It is connective and perfect and commutes
with derived base change. This also proves \eqref{eq:emptyfiber}.

These local calculations verify the canonical base change and
composition maps for the displayed direct image. On finite summands
they are the associativity maps of derived tensor product and
restriction of scalars. On the discarded summands the identifications
with zero are contractible. The same decomposition works after
pullback, so the maps respect pasting and give framed operations
compatible with the degree-one action. In particular they restrict
to the prescribed operations on finite kernels.

For the converse choose a compactification \(X\subset P\) over
\(S\) as in Proposition~\ref{prop:graphcompact}. We construct one
kernel for each member of a finite affine cover of \(P\). Let \(H\)
be such a member, lying over an affine open \(S_0\subset S\).
Choose a closed embedding \(H\hookrightarrow V=\mathbb{A}^n_{S_0}\).
The quasi-compact open \(U=H\cap X\) is \(H\cap V^\circ\) for
some quasi-compact open \(V^\circ\subset V\), by lifting finitely
many principal opens of \(H\). Thus
\[
 i\colon U\hookrightarrow V^\circ
\]
is a closed immersion between smooth \(S\)-schemes. Its relative
cotangent complex is \(N^\vee[1]\) for the conormal bundle \(N^\vee\).
Indeed the map on relative differentials is surjective with locally
free kernel, and the assertion follows from cotangent transitivity.

To obtain a framing on all of \(U\), take \(r=n\) and \(L=\Omega^1_{U/S}\) in the conormal sequence
\[
 0\longrightarrow N^\vee\longrightarrow\mathcal{O}_U^{\oplus r}
     \longrightarrow L\longrightarrow0 .
\]
This uses only the smoothness of the two schemes on the open chart.
Let \(a\colon W\to U\) be the
derived zero locus of the zero section of \(L^\vee\). Its truncation
is \(U\) and its relative cotangent complex is \(a^*L[1]\). Use the
kernel
\[
             V\longleftarrow W\longrightarrow X
\]
whose legs are induced from \(U\subset V^\circ\) and \(U\subset X\).
Cotangent transitivity and the exact sequence give the path
\([\mathbb{L}_{W/V}]+[\mathcal{O}_W^{\oplus r}]\simeq0\). The left leg is
quasi-smooth and quasi-finite on truncations. The joint map on
truncations is the closed immersion
\[
            U=H\times_P X\hookrightarrow H\times_S X
                         \hookrightarrow V\times_S X
\]
by separatedness of \(P/S\). This gives a degree-\(r\) kernel.
Extra split zeros give any degree \(j\geq r\).

Take \(j\) at least the largest of the finitely many \(r\)'s, and
let \(\alpha\) satisfy \eqref{eq:emptyfiber} in degree \(j\).
Its finite restriction comes from some \(E\in P_\infty(X)\).
Over \(V^\circ\) the constructed kernel is finite. Before the extra
split zeros its value there is
\[
    i_*\!\left(E|_U\otimes^{\mathrm{L}}
                       \bigoplus_{b\geq0}(\textstyle\bigwedge^b L)[b]\right).
\]
This uses the Koszul complex of the zero section, with zero
differential. Each further split zero sends a value \(M\) to
\(M\oplus M[1]\). Consequently the support on \(V^\circ\) is
exactly \(i(\operatorname{Supp}E\cap U)\). Outside \(V^\circ\) the
kernel has empty fibers, so \eqref{eq:emptyfiber} makes this same
set the support on \(V\). It is closed there because the value of
\(\alpha\) is perfect. In particular \(\operatorname{Supp}E\cap U\)
is closed in \(H\). Running over the cover shows that
\(\operatorname{Supp}E\) is closed in \(P\) and hence proper over
\(S\).
\end{proof}

\begin{proof}[Proof of Theorem~\ref{thm:framed}]
The subspaces satisfying \eqref{eq:emptyfiber} form a tower.
Indeed if \(\alpha_{j+1}\) satisfies the condition, evaluate the
transition on the split zero. Its value on the resulting product
kernel is \(\alpha_j(t)\oplus\alpha_j(t)[1]\), and the product
preserves emptiness of the fiber. The limit of these subspaces is
the whole space \eqref{eq:framedoperations} by
Lemma~\ref{lem:framedempty}, since the inclusions are unions of
components. By Lemmas~\ref{lem:framedpaths} and~\ref{lem:framedimage}
restriction identifies a tail of this tower with the constant
space of properly supported complexes. Restoring the parameter \(B\)
gives \(\operatorname{Perf}^{\leq0}_c(X_B/B)^\simeq\).

Under the ambient identification of Theorem~\ref{thm:represent},
the map to ordinary cochains induced by
\(\Pi_S(X)\to\Pi_S^c(X)\) and the map of Proposition~\ref{prop:support}
have the same image on every Tate test, and each identifies its
source with that union of components. Form their pullback over
\([\Pi_S(X),\mathrm{EKGL}_S]\). By
Lemmas~\ref{lem:tatelevels} and~\ref{lem:catcoeff} both projections
are equivalences. This identifies the objects in \(\operatorname{CatSH}(S)\)
by the restriction maps themselves.
\end{proof}

\subsection{A smooth proper ambient scheme}

\begin{corollary}\label{cor:pair}
Suppose \(S\) is regular noetherian, \(P\to S\) smooth proper,
\(X\subset P\) dense open and \(Z=P\setminus X\) with its reduced
structure. Then \eqref{eq:comparison} induces an equivalence
\[
 \mathrm{EKGL}_{c,S}(X)\ \simeq\
 \operatorname{fib}\big(\mathrm{EKGL}_{c,S}(P)
                         \longrightarrow \mathrm{EKGL}_{c,S}(Z)\big).
\]
The boundary may be singular.
\end{corollary}
\begin{proof}
Consider a smooth parameter \(B\) and work over \(B\) as in
\eqref{eq:framedoperations}. A section on \(P\) is a connective
perfect complex \(E\) on \(P_B\). Restriction to \(Z\) evaluates
its kernel operation on labels through \(Z_B\). If the support
misses \(Z_B\), all these values vanish with contractible
trivializations. Conversely suppose the support meets \(Z_B\).
The projection of the intersection to \(B\) is closed by properness.
On an affine open \(V\subset B\) meeting this image take a closed
point \(b\) of the image in \(V\), and a closed point \(z\) of
the intersection in the fiber at \(b\).

The map \(\operatorname{Spec}\kappa(z)\to V\) is finite and
quasi-smooth. The point \(b\) is regularly immersed since \(V\)
is regular, and the finite extension \(\kappa(z)/\kappa(b)\) is
a complete intersection of virtual dimension zero, as one sees
by adjoining one generator at a time. Thus the relative cotangent
class over \(V\) has rank \(-\dim\mathcal{O}_{V,b}\). Since the
Grothendieck group of a field is \(\mathbb{Z}\) via rank, a framing
in degree \(\dim\mathcal{O}_{V,b}\) exists. With its label to \(Z_B\)
this point gives a finite kernel. Its value is the direct image
of the nonzero derived fiber of \(E\) at \(z\), which remains
nonzero. This proves that the fiber on sections is exactly the
space of complexes avoiding the boundary.

Such complexes are the extensions by zero of objects of
\(\operatorname{Perf}^{\leq0}_c(X_B/B)\). Proper support over \(B\) stays closed in
\(P_B\), so gluing with zero off the support is inverse to
restriction. Under Theorem~\ref{thm:framed} this extension is the
map induced by the open inclusion. Indeed the identity kernel of
\(P_B\) restricts to \(P_B\leftarrow X_B\to X_B\), on which the
operation of Lemma~\ref{lem:framedimage} is exactly this direct
image. This calculation holds at every Tate level, so the testing
lemmas give the asserted equivalence.
\end{proof}

The corollary concerns the internal Hom into \(\mathrm{EKGL}_S\).
It uses regularity to obtain framed tests at the points of the
boundary. Theorem~\ref{thm:framed} requires no such assumption.
Neither argument identifies the operations on a singular target
with perfect complexes on that target.

\section{Integral transforms}\label{sec:kernels}

For smooth schemes we use the identification of Theorem~\ref{thm:framed} throughout. For smooth separated \(S\)-schemes \(V,W\) of finite presentation, a kernel from \(V\) to \(W\) is a point of \(\mathrm{EKGL}_{c,S}(W)(V)\). Theorem~\ref{thm:represent} identifies it with a connective perfect complex \(K\) on \(V\times W\) having support proper over \(V\). This is a family on \(W\), with \(V\) now playing the role of parameter. Its transform on the parameter \(B\) is
\begin{equation}\label{eq:transform}
  \Phi_K(P)=\mathrm{R} p_{BW*}
     \big(\mathrm Lp_{BV}^*P\otimes^{\mathrm{L}}\mathrm Lp_{VW}^*K\big),
             \qquad P\in\operatorname{Perf}^{\leq0}_c(V_B/B),
\end{equation}
where the projections are from \(B\times V\times W\). We call \(K\) admissible if \eqref{eq:transform} is connective and perfect for every such \(B,P\). The quantifier over parameters is essential.

\begin{theorem}[Convolution of supported kernels]\label{thm:kernels}
An admissible kernel \(K\) defines an \(\mathrm{EKGL}_S\)-linear morphism \(\Phi_K:\mathrm{EKGL}_{c,S}(V)\to \mathrm{EKGL}_{c,S}(W)\) in \(\operatorname{CatSH}(S)\). Its value on the diagonal family \(\mathcal{O}_{\Delta_V}\in \mathrm{EKGL}_{c,S}(V)(V)\) is \(K\). The diagonal gives the identity, and composition with an admissible kernel \(H\) from \(W\) to \(U\) is represented by the admissible kernel
\begin{equation}\label{eq:convolution}
         H\circ K=\mathrm{R} p_{VU*}
               \big(\mathrm Lp_{VW}^*K\otimes^{\mathrm{L}}\mathrm Lp_{WU}^*H\big).
\end{equation}
These operations are associative with their natural coherences. Exterior products give balanced maps
\[
                  \mathrm{EKGL}_{c,S}(V)\otimes_{\mathrm{EKGL}_S} \mathrm{EKGL}_{c,S}(W)\longrightarrow \mathrm{EKGL}_{c,S}(V\times W)
\]
compatible with the transforms.
\end{theorem}

\begin{proof}
We verify in turn the finiteness, the action on parameters, the module structure and the composition law.

\emph{Finiteness.}
If \(A\subset B\times V\) supports \(P\) and \(J\subset V\times W\) supports \(K\), their product over \(V\) is proper over \(A\), hence over \(B\). Its map to \(B\times W\) is proper by separatedness. The image of this support is closed and proper over \(B\), and contains the support of the transform. On a Noetherian base the perfectness requirement follows automatically. Indeed, the projection is smooth and the integrand is perfect with proper support, so the proper-support perfect direct image theorem applies \cite[Section 36.27]{St}. A finite affine cover over each affine base chart bounds the cohomological dimension of the projection. We will prove perfectness separately for the affine transitions over arbitrary bases.

\emph{Parameters.}
To construct a morphism of categorical motivic spectra, put \eqref{eq:transform} at each right Tate level and compare with \eqref{eq:kernelaction}. For a degree-\(j\) span \(B_0\xleftarrow{a} Z\xrightarrow{b}B_1\) the comparison is
\[
       \Phi_K\,\mathrm{R} a_{V*}\mathrm{L} b_V^*
              \ \simeq\ \mathrm{R} a_{W*}\mathrm{L} b_W^*\,\Phi_K ,
\]
where subscripts denote products with the indicated scheme. Indeed pullback in the parameter commutes with the projection in \eqref{eq:transform} by derived base change. On affine target charts one can compute the projection by a finite alternating \v{C}ech complex for an affine cover of \(V\). All intersections are affine. Derived extension of scalars in the parameter commutes with the finite calculation and gives the desired identification termwise. For \(a_*\), use affine base change on the pullback of \(P\), move the fixed factor \(K\) through by the projection formula, and compose direct images. The same proof applies to derived parameters \(Z\). The identifications use the canonical mates of pullback in Cartesian squares. Pasting squares composes those mates, as one can also see by associating the iterated tensor products in the same finite calculation. This gives coherences for strings of spans, independent of affine refinements. In particular the operations respect both the framed action and the degree-one bonding maps. Lemmas~\ref{lem:tatelevels} and~\ref{lem:catcoeff} give the asserted morphism.

\emph{Products.}
On independent parameters \(B,B'\) the external tensor product is supported in a product proper over \(B\times B'\). It commutes separately with both transfer actions by the same base change and projection formulas. Thus it is a Day pairing. To make the stabilization explicit, form the symmetric sequences having the respective supported presheaves at every nonnegative index. The pairings add indices, and permutation of independent factors is the tensor symmetry. The sequence for the point is an algebra. The map from \(L_D\kappa\) in degree one sends a support \(p\) to \(\mathrm Rp_*\mathcal{O}_Z\). Restriction along the resulting free commutative algebra in symmetric sequences gives precisely the bonding maps \eqref{eq:kernelaction} on supported sections. The systems are already local by Theorem~\ref{thm:represent}. In the symmetric spectrum presentation of tensor inversion \cite[Appendix A]{CMS}, these pairings therefore define the module structures and the balanced exterior product. Equivalently one may form the balanced map by the bar construction, using the iterated tensor products for its simplices. Passing through \(\mathbb{F}\boxtimes-\) preserves these products of geometric objects and the bar colimit. The projection formula commutes with tensoring by an independent coefficient, giving \(\mathrm{EKGL}_S\)-linearity. For a common parameter, restrict afterwards along its diagonal.

\emph{Composition.}
The transform of the diagonal is computed by restricting the integrand along that diagonal. The two statements involving the identity follow immediately. For \eqref{eq:convolution}, the proposed kernel is \(\Phi_H(K)\) at parameter \(V\), hence connective and of proper support. Both iterated transforms are obtained by pulling the three complexes to \(B\times V\times W\times U\), tensoring there, and projecting to \(B\times U\), by base change and the projection formula. This proves admissibility and the composition formula. The identical description on longer products proves associativity and compatibility with exterior products.
\end{proof}

The evaluation on the diagonal recovers a kernel from its transform. We make no assertion that every morphism of \(\mathrm{EKGL}_S\)-modules is represented by such a kernel.

\subsection{Graphs and shifts}

\begin{corollary}\label{prop:transforms}
For smooth separated schemes of finite presentation over the base, the following maps are instances of Theorem~\ref{thm:kernels}.
\begin{enumerate}
\item For \(f:V\to W\), the graph with weight \(E\in\operatorname{Perf}^{\leq0}(V)\) acts by
\[
       P\longmapsto \mathrm{R}(1_B\times f)_*
                         (P\otimes^{\mathrm{L}}\operatorname{pr}_V^* E)
\]
whenever the displayed expression is connective and perfect for all parameters and inputs.
\item For proper \(f\), the transposed graph acts by derived pullback. For an open immersion the forward graph acts by extension by zero.
\item The diagonal with weight \(\mathcal{O}_V[c]\), \(c\geq0\), gives a fully faithful shift on section spaces. For perfect direct images a common bound \(c\) for positive cohomology of a direct image gives its shifted map on all cochains.
\end{enumerate}
\end{corollary}
\begin{proof}
Push the weight forward along the closed graph. Projection to the source is the identity there, and for the transposed graph it is the given proper map. The projection formula gives the stated operations. Extension by zero has the description in Proposition~\ref{prop:literalloc}. Shifting both arguments of a mapping space of complexes is fully faithful, and the image consists exactly of those of upper bound \(-c\). On an input whose unshifted image is connective, the shifted map factors through this subspace.
\end{proof}

For example, over a field the projection of a smooth projective curve of positive genus has a shifted trace with \(c=1\), whereas the structure sheaf has nonzero first cohomology. The shift corrects the upper cohomological bound. It is distinct from the Tate twist, which is already invertible on \(\mathrm{EKGL}_S\).

\begin{lemma}[Affine transitions]\label{lem:operations}
A smooth affine morphism \(g:V\to W\) between separated finite type \(S\)-schemes induces \(g_*:\mathrm{EKGL}_{c,S}^{\mathrm{pair}}(V)\to\mathrm{EKGL}_{c,S}^{\mathrm{pair}}(W)\) on the cochains of \eqref{eq:literal}. These maps compose, satisfy base change for proper inverse images in ordinary Cartesian squares and commute with extension from opens in the target.
\end{lemma}
\begin{proof}
On a parameter \(B\), the closed support maps affinely and properly to \(B\times W\) and therefore finitely. For properness use the graph into the product with \(B\times W\) over \(B\). The image support is proper over \(B\). Affine pushforward preserves connectivity.

Here is a direct argument for perfectness, including over non-Noetherian rings. Work on an affine chart of the target, write the smooth algebra as \(A=R[x_1,\ldots,x_m]/I\), and put \(H=R[x_1,\ldots,x_m]\). The closed immersion into affine space is regular since both schemes are smooth over \(R\) \cite[Tag 0H1G]{St}. Thus a perfect \(A\)-complex \(E\) is perfect over \(H\). On its reduced support, finite over \(R\), each \(x_i\) satisfies a monic polynomial \(f_i(x_i)\) over \(R\). Since \(E[1/f_i]=0\), a power of \(f_i\) annihilates the identity of \(E\) in the derived category of \(H\)-modules. This follows by localizing the endomorphism complex of a perfect object. Choose such powers \(g_i\). Tensoring with the Koszul complex of the \(g_i\) exhibits \(E\) as a retract of the result, by choosing nullhomotopies one factor at a time. The \(g_i\) are monic in separate variables, hence regular, and the quotient is finite free over \(R\). The result is perfect over that quotient and therefore over \(R\). This proves the assertion for the retract.

On every parameter the map is restriction of scalars along the indicated affine morphism. Flatness gives the derived Cartesian squares for arbitrary changes in the target. In the parameter, pulling a span back to \(V\) and to \(W\) uses derived products over the original test. Associativity of derived tensor and restriction of scalars gives the comparison with \eqref{eq:kernelaction}, including for higher degrees. As in the proof of Theorem~\ref{thm:kernels}, these compatible level maps define a morphism of spectra. The same calculation proves composition and proper base change. Extension from opens follows by the closedness of the support image and gluing with zero.
\end{proof}

For each smooth affine \(W/S\) we thus obtain a trace \(\epsilon_W:\mathrm{EKGL}_{c,S}(W)\to\mathrm{EKGL}_S\). The unit fiber represents \(W\) on smooth \(S\)-tests. In fact, for \(B=\operatorname{Spec}L\) over an affine base chart, an object of the fiber is an action of \(\mathcal{O}(W_B)\) on a complex identified with \(L\). The endomorphism algebra is the discrete algebra \(L\). Such actions are precisely sections of \(W_B\to B\), and the graph of each section gives the corresponding family. Descent gives the assertion for arbitrary \(B\). This calculation will recover the varieties used in the classical volume.

\subsection{Relative jets before passage to a field}\label{sec:relativejets}
For a smooth separated \(X/S\) of finite presentation and pure relative dimension \(d\), let \(J_n(X/S)\) represent
\[
 B\longmapsto\operatorname{Hom}_S
   \big(B\times_S\operatorname{Spec}_S(\mathcal{O}_S[t]/(t^{n+1})),X\big).
\]
The functor is represented by substituting polynomials of degree at most \(n\) into equations on affine charts. Charts glue since an open contains a jet if it contains the center. This construction commutes with arbitrary change of base. The ideal of the order \(n\) disk in the next disk is square-zero and is a free line on the center. Infinitesimal lifting gives the truncation \(\pi_{n+1,n}:J_{n+1}(X/S)\to J_n(X/S)\) as a torsor under the pullback of \(T_{X/S}\). In particular the truncation is smooth affine and is Zariski locally an affine space of dimension \(d\).

For a quasi-compact locally closed defining subscheme \(A_N\subset J_N(X/S)\), use its ordinary inverse images \(A_n\subset J_n(X/S)\), \(n\geq N\). Lemma~\ref{lem:operations} defines in \(\operatorname{CatSH}(S)\) both
\[
       \big(\mathrm{EKGL}_{c,S}^{\mathrm{pair}}(A_n),(\pi_{n+1,n})_*\big)_{n\geq N}
       \qquad\text{and}\qquad
       \lim_{n\geq N}\mathrm{EKGL}_{c,S}^{\mathrm{pair}}(A_n).
\]
For smooth \(A_N/S\) all terms have the framed description of Theorem~\ref{thm:framed}. The indices remain necessary even when the coefficient is periodic. For singular \(A_N\) these formulas retain the scheme structure of the defining condition. Chapter~\ref{part:fields} will require another extension on singular varieties for descent along reduced proper modifications.

\subsection{Recognizing closed conditions over the base}

There is a way to read a cylinder from its restriction map even when the defining locus has no smooth stratification over \(S\). It uses families of arcs on open subsets of the ambient jet schemes. Put \(J_\infty(X/S)=\lim_n J_n(X/S)\) and abbreviate the projections by \(\pi_n\). For a closed condition \(F=\pi_N^{-1}|F_N|\) use the ordinary inverse images of a closed subscheme \(F_N\subset J_N(X/S)\) at all higher levels. The vertical arrows in
\[
\begin{array}{ccc}
 \mathrm{EKGL}_{c,S}^{\mathrm{pair}}(J_{n+1}(X/S))&\longrightarrow&\mathrm{EKGL}_{c,S}^{\mathrm{pair}}(J_n(X/S))\\
 \downarrow &&\downarrow\\
 \mathrm{EKGL}_{c,S}^{\mathrm{pair}}(F_{n+1})&\longrightarrow&\mathrm{EKGL}_{c,S}^{\mathrm{pair}}(F_n)
\end{array}
\]
are derived restrictions. The squares commute by Lemma~\ref{lem:operations}. Write \(\rho_F\) for the resulting map on limits, using cofinality to identify the source with the full ambient limit.

\begin{theorem}[Recognition by families of graphs]\label{thm:familysupport}
In a fixed smooth separated ambient \(X/S\) as above, the map \(\rho_F\) determines the closed subset \(F\subset |J_\infty(X/S)|\). No defining level or smoothness of \(F_N\) is needed as input. The assertion concerns the underlying subset, with no claim about reconstructing a nilpotent structure.
\end{theorem}
\begin{proof}
For a smooth affine test \(B\) over \(S\) and a compatible sequence \(x_n:B\to J_n(X/S)\), the structure sheaves of the graphs define a section \(\delta_x\) of the ambient limit. A graph is a section of a smooth separated morphism, hence a regular closed immersion. Its support projects isomorphically to \(B\), and direct image along truncation takes it to the preceding graph. By Theorem~\ref{thm:represent},
\[
            \rho_F(\delta_x)=0
          \quad\Longleftrightarrow\quad
            x_N^{-1}|F_N|=\varnothing .
\]
In fact the support of the derived restriction is the intersection of the graph with \(B\times_S F_N\), as one sees on derived residue fibers. An empty intersection gives zero compatibly at every higher level. The zero sections have contractible automorphism spaces.

For any \(n\) and open \(U\subset J_n(X/S)\), consider all the preceding families with \(x_n\) factoring through \(U\). We claim that
\[
  \pi_n^{-1}|U|\cap F=\varnothing
     \quad\Longleftrightarrow\quad
  \rho_F(\delta_x)=0\ \text{for every such family}.
\]
One implication follows by mapping each point of \(B\) into the limit. For the other, choose a point of the intersection and project it to level \(m=\max(n,N)\). Take an affine open neighborhood \(B\subset J_m(X/S)\) of that projection inside the inverse image of \(U\), small enough to be a smooth finitely presented test over \(S\). This is possible since the ambient schemes are quasi-separated. The inclusion lifts successively to all higher levels because each pulled back vector bundle torsor on the affine \(B\) has a section. This gives a family with nonzero restriction at the chosen point. Finally the opens pulled back from finite levels form a basis of the inverse limit topology, since the transition maps are affine. The vanishing tests therefore recover the complement of \(F\).
\end{proof}

Thus marked restrictions to finitely many closed conditions determine every Boolean combination of their underlying subsets. The proof works with the original parameter category. Even if an individual point is inseparable over its base field, an affine chart of the ambient jet space through that point is an allowed parameter.

\begin{example}[An inseparable center]\label{ex:inseparablecenter}
Let \(S=\operatorname{Spec}\mathbb{F}_p[a]\), \(X=\mathbb{A}^1_S\) with coordinate \(x\), and impose at level zero the condition
\[
                 F_0=V(x^p-a)\subset X .
\]
The scheme \(F_0\) admits no \(S\)-map from a nonempty smooth \(S\)-test. Indeed the image of such a test is open in \(S\), so the generic fiber is nonempty. Over \(K=\mathbb{F}_p(a)\), a map would supply a function \(b\) with \(b^p=a\) on a nonempty smooth affine open of that fiber. Its coordinate algebra would contain the field \(K(a^{1/p})\). After tensoring with an algebraic closure of \(K\) the inclusion remains injective, contradicting geometric reducedness.

Now take \(B=X\) and the family of constant arcs with \(x(t)=x\). The graph at level zero on \(B\times_S X\) is the diagonal, with equation \(x'-x=0\) in the two coordinates. Its derived restriction to \(B\times_S F_0\) is represented by the two-term complex
\[
 \left[\mathcal{O}_{B\times_S F_0}\xrightarrow{\;x'-x\;}
                    \mathcal{O}_{B\times_S F_0}\right]
 \qquad\text{in degrees }-1,0.
\]
The cokernel is the structure sheaf of a copy of \(F_0\), finite over \(B\). Restricting the parameter to any affine open in \(B\) detects exactly whether that open intersects \(F_0\). Thus the universal graph sees a closed condition that could not be read from the functor of smooth points of \(F_0\) alone. Section~\ref{sec:obstructions} returns to the same equation in the question of simultaneous resolution.
\end{example}

\section[Affine cochains for modules perfect over the parameter]{Affine cochains for modules perfect over the parameter}
\label{sec:relmodules}

For an affine scheme over a field, a finite-dimensional module has finite
support. At a singular point it may have infinite projective dimension over
the coordinate ring. Such modules occur naturally when a family of linear
equations changes rank. We construct a coefficient which retains them, with
direct images for all affine maps and a derived restriction for equations.
The construction uses the smooth affine graph transforms of
Section~\ref{sec:kernels}.

\subsection{A limit over polynomial presentations}

Let \(S=\operatorname{Spec}R\) be Noetherian. For a commutative
\(R\)-algebra \(D\), let \(\mathcal{I}_R(D)\) be the category of maps
\(P\to D\) from polynomial \(R\)-algebras on finitely many variables.
Arrows are all polynomial substitutions over \(D\). We also use animated
commutative algebras, modelled by simplicial commutative algebras. For
animated \(D\), use the corresponding slice \(\infty\)-category of
polynomial algebras over \(D\), retaining the spaces of maps to \(D\).

\begin{definition}[Cochains perfect over the parameter]\label{def:relperfect}
For \(X=\operatorname{Spec}D\) put
\begin{equation}\label{eq:relperfect}
 \mathrm{EKGL}^{\mathrm{rel}}_{c,S}(X)=
 \lim_{(P\to D)\in\mathcal{I}_R(D)^{\mathrm{op}}}
         \mathrm{EKGL}_{c,S}(\operatorname{Spec}P)
 \quad\text{in }\operatorname{CatSH}(S).
\end{equation}
The arrows are graph direct images. An affine map \(f:X\to X'\)
induces \(f_*\) by restricting the diagram along the functor
\(\mathcal{I}_R(D')\to\mathcal{I}_R(D)\) given by composition with
\(D'\to D\). The structure map gives the trace to \(\mathrm{EKGL}_S\).
\end{definition}

For animated \(D\) the symbol \(\operatorname{Spec}D\) in
\eqref{eq:relperfect} simply records the algebra and its variance. Only
ordinary smooth schemes occur as arguments of the cochains on the right.

\begin{theorem}[Evaluation of relative cochains]\label{thm:relperfect}
Let \(B=\operatorname{Spec}L\) be a smooth affine \(S\)-test. Write
\(\operatorname{Act}_D(\operatorname{Perf}^{\leq0}(L))\) for the full
subcategory of derived \(D\otimes_R^{\mathrm{L}}L\)-modules whose
underlying \(L\)-complex is connective and perfect. For every \(q\in\mathbb{Z}\),
\begin{equation}\label{eq:relsections}
\begin{aligned}
 &\operatorname{Map}_{\operatorname{CatSH}(S)}
  \bigl(T^{-q}\otimes\Pi_S(B),\mathrm{EKGL}^{\mathrm{rel}}_{c,S}(X)\bigr)\\
 &\hspace{20mm}\simeq
 \operatorname{Act}_D\bigl(\operatorname{Perf}^{\leq0}(L)\bigr)^\simeq .
\end{aligned}
\end{equation}
Direct image restricts the action, and the trace forgets it. For a
smooth affine \(X/S\) of finite presentation the canonical comparison
\(\mathrm{EKGL}_{c,S}(X)\to\mathrm{EKGL}^{\mathrm{rel}}_{c,S}(X)\)
is an equivalence. For a classical \(X/S\) of finite type the fiber
of the trace over the trivialized unit on \(B\) is the discrete space
\(\operatorname{Hom}_S(B,X)\).
\end{theorem}

\begin{proof}
First take \(X/S\) smooth affine and put \(D_L=D\otimes_RL\).
By Theorem~\ref{thm:framed} and Lemma~\ref{lem:operations}, a
supported complex is perfect and connective over \(L\). Conversely
suppose its underlying \(L\)-complex \(M\) is connective and perfect.
Its bounded cohomology has finite direct sum \(H\) over \(L\).
The image of \(D_L\) in \(\operatorname{End}_L(H)\) is finite over
the Noetherian ring \(L\), so the support is finite over \(B\).
The diagonal of \(X_B/B\) is a regular immersion
\cite[Tag 0H1G]{St}. Thus \(D_L\) is perfect over
\(D_L\otimes_L D_L\). Tensoring a finite projective resolution of the
diagonal over the second copy of \(D_L\) with \(M\) expresses \(M\)
in the thick subcategory generated by \(D_L\otimes_L^{\mathrm{L}}M\)
as a module over the first copy. This proves perfectness over \(D_L\).
In particular graph pushforward between such affines is admissible
and restricts the action, by Theorem~\ref{thm:kernels}.

Now \(\mathcal{I}_R(D)\) has finite coproducts and hence is sifted.
The canonical presentation
\[
             \operatorname*{colim}_{P\to D}P\simeq D
\]
holds in animated \(R\)-algebras. Indeed their description as
product-preserving space-valued presheaves on finite polynomial
algebras gives this presentation by Yoneda, since sifted colimits
are computed pointwise. For ordinary \(D\) one can see the higher
homotopies directly. The category of pairs \((P\to D,z\in P)\)
over each \(d\in D\) has initial object \((R[x]\to D,x)\) sending
\(x\) to \(d\). The underlying colimit of spaces is therefore the
discrete set \(D\). Forgetting to associative derived algebras
preserves these sifted colimits, as is seen on underlying connective
modules.

Fix \(M\in\operatorname{Perf}^{\leq0}(L)\). The fiber over \(M\) of
each polynomial trace on sections is the space of unital associative
derived algebra maps
\[
 \operatorname{Map}_{\operatorname{Alg}_R}
           \bigl(P,\mathrm{R}\operatorname{End}_L(M)\bigr)
\]
classifying coherent actions \cite[Section 4.7]{HA}. Its limit is
the same mapping space with source \(D\). The indexing nerve is
contractible, so the limit of the bases of these traces is
\(\operatorname{Perf}^{\leq0}(L)^\simeq\). This proves
\eqref{eq:relsections}. The identifications commute with derived
pullback in the parameter and finite direct image on framed supports
by associativity of extension and restriction of scalars. In particular
they respect the bonding maps \eqref{eq:kernelaction}. In the smooth
case the cone of graph maps gives the asserted comparison, which is
an equivalence by Lemmas~\ref{lem:tatelevels} and~\ref{lem:catcoeff}
and descent from affine tests. Finally at \(M=L\) the endomorphism
algebra is discrete, so that an action is exactly an \(R\)-algebra
map \(D\to L\).
\end{proof}

\begin{remark}\label{rem:relpair}
Over \(S=\operatorname{Spec}k\), the residue module at the origin
of \(\operatorname{Spec}k[x]/(x^2)\) occurs in
\eqref{eq:relsections}. Its infinite resolution with differentials
multiplication by \(x\) excludes it from the pair cochains. Conversely,
take \(R=k[a,b]/(ab)\), \(D=R/(a)\) and \(B=S\). The structure
sheaf of \(\operatorname{Spec}D\) is a supported perfect complex
there, but its resolution over \(R\) alternates multiplication by
\(a\) and \(b\) and has infinite projective dimension at the origin.
Thus over a singular parameter either perfectness condition can fail
while the other holds. For a smooth affine \(X/S\) the two agree
by Theorems~\ref{thm:framed} and~\ref{thm:relperfect}.
\end{remark}

\subsection{Equations and the excess complex}

For a tuple \(F=(F_1,\ldots,F_m)\) in a classical finite type
\(R\)-algebra \(D\), form its derived zero locus
\[
 Z^{\mathrm{der}}_X(F)=
 \operatorname{Spec}\bigl(D\otimes^{\mathrm{L}}_{R[y_1,\ldots,y_m]}R\bigr),
 \qquad y_i\longmapsto F_i,\quad y_i\longmapsto0 .
\]
Write \(V_X(F)\) for the underlying closed subset. On
\(\mathrm{EKGL}^{\mathrm{rel}}_{c,S}(X)\) we use the notation
\(\mathrm{EKGL}^{\mathrm{rel}}_{c,S}(X\setminus V_X(F))\) for the
subobject of modules supported away from \(V_X(F)\).

\begin{proposition}[Restriction to equations]\label{prop:relrestriction}
There is a natural fiber sequence in \(\operatorname{CatSH}(S)\)
\begin{equation}\label{eq:relrestriction}
\begin{aligned}
 \mathrm{EKGL}^{\mathrm{rel}}_{c,S}(X\setminus V_X(F))
 &\longrightarrow \mathrm{EKGL}^{\mathrm{rel}}_{c,S}(X)\\
 &\xrightarrow{\ \mathrm{L} i_F^*\ }
 \mathrm{EKGL}^{\mathrm{rel}}_{c,S}(Z^{\mathrm{der}}_X(F)).
\end{aligned}
\end{equation}
The first term depends, as a subobject, only on \(V_X(F)\). Under the
unit fiber of the trace it represents the open complement on smooth
tests. For \(f:X\to X'\) and equations \(F'\) on \(X'\), assume
\(f^*F'=(F,0,\ldots,0)\) with \(b\) extra zeroes, up to permutation.
The map of middle terms is \(f_*\). On the last terms first extend
freely by the derived algebra
\[
                   R\otimes^{\mathrm{L}}_{R[z_1,\ldots,z_b]}R
\]
with both maps sending all \(z_i\) to zero, then take direct image
along the induced map of derived zero loci. The underlying extra
factor is the zero-differential Koszul complex
\[
             \bigoplus_{j=0}^b\bigwedge^j R^b[j].
\]
These comparisons compose for strings of such maps.
\end{proposition}

\begin{proof}
Set \(A=R[y_1,\ldots,y_m]\). On \eqref{eq:relsections} use
\(M\mapsto R\otimes_A^{\mathrm{L}}M\) with its induced action.
The finite Koszul resolution ensures relative perfectness and
connectivity. For a derived parameter in a framed span we take all
scalar extensions in the derived sense. The finite Koszul operation
commutes with extension of the parameter and with restriction of scalars
along its finite leg. These comparisons are the associativity maps
for the same tensor products, so they commute with composition and
the degree-one bonding maps. As in Theorem~\ref{thm:kernels} this
gives an operation on right Tate systems and hence a morphism of
categorical spectra.

Equivalently, resolve \(D\) under \(A\) by polynomial extensions
\(P=A[x_1,\ldots,x_l]\). On each term take the transposed graph
of the coordinate plane \(y=0\). For \(P\to Q\) over \(A\),
\[
 Q\otimes_P^{\mathrm{L}}(P\otimes_A^{\mathrm{L}}R)
                    \simeq Q\otimes_A^{\mathrm{L}}R .
\]
Both planes are ordinary because \(P,Q\) are flat over \(A\).
This gives compatibility with the direct images. The limit of this
diagram has the asserted source and target by the proof of
Theorem~\ref{thm:relperfect}, since derived base change preserves the
sifted presentation.

The cohomology of \(M\) is bounded and finite over \(D\otimes_R L\).
At a point of \(V_{X_B}(F)\) the Koszul complex tensored with its
residue field is the exterior complex with zero differential.
Off that locus it is zero. Derived Nakayama now identifies the fiber
over zero with precisely the claimed union of components. The space of
trivializations of zero is contractible. As in
Proposition~\ref{prop:support}, the pullback of two subobjects with the
same support condition maps equivalently to both, giving coherent
independence of the tuple. For a graph the condition says exactly
that its image lies in the open complement.

Finally tensoring \(f_*M\) with the Koszul complex for \(F'\)
amounts to tensoring \(M\) first with the Koszul complex for \(F\)
and then with the complex for \(b\) zeroes. Keeping the algebra
actions gives the asserted free extension followed by restriction of
scalars. On ordered blocks of equations all comparisons are induced
by the tensor product of the one-equation resolutions. Associativity
and the symmetry with its Koszul signs give the coherences for
composition and permutation.
\end{proof}

\subsection{Recovering the presentation from graph kernels}

Let \(W\) be an affine space over \(S\) and
\(F:W\to\mathbb{A}^m_S\) a polynomial map. A graph kernel with
trivialized unit trace from \(W\) to an affine space \(W'\) is a
point of the fiber over \(\mathcal{O}_W\) of
\[
 \Gamma(W,\mathrm{EKGL}_{c,S}(W'))\longrightarrow
 \Gamma(W,\mathrm{EKGL}_S).
\]
By Theorem~\ref{thm:relperfect} this space is discrete and consists
of morphisms \(W\to W'\). Composition is convolution. Retain the
graphs of addition and multiplication on \(\mathbb{A}^1_S\), so that
scalar graph kernels can be added and multiplied.

\begin{lemma}\label{lem:radicalgraph}
The diagram in \eqref{eq:relperfect} for the reduced zero locus
of \(F\) is recovered from the graph kernels as follows. Its objects
are tuples \(u:W\to\mathbb{A}^l_S\) of arbitrary finite length.
An arrow from \(u\) to \(v\) is a polynomial map \(h\) of their
target affine spaces satisfying, for each coordinate \(i\),
\[
       (h(u)_i-v_i)^a=\sum_{j=1}^m b_j F_j
\]
for some \(a>0\) and some scalar graph kernels \(b_j\) on \(W\).
Only the existence of these witnesses is required. The arrow acts by
the graph direct image of \(h\).
\end{lemma}
\begin{proof}
Write \(D=\mathcal{O}(W)/\sqrt{(F_1,\ldots,F_m)}\).
The displayed test is equality in \(D\). Thus taking the tuple
modulo the radical defines a fully faithful functor to
\(\mathcal{I}_R(D)^{\mathrm{op}}\). It is essentially surjective
because every finite tuple in \(D\) lifts to \(\mathcal{O}(W)\).
Substitution along an ambient map taking one reduced zero locus into
another is compatible with this equivalence and induces precisely the
direct image of Definition~\ref{def:relperfect}.
\end{proof}

\section{Affine quotients, Frobenius and finite stabilizers}
\label{sec:affine-descent}

Three operations on affine charts will recur. A space of lifts with a
section can be divided by the relation of having the same image. A
purely inseparable change of chart can be removed by retaining all
Frobenius twists. A finite stabilizer acts on the coefficient by
descent. These operations have different variances. In particular,
the first uses a colimit and the last a limit.

\subsection{The relation on a family of lifts}

\begin{proposition}\label{prop:affine-quotient}
Let \(v:V\to U\) be a map of affine \(S\)-schemes admitting a section.
Write \(V^{[n]}=V^{\times_U(n+1)}\). Graph direct images induce an
equivalence
\[
 \operatorname*{colim}_{[n]\in\Delta^{\mathrm{op}}}
 \mathrm{EKGL}^{\mathrm{rel}}_{c,S}(V^{[n]})
   \ \xrightarrow{\ \simeq\ }\ \mathrm{EKGL}^{\mathrm{rel}}_{c,S}(U).
\]
The equivalence is compatible with the traces. It applies to a torsor
under a vector bundle on an affine scheme. In that case we mark the
equivalence with the rank of the bundle. Under composition of such
quotients the marks add.
\end{proposition}

\begin{proof}
Insert the section evaluated at the common image as the first
coordinate. This gives the extra degeneracy of a split augmented
simplicial scheme. Applying the functor of Definition~\ref{def:relperfect}
preserves the splitting. The equivalence itself is the augmentation,
so it commutes with the traces and is independent of the section.
A torsor under a vector bundle is split on an affine base by vanishing
of positive quasi-coherent cohomology.

For \(V\to U\to W\) take the bisimplicial scheme
\[
 (V^{\times_U(i+1)})^{\times_W(j+1)}
  \simeq
 (V^{\times_W(j+1)})^{\times_{U^{\times_W(j+1)}}(i+1)}.
\]
The two augmentations compute the successive quotient and the
quotient to \(W\), since the maps to \(W\) on the left admit diagonal
sections. Both composites are the same augmentation to the constant
diagram on \(W\). Iterated fiber products give the same verification
for longer strings, with all comparisons induced by projections.
The dimensions of the fibers add by the local product description.
\end{proof}

The direct image at degree zero still remembers how a complex on the
space of lifts becomes a complex on the base. For example, on
\(U\times\mathbb A^e\to U\) it forgets \(e\) commuting endomorphisms
in \eqref{eq:relsections}. The assertion concerns the realization of
the whole relation.

\subsection{A telescope for purely inseparable maps}

Let \(k\) be perfect of characteristic \(p>0\). For an affine
\(k\)-variety \(V\) define
\[
 \mathrm{EKGL}^{\mathrm{perf}}_{c,k}(V)
  =\operatorname*{colim}_{r\geq0}
     \mathrm{EKGL}^{\mathrm{rel}}_{c,k}(V^{(p^r)}),
\]
with direct image along the relative Frobenius as transition.
The trace is induced by the traces on the individual twists.
The superscript here refers to perfection of the chart. We keep
the initial marked object as well.

\begin{proposition}\label{prop:frob-coeff}
A finite radicial surjection \(v:V\to U\) of affine varieties
induces an equivalence on these telescopes. In particular, a map
represented by a morphism to a Frobenius twist can be evaluated
independently of further common twists.
\end{proposition}

\begin{proof}
There is an \(r\) and a factor \(w:U\to V^{(p^r)}\) such that
\(wv=F_V^r\) and \(v^{(p^r)}w=F_U^r\). Here is an algebraic
verification for reduced finite type \(k\)-algebras \(A\subset B\)
corresponding to \(v\). On the product of the fraction fields of the
irreducible components the extensions are finite purely inseparable.
For a common power \(p^l\), the intermediate finite ring
\(D=A[B^{p^l}]\) thus lies in the total ring of fractions of \(A\).
The conductor \(I\) of \(A\subset D\) contains a non-zero-divisor
by clearing finitely many denominators. The reduced quotient map
for \(A/I\to D/I\) is again a finite universal homeomorphism of
smaller dimension. Induction and a further common power killing the
nilradical give \(D^{p^s}\subseteq A+I=A\). The case of dimension
zero is the field calculation. This proves the factorization, with
the scalar twists supplied by relative Frobenius. Nilpotent
thickenings of finite type can likewise be removed by a common
power. Applying direct images to the factorization, both composites
become shifts along the telescope. Such shifts give the identity
after passage to the colimit. Naturality of relative Frobenius gives
the last assertion.
\end{proof}

There is also a version that retains the inverse system, including
its transition maps. Put
\[
 \left\{
  \mathrm{EKGL}^{\mathrm{rel}}_{c,k}
       \bigl(V^{(p^{-a})}\bigr)
 \right\}_{a\geq 0}
 \quad\text{in }\operatorname{Pro}(\operatorname{CatSH}(k)).
\]
Here a negative index uses inverse Frobenius on \(k\). Direct image
along relative Frobenius gives the arrow from \(a+1\) to \(a\).
For the map \(v\) above, the twist of \(w\) by \(p^{-a-r}\)
induces an arrow from the \(U\)-term at \(a+r\) to the \(V\)-term
at \(a\). Naturality makes these a morphism from a cofinal subsystem.
Both composites are the transition over \(r\) steps, which represents
the identity in the pro-category. The isomorphism respects traces
by composition of direct images. This construction needs no
identification of an inverse limit with the forward telescope.

For a finite presentation on perfect residue algebras, use the affine
model before perfection. A morphism between perfections of finitely
presented affine schemes is given on finitely many generators by
elements at a common finite stage, and the finitely many equations
hold after increasing that stage. Two representatives of the same
morphism agree after a further stage. Applying the proposition, also
to the twists identifying the source stages, therefore gives
compatible maps. This explains the use of ordinary polynomial
equations even when a change of chart involves extraction of roots.

\subsection{Descent with finite inertia}

Let \(V=\operatorname{Spec}A\) over a field \(k\). If \(A\to A'\)
is finite \'etale, extension of scalars defines an inverse image on
\(\mathrm{EKGL}^{\mathrm{rel}}_{c,k}\). Indeed \(A'\) is a summand
of a finite free \(A\)-module, so extension preserves connectivity
and perfectness over the parameter. The inverse images commute
with framed operations at every level by tensor associativity and
finite flat base change, as in Proposition~\ref{prop:relrestriction}.

\begin{theorem}[Finite atlases and neutralization]\label{thm:gerbe-descent}
For a surjective finite \'etale \(V'\to V\), inverse images give
\[
 \mathrm{EKGL}^{\mathrm{rel}}_{c,k}(V)
  \simeq \operatorname{Tot}_{[n]\in\Delta}
     \mathrm{EKGL}^{\mathrm{rel}}_{c,k}((V')^{\times_V(n+1)}).
\]
Consequently a separated Deligne--Mumford stack \(\mathcal X\)
admitting a finite \'etale surjective affine atlas \(P\) has an
atlas-independent coefficient
\[
 \mathrm{EKGL}^{\mathrm{et}}_{c,k}(\mathcal X)
   = \operatorname{Tot}_{[n]\in\Delta}
       \mathrm{EKGL}^{\mathrm{rel}}_{c,k}(P^{\times_{\mathcal X}(n+1)}).
\]
For a finite constant group \(G\) this gives
\(\mathrm{EKGL}^{\mathrm{et}}_{c,k}([V/G])
 \simeq\mathrm{EKGL}^{\mathrm{rel}}_{c,k}(V)^{hG}\).
If \(\mathcal G\to V\) is a gerbe with finite \'etale inertia,
neutralized by a finite \'etale cover, there is also an equivalence
\[
 \mathrm{EKGL}^{\mathrm{rel}}_{c,k}(V)
  \simeq \operatorname{Tot}_{[n]\in\Delta}
    \mathrm{EKGL}^{\mathrm{et}}_{c,k}
                       (\mathcal G^{\times_V(n+1)}).
\]
\end{theorem}

\begin{proof}
On a smooth affine parameter with ring \(R\), faithfully flat descent
for modules identifies the totalization with descent data for
complexes on \(R\otimes_k A\). Here one can use bounded-above
complexes, by termwise descent on truncations followed by the
Postnikov limit. The condition of being connective and perfect over
\(R\) is preserved by extension. It is detected after extension
because \(A\to A'\) splits as an \(A\)-module map. Indeed the
unit is unimodular in every local free presentation and its
cokernel is projective. Thus the original complex is a retract of
the extended complex over \(R\). Passing to cores preserves limits,
and Theorem~\ref{thm:relperfect} and Lemma~\ref{lem:catcoeff}
verify the equivalence of coefficients.

For two atlases, all repeated products are affine since they are
finite over an affine. Take the two nerves together and use the
first assertion in each direction. Multiple atlases give the same
comparison by the projections of their joint nerve. The quotient
atlas gives the action groupoid, proving the homotopy fixed point
formula. For the gerbe, over the neutralizing cover it is a
classifying stack of a finite \'etale group. The trivial torsor
splits the augmented nerve of the gerbe over that cover. Its
projections, diagonals and splitting maps can all be evaluated by
inverse image on the finite \'etale atlases. Explicitly, in a
neutralization the coefficient consists of complexes with actions,
and these maps restrict the actions along the corresponding group
homomorphisms. For changes of trivialization the identifications
are the descent isomorphisms of the torsors. The extra codegeneracy
computes the totalization on every overlap. Interchanging this
limit with descent for the neutralizing cover proves the last formula.
\end{proof}

The coefficient of a quotient stack and the result of taking the
whole gerbe nerve have different meanings. The first retains all
coherent stabilizer actions. For instance in characteristic \(p\)
the usual periodic resolution of the trivial module for a cyclic
group of order \(p\) has successive maps \(g-1\) and
\(1+g+\cdots+g^{p-1}\). Both become zero on the trivial module.
Derived invariants would thus take a one-dimensional representation
outside perfect complexes. The second totalization above avoids
using such invariants as a direct image on individual complexes.

\section[Group completion of geometric direct images]{Group completion of geometric direct images}
\label{sec:completion}

When families of complexes are identified along a boundary, group
completion can retain classes supported at a singular point. We give
a comparison covering singular parameter schemes as well as smooth ones.

Let \(S\) be a finite-dimensional Noetherian scheme. Write \(g_S\) for
additive group completion and use the adjunction
\[
 \Theta_S:\operatorname{CatSH}(S)^{\mathrm{gp}}
  \ \rightleftarrows\ \mathrm{MS}(S):U_S
\]
of \cite[\S\S7--10]{GMS}. Here \(\mathrm{MS}(S)\) is stable with
respect to the pointed projective line, without affine-line localization.
The symmetric monoidal left adjoint commutes with base change and
localizes at the framed origin from the reduced graph projective line
\(P_{\mathrm{cat},S}\) to the categorical Tate object \(\tau\).
The right adjoint is fully faithful.

The classical category \(\mathrm{SH}(S)\) is the full subcategory
of \(\mathbb{A}^1\)-invariant objects in \(\operatorname{CatSH}(S)\)
\cite[\S10, Corollary on affine-line-invariant categorical objects]{GMS}.
The fully faithful right adjoints give the inclusions
\[
 \mathrm{SH}(S)\ \hookrightarrow\ \mathrm{MS}(S)
 \ \xrightarrow{\ U_S\ }\ \operatorname{CatSH}(S)^{\mathrm{gp}}
 \ \hookrightarrow\ \operatorname{CatSH}(S).
\]
Thus a grouplike object can still detect failure of affine-line
invariance. This distinction is essential for the angular comparison
in Theorem~\ref{thm:log-full-contribution}.

\begin{lemma}[Colimits of realized objects]\label{lem:realized-colimits}
For finite-dimensional Noetherian \(S\), the right adjoint \(U_S\)
preserves small colimits.
\end{lemma}
\begin{proof}
Use the spectral version of Lemma~\ref{lem:tatelevels} in the
presentation of \cite[\S\S7--9]{GMS}. Before imposing locality
and the spectrum condition we have prespectra in additive spectral
presheaves on framed tests. Colimits are computed at each level
and test, since tensoring by the suspension coordinate preserves
colimits and finite sums are finite products in spectra.
The fully faithful presentation of the local spectra sends \(U_SM\)
at level \(n\) and smooth affine test \(B\) to
\[
 \operatorname{map}_{\mathrm{MS}(S)}
  \bigl(P_S^{-n}\otimes\Sigma^\infty_+ B,M\bigr),
 \qquad P_S=\Sigma^\infty(\mathbb P^1_S,\infty).
\]
Indeed this is adjunction on the free spectrum at level \(n\),
since \(\Theta_S\) realizes smooth generators and the Tate coordinate
as indicated. Smooth graph motives and their Tate desuspensions
are compact by the compact generation argument of \cite[\S9]{GMS}
using Nisnevich and elementary blowup squares. Mapping spectra from
them preserve filtered colimits and finite colimits by stability,
hence coproducts and all small colimits. The map of prespectra from
the pointwise colimit to the presentation of \(U_S\) of the colimit
is therefore an equivalence at every test and level. In particular
the pointwise colimit is already local, as required.
\end{proof}

For a quasi-compact quasi-separated scheme \(V\) write
\(\mathrm{KGL}^{\mathrm{nc}}_V\) for the object of \(\mathrm{MS}(V)\)
representing nonconnective algebraic \(K\)-theory. More generally, for
a quasi-compact quasi-separated derived scheme \(V/S\), let
\(\mathrm{K}^{\mathrm{nc}}_{V/S}\) denote the graph spectrum over
\(S\) with periodic levels
\[
 B\longmapsto K^{\mathrm{nc}}(V\times_S^{\mathrm{L}}B).
\]
Indeed this presheaf satisfies Nisnevich descent and elementary blowup
excision, since the coordinate blowups base change to coordinate
blowups over \(V\). The projective bundle formula gives the bonding
equivalence with class \([\mathcal{O}]-[\mathcal{O}(-1)]\)
\cite{Kh}, \cite[Example~6.4]{AHI}.
For a classical morphism \(p:V\to S\) this spectrum is
\(p_*\mathrm{KGL}^{\mathrm{nc}}_V\) by evaluation on smooth tests.

\begin{theorem}[Geometric direct images]\label{thm:geometric-completion}
Let \(p:V\to S\) be of finite type. In
\(\operatorname{CatSH}(S)^{\mathrm{gp}}\) there are natural equivalences
\begin{equation}\label{eq:geometric-completion}
 g_S(p_*\mathrm{EKGL}_V)
 \ \xrightarrow{\ \simeq\ }\ p_*g_V(\mathrm{EKGL}_V)
 \ \simeq\ U_Sp_*\mathrm{KGL}^{\mathrm{nc}}_V .
\end{equation}
The first arrow is induced by the unit of group completion. No regularity
of \(V\) is needed. The comparison respects pullback of the labels and
proper perfect pushforwards commuting with derived change of parameter,
with a shift when required to preserve connectivity.
\end{theorem}

\subsection[From connective complexes to connective K-theory]{From connective complexes to connective \(K\)-theory}

Let \(q_{0,S}\) be the canonical functor from additive \emph{spectral}
presheaves on framed tests to \(\operatorname{CatSH}(S)^{\mathrm{gp}}\).
On a presheaf of commutative monoids in spaces let \(q_S\) denote the
composite of objectwise additive group completion, passage to connective
spectra and \(q_{0,S}\). Use \(\tau\) also for the image of the Tate
object under group completion. The additive spectral presheaf associated
to \(\kappa\) will be denoted by \(\kappa_{\mathrm{sp}}\).

For a spectral presheaf \(M\) with a degree-one operation
\(\kappa_{\mathrm{sp}}\otimes M\to M\), put
\[
 \operatorname{Per}_{\tau,S}(M)=
 \operatorname*{colim}_{n\geq0}
 \tau^{-n}\otimes q_{0,S}(M)
\]
with transitions adjoint to this operation. Let
\(\underline K^{\mathrm{nc}}_{V/S}\) be the framed presheaf with
values \(K^{\mathrm{nc}}(V\times_S^{\mathrm{L}}B)\), and let
\(\underline K^{\mathrm{cn}}_{V/S}\) be its objectwise connective cover.
Kernels operate by derived pullback of the label followed by finite
perfect pushforward after derived base change to \(V\). They compose
by derived base change. On independent labels the degree-one operation
is exterior multiplication by the class of \(\mathrm Rp_*\mathcal{O}_Z\)
for the marked support \(p:Z\to B\).

\begin{lemma}\label{lem:connective-geometric}
For classical \(p:V\to S\) as in Theorem~\ref{thm:geometric-completion},
\[
 g_S(p_*\mathrm{EKGL}_V)
 \simeq
 \operatorname{Per}_{\tau,S}(\underline K^{\mathrm{cn}}_{V/S}).
\]
\end{lemma}
\begin{proof}
Put \(P_{\infty,V}(B)=\operatorname{Perf}^{\leq0}(V\times_SB)^\simeq\),
extending the notation of Lemma~\ref{lem:uniform}. By
\eqref{eq:ambient} these are the geometric right levels, with the
kernel actions \eqref{eq:kernelaction}. A right Tate system is
reconstructed as the colimit of its desuspended free levels. Indeed,
mapping this colimit into another right system gives the limit of
the spaces of level maps, with transition given by applying the Tate
loop functor and using the structure equivalences. This is the mapping
space in the limit of categories of Lemma~\ref{lem:tatelevels}.
By Lemma~\ref{lem:catcoeff} and group completion, the resulting
presentation has stages \(\tau^{-n}\otimes q_S(P_{\infty,V})\).

We verify that the canonical class map induces an equivalence
\[
 q_S(P_{\infty,V})
 \longrightarrow q_{0,S}(\underline K^{\mathrm{cn}}_{V/S}).
\]
Use the Waldhausen category of connective perfect complexes on
\(V\times_SB\) with cofibrations the maps with connective cofiber.
The splitting argument of \cite[\S3, splitting the last extension]{CMS}
works with this parameter. If the connecting map of the last extension
of a flag is \(\delta:D\to A[1]\), replace it by \(v\delta\), an
operation denoted by \(T_v\). On an external projective line the map
extends by replacing \(D\) by \(D\otimes\mathcal{O}(-1)\) and multiplying
by the second homogeneous coordinate. These operations commute with
finite syntomic transfers in \(B\).

On the chart \(y=xv\) of the blowup of the plane at the origin, the
difference \(T_v-T_{v-x}\) after applying \(q_S\) descends to the plane.
Indeed the two projective directions \([a:b]\) and \([a:b-xa]\) agree
on the exceptional divisor. Pull back along
\((x,v)=(t^2,0),(t^2,t)\) on \(t^3=0\) and transfer by the framed cubic.
The maps to the plane coincide. The second difference vanishes since
\(1-t\) is a unit. In the first difference multiplication by \(-t^2\)
on the cubic has a single unit entry in the basis \(1,t,t^2\).
Thus \(3T_0=T_1+2T_0\). Cancellation identifies the split and
original operations.

Induction on flag length shows that split flags give a degreewise
equivalence after \(q_S\) from the direct-sum bar construction to the
cores of the Waldhausen \(S_\bullet\)-construction. Realization
identifies the suspension of the class map with an equivalence. Here
the Waldhausen realization is connected and gives the first delooping
of connective \(K\)-theory \cite[\S\S7,10]{Barwick}.
Finally every perfect complex becomes connective after a sufficiently
large shift. The full category is the filtered union of these shifts
of the connective category. The transition, expressed on the connective
category, is \([1]\), which induces \(-1\) by additivity for
\(A\to0\to A[1]\). The \(S_\bullet\)-construction and connective
\(K\)-theory commute with this filtered union. This proves the assertion
about the class map. The class map itself is natural for the exact
kernel functors, so the equivalences respect the bonding maps.
\end{proof}

\subsection{The negative groups in the periodic presentation}

\begin{lemma}\label{lem:negative-geometric}
For the preceding framed presheaves, including a derived parameter \(V\),
the comparison
\[
 \operatorname{Per}_{\tau,S}(\underline K^{\mathrm{cn}}_{V/S})
 \longrightarrow
 \operatorname{Per}_{\tau,S}(\underline K^{\mathrm{nc}}_{V/S})
\]
is an equivalence.
\end{lemma}
\begin{proof}
Work before motivic localization. The cofiber of the connective-cover
map is \(N=\tau_{<0}\underline K^{\mathrm{nc}}_{V/S}\), an objectwise
negative module over the connective Day algebra
\(R=\underline K^{\mathrm{cn}}_{S/S}\). Here the subscripts on
\(\tau_{\geq j},\tau_{<j}\) denote spectral truncation.
The tensor product on additive spectral presheaves adds lower
connectivity bounds. Indeed the connective part is generated under
colimits and extensions by additive spectral representables, which
are connective and closed under Day product. This follows also by
resolving a connective presheaf by the free presheaves on its values
at tests, whose realizations are computed objectwise.
Thus the covers \(N_m=\tau_{\geq-m}N\) inherit \(R\)-module structures
by factoring the action through the connective cover.

The scalar of the transition
\(\kappa_{\mathrm{sp}}\to R\) has zero rank. This can be tested over
algebraically closed residue fields. At each support point a finite
quasi-smooth scheme of virtual dimension \(-1\) is a derived zero of
\(n+1\) functions in a smooth \(n\)-dimensional ambient space. In its
regular local ring choose \(n\) successive linear combinations avoiding
the minimal primes of positive dimension of the preceding quotients.
This is possible over the infinite residue field since the full ideal
is primary to the maximal ideal. Complete the independent rows to an
invertible matrix. The first \(n\) functions form a system of parameters,
hence a regular sequence. The last Koszul factor is a map from the
resulting finite length module to itself, with Euler characteristic zero.

The rank map takes values in the discrete presheaf of locally constant
integers with transfers weighted by finite locally free ranks. Its
composite with the scalar is therefore canonically zero. Write \(R_0\)
for the fiber of rank. The arrow \(\tau_{\geq1}R\to R_0\) is a
Nisnevich equivalence since \(K_0\) of a local ring is classified by rank.
The \(n\)-fold transition on \(N_m\) factors through the action
\[
 R_0^{\otimes n}\otimes N_m\longrightarrow N_m .
\]
Its restriction to \((\tau_{\geq1}R)^{\otimes n}\otimes N_m\) is null
for \(n\geq m\), by connectivity of the source and negativity of the
target in the presheaf \(t\)-structure. The restriction is along
an equivalence after monoidal Nisnevich localization. Thus the displayed
action vanishes after \(q_{0,S}\) for \(n\geq m\). A cofinal subsequence
with steps at least \(m+1\) gives a telescope of zero maps in a stable
category, hence zero. Passing to the filtered colimit over \(m\) proves
\(\operatorname{Per}_{\tau,S}(N)=0\), as required.
\end{proof}

\subsection{Recovering the framed right levels}

\begin{lemma}\label{lem:geometric-rightlevels}
There is a natural equivalence
\[
 \operatorname{Per}_{\tau,S}(\underline K^{\mathrm{nc}}_{V/S})
 \simeq U_S\mathrm{K}^{\mathrm{nc}}_{V/S}.
\]
\end{lemma}
\begin{proof}
Let \(P_S\) denote the pointed projective line in \(\mathrm{MS}(S)\).
For an additive spectral presheaf \(M\) on framed tests let \(G_S M\)
be its restriction to graphs followed by motivic localization and
projective-line stabilization. Write \(\widetilde D_j\) for the
colimit-preserving extension of \(h(B')\mapsto K_j(-,B')\) to
additive spectra, using the associated connective spectrum of the
group completion on the right. The graph telescope of \cite[\S10]{GMS}
gives
\begin{equation}\label{eq:completion-graph-telescope}
 \operatorname*{colim}_{j\geq0}
 P_S^{-j}\otimes G_S\widetilde D_j M
 \xrightarrow{\ \simeq\ }\Theta_S q_{0,S} M .
\end{equation}
The comparison at \(j=0\) is the graph counit. The assertion on all
\(M\) follows from the assertion on representables by exactness and
preservation of colimits on both sides.

Take \(M=\underline K^{\mathrm{nc}}_{V/S}\). The operations
\(\widetilde D_jM\to M\) send a label along a marked span by
\(\mathrm Rp_*\mathrm Lg^*\) over \(V\). To see that they descend to
the defining coend, precompose or postcompose a span by a degree-zero
correspondence. The two resulting operations agree by derived base
change, including the identifications for strings of spans. Disjoint
union acts by addition. This gives maps of additive spectra by
additivity of \(K\)-theory on exact functors.

Compose \(G_S\widetilde D_j M\to G_S M\) with evaluation into
\(\mathrm{K}^{\mathrm{nc}}_{V/S}\), and use its \(j\)-fold Bott
equivalence to regard the result as a map to
\(P_S^j\otimes\mathrm{K}^{\mathrm{nc}}_{V/S}\). These maps are
compatible with the transitions of \eqref{eq:completion-graph-telescope}.
In fact adding the coordinate origin on an independent projective
line acts by the two-term resolution
\(\mathcal{O}(-1)\to\mathcal{O}\), trivialized at infinity, precisely
the Bott operation. This gives a map
\[
 \Theta_S q_{0,S}M\longrightarrow\mathrm{K}^{\mathrm{nc}}_{V/S}.
\]
Its adjoint \(M\to q_{0,S}^{R}U_S\mathrm{K}^{\mathrm{nc}}_{V/S}\),
where \(q_{0,S}^{R}\) is right adjoint to \(q_{0,S}\), is an equivalence
of framed spectral presheaves. Indeed, restriction of this adjoint to
graphs is computed by the stage \(j=0\) above. On each \(B\) it is the
identity of \(K^{\mathrm{nc}}(V\times_S^{\mathrm{L}}B)\), and restriction
to graphs detects equivalences.

We check the Tate bonding as well. After adjunction the two maps to
compare have source \(\Theta_S q_{0,S}(\kappa_{\mathrm{sp}}\otimes M)\).
The framed origin identifies this source with
\(P_S\otimes\Theta_S q_{0,S}M\). Precompose with the stages
\(P_S^{1-j}\otimes G_S\widetilde D_j M\) of its graph telescope.
One composite first takes the exterior product of the label with the
coordinate origin and then evaluates the marked kernel. The other first
evaluates the kernel and then takes the same exterior product. Derived
base change and the projection formula identify the two composites.
This calculation uses the exterior product of a graph parameter with a
marked kernel, which commutes with the graph counit and the power maps
in \eqref{eq:completion-graph-telescope}. For successive origins the
identifications are the associativity identifications for the same
external tensor products. Thus the adjoint equivalence identifies the
periodic system with the right levels and bonding maps of
\(U_S\mathrm{K}^{\mathrm{nc}}_{V/S}\). Reconstructing from these
right levels as in Lemma~\ref{lem:connective-geometric} proves the claim.
\end{proof}

\begin{proof}[Proof of Theorem~\ref{thm:geometric-completion}]
The three lemmas give an equivalence from the leftmost object of
\eqref{eq:geometric-completion} to the rightmost. For the identity
of \(V\) they give \(g_V\mathrm{EKGL}_V\simeq U_V\mathrm{KGL}^{\mathrm{nc}}_V\).
Taking right adjoints to the pullback compatibility of realization
identifies \(p_*U_V\) with \(U_Sp_*\). To check the specified arrow,
restrict the comparison for the identity of \(V\) to tests of the
form \(B\times_S V\) with their base-changed kernels. At the connective
level this is exactly the class map of Lemma~\ref{lem:connective-geometric}.
On marked spans it is the same derived pull-push as in
Lemma~\ref{lem:geometric-rightlevels}. Thus the comparison factors by
the direct image of the unit followed by the indicated identification.
The same check gives naturality for label pullbacks and the stated
pushforwards. A shift by \(a\) contributes the scalar \((-1)^a\)
after group completion.
\end{proof}

\subsection{Finite faces and derived intersections}

\begin{proposition}[Base change of finite faces]\label{prop:finite-faces}
Let \(p:V\to S\) be finite and \(u:S'\to S\) a map of finite-dimensional
Noetherian schemes. There is a canonical equivalence
\[
 u^*g_S(p_*\mathrm{EKGL}_V)
 \simeq U_{S'}\mathrm{K}^{\mathrm{nc}}_{(V\times_S^{\mathrm{L}}S')/S'} .
\]
The comparison is natural for pullbacks between finite faces and for
perfect pushforwards with derived base change.
\end{proposition}
\begin{proof}
Use the connective telescope of Lemma~\ref{lem:connective-geometric}.
Pullback preserves colimits and the Tate object. It suffices to
calculate the raw framed pullback of \(\underline K^{\mathrm{cn}}_{V/S}\)
up to Nisnevich localization. Locally write \(S=\operatorname{Spec}A\)
and \(V=\operatorname{Spec}D\). At a smooth affine \(S'\)-test with
coordinate ring \(L\), the comparison is
\[
 \operatorname*{colim}_{B\to L}
 K^{\mathrm{cn}}(D\otimes_A^{\mathrm{L}}B)
 \longrightarrow K^{\mathrm{cn}}(D\otimes_A^{\mathrm{L}}L),
\]
where \(B\) runs through smooth finitely presented \(A\)-algebras
over \(L\). This description of framed pullback follows from
\cite[\S4, base change of framed kernels]{CMS} and
\cite[\S2, smooth affine models and change of base]{GMS}.
The indexing category is sifted by finite coproducts. Thus the formula
passes from additive spaces to connective spectra.

For completeness, \(B\mapsto\operatorname{Vect}(D\otimes_A^{\mathrm{L}}B)\)
on animated \(A\)-algebras satisfies the smooth left Kan extension
criterion of \cite[Appendix~A]{Cob}. It is finitary. Tensoring with
\(D\) preserves pullback squares of surjections by exactness on derived
modules, and finite projectives satisfy Milnor patching on these
squares. A henselian surjection remains henselian on the rings of
components by finiteness of \(D\). Finite projectives and equivalences
lift over the resulting henselian pair. This is the fixed-support
argument of \cite[\S2]{GMS}. Group completion gives the asserted
equivalence for connective \(K\)-theory by
\cite[Lemma~A.0.5 and Example~A.0.6]{Cob}. All comparison maps are
the canonical extensions of scalars. They respect exterior multiplication
by the degree-one kernel, and derived base change identifies the
operations for face maps. Apply Lemmas~\ref{lem:negative-geometric}
and~\ref{lem:geometric-rightlevels} over \(S'\) to conclude.
\end{proof}

The derived intersection in this proposition is essential. For the
origin of the affine line its self-intersection has structure algebra
\(k\oplus k[1]\) with square-zero ideal. Its reduction discards the
degree-one generator before the cochain calculation.

\subsection{An obstruction before removing the zero fiber}
\label{sec:unpunctured}

Let \(k\) be a field, \(X=\operatorname{Spec}k[t]\), and let \(i\)
be the origin. Consider \(p_h:X_h=\operatorname{Spec}k[z_h]\to X\)
given by \(t=z_h^h\). Write \(R_h=k[z_h]/(z_h^h)\) and
\(b_h:\operatorname{Spec}R_h\to\operatorname{Spec}k\).
The exchange map, followed by the coefficient comparison, is
\[
 \theta_h:i^*p_{h,*}\mathrm{EKGL}_{X_h}
    \longrightarrow b_{h,*}\mathrm{EKGL}_{\operatorname{Spec}R_h}.
\]
Under \(h\mid dh\) both sides have transition maps induced by
\(z_h\mapsto z_{dh}^d\), using units of adjunction and
\eqref{eq:coeffcomparison}.

\begin{proposition}[Persistence under Kummer refinement]
\label{prop:kummer-persistent}
For \(h\geq2\) the section of the target given in degrees
\(-2,-1,0\) by
\[
 R_h\xrightarrow{z_h^{h-1}} R_h\xrightarrow{z_h} R_h
\]
is missed by \(\theta_h\) on components of maps from the unit.
Its image is still missed by \(\operatorname*{colim}_h\theta_h\).
\end{proposition}

\begin{proof}
We give the details of the extension of the dual-number test of
\cite[Appendix on failure of base change]{CMS}. Put
\(R_\infty=\operatorname*{colim}_h R_h\) under divisibility and
\(R_a(F)=F\otimes_k R_a\) for \(a\) finite or infinite and \(F/k\)
algebraically closed. All these rings are local with residue field
\(F\) after extension to \(F\).

For a bounded free model of a perfect complex \(E\) over \(R_h(F)\),
lift its differential to matrices over \(F[z_h]/(z_h^{h+1})\).
Reading off the top coefficient gives a degree-two map
\[
 \omega_E=(\widetilde d^{\,2}/z_h^h)\bmod z_h:
 E_F\longrightarrow E_F[2],\qquad E_F=E\otimes_{R_h(F)}^{\mathrm L}F .
\]
It is a chain map by associativity. For a lifted map of complexes
write \(\widetilde d'\widetilde u-\widetilde u\widetilde d=z_h^h H\).
Then \(\omega_{E'}u_F-u_F\omega_E=d'_F H_F+H_F d_F\).
Applying this to the identity and to homotopy equivalences proves
independence of the lifts and the model. A lift as a complex gives
zero obstruction. The same computation applies to bounded complexes
of free modules of arbitrary rank.

Substitution \(z_h=z_{dh}^d\) sends the coefficient of \(z_h^h\)
in the square to that of \(z_{dh}^{dh}\), preserving its value.
A bounded finite free complex over \(R_\infty(F)\), its equivalences
and their homotopies descend to some finite stage by the finite
matrix equations. Consequently \(\omega\) is defined at infinity
as well. It is nonzero from \(H^{-2}\) to \(H^0\) for the displayed
section at every refinement, since the lifted product is \(z_h^h\).

We justify that this test detects the image after categorical
pullback. On smooth tests over \(R_\infty\) take the union of
components of connective perfect complexes \(E\) satisfying
\begin{equation}\label{eq:kum-condition}
 \dim_F H^0((x^*E)_F)=1
 \quad\Longrightarrow\quad
 H^{-2}((x^*E)_F)\xrightarrow{\ \omega_{x^*E}\ }
 H^0((x^*E)_F)\ \text{is zero}
\end{equation}
for every \(R_\infty(F)\)-point \(x\). This is additive by the
block diagonal formula. Every finite tuple of elements of
\(R_\infty(F)\) occurs at a common finite stage, where one element
generates their ideal. The test therefore lifts to a coordinate
blowup chart, or factors through the center when all coordinates
vanish. It lifts through Nisnevich covers since the ring is henselian
local (its maximal ideal is nil and its residue field is \(F\)).
Thus both excision conditions restrict to this union of components.

For preservation by a degree-\(j\) kernel, pull it back to the
chosen point and descend the finite presentation, label and local
free models to a common \(R_h(F)\). The fiber has finitely many
support points. Direct sums reduce the check to the point contributing
the one-dimensional \(H^0\). Locally retain the label by a graph
embedding in a smooth ambient chart and write the output as
\(\operatorname{Koszul}_B(G)\otimes_B L\), where \(B\) is smooth
over \(R_h(F)\), \(G\) is a tuple of equations and \(L\) is a free
model of the pulled-back label in nonpositive degrees. Such a
presentation descends by taking the smooth chart, equations and
matrices at a common stage. A finite local support is contained in
any open neighborhood of its closed point. Lift the smooth chart
using an \'etale presentation and lift the equations and matrices
over \(F[z_h]/(z_h^{h+1})\). The terms are flat, hence free over
that Artin local ring. The square of the total differential is
\(1\otimes\widetilde d_L^{\,2}\). Augmentation to the supporting
point is an isomorphism on \(H^0\) of the special fiber, since this
group is the one-dimensional quotient of \(H^0(L_F)\) by \(G\).
A smooth lift of the supporting point, reduced modulo \(z_h^h\)
and extended to \(R_\infty(F)\), gives a test of the original label.
The square formula intertwines its obstruction and the output
obstruction under augmentation. Equation~\eqref{eq:kum-condition}
for the label proves it for the output.

Conversely, evaluating a degree-\(j\) operation on the split zero
gives \(\bigoplus_{a=0}^j E[a]^{\oplus\binom ja}\). Only \(E\)
contributes to \(H^0\), so this evaluation reflects the condition.
By Lemma~\ref{lem:uniform}, also with smooth parameters, the power
relations and the Tate equivalences restrict to the selected
components. This constructs a periodic subobject over \(R_\infty\).
It has contractible additive units on each test, so
Lemma~\ref{lem:catcoeff} identifies its sections after passage to
the categorical factor with exactly the selected components.

Write \(b_\infty:\operatorname{Spec}R_\infty\to\operatorname{Spec}k\).
All targets map compatibly to
\(b_{\infty,*}\mathrm{EKGL}_{\operatorname{Spec}R_\infty}\).
All source maps there factor compatibly through the direct image
of the subobject just constructed. Indeed, by adjunction their maps
over \(R_\infty\) are induced from the counit on \(X_h\) by the
coefficient comparison along \(\operatorname{Spec}R_\infty\to X_h\).
For a smooth \(X_h\)-test any point over \(R_\infty(F)\) descends
to \(R_m(F)\) with \(h\mid m\). It lifts over \(F[z_m]/(z_m^{m+1})\)
by smoothness, sending \(z_h\) to \(z_m^{m/h}\). Every complex
from that test thus has zero obstruction. This gives the factorization
on framed presheaves, hence on all Tate levels by adjunction.
The factorizations are compatible because the condition selects
whole components and all maps are pullbacks of labels. Passing to
the colimit of the sources still gives a factorization. The indicated
section violates \eqref{eq:kum-condition} at infinity, proving both
claims without commuting maps out of the unit with a filtered colimit.
\end{proof}

\section[Group completion of punctured direct images]{Group completion of punctured direct images}
\label{sec:punctured}

Let \(t\in\Gamma(S,\mathcal{O}_S)\). We write \(i:Z\to S\) for a
morphism on which \(t\) vanishes and \(a:Y\to S\) for a
quasi-compact quasi-separated morphism on which \(t\) is invertible.
The functor of interest is
\[
  i^*a_*:\operatorname{CatSH}(Y)\longrightarrow\operatorname{CatSH}(Z).
\]
There are two questions. Does the output have additive inverses?
Can we group-complete the input without changing the output? The
first has a uniform answer. The second depends on the input and the
morphism.

\subsection{The split zero}

The derived zero of the zero function on \(S\), with its coordinate
framing, defines \(d:\mathbf{1}_S\to T\). For an object \(M\), write
\(d_M=d\otimes\operatorname{id}_M\). In a commutative monoid space
the additive units form the union of components whose elements
admit additive inverses. Taking this subspace commutes with limits,
being right adjoint to the inclusion of grouplike monoids.

\begin{lemma}[A test for additive inverses]\label{lem:split-criterion}
Suppose \(S\) is Noetherian of finite dimension. An object
\(M\in\operatorname{CatSH}(S)\) is grouplike if and only if, for
some \(r\geq1\), the class of
\[
   d^{\otimes r}\otimes\operatorname{id}_M:
   M\longrightarrow T^{\otimes r}\otimes M
\]
is an additive unit in the space of maps.
\end{lemma}

\begin{proof}
If \(M\) is grouplike, tensoring by \(T\) preserves this property.
For the converse put \(j=r+1\). Consider the natural operation
\[
 K_j(-,S)\longrightarrow
 \operatorname{Map}_{\operatorname{CatSH}(S)}
  \bigl(\Pi_S(-)\otimes M,T^{\otimes j}\otimes M\bigr)
\]
given by the power comparison. We first show that the simultaneous
zero of the coordinates of \(\mathbb{A}^j\) maps to an additive unit.

Blow up the origin of \(\mathbb{A}^j\). In a standard chart the
tuple of functions is, up to permutation,
\((u,uv_2,\ldots,uv_j)\). Subtract multiples of the first row to
obtain \((u,0,\ldots,0)\). These elementary operations preserve the
framing component. A permutation, if needed, just permutes the
framing lines by an invertible operation. The resulting class
factors through \(r\) split zeros and is additively invertible by
hypothesis. Over the center all \(j\) equations vanish. The same
calculation holds on the overlaps and the exceptional divisor.
Nisnevich descent and elementary blowup excision for the displayed
mapping presheaf now prove the assertion on \(\mathbb{A}^j\). Indeed
the subspaces of additive units commute with each of these limits.

We recall why the coordinate calculation suffices Nisnevich locally,
including at finite residue fields. Work at a henselian local test
and split the finite support into its local factors. As in the proof
of Lemma~\ref{lem:uniform}, present one factor near its closed point
by \(n+j\) derived equations in a smooth relative \(n\)-fold. In the
regular local ring of the closed fiber the full ideal is primary to
the maximal ideal. We may make the first \(n\) equations a system of
parameters by elementary row operations. At a step before the last
cut, for each minimal prime of the preceding cuts containing the
current equation, choose a later equation outside that prime.
Multiply it by an element outside the chosen prime and inside every
other minimal prime. Such an element is a product of witnesses to
incomparability, with empty product one. Add the sum of these
multiples to the current equation. The result avoids every minimal
prime. The complete intersection already cut is Cohen--Macaulay,
so the new equation is a non-zero-divisor there. Lift the row
operations to the ambient local ring.

The finite local factor of the first \(n\) cuts is finite syntomic,
by the virtual dimension zero criterion of \cite[Lemma 2.2.1]{Cob}.
The remaining \(j\) equations give its map to \(\mathbb{A}^j\).
The difference of framing components on the support is a
\(K_1\)-class represented by a unit on the local truncation.
It lifts to a unit on the finite syntomic factor. Adjust its framing
and descend the finite presentation to a Nisnevich neighborhood.
Thus every component is locally a sum of precomposites of the
coordinate zero. This argument uses only the local presentation in
\cite{CMS}, with the row operations above in place of an extension
of the residue field.

The operation consequently factors through the additive units on
every test. These are unions of components, so the factorization
also retains all higher simplices. By the presheaf tensor adjunction,
localization and the power comparison, the operation corresponds to
the identity of \(T^{\otimes j}\otimes M\). The mapping space of
natural transformations into the units is grouplike, hence that
identity has an additive inverse. Cancel \(T^{\otimes j}\).
Postcomposition with an inverse of \(\operatorname{id}_M\) supplies
additive inverses in every space of maps to \(M\).
\end{proof}

\begin{theorem}[Specialization on a puncture]\label{thm:punctured}
Let the bases be finite-dimensional Noetherian schemes. For every
\(M\in\operatorname{CatSH}(Y)\) the object \(i^*a_*M\) is
grouplike. Assume in addition that \(a\) and \(b:W\to Y\) are of
finite type and satisfy the hypotheses of
Theorem~\ref{thm:geometric-completion}. For
\(M=b_*\mathrm{EKGL}_W\), the unit of group completion induces an
equivalence
\begin{equation}\label{eq:punctured-comparison}
     i^*a_*M\xrightarrow{\ \simeq\ }i^*a_*g_YM .
\end{equation}
The assertions are natural in diagrams of such coefficients.
\end{theorem}

\begin{proof}
Let \(d(t):\mathbf{1}_S\to T\) be the framed derived zero of
\(t\). Its pullback to \(Y\) is empty. The projection formula
\(T\otimes a_*M\simeq a_*(a^*T\otimes M)\) holds by adjunction
since \(T\) is invertible. Thus \(d(t)\otimes\operatorname{id}_{a_*M}\)
is zero. Its restriction along \(i\) is the split zero on \(i^*a_*M\).
Apply Lemma~\ref{lem:split-criterion} with \(r=1\).

For the specified geometric coefficient use
Theorem~\ref{thm:geometric-completion} for \(ab\) and for \(b\).
The compatibility of graph realization with pullback gives
\(a_*U_Y\simeq U_Sa_*\) on its right adjoints. Hence the comparison is
\[
 g_Sa_*b_*\mathrm{EKGL}_W
  \simeq U_S(ab)_*\mathrm{KGL}^{\mathrm{nc}}_W
  \simeq a_*g_Yb_*\mathrm{EKGL}_W .
\]
These identifications use the same class map for perfect complexes,
so the composite is the map induced by the unit. Pullback commutes
with group completion by \cite{GMS}. The first assertion identifies
the source after pullback with \(i^*a_*M\).
\end{proof}

For example, a punctured Kummer cover can be treated before imposing
affine-line invariance. Section~\ref{sec:logcycles} applies the
comparison to a simplicial system of such covers. The same argument
does not interchange group completion with arbitrary limits of
cochains. Section~\ref{sec:ramified} exhibits the effect of first
forming a limit along the branches of a singular curve.

\subsection{Failure of exchange for a nonseparated punctured map}
\label{sec:doubled-puncture}

We allow the structural map in this subsection to be nonseparated.
All supports used in the framed operations are still finite over
their source tests. Take \(S=\mathbb{A}^1_k\), \(U=D(t)\),
\(j:U\hookrightarrow S\), and \(i:\{0\}\hookrightarrow S\).
Glue two copies of \(\mathbb{A}^1_U\) along their common
\(\mathbb{G}_{m,U}\) by the identity in the coordinate \(x\).
Write \(Y\) for the resulting scheme, \(o_1,o_2\) for its origins
and \(a:Y\to S\) for the structural map.

\begin{proposition}\label{prop:doubled-puncture}
There is a coefficient \(M\in\operatorname{CatSH}(Y)\) for which
\(g_YM=0\) and \(i^*a_*M\ne0\).
\end{proposition}

\begin{proof}
\emph{Construction.}
On a smooth \(Y\)-test \(B\) take the space of triples
\[
 (D_1,D_2,P),\qquad
 D_l\subset |B|\text{ closed},\quad D_l\cap |B_{o_l}|=\varnothing,
 \qquad P\in\operatorname{Perf}^{\leq0}(B^\circ)^\simeq,
\]
where \(B^\circ=B\setminus(D_1\cup D_2)\). The two closed subsets
are discrete data. Addition takes unions and, on the smaller open,
the direct sum of the restricted complexes. For a marked span
\(A\xleftarrow{p}Z\xrightarrow{q}B\), use the closed subsets
\(p(q^{-1}D_l)\) on truncations. Over the resulting open of \(A\)
the right label factors through \(B^\circ\), so we can apply
\eqref{eq:kernelaction}. Finite images commute with base change on
underlying sets. Thus restriction to the good open in a composite
is the iterated restriction, and derived base change supplies the
composition equivalences.

Here are the locality and Tate checks for this presheaf. The
closed subsets descend for the Nisnevich topology. On an elementary
blowup square, matching closed subsets on the blowup and center
descend since the proper surjection is a quotient map and on the
exceptional fibers membership is prescribed by the center.
Restricting the square to the complementary open gives perfect
descent there, by the blowup formula (or the graph excision
argument of \cite{CMS}). The restriction is a smooth-center
blowup, locally the restriction of the coordinate square.
For the power relations, a natural operation out of \(K_j(-,B)\)
has its two closed-subset components prescribed by their values
at the split zero, by the lemma on testing localization on closed
supports in \cite{CMS}. Conversely the finite-image formula above
preserves the two avoidance conditions. For these fixed components
the space of lifts of the operation is the space of operations
\[
 K_j(-,B^\circ)\longrightarrow
       \operatorname{Perf}^{\leq0}(-)^\simeq .
\]
Indeed restriction to labels in \(B^\circ\) gives one direction.
For the inverse, restrict each input span to its good source open
and use the given operation there. Naturality for that open
immersion recovers the original complex and its equivalences.
This construction works on all simplices since the closed subsets
are discrete. By Lemma~\ref{lem:uniform} this space is
\(\operatorname{Perf}^{\leq0}(B^\circ)^\simeq\).

The same argument applies with a smooth tensor parameter \(V/Y\).
Restriction to \(V\)-tests takes \(K_j(-,B)\) to
\(K_{j,V}(-,B\times_Y V)\), using the left leg for the
\(V\)-label. The left adjoint composed with restriction is
tensoring with \(h(V)\), as is seen first on represented inputs
and then by colimits. This proves the translated power relations.
The one-step calculation gives the adjoint Tate equivalence.
We use this presheaf in each right level and take the exterior
product with \(\mathbb{F}\). The additive units on tests are
contractible, since both subsets must be empty and then the
complex must vanish. Lemma~\ref{lem:catcoeff} applies.

\emph{Local vanishing.}
On \(Y\setminus o_l\) the \(l\)-th closed subset can be the whole
test. Fix one such test and let \(b\) have this full subset, the
other empty, and zero complex. Let \(r\) discard the complex and
retain both subsets. In the one-object additive delooping the
identities \(m+b=b+r(m)\) give a natural transformation from the
identity to \(r\). Its coherences are unique because the complementary
open is empty. The map induced by \(r\) factors through the
delooping of a join semilattice. This delooping is contractible
by taking the filtered union of finite subsemilattices with a
largest element. The identity of the delooping is therefore
nullhomotopic. Its loop space, the additive group completion, is
contractible. This is an objectwise test on either chart. Stabilizing
the periodic presentation and using Nisnevich descent gives
\(g_YM=0\).

\emph{A residue on the common punctured line.}
For an affine smooth \(S\)-test \(B\), write
\(B_U=\operatorname{Spec}R\) and set
\[
 A_R=R[x]_{1+xR[x]}.
\]
On the chart of its avoided origin, each closed subset in the
triple on \(B\times_S Y\) is cut out by an ideal containing a
polynomial of the form \(1+xf\). Both subsets consequently miss
\(\operatorname{Spec}A_R[1/x]\). Restrict the complex there,
take its class, and apply the following maps of spectra:
\[
\begin{aligned}
 K^{\mathrm{nc}}(A_R[1/x])
 &\xrightarrow{[x]\cdot -}\Omega K^{\mathrm{nc}}(A_R[1/x])
 \xrightarrow{\Omega\partial}K^{\mathrm{nc}}_{(x)}(A_R)\\
 &\xrightarrow{\text{forget to }R}K^{\mathrm{nc}}(R).
\end{aligned}
\]
Here \(\partial\) is the localization boundary, with sign chosen
so the class of \(x\) has boundary \([A_R/(x)]\)
\cite{TTintegration}. Forgetting preserves perfectness because a
perfect complex supported at \(x=0\) has bounded cohomology finite
over \(R\) and finite Tor-amplitude over \(R\), by flatness of
\(A_R\). The composite is additive and sends the unmarked line
to the unit.

For clarity, further localization in
\(A_R\otimes_R R'\to A_{R'}\) has no effect on complexes supported
at \(x=0\). For a finite locally free extension it is already an
isomorphism, since the determinant of multiplication by
\(1+xf'\) has constant term one. These facts give base change and
finite framed transfer compatibility, using functoriality of the
localization sequence. Multiplication by \([x]\) and the boundary
are linear in independent perfect-complex parameters. In particular
the formula commutes with exterior product by the complex
\(\mathrm Rp_*\mathcal{O}_Z\) of a degree-one kernel. This is
the required compatibility with the bonding maps. Thus on affine
tests, a Nisnevich basis, the construction gives a map from the
periodic presentation of \(g_Sa_*M\) into the nonconnective
telescope for \(j\) of Theorem~\ref{thm:geometric-completion}.
The composite from \(\mathbf{1}_S\) given by the unmarked line is
the ordinary unit over \(U\).

\emph{Detection at the special point.}
The image of this unit under restriction to the origin is nonzero.
For example, consider the localization sequence over \(S\) for
the closed point and its complement. On smooth tests its first
map is the pushforward from the closed fiber by regular
d\'evissage. Apply \(U_S\) and then \(i^*\), both exact on the
stable categories here. By Proposition~\ref{prop:finite-faces}
the first map, evaluated at \(k\), is
\[
 K^{\mathrm{nc}}(k\otimes^{\mathrm{L}}_{k[t]}k)
   \longrightarrow K^{\mathrm{nc}}(k)
\]
given by forgetting the derived action. The source has
\(K_0=\mathbb{Z}\), generated by the free module, since the
algebra is connective with \(\pi_0=k\). Its underlying complex
is \(k\oplus k[1]\), of class zero. Exactness therefore makes
the unit of the middle term survive in the open term. The unit
factors through \(i^*g_Sa_*M\simeq i^*a_*M\) by
Theorem~\ref{thm:punctured}. This proves the claim.
\end{proof}

The two origins have a common punctured neighborhood, although
each can be excluded on a different chart. This feature uses the
nonseparated structural map. The proposition leaves open the
exchange question for an arbitrary coefficient and a principal
open immersion alone.

\subsection{Which coefficients admit a retraction?}\label{sec:specialization-test}

Let \(p:\mathbb{A}^1_S\to S\) be the projection, \(i\) its zero section,
\(j\) the complementary open immersion and \(q=pj\). For
\(E\in\operatorname{CatSH}(S)\) the unit of \(j^*\dashv j_*\)
gives a natural specialization
\begin{equation}\label{eq:sigmasplit}
 \sigma_E:E=i^*p^*E\longrightarrow i^*j_*q^*E .
\end{equation}
Write \(L_S\) for affine-line localization and
\(\iota_S:\mathrm{SH}(S)\to\operatorname{CatSH}(S)\)
for its fully faithful right adjoint. We distinguish these functors
from additive group completion and the inclusion of grouplike objects.

\begin{theorem}[A splitting criterion for classical coefficients]
\label{thm:specialization-split}
For a finite-dimensional Noetherian \(S\) the following conditions
on \(E\) are equivalent.
\begin{enumerate}
\item \(E\) belongs to the essential image of \(\iota_S\).
\item The map \(\sigma_E\) admits a retraction.
\item There are a functor
\(F:\operatorname{CatSH}(\mathbb{G}_{m,S})\to\operatorname{CatSH}(S)\)
and a natural transformation \(i^*\to Fj^*\) on
\(\operatorname{CatSH}(\mathbb{A}^1_S)\) whose component at \(p^*E\)
admits a retraction.
\end{enumerate}
More generally, a colimit-preserving functor \(Q\) out of
\(\operatorname{CatSH}(S)\) factors through \(L_S\) if and only if
every \(Q(\sigma_E)\) admits a retraction. For the necessity of
affine-line invariance, the individual retractions need not be natural.
\end{theorem}

\begin{proof}
We first show that \(L_S(\sigma_E)\) always splits. Localization
commutes with base pullback by the graph presentation
\cite[\S\S7--10]{GMS}. Adjunction therefore gives an exchange map
\[
 L_S i^*j_*q^*E\longrightarrow
     i^*_{\mathrm{SH}} j_{*,\mathrm{SH}} q^*_{\mathrm{SH}} L_S E .
\]
It intertwines the two specializations by the triangle identities.
In the rest of this paragraph the operations are in \(\mathrm{SH}\).
For \(H=L_S E\) compare \(p_*\) and \(i^*\) on the localization
triangle
\[
 i_*i^!p^*H\longrightarrow p^*H\longrightarrow j_*q^*H .
\]
The comparison is given by restricting a section to the origin.
It is an equivalence on the first term by full faithfulness of
closed direct image and on the middle term by homotopy invariance.
The triangle thus identifies the third comparison with an
equivalence \(q_*q^*H\simeq i^*j_*q^*H\). The specialization
corresponds to the unit of \(q^*\dashv q_*\), split by evaluation
at \(1\). Composing with exchange yields the desired retraction.
For local \(E\) a map from \(L_S i^*j_*q^*E\) to \(L_SE\) adjoints
to a map to \(E\), proving the second condition. The latter gives
the third with \(F=i^*j_*\).

For the converse let \(\nu:i^*\to Fj^*\) be as in the third
condition. For arbitrary \(W\) put
\(D=W\otimes\Pi_S(\mathbb{A}^1_y)\), and let
\(e:D\to D\) be induced by the constant map \(y\mapsto0\).
On \(p^*D\) the map \(y\mapsto ty\), where \(t\) is the base
coordinate, specializes to \(e\) and restricts to an automorphism
over \(t\ne0\). Thus, writing \(\nu_D\) for the component at
\(p^*D\), we have \(u\nu_D\simeq \nu_D e\) for an automorphism \(u\).
As \(e^2=e\), this implies \(u\nu_D e\simeq u\nu_D\), whence
\(\nu_D e\simeq\nu_D\). For every map \(v:D\to E\), naturality
gives
\[
 \nu_E v e\simeq F(q^*v)\nu_D e
     \simeq F(q^*v)\nu_D\simeq\nu_E v .
\]
These homotopies hold on the whole space of \(v\)'s. Postcompose with
the chosen retraction of \(\nu_E\). Now precomposition with \(e\) is
homotopic to the identity on \(\operatorname{Map}(D,E)\).
It follows that projection and zero section give inverse equivalences
between this space and \(\operatorname{Map}(W,E)\). This is the full
affine-line test of \cite[\S1]{GMS}.

Finally apply the calculation with \(u\) and \(e\) to \(Q\sigma_D\).
A retraction implies \(Qe\simeq\operatorname{id}_{QD}\). Thus \(Q\)
inverts all graph projections tensored with arbitrary \(W\), and the
universal property of localization gives the factorization. The
converse follows from the retraction of \(L_S(\sigma_E)\).
\end{proof}

In particular a retraction for all categorical coefficients would
force the affine-line projection to be an equivalence on the entire
category. The graph projection over a nonempty base fails this test
\cite[\S10]{GMS}. The obstruction already comes from a single family
of dilations.

\chapter[Jets and change of variables]{Jet towers and categorical change of variables}
\label{part:fields}

\noindent
Throughout this chapter \(k\) is a perfect field. We write \(k\)
for \(S=\operatorname{Spec}k\) in subscripts.

\paragraph{Resolution hypotheses.}
In characteristic zero we use resolution of singularities and
principalization by a sequence of blowups in smooth centers
\cite[Theorems~1.0.1 and~1.0.3]{W}. This sequence gives the
factorization needed in the descent argument.

In positive characteristic we assume the following three statements
from the project overview \cite[\S2.2.4, Theorem~J]{Res}.
\begin{enumerate}
\item \emph{Resolution (J(iii)).} Every integral separated variety over \(k\) admits a proper
birational morphism from a smooth integral variety which is an
isomorphism over the regular locus.
\item \emph{Principalization (J(i)).} Let \(I\ne0\) be a coherent ideal on a smooth integral variety
\(Y\). There is a blowup \(W\to Y\) of an ideal with center supported
in \(V(I)\), with \(W\) smooth and integral, such that \(I\mathcal O_W\)
is locally generated by a monomial in regular parameters.
\item \emph{Weak factorization (J(iv)).} If \(X\to Y\) is the blowup of a nonzero ideal \(I\) on a
smooth integral variety \(Y\) and \(X\) is smooth, then \(X\) and
\(Y\) are joined \emph{over \(Y\)} by a finite zigzag of blowups
in smooth centers lying over \(V(I)\). Each intermediate variety
is smooth and integral and is itself a blowup of \(Y\) with center
supported in \(V(I)\).
\end{enumerate}
The center in the second assertion need not be smooth. This is why
the third assertion enters the proof of descent.

As Bhatt and Koll\'ar explain in the release notice \cite{Res},
a language model produced the overview from the Lean~4 code.
Our results in positive characteristic are conditional on the
statements above wherever they are used. We do not verify here
that these formulations follow from the formal statements in Lean.

\paragraph{Where the hypotheses enter.}
In Sections~\ref{sec:probes} and~\ref{sec:descent}, resolution allows
induction on closed subsets, principalization gives a smooth model
dominating a modification, and weak factorization in positive
characteristic reduces descent to blowups in smooth centers.
In Section~\ref{sec:relative} the global comparison uses descent for
abstract blowup squares. Relative cochains on singular tests use
proper maps from smooth varieties. Principalization enters the
contact formula and the bound in Section~\ref{sec:measure} used
to pass to all orders.

The jet calculations of Section~\ref{sec:jets}, the linear calculation
of the Jacobian, and the quotient and reconstruction on smooth affine
pieces are independent of these inputs. Chapter~\ref{part:arithmetic}
proves scalar change of variables for uniformly measurable subsets
of relative arc spaces without resolution.

For the spectral construction, the scissors comparison of
Section~\ref{sec:spectral} uses smooth stratifications over the
perfect field. The flag argument of Section~\ref{sec:affineflags}
and spectral change of variables in Section~\ref{sec:spectralchange}
are independent of resolution. For the latter the elementary
bound of Lemma~\ref{lem:familytail} suffices to discard high
orders. The reconstruction from marked cochains in
Section~\ref{sec:spectralcomparison} inherits the hypotheses of
the cochain constructions it uses.

\section{Descent on singular varieties}\label{sec:probes}

A variety in this chapter is a reduced separated
scheme of finite type over \(k\). Fiber products in the category of
varieties are taken with reduction. Tensor products and inverse images
of complexes retain their derived meaning.

Even for a smooth ambient variety, the locus of jets satisfying a
closed condition can be singular. We need to recover its cochains from
a proper modification, the center and the exceptional locus. We will
obtain this property by extending the theory from smooth varieties
using proper maps. We indicate in the proof where each of the
resolution hypotheses enters and how the argument simplifies in
characteristic zero.

\subsection{The extension from smooth varieties}

Let \(\operatorname{Probe}_k(X)\) have as objects the proper maps \(V\to X\)
with \(V\) smooth over \(k\). We call such a map a smooth probe.
The arrows are maps over \(X\). Each arrow is proper, by the graph
factorization and separatedness of the target over \(X\).

\begin{definition}[Compact support by descent]\label{def:probecochains}
We first form a spectrum independently of any coefficient,
\begin{equation}\label{eq:descgeom}
  \Pi_k^{c,\mathrm{desc}}(X)
    =\operatorname*{colim}_{(V\to X)\in\operatorname{Probe}_k(X)}\Pi_k^c(V).
\end{equation}
The maps are proper direct images of framed spectra from Proposition~\ref{prop:propercompact}. The cocone to \(\Pi_k^c(X)\) defines a natural comparison. The compactly supported cochains for descent are
\begin{equation}\label{eq:probes}
\begin{aligned}
 \mathrm{EKGL}_{c,k}^{\mathrm{desc}}(X)
   &=[\Pi_k^{c,\mathrm{desc}}(X),\mathrm{EKGL}_k]\\
   &\simeq\lim_{(V\to X)\in\operatorname{Probe}_k(X)^{\mathrm{op}}}\mathrm{EKGL}_{c,k}(V).
\end{aligned}
\end{equation}
Indeed tensoring with a fixed test preserves colimits, so the internal Hom sends the colimit in its first variable to the displayed limit. The arrows are proper inverse images. On varieties with proper maps, \eqref{eq:descgeom} is left Kan extension from smooth varieties, and \eqref{eq:probes} is the corresponding right Kan extension of the contravariant cochains.
\end{definition}

If \(X\) is smooth, its identity is terminal in \(\operatorname{Probe}_k(X)\), giving \(\Pi_k^{c,\mathrm{desc}}(X)\simeq\Pi_k^c(X)\). Thus on smooth varieties we write simply \(\mathrm{EKGL}_{c,k}(X)\) for the common value. For arbitrary \(X\) there are natural comparisons
\[
 \mathrm{EKGL}_{c,k}(X)\longrightarrow
 \mathrm{EKGL}_{c,k}^{\mathrm{desc}}(X)
 \longleftarrow\mathrm{EKGL}_{c,k}^{\mathrm{pair}}(X).
\]
On the left apply internal Hom to the comparison of geometric spectra. On the right restrict to the smooth probes and use Theorem~\ref{thm:framed}. The superscripts distinguish the constructions where singularities matter. Example~\ref{ex:quartic} explains why both comparisons are needed. The descent results below concern \eqref{eq:probes}. They do not assert descent for every coefficient on \eqref{eq:descgeom}.

Write \(\mathrm{EKGL}_{c,k}^{\mathrm{desc}}(X)(B)=\operatorname{Map}_{\operatorname{CatSH}(k)}(\Pi_k(B),\mathrm{EKGL}_{c,k}^{\mathrm{desc}}(X))\)
for a smooth parameter \(B\). By Theorem~\ref{thm:represent} a section
is a compatible family of connective perfect complexes on \(B\times V\)
with support proper over \(B\), one for each probe. The same calculation
works at every Tate level. The objects in \eqref{eq:probes} and their
limits belong to the class detected by these tests, by
Lemma~\ref{lem:catcoeff}. In particular, checking a pullback on them
retains the homotopies of the restriction maps.

\begin{lemma}\label{lem:probeoperations}
The functor \(\mathrm{EKGL}_{c,k}^{\mathrm{desc}}\) has proper inverse images, extension by zero along
open immersions, and direct images along smooth affine maps. These
operations compose. Proper inverse image commutes with both direct
images in Cartesian squares. Smooth affine direct image commutes with
extension from an open in the target and its inverse image.
\end{lemma}
\begin{proof}
For a proper map compose probes with that map. For an open immersion
\(j:O\hookrightarrow X\), a probe \(V\to X\) induces a probe
\(V_O=V\times_X O\to O\). Evaluate there and extend by zero along
\(V_O\hookrightarrow V\). The support stays closed in \(B\times V\)
because it is proper over \(B\). This extension commutes with proper
pullback between probes by restriction on the open and vanishing off
the closed support.

For \(g:Y\to X\) smooth affine, the projection
\(V\times_X Y\to Y\) is proper and its source is smooth over \(V\),
hence smooth over \(k\). Evaluate the input on this probe and apply
the direct image for \(V\times_X Y\to V\) of
Lemma~\ref{lem:operations}. The latter projection is flat, so changes
of probe give derived Cartesian squares, and the maps assemble to a
map to \eqref{eq:probes}. For two successive maps all the indicated
comparisons on probes are the composition and base change maps on
smooth schemes. In particular the identifications commute with further
changes of probe and with pasting squares, giving the claimed
compatibilities in \(\operatorname{CatSH}(k)\).
\end{proof}

\begin{proposition}[Localization]\label{prop:localization}
Let \(i:F\hookrightarrow X\) be closed with open complement
\(j:O\hookrightarrow X\). There is a natural fiber sequence
\[
                   \mathrm{EKGL}_{c,k}^{\mathrm{desc}}(O)\xrightarrow{j_!} \mathrm{EKGL}_{c,k}^{\mathrm{desc}}(X)\xrightarrow{i^*}\mathrm{EKGL}_{c,k}^{\mathrm{desc}}(F).
\]
\end{proposition}
\begin{proof}
First, the functor \(\operatorname{Probe}_k(X)\to\operatorname{Probe}_k(O)\) given by
restriction to \(O\) is final. Fix \(W\to O\) in \(\operatorname{Probe}_k(O)\).
Compactify \(W\to X\) to a proper map \(\overline W\to X\) with
\(W\) dense \cite[Tag 0F41]{St}. Its part over \(O\) is exactly \(W\),
since \(W\) is proper over \(O\). Given a finite diagram of arrows
\(W\to (V_a)_O\) in the comma category, take the reduced closure of
their joint graph in \(\overline W\times_X\prod_{a,X} V_a\).
Over \(O\) the graph is closed and isomorphic to \(W\).
Resolve its closure preserving this smooth open, resolving irreducible
components separately if necessary. The resulting probe over \(X\)
gives a cone, since all equalities extend from the dense open by
separatedness. This construction also works with an empty diagram.
The comma category is nonempty and cofiltered, so its nerve is
contractible.

On a parameter \(B\), vanishing on \(F\) means that on every
\(V\to X\) the support avoids \(B\times V_F\). Indeed every closed
point of \(V_F\) is smooth over the perfect field \(k\) and gives a
proper probe of \(F\). The vanishing of these restrictions and derived
Nakayama detect avoidance. Conversely every probe of \(F\) is itself
a probe of \(X\) by composition. Each trivialization of a zero
restriction has contractible space of choices. On \(V\) the
complexes satisfying avoidance are exactly extensions by zero from
\(V_O\), by gluing with zero off the support. Finality proved above
identifies their limit with \(\mathrm{EKGL}_{c,k}^{\mathrm{desc}}(O)(B)\). The test calculation thus
proves the asserted fiber sequence, with naturality from
Lemma~\ref{lem:probeoperations}.
\end{proof}

\subsection{From smooth blowups to abstract blowups}

We give the comparison argument for proper varieties. The point in
positive characteristic is that a regular modification can be related
to its target by a zigzag. The argument will apply to homotopy fibers
that are unchanged in either direction along the zigzag.

\begin{lemma}\label{lem:probehypersheaf}
Let \(F_0\) be a presheaf of spaces on smooth proper varieties.
Suppose it carries finite disjoint unions to products, including the
empty union, and carries blowups along smooth closed centers to
pullbacks with the center and exceptional divisor. Its right Kan
extension \(F\) to all proper varieties is a hypersheaf for the
topology generated by abstract blowup squares and the empty cover
of the empty variety.
\end{lemma}
\begin{proof}
An abstract blowup cover consists of a closed inclusion \(Z\to Y\)
and a proper map \(Y'\to Y\) that is an isomorphism over
\(Y\setminus Z\). This topology is also called the proper cdh
topology. Write \(G\) for the hypersheafification of \(F\) and
\(\eta:F\to G\) for its unit.

We use the implication from hypersheaf descent to excision on the
site of proper varieties, as in \cite[Proposition 4.7]{Ku}. To see
it directly, the pushout of the representables of \(Y'\) and \(Z\)
over the representable of \((Y'\times_Y Z)_{\mathrm{red}}\) is
set-valued, since one leg is an inclusion. Its map to the
representable of \(Y\) is locally surjective by the cover. For local
injectivity, cover a test by its reduced irreducible components.
Such a cover is obtained by splitting a finite closed union by
abstract blowup squares. On each component, either the map factors
through \(Z\), in which case all lifts are identified in the pushout,
or two lifts to \(Y'\) coincide on a dense open and hence everywhere.
The map is therefore a local equivalence. Mapping into \(G\) proves
excision. It also follows that \(G\) preserves finite disjoint unions
as products.

We need a property of covering sieves on a smooth integral proper
variety \(Y\). Each such sieve contains a morphism \(W\to Y\)
with \(W\) smooth integral, obtainable in characteristic zero by a
sequence of smooth blowups, and in positive characteristic by a
single blowup of an ideal with regular source. Indeed every covering
sieve lifts the generic point over its own residue field. This holds
because families lifting each point over its residue field are stable
under pullback and composition and include the generating covers.
Spread the generic lift to a dense open and close the image of this
section in the chosen proper cover member. This gives a proper map
isomorphic over that open. It is dominated by a blowup of a nonzero
ideal on \(Y\) \cite[Tag 081T]{St}. Principalize this ideal on \(Y\).
The resulting map factors through its blowup by the universal
property, so lies in the given sieve. In positive characteristic
we use precisely the regular-source blowup of
\cite[Theorem J(i)]{Res}.

We now show that \(\eta\) is an equivalence on smooth proper
varieties by induction on dimension. Disjoint unions reduce to the
integral case. Fix \(y\in G(Y)\) with \(Y\) smooth integral of
dimension \(d\), and work with the presheaf of fibers over \(Y\)
\[
 H(T\to Y)=\operatorname{fib}_{y|_T}\big(F(T)\longrightarrow G(T)\big).
\]
It is locally contractible, since hypersheafification is left exact
and \(\eta\) is a local equivalence. Here this means that a section
exists locally, two sections are locally connected by a path, and
every based higher homotopy class becomes zero on a cover.

Consider a blowup \(V'\to V\) of smooth integral proper \(d\)-folds
over \(Y\) along a smooth center of positive codimension. Both \(F\)
and \(G\) take this square to a pullback. For \(F\) this follows
from the hypothesis on \(F_0\) and its agreement with \(F\) on
smooth proper objects. The same holds for \(H\) by taking fibers.
The center and exceptional divisor are smooth of smaller dimension,
so their \(H\)-values are contractible by induction. Thus
\(H(V)\to H(V')\) is an equivalence. The argument starts with the
empty variety and is unchanged by isomorphism steps.

For the map \(W\to Y\) found in any covering sieve, it follows that
\(H(Y)\to H(W)\) is an equivalence. In characteristic zero compose the
equivalences for the principalization sequence. In positive characteristic
apply weak factorization \cite[Theorem J(iv)]{Res} to the regular-source
blowup. All intermediate varieties are regular, hence smooth over the
perfect field, and all maps in the zigzag are over \(Y\). Consequently
the maps from \(H(Y)\) to the two ends of each step are identified by
an equivalence. Starting at the identity of \(Y\) proves the assertion
for the actual restriction to \(W\).

Apply this observation to a cover giving a local section of \(H\).
Restriction to such a \(W\) gives a point of \(H(W)\), so \(H(Y)\)
is nonempty. For any two points choose a cover on which they are
joined, then use a \(W\) in that sieve to deduce they are joined on
\(Y\). For each positive homotopy group apply the same argument to a
cover killing an individual class. We conclude that \(H(Y)\) is
contractible. This proves the inductive step for all fibers of
\(\eta(Y)\).

Finally every proper variety admits a cover in this topology by
smooth proper varieties. Resolve its reduced components and cover the
remaining closed loci by induction on dimension, using
\cite[Theorem J(iii)]{Res} in positive characteristic. For the
inclusion \(a\) of smooth proper varieties and the representable
\(h_T\) of a proper variety \(T\), the canonical map
\[
             \operatorname{Lan}_{a^{\mathrm{op}}}(a^*h_T)\to h_T
\]
is an equivalence on smooth proper tests by full faithfulness of \(a\).
It is therefore a local equivalence, since the preceding covers
allow each local homotopy sheaf to be checked on smooth proper tests.
Mapping into the hypersheaf \(G\) and using Yoneda gives
\[
           G(T)\simeq\lim_{V\in\operatorname{Probe}_k(T)^{\mathrm{op}}}G(V).
\]
All probes of a proper \(T\) are proper over \(k\). The right side
agrees with the defining limit for \(F(T)\), so \(\eta\) is an
equivalence everywhere.
\end{proof}

\begin{proposition}[Abstract blowup descent]\label{prop:abstract}
For a closed subvariety \(Z\subset X\) and a proper map \(X'\to X\)
isomorphic over \(X\setminus Z\), let
\(Z'=(X'\times_X Z)_{\mathrm{red}}\). Proper pullback gives
\[
                 \mathrm{EKGL}_{c,k}^{\mathrm{desc}}(X)\simeq \mathrm{EKGL}_{c,k}^{\mathrm{desc}}(X')\times_{\mathrm{EKGL}_{c,k}^{\mathrm{desc}}(Z')}\mathrm{EKGL}_{c,k}^{\mathrm{desc}}(Z).
\]
\end{proposition}
\begin{proof}
Fix a smooth parameter \(B\). On a smooth proper variety \(V\),
the support condition is automatic, so the section space is
\(\operatorname{Perf}^{\leq0}(B\times V)^\simeq\). It takes finite
disjoint unions to products. Blow up \(V\) in a smooth center of
codimension \(c>0\) and denote the blowup morphism by \(p\), the
exceptional inclusion by \(j\), and the exceptional projection by
\(q\). Use the same letters after product with \(B\), which commutes
with this blowup. The functors \(p^*,q^*\) on perfect complexes are
fully faithful. If \(j^*P\simeq q^*Q\), every mapping complex from
\(P\) to \(j_*(q^*L\otimes\mathcal{O}(-a))\), \(1\leq a<c\), vanishes
by adjunction and \(\mathrm Rq_*\mathcal{O}(-a)=0\). The blowup
decomposition \cite[Theorems B and C]{Kh} puts \(P\) in the image of
\(p^*\). Full faithfulness of \(q^*\) recovers the gluing equivalence
with \(Q\), including its higher homotopies. This gives the pullback
on perfect complexes. Connectivity descends by testing derived fibers
at points, and taking cores preserves the pullback. The reasoning
applies componentwise for a center of varying codimension. A center
consisting of whole components simply separates their contributions.

By Lemma~\ref{lem:probehypersheaf} and \eqref{eq:probes} the result
holds on proper varieties at every test, hence in \(\operatorname{CatSH}(k)\).
For arbitrary \(X\) compactify it by \(\overline X\) with reduced
boundary \(D_0\), and take a dense proper compactification
\(\overline X'\) of \(X'\) over \(\overline X\). Its part over
\(X\) is exactly \(X'\) by properness over \(X\). The closed set
\(\overline Z\cup D_0\) gives an abstract blowup square of proper
varieties. Its reduced restriction over \(D_0\) has two identity
arrows and also gives a pullback. Taking the objectwise fibers of
the restriction between these squares now gives the indicated
equivalence by Proposition~\ref{prop:localization}.
\end{proof}

One can thus compute \(\mathrm{EKGL}_{c,k}^{\mathrm{desc}}(X)\) recursively using a resolution, the
closed locus of modification and its exceptional inverse image.
The recursion keeps the attachment maps on the intersections. The
proof explains the role of weak factorization in this calculation.
It applies to the fibers of the comparison with hypersheafification,
so an alternating sequence of smooth blowups and blowdowns suffices.

\section{The jet tower and its volume}\label{sec:coeff}

In \'etale coordinates an order \(n\) jet of a smooth \(d\)-fold
has \((n+1)d\) coefficients. Some may already be fixed by the condition
we wish to integrate. The integer \(n\) tells us how many coordinates
there were before imposing the condition. We retain it in the diagram
of compact cochains and ask when the diagram can be replaced by its
limit.

\subsection{Cylinders and truncation}

Let \(X\) be smooth of pure dimension \(d\) over the perfect field \(k\).
For \(n\geq 0\) put
\[
 R_n=k[t]/(t^{n+1}),\qquad
 J_n(X)(L)=X(L\otimes_k R_n)
\]
for \(k\)-algebras \(L\). On an affine chart, substitute
\(\sum_{i=0}^n x_i t^i\) for each coordinate in the defining equations
and set the resulting coefficients equal to zero. The schemes so
obtained glue because a jet lies in an open precisely when its center
does. Write \(\pi_{n,m}\colon J_n(X)\to J_m(X)\) for truncation to order
\(m\leq n\), with \(J_0(X)=X\), and \(\pi_n\colon J_\infty(X)\to J_n(X)\)
for the projections from the inverse limit.

Sets of arcs below refer to the points of the scheme \(J_\infty(X)\).
For every extension field \(L/k\), an \(L\)-valued arc is a morphism
\(\operatorname{Spec} L[[t]]\to X\). A point may be represented by
such a morphism, with two representatives identified when they
become equal over a common field extension. Membership in a cylinder
is tested after any such extension. This convention retains generic
points, including when \(k\) is finite. In a product of arc schemes
the two component arcs are taken over the same field.

Lifts across \(R_{n+1}\to R_n\) exist locally by smoothness. Two lifts
differ by a derivation into the square-zero ideal generated by
\(t^{n+1}\), on which \(t\) acts by zero. Thus \(\pi_{n+1,n}\) is a
torsor under \(\pi_{n,0}^*T_X\). These torsors are Zariski locally
trivial and admit sections over affine bases, by vanishing of first
cohomology for quasi-coherent sheaves there. In particular \(J_n(X)\)
is smooth of dimension \((n+1)d\) and every field-valued jet extends
to an arc over the same field.

A \emph{cylinder} of defining level \(N\) has the form
\[
 A=\pi_N^{-1}(U),\qquad U\subset J_N(X)\text{ constructible}.
\]
Every jet prolongs, so \(\pi_N(A)=U\) and \(\pi_n(A)=\pi_{n,N}^{-1}(U)\) for \(n\ge N\).
We call \(A\) open, closed or locally closed if it admits such a
presentation with the indicated property. Locally closed pieces
carry the reduced structure. Boolean operations can be performed at
any common defining level. The torsor description shows that
\[
 c_X(A)=(n+1)d-\dim \pi_n(A)
\]
is independent of that level, where dimension is taken on the closure.
The empty cylinder has infinite codimension and a finite union has
the least codimension of its members. For an ideal sheaf
\(\mathfrak{a}\), the condition \(\operatorname{ord}_t\mathfrak{a}\geq m\)
is closed. For \(m>0\) it imposes vanishing of the coefficients of
degrees \(0,\ldots,m-1\) of each local generator. The zero ideal
has order infinity.

\subsection{Integration with the jet indices retained}

We work in \(\operatorname{CatSH}(k)\) and take cochains of \(\Pi_k^{c,\mathrm{desc}}\) as in \eqref{eq:probes}. For smooth \(W\) these are simply \(\mathrm{EKGL}_{c,k}(W)\). For singular \(W\) the choice of extension matters, as
Example~\ref{ex:quartic} will show. Even when the locally closed
stage \(\pi_N(A)\) is singular, each subsequent truncation is smooth
affine by base change. Lemma~\ref{lem:probeoperations} therefore
supplies transitions in the direction of decreasing jet order.

\begin{definition}[Categorical motivic integral]\label{def:integral}
For a locally closed cylinder \(A\subset J_\infty(X)\) defined at level \(N\), let
\begin{equation}\label{eq:integralstage}
    \mu_{X,n}^{\mathrm{cat}}(A)
        =\mathrm{EKGL}_{c,k}^{\mathrm{desc}}(\pi_n(A)),\qquad n\geq N .
\end{equation}
The numbered integral and its limit are respectively
\[
\begin{aligned}
 \mu_{X,\bullet}^{\mathrm{cat}}(A)
   &=\big(\mu_{X,n}^{\mathrm{cat}}(A),(\pi_{n+1,n})_*\big)_{n\geq N},\\
 \mu_{X,\infty}^{\mathrm{cat}}(A)
   &=\lim_{n\geq N}\mu_{X,n}^{\mathrm{cat}}(A).
\end{aligned}
\]
The numbered integral belongs to
\[
 \operatorname{Tow}(\operatorname{CatSH}(k))=
 \operatorname*{colim}_{N}
 \operatorname{Fun}\big(\{n\geq N\}^{\mathrm{op}},\operatorname{CatSH}(k)\big),
\]
where the functors in the colimit restrict diagrams to tails.
In particular two towers are compared at the same integers after
discarding finitely many terms. The limit is formed in \(\operatorname{CatSH}(k)\). Its subscript \(\infty\) indicates the limit of the numbered diagram of direct images. We make no identification with cochains on an infinite type scheme.
\end{definition}

The transitions are \(\mathrm{EKGL}_k\)-linear. For \(B\) smooth, evaluation at \(B\) means taking the space of sections on \(\Pi_k(B)=\Sigma^\infty_+B\).
At every \(q\in\mathbb{Z}\) the categorical mapping object satisfies
\begin{equation}\label{eq:arcsections}
 \operatorname{map}_{\operatorname{CatSH}(k)}
 \big(T^{-q}\otimes\Pi_k(B),\mu_{X,\infty}^{\mathrm{cat}}(A)\big)
 \simeq B^\infty\!\left(\lim_{n\geq N} \mu_{X,n}^{\mathrm{cat}}(A)(B)\right).
\end{equation}
Indeed Theorem~\ref{thm:framed} gives the section calculation
on smooth probes. Direct image acts by the same operation at every
Tate level. The limit calculation for categorical coefficients applies
first to the probes and then to the tower, since the only additive
unit of the section monoids is zero, with contractible automorphism
space. Thus a section consists of supported complexes on the probes
with coherent identifications, including the identifications under
successive direct images. Tate periodicity leaves the index \(n\)
untouched. For cylinders with smooth stages the exterior products of
Theorem~\ref{thm:kernels} give pairings of towers, by base change
and the projection formula for truncation. Over one parameter use
pullback along its diagonal.

For a closed cylinder \(F\) the restrictions \(\rho_{F,n}\) at each defining level give a morphism of numbered integrals
\[
 \rho_F\colon\mu_{X,\bullet}^{\mathrm{cat}}(J_\infty(X))
              \longrightarrow\mu_{X,\bullet}^{\mathrm{cat}}(F).
\]
We use the same notation on limits. Compatibility with truncation follows by base change along closed inclusions. If
\(Z\subset F\) is closed, Proposition~\ref{prop:localization} gives
\[
 \mu_{X,\bullet}^{\mathrm{cat}}(F\setminus Z)\longrightarrow
 \mu_{X,\bullet}^{\mathrm{cat}}(F)\longrightarrow\mu_{X,\bullet}^{\mathrm{cat}}(Z)
\]
as a fiber sequence on a common tail, with first map extension by
zero. Taking limits preserves this sequence. Finite diagrams of
closed cylinders thus retain the maps along the boundaries of the
locally closed pieces. The trace for a smooth affine piece \(W\) is
\(\epsilon_W:\mathrm{EKGL}_{c,k}(W)\to\mathrm{EKGL}_k\). When \(\pi_n(A)\) is itself smooth affine this gives
\[
      \epsilon_{A,n}:\mu_{X,n}^{\mathrm{cat}}(A)\longrightarrow\mathrm{EKGL}_k .
\]
Marking such a trace with its level requires a choice of representative of the tower, since restriction to a tail can remove that stage. For general constructible conditions we keep the diagram of closed restrictions described in Section~\ref{sec:measure}. The symbol \(\mu^{\mathrm{cat}}\) on locally closed cylinders denotes the cochain construction, with additivity expressed by the preceding fiber sequences.

\subsection{Recovering volume from restrictions or traces}\label{sec:recovery}

Write \(K_0(\operatorname{Var}/S)\) for the group on isomorphism
classes over a variety \(S\), with relations
\[
 [V\to S]=[Z\to S]+[V\setminus Z\to S]\qquad (Z\subset V\text{ closed}).
\]
Reduced fiber product over \(S\) defines multiplication. Put
\(\mathbb{L}=[\mathbb{A}^1]\), also denoting its pullback by
\(\mathbb{L}\), and
\(\mathcal{M}_S=K_0(\operatorname{Var}/S)[\mathbb{L}^{-1}]\).
We write \(k\) for the point as a base. On \(\mathcal{M}_k\) let
\(F^p\) be the subgroup generated by \([V]\mathbb{L}^{-j}\) with
\(\dim V-j\leq-p\), for \(j\in\mathbb{Z}\).

\begin{lemma}[Detecting top dimension]\label{lem:topdim}
Let \(V\) be a nonempty constructible set of dimension \(r\).
For any integer \(j\) and positive integer \(b\) one has
\[
       b[V]\mathbb{L}^{-j}\in
           F^{j-r}\mathcal{M}_k\setminus F^{j-r+1}\mathcal{M}_k .
\]
\end{lemma}
\begin{proof}
Replacing \(V\) by \(b\) disjoint copies reduces to \(b=1\).
A stratification gives the inclusion. If the class lay in the next
subgroup, clearing denominators, including a possible further power
required by localization, would give an equality
\[
        [V\times\mathbb{A}^m]=\sum_i a_i [W_i]
         \quad\text{in }K_0(\operatorname{Var}/k),
         \qquad \dim W_i<r+m ,
\]
for \(m\geq0\) and \(a_i\in\mathbb{Z}\). This equality uses only
finitely many isomorphisms and scissors relations. Write \(V\)
as a disjoint union of locally closed pieces and spread this entire
finite diagram out over a subring of \(k\) finitely generated over
its prime ring. The equations for isomorphisms and their inverses
descend after localization. Closed immersions and their complements
give the same scissors relations on each fiber, taking reductions
if necessary. By constructibility of fiber dimension we may shrink
the base so that the largest dimension on the left is still \(r+m\)
and the bounds on the right persist.

Choose a closed point of this base, with residue field \(\mathbb{F}_q\).
Count points over \(\mathbb{F}_{q^a}\). For \(a\) divisible by a
fixed positive integer all geometric components of maximal dimension
are defined over that field. The Lang--Weil estimates \cite{LW}
then give a strictly positive limit for the count on the left
divided by \(q^{a(r+m)}\) as \(a\) tends to infinity through such
multiples. Each term on the right has limit zero after this division.
This contradiction proves the assertion.
\end{proof}

\begin{theorem}[Reconstruction]\label{thm:reconstruct}
For a cylinder \(A\subset J_\infty(X)\), either of the following sets of
data determines its classical volume.
\begin{enumerate}
\item The ambient \(X\) with its jet projections, a Boolean expression
for \(A\) in finitely many closed cylinders \(F\), and their maps
\(\rho_F\) on limits with source identified with
\(\mu_{X,\infty}^{\mathrm{cat}}(J_\infty(X))\).
\item The integers \(d,n\) with \(n\) a defining level, and the
traces of the pieces of a finite disjoint smooth affine
stratification of \(\pi_n(A)\).
\end{enumerate}
At any defining level the volume is
\[
 \mu_X(A)=[\pi_n(A)]\mathbb{L}^{-(n+1)d}\in\mathcal{M}_k.
\]
It is finitely additive on disjoint cylinders and multiplicative
under exterior products.
\end{theorem}

In the first description take every finite extension \(L/k\).
It is separable since \(k\) is perfect, so \(\operatorname{Spec}L\)
is an allowed smooth parameter. An arc \(\gamma\in J_\infty(X)(L)\)
gives a \emph{Dirac section} \(\delta_\gamma\) of \(\mu_{X,\infty}^{\mathrm{cat}}(J_\infty(X))\) on this
parameter. Its term at \(n\) is the structure sheaf of the graph of
\(\pi_n\gamma\) in \(\operatorname{Spec}L\times_k J_n(X)\), perfect
by smoothness. Direct image along truncation gives the preceding
graph sheaf, coherently under composition.

\begin{lemma}[Support test]\label{lem:skyscraper}
For each closed cylinder \(F\) and every such \(\gamma\) one has
\[
 \gamma\in F\quad\Longleftrightarrow\quad
 \rho_F(\delta_\gamma)\not\simeq 0 .
\]
These tests distinguish all constructible cylinders in the ambient
arc space.
\end{lemma}
\begin{proof}
If \(\gamma\) lies outside \(F\), every sufficiently high graph
is disjoint from \(\operatorname{Spec}L\times \pi_n(F)\). Pullback along
every smooth probe of \(\pi_n(F)\) vanishes. The space of identifications
with zero is contractible on each probe, giving coherent vanishing
in both limits. If \(\gamma\in F\), project to a defining level and
use \(\pi_n\gamma\colon\operatorname{Spec}L\to \pi_n(F)\) as a probe.
It is finite, and its source is smooth over \(k\). After further
pullback along the diagonal of \(\operatorname{Spec}L\) over \(k\),
the graph sheaf has derived fiber with zeroth cohomology \(L\).
Thus its value on that probe is nonzero, even at a singularity of
\(\pi_n(F)\).

Finally any nonempty difference of constructible cylinders at
a common level contains an arc of this form. Choose a closed point
of the difference at that level and prolong it over its finite
residue field extension. This detects inequality of cylinders without
requiring that the \(k\)-rational arcs detect it.
\end{proof}

The second description uses a specified trivialization. Let
\(\eta_B\colon\Pi_k(B)\to \mathrm{EKGL}_k\) be the unit pulled back from the
point. For an arrow \(\epsilon\) to \(\mathrm{EKGL}_k\) write
\[
 \operatorname{fib}_{1}(\epsilon)(B)=\operatorname{Map}_{\operatorname{CatSH}(k)_{/\mathrm{EKGL}_k}}(\eta_B,\epsilon).
\]
This is the homotopy fiber of the map on sections over the chosen
unit. We use ordinary morphisms of smooth affine tests here, since
finite transfers can change the underlying unit complex.

\begin{lemma}[Unit fiber]\label{lem:unit}
For \(W\) smooth affine there is a natural equivalence
\[
 \operatorname{fib}_{1}(\epsilon_W)(B)\simeq\operatorname{Hom}_k(B,W)
\]
with a discrete space on the right.
\end{lemma}
\begin{proof}
Let \(B=\operatorname{Spec}L\) and \(W=\operatorname{Spec}R\).
By Theorems~\ref{thm:framed} and~\ref{thm:kernels} the trace
forgets the \(R\)-action. On the identified underlying complex \(L\),
the space of actions is the space of associative \(L\)-algebra maps
\[
 L\otimes_k R\longrightarrow\mathrm{R}\operatorname{End}_L(L)\simeq L.
\]
The domain is connective and the target discrete, so these are
ordinary \(k\)-algebra maps \(R\to L\), with no higher choices.
Every such action gives the structure sheaf of a graph. This sheaf
is perfect on \(B\times W\) and its support projects isomorphically
to \(B\). The trivialization removes scalar automorphisms and
pullback in \(B\) pulls back the graph.
\end{proof}

\begin{corollary}\label{cor:arctrace}
If \(N\) is a defining level of \(A\) and \(\pi_N(A)\) is smooth affine, the compatible traces \(\epsilon_{A,n}\) define
\(\epsilon_{A,\infty}\colon\mu_{X,\infty}^{\mathrm{cat}}(A)\to\mathrm{EKGL}_k\) with
\[
 \operatorname{fib}_{1}(\epsilon_{A,\infty})(B)\simeq\lim_{n\geq N}\operatorname{Hom}_k(B,\pi_n(A)).
\]
\end{corollary}
\begin{proof}
All subsequent stages are smooth affine. Composition of direct
images gives compatibility of the traces, and the indexing category
has contractible nerve, so their limit over \(\mathrm{EKGL}_k\) has underlying
object \(\mu_{X,\infty}^{\mathrm{cat}}(A)\). Apply Lemma~\ref{lem:unit} and observe
that direct image takes each graph to the graph of the truncated
family with its trivialization.
\end{proof}

In particular, one can mark just the relation of agreement modulo
\(t^{n+1}\) on this functor, together with its index \(n\geq N\).
The objectwise quotient is represented by \(\pi_n(A)\), since a family over
an affine test lifts through every higher torsor.

\begin{proposition}[Geometric scissors]\label{prop:scissors}
The group \(K_0(\operatorname{Var}/S)\) is presented by smooth
affine traces with a map from their represented unit fiber to \(S\).
Identify isomorphic represented varieties over \(S\). Impose
\[
 [\epsilon_W]=\sum_i[\epsilon_{W_i}]
\]
for finite families of arrows \(\epsilon_{W_i}\to\epsilon_W\) in
\(\operatorname{CatSH}(k)_{/\mathrm{EKGL}_k}\) whose maps on unit fibers are over \(S\) and
induce a piecewise isomorphism \(\coprod_i W_i\to W\), meaning an
isomorphism on corresponding pieces of finite locally closed
partitions.
\end{proposition}
\begin{proof}
By Yoneda the induced maps between unit fibers are morphisms of
varieties. Conversely every morphism of smooth affines gives such a
map of traces by direct image. Indeed the support is finite over
the affine parameter by properness and affineness. Restriction of
scalars preserves coherence on this support, and the target product
is regular. Theorem~\ref{thm:kernels} applies and the resulting map
acts on graphs by composition. Scissors on the indicated partitions
give the desired relation over \(S\). Over \(\mathbb{C}\) bijectivity
on complex points suffices by \cite[Lemma~2.8]{Br}. In characteristic
\(p>0\) the morphism \(x\mapsto x^p\) of the affine line is bijective
on geometric points and fails to be an isomorphism on any dense open,
as seen on function fields.

In the other direction, every nonempty variety over a perfect field
contains a dense smooth affine open. Successively removing such opens
gives a finite partition into smooth affines. For a variety over \(S\),
take the sum of their symbols with the induced maps to \(S\). A common smooth affine refinement gives
the same sum by the stated relations. Refining along a closed subset
proves additivity. This construction inverts passage to the unit
fiber, and stratifying reduced fiber products computes multiplication.
\end{proof}

\begin{proof}[Proof of Theorem~\ref{thm:reconstruct}]
In the ambient presentation Lemma~\ref{lem:skyscraper} and the
Boolean expression determine the membership of every arc over
every finite extension of \(k\). These data specify a unique
cylinder. At a defining level its constructible locus is determined
by its closed points. Equivalently one can take any level where
membership depends only on that jet and the resulting locus is
constructible. The support test then guarantees that the resulting
cylinder agrees on all scheme points.
In the trace presentation Lemma~\ref{lem:unit} recovers the
individual varieties by Yoneda. Proposition~\ref{prop:scissors}
now gives \([\pi_n(A)]\) in either case.

Partitioning into trivializing pieces for the next torsor gives
\([\pi_{n+1}(A)]=\mathbb{L}^d[\pi_n(A)]\). The normalization in the theorem
cancels this factor and gives the full arc space of \(\mathbb{A}^d\)
volume one. At a common level scissors give additivity, and jets
commute with products while ambient dimensions add.
\end{proof}

Thus the quotient used here imposes relations on represented
geometry. It requires no calculation of a Grothendieck group of
categorical spectra. For example arcs centered in \(Z\subset X\)
constructible have volume \([Z]\mathbb{L}^{-d}\). For the closed
conditions \(\operatorname{ord}_t\mathfrak{a}\geq m\), successive
differences compute the volumes of the exact contact orders.

\subsection{What survives a change of indices?}

\begin{proposition}\label{prop:shift}
Even on a fixed affine line the volume cannot be recovered from the
equivalence class of the limit with its trace, or from the pro-object
of traces.
\end{proposition}
\begin{proof}
For \(m\geq0\) write \(A^{(m)}\) for the cylinder given on extension
fields by \(A^{(m)}(L)=t^mL[[t]]\). Multiplication by \(t^m\)
identifies \(\pi_n(A^{(0)})\) with \(\pi_{n+m}(A^{(m)})\), compatibly with
truncations and maps to the point. Passing to a cofinal tail thus
identifies both the pro-objects and their limits over \(\mathrm{EKGL}_k\).
The \(n+1\) free coefficients in this common variety give
\[
 \mu_{\mathbb{A}^1}(A^{(m)})
    =\mathbb{L}^{n+1}\mathbb{L}^{-(n+m+1)}=\mathbb{L}^{-m}.
\]
Lemma~\ref{lem:topdim} applied to the point puts this class in
\(F^m\setminus F^{m+1}\). Distinct values of \(m\) therefore give
distinct classes even in the dimension completion.
\end{proof}

Any group-valued invariant of the limits satisfying closed--open
additivity would therefore give zero on \(A^{(0)}\setminus A^{(1)}\), of volume
\(1-\mathbb{L}^{-1}\). More generally the trace limits on the layers
\(A^{(m)}\setminus A^{(m+1)}\) all agree, while their contributions with
weight \(\mathbb{L}^{-s\operatorname{ord}_t x}\), for integers
\(s\geq0\), are
\((1-\mathbb{L}^{-1})\mathbb{L}^{-(s+1)m}\).
Even on numbered towers a filtration by full subcategories closed
under retracts must be used with care. Each \(\mu_{\mathbb{A}^1,\bullet}^{\mathrm{cat}}(A^{(m)})\)
contains the constant tower on \(\mathrm{EKGL}_k\) as a retract by the zero
section and trace. Placing these towers arbitrarily deep in such a
filtration places \(\mathrm{EKGL}_k\) in every step as well.

\begin{example}[Equivariant interleaving]\label{ex:equivariant}
The rotation group scheme detects the shift on the line as we
show below. On the plane even the full group of invertible changes of parameter
can fail to distinguish two limits. Take
\[
 U=\{\operatorname{ord}_t x=1\},\qquad
 V=\{\operatorname{ord}_t x=1,\ y_0=0\}.
\]
For every \(n\geq1\) form
\[
 \begin{gathered}
 \pi_{n+1}(V)\xrightarrow{g_n}\pi_n(U)\xrightarrow{f_n}\pi_n(V),\\
 g_n(x,y)=(x,y/x)\bmod t^{n+1},\qquad
 f_n(x,y)=(x,xy)\bmod t^{n+1}.
 \end{gathered}
\]
Division first cancels \(t\) and then inverts \(x/t\), whose constant
coefficient is a unit. This accounts for the extra input coefficient
of \(g_n\). Both maps are trivial affine-line bundles. For \(f_n\)
one recovers all input coordinates except \(y_n\) by division, and
for \(g_n\) choosing \(x_{n+1}\) recovers the input by multiplication.
The composites \(f_ng_n\) and \(g_nf_{n+1}\) are truncations.
All formulas commute with invertible substitutions, including the
division because its answer is unique to the indicated precision.

Direct images form one alternating tower of traces whose two
cofinal subsequences give the original towers. Their limits agree
equivariantly. Counting the free \(y_0\) on \(U\) gives
\[
 \mu_{\mathbb{A}^2}(U)=(\mathbb{L}-1)\mathbb{L}^{-2},\qquad
 \mu_{\mathbb{A}^2}(V)=(\mathbb{L}-1)\mathbb{L}^{-3}.
\]
Here \(f_n\) comes from the chart \((x,y)\mapsto(x,xy)\) of the
plane blowup, whose Jacobian has order one on \(U\).
\end{example}

\subsection{Reconstructing the indices by rotation}\label{sec:rotation}

In the preceding example the condition \(x_1\neq0\) excludes the
limit of a rotating jet as the rotation parameter tends to zero.
Allowing that limit gives a way to read jet order from functions.

\begin{proposition}\label{prop:rotation}
Let \(X\) be smooth affine and \(A\) a cylinder of defining level \(N\). Suppose \(\pi_N(A)\subset J_N(X)\) is smooth,
closed and invariant under the group scheme \(\mathbb{G}_m\) acting
by \(t\mapsto ct\). The trace \(\epsilon_{A,\infty}\) with the induced
\(\mathbb{G}_m\)-action on its unit fiber determines \(\pi_n(A)\) as
an abstract variety for every \(n\ge N\). Together with \(d\)
it determines \(\mu_X(A)\).
\end{proposition}
\begin{proof}
Put \(H=\operatorname{fib}_{1}(\epsilon_{A,\infty})\). Direct image under rotation induces the
action by substitution on families in Corollary~\ref{cor:arctrace}.
In the algebra of natural functions \(H\to\mathbb{A}^1\) on smooth
affine tests, let \(P_i\) consist of those satisfying
\(a(c\cdot p)=c^ia(p)\) for every smooth affine \(B\), every
\(c\in\Gamma(B,\mathcal{O}_B)^\times\), and every \(p\in H(B)\).
Thus we use the action on families, which is stronger over finite
fields than the action of the group of \(k\)-points. We claim that,
via truncation,
\[
 S_n=k[P_0,\ldots,P_n]=\Gamma(\pi_n(A),\mathcal{O}_{\pi_n(A)})
 \qquad(n\geq N).
\]
Surjectivity on affine tests embeds the right side in the algebra of
natural functions. The jet coefficients of generators of \(k[X]\)
have weights \(0,\ldots,n\) and generate \(k[J_n(X)]\), hence also the
closed quotient \(k[\pi_n(A)]\).

For the converse consider \(p,q\in H(B)\) with the same \(n\)-jet.
Replace \(t\) by \(ut\), now with \(u\) indeterminate. The families
\(p(u),q(u)\) belong to \(H(B\times\mathbb{A}^1)\) by closedness and
schematic density of \(B\times\mathbb{G}_m\) in \(B\times\mathbb{A}^1\). They have a
common map to \(\pi_n(A)\) and agree at every higher level after reduction
modulo \(u^{n+1}\).

To use this congruence on smooth tests, choose sections of all the
higher truncation torsors over their affine bases. Over \(\pi_n(A)\) this
identifies the tail with a product of copies of the tangent bundle
pulled back from the center. In each copy the difference
\(q(u)-p(u)\) is divisible by \(u^{n+1}\). Indeed the sections agree
on that thickening and the modules of sections are projective.
Add to \(p(u)\) the tuple of divided differences multiplied by a
second indeterminate \(z\). This gives a family over
\(B\times\mathbb{A}^2\) specializing to \(p(u)\) at \(z=0\) and to
\(q(u)\) at \(z=u^{n+1}\).

Naturality now gives, for \(a\in P_i\),
\[
 a(q(u))-a(p(u))=u^i\big(a(q)-a(p)\big)
       \in u^{n+1}\Gamma(B,\mathcal{O}_B)[u].
\]
Divisibility follows by the two specializations of a polynomial in
\(z\), and equality follows by taking the unit \(u\) on
\(B\times\mathbb{G}_m\) and using injectivity of localization
at the indeterminate \(u\). Thus \(a(q)=a(p)\) for \(0\leq i\leq n\). Such a function
descends to \(\pi_n(A)\) by objectwise surjectivity and is regular by
Yoneda, since \(\pi_n(A)\) itself is smooth affine. This proves the
claim and recovers the volume as the eventual value of
\([\operatorname{Spec}S_n]\mathbb{L}^{-(n+1)d}\).
\end{proof}

For \(A^{(m)}\) on the line one obtains
\(S_n=k[x_m,\ldots,x_n]\) for \(n\geq m\). The first available
coefficient has weight \(m\), exactly the shift lost in
Proposition~\ref{prop:shift}.

\subsection{Comparison with geometric motives}\label{sec:compactcomparison}

A different loss of information can occur even when the level is
known. For this comparison specialize to \(k=\mathbb{C}\) and work
in rigid geometric motives with rational coefficients, with compactly supported motive \(M^c_{\mathrm{gm}}\)
and \(\Lambda=\mathbf{1}(1)[2]\). For a locally closed cylinder put
\[
 Z(A)=\Lambda^{\otimes (n+1)d}\otimes M^c_{\mathrm{gm}}(\pi_n(A))^\vee .
\]
The affine bundle formula tensors the compact motive by
\(\Lambda^{\otimes d}\) at each step. Duality cancels the extra
twist in \(Z(A)\), as in \cite[Lemma~3.10 and Definition~3.11]{Za}.
By localization, the image of \(\mu_X(A)\) under compact motive
realization is therefore
\[
 [Z(A)^\vee]=[M^c_{\mathrm{gm}}(\pi_n(A))]\,[\Lambda]^{-(n+1)d}.
\]
This comparison uses a finite stage and duality in geometric motives.
It is independent of the construction of the limit of \(\mathrm{EKGL}_k\)-cochains.

\begin{example}[Isogenous cubics]\label{ex:elliptic}
Take an elliptic curve \(E\) with \(\operatorname{End}(E)=\mathbb{Z}\)
and quotient it by a subgroup of prime order to obtain \(E'\).
An isomorphism back to \(E\), adjusted by translation, would give
an endomorphism of prime degree, whereas multiplication by an integer
has square degree. Embed both curves as smooth plane cubics.
The cylinders in \(J_\infty(\mathbb{P}^2)\) centered on them have
isomorphic \(Z\). Indeed the middle summands of their rational
Chow motives agree by isogeny \cite[Corollary~3.4]{Sc}, and the two
remaining summands are the unit and the Tate motive.

Their volumes \([E]\mathbb{L}^{-2}\) and \([E']\mathbb{L}^{-2}\)
differ even after dimension completion. Multiply by \(\mathbb{L}^2\)
and apply the weight-one component of Efimov's split integral Hodge
realization. It distinguishes the two classes by
\cite[Theorem~3.1(1)]{Ef}. To see that this test survives completion,
first express each class \([W]\) as a signed sum of classes of
smooth projective varieties of dimension at most \(\dim W\).
Stratify \(W\) into smooth affine pieces, compactify each in a
smooth projective variety by resolution, subtract the boundary and
induct on dimension. For \(V\) smooth projective the weights of
its integral cohomology modulo torsion, twisted by \(j\), are bounded
above by \(2(\dim V-j)\). The weight-one test thus kills the entire
subgroup generated by classes of virtual dimension at most zero and
factors through a finite filtration quotient.
\end{example}

\section{Birational jets and the delay of inversion}\label{sec:jets}

Let \(k\) be a perfect field and \(h\colon Y\to X\) a proper birational
morphism between smooth irreducible \(k\)-varieties of dimension \(d\).
Write \(J_n(h)\) for the induced map of jets and \(J_\infty(h)\) for the map of arcs. We use all scheme points of the jet spaces,
including their generic points.

How large is the space of lifts of a target \(n\)-jet? How many
additional target coefficients determine a single source \(n\)-jet?
At finite Jacobian order and sufficiently high levels the first
answer is a sum of exponents of \(dh\), the second their maximum.

Pull the tangent map back along an arc \(\eta\) over a field \(K\)
containing \(k\). In bases over \(R=K[[t]]\) its matrix has Smith form
\[
 H_\eta\sim\operatorname{diag}(t^{\lambda_1},\ldots,t^{\lambda_d}),
 \qquad 0\le\lambda_1\le\cdots\le\lambda_d\le\infty,
 \qquad t^\infty=0.
\]
Write \(\operatorname{Jac}_h\) for the ideal locally generated by the
determinant. Set \(\operatorname{ord}_\eta(\mathfrak{a})=\operatorname{ord}_t(\eta^*\mathfrak{a})\) for the order of an ideal along the arc. For nonnegative integers \(q,r\) put
\[
 \begin{aligned}
 e(\eta)&=\operatorname{ord}_\eta(\operatorname{Jac}_h)
            =\sum_i\lambda_i, &
 d_q(\eta)&=\sum_i\min(q,\lambda_i),\\
 E_e&=\{\eta\mid e(\eta)=e\},&
 U_r&=\{\eta\mid e(\eta)\le r\}.
 \end{aligned}
\]
For \(q\ge1\), \(d_q\) is the dimension over \(K\) of the cokernel
of \(H_\eta\) modulo \(t^q\). The sequence starts at \(d_0=0\) and
increases to \(e(\eta)\). At finite order it first reaches that value at
\(\lambda_{\max}(dh_\eta)=\max_i\lambda_i\), with value zero for the empty list. We write \(\lambda_{\max}\) on any fixed Smith stratum.

\subsection{Surjectivity and agreement of lifts}

Fix a dense open \(O\subset X\) over which \(h\) is an isomorphism.
The first step is to extend a jet without enlarging its residue
field. This will rule out a purely inseparable ambiguity when we
pass from fibers to families.

\begin{lemma}[Prolongation over the given field]\label{lem:prolongfield}
For any extension \(K/k\), every \(K\)-valued jet on a smooth
irreducible \(k\)-variety extends to a \(K[[t]]\)-arc with generic
point in any prescribed dense open. In particular
\[
                  J_n(h)\colon J_n(Y)(K)\longrightarrow J_n(X)(K)
                  \quad\text{is surjective for every }n\ge0.
\]
\end{lemma}

\begin{proof}
In formal coordinates at the center after extending scalars to \(K\),
let \(w(t)\) represent one prolongation of the \(n\)-jet. Choose a
nonzero local equation \(f\) vanishing on the complement of the
dense open. Such an equation exists because the open remains dense
on each component after field extension. Translation by \(w(t)\)
is invertible in the completed ring, so
\[
     f(w(t)+z)=\sum_{\alpha}c_\alpha(t)z^\alpha\ne0 .
\]
Let \(\beta\) be the lexicographically least exponent with
\(c_\beta\ne0\) and put \(b=\operatorname{ord}_t c_\beta\).
Starting with the last coordinate and proceeding backwards, choose
integers
\[
          a_i\ge n+1,\qquad a_i>b+\sum_{j>i}a_j\beta_j .
\]
At the first coordinate where another exponent differs from \(\beta\)
it is larger. Hence after \(z_i=t^{a_i}\) its term has order strictly
greater than \(b+\sum_i a_i\beta_i\). The resulting arc has the desired
generic point. This argument works even for finite \(K\).

Apply the construction on \(X\) with open \(O\). The generic point
of the resulting arc lifts uniquely, and properness extends that
lift over \(K[[t]]\). Truncation proves surjectivity.
\end{proof}

We will use the following elementary consequence of Noetherian
induction. Suppose a projection of a constructible graph to its
constructible base has one geometric point in each fiber and a
point over the residue field of each base point. It is then
piecewise an isomorphism on reduced strata. Indeed, over the generic
point of each irreducible piece the rational lift spreads out to
a section on a dense open. Shrink so that its graph belongs to
the given constructible graph. Uniqueness on geometric points
identifies the two graphs there with their reduced structures.
Induct on the complement. Geometric bijectivity alone would allow
a purely inseparable extension of function fields.

The following is the smooth-target form of the jet lemma of
Denef and Loeser \cite[Lemma 3.4]{DL}. We give the argument over
our field \(k\).

\begin{theorem}[Birational jet lemma]\label{thm:jet}
Let \(e<\infty\) and \(n\ge2e\). Every geometric fiber of \(J_n(h)\)
meeting \(\pi_n(E_e)\) lies in \(\pi_n(E_e)\), and all its points have the
same truncation in \(J_{n-e}(Y)\). There is a finite partition of
\(J_n(h)(\pi_n(E_e))\) into smooth irreducible locally closed varieties \(S\)
over which
\[
             (J_n(h)^{-1}(S))_{\mathrm{red}}\simeq S\times\mathbb{A}^e
             \quad\text{over }S .
\]
\end{theorem}

\begin{proof}
Take \(y\in\pi_n(E_e)\) and a second lift \(z\) of \(J_n(h)(y)\) over a
common field. Extend \(z\) to an arc generically in \(h^{-1}O\), with
image \(x\). Starting from any arc \(w\) extending \(y\), we construct
an exact lift of \(x\) by successive corrections in formal coordinates.

If \(x-h(w)\in t^qR^d\) for \(q\ge n+1\), solve
\[
               H_w\delta=x-h(w)
\]
over the fraction field. The adjugate formula puts \(\delta\) in
\(t^{q-e}R^d\). Since \(q-e>e\), the determinant still has order \(e\)
at \(w+\delta\). The expansion modulo the square of the correction
ideal gives a new error in
\(t^{2(q-e)}R^d\), and \(2(q-e)>q\). The iteration converges to a lift
congruent to \(y\) modulo \(t^{n+1-e}\). Its generic point is forced by
the isomorphism over \(O\). Separatedness identifies this lift with
the chosen extension of \(z\). Agreement through degree \(n-e\ge e\)
also gives the order assertion.

Consider the constructible image of \((J_n(h),\pi^Y_{n,n-e})\) on
\(\pi_n(E_e)\). The first coordinate determines the second on
geometric points. By Lemma~\ref{lem:prolongfield} each target jet
has a lift over its own residue field, necessarily of order \(e\)
on this image. Thus the graph argument above makes the common
lower jet regular on a finite partition. For \(e=0\) this suffices.

For \(e>0\), the ideal \((t^{n+1-e})/(t^{n+1})\) is square-zero.
Over each piece the extensions of the common lower jet and of its
image form two torsors under vector bundles of rank \(de\).
The map between them is affine linear with linear part \(H_w\)
modulo \(t^e\), of corank \(d_e=e\). Constant rank on a reduced base
makes the kernel and image vector bundles, as one sees by inverting
a maximal nonzero minor. The given target jet defines a section of
the affine image because it does so on geometric points and the
base is reduced. Its preimages form a torsor under the kernel.
This describes the reduced inverse image, since the lower-jet
identity holds on every geometric point of that reduction.
Trivialize the torsor locally and refine into smooth irreducible
pieces, using perfectness of \(k\) for the last step.
\end{proof}

\subsection{Reading the elementary divisors from cochains}

Incidence among closed cylinders detects all exponents, including
infinite ones. At bounded order, sheaves of length two also identify
the subspace of liftable tangent vectors.

Retain the closed restrictions under each ambient
tower, the levels of definition, and the graphs and projections for
\(J_n(h)\). A morphism from \(\rho_F\) to \(\rho_G\) under the ambient
tower exists precisely when \(G\subseteq F\). Restriction gives one
implication and Lemma~\ref{lem:skyscraper} gives the other, using
all finite extensions of \(k\). This order
determines finite unions and irreducibility. For an irreducible closed
cylinder the codimension is the maximal length of a strict chain of
irreducible closed cylinders from it to the ambient space. Indeed a
finite chain can be read at one common level, and a chain realizing
the codimension at a defining level lifts to cylinders. Affine bundle
truncations preserve irreducibility and codimension. For a reducible
cylinder take the minimum over its components.

\begin{proposition}[Incidence test]\label{prop:incidencesmith}
For a geometric arc \(\eta\) over an algebraically closed extension
\(\Omega/k\) and \(q\ge1\), work over \(\Omega\) and put
\(B=\pi_{q-1}^{-1}(\pi_{q-1}\eta)\). Then
\[
 d_q(\eta)=\max_F\big(c_X(F)-c_Y(B)\big),\qquad
 d_q(\eta)-d_{q-1}(\eta)=\#\{i\mid\lambda_i\ge q\},
\]
where \(F\) ranges over closed cylinders defined at level \(2q-1\)
and containing \(J_\infty(h)(B)\). The ranks at every scheme point are
determined by the incidences over \(k\).
\end{proposition}

\begin{proof}
The graph at level \(2q-1\), restricted over \(\pi_{2q-1}(B)\), must lie
over \(\pi_{2q-1}(F)\) under the other projection. This expresses the
containment entirely in the marked order. The fiber \(\pi_{2q-1}(B)\)
is an affine space of dimension \(dq\). Its map to the corresponding
target fiber is affine linear since \((t^q)/(t^{2q})\) is square-zero.
The image is a closed affine subspace of dimension \(dq-d_q(\eta)\).
It defines the smallest eligible \(F\), of codimension \(dq+d_q(\eta)\),
whereas \(c_Y(B)=dq\). The second formula follows by differencing
the summands of \(d_q\).

To compute over \(k\), first fix a closed point of \(J_{q-1}(Y)\).
Its residue extension is finite separable. After passing to an
algebraic closure the cylinder above it is a finite union of
conjugate cylinders of the form \(B\). The corresponding affine
images at level \(2q-1\) have the same dimension and their union
descends to a closed subset over \(k\). The same codimension
calculation thus recovers \(d_q\) at every closed point.
The loci \(d_q\ge j\) on \(J_{q-1}(Y)\) are closed by the minors of
the tangent map on the length-\(q\) disk. Their closed points
determine them at all scheme points.
\end{proof}

Thus \(e(\eta)\ge q\) exactly when \(d_q(\eta)\ge q\). Positive
exponents \(1,3\) give \(d_q=0,2,3,4,4,\ldots\) starting at \(q=0\).

\begin{lemma}[Direct image on proper supports]\label{lem:boundedpush}
Let \(f\colon V\to W\) be a morphism between smooth varieties. Suppose
no geometric fiber contains a positive-dimensional closed subvariety
proper over the geometric residue field. Then supported direct image
defines \(f_*\colon \mathrm{EKGL}_{c,k}(V)\to \mathrm{EKGL}_{c,k}(W)\). Such morphisms are closed under
composition. Their direct images compose and commute with extension
by zero for an open in the target and its inverse image.
\end{lemma}

\begin{proof}
On a smooth affine parameter \(B\), let \(P\) be a complex as in
Theorem~\ref{thm:represent}. A closed support for its cohomology
sheaves, thickened as necessary, is proper over \(B\). Its map to
\(B\times W\) is proper by separatedness. Each geometric fiber is
a proper closed subscheme of a geometric fiber of \(f\), hence
zero-dimensional or empty. The map of supports is therefore finite.
Pushforward is exact and faithful on sheaves on this support, and
its image has support proper over \(B\). For the last assertion one
can use descent of universal closedness along the proper surjection
onto the image. Coherence and regularity of \(B\times W\) now give
a connective perfect output. Changes of parameter give Tor-independent
product squares over \(k\). Theorem~\ref{thm:kernels} thus supplies
the map on cochains with its kernel compatibilities.

A closed subvariety of a geometric fiber of a composite, proper over
the residue field, has proper image in the second fiber. That image
is finite, and each fiber over it is finite by the first map's
hypothesis. The compatibilities follow by composition on supports.
\end{proof}

For \(n\ge2r\) the nonempty geometric fibers of
\(\pi_n(U_r)\to J_n(X)\) have affine-space reductions by
Theorem~\ref{thm:jet}. The lemma gives a morphism of numbered towers
\begin{equation}\label{eq:boundedtrace}
       \Theta_{h,r}\colon\mu_{Y,\bullet}^{\mathrm{cat}}(U_r)\longrightarrow
                              \mu_{X,\bullet}^{\mathrm{cat}}(J_\infty(X)).
\end{equation}
Composition with truncation gives the transition identities.
For increasing \(r\) the maps agree under open extension on the
common tail.

\begin{proposition}[Dual numbers]\label{prop:dualtest}
Take \(y\in\pi_n(E_e)(L)\) for a finite extension \(L/k\), write
\(x=J_n(h)(y)\), and suppose \(e\le r\) and \(n\ge2r\).
Take tangent spaces over \(L\) and put \(R_{n,L}=L[t]/(t^{n+1})\).
For \(0\ne v\in T_xJ_n(X)\) let \(Z_v\subset J_n(X)_L\) be
the embedded dual numbers in direction \(v\). Put \(0\in L_x\)
and include \(v\ne0\) in \(L_x\) exactly when \(\mathcal{O}_{Z_v}\)
lies in the image of \eqref{eq:boundedtrace} on components of
sections on \(\operatorname{Spec}L\) at level \(n\). Then
\[
        L_x=\operatorname{im}(dJ_n(h))_y,\qquad
        T_xJ_n(X)/L_x\simeq\bigoplus_i R_{n,L}/(t^{\lambda_i}).
\]
The module action uses the chosen jet parameter. The tests for all
such \(L\) determine the image of the differential on geometric
fibers.
\end{proposition}

\begin{proof}
Since \(k\) is perfect, \(\operatorname{Spec}L\) is a smooth test.
We work on the products with this test. For \(f\) as in
Lemma~\ref{lem:boundedpush} and a finite local
subscheme \(Z\subset W\), a lift \(Z\to V\) gives \(\mathcal{O}_Z\)
as a direct image by pushing its structure sheaf along the lift.
Conversely, an input with output \(\mathcal{O}_Z\) is a sheaf by
exactness and faithfulness on its support. That support is finite
over the point underlying \(Z\). It has only one point, since a
decomposition would give a nontrivial idempotent in the local ring
\(\operatorname{End}_W(\mathcal{O}_Z)=\Gamma(Z,\mathcal{O}_Z)\).
Choose an affine neighborhood of the support over an affine
neighborhood of \(Z\). Functions on the former act on the sheaf
and hence on \(\mathcal{O}_Z\), compatibly with functions from the
latter. The resulting ring homomorphism gives a lift over \(W\).

It follows that \(L_x\) is the union of the tangent images at the
lifts of \(x\). All lifts have the same center. In common coordinates
the matrices of their tangent maps agree modulo \(t^e\) by
Theorem~\ref{thm:jet}, and all images contain \(t^eR_{n,L}^d\) by the
adjugate identity. Thus the images coincide. Applying Smith form to
any prolongation of \(y\) gives the stated quotient. Finally the
image of the differential in \(J_n(h)^*T(J_n(X))\) over \(\pi_n(U_r)\) is
constructible by stratification by rank. Membership of an \(L\)-vector
in a linear image can be checked over \(L\) itself. Thus the tests
determine all closed points of this constructible subset, hence the
subset and its geometric fibers.
\end{proof}

For the plane blowup \(h(u,v)=(u,uv)\) at \((u,v)=(t,0)\), the
second component of a liftable tangent vector belongs to \(tR_n\).
The deformation \((t,\varepsilon)\) gives compatible length-two
sheaves under truncation which fail the test at every \(n\ge2\).

\subsection{How many target coefficients determine a source jet?}

Fix \(N\ge2e\). Refine the partition in Theorem~\ref{thm:jet} so that
the Smith exponents are constant above each piece. Indeed the ranks
modulo \(t^j\), \(1\le j\le e\), are constructible and are constant
on each fiber by agreement of lifts. They determine the exponents.
Fix a nonempty piece \(S\subset J_N(X)\). For \(n\ge N\) put
\[
 S_n=(\pi^X_{n,N})^{-1}S,\qquad
 V_n=(J_n(h)^{-1}(S_n))_{\mathrm{red}},\qquad
 f_n=J_n(h)|_{V_n}\colon V_n\to S_n .
\]
Smooth truncation identifies \(V_n\) with the inverse image of
\(V_N\) in \(J_n(Y)\), so \(V_n\) and \(S_n\) are smooth irreducible.
For \(m\ge n\) record the lower source jet together with the entire
target jet by taking the image
\[
 P_{h;n,m}=\operatorname{im}\big(
   V_m\xrightarrow{(\pi^Y_{m,n},f_m)} V_n\times_{S_n}S_m\big).
\]
Initially we regard this as a constructible set.

\begin{theorem}[Optimal delay]\label{thm:delay}
Write \(m=n+a\) with \(a\ge0\). Over each point of \(S_m\), the
possible source \(n\)-jets form an affine space over its residue
field of dimension
\[
            b(a)=\sum_i\max(\lambda_i-a,0)=e-d_a.
\]
For \(\lambda_{\max}\le a\le n+1\), \(P_{h;n,m}\) is a torsor over \(V_n\) under
a vector bundle of rank \(da-e\), and its projection to \(S_m\) is
an isomorphism. The least \(a\) for which there exists a morphism
\[
 G_{n,a}\colon \mathrm{EKGL}_{c,k}(S_m)\longrightarrow \mathrm{EKGL}_{c,k}(V_n),\qquad
 G_{n,a}(f_m)_*\simeq(\pi^Y_{m,n})_*,
\]
is \(\lambda_{\max}\). At this delay the map can be chosen so that also
\((f_n)_*G_{n,\lambda_{\max}}\simeq(\pi^X_{n+\lambda_{\max},n})_*\).
\end{theorem}

\begin{proof}
Choose a lift of the prescribed target \(m\)-jet over its residue
field by Lemma~\ref{lem:prolongfield} and prolong it to an arc
\(\eta\). By Theorem~\ref{thm:jet} every other lift differs in
local coordinates by \(\delta\in t^{m+1-e}R^d\) modulo \(t^{m+1}\).
As \(2(m+1-e)\ge m+1\), its equation is exactly
\[
                        H_\eta\delta=0\bmod t^{m+1}.
\]
Conversely, in Smith coordinates a solution has its \(i\)-th entry
divisible by \(t^{m+1-\lambda_i}\). Thus it satisfies the same
quadratic estimate and gives a lift in \(V_m\). Truncation to degree
\(n\) keeps exactly \(\max(\lambda_i-a,0)\) coefficients in this
entry. Changes of basis over \(R\) respect the truncation. This
proves the dimension formula, including uniqueness for \(a\ge \lambda_{\max}\).

Suppose \(\lambda_{\max}\le a\le n+1\). The ideal \((t^{n+1})/(t^{m+1})\) is
square-zero. Over \(V_n\) the map defining \(P_{h;n,m}\) compares
two extension torsors of rank \(da\). Its linear part has constant
rank \(da-d_a=da-e\). As in the jet lemma, its affine image is a
torsor under the image bundle, with its reduced scheme structure.
This also covers \(a=0\), when \(e=0\).
Projection to \(S_m\) is surjective by Lemma~\ref{lem:prolongfield}
and injective on geometric points by the first calculation. It is
therefore quasi-finite. Its source is integral by the torsor
description. The lift of the generic target jet over its own
function field gives a rational section, so the map is birational.
Zariski's main theorem \cite[Tag 05K0]{St} makes it an open immersion
since \(S_m\) is normal. Surjectivity finishes the proof of the
isomorphism.

The maps \(f_j\) admit direct image by Lemma~\ref{lem:boundedpush}.
For \(a=\lambda_{\max}\) push forward along
\[
            S_{n+\lambda_{\max}}\simeq P_{h;n,n+\lambda_{\max}}\longrightarrow V_n .
\]
Both identities follow by composing the geometric maps. If \(a<\lambda_{\max}\),
choose a closed point of \(S_m\) with residue field \(L\). By the
linear calculation, truncation of the lifts over \(L\) fills an
affine space of positive dimension. Even over a finite field there
are two such lifts with distinct \(n\)-jets. Their skyscrapers on
the test \(\operatorname{Spec}L\) have identical images in \(\mathrm{EKGL}_{c,k}(S_m)\)
and distinct images in \(\mathrm{EKGL}_{c,k}(V_n)\). This excludes the factorization
on components of sections already on this test.
\end{proof}

Put \(A=\pi_N^{-1}S\) and \(B=J_\infty(h)^{-1}(A)\). The maps
\(S_{n+\lambda_{\max}}\to V_n\) commute with truncation by uniqueness of the
lower lift. For \(\lambda_{\max}>0\), alternate their direct images with
\((f_n)_*\) at \(n=N+j\lambda_{\max}\). The even and odd subsequences of this
tower are cofinal in the two original towers. For \(\lambda_{\max}=0\) the
comparison is levelwise. Taking limits and computing the torsor
class give, respectively,
\[
 \mu_{Y,\infty}^{\mathrm{cat}}(B)\simeq\mu_{X,\infty}^{\mathrm{cat}}(A),\qquad
 \mu_X(A)=[V_n]\mathbb{L}^{d\lambda_{\max}-e-(n+\lambda_{\max}+1)d}
                          =\mathbb{L}^{-e}\mu_Y(B).
\]
The charts \((u,v,w)\mapsto(u,uv,uw)\) and
\((u,v,w)\mapsto(u,u^2v,w)\) illustrate the distinction. At
\((t^s,0,0)\) for \(s>0\), their exponent lists are \((0,s,s)\)
and \((0,0,2s)\). They give the same weight and delays \(s\)
and \(2s\), respectively.

\subsection{Composition and variation of order}

Let \(g\colon Z\to Y\) be a second proper birational morphism with
\(Z\) smooth irreducible. Fix exact orders \(e_g\le a\) and \(e_h\le b\),
measuring the latter on the intermediate arc. Put
\(j=n+a\), \(m=j+b\), with \(n\ge2(a+b)\). Use the incidence images
above on these simultaneous order loci. The chain rule gives total
order \(e_g+e_h\). Agreement for \(hg\) through degree \(m-(a+b)\)
therefore fixes both orders on a fiber meeting the locus. Forgetting
the intermediate jet gives a piecewise isomorphism
\[
       P_{g;n,j}\times_{J_j(Y)}P_{h;j,m}
                   \longrightarrow P_{hg;n,m},
\]
with reduced products on locally closed pieces. Indeed the target
\(m\)-jet determines the intermediate \(j\)-jet, which determines
the source \(n\)-jet. For a compatible pair on the left, extend
the intermediate jet in \(J_m(Y)\) over the specified target and lift
it through \(J_m(g)\). Agreement for \(J_j(g)\) forces the prescribed
source \(n\)-jet. Conversely the target \(m\)-jet lifts through
\(J_m(hg)\) over its own residue field, giving the intermediate
jet there. Geometric bijectivity and this residue-field assertion
give the piecewise isomorphism by the graph argument following
Lemma~\ref{lem:prolongfield}. The two
extension ranks add to \(d(m-n)-e_g-e_h\). Forgetting successive
intermediate jets is associative.

Allowing the order to vary can destroy local closedness of the image.
In the plane blowup chart prescribe \(u=s+t,\ v=0\) through degree
\(n\ge1\) and the target \(x=s+t,\ y=b t^{n+1}\) through degree
\(n+1\). A compatible lift exists precisely when \(s v_{n+1}=b\)
is soluble. In the \((s,b)\)-plane this describes \(\{s\ne0\}\)
together with the origin, a dense subset which is not open.
Thus the preceding incidence construction alone gives no single
locally closed test across this boundary.

\subsection{Infinitesimal lifts and bounds on poles}

Theorem~\ref{thm:delay} measures the loss of precision in lifting
jets over fields. Over a nonreduced base a further difficulty arises.
In the blowup chart \((u,v)\mapsto(u,uv)\), the arc \((t,0)\)
lifts to \((t,0)\), but its deformation \((t,\varepsilon)\) over
the dual numbers lifts on the punctured disk to
\((t,\varepsilon/t)\). We ask how large a pole can occur and how
many coefficients of the deformation determine the lift to a given
order.

Let \(L\) be a local Artin \(k\)-algebra with residue field \(k\)
and maximal ideal \(\mathfrak{m}\) satisfying
\(\mathfrak{m}^{s+1}=0\) for some \(s\geq1\).
Write \(L((t))=L[[t]][1/t]\).
Fix an arc \(\eta\in Y(k[[t]])\) of finite Jacobian order \(e\).
In \'{e}tale coordinates about the two centers put \(M=H_\eta=dh_\eta\)
and let \(\lambda_{\max}\) be its largest Smith exponent. Write \(R=k[[t]]\).
Each target coordinate increment \(b\in\mathfrak{m}[[t]]^d\)
specifies a deformation of \(h\eta\) by formal \'{e}taleness of
the coordinates. Since \(h\) is \'{e}tale along the punctured arc,
this deformation has a unique lift over \(L((t))\) reducing to
\(\eta\) there. Write \(u(b)\) for its source coordinate increment.

For the dual numbers the lift of \(\varepsilon b_1\) has increment
\(\varepsilon M^{-1}b_1\). Modulo integral increments the possible
polar parts form the module
\[
 M^{-1}R^d/R^d\xrightarrow{\ \simeq\ }R^d/MR^d,\qquad
 [v]\longmapsto[Mv].
\]
This is an intrinsic comparison of the tangent lattices along the
two arcs. Smith form gives length \(e\) and least annihilating power
\(t^{\lambda_{\max}}\).

\begin{proposition}[Pole bounds]\label{prop:poles}
Put \(q=\min\{se,(2s-1)\lambda_{\max}\}\). Then
\(u(b)\in t^{-q}L[[t]]^d\). For \(N\geq0\) one also has
\[
 b'-b\in t^{N+1}\mathfrak{m}[[t]]^d
 \quad\Longrightarrow\quad
 u(b')-u(b)\in t^{N+1-q}L[[t]]^d.
\]
\end{proposition}

\begin{proof}
First expand \(h\) along \(\eta\) in the source coordinates. The
terms of degree \(r\) are homogeneous polynomials over \(R\) in
the source increments by formal \'{e}taleness. Choose an order for the
factors of every monomial to write these polynomials as
\(H_r(u,\ldots,u)\) for integral multilinear maps \(H_r\).
Symmetry of these maps is unnecessary. Nilpotence allows us to
solve by homogeneous degree in the target increment,
\[
 \begin{aligned}
 u(b)&=\sum_{j=1}^s u_j,\qquad u_1=M^{-1}b,\\
 u_j&=-M^{-1}
 \sum_{\substack{r\geq2,\ j_1+\cdots+j_r=j\\j_i\geq1}}
       H_r(u_{j_1},\ldots,u_{j_r})\qquad (j\geq2).
 \end{aligned}
\]
Each application of \(M^{-1}\) costs at most \(\lambda_{\max}\) powers of \(t\).
Inductively the coefficient of any degree \(j\) monomial in a
summand of arity \(r\) has pole bounded by
\((1+\sum_i(2j_i-1))\lambda_{\max}=(2j-r+1)\lambda_{\max}\leq(2j-1)\lambda_{\max}\).

For the bound \(se\) we use the common function field
\(K=k(X)=k(Y)\) and the formal Taylor map in target coordinates
\(x_1,\ldots,x_d\),
\[
 \sigma\colon K\longrightarrow K[[z_1,\ldots,z_d]],
 \qquad x_i\longmapsto x_i+z_i,\qquad
 \sigma(g)=\sum_\alpha D^{(\alpha)}g\,z^\alpha .
\]
This is the homomorphism reducing to the identity at \(z=0\).
It exists uniquely by formal \'{e}taleness, first modulo each power
of \((z_1,\ldots,z_d)\), since \(K/k(x_1,\ldots,x_d)\) is finite
separable. For a regular function on the target coordinate chart
its coefficients are regular there, by the same argument on affine
opens. The \(D^{(\alpha)}\) are Hasse coefficients. No factorials
are inverted.

Let \(f\) be the determinant of \(dh\) on a source coordinate chart
lying over this target chart. For \(g\) regular on the source chart
we claim
\begin{equation}\label{eq:divisorialhasse}
       f^{|\alpha|}D^{(\alpha)}g
              \text{ is regular on the source chart.}
\end{equation}
It suffices by normality to work at a prime divisor with generic point
\(\xi\), valuation \(v\) and discrete valuation ring
\(\mathcal{O}_{Y,\xi}\). We describe a sequence of local models on
the target along \(v\). Start with \(X^{(0)}=X\) near the center of
\(v\). At each stage the map from \(Y\) is defined near \(\xi\).
Let \(c_i\) be the codimension of the center on \(X^{(i)}\).
If \(c_i=1\) the local ring at the center is already
\(\mathcal{O}_{Y,\xi}\), since the latter dominates a discrete
valuation ring in the same field. Otherwise shrink about the generic
point of the center until its reduced closure is smooth. This uses
perfectness of \(k\). Blow up that center, with ideal \(I_i\). The
map from \(Y\) lifts near \(\xi\), since the pulled-back ideal is
invertible there. Write \(a_i=v(I_i)>0\). The determinant of the
blowup differential has order \((c_i-1)a_i\) along \(v\), as seen by
dividing all but one of the normal coordinates by a coordinate of
minimal value. The determinant chain rule therefore decreases the
remaining Jacobian order by this positive integer. The construction
terminates and gives
\[
              \sum_i a_i \ \leq\ \sum_i(c_i-1)a_i\ \leq\ v(f).
\]

At the center on \(X^{(i)}\) every element \(w\) of its local ring
satisfies
\[
 v(D^{(\alpha)}w)\geq-|\alpha|\,b_i,
                   \qquad b_i=\sum_{j<i}a_j .
\]
For \(i=0\) this was proved on the target chart. At a blowup step
choose \(u\in I_i\) of value \(a_i\) among generators of \(I_i\).
The chart containing the new center adjoins ratios \(w/u\) with
\(w\in I_i\). To expand \(\sigma(w/u)\) write it as
\[
 \frac{w/u+(\sigma(w)-w)/u}{1+(\sigma(u)-u)/u}.
\]
The constant numerator has nonnegative value. Each positive-degree
coefficient in numerator or denominator has value at least
\(-|\alpha|b_i-a_i\geq-|\alpha|(b_i+a_i)\).
Products and inversion of a series with unit constant term preserve
the latter linear bound, by the coefficient recursion for the inverse.
This handles the ratios, sums and products, and localization at the
new center. Induction proves the assertion through the last stage.
There \(w=g\) is allowed, so the bound and the determinant estimate
give \eqref{eq:divisorialhasse}.

Since \(\eta^* f\) has order \(e<\infty\), evaluation along the
punctured arc is defined on the source coordinate ring with \(f\)
inverted. Hence
\[
 g\longmapsto
       \sum_{|\alpha|\le s} b^\alpha\,\eta^*(D^{(\alpha)}g)
\]
is a homomorphism into \(L((t))\) by nilpotence. It gives the prescribed
target increment and reduces to \(\eta\), so uniqueness identifies it
with the lift. Its term of degree \(j\) has pole at most \(je\), by
\eqref{eq:divisorialhasse}.

Finally, in either expansion a difference of monomials contains
at least one factor from \(b'-b\) in each term after telescoping.
This gains \(N+1\) powers uniformly and proves the precision claim.
\end{proof}

\begin{example}[Sharpness]
Take \(L=k[\varepsilon]/(\varepsilon^{s+1})\). On the blowup chart
\((u,v)\mapsto(u,uv)\), change the target \((t^e,t^e)\) to
\((t^e+\varepsilon,t^e)\) for \(e>0\). Here \(\lambda_{\max}=e\), and the
coordinate \(v=(1+\varepsilon t^{-e})^{-1}\) has pole exactly \(se\).
Changing the second target coordinate further by
\(\varepsilon t^{N+1}\) changes \(v\) by
\(\varepsilon t^{N+1}/(t^e+\varepsilon)\), whose degree \(s\)
coefficient has order \(N+1-se\).

For the other bound take source coordinates
\(x,v_1,\ldots,v_s,w_2,\ldots,w_s\) and set \(w_1=v_1\).
Consider the triangular map that sends \(x\) to \(x\) and has
remaining target coordinates
\[
 \begin{aligned}
       y_i &= xv_i &&(1\le i\le s),\\
       z_j &= x w_j + v_j w_{j-1} &&(2\le j\le s).
 \end{aligned}
\]
It is an isomorphism over \(x\ne0\). At \(x=t^{\lambda_{\max}}\), with \(\lambda_{\max}>0\) and
all remaining coordinates zero, its differential has diagonal
entries \(1,t^{\lambda_{\max}},\ldots,t^{\lambda_{\max}}\), so \(e=(2s-1)\lambda_{\max}\). Setting each
\(y_i=\varepsilon\) and all \(z_j=0\) gives
\[
              w_j=(-1)^{j-1}\varepsilon^j t^{-(2j-1)\lambda_{\max}}.
\]
Changing only \(y_1\) to \(\varepsilon(1+t^{N+1})\) multiplies
\(w_s\) by \(1+t^{N+1}\), proving the claimed precision loss even
when the characteristic divides \(s\). To realize this chart in a
proper birational morphism, close its graph in the product of a
projective compactification of the source with the target. Resolve
the closure preserving the smooth graph chart, using classical
resolution in characteristic zero \cite[Theorem~1.0.3]{W}. In
positive characteristic this last step assumes the first hypothesis
of Chapter~\ref{part:fields} \cite[Theorem~J(iii)]{Res}.
The plane example alone excludes a pole bound independent of the
nilpotence depth.
\end{example}

\section{Global normalization by proper descent}\label{sec:descent}

For the same \(h\colon Y\to X\) we now recover the entire target
tower, with its original indices and restrictions across strata.
This includes jets of arcs with infinite Jacobian order. We use the
cochains \(\mathrm{EKGL}_{c,k}^{\mathrm{desc}}\) defined by smooth probes on singular varieties.
Example~\ref{ex:quartic} will show how the assertion can fail for
the framed cochains of a singular test.

\subsection{One center and a pair of centers}

Retain just the center of a source jet alongside its image. This
gives the factorization
\[
 J_n(Y)\xrightarrow{\gamma_n}Z_n=Y\times_X J_n(X)
                 \xrightarrow{b_n} J_n(X),\qquad
 \gamma_n(\eta)=(\eta(0),J_n(h)(\eta)).
\]
Both \(J_n(Y)\) and \(Z_n\) are smooth and affine over \(Y\), by the
successive torsor description of truncation. Thus \(\gamma_n\)
is affine, and \(b_n\) is proper by base change. In particular
Theorem~\ref{thm:kernels} gives
\[
                 (\gamma_n)_*\colon \mathrm{EKGL}_{c,k}(J_n(Y))\longrightarrow \mathrm{EKGL}_{c,k}(Z_n).
\]
On a smooth parameter the map is finite on each proper support,
being both affine and proper there. This direct image requires
no bound on \(e\). Compatibility with a closed restriction in
\(Z_n\) would require a further argument, since \(\gamma_n\) can
fail to be flat. We study that issue in Section~\ref{sec:boundary}.

For a reduced test \(T\to J_n(X)\), use its center map to \(X\) to form
\[
 Z(T)=(Y\times_X T)_{\mathrm{red}},\qquad
 R(T)=(Z(T)\times_T Z(T))_{\mathrm{red}} .
\]
In fact these constructions make sense for every variety \(T\to X\).
Write \(p\colon Z(T)\to T\) for the structure map,
\(q_1,q_2\colon R(T)\to Z(T)\) for the projections and \(\delta\)
for the diagonal. All are proper. A point of \(R(T)\) records two
choices of center over the very same test point, so in the jet case
all the target coefficients agree.

Pullback along the diagonal gives a retraction
\[
 \delta^*\colon \mathrm{EKGL}_{c,k}^{\mathrm{desc}}(R(T))
       \longrightarrow \mathrm{EKGL}_{c,k}^{\mathrm{desc}}(Z(T))
\]
of both \(q_1^*\) and \(q_2^*\). Define \(\operatorname{Desc}_h(T)\)
to be the homotopy equalizer of these two sections in the slice over
\(\mathrm{EKGL}_{c,k}^{\mathrm{desc}}(Z(T))\). Explicitly it is the
upper left vertex of the pullback square
\[
\begin{array}{ccc}
 \operatorname{Desc}_h(T) &\longrightarrow&
 \mathrm{EKGL}_{c,k}^{\mathrm{desc}}(R(T))\\[3pt]
 \big\downarrow &&\big\downarrow\\[3pt]
 \mathrm{EKGL}_{c,k}^{\mathrm{desc}}(Z(T)) &\xrightarrow{\ (q_1^*,q_2^*)\ }&
 \displaystyle
 \mathrm{EKGL}_{c,k}^{\mathrm{desc}}(R(T))
 \times_{\mathrm{EKGL}_{c,k}^{\mathrm{desc}}(Z(T))}
 \mathrm{EKGL}_{c,k}^{\mathrm{desc}}(R(T)).
\end{array}
\]
Both structure maps in the lower right fiber product are \(\delta^*\).
The right vertical arrow is the relative diagonal. The equality
\(p q_1=p q_2\) gives an augmentation from
\(\mathrm{EKGL}_{c,k}^{\mathrm{desc}}(T)\) whose composite with
the left vertical arrow is \(p^*\).

On section spaces, a lift of a cochain \(a\) on \(Z(T)\) specifies
a path \(q_1^*a\simeq q_2^*a\) on \(R(T)\) and a homotopy from its
restriction along \(\delta\) to the constant path at \(a\).
For \(h=\operatorname{id}_X\) the need for this last condition
is particularly clear. The ordinary homotopy equalizer of two
identities would retain free loops, including automorphisms of
a complex.

\begin{theorem}[Finite normalization]\label{thm:finite}
For every variety \(T\to X\), the augmentation induces an equivalence
\[
                       \mathrm{EKGL}_{c,k}^{\mathrm{desc}}(T)\xrightarrow{\ \simeq\ }\operatorname{Desc}_h(T).
\]
The projection \(\operatorname{Desc}_h(T)\to \mathrm{EKGL}_{c,k}^{\mathrm{desc}}(Z(T))\) is a monomorphism.
The equivalence is natural for proper pullbacks, smooth affine
direct images and extension by zero over \(X\).
\end{theorem}

\subsection{Pullback after arbitrary reduced base change}

A map is a monomorphism when its diagonal is an equivalence.
Lemma~\ref{lem:catcoeff} lets us test this property for the present
objects and their limits on section spaces at all Tate levels and
all smooth affine parameters. For spaces the criterion says that
each path space between two points of the source maps equivalently
to the path space between their images. Equivalently, the map
identifies its source with a union of components of the target.

The geometric input we need is a zigzag over a fixed target.
Keeping that target fixed will let us use maps in either direction.

\begin{lemma}[Domination and weak factorization]\label{lem:dominateweak}
There are proper birational maps of smooth irreducible varieties
\[
             Y''\xrightarrow{j}Y'\xrightarrow{g}Y
                              \xrightarrow{h}X
\]
such that \(hg\) and \(gj\) each admit the following description.
Writing \(f\colon V\to W\) for either map, there is a finite list
of proper birational morphisms \(f_i\colon V_i\to W\) of smooth
varieties, starting at \(f\) and ending at \(\mathrm{id}_W\).
Each neighboring pair is related over \(W\) by a blowup in a
smooth center, in one direction or the other.
\end{lemma}

\begin{proof}
A blowup of a nonzero ideal on \(X\) dominates \(h\)
\cite[Tag 081T]{St}. In characteristic zero principalize that ideal
by a sequence of blowups in smooth centers
\cite[Theorem 1.0.1]{W}. The final variety \(Y'\) maps to the given
blowup by its universal property and hence to \(Y\). Reading the
sequence backwards gives the desired list for \(hg\).

In positive characteristic use principalization over a perfect
field \cite[Theorem J(i)]{Res}. It gives a single blowup
\(Y'\to X\) of an ideal, with regular source, on which the given
ideal becomes invertible. Again it factors through \(Y\).
Apply weak factorization \cite[Theorem J(iv)]{Res} to this single
blowup, using its defining ideal, whose vanishing locus lies over the original one. The intermediate varieties and the centers in the zigzag
are regular, hence smooth over \(k\), and every arrow commutes with
the maps to \(X\). The ideal defining \(Y'\to X\) need not itself
cut out a smooth center.

In either case the map \(g\) is proper since \(Y'\) is proper
over \(X\) and \(Y\) is separated over \(X\). Repeat the construction
for \(g\) to obtain \(j\) and the list for \(gj\) over \(Y\).
\end{proof}

\begin{lemma}\label{lem:monic}
For every variety \(T\to X\), the pullback
\(p^*\colon \mathrm{EKGL}_{c,k}^{\mathrm{desc}}(T)\to \mathrm{EKGL}_{c,k}^{\mathrm{desc}}(Z(T))\) is a monomorphism.
\end{lemma}

\begin{proof}
First consider a projective bundle \(q\colon P_L\to L\) with
nonempty fibers. If \(L\) is smooth, \(\mathrm Rq_*\mathcal{O}=\mathcal{O}\)
and the projection formula give full faithfulness of derived
pullback, also after product with the parameter. Pullback preserves
connectivity and proper support. Passing to cores gives the path
space criterion.

For arbitrary \(L\), composition with \(q\) takes smooth probes
of \(P_L\) to smooth probes of \(L\). Its right adjoint takes
\(V\to L\) to \(P_L\times_L V\to P_L\), which has smooth source
since it is a projective bundle over \(V\). This right adjoint is
final and its opposite is initial. Consequently the probe formula
gives
\[
 \mathrm{EKGL}_{c,k}^{\mathrm{desc}}(P_L)\simeq
 \lim_{V\in\operatorname{Probe}_k(L)^{\mathrm{op}}}\mathrm{EKGL}_{c,k}^{\mathrm{desc}}(P_L\times_L V).
\]
Under this identification \(q^*\) is the limit of projective
bundle pullbacks on smooth bases, so is monic.

Suppose now that \(h\) blows up a smooth center. Base change its
blowup square to \(T\) and reduce. It remains an abstract blowup
square, and its exceptional side is the original projective bundle
pulled back to the reduced inverse image of the center in \(T\).
Proposition~\ref{prop:abstract} exhibits \(p^*\) as a base change
of the projective bundle monomorphism.

Consider a list as in Lemma~\ref{lem:dominateweak} and any test
\(T_0\to W\). Write
\[
 a_i\colon \mathrm{EKGL}_{c,k}^{\mathrm{desc}}(T_0)\longrightarrow
       \mathrm{EKGL}_{c,k}^{\mathrm{desc}}\big((T_0\times_W V_i)_{\mathrm{red}}\big).
\]
For neighboring indices one of these pullbacks is the other
followed by a monomorphism, by the smooth-center case. On path
spaces between the images of any two sections of \(\mathrm{EKGL}_{c,k}^{\mathrm{desc}}(T_0)\) that
last map is an equivalence. Thus \(a_i\) is monic if and only if
\(a_{i+1}\) is. Starting with the identity at the end proves the
assertion for both composites in Lemma~\ref{lem:dominateweak}.

After reduced base change the pullbacks are
\[
\begin{aligned}
 \mathrm{EKGL}_{c,k}^{\mathrm{desc}}(T)&\longrightarrow \mathrm{EKGL}_{c,k}^{\mathrm{desc}}(Z(T))\\
 &\longrightarrow \mathrm{EKGL}_{c,k}^{\mathrm{desc}}((Y'\times_X T)_{\mathrm{red}})\\
 &\longrightarrow \mathrm{EKGL}_{c,k}^{\mathrm{desc}}((Y''\times_X T)_{\mathrm{red}}).
\end{aligned}
\]
The first two maps compose to the pullback for \(hg\) over \(T\).
The last two compose to the pullback for \(gj\) over \(Z(T)\to Y\).
For any two sections of \(\mathrm{EKGL}_{c,k}^{\mathrm{desc}}(T)\), consider the induced three maps
on path spaces. Both consecutive composites are equivalences by
the preceding argument. Thus the middle map has a left and a right inverse
up to homotopy. It follows that the first map is also an equivalence
on these path spaces.
\end{proof}

\subsection{Descent for tuples and reduction to pairs}

\begin{lemma}\label{lem:nerve}
Let \(Z^{[q]}(T)\) be the reduced product over \(T\) of \(q+1\)
copies of \(Z(T)\). Proper pullbacks along projections and diagonals
give a cosimplicial object with
\[
 \mathrm{EKGL}_{c,k}^{\mathrm{desc}}(T)\xrightarrow{\ \simeq\ }
       \operatorname{Tot}_{[q]\in\Delta} \mathrm{EKGL}_{c,k}^{\mathrm{desc}}(Z^{[q]}(T)).
\]
Here totalization denotes the limit over the simplex category.
\end{lemma}

\begin{proof}
If \(p\) has a section, insert it as the first coordinate of each
tuple. These extra degeneracies split the augmented nerve. They are
closed immersions, so proper pullback gives a split augmented
cosimplicial object and proves the assertion in this case.

By the field-valued surjectivity of \(J_0(h)\) in
Section~\ref{sec:jets}, \(p\) has a section at each generic point
of \(T\). Spread the sections to dense opens of the components,
shrinking away their intersections. On the resulting dense open
\(U\) we have a single section. Let \(T'\) be the reduced closure
of its image in \(Z(T)\), let \(F=T\setminus U\) with reduced
structure and put \(F'=(T'\times_T F)_{\mathrm{red}}\).
The map \(T'\to T\) is proper and an isomorphism over \(U\).
Every component of \(T'\) meets \(U\) over its generic point, so
both \(F\) and \(F'\) have dimension smaller than \(\dim T\).
The inclusion \(T'\to Z(T)\) supplies a section after base change
to \(T'\).

The square with vertices \(T,T',F,F'\) is an abstract blowup
square. Its reduced base change to each \(Z^{[q]}(T)\) is again
such a square. Proposition~\ref{prop:abstract} thus gives a pullback
for the left side and for each term on the right. Totalization
preserves pullbacks. The split case for \(T'\) and induction for
\(F,F'\), starting with the empty variety, prove the result.
\end{proof}

\begin{proof}[Proof of Theorem~\ref{thm:finite}]
Evaluate the cosimplicial object on a smooth affine parameter at
one Tate level, writing \(K^q\) for the resulting spaces. Every
vertex map \(K^0\to K^q\) is monic by Lemma~\ref{lem:monic}. Indeed
the geometric projection forgets one center at a time, and each
step is a reduced base change of \(h\).

Fix a component \(U_0\subset K^0\). If the two vertex images in
\(K^1\) lie in distinct components, neither the totalization nor
the finite limit has a point above \(U_0\). Otherwise all images
of \(U_0\) in \(K^q\) lie in one component \(U_q\), by considering
the edge joining each pair of vertices. Every vertex map
\(U_0\to U_q\) is an equivalence by monicity. The \(U_q\) form a
cosimplicial subdiagram in which every arrow is an equivalence,
as can be checked by precomposing with a vertex. Its limit maps
equivalently to \(U_0\) since \(\Delta\) has contractible nerve.

The diagonal restriction \(\delta^*\colon U_1\to U_0\) is inverse to each
vertex equivalence. For \(a\in U_0\), the space of paths from
\(q_1^*a\) to \(q_2^*a\) together with the specified constant restriction
is therefore contractible. Thus the finite limit also maps
equivalently to \(U_0\). The canonical comparison from totalization
to the finite limit is an equivalence on every component over
\(K^0\). Lemma~\ref{lem:nerve} proves the augmentation formula,
and the description of the components proves monicity.

Proper pullbacks act on the entire diagram by composition. Under
a smooth affine change of test the squares of centers, pairs and
diagonals are Cartesian, since a smooth base change of a reduced
variety is reduced. Lemma~\ref{lem:probeoperations} supplies the required
base change for direct images. Proposition~\ref{prop:localization}
gives the analogous compatibility for extension by zero.
\end{proof}

\begin{corollary}[Normalization of towers]\label{cor:normal}
Let \(F\subset J_\infty(X)\) be a locally closed cylinder defined at
level \(N\). The objects \(\operatorname{Desc}_h(\pi_n(F))\), \(n\ge N\), form a
numbered tower equivalent to \(\mu_{X,\bullet}^{\mathrm{cat}}(F)\). The equivalences
respect closed restrictions, localization fibers and inverse limits.
\end{corollary}

\begin{proof}
The truncation \(\pi_{n+1}(F)\to \pi_n(F)\) is smooth affine. Recording the
center commutes with this base change, as does recording a pair of
centers. Apply the naturality of Theorem~\ref{thm:finite} to these
truncations, the closed inclusions and the complementary opens.
Taking limits preserves the resulting fiber diagrams.
\end{proof}

For a further proper birational morphism \(W\to Y\) of smooth
irreducible varieties, forgetting the lift to \(W\) gives a proper
map on choices of centers and on pairs. Its pullback on normalized
objects corresponds to the identity on \(\mathrm{EKGL}_{c,k}^{\mathrm{desc}}(T)\) by the augmentations.
Successive forgetful maps compose, giving the same comparison for
longer strings of refinements.

\subsection{A singular test that distinguishes the cochains}

\begin{example}[The cuspidal quartic]\label{ex:quartic}
For a proper variety \(W\) we compare \(\mathrm{EKGL}_{c,k}^{\mathrm{desc}}(W)\) with the following two objects in the indicated order,
\[
 \mathrm{EKGL}_{c,k}^{\mathrm{pair}}(W),\qquad
 \mathrm{EKGL}_{c,k}(W)=[\Pi_k^c(W),\mathrm{EKGL}_k].
\]
The first has the connective perfect complexes on \(W\) as its
point sections. A vector bundle \(A\) also gives a point section
of the second. On a kernel \(B\xleftarrow{a}H\xrightarrow{b}W\)
it acts by \(\mathrm Ra_*\mathrm Lb^*A\).
Here \(t_0a\) is finite by properness of \(W\). The operation
respects composition and the degree transitions by derived base
change. In particular we may evaluate an automorphism of this
section on any one such kernel.

For both alternatives, Lemma~\ref{lem:monic} and the augmentation
formula of Theorem~\ref{thm:finite} can fail for a single blowup of
a smooth surface. Take \(X=\mathbb{P}^2_k\) with coordinates
\([u:v:w]\), let \(h\) blow up \([0:0:1]\), and take the closed test
\[
 T=\{v^3w=u^4\},\qquad
 U=T\cap\{w\ne0\}=\operatorname{Spec}k[t^3,t^4].
\]
Use \(x=u/w=t^3\) and \(y=v/w=t^4\) on \(U\). In the blowup
chart \(y=xz\) the total transform has equation
\(x^3(z^3-x)=0\). Thus \(Z(T)\) is the reduced union of the strict
transform \(T'\) and the exceptional line \(E\). The strict transform
has parameter \(z=t\) over \(U\), and globally it is the projective
line mapping to \(T\) by
\[
               [a:b]\longmapsto[a^3b:a^4:b^4].
\]
Indeed the chart \(v\ne0\) at infinity has coordinate \(u/v=b/a\).
Their scheme-theoretic intersection in the reduced union is
\(\operatorname{Spec}(k[t]/(t^3))\), by setting \(x=0\) on \(x=z^3\).

Write \(L=\mathcal{O}_T(2)\) and \(A=\mathcal{O}_T\oplus L\).
On \(T'\) the section \(a^5b^3\) of
\(p^*L|_{T'}=\mathcal{O}_{\mathbb{P}^1}(8)\) is \(t^5w^2\) over
\(U\). It vanishes on the whole length-three intersection, so it
glues to zero on \(E\) to give a section \(s\) of \(p^*L\).
Consequently
\[
                   \alpha=\begin{pmatrix}1&0\\s&1\end{pmatrix}
                   \quad\text{is an automorphism of }p^*A .
\]
The two pullbacks of \(s\) to \(R(T)\) agree at all geometric
points, since \(p\) is an isomorphism off the cusp and \(s\) is
zero on \(E\). They therefore agree on the reduced pair relation.
This equality restricts to the identity comparison on the diagonal.
It defines an automorphism of the augmented object in the finite
limit for either theory. Indeed the equalities already hold for
ordinary bundle maps, so they give the required homotopies after
applying the kernel operations.

An automorphism descending from \(A\) in the first theory would
have lower left entry \(t^5\) over \(U\) in the trivialization
by \(w^2\). This is impossible because \(5\) is outside the
semigroup generated by \(3\) and \(4\).

For \(\mathrm{EKGL}_{c,k}(T)\) the space of operations may in principle
admit further automorphisms. Evaluate a putative descent on the
degree-one kernel
\[
                   \mathbb{A}^2_k\xleftarrow{i}U
                                  \xrightarrow{\ \ }T .
\]
The closed immersion \(i\) is the zero of the nonzerodivisor
\(y^3-x^4\), giving the required framing of its relative
cotangent complex. The label is the open immersion. The value of
the section defined by \(A\) is the sheaf \(i_*\mathcal{O}_U^{\oplus2}\),
whose automorphisms are matrices over \(k[t^3,t^4]\). Restrict the
test to \(x\ne0\). There the label factors through \(Z(T)\) since
the blowup is an isomorphism. Naturality forces the lower left
entry of the matrix to become \(t^5\) after localization. The
inclusion \(k[t^3,t^4]\subset k[t,t^{-1}]\) excludes this as well.

Thus the pullback misses a component of an automorphism space,
even among automorphisms satisfying the pair and diagonal conditions.
The example works in every characteristic. It explains the role
of \eqref{eq:probes} in the descent theorem.
\end{example}

\subsection{Recovering the tests from marked source data}

To recover \(T\) itself from the source we first reconstruct the
ambient contraction using ordinary regular functions.

\begin{lemma}[Functions on jets]\label{lem:functions}
For every \(n\ge0\) the canonical map
\[
       \mathcal{O}_{J_n(X)}\longrightarrow (J_n(h))_*^0\mathcal{O}_{J_n(Y)}
\]
is an isomorphism, where \(*^0\) denotes ordinary direct image.
If \(X\) is affine, \(J_n(h)\) identifies \(J_n(X)\) with
\(\operatorname{Spec}\Gamma(J_n(Y),\mathcal{O}_{J_n(Y)})\).
\end{lemma}

\begin{proof}
The jet spaces are smooth irreducible and \(J_n(h)\) is birational
over the jets centered in the isomorphism open. It is surjective
on scheme points by the field-valued lifting argument of
Section~\ref{sec:jets}. A regular function upstairs over an open
downstairs therefore determines a rational function on that open.
A pole at a codimension-one point would give an expression \(u/s^j\)
there with \(u\) a unit, \(s\) a uniformizer and \(j>0\). In the
local ring of a point above it the regular function \(a\) upstairs
would satisfy \(s^ja=u\), which is impossible. Normality now gives
regularity on the open \cite[Tag 031T]{St}. If \(X\) is affine then
so is \(J_n(X)\), which proves the last assertion.
\end{proof}

The isomorphisms respect truncation and composition of contractions
because they are induced by pullback of functions.

\begin{proposition}[Marked reconstruction]\label{prop:marked}
Suppose \(X\) is affine. Retain the traces of the affine open charts
of \(Y\) with their open incidences and the integer \(n\). For a
closed cylinder \(F\) defined by level \(n\), also retain the ambient
restriction for \(B=J_\infty(h)^{-1}(F)\). These data determine \(Z(\pi_n(F))\),
\(R(\pi_n(F))\), the projections, the diagonal and \(\operatorname{Desc}_h(\pi_n(F))\).
For a locally closed cylinder use its closure and closed boundary.
For general \(X\) also mark the inverse images of an affine cover
and its intersections, with their incidences.
\end{proposition}

\begin{proof}
Lemma~\ref{lem:unit} recovers each affine chart and the maps used to
glue the charts. This determines \(Y\), hence \(J_n(Y)\). On its affine
opens \(U\) the same unit fibers describe the function algebra by
\[
 \mathcal{A}_n=\Gamma(J_n(Y),\mathcal{O}_{J_n(Y)})
    =\lim_{U\subset J_n(Y)\ \mathrm{affine}}
         \operatorname{Nat}(\operatorname{fib}_{1}(\epsilon_U),\mathbb{A}^1),
\]
with restriction maps and pointwise ring operations. By
Lemma~\ref{lem:functions}, \(J_n(h)\) is the affinization map to
\(\operatorname{Spec}\mathcal{A}_n\).

In particular, putting \(A=\Gamma(Y,\mathcal{O}_Y)\), we can form
\(Z_n\) over \(Y\) by requiring
\[
          a\longmapsto a(y)+\sum_{i=1}^{n}a_i t^i
\]
to be a \(k\)-algebra map from \(A\) into the truncated series
ring. A finite presentation of \(A\) suffices. Evaluation on source
jets gives \(\gamma_n\). For pairs use two centers and equate all
coefficients, including the constant terms, then reduce.

Every source jet prolongs, so
\(\pi_n(B)=(J_n(h)^{-1}(\pi_n(F)))_{\mathrm{red}}\). Lemma~\ref{lem:skyscraper}
recovers this reduced closed subset in the known ambient \(J_n(Y)\).
Form
\[
 \mathfrak{b}_n=\ker\big(\mathcal{A}_n\longrightarrow
                      \Gamma(\pi_n(B),\mathcal{O}_{\pi_n(B)})\big).
\]
As \(J_n(h)(\pi_n(B))=\pi_n(F)\) by surjectivity, reducedness gives
\(\pi_n(F)=\operatorname{Spec}(\mathcal{A}_n/\mathfrak{b}_n)\).
Using the ambient function algebra here is essential. For instance,
in the plane blowup the single target jet \((t,0)\) at level two
has reduced inverse image \((t,ct^2)\) with \(c\) arbitrary.
The affinization of that inverse image is a line.
Impose \(\mathfrak{b}_n\) on the coefficient equations and reduce to
obtain the desired test and pair relation.

For locally closed tests remove the recovered boundary. For a
nonaffine target work over the marked inverse images of affine opens.
Their overlaps are affine downstairs by separatedness. The maps on
overlaps come from restriction of functions, and on a principal
open the jet equations invert the constant coefficient of the
defining function. Glue the resulting schemes before forming compact
cochains, since properness of support over a parameter is global.
\end{proof}

Write \(\operatorname{Desc}_{h,n}(B)\) for the normalized object reconstructed
with these markings. Corollary~\ref{cor:normal} identifies the
resulting diagram with \(\mu_{X,\bullet}^{\mathrm{cat}}(F)\). This recovery leaves
open the question of a compatible trace from the reduced inverse
images, addressed in Section~\ref{sec:boundary}.

\begin{corollary}[A single order stratum]\label{cor:centerpiece}
For the pieces of Theorem~\ref{thm:delay} there are sections
\(\sigma_n\colon S_n\to Z(S_n)\), compatible with truncation, such
that \(\gamma_n|_{V_n}=\sigma_n f_n\) over \(S_n\). The composite
\[
 \operatorname{Desc}_h(S_n)\longrightarrow \mathrm{EKGL}_{c,k}^{\mathrm{desc}}(Z(S_n))
                   \xrightarrow{\sigma_n^*}\mathrm{EKGL}_{c,k}(S_n)
\]
is an equivalence of towers as \(n\) varies, and
\([V_n]=\mathbb{L}^e[S_n]\).
\end{corollary}

\begin{proof}
Choose a section of the trivial bundle \(V_N\to S\). Its center is
independent of the choice by agreement through degree \(N-e\).
Pull this center back to \(S_n\). The resulting section \(\sigma_n\)
is closed by separatedness, and the factorization holds on the
reduced \(V_n\) by equality at closed points. Pullback along
\(\sigma_n\) inverts \(p^*\) on its image. The sections form
Cartesian squares under truncation, so Lemma~\ref{lem:probeoperations}
gives the tower compatibility. The class identity holds at \(N\)
by Theorem~\ref{thm:jet} and persists since both sides gain \(d\)
free coefficients at each step.
\end{proof}

The common center suffices for descent on this piece. We next
recover the exponent \(e\) in the class identity from operations
on complexes.

\section{The Jacobian on finite disks}\label{sec:jac}

Keep \(k\) perfect, in arbitrary characteristic. Fix the proper
birational morphism \(h\colon Y\to X\) of smooth irreducible
\(k\)-varieties and write \(d=\dim X\).
At a source arc \(\eta\), the differential on a disk of length \(q\)
misses \(d_q(\eta)\) independent directions. At finite order the
identity
\[
 d_q(\eta)+\sum_i\max(\lambda_i-q,0)=e(\eta)
\]
relates this defect to the ambiguity after a delay of \(q\) in
Theorem~\ref{thm:delay}. We first realize the defect as a codimension
in a space of arcs. We then construct operations on compact cochains
whose values on individual skyscrapers recover the same integer.
On families these operations retain the differential along the disk.

\subsection{The volume of liftable velocities}

Let \(p\colon W\to Y\) be the total space of \(h^*T_X\). We regard \(dh\) as a map \(T_Y\to W\) over \(Y\). A point of
\(J_\infty(W)\) consists of \(\eta\in J_\infty(Y)\) and a vector \(v\)
along \(h\eta\). Define
\[
 \operatorname{im}(J_\infty(dh))=\{(\eta,v)\in J_\infty(W)\mid v=dh_\eta(u)
                \text{ for some vector }u\text{ along }\eta\}.
\]
A tangent vector to a jet is a jet with values in the dual numbers.
Interchanging the two parameters gives
\(J_n(T_Y)=T(J_n(Y))\) and \(J_n(W)=J_n(Y)\times_{J_n(X)}T(J_n(X))\).
Under these identifications \(J_n(dh)=dJ_n(h)\colon T(J_n(Y))\to J_n(W)\).
Its image is constructible. Define the cylinder of velocities liftable to order \(n\) by
\(\operatorname{Lift}_n(dh)=\pi_n^{-1}(\operatorname{im}(dJ_n(h)))\), and write \(e_n=d_{n+1}\) for the corank.

\begin{proposition}\label{prop:velocities}
On a reduced locally closed stratum \(S\subset J_n(Y)\) where \(e_n\)
is constant, \(\operatorname{im}(dJ_n(h))|_S\) is a vector subbundle of rank
\((n+1)d-e_n\). In \(\mathcal{M}_S\) we have
\[
 [\operatorname{im}(dJ_n(h))|_S\to S]\,\mathbb{L}^{-(n+1)d}
                      =\mathbb{L}^{-e_n}[S\to S].
\]
The cylinders \(\operatorname{Lift}_n(dh)\) decrease to \(\operatorname{im}(J_\infty(dh))\). For every \(n\)
there is a cylinder of codimension at least \(n+1\) in \(J_\infty(W)\)
containing \(\operatorname{Lift}_n(dh)\setminus \operatorname{im}(J_\infty(dh))\).
\end{proposition}

\begin{proof}
Given a jet over a field \(K\) extending \(k\), choose Smith bases
over \(K[[t]]\) along a prolonging arc. The \(i\)-th image coordinate modulo \(t^{n+1}\) is the ideal
generated by \(t^{\lambda_i}\), of codimension
\(\min(\lambda_i,n+1)\). This computation depends only on the jet.
On \(S\) every minor larger than the computed rank vanishes by
reducedness. Inverting minors of that rank exhibits the image as a
subbundle. Trivializing it on a finite stratification gives the
class formula.

Truncation preserves the image condition. In the same bases, satisfying
it for every \(n\) means divisibility by each finite power
\(t^{\lambda_i}\) and vanishing in every coordinate of infinite
exponent. These are exactly the conditions defining \(\operatorname{im}(J_\infty(dh))\).
When \(e_n<n+1\), all exponents are at most \(n\), and the test at
level \(n\) already implies them. Thus the excess lies in
\[
            \operatorname{Lift}_n(dh)\cap J_\infty(p)^{-1}\{e_n\ge n+1\}.
\]
Over each of the finitely many rank strata here the fiber codimension
alone is at least \(n+1\).
\end{proof}

There is also an approximation from inside. For \(r\ge1\) take
\(n=2r\) and retain the part of \(\operatorname{im}(dJ_n(h))\) over \(\pi_n(U_r)\).
Its cylinder lies in \(\operatorname{im}(J_\infty(dh))\), and the omitted velocities lie in
\(\operatorname{Lift}_n(dh)\cap J_\infty(p)^{-1}\{e_n\ge r+1\}\), of codimension at
least \(r+1\). Indeed \(e>r\) implies \(d_{n+1}>r\). On the given
open, Proposition~\ref{prop:dualtest} reads the directions from
\(\Theta_{h,r}\) at level \(2r\). To recover the open itself from
incidence one can use \(d_{r+1}<r+1\), computed at level \(2r+1\)
by Proposition~\ref{prop:incidencesmith}. These estimates will
justify integration along \(p\) in Section~\ref{sec:relative}.

\subsection{Two relative cotangent complexes}

Write \(R_{q-1}=k[t]/(t^q)\) for \(q\ge1\). With the projection
\(p_q\) and the universal evaluation \(w_q\), set
\[
 J_{q-1}(Y)\xleftarrow{p_q} J_{q-1}(Y)\times\operatorname{Spec}R_{q-1}
                 \xrightarrow{w_q}Y,\qquad
 Q_{h,q}=\mathrm{R}(p_q)_*\,\mathrm Lw_q^*\mathbb{L}_{Y/X}.
\]
Here \(\mathbb{L}_{Y/X}\) is represented in degrees \(-1,0\) by
\([h^*\Omega_X^1\to\Omega_Y^1]\). Since \(p_q\) is finite free,
\(Q_{h,q}\) has a presentation by two bundles of rank \(dq\).
We use the same notation for its derived pullbacks by truncation.

\begin{proposition}\label{prop:cotangentlength}
For \(J_n(h)=b_n\gamma_n\) as in Section~\ref{sec:descent} one has
\[
 \begin{aligned}
 \mathbb{L}_{J_n(Y)/J_n(X)}&\simeq Q_{h,n+1} &&(n\ge0),\\
 \mathbb{L}_{J_n(Y)/Z_n}&\simeq \mathrm{L}(\pi^Y_{n,n-1})^* Q_{h,n} &&(n\ge1).
 \end{aligned}
\]
The dimensions of \(H^0\) of their derived fibers are respectively
\(e_n=d_{n+1}\) and \(e'_n=d_n\). At level zero \(\gamma_0\)
is the identity and \(e'_0=0\). Thus \(e'_{n+1}\) is pulled back
from \(e_n\).
\end{proposition}

\begin{proof}
The tangent description above identifies the differential of \(J_n(h)\)
with \(dh\) on sections along the universal jet, as in \cite{DD}.
The pairing
\[
               (a,b)\longmapsto [t^n](ab)
\]
identifies \(R_n\) with its \(k\)-dual, compatibly with multiplication.
It identifies the dual of the pushforward of a vector bundle on the
disk with the pushforward of its dual. The dual differential is
therefore obtained by applying \((p_{n+1})_*w_{n+1}^*\) to
\(h^*\Omega_X^1\to\Omega_Y^1\). Its cone gives the first formula.

Both \(J_n(Y)\) and \(Z_n\) are smooth over \(Y\) via the center.
To compute the cotangent complex of \(\gamma_n\) we may consequently
take the cone of the map of differentials relative to \(Y\).
The two relative tangent bundles consist of vectors vanishing at
the center. Tensoring along the universal disk with \(tR_n\)
implements this condition. Multiplication by \(t\) identifies
\(R_{n-1}\) with \(tR_n\) as \(R_n\)-modules, so the differential
uses only the jet of order \(n-1\). Applying the pairing for length
\(n\) gives the second formula. The pointwise dimensions follow
by applying Smith form to the transposed matrices.
\end{proof}

\subsection{Exterior powers as weights on graphs}

Throughout this section \(\bigwedge^s\) on complexes denotes the
derived exterior power, obtained from the usual exterior power on
finite free modules by sifted colimits on connective complexes.
Equivalently, resolve by simplicial free modules, apply the ordinary
operation levelwise and realize. This construction commutes with
derived base change. For a two-term complex of bundles \([A\to B]\)
in degrees \(-1,0\), the resulting perfect complex has terms
\[
      \Gamma^i(A)\otimes\textstyle\bigwedge^{s-i}B
               \quad\text{in degree }-i,\qquad 0\le i\le s,
\]
where \(\Gamma^i\) denotes divided powers. These are the exterior
power cases of the derived Schur complex formulas
\cite[Theorem~3.26 and Proposition~3.34]{Jiang}. In particular the
result is connective, and the cokernel in degree zero is
\(\bigwedge^s\operatorname{coker}(A\to B)\). The formula is integral,
including when the characteristic divides \(s!\).

Let \(f\) be either of the maps in the following table, with \(Q_{h,q}\)
pulled back to its source.
\[
 \begin{array}{ll}
 f=\gamma_n\colon J_n(Y)\to Z_n & q\ge1,\quad n\ge q-1,\\[2pt]
 f=J_n(h)|_{\pi_n(U_r)}\colon \pi_n(U_r)\to J_n(X) & q=r\ge1,\quad n\ge2r.
 \end{array}
\]
For \(s\ge0\) use the kernel
\[
          (\mathrm{id},f)_*\big(\textstyle\bigwedge^s Q_{h,q}\big)
\]
on the product of the source and target. The graph is proper over its
source, and \(f\) satisfies Lemma~\ref{lem:boundedpush} by affineness
in the first case and Theorem~\ref{thm:jet} in the second. Thus the
weighted graph of Theorem~\ref{thm:kernels} gives the morphism in
\(\operatorname{CatSH}(k)\) acting on every smooth parameter by
\[
              P\longmapsto
 \mathrm{R} f_*\big(P\otimes^{\mathrm{L}}\textstyle\bigwedge^s Q_{h,q}\big).
\]
We suppress products with the parameter. Taking the exterior power
before tensoring with \(P\) makes the operation additive in \(P\).
For fixed \(q\) the projection formula and composition of graph
kernels identify both routes around each truncation square.
Taking \(q=n\ge1\) in the first row gives, stage by stage, the
weight from \(\mathbb{L}_{J_n(Y)/Z_n}\). Denote the second operation by
\(T_{h,r}^{(s)}\), so \(T_{h,r}^{(0)}=\Theta_{h,r}\).

\begin{proposition}\label{prop:exteriorweight}
After extension to any field \(K/k\), apply the operation to the
skyscraper at a \(K\)-rational jet \(y\) and pull the output back
in the derived sense to \(x=f(y)\) over \(K\). If \(m_s\) is the
largest number of copies of \(K[0]\) splitting
off this fiber, then
\[
 m_s=\binom{d_q(y)}{s},\qquad
 \sum_{s=0}^{d\cdot q}m_s(z-1)^s=z^{d_q(y)}.
\]
\end{proposition}

\begin{proof}
The output is the skyscraper at \(x\) with coefficient
\(\bigwedge^s(\mathrm Ly^*Q_{h,q})\). Taking its derived fiber
introduces the additional factor
\(K\otimes_{\mathcal{O}_{x}}^{\mathrm{L}}K\), where
\(\mathcal{O}_x\) is the local ring after field extension. This factor
is connective with \(H^0=K\). Over a field the multiplicity in
question is the dimension of \(H^0\). On connective complexes this
commutes with tensor products, and the formula above computes it
for the exterior power.
Proposition~\ref{prop:cotangentlength} gives the first equality.
The second is the binomial expansion.
\end{proof}

At \(q=n+1\) the weight on the graph of \(\gamma_n\) uses
\(Q_{h,n+1}=\mathbb{L}_{J_n(Y)/J_n(X)}\). Evaluating the polynomial at
\(z=\mathbb{L}^{-1}\) gives exactly the fiber factor in
Proposition~\ref{prop:velocities}. Using the relative cotangent
complex of \(\gamma_n\) itself, at \(n\ge1\), would instead count
\(d_n\) by Proposition~\ref{prop:cotangentlength}. At finite
Jacobian order the length-\(q\) factor \(\mathbb{L}^{-d_q}\)
equals \(\mathbb{L}^{-e}\) as soon as \(q\ge \lambda_{\max}\).
The use of actual summands matters. The generating series of Euler
ranks of these exterior powers is \((1+z)^{dq}(1+z)^{-dq}=1\).

\begin{proposition}[Chain rule]\label{prop:chaincomplex}
For proper birational maps \(Z\xrightarrow{g}Y\xrightarrow{h}X\)
between smooth varieties, take \(r\ge1\) and \(n\ge2r\). On the
open of total Jacobian order at most \(r\), the section complex
\(T_{hg,r}^{(s)}(P)\) admits a natural finite filtration with graded
terms
\[
                 T_{h,r}^{(i)}\big(T_{g,r}^{(s-i)}(P)\big),
                 \qquad 0\le i\le s .
\]
Here \(T_{g,r}^{(s-i)}\) pushes from the open of total order at most \(r\)
to the open where \(h\) has order at most \(r\).
\end{proposition}

\begin{proof}
The determinant chain rule bounds each separate order by \(r\).
The indicated map for \(J_n(g)\) has fibers open in the corresponding
bounded-order fibers, so Lemma~\ref{lem:boundedpush} applies. This
choice of target keeps the support proper over the parameter at
the intermediate step.

Pull the transitivity triangle of cotangent complexes to the
universal disk of length \(r\), push along its finite projection and
pull back to the given open. Base change for the finite flat projection
gives a triangle
\[
         \mathrm{L}(J_n(g))^* Q_{h,r}\longrightarrow Q_{hg,r}
                              \longrightarrow Q_{g,r}.
\]
For a triangle \(A\to B\to C\) of connective complexes,
\(\bigwedge^s B\) has a decreasing filtration whose grade \(i\)
is \(\bigwedge^i A\otimes^{\mathrm{L}}\bigwedge^{s-i} C\).
One construction starts on a split inclusion of finite free modules
and filters by the number of factors from the submodule. This
filtration is natural for maps of inclusions since each step is the
image of exterior multiplication. A simplicial resolution of the
arrow by such inclusions induces the desired filtration on realization.
Indeed the arrows \(0\to R\) and \(R\xrightarrow{\mathrm{id}}R\)
over a ring \(R\) freely represent the two evaluations of an arrow,
so their finite sums generate arrows of connective modules by sifted
colimits. Cofibers commute with realization and tensoring commutes
with realization on the diagonal. The construction thus depends only
on the arrow and commutes with base change. In the triangle above,
grade \(i\) is
\[
 \mathrm{L}(J_n(g))^*\big(\textstyle\bigwedge^i Q_{h,r}\big)
        \otimes^{\mathrm{L}}\textstyle\bigwedge^{s-i}Q_{g,r}.
\]
Tensor the filtration with \(P\) and push it forward. Composition
and the projection formula give the stated terms. For a longer
chain the successive transitivity triangles give the analogous
filtration by several indices.
\end{proof}

No splitting of this filtration is needed. On derived point fibers
the three zeroth cohomology spaces in the triangle have dimensions
\(e_h,e_h+e_g,e_g\), since the disk length bounds both orders
and their sum. The right exact sequence is therefore short exact,
and the polynomials of Proposition~\ref{prop:exteriorweight} multiply.

\subsection{A family crossing the exceptional divisor}

In the blowup chart \(h(u,v)=(u,uv)\), take \(u=a+t\), \(v=0\)
over \(k[a]\). The noncontractible part of \(Q_{h,q}\) is given by
multiplication by \(a+t\) on \(k[a,t]/(t^q)\). Its cokernel is
\(k[a]/(a^q)\). The geometric orders are zero off the origin and one
at the origin, yet the inverse limit of the cokernels is \(k[[a]]\).
Thus even a uniform bound on the pointwise orders leaves room for
increasing thickness over a parameter.

For a family of arcs over a reduced finite type \(k\)-algebra \(L\),
write \(A\) locally for a tangent matrix over \(L[[t]]\).
Let \(K_q(A)\) and \(N_q(A)\) be the kernel and cokernel modulo
\(t^q\), respectively. The cotangent version uses the transpose.
Equality of the fiber dimensions requires no identification of the
two cokernel modules over \(L\).

\begin{lemma}
If \(\operatorname{ord}_t\det A\le r\) on every geometric fiber,
the transition \(K_{q+r}(A)\to K_q(A)\) vanishes. Consequently,
for composable tangent matrices with this bound on \(A_h\),
we have an exact sequence of pro-modules
\[
 0\longrightarrow (N_q(A_g))_q
 \xrightarrow{A_h}(N_q(A_hA_g))_q
 \longrightarrow (N_q(A_h))_q\longrightarrow0 .
\]
\end{lemma}
\begin{proof}
For a vector in the higher kernel, Smith form on each closed fiber
forces all coefficients of degrees below \(q\) to vanish. These
coefficients vanish in \(L\) by reducedness. At fixed \(q\) the
cokernel sequence is exact at the middle and right, and the kernel
on the left is the image of \(K_q(A_h)\) in \(N_q(A_g)\).
Its transition over \(r\) steps is zero, so it defines the zero
pro-object.
\end{proof}

\section{Traces across closed subsets}\label{sec:boundary}

Suppose \(f\colon W\to V\) has a supported trace compatible with
extension from inverse images of opens. Let \(F\subset V\) be closed
and put \(A=(f^{-1}F)_{\mathrm{red}}\). Restricting the input
to \(A\) and restricting its trace to \(F\) both give zero on
families extended from \(W\setminus A\). This common vanishing
provides a comparison for every closed flag. To see why one needs
an intermediate object, we will examine two ways in which the
restriction to \(A\) can lose information.

\subsection{A universal boundary in categorical motivic spectra}

In the pointed presentable category \(\operatorname{CatSH}(k)\)
write \(\Omega R=0\times_R0\). Let \(L_0\) denote the reflection
into the full subcategory defined by \(\Omega R\simeq0\).
To construct it, choose a small family of colimit generators \(G\)
and localize at the maps \(\Sigma G\to0\) for ordinary pointed
suspension \cite{HTT}.
Locality asks exactly that \(\operatorname{Map}_{\operatorname{CatSH}(k)}(G,\Omega R)\)
be contractible for every generator. Lemma~\ref{lem:catcoeff}
places the cochains \(\mathrm{EKGL}_{c,k}^{\mathrm{desc}}(W)\) in this subcategory, also for singular
\(W\) since loops commute with limits. For smooth \(W\), one can also use
\(\mathrm{EKGL}_{c,k}(W)=[\Pi_k^c(W),\mathrm{EKGL}_k]\), since internal Hom in the second
variable preserves the loop pullback. For singular \(W\) the
argument uses \eqref{eq:probes} throughout.

\begin{theorem}[Boundary comparison on flags]\label{thm:boundary}
For \(A\subset W\) closed and \(j\colon U=W\setminus A\hookrightarrow W\)
put
\[
       \partial_W(A)=L_0\operatorname{cofib}
          \big(\mathrm{EKGL}_{c,k}^{\mathrm{desc}}(U)\xrightarrow{j_!}\mathrm{EKGL}_{c,k}^{\mathrm{desc}}(W)\big).
\]
For \(\Omega R\simeq0\), a map \(\partial_W(A)\to R\) amounts to
a map \(\mathrm{EKGL}_{c,k}^{\mathrm{desc}}(W)\to R\) and a nullhomotopy of its restriction along
\(j_!\). The canonical arrow to the boundary has fiber
\begin{equation}\label{eq:boundaryfiber}
           \operatorname{fib}\big(\mathrm{EKGL}_{c,k}^{\mathrm{desc}}(W)\to\partial_W(A)\big)
                    \simeq \mathrm{EKGL}_{c,k}^{\mathrm{desc}}(U).
\end{equation}
If the trace along \(f\) commutes with extension from inverse images
of opens, then for \(A=(f^{-1}F)_{\mathrm{red}}\) there is a natural
span
\begin{equation}\label{eq:boundaryspan}
          \mathrm{EKGL}_{c,k}^{\mathrm{desc}}(A)\longleftarrow\partial_W(A)\longrightarrow \mathrm{EKGL}_{c,k}^{\mathrm{desc}}(F).
\end{equation}
Precomposition with \(\mathrm{EKGL}_{c,k}^{\mathrm{desc}}(W)\) gives source restriction on the left
and target restriction after trace on the right. The comparison
is compatible with closed flags and with numbered towers carrying
these diagrams.
\end{theorem}

\begin{proof}
Both the cofiber and the reflection are formed in \(\operatorname{CatSH}(k)\).
Their mapping properties give the universal assertion. In particular,
Proposition~\ref{prop:localization} supplies the map to \(\mathrm{EKGL}_{c,k}^{\mathrm{desc}}(A)\).
Taking fibers over zero gives maps over \(\mathrm{EKGL}_{c,k}^{\mathrm{desc}}(W)\)
\[
\begin{aligned}
 \mathrm{EKGL}_{c,k}^{\mathrm{desc}}(U)&\longrightarrow
 \operatorname{fib}\big(\mathrm{EKGL}_{c,k}^{\mathrm{desc}}(W)\to\partial_W(A)\big)\\
 &\longrightarrow\operatorname{fib}\big(\mathrm{EKGL}_{c,k}^{\mathrm{desc}}(W)\to \mathrm{EKGL}_{c,k}^{\mathrm{desc}}(A)\big)\\
 &\simeq \mathrm{EKGL}_{c,k}^{\mathrm{desc}}(U)
\end{aligned}
\]
whose composite is the localization equivalence. For any
\(R\) with \(\Omega R\simeq0\), the map \(0\to R\) is a
monomorphism since its diagonal is an equivalence. Both displayed
fibers are therefore subobjects of \(\mathrm{EKGL}_{c,k}^{\mathrm{desc}}(W)\). The maps in both
directions identify the subobjects, proving \eqref{eq:boundaryfiber}
without evaluating a cofiber on sections.

The trace gives a map from the open extension arrow for \(U\subset W\)
to that for \(V\setminus F\subset V\). Applying the construction to
this map gives
\[
     \partial_W(A)\longrightarrow\partial_V(F)\longrightarrow \mathrm{EKGL}_{c,k}^{\mathrm{desc}}(F),
\]
as required. For \(A'\subset A\), extension between the complements
induces \(\partial_W(A)\to\partial_W(A')\). Write \(B_W(A,A')\)
for its fiber. For \(A''\subset A'\subset A\) the fiber sequence
of the composite reads
\[
 B_W(A,A')\longrightarrow B_W(A,A'')
                        \longrightarrow B_W(A',A'').
\]
Naturality of the restriction maps and localization give comparison
maps on these fibers to cochains of the corresponding differences.
All constructions are functorial on diagrams, giving the coherences
for longer flags and for compatible transition maps of towers.
\end{proof}

In particular \(\partial_W(W)\simeq \mathrm{EKGL}_{c,k}^{\mathrm{desc}}(W)\), and
\(B_W(W,A)\simeq \mathrm{EKGL}_{c,k}^{\mathrm{desc}}(W\setminus A)\). For a general difference
we retain the pair of closed subsets in its ambient variety.

\subsection{The domain of the trace on all jets}

For \(\gamma_n\colon J_n(Y)\to Z_n\),
Lemma~\ref{lem:boundedpush} supplies the trace on the whole source.
The second map \(b_n\colon Z_n\to J_n(X)\) is proper, and its direct image
can have positive cohomology. We first give a common bound that
permits the use of Theorem~\ref{thm:kernels} before imposing
connectivity.

Choose a finite affine cover of \(X\) and cover the inverse image
of each member under \(h\) by at most \(c+1\) affine opens.
Every intersection in one of these latter covers is affine by
separatedness, hence affine over the corresponding affine target.
This remains true after base change to \(J_n(X)\), restriction to an
open there and product with a smooth parameter. The alternating
\v{C}ech complex thus bounds the cohomological dimension of
\(b_n\) by \(c\), uniformly in these choices. The same bound holds
for \(J_n(h)\) since \(\gamma_n\) is affine. On a support proper over
the parameter the map to the target product is proper by
separatedness. Coherent cohomology sheaves on this support have
coherent direct images with proper support over the parameter.
The target product is regular, so bounded coherent output is perfect.

For any of these maps \(f\colon W\to V\), the shifted graph and the
shifted diagonal consequently yield a pullback in \(\operatorname{CatSH}(k)\),
\begin{equation}\label{eq:tracedomain}
\begin{aligned}
 \operatorname{Dom}(\operatorname{Tr}_f)
    &=\mathrm{EKGL}_{c,k}(W)
          \times_{\mathrm{EKGL}_{c,k}(V)}\mathrm{EKGL}_{c,k}(V),\\
 &\hspace{-1em}\mathrm{EKGL}_{c,k}(W)
    \xrightarrow{(\mathrm Rf_*(-))[c]}\mathrm{EKGL}_{c,k}(V)
    \xleftarrow{[c]}\mathrm{EKGL}_{c,k}(V).
\end{aligned}
\end{equation}
Here \([c]\) shifts complexes on sections. The shift is fully faithful
on connective complexes, hence monic on their cores. By
Theorem~\ref{thm:represent} and Lemma~\ref{lem:catcoeff}, the
monomorphism criterion for these objects and their pullbacks can
be checked on sections at all Tate levels. Thus \(\operatorname{Dom}(\operatorname{Tr}_f)\)
is a subobject of \(\mathrm{EKGL}_{c,k}(W)\). Its sections are exactly the \(P\)
with \(\mathrm Rf_*P\) connective, and the second projection gives
the unshifted trace there.

\begin{proposition}\label{prop:ambientprojector}
Let \(b=b_n\). On perfect complexes with proper support over the
parameter the operation
\[
                    \operatorname{Proj}_b(P)=\mathrm Lb^*\mathrm Rb_*P
\]
is idempotent. The domain \(\operatorname{Dom}(\operatorname{Tr}_b)\) consists of the connective
inputs for which \(\operatorname{Proj}_b(P)\) is connective. On this domain \(\operatorname{Proj}_b\)
is a projector in \(\operatorname{CatSH}(k)\) onto the normalized subobject
\(\operatorname{Desc}_h(J_n(X))\simeq \mathrm{EKGL}_{c,k}(J_n(X))\) of Theorem~\ref{thm:finite}.
\end{proposition}

\begin{proof}
Take \(Y''\xrightarrow{j}Y'\xrightarrow{g}Y\) as in
Lemma~\ref{lem:dominateweak}. For \(a=hg\) and \(a=gj\) there is a
zigzag of smooth-center blowups over the target \(U\) connecting
\(a\) to the identity. At each vertex the structure
map \(a_i\colon V_i\to U\) gives a unit
\(\mathcal{O}_U\to\mathrm{R}(a_i)_*\mathcal{O}_{V_i}\).
For a step \(b\colon V_i\to V_{i+1}\), the blowup formula gives
\(\mathcal{O}_{V_{i+1}}\simeq\mathrm Rb_*\mathcal{O}_{V_i}\)
by full faithfulness of pullback \cite{Kh}. Thus the units at the
two vertices are identified. The same reasoning applies to an arrow
in the reverse direction. At the identity endpoint the unit is an
equivalence, hence so is the unit for \(a\).

The unit for \(gj\) supplies a retraction of
\(\mathcal{O}_Y\to\mathrm Rg_*\mathcal{O}_{Y'}\).
Applying \(\mathrm Rh_*\) gives a split inclusion whose composite
with the unit for \(h\) is the equivalence for \(hg\). The split
inclusion therefore also has a right inverse. This proves
\(\mathcal{O}_X\simeq\mathrm Rh_*\mathcal{O}_Y\).

Flat base change to the jet space and the parameter, followed by
the projection formula, now gives
\(\mathrm Rb_*\mathrm Lb^*\simeq\mathrm{id}\).
Properness of \(b\) preserves the support condition in both
directions. This proves idempotence on complexes. Moreover \(b\)
is surjective, so derived pullback detects connectivity of perfect
complexes by testing residue field fibers, proving the domain assertion.

In \eqref{eq:tracedomain} the proper pullback \(b^*\) lifts to a
section of the second projection for \(f=b\). Indeed convolution
of the pullback kernel with the shifted direct image kernel gives
the shifted diagonal by the same unit and projection formula.
The projector is the second projection followed by this section.
Its image in \(\mathrm{EKGL}_{c,k}(Z_n)\) is \(b^*\mathrm{EKGL}_{c,k}(J_n(X))\), precisely the normalized
subobject by Theorem~\ref{thm:finite}.
\end{proof}

In the opposite order, convolution gives the structure complex of
\(Z_n\times^{\mathrm{R}}_{J_n(X)}Z_n\) as the kernel for \(\operatorname{Proj}_b\) on
complexes, by derived base change. The reduced relation of
Theorem~\ref{thm:finite} tests descent. The kernel calculates a
direct image followed by pullback, retaining the higher Tor terms
of the diagonal.

\begin{corollary}[Global comparison on connective direct images]\label{cor:globaltrace}
For \(V\subset J_n(X)\) open put \(W=J_n(h)^{-1}(V)\), \(f=J_n(h)|_W\)
and \(\operatorname{Dom}_{J_n(h)}(V)=\operatorname{Dom}(\operatorname{Tr}_f)\). Given \(F\subset V\) closed,
set \(V'=V\setminus F\) and \(A=(f^{-1}F)_{\mathrm{red}}\).
There are natural maps
\[
 \mathrm{EKGL}_{c,k}^{\mathrm{desc}}(A)\longleftarrow
 L_0\operatorname{cofib}\big(\operatorname{Dom}_{J_n(h)}(V')\longrightarrow
                              \operatorname{Dom}_{J_n(h)}(V)\big)
                              \longrightarrow\operatorname{Desc}_h(F).
\]
The map from \(\operatorname{Dom}_{J_n(h)}(V)\) to the middle term has fiber
\(\operatorname{Dom}_{J_n(h)}(V')\). These comparisons respect flags and truncation
for the corresponding cylinders.
\end{corollary}

\begin{proof}
Over \(V\), direct image under \(\gamma_n\) carries the indicated
domain into that for \(b_n\), by composition. Pulling the trace back
to the space of centers therefore gives the projector of
Proposition~\ref{prop:ambientprojector} applied to the affine
direct image.

Extension from \(f^{-1}V'\) commutes with direct image on our
supports, whose images remain closed in the ambient products. It
takes \(\operatorname{Dom}_{J_n(h)}(V')\) into \(\operatorname{Dom}_{J_n(h)}(V)\). Conversely, by
localization an input in \(\operatorname{Dom}_{J_n(h)}(V)\) with zero restriction
to \(A\) comes from \(\mathrm{EKGL}_{c,k}(f^{-1}V')\). Open base change shows that
its direct image there is connective. Hence the fiber over zero of
\(\operatorname{Dom}_{J_n(h)}(V)\to \mathrm{EKGL}_{c,k}^{\mathrm{desc}}(A)\) is \(\operatorname{Dom}_{J_n(h)}(V')\). Apply the fiber
argument of Theorem~\ref{thm:boundary} and use the trace followed
by restriction to \(\mathrm{EKGL}_{c,k}^{\mathrm{desc}}(F)\simeq\operatorname{Desc}_h(F)\) on the right.
For cylinders, truncation on both ambient spaces is smooth affine.
Its direct image preserves connectivity and commutes with the
traces by composition. Localization and the functorial construction
of the boundary give the asserted compatibilities.
\end{proof}

For \(n\ge2r\), every family supported in \(\pi_n(U_r)\) belongs to
this domain by Theorem~\ref{thm:jet} and Lemma~\ref{lem:boundedpush}.
At level zero of the plane blowup, the pushforward of
\(\mathcal{O}_{\mathbb{P}^1}(-2)\) along the exceptional inclusion
is a connective perfect input whose direct image on the plane has
nonzero \(H^1\). Finite normalization still recovers the entire
target in this example.

\subsection{A moving graph on the blowup of the plane}

In the chart \(x=u,\ y=uv\), use subscripts for jet coefficients
and take \(n\ge2\). Consider the map \(f\) induced by the blowup
and the closed immersions \(i,j\) given by
\[
 \begin{aligned}
 f\colon W=\{u_1v_1\ne0\}&\longrightarrow V=\{x_1\ne0\},\\
 i\colon F=\{G=0\}&\hookrightarrow V,\qquad
 j\colon A=\{u_0=0\}\hookrightarrow W,\qquad
 G=x_0y_1-x_1y_0 .
 \end{aligned}
\]
All four spaces are smooth affine. Since
\[
      f^*G=u_0(u_0v_1+u_1v_0)-u_1u_0v_0=u_0^2v_1 ,
\]
\(A\) is the reduction of the inverse divisor.

For \(a=1,2\), let \(P_a\) be the structure sheaf of the finite
subscheme \(u=t+s,\ v=t,\ s^a=0\) of \(W\).
The restrictions \(\mathrm Lj^*P_a\) are equivalent. Indeed,
resolve the fixed coordinates by their common Koszul complex and
\(u_0^a\) by a two-term complex. The latter differential becomes
zero on \(A\), giving the same skyscraper and its shift in both
cases. Yet \(G\) acts by \(s^2=0\) on \(f_*P_a\), so
\[
                \dim_k H^0(\mathrm Li^*f_*P_a)=a .
\]
Thus even on components the ordinary trace followed by restriction
cannot factor through \(\mathrm{EKGL}_{c,k}(A)\). In particular the left arrow in
\eqref{eq:boundaryspan} need not be an equivalence. The next
assertion allows the trace itself to vary.

\begin{theorem}[Obstruction on a smooth boundary]\label{thm:obstruction}
There is no pair of maps
\[
       \Phi\colon \mathrm{EKGL}_{c,k}(W)\to \mathrm{EKGL}_{c,k}(V),\qquad
       \Psi\colon \mathrm{EKGL}_{c,k}(A)\to \mathrm{EKGL}_{c,k}(F),\qquad i^*\Phi\simeq\Psi j^*,
\]
natural in smooth parameters and compatible with framed transfers,
such that \(\Phi\) sends every graph in \(u_0\ne0\) to the graph of
its projection. The same obstruction holds for the numbered towers
with any fixed delay and for their inverse limits, with the same
requirements on graphs and transfers.
\end{theorem}

\begin{proof}
Allow \(s\) to vary freely on the parameter line and let \(P\)
be the graph of \(u=t+s,\ v=t\). Put \(Q=\Phi(P)\) and
\(K=i^*Q\). Over the punctured line the graph condition identifies
\(Q\) with a projected graph on which \(G=s^2\). Consequently \(K\)
is supported over the origin. Since the varieties are affine,
properness of support makes the cohomology modules of both
complexes finite over \(k[s]\).

The quotient of \(H^0Q\) by its \(k[s]\)-torsion is free of rank one.
On this quotient \(G\) acts as \(s^2\), since the equality holds
after inverting \(s\). The Cartier resolution and connectivity of
\(Q\) give a surjection
\begin{equation}\label{eq:boundaryquotient}
              H^0K=H^0Q/GH^0Q\twoheadrightarrow k[s]/(s^2).
\end{equation}

On the source graph \(u_0=s\) is regular. Thus \(j^*P\) is the simple
skyscraper over \(s=0\). The finite syntomic squaring map
\(q\colon s\mapsto s^2\), framed by its monic equation, fixes this
skyscraper under direct image after identifying the two parameter
lines. This works in characteristic two as well. The coordinate
algebra is free of rank two and the monic relation supplies a
hypersurface framing independently of separability. The square
and transfer compatibility force \(q_*K\simeq K\).
On every \(H^iK\) multiplication by \(s\) is therefore conjugate to
its square. This endomorphism is nilpotent by the support condition,
so iteration forces it to vanish. This contradicts
\eqref{eq:boundaryquotient}.

The graph, its restriction and the transfer equivalence are
compatible under truncation at all levels \(n\ge2\).
For a delayed comparison evaluate on the graph at the required
higher level. For a comparison on limits evaluate on the compatible
family and project to any target level \(n\ge2\). Each procedure
gives the same contradiction. Extension of the graph from \(W\)
also tests a comparison on the whole inverse image of \(V\)
whenever that comparison respects open extension.
\end{proof}

\subsection{The multiplicity forced by a smooth test}

For a possibly nonreduced or singular subscheme we use
\emph{literal restriction} to mean derived pullback to the actual
supported perfect complexes on that subscheme. For such tests we
distinguish these complexes from cochains defined using smooth
proper probes.

\begin{proposition}\label{prop:thickness}
For every \(m\ge1\) and \(n\ge\max(2,m)\) the plane blowup has
affine jet opens and a smooth target divisor whose inverse equation
is \(u_0^{m+1}=0\) up to a unit. Under the conditions of
Theorem~\ref{thm:obstruction}, a comparison using literal restriction
to \(u_0^a=0\) on the source requires \(a\ge m+1\). Equality
suffices for the ordinary trace. The test passes through a jet of
Jacobian order one.
\end{proposition}

\begin{proof}
Eliminate successive coefficients of \(v\) from \(y=xv\) by setting
\[
 G_0=y_0,\qquad
 G_j=x_0^j y_j-\sum_{i=1}^j x_i x_0^{i-1}G_{j-i}.
\]
Induction gives \(J_n(h)^*G_j=u_0^{j+1}v_j\), since the sum cancels
all terms of \(u_0^j y_j\) with \(i>0\). Each \(G_j\) is linear
in the \(y\)-coordinates. The coefficient of \(y_0\) in \(G_m\)
is \((-x_1)^m\) modulo \(x_0\). Invert that coefficient and \(x_1\)
on the target and then invert \(v_m\) on the source chart over this
open. Now \(G_m=0\) is smooth, and the graph
\(u=t+s,\ v=t^m\) lies in the chosen opens since the coefficient
is identically \((-1)^m\) there. On the projected graph
\(G_m=s^{m+1}\), while at \(s=0\) the source determinant is \(t\).

The argument for \eqref{eq:boundaryquotient} now gives a quotient
\(H^0K\twoheadrightarrow k[s]/(s^{m+1})\).
The literal source restriction of the graph has parameter module
\(k[s]/(s^a)\) with \(u_0\) acting by \(s\). Transfer along the
framed power map \(q_a\colon s\mapsto s^a\) makes the new parameter
act by zero. A further squaring transfer preserves this entire
object, including its source action. Thus
\(q_*(q_a)_*K\simeq(q_a)_*K\). The nilpotence argument applied
after the first transfer forces \(s^aH^0K=0\) in the original
parameter, proving the bound.

For \(a=m+1\) the pulled-back equation is a nonzerodivisor.
Its two-term resolution computes the derived inverse image as the
literal thickening. Affine base change now factors target restriction
after trace through that thickening. The direct image to the smooth
divisor is connective and coherent by finiteness on supports,
hence perfect.
\end{proof}

\begin{lemma}[A necessary ideal containment]\label{lem:boundaryideal}
Let \(f\colon W\to V\) be a morphism of smooth affine varieties,
let \(F\subset V\) be smooth and closed, and put
\(J=I_F\mathcal{O}_W\). If the ordinary trace followed by restriction
to \(F\) factors even on components through literal restriction to
\(V(L)\subset W\), then \(L\subset J\). This condition suffices
when the inverse image square is Tor-independent.
\end{lemma}

\begin{proof}
If \(z\in L\) survives modulo \(J\), choose a closed point where its
germ survives. By Krull intersection there is a finite local quotient
\(N=\mathcal{O}_{W,p}/\mathfrak{m}_p^b\) with \(z\ne0\) in \(N/JN\).
The cones on multiplication by \(z\) and on zero from \(N\) to
\(N\) are supported connective perfect inputs. Their literal
restrictions to \(V(L)\) agree since the scalar becomes zero.
After trace and restriction to \(F\), their zeroth cohomology
spaces are \(N/(JN+zN)\) and \(N/JN\), of different dimensions.
Conversely \(L\subset J\) allows further restriction to \(V(J)\).
Tor independence identifies this operation followed by direct image
to \(F\) with the desired composite by affine base change.
\end{proof}

\subsection{Higher Tor on a reduced inverse image}\label{sec:tor}

The factorization in Lemma~\ref{lem:boundaryideal} can fail even
for \(L=J\) with \(J\) radical. Consider the blowup chart
\((x,y,z)=(u,uv,uw)\) of the origin in \(\mathbb{A}^3\) on jets
of order \(n\ge1\). In this calculation \(u,v,w\) denote constant
coefficients in the source chart ring \(R\). For the smooth target
test \(F=\{y_0=z_0=0\}\) the inverse ideal is
\[
                      J=(uv,uw)=(u)\cap(v,w).
\]
Let \(N\) be the quotient fixing all higher coefficients at the jet
\((t,0,0)\) and imposing
\[
          u^2=0,\qquad v^2=uv,\qquad vw=w^2=0,\qquad
          (u,v,w)^3=0 .
\]
It has basis \(1,u,v,w,uv,uw\) over \(k\). Tensor the inclusion
\(J\to R\) with \(N\) to get \(m\colon J\otimes_R^{\mathrm{L}}N\to N\).
Compare the cones of \(m\) and of the zero map with the same source
and target. Both are supported connective perfect complexes by
regularity of \(R\).

A free resolution of \(J\) has generators \(b_1,b_2\) in degree
zero and \(c\) in degree \(-1\), with \(dc=-wb_1+vb_2\).
The row \((uv,uw)\) representing the inclusion becomes zero over
\(R/J\), so the cones have equivalent literal restrictions.
Pulling back the Koszul resolution of \(F\) shows that
target restriction after affine direct image is computed on
underlying complexes by tensoring with
\[
         K=\operatorname{Koszul}_R(uv,uw),\qquad
         de_1=uv,\quad de_2=uw .
\]
In \(K\otimes_R^{\mathrm{L}}J\otimes_R^{\mathrm{L}}N\) the element
\(e_1\otimes b_2-1\otimes vc\) has differential
\(vw b_1+(uv-v^2)b_2=0\). Its image under
\(K\otimes_R^{\mathrm{L}}m\) is \(uw\,e_1\). This class is nonzero
in \(H^{-1}(K\otimes_R N)\), since the boundaries are multiples of
\((-uw,uv)\). A multiplier taking \(-uw\) to \(uw\) has constant
term \(-1\) and cannot kill \(uv\).

For a map of these complexes, \(H^{-1}\) of its cone is an extension
of the kernel in degree zero by the cokernel in degree \(-1\).
Passing from the zero map to \(K\otimes_R^{\mathrm{L}}m\) strictly
decreases the cokernel dimension and cannot increase the kernel
dimension. Thus the two target restrictions differ although the
entire classical inverse image is reduced. The comparison in
Theorem~\ref{thm:boundary} applies to this square as well, since
it uses only extension from the complements.

\section[Infinitesimal recovery of traces]{Infinitesimal recovery of traces and the formal boundary}
\label{sec:formaltraces}

Section~\ref{sec:tor} exhibits a reduced inverse image on which
restriction loses some of the trace. We now determine when the
scheme-theoretic inverse image suffices, how far one must thicken it
in general, and what happens on keeping all thickenings. The arguments
use literal pair cochains on singular schemes. In particular no reduction
is made when evaluating on a nilpotent neighborhood.

Let \(f:W\to V\) be a morphism of smooth affine \(k\)-varieties and
\(i:F\hookrightarrow V\) a smooth closed subscheme. Write
\[
 W=\operatorname{Spec}R,\quad V=\operatorname{Spec}A,\quad
 F=\operatorname{Spec}S,\quad S=A/I_F,\quad J=I_FR,\quad
 B_a=\operatorname{Spec}(R/J^a).
\]
The trace to be recovered is
\begin{equation}\label{eq:inf-trace}
 \mathrm{EKGL}_{c,k}(W)\xrightarrow{f_*}
 \mathrm{EKGL}_{c,k}(V)\xrightarrow{i^*}\mathrm{EKGL}_{c,k}(F).
\end{equation}
The first arrow is admissible by finiteness on supports and regularity
of the target. On an affine parameter the transform uses the derived
graph kernel
\[
 K=R\otimes_A^{\mathrm L}S
       \quad\text{over}\quad D=R\otimes_k S .
\]
Thus one tensors the input over \(R\) with \(K\) and retains the
\(S\)-action, with the parameter understood.

\subsection{The complete-intersection criterion}

\begin{lemma}[Derived annihilation]\label{lem:derived-annihilation}
If \eqref{eq:inf-trace} factors on components through literal
restriction to \(\operatorname{Spec}(R/L)\), even just on the
parameter \(\operatorname{Spec}k\), then the multiplication map
\[
 \delta:K\otimes_R^{\mathrm L}L\longrightarrow K
\]
is zero in the derived category of \(R\)-modules.
\end{lemma}
\begin{proof}
Put \(P=K\otimes_R^{\mathrm L}L\). Both \(P\) and \(K\) are perfect
over the regular ring \(R\). If \(\delta\ne0\), localize at a maximal
ideal \(\mathfrak m\) where it survives. For some \(s\) the reduction
of \(\delta\) modulo \(\mathfrak m^s\) is still nonzero. Indeed, in a
finite projective complex representing
\(\mathrm{RHom}_R(P,K)\) a representative of the class cannot belong
to the sum of the boundaries and \(\mathfrak m^s\) times the degree-zero
term for every \(s\), by Krull intersection on the quotient by boundaries.
Take \(N=P^\vee\otimes_R^{\mathrm L}R/\mathfrak m^s\), shifted far
enough to be connective. The map \(\delta\otimes_R^{\mathrm L}N\)
is nonzero on cohomology since it carries the reduction of the identity
of \(P\) to the reduced class of \(\delta\), up to this common shift.

Compare the cones of the map \(L\otimes_R^{\mathrm L}N\to N\) induced
by inclusion and of the zero map with the same endpoints. They are
connective perfect complexes of finite support. The two restrictions
to \(R/L\) agree since a projective resolution of \(L\) in nonpositive
degrees maps to \(R\) by a row in \(L\) in degree zero.
After tensoring with \(K\) the first cone has strictly smaller total
cohomology dimension over \(k\), by the long exact sequence and the
nonzero map just found. This contradicts factorization.
\end{proof}

\begin{theorem}\label{thm:literal-criterion}
The following are equivalent.
\begin{enumerate}
\item The trace \eqref{eq:inf-trace} factors in
\(\operatorname{CatSH}(k)\) through literal restriction to
\(\mathrm{EKGL}_{c,k}^{\mathrm{pair}}(B_1)\).
\item It so factors on components on smooth parameters.
\item \(B_1\hookrightarrow W\) is a regular immersion.
\end{enumerate}
The factorization in the first assertion may be chosen
\(\mathrm{EKGL}_k\)-linear.
\end{theorem}
\begin{proof}
The first assertion implies the second. For necessity apply
Lemma~\ref{lem:derived-annihilation} with \(L=J\). The triangle
for \(J\to R\to R/J\) makes \(K\) a retract of
\(K\otimes_R^{\mathrm L}R/J\) via reduction. Localize at a point of
\(B_1\), still writing \(R\) for the local ring and \(\mathfrak m\)
for its maximal ideal. Pull back regular equations of \(F\) and use
invertible row operations to put their Koszul complex in the form
\[
 K=K_0\otimes_R\bigwedge\nolimits^\bullet R^e,\qquad
 K_0=\operatorname{Koszul}_R(g_1,\ldots,g_c),
\]
where the \(g_i\) minimally generate \(J\) and the exterior factor
has zero differential with its generators in degree \(-1\).
The reduction has zero differential. Include its degree-zero
summand \(R/J\), apply the retraction and project to \(K_0\).
This gives \(s:R/J\to K_0\) inducing the identity on \(H^0\).

Compose the augmentation with \(s\) and represent this endomorphism
of \(K_0\) by a chain map \(v\). We have \(v_0=1\bmod\mathfrak m\).
If \(v_{j-1}=1\bmod\mathfrak m\), then
\(d_j(v_j-1)=(v_{j-1}-1)d_j\) has entries in \(\mathfrak mJ\).
The map induced by \(d_j\) from the \(j\)-th exterior power over the
residue field to
\((J/\mathfrak mJ)\otimes\bigwedge^{j-1}(R/\mathfrak m)^c\)
is injective. For each exterior monomial, deleting a specified index
and recording the corresponding \(g_i\) gives a coordinate occurring
in no other monomial. Thus \(v_j=1\bmod\mathfrak m\).
All components are invertible by Nakayama. Since \(v\) factors
through \(R/J\), the negative cohomology of \(K_0\) vanishes, proving
regularity by the Koszul criterion.

Conversely the graph of \(B_1\to F\) in \(W\times F\) is regular.
It factors as a section of the smooth projection \(B_1\times F\to B_1\)
followed by the base change of \(B_1\hookrightarrow W\).
The kernel \(K\) is obtained by pulling back the diagonal equations
of \(V\) to \(W\times F\). Locally their ideal is the graph ideal,
so the preceding change of generators reduces them to a regular
sequence and redundant zeros. The homology sheaves are vector bundles
on \(B_1\). Moreover the Postnikov tower of \(K\) splits locally as
a tower of \(D\)-complexes. Its successive extension classes vanish
globally since the relevant derived Hom groups localize on the
Noetherian affine scheme \(\operatorname{Spec}D\) and the complexes
are perfect there. Choose a splitting
\(K\simeq\bigoplus_{j\geq0}H^{-j}(K)[j]\).
The right side is a complex on the classical graph. Tensoring
a literal input on \(B_1\) with this complex and pushing to \(F\)
therefore gives the required factorization. The output is connective
and bounded coherent by finiteness on the support, hence perfect
over each smooth parameter times \(F\).
Compatibility with marked spans and the module structure follows
from associativity of derived tensor and the projection formula as
in Theorem~\ref{thm:kernels}. For the singular input use its literal
right levels \eqref{eq:ambient} and Proposition~\ref{prop:support}.
\end{proof}

\subsection{Canonical kernels on sufficiently deep neighborhoods}

A splitting in Theorem~\ref{thm:literal-criterion} can involve a choice.
The following construction works without any splitting.

\begin{theorem}[Finite recovery]\label{thm:rees-recovery}
For some \(a_0\) and every \(a\geq a_0\) the trace
\eqref{eq:inf-trace} has a canonical factorization
\[
 \mathrm{EKGL}_{c,k}(W)\longrightarrow
 \mathrm{EKGL}_{c,k}^{\mathrm{pair}}(B_a)
 \longrightarrow \mathrm{EKGL}_{c,k}(F).
\]
These factorizations commute with restriction from larger exponents.
\end{theorem}
\begin{proof}
For an ideal \(I\) of a ring \(D\) use the extended Rees algebra
\[
 \mathcal R(D,I)=\bigoplus_{n\in\mathbb Z} I^{\max(n,0)}t^n
      \subset D[t,t^{-1}],\qquad u=t^{-1}.
\]
Let \(H\) be the diagonal ideal in \(A\otimes_k A\) and let \(I=HD\)
via \(f\) and \(i\). This is the graph ideal, containing \(JD\).
Put
\[
 \mathcal M=
 \mathcal R(D,I)\otimes^{\mathrm L}_{\mathcal R(A\otimes_k A,H)}
 A[u],\qquad
 Q_a=\left(
 (\mathcal R(D,I)/(u^a))
 \otimes^{\mathrm L}_{\mathcal R(A\otimes_k A,H)}A[u]
 \right)_0 .
\]
The map to \(A[u]\) sends \(Ht\) to zero and reduces coefficients
along the diagonal. Subscripts refer to internal degree.
Multiplication by \(u^a\) on the first algebra is injective and gives
a triangle
\begin{equation}\label{eq:rees-triangle}
             \mathcal M_a\longrightarrow\mathcal M_0
                    \longrightarrow Q_a.
\end{equation}
The degree-zero ring of \(\mathcal R(D,I)/(u^a)\) is \(D/I^a\),
so \(Q_a\) carries a genuine action of \((R/J^a)\otimes_k S\).

Here is the local calculation. For regular generators \(z_1,\ldots,z_m\)
of \(H\), the extended Rees algebra on the diagonal chart is obtained
by adjoining \(u,Z_j\) with \(uZ_j=z_j\). Indeed \(u\) is regular
on this presentation by regularity of the equations modulo \(u\),
and inverting \(u\) identifies it with the stated Laurent algebra.
The elements \(Z_j\) form a regular sequence, as is seen by taking
them first in the combined sequence of the \(Z_j\) and \(uZ_j-z_j\).
Thus \(\mathcal M\) is the graded Koszul complex on \(g_jt\) where
\(g_j\) is the image of \(z_j\). Each exterior generator has internal
degree one. Inverting \(u\) identifies \(\mathcal M_0\) with \(K\)
since the degree-zero strand already consists of the full ordinary
Koszul complex. The degree-\(a\) strand maps to its subcomplex with
terms
\[
             I^{\max(a-j,0)}\bigwedge\nolimits^j D^m
                      \quad\text{in degree }-j .
\]
Away from the graph both complexes are zero in the derived category.

For \(a\geq m\) this strand agrees with the corresponding strand
over the ordinary Rees algebra \(\bigoplus_{n\geq0}I^nt^n\).
The Koszul homology over that Noetherian graded ring is finitely
generated and annihilated by the \(g_jt\), which generate its entire
positive-degree ideal. Hence the homology is zero in large degrees.
A finite cover gives one bound. The map \(K\to Q_a\) in
\eqref{eq:rees-triangle} is then an equivalence over \(D\).

Apply the kernel \(Q_a\) to a literal input by tensoring over \(R/J^a\)
and projecting to \(F\). It is bounded coherent, connective and
supported on a scheme finite over \(B_a\), since the graph ideal
defines a closed graph and its powers give finite thickenings over
the source. Finiteness on support and regularity of the output give
admissibility as in Theorem~\ref{thm:literal-criterion}. Restriction
of an ambient input followed by this transform computes its tensor
product with \(K\) over \(R\). The quotient maps in \(u\) give the
comparisons \(Q_{a'}\to Q_a\) for \(a'\geq a\), equivalences after
restriction of scalars. This proves the compatibility.
\end{proof}

\begin{corollary}[A fixed jet test]\label{cor:rees-jets}
Let \(Y\to X\) be a morphism of smooth affine varieties.
For a fixed smooth closed \(F_N\subset J_N(X)\), put
\(F_n=J_n(X)\times_{J_N(X)}F_N\) for \(n\geq N\).
One bound in Theorem~\ref{thm:rees-recovery} works for all these
tests. The recovered traces commute with truncation.
\end{corollary}
\begin{proof}
The inverse ideal at level \(n\) is the extension of that at \(N\).
In local affine-bundle coordinates a truncation replaces \(D\) by
\(D[x_1,\ldots,x_l,y_1,\ldots,y_s]\), with \(x\) the new source
coordinates and \(y\) the new test coordinates. The graph ideal adds
the equations \(y_j-h_j(x)\). In the Rees algebra write
\(y_j=h_j(x)+uZ_j\). This gives a polynomial extension by \(x,Z\),
as one sees by the translation of the \(y\)-variables. The extra
Koszul generators have differentials \(Z_j\). They are regular
also modulo \(u^a\), so eliminating them gives the old calculation
with \(x\) adjoined, with the new test coordinates acting by \(h_j(x)\).
In particular the bound at level \(N\) persists. The comparison is
induced by the map of diagonal ideals under truncation. After forgetting
the new target variables it identifies the new kernel with pullback
of the old kernel in the source. The elimination checks this canonical
map locally, so it glues and composes. Restriction of scalars in the
new variables gives the asserted trace square.
\end{proof}

In Proposition~\ref{prop:thickness} the tests themselves varied.
The bound here is relative to the powers of the scheme-theoretic
inverse ideal of a fixed test.

\subsection{A sharp bound in terms of codimension}

\begin{theorem}\label{thm:sharp-inf}
Suppose \(k\) has characteristic zero and \(F\) has pure codimension
\(r\geq1\) in \(V\). Then \eqref{eq:inf-trace} factors through
literal restriction to
\[
                \operatorname{Spec}(R/\overline{J^r}),
\]
where the bar denotes integral closure of the ideal. In particular
restriction to \(B_r\) suffices. The exponent \(r\) is optimal even
for radical \(J\).
\end{theorem}
\begin{proof}
Discard components mapping entirely into \(F\), on which the assertion
is immediate. Principalize \(J\) by a succession
\(\mu:Y\to W\) of blowups with smooth centers
\cite[Theorem~1.0.1]{W}. Then \(J'=J\mathcal O_Y\) is invertible
and \(\mathrm R\mu_*\mathcal O_Y=\mathcal O_W\), the latter by full
faithfulness of pullback for each blowup \cite[Theorem~C]{Kh}.
The derived graph kernel on \(Y\times F\) is the derived pullback
of \(K\). Its classical graph is the graph of a Cartier divisor
in \(Y\) mapping to \(F\), hence a regular immersion of codimension
\(1+\dim F\) locally on each relevant component. There are
\(\dim V\) diagonal equations. The excess is \(r-1\).

The Rees construction is sheaf-theoretic and applies on \(Y\times F\).
Locally the equations reduce by row operations to regular generators
of the graph ideal and \(r-1\) zeros. For a regular sequence the
corresponding generators multiplied by \(t\) form a regular sequence
in the extended Rees algebra by the presentation in
Theorem~\ref{thm:rees-recovery}. Their Koszul homology is the graph
ring with \(u\) adjoined in degree \(-1\) internally. The remaining
exterior generators contribute internal degrees from \(0\) to \(r-1\).
Consequently \(\mathcal M_r\) is acyclic and \(Q_r\) represents the
derived graph on \(Y\times F\) over the thickening by \((J')^r\).

Every element integral over \(J^r\) pulls back into \((J')^r\)
since \(Y\) is normal and this ideal is invertible. Thus the map
from the thickening factors through the asserted subscheme of \(W\).
Push \(Q_r\) forward along this proper map times \(F\). The resulting
complex, viewed on \(W\times F\), is \(K\) by the projection formula
and \(\mathrm R\mu_*\mathcal O_Y=\mathcal O_W\). In particular its
cohomology is connective, bounded and coherent with the required
support, properties detected after the closed pushforward. It gives
the asserted transform. This establishes existence at the sharp
bound independently of the eventual canonical construction on \(W\).

For sharpness take the blowup chart
\[
 (x,y_1,\ldots,y_r)=(d,dz_1,\ldots,dz_r),\qquad
 F=V(y_1,\ldots,y_r).
\]
Write \(S_0=k[z_1,\ldots,z_r]\), \(Z=(z_1,\ldots,z_r)\) in \(S_0\)
and \(R=S_0[d]\). Then \(J=dZR=(d)\cap ZR\) is radical. Eliminating
the equation \(x=d\) gives
\(K=\operatorname{Koszul}_R(dz_1,\ldots,dz_r)\).
In the Rees calculation this elimination is the single extra
variable calculation of Corollary~\ref{cor:rees-jets}.
For \(a=r\), division by \(d^{r-j}\) in exterior degree \(j\)
identifies the filtered subcomplex with
\[
         Z^{r-j}R\otimes_{S_0}\bigwedge\nolimits^j S_0^r
\]
with ordinary Koszul differential on \(z_1,\ldots,z_r\).
Giving each exterior generator degree one, these are the strands
of total degree at least \(r\) in the Koszul resolution of \(k\),
extended by \(d\). They are exact, proving the upper bound for this
example in every characteristic.

Suppose \(1\leq a<r\) suffices. Precomposition with the unit of \(K\)
in Lemma~\ref{lem:derived-annihilation} shows that
\(J^a\to R\to K\) is null. Choose a finite free resolution
\(F_\bullet\to Z^a\) over \(S_0\), with homological indices.
Identify \(J^a\) with \(Z^a\otimes_{S_0}R\) by multiplication by
\(d^a\). On the extended free resolution the map to \(K\) is
\(d^a\epsilon\) in degree zero, where \(\epsilon:F_0\to Z^a\subset S_0\).
Let \(K_\bullet(z)\) be the ordinary Koszul resolution with differential
\(\partial_z\). A nullhomotopy \(H_j\) takes values in
\(K_{j+1}(z)[d]\) with differential \(d\partial_z\). Taking the
coefficient \(h_j\) of \(d^{a-j-1}\) in \(H_j\) gives
\[
 \partial_z h_0=\epsilon,\qquad
 \partial_z h_j=-h_{j-1}\partial_F\quad(1\leq j<a),
 \qquad h_{a-1}\partial_F=0 .
\]
The last equality is the constant coefficient in degree \(a\).

Set \(B_j=\operatorname{im}(\partial_z:K_j(z)\to K_{j-1}(z))\).
Then \(B_1=Z\). The short exact sequences
\[
         0\longrightarrow B_{j+1}\longrightarrow K_j(z)
          \longrightarrow B_j\longrightarrow0,\qquad 1\leq j<r,
\]
give successive connecting maps from
\(\operatorname{Hom}_{S_0}(Z^a,Z)\) to
\(\operatorname{Ext}_{S_0}^a(Z^a,B_{a+1})\).
Lifting the inclusion \(Z^a\hookrightarrow Z\) along these sequences
on \(F_\bullet\) gives exactly the displayed equations, up to signs.
The last equation makes the resulting class zero.

On the other hand \(\operatorname{Hom}_{S_0}(Z^a,S_0)=S_0\) and
\(\operatorname{Ext}_{S_0}^j(Z^a,S_0)=0\) for \(1\leq j\leq r-2\).
Indeed \(S_0/Z^a\) has a finite filtration by \(k\), whose Ext into
\(S_0\) is concentrated in degree \(r\) by the Koszul resolution.
The first connecting class is nonzero since a lift through
\(K_1(z)=S_0^r\) would express multiplication by \(1\) on \(Z^a\)
as multiplication by an element of \(Z\). The remaining connecting
maps are injective by the Ext vanishing. This contradiction proves
the lower bound.
\end{proof}

In Section~\ref{sec:tor}, \(r=2\), and the higher jet variables are
independent parameters after eliminating the free target coordinates.
The quotient kernel at the first sufficient exponent is simply
\[
      \left[(R/J)^2 \xrightarrow{(uv,uw)} R/J^2\right]
                   \quad\text{in degrees }-1,0.
\]
Thus the first infinitesimal neighborhood restores the contribution
that is missing on the reduced inverse image.

\subsection{Trace on the formal boundary}

We now allow any closed \(F\subset V\), with \(W,V\) still smooth
affine. Put \(F_b=\operatorname{Spec}(A/I_F^b)\).
Define the formal boundary by the limit of literal restrictions
\[
 \widehat{\mathrm{EKGL}}_{c,k}(W,B_1)
      =\lim_{a\geq1}\mathrm{EKGL}_{c,k}^{\mathrm{pair}}(B_a).
\]
This is a loop-zero object and a module in
\(\operatorname{CatSH}(k)\). Cofinality of powers for ideals with
the same radical makes it independent of the chosen scheme structure
on the closed set. The restrictions from \(W\) kill the open
complement with their canonical nullhomotopies. Consequently
Theorem~\ref{thm:boundary} gives a comparison
\begin{equation}\label{eq:formal-comparison}
       \partial_W((B_1)_{\mathrm{red}})
             \longrightarrow\widehat{\mathrm{EKGL}}_{c,k}(W,B_1).
\end{equation}

\begin{theorem}[Formal trace]\label{thm:formal-trace}
There is a canonical \(\mathrm{EKGL}_k\)-linear morphism
\[
 \widehat{\mathrm{EKGL}}_{c,k}(W,B_1)
      \xrightarrow{\;\widehat f_*\;}
 \widehat{\mathrm{EKGL}}_{c,k}(V,F)
\]
compatible with ambient trace, composition and further restriction
along closed flags. Its projection to each \(F_b\) factors through a
finite stage of the source. For \(b=1\) and smooth \(F\) the resulting
finite formula is that of Theorem~\ref{thm:rees-recovery}.
\end{theorem}
\begin{proof}
We first give a simultaneous construction. Work over a smooth affine
parameter \(T=\operatorname{Spec}L\). Write \(R_L=R\otimes_k L\)
and \(A_L=A\otimes_k L\), and complete in \(J\) and \(I_F\),
respectively. The right levels of the limit on this parameter are
the cores of connective perfect complexes \(P\) over \(\widehat R_L\)
whose reduction modulo \(J\) has support finite over \(T\).
Indeed Proposition~\ref{prop:support} computes the finite levels,
and compatible systems of perfect complexes are effective over the
complete ring by \cite[Tag~09AW]{St}. Full faithfulness follows
by applying derived completeness to the perfect Hom complexes.
Connectivity is detected modulo \(J\) by Nakayama, since every
maximal ideal contains \(J\). All reductions have the same underlying
support.

Take restriction of scalars along \(\widehat A_L\to\widehat R_L\).
We check finiteness carefully. Each \(M=H^j(P)\) is finite over
\(\widehat R_L\), and \(M/JM\) is finite over \(L\). Indeed its support
lies in the support of the derived reduction by local Nakayama, and
a coherent thickening of a finite support is finite. Lift generators
over \(L\). They generate \(M\) over \(\widehat A_L\), since
\(J\widehat R_L=I_F\widehat R_L\). More explicitly one corrects an
expression modulo \(I_F^nM\) by coefficients in \(I_F^n\widehat A_L\)
to obtain one modulo \(I_F^{n+1}M\), and passes to the limit by
completeness and separatedness. Also \(\widehat A_L\) is regular
of finite dimension. At a maximal ideal its local completion equals
the completion of the corresponding regular local ring of \(A_L\),
since the powers of the maximal ideal contain the corresponding
powers of \(I_F\). This also bounds the dimensions by \(\dim A_L\).
Thus the result is connective perfect. Its reduction modulo \(I_F^b\)
has finite support over \(T\) by the same support calculation.

To see the finite formula put \(S_b=A/I_F^b\). Reduction of this
restriction of scalars is
\begin{equation}\label{eq:completed-trace}
 P\otimes^{\mathrm L}_{\widehat R_L}
        \left((R\otimes_A^{\mathrm L} S_b)\otimes_k L\right).
\end{equation}
Indeed the parenthesized kernel is unchanged by derived extension
to \(\widehat R_L\), since completion is flat and its bounded coherent
cohomology is killed by \(J^b\). Associativity gives the formula.
Use the construction of Theorem~\ref{thm:rees-recovery} with \(S_b\)
in place of \(S\). The diagonal of \(V\) is still regular, and the
graded Noetherian argument still applies. The graph ideal now contains
\(J^b(R\otimes_k S_b)\). Hence for \(a\) sufficiently large the
quotient kernel \(Q_{a,b}\) has an action of
\((R/J^{ab})\otimes_k S_b\) and is equivalent over \(R\otimes_k S_b\)
to \(R\otimes_A^{\mathrm L}S_b\). Extension to the completion
preserves this comparison. Thus \eqref{eq:completed-trace} uses only
the reduction of \(P\) to \(B_{ab}\).

In fact the finite transform is defined on every literal input on
\(B_{ab}\). Although \(F_b\) may be singular, the kernel has finite
Tor amplitude over \(S_b\), as follows from the comparison and finite
global dimension of \(A\). A perfect input is a retract of a finite
complex of finite free modules locally on the affine product, or
equivalently is represented there by a bounded finite projective
complex. Tensoring with it preserves finite Tor amplitude over
\(S_b\otimes_k L\). Coherence after projection follows from finiteness
on the support as before. The output is therefore perfect.
Connectivity follows by right exactness of derived tensor on
connective complexes.

We spell out the compatibilities. The finite kernel formula commutes
with derived pullback of parameters. For a marked span with finite
syntomic left arrow, direct image along that arrow is restriction
of scalars, which commutes with the kernel by the projection formula.
The same applies to the finite derived supports in the power
relations, using derived tensor throughout. These comparisons commute
with the action by perfect complexes on the parameter, including the
Tate structure maps. They are the associativity comparisons of
iterated tensor products, hence coherent for strings of spans as in
Theorem~\ref{thm:kernels}. This verifies the construction on the
literal right levels and so in \(\operatorname{CatSH}(k)\).
One can check these comparisons at any fixed target level by taking
the source exponent sufficiently large. The allowable exponents
form a cofinal tail and the quotient maps give the comparisons there.

For an ambient input formula \eqref{eq:completed-trace} is ordinary
derived reduction after pushforward. For \(F'\subset F\), reduction
to any thickening defined by \(I_{F'}^b\) uses the same formula
since \(I_F^b\subset I_{F'}^b\). Composition for successive inverse
images of a closed set is composition of restriction of scalars on
the completed rings. All three identities use the canonical tensor
comparisons and so are compatible with each other.
\end{proof}

\subsection{The image of the universal boundary}

The comparison \eqref{eq:formal-comparison} need not be an equivalence.
A distinction is needed here between the image of the boundary and
the image of actual ambient families. The boundary was constructed
by a colimit, so a calculation on ambient families alone would not
settle the first question.

\begin{proposition}\label{prop:bounded-formal}
Let \(W=\mathbb A^1_k\) with coordinate \(x\), and \(B_1=\{0\}\).
On components evaluated at \(\operatorname{Spec}k\), the image of
\eqref{eq:formal-comparison} consists exactly of the connective
perfect complexes over \(k[[x]]\) with torsion cohomology.
In particular the system \((k[x]/x^a)_a\) is missed.
\end{proposition}
\begin{proof}
At each right Tate level of the formal boundary retain the union of
components satisfying
\begin{equation}\label{eq:formal-bounded}
       \sup_a\sum_i\dim_{\kappa(t)}H^i(P_a|_t)<\infty
          \qquad\text{for each geometric parameter point }t.
\end{equation}
Here \(P_a|_t\) is the derived parameter fiber, retaining its
\(x\)-action. The bound may depend on \(t\).

We verify that this defines a subobject in \(\operatorname{CatSH}(k)\).
The condition is additive and preserved by pullback. It is detected
on a Nisnevich cover, and on the blowup and center of an elementary
blowup square, by lifting geometric points. Thus both descent
relations restrict from the ambient object. All marked finite
kernels preserve the condition. Over a geometric point the derived
support has a bounded Postnikov filtration with finite length
homology. Refining into residue fields and tensoring with the input
bounds the resulting total dimension by a fixed finite sum of the
bounds at the image points. This also treats products with auxiliary
smooth parameters.

For clarity, consider the power relation after tensoring with
\(h(U)\). A map from either side to an ambient right level is
classified by an ambient family on \(B'\times U\), by the power
relation and the periodic right levels. Its values on kernels are
given by their marked actions. Hence a bounded family gives a map
to the retained components on both sides. Conversely on either side
evaluate at \(j\) split zeros with the identity labels on
\(B'\times U\). The result is
\(\bigoplus_{i=0}^j P_a[i]^{\oplus\binom ji}\), containing \(P_a\)
as a summand. Thus the two mapping spaces select the same components.
The argument for \(j=1\) also restricts the Tate loop equivalence.
Representables generate under colimits, so these checks suffice for
the monoidal relations. Lemmas~\ref{lem:tatelevels}
and~\ref{lem:catcoeff} now give the claimed subobject with zero loops.

Every ambient family satisfies \eqref{eq:formal-bounded} after
restriction. On a geometric fiber the reduction is the cone of
multiplication by \(x^a\), of total dimension bounded by twice that
of the original fiber by proper support. Thus the ambient map factors
through the subobject. Its restriction along open extension is zero
there, by the monomorphism to the formal boundary. The universal
property in Theorem~\ref{thm:boundary} therefore factors
\eqref{eq:formal-comparison} itself through this subobject.

Over \(k[[x]]\) a perfect complex is a sum of shifts of finite free
modules and cyclic torsion modules, by the structure theorem over a
discrete valuation ring and vanishing of higher Ext. A free summand
contributes \(a\) to the dimension at stage \(a\), whereas
\(k[[x]]/(x^b)\) contributes \(2\min(a,b)\) by its two-term
resolution. The bounded objects are consequently exactly the torsion
ones. Each is obtained from an actual ambient complex by replacing
each cyclic summand by \(k[x]/(x^b)\) in the same degree. This proves
the converse on components.
\end{proof}

\begin{example}[A bounded family without an ambient lift]
Over \(k=\mathbb Q\) use the smooth parameter
\(\operatorname{Spec}\mathbb Q[t]\). The complex
\[
             \mathbb Q[t][[x]]/(t-\log(1+x))
\]
is perfect by its two-term free resolution. Its reductions have
finite support over the parameter. At a geometric point with \(t\ne0\)
the differential is a unit modulo \(x^a\). At \(t=0\) it is \(x\)
times a unit, giving total dimension two for every \(a\).
Thus \eqref{eq:formal-bounded} holds.

An ambient perfect family with proper support has cohomology finite
over \(\mathbb Q[t]\). Some monic polynomial in \(x\) over this ring
annihilates it, and by flatness also annihilates the cohomology of its
completion. But the displayed quotient identifies with \(\mathbb Q[[x]]\)
via \(t=\log(1+x)\), by the change of variable
\(t\mapsto t+\log(1+x)\). The polynomial would give an algebraic
relation for \(\exp(t)-1\) over \(\mathbb Q(t)\). In a shortest
nontrivial relation among powers of \(\exp(t)\), divide by one
term and differentiate. Minimality forces every other rational
coefficient \(c\) to satisfy \(c'/c=-j\) for a nonzero integer \(j\),
impossible by the order at infinity. Hence the family has no ambient
lift. This last assertion concerns actual ambient families and leaves
open whether the universal boundary supplies further parameterized
classes.
\end{example}

\section{Measurable sets and marked diagrams}\label{sec:measure}

A cylinder has two invariants that play different roles in approximation.
Its codimension records the size of its support in a fixed arc space.
Its class in \(\mathcal{M}_k\) records the result of applying geometric
scissors and normalizing by the ambient jet dimension. We first complete
the diagrams of compact cochains by allowing small exceptional sets.
We then compute a scalar from such a diagram at each precision.

\subsection{Countable covers and codimension}

Let \(X\) be smooth of pure dimension \(d\) over the perfect field \(k\).
We use the underlying set \(|J_\infty(X)|\) of the arc scheme. Equivalently,
one can specify arcs over all extension fields, identifying two arcs when
they agree over a common field extension. For an arrow on arc schemes we
use the same symbol for the map of underlying sets. Cylinders have
constructible defining loci, with
\(c_X(B)=(n+1)d-\dim \pi_n(B)\) at any defining level \(n\).

\begin{lemma}\label{lem:cover}
A cover of a cylinder by cylinders admits a finite subcover.
\end{lemma}
\begin{proof}
The jet schemes are quasi-compact and quasi-separated and the transition
maps are affine. Their inverse limit therefore has compact Hausdorff
constructible topology, in which the projections are continuous
\cite{St}. A constructible subset of \(J_n(X)\) is clopen in this topology.
Its inverse image is compact and every covering cylinder is open.
\end{proof}

Using all scheme points is essential to this argument. For example, over
a countably infinite algebraically closed field, the fibers at the
individual \(k\)-rational centers of the affine line cover its \(k\)-valued
arcs with no finite subcover. They miss the generic center.

For \(A\subset |J_\infty(X)|\) let \(c_X(A)\) be the supremum of the integers
\(p\ge0\) for which \(A\) has a countable cover by cylinders of codimension
at least \(p\). For a cylinder the lemma reduces such a cover to a finite
one, and comparison of dimensions at a common level recovers the original
value. In particular \(c_X(\varnothing)=\infty\). Combining covers gives
\[
             c_X\Big(\bigcup_i A_i\Big)=\inf_i c_X(A_i)
\]
for every countable family.

\begin{definition}
A set \(A\) is \emph{measurable} if for every integer \(p\ge1\) it has
a cylinder approximation \(A^{(p)}\) satisfying
\(c_X(A\mathbin{\triangle} A^{(p)})\ge p\).
A set of infinite codimension is \emph{negligible}.
\end{definition}

Negligible sets are measurable by approximation with the empty cylinder.
Finite Boolean operations preserve measurability, since their errors
are contained in the union of the individual errors. A countable union
of measurable sets of codimensions tending to infinity is measurable
as well. At each precision one can discard a tail and approximate the
remaining finite union.

\subsection{Keeping the ambient restrictions}

For an open cylinder \(U\) let \(\mathcal{O}(U)\) be its poset of open
subcylinders. The ambient diagram \(\mathcal{A}_X\) assigns
\(\mu_{X,\bullet}^{\mathrm{cat}}(V)\) to \(V\), with extension by zero for inclusions.
Using the numbered towers of Definition~\ref{def:integral}, put
\[
 \begin{aligned}
 \mathcal{F}_X(U)&=\operatorname{Fun}
       \big(\mathcal{O}(U),\operatorname{Tow}(\operatorname{CatSH}(k))\big),\\
 \mathcal{G}_{X,p}&=\operatorname*{colim}_{U}
                  \mathcal{F}_X(U),\qquad
 \mathcal{G}_X=\lim_{p\ge1}\mathcal{G}_{X,p}.
 \end{aligned}
\]
At precision \(p\) the colimit runs over \(U\) with
\(c_X(J_\infty(X)\setminus U)\ge p\), by restriction to smaller opens.
Finite intersections make this system filtered. The maps from precision
\(p+1\) to \(p\) allow a larger exceptional set.

For marked chains use the same construction with
\[
 \operatorname{Fun}\big(\mathbb{Z}_{\ge0},\mathcal{F}_X(U)\big)
     \times_{\mathcal{F}_X(U)}\{\mathcal{A}_X|_{\mathcal{O}(U)}\}
\]
in place of \(\mathcal{F}_X(U)\), using evaluation at zero. In particular
the first diagram is identified with the ambient one, and one open
serves for the whole chain.

For a cylinder \(B\) form closed cylinders
\[
 F_0=\overline B,\qquad
 F_{2i+1}=\overline{F_{2i}\setminus B},\qquad
 F_{2i+2}=\overline{F_{2i+1}\cap B}.
\]
Take closures at a defining level. Truncations are open surjections,
so the construction is independent of that level and commutes with
restriction to open cylinders. At the chosen level the constructible
set defining each \(F_i\) contains a dense open subset of \(F_i\).
Consequently the dimension drops strictly until the chain becomes
empty. The associated diagram on \(V\) is
\[
 \mu_{X,\bullet}^{\mathrm{cat}}(V)\longrightarrow\mu_{X,\bullet}^{\mathrm{cat}}(V\cap F_0)
       \longrightarrow\mu_{X,\bullet}^{\mathrm{cat}}(V\cap F_1)\longrightarrow\cdots .
\]
The arrows are closed restrictions, natural for open extension by base
change. Localization identifies the fibers for the pairs
\((F_{2i},F_{2i+1})\) with the towers of the locally closed pieces of
\(B\) in \(V\).

\begin{proposition}\label{prop:precision}
Two cylinders give equivalent marked chains at precision \(p\) exactly
when their symmetric difference has codimension at least \(p\).
Approximation gives a compatible system of marked chains for every
measurable set. Two systems are equivalent precisely when the sets
agree outside a negligible set.
\end{proposition}
\begin{proof}
For cylinders \(B,B'\) satisfying the bound, remove
\(\overline{B\mathbin{\triangle}B'}\), which has the same codimension as
the difference. The chains then coincide. Conversely, an equivalence
in the filtered colimit holds on some common allowed open \(U\).
Indeed the map, its inverse and the two homotopies are finite data in
the category of entire chains. Evaluate at \(U\) and take tower limits.
Test the composites from the ambient term with the compatible
Dirac sections of Lemma~\ref{lem:skyscraper}, using arcs over finite
extensions of \(k\). These suffice to compare two cylinders. A nonempty
difference at a common defining level contains a closed point. Its
residue field is finite separable over \(k\) by perfectness, and its jet
extends to an arc over that same field by smoothness. The composites thus
recover each \(F_i\) on \(U\) as a cylinder, hence recover \(B\) there
by taking the union of the differences \(F_{2i}\setminus F_{2i+1}\).

At precision \(p\) any two approximations of accuracy at least \(p\)
satisfy the bound just proved. For a finite family of such approximations,
remove the closures of all pairwise differences. The identifications
there are identities, compatible under further restriction. These common
opens supply all the coherences for the system and for changes of
approximations. Finally, the difference of two measurable sets is
contained in the union of their two approximation errors and the
difference of their approximations. The same containment with the two
pairs interchanged proves the converse.
\end{proof}

\subsection{The scalar measure}

Give \(\mathcal{M}_k\) the additive dimension filtration
\[
 F^p\mathcal{M}_k=
 \big\langle [P]\mathbb{L}^{-j}\mid \dim P-j\le -p,\ j\in\mathbb{Z}\big\rangle,
 \qquad
 \widehat{\mathcal{M}}_k=\lim_{p\to\infty}\mathcal{M}_k/F^p\mathcal{M}_k .
\]
On the completion \(F^p\) denotes the kernel of the corresponding
projection. Products extend because \(F^p F^q\subset F^{p+q}\) and a
Cauchy sequence lies in some \(F^a\) with \(a\) fixed. We need no
injectivity assumption on the completion map.

\begin{theorem}\label{thm:measure}
The marked system of a measurable set \(A\) determines
\begin{equation}\label{eq:approxvolume}
 \mu_X(A)=\lim_{p\to\infty}
  [\pi_{n_p}(A^{(p)})]\mathbb{L}^{-(n_p+1)d}
                 \quad\text{in }\widehat{\mathcal{M}}_k
\end{equation}
for any defining levels \(n_p\). The measure is countably additive on
disjoint measurable families with measurable union. For \(c=c_X(A)<\infty\)
one has \(\mu_X(A)\in F^c\setminus F^{c+1}\). Thus the sets of measure
zero are precisely the negligible sets.
\end{theorem}
\begin{proof}
At precision \(p\) recover the cylinder on any allowed open carrying a
representative chain. Discarding the complement changes its volume by
an element of \(F^p\). By Proposition~\ref{prop:precision} and the
geometric scissors calculation of Theorem~\ref{thm:reconstruct}, the
resulting residue is independent of all choices. These residues are
compatible and finitely additive. Sets of codimension at least \(p\)
have zero residue modulo \(F^p\).

Suppose \(A=\coprod_i A_i\). Choose cylinder approximations \(B,B_i\)
at precision \(p\) and cover all their errors together by a countable
family of cylinders of codimension at least \(p\). This family and the
\(B_i\) cover \(B\). By Lemma~\ref{lem:cover} finitely many suffice.
Outside the error family the selected \(B_i\) partition \(B\), and every
omitted \(B_i\) is empty there. Hence only finitely many parts contribute
at this precision and their residues sum to the residue of \(A\).

For finite \(c\), a cylinder approximation \(B\) at precision \(c+1\)
has codimension exactly \(c\) by the union bound in both directions.
For any defining level \(n\) the class
\([\pi_n(B)]\mathbb{L}^{-(n+1)d}\) lies outside \(F^{c+1}\mathcal{M}_k\) by
Lemma~\ref{lem:topdim}. This detects a nonzero residue of the limit
modulo \(F^{c+1}\), as required.
\end{proof}

\subsection{Distortion under a birational map}

Let \(h\colon Y\to X\) be proper birational between smooth irreducible
varieties of dimension \(d\). We first prove facts that require no
choice of a resolution. Write \(E_{\ge m}\) for the arcs of Jacobian
order at least \(m\), including infinite order, and \(S_e=J_\infty(h)(E_e)\)
for finite \(e\).

\emph{Lifting a scheme point.}
Fix \(\gamma\in|J_\infty(X)|\), put \(K=\kappa(\gamma)\), and consider
the inverse system
\[
                   J_n(Y)\times_{J_n(X)}\operatorname{Spec} K
\]
using the truncations of the given \(K\)-arc. All stages are nonempty
by Lemma~\ref{lem:prolongfield}. Their constructible
topologies are compact Hausdorff and the transition maps are continuous.
The inverse limit of these spaces is nonempty by compactness, since any
finite list of compatibility conditions is satisfiable at a sufficiently
high stage. Compatible points give a point of the inverse limit scheme.
Indeed their residue fields form a directed system of fields, and the
resulting points over its direct limit are compatible at every level. We obtain a lift of \(\gamma\), allowing an extension of its
residue field. This assertion of surjectivity on scheme points is all
that is needed.

\emph{Image of a cylinder.}
Suppose that \(B\subset E_e\) is a cylinder defined at level \(N\).
For \(n\ge\max(2e,N+e)\), Theorem~\ref{thm:jet} gives
\(J_n(h)^{-1}(J_n(h)(\pi_n(B)))=\pi_n(B)\), since lifts agree through degree \(n-e\).
This can be tested after passing to a common extension of residue fields.
Surjectivity on arcs now gives
\[
 \begin{aligned} J_\infty(h)(B)&=\pi_n^{-1}(J_n(h)(\pi_n(B))),\\
 J_\infty(h)^{-1}(J_\infty(h)(B))&=B,\\
 c_X(J_\infty(h)(B))&=c_Y(B)+e .\end{aligned}
\]
Indeed the jet image is constructible and the piecewise affine fibers
have dimension \(e\). For \(B=E_e\), the same agreement as \(n\) tends
to infinity gives uniqueness of the lift over \(S_e\). For this, two
arcs over a common target point can be compared after embedding their
fields into a common extension of the residue field of that point.
For any cylinder, regardless of Jacobian order, its image is contained
in the cylinder of the closure of its jet image at a defining level.
Since \(\dim J_n(X)=\dim J_n(Y)\), images can never decrease codimension.
The same holds for arbitrary subsets by applying this bound to covers.

\emph{The best contact bound.}
We do the calculation for a nonzero proper coherent ideal
\(\mathfrak{a}\) on \(Y\) and then apply it to the Jacobian.
Suppose given a proper birational morphism \(g\colon W\to Y\)
from a smooth integral variety, an isomorphism off \(V(\mathfrak{a})\),
with
\[
 \mathfrak{a}\mathcal{O}_W=\mathcal{O}_W(-\textstyle\sum_i N_iD_i),
 \qquad K_{W/Y}=\sum_i(\nu_i-1)D_i .
\]
Here the \(D_i\) form a simple normal crossings divisor,
\(N_i>0\), and the second divisor is the divisor of
\(\operatorname{Jac}_g\). Set \(\beta=\min_i\nu_i/N_i\).
For \(v=\operatorname{ord}_t\mathfrak{a}\) and an index \(i\) attaining
the minimum we claim
\begin{equation}\label{eq:contactrays}
 \begin{aligned}
 c_Y(\{v\ge m\})&\ge \beta m &&(m\ge1),\\
 c_Y(\{v\ge qN_i\})&=c_Y(\{v=qN_i\})=q\nu_i &&(q\ge1).
 \end{aligned}
\end{equation}

Indeed, for prescribed finite orders \(b_j\ge0\) along all the
\(D_j\), the corresponding cylinder on \(W\), if nonempty, has
codimension \(\sum_j b_j\). A normal coordinate of order \(b_j>0\)
requires precisely \(b_j\) initial coefficients to vanish and
nonvanishing of the next is open. The Jacobian order on this cylinder is
\(\sum_j(\nu_j-1)b_j\). By the image calculation above for \(g\),
its image is a cylinder of codimension \(\sum_j\nu_j b_j\) and has
contact order \(\sum_jN_j b_j\) with \(\mathfrak{a}\). Arcs contained
in a \(D_j\) have infinite codimension by the same coordinate count,
and so do their images. Surjectivity on scheme points and the
countable union rule prove the lower bound. For equality, take
\(b_i=q\) and all other orders zero. This cylinder is nonempty
since \(D_i\) has a nonempty open disjoint from the other components.
Its image lies in both sets on the second line of
\eqref{eq:contactrays} and has codimension \(q\nu_i\).

For \(\mathfrak{a}=\operatorname{Jac}_h\) nonunit, the model just used
follows in characteristic zero from principalization
\cite[Theorem~1.0.1]{W}. In positive characteristic we use the
second hypothesis of this chapter \cite[Theorem~J(i)]{Res}. It follows that
\begin{equation}\label{eq:contactbound}
 c_Y(E_{\ge m})\ge\beta m,\qquad
 \beta=\min_{\substack{e>0\\ E_e\ne\varnothing}}c_Y(E_e)/e .
\end{equation}
For a unit ideal all positive orders are absent and we use any
\(\beta>0\) in the inequalities below. Section~\ref{sec:threshold}
identifies the minimum for a nonunit ideal with the log canonical
threshold and gives its interpretation by marked convergence.
The proof of \eqref{eq:contactrays} uses only the cylinder calculation
and the indicated model.

\begin{proposition}\label{prop:distortion}
On \(E_e\) of finite order, \(J_\infty(h)\) is a bijection onto \(S_e\)
with \(J_\infty(h)^{-1}(S_e)=E_e\). It sends cylinders in \(E_e\) to cylinders,
and for every subset \(B\subset E_e\),
\[
                 c_X(J_\infty(h)(B))=c_Y(B)+e .
\]
For arbitrary \(A\subset |J_\infty(X)|\) one has
\[
 c_Y(J_\infty(h)^{-1}(A))\ge\frac{\beta}{1+\beta}\,c_X(A).
\]
The constant is sharp for a nonunit Jacobian. Image and inverse image
are mutually inverse on measurable sets modulo negligible sets.
\end{proposition}
\begin{proof}
The assertions for cylinders and the bijection have been proved above.
For arbitrary \(B\subset E_e\), intersect covers of \(B\) with \(E_e\)
and take images. Conversely intersect covers of \(J_\infty(h)(B)\) with
\(S_e\) and take preimages. The cylinder formula gives both codimension
inequalities.

In particular
\[
 c_Y(J_\infty(h)^{-1}(A)\cap E_e)
      \ge \max\{c_X(A)-e,\beta e\}.
\]
The right hand side is at least \(\beta c_X(A)/(1+\beta)\).
Infinite order is negligible by \eqref{eq:contactbound}. Taking the
countable union proves the estimate. For an order attaining the minimum
in \eqref{eq:contactbound}, \(A=S_e\) gives equality.

The image of a cylinder is measurable by retaining the orders \(e<m\),
with error of codimension at least \(\beta m\). Preimages of cylinders
are cylinders. The estimates thus carry approximations in both directions.
The only remaining source arcs have infinite order, and their image
is negligible as well.
\end{proof}

\subsection{The trace on the completed diagram}

Precomposition by \(V\mapsto J_\infty(h)^{-1}(V)\) defines
\(h_\#\colon\mathcal{G}_Y\to\mathcal{G}_X\). If a diagram is defined off a closed
cylinder \(F\) of codimension at least \(p\), remove downstairs the
cylinder defined by \(\overline{J_n(h)(\pi_n(F))}\) at a defining level.
The preceding dimension estimate permits this removal. Common
restrictions identify the choices and make the construction functorial.

At level \(2r\), \(r\ge1\), apply this removal to \(E_{\ge r+1}\).
On the remaining open and all its open subcylinders the preimage lies
in \(U_r\). The bounded traces \eqref{eq:boundedtrace} therefore define
\[
           \Theta_h\colon h_\#\mathcal{A}_Y\longrightarrow\mathcal{A}_X
                         \quad\text{in }\mathcal{G}_X .
\]
Indeed the omitted codimension tends to infinity, and on intersections
the traces agree by open compatibility. For a composite \(hg\), also
remove a closed cylinder covering the image under \(h\) of the exceptional
set omitted for \(g\) at the chosen precision. Composition of supported
direct images gives
\(\Theta_{hg}\simeq\Theta_h\circ h_\#\Theta_g\) there and supplies
the coherences for longer strings.

Even this trace can fail to be an equivalence. For the blowup of the
plane, the arcs centered at the origin with nonzero first derivative
have codimension two. Every allowed open at precision three meets
this locus. Take a closed point of the intersection at a common defining
level and extend its jet to an arc over the resulting finite separable
field extension of \(k\). On that smooth parameter choose linear
coordinates with \(x_1\ne0\) and \(y_1=0\). On each sufficiently high jet stage the dual
numbers varying
\(y_0\) with \(x_0=0\) lie in the open. Every lift of the given
\(n\)-jet has center \([x_1:y_1]\) on the exceptional curve, hence lies
in the chart \(x=u,\ y=uv\). There \(u_0=0\) forces \(y_0=0\) even
over the dual numbers. Proposition~\ref{prop:dualtest} excludes the corresponding
structure sheaf from the trace image at every such stage. Hence the
trace cannot become an equivalence on any allowed open at this precision.

\section{Relative integration and change of variables}\label{sec:relative}

The plane blowup in Section~\ref{sec:measure} shows that the
ordinary trace can fail to be an equivalence even after completion.
This raises two questions. How should one identify the different source
jets with a given image? How should the resulting cochains be
attached when the order changes? We first construct a translation
action and a finite diagram of proper pullbacks. Together they give
a comparison at the original jet indices. The center construction
of Section~\ref{sec:descent} gives another model of the same
target tower. Keeping the lower jet in the present construction
exhibits the Jacobian action on the individual layers.

We then allow families
over jet schemes, construct relative integration, and recover the
classical formulas in Section~\ref{sec:scalarintegration}.

Throughout this section \(X_n=J_n(X)\), \(Y_n=J_n(Y)\),
\(D_X(n)=(n+1)\dim X\) for smooth pure-dimensional \(X\), and
\(h_n=J_n(h)\). In the birational statements \(h:Y\to X\) is
proper birational between smooth irreducible varieties of dimension
\(d\) over the perfect field \(k\). For diagrams of proper pullbacks
we use the compactly supported cochains of
Definition~\ref{def:probecochains},
\[
 \mathrm{EKGL}_{c,k}^{\mathrm{desc}}(W)
 =\underline{\operatorname{Hom}}\bigl(\Pi_k^{c,\mathrm{desc}}(W),
                                      \mathrm{EKGL}_k\bigr).
\]
For smooth \(W\) the identity is a terminal smooth probe, so these
cochains agree with \(\mathrm{EKGL}_{c,k}(W)\). We take reduced
fiber products of varieties in the geometric diagrams. When
evaluating complexes we specify the scheme fiber products separately.
We form each simplicial realization at a fixed jet level. This
avoids interchanging realization with the inverse limit of the tower.

\subsection{The categorical Jacobian on a fixed stratum}\label{sec:local}

Write \(E_e\) for the locus of arcs on \(Y\) on which the determinant
of \(dh\) has \(t\)-adic order \(e\). The order is the sum of the
Smith exponents of the matrix of \(dh\) on the arc. Fix \(a\ge1\) and \(N\ge 2a\). At level \(N\) choose a smooth irreducible affine
piece \(S\subset J_N(X)\) in Theorem~\ref{thm:jet}, refined so that the Smith
exponents of \(dh\) on lifts are fixed, say \(\lambda_1,\ldots,\lambda_d\),
with \(e=\sum_i\lambda_i\le a\). For \(n\ge N\) put
\[
 S_n=(\pi^X_{n,N})^{-1}S,\qquad
 V_n=(h_n^{-1}S_n)_{\mathrm{red}},\qquad f_n=h_n|_{V_n}.
\]
Both \(S_n\) and \(V_n\) are smooth affine, since at level \(N\)
we may take \(V_N\simeq S\times\mathbb{A}^e\), and truncation is smooth
affine. From now on \(m=n+a\).

On the universal source jet over \(V_N\), let \(H_b\) be the pullback
of \(dh:T_Y\to h^*T_X\) to the disk of length \(b\), viewed as a map of
vector bundles of rank \(bd\) over \(V_N\). We use \(b=a,2a\). Set
\[
 K_h=\ker H_a,\qquad D_h=\operatorname{coker}H_a.
\]
Constant rank on the reduced base makes these vector bundles of
rank \(e\), each with the operator \(t\). We also use \(K_h\) for
its additive group scheme. The length \(a\) and the piece are
understood in this notation.

\begin{lemma}[The velocity obstruction acts on lifts]\label{lem:ker}
There is a canonical \(k[t]\)-linear isomorphism \(K_h\simeq D_h\)
for the chosen disk parameter. At a geometric jet the common module is
isomorphic to \(\bigoplus_i k' [t]/(t^{\lambda_i})\), where \(k'\)
is its residue field. The group \(K_h\) acts on \(V_m\) over \(V_n\)
by adding \(t^{n+1}v\) to a prolongation, for \(v\in K_h\).
Truncation \(V_{m+1}\to V_m\) intertwines the actions by \(v\mapsto tv\).
\end{lemma}

\begin{proof}
For \(v\in\ker H_a\) lift \(v\) locally to \(\widetilde v\) on the
disk of length \(2a\). Then \(H_{2a}\widetilde v\) is divisible by
\(t^a\). Divide by \(t^a\) and reduce the resulting length-\(a\) vector
modulo the image of \(H_a\). Changing the lift changes that vector by
an element of the image. This construction is the connecting map of
the two rows given by reduction from length \(2a\) to length \(a\).
In Smith coordinates on an arc prolonging a geometric jet it sends
\(t^{a-\lambda_i}w\) to \(w\bmod t^{\lambda_i}\). Thus it is an
isomorphism on fibers and hence on the bundles.

The ideal \((t^{n+1})/(t^{m+1})\) in the disk algebra is square-zero and is identified
with the length-\(a\) disk module by multiplication by \(t^{n+1}\).
Extensions of the lower jet form a torsor under the corresponding
tangent bundle. The change of the target extension under translation
is \(t^{n+1}H_av\). At the next level a translation by \(t^{n+2}v\)
reduces to one by \(t^{n+1}(tv)\). This also proves the statement for
families, independently of coordinates.
\end{proof}

\begin{theorem}[Quotient and categorical Jacobian]\label{thm:local}
The geometric quotient \(V_m/K_h\) exists. Its map to \(V_n\)
is a torsor under a vector bundle of rank \(da-e\). There are canonical
isomorphisms over \(S_n\)
\begin{equation}\label{eq:jetquotient}
 V_m/K_h\ \simeq\
 P_{h;n,m}
 \ \simeq\ S_m .
\end{equation}
On the left the action uses the pullback of \(K_h\) to \(V_n\).
For \(m\ge N+a\) the quotient augmentation induces an equivalence
\begin{equation}\label{eq:bar}
 \left|[q]\longmapsto
 \mathrm{EKGL}_{c,k}\bigl(V_m\times_{V_N}K_h^{\,q}\bigr)\right|
       \xrightarrow{\ \simeq\ }\mathrm{EKGL}_{c,k}(S_m).
\end{equation}
Here the powers are taken over \(V_N\) and the zeroth power is
\(V_N\). With truncation on \(V_m\) and multiplication by \(t\)
on each group coordinate, these augmentations give an equivalence
of numbered towers.
\end{theorem}

\begin{proof}
Over \(V_n\) the map between prolongation torsors is affine linear
with linear part \(H_a\). Its image is a torsor under \(\operatorname{im}H_a\),
and its fibers are exactly the \(K_h\)-orbits, as can be checked after
local choices of origins. This realizes the quotient and gives its rank.
The affine image is exactly the incidence variety \(P_{h;n,m}\)
of Section~\ref{sec:jets}. Since \(a\ge\max_i\lambda_i\) and
\(a\le n+1\), Theorem~\ref{thm:delay} identifies its projection
to \(S_m\) with an isomorphism.

Consequently \(f_m\) is a vector bundle torsor over the affine \(S_m\),
under the pullback of \(K_h\) by the lower lift. It has a section.
The action groupoid is its \v{C}ech nerve, with terms
\(V_m^{\times_{S_m}(q+1)}\). Every term is smooth affine. All its
faces, degeneracies and insertions of a section are affine maps
between smooth varieties. By Lemma~\ref{lem:boundedpush} direct images exist even for
the diagonal degeneracies, which need not be smooth. After these
direct images the augmented simplicial object is split by inserting
the section as the first coordinate. Its realization thus maps
equivalently to \(\mathrm{EKGL}_{c,k}^{\mathrm{desc}}(S_m)\).

The augmentation is canonical. No section is used in its definition.
By Lemma~\ref{lem:ker} the transition in simplicial degree \(q\) is
direct image along truncation on \(V_m\) and multiplication by \(t\)
on each of the \(q\) group coordinates. These are affine maps between
smooth varieties. Composition of supported direct images makes the
augmentations maps of towers. They are equivalences level by level.
\end{proof}

\paragraph{Families and relative velocities.}

For a variety \(P\to V_N\), the lower lift supplied by
\eqref{eq:jetquotient} gives a map \(s_m:S_m\to V_N\) compatible with
truncation. The quotient with a geometric insertion has the form
\begin{equation}\label{eq:family}
 (P\times_{V_N}V_m)/K_h
            \simeq P\times_{V_N,s_m}S_m .
\end{equation}
Indeed \(f_m\) is a torsor and its map to \(V_N\) is constant on
the orbits. This description is preserved by base change. If
\(P=B\times_S V_N\), the answer is \(B\times_S S_m\).
The transition on the quotient is a smooth affine truncation even
when \(P\) is singular. Applying \(\mathrm{EKGL}_{c,k}^{\mathrm{desc}}\) to \eqref{eq:family} is therefore
already a comparison of numbered integrals with insertions.

For a singular parameter the degeneracies in the nerve need not
be smooth. The following relative form of the probe calculation
supplies their direct images.

\begin{lemma}[Direct images relative to a singular parameter]\label{lem:probe}
Assume the resolution input preserving the smooth locus in Chapter~\ref{part:fields}. For \(U\to B\) smooth, with \(B\) any variety,
\[
 \mathrm{EKGL}_{c,k}^{\mathrm{desc}}(U)\simeq\lim_{(L\to B)\in\operatorname{Probe}_k(B)^{\mathrm{op}}}
                       \mathrm{EKGL}_{c,k}^{\mathrm{desc}}(U\times_B L),
\]
where \(\operatorname{Probe}_k(B)\) is the category of smooth varieties proper
over \(B\). An affine \(B\)-map between two smooth \(B\)-varieties
induces a supported direct image by this formula.
\end{lemma}

\begin{proof}
The functor \(\operatorname{Probe}_k(B)\to\operatorname{Probe}_k(U)\) taking \(L\) to \(U_L\)
is final. To see this, fix a smooth probe \(W\to U\). A finite diagram
in the comma category under \(W\) gives maps \(W\to L_j\) over \(B\).
Take a proper compactification of \(W\to B\) and close their joint
graph in its product over \(B\) with the \(L_j\). The graph over
\(W\) is open in this closure and is smooth. Resolve the closure
preserving this open, component by component. The result \(L\)
maps to each \(L_j\), and the relations hold by density and
separatedness. The map \(W\to U_L\) is proper since \(W\to U\)
is proper and \(U_L\to U\) separated. This gives a cone, including
for the empty diagram. The comma category is cofiltered, proving
the formula upon passage to opposites.

For an affine map \(U\to U'\) over \(B\), apply supported direct
image on the smooth varieties over each \(L\). The change-of-probe
squares are derived Cartesian since both \(U_L\) and \(U'_L\) are
flat over \(L\). Derived base change for affine direct image gives
compatibility, including the composition maps. For smooth affine
maps the construction agrees with the operation in Lemma~\ref{lem:probeoperations}
by evaluating on the probes \(U'_L\).
\end{proof}

In \eqref{eq:family} all simplicial terms are smooth affine over the
fixed \(P\). For the quotient this follows because \(S_m\to V_n\)
is a vector bundle torsor and \(V_n\to V_N\) is smooth affine.
The section over \(S_m\) pulls back to a section after the insertion.
Lemma~\ref{lem:probe} constructs the entire split diagram, including its
extra degeneracies and truncation maps, over \(P\). Its realization
computes \(\mathrm{EKGL}_{c,k}^{\mathrm{desc}}(P\times_{V_N,s_m} S_m)\). The splitting holds before
realization, so no interchange with a probe limit is required.

To compare the quotient with the liftable velocities of Proposition~\ref{prop:velocities}, put
\(L_m=\operatorname{im}(d h_m)|_{V_m}\), a vector bundle over \(V_m\)
of rank \((m+1)d-e\). The composite \(L_m\to V_m\to S_m\)
is smooth affine and has a section by the zero velocity and a
section of \(f_m\). Its \v{C}ech realization with supported direct
images also computes \(\mathrm{EKGL}_{c,k}^{\mathrm{desc}}(S_m)\). Forgetting velocities induces a
map of the two nerves over \(S_m\). The map on realizations is an
equivalence because both augmentations are. Velocity truncation
preserves the images by differentiation of the truncation identity.
This comparison retains the map of vector bundles, as well as the
projection that removes the ambiguity of source lifts.

\subsection{Composition of the translation actions}\label{sec:composition}

Suppose \(Z\xrightarrow{g}Y\xrightarrow{h}X\) are two such maps.
Work on a common smooth affine piece at level \(N\) where the three
Smith types are fixed and \(e_g+e_h\le a\). Such a refinement is
available on the indicated bounded locus. The order for \(hg\) is
the sum. Lifts of the same target \(N\)-jet agree through order
\(N-e_g-e_h\ge a\), which determines the two types on this locus.
Refine the jet-lemma partitions for \(h\) and \(hg\) simultaneously.
Write \(V^Z_m,V^Y_m\) for the reduced inverse images of \(S_m\).

\begin{theorem}[Successive quotients]\label{thm:chain}
Write \(g_N=J_N(g)\) on the indicated pieces. On \(V^Z_N\) there is a canonical exact sequence of vector bundles
with \(t\)-action
\[
 0\longrightarrow K_g\longrightarrow K_{hg}
    \xrightarrow{\,dg\,}g_N^*K_h\longrightarrow0 .
\]
The two successive quotients \(V^Z_m\to V^Y_m\to S_m\) give the
same numbered categorical comparison as the single quotient for
\(hg\).
\end{theorem}

\begin{proof}
The chain rule gives the map and its kernel. Its rank is
\((e_g+e_h)-e_g=e_h\) on every fiber, so the last map is surjective.
Pull all three bundles to \(S_m\) by the unique lower lift for \(hg\).
Its intermediate image is the lower lift for \(h\).
The map \(V^Z_m\to V^Y_m\) is now an equivariant map of torsors over
\(S_m\) for the displayed surjection, by the square-zero calculation.
Locally choosing an origin in the first torsor identifies the second
with the quotient by \(K_g\). This identification is canonical,
so descends.

For the two successive realizations use the bisimplicial varieties
\[
 W_{p,q}=\left((V_m^Z)^{\times_{V_m^Y}(p+1)}
          \right)^{\times_{S_m}(q+1)} .
\]
At fixed \(q\) the product torsor has a section. Its split nerve gives
\[
 \left|[p]\longmapsto\mathrm{EKGL}_{c,k}^{\mathrm{desc}}(W_{p,q})\right|
 \xrightarrow{\ \simeq\ }
 \mathrm{EKGL}_{c,k}^{\mathrm{desc}}
       \bigl((V_m^Y)^{\times_{S_m}(q+1)}\bigr).
\]
Realization in \(q\) now gives \(\mathrm{EKGL}_{c,k}^{\mathrm{desc}}(S_m)\).
Selecting the diagonal entries in a square array defines a simplicial
map from the diagonal of \(W\) to the nerve of \(V_m^Z\to S_m\).
The realization of a bisimplicial object is the realization of its
diagonal. The map commutes with
the two augmentations, hence induces an equivalence. All maps
commute with truncation. For a longer string, selecting entries
with all indices equal is independent of the order of selection,
which gives the composition compatibilities.
\end{proof}

\begin{example}[A nonsplit extension of translation groups]
Blow up a point of a smooth surface and then the origin of the
first blowup chart. In suitable charts the two maps and their
composite are
\[
 (u,v)\longmapsto(u,uv)\longmapsto(u,u^2v).
\]
At \((u,v)=(t,0)\) take \(a=2\). On the second tangent coordinate
the derivatives are multiplication by \(t,t,t^2\), respectively.
With \(R=k[t]/(t^2)\), the kernel sequence is
\[
            0\longrightarrow tR\longrightarrow R
                 \xrightarrow{\ t\ }tR\longrightarrow0 .
\]
It is nonsplit as a sequence of \(k[t]\)-modules since \(t\) kills
both end terms and acts nontrivially on the middle term. The Jacobian orders add to \(2=1+1\). The operator on the group coordinates
in \eqref{eq:bar} distinguishes the middle module from the split one.
\end{example}

\subsection{Gluing the quotients by proper graph closures}\label{sec:global}

The quotient in \eqref{eq:jetquotient} uses a fixed Smith type.
As the order varies, the incidence image can fail to be locally
closed, as in the last example of Section~\ref{sec:jets}.
We close each quotient graph separately and intersect the resulting
models over the target. The following finite diagram keeps the
specializations between different strata.

\begin{lemma}[A closed filtration and proper models]\label{lem:cube}
Let \(F_0\supset F_1\supset\cdots\supset F_{s+1}=\varnothing\)
be a finite closed filtration. Suppose \(\Gamma_i\to F_i\) is proper
and an isomorphism over \(U_i=F_i\setminus F_{i+1}\).
For a nonempty subset \(I\subseteq\{0,\ldots,s\}\) let
\(\Gamma_I\) be the reduced fiber product of the \(\Gamma_i\) for
\(i\in I\) over \(F_0\). For every variety \(T\to F_0\) the proper pullbacks
give an equivalence
\begin{equation}\label{eq:cube}
 \mathrm{EKGL}_{c,k}^{\mathrm{desc}}(T)\ \xrightarrow{\ \simeq\ }\
 \lim_{\varnothing\ne I\subseteq\{0,\ldots,s\}}
                   \mathrm{EKGL}_{c,k}^{\mathrm{desc}}(T\times_{F_0}\Gamma_I).
\end{equation}
The poset is ordered by inclusion. The equivalence is natural in
proper pullbacks, smooth affine direct images and open extensions
over \(F_0\).
\end{lemma}

\begin{proof}
For a one-step filtration the model is an isomorphism.
Otherwise the first proper model \(\Gamma_0\to F_0\) is an
isomorphism away from \(F_1\). After pullback to \(T\),
Proposition~\ref{prop:abstract} gives the pullback square
\[
 \begin{array}{ccc}
 \mathrm{EKGL}_{c,k}^{\mathrm{desc}}(T)
      &\longrightarrow&\mathrm{EKGL}_{c,k}^{\mathrm{desc}}(T\times_{F_0}\Gamma_0)\\[3pt]
 \big\downarrow&&\big\downarrow\\[3pt]
 \mathrm{EKGL}_{c,k}^{\mathrm{desc}}(T\times_{F_0}F_1)
      &\longrightarrow&
 \mathrm{EKGL}_{c,k}^{\mathrm{desc}}(T\times_{F_0}\Gamma_0\times_{F_0}F_1).
 \end{array}
\]
Apply induction over \(F_1\) to each test in the bottom row. On the
left the resulting limit runs over nonempty index sets that omit
\(0\). On the right it runs over those same sets with \(0\) adjoined.
The upper right vertex has index \(\{0\}\). A cone over the punctured
cube is precisely a cone over the first diagram and a map to that
single vertex, together with their compatibility over the second
diagram. The square therefore computes the required limit. All its
arrows are the canonical proper pullbacks.
Naturality follows by composition and Lemma~\ref{lem:probeoperations}
applied to these projections.
\end{proof}

\paragraph{The models from source jets.}

Fix \(a\ge1\) and \(N\ge2a\) as above. Choose an open \(O_N\subseteq J_N(X)\) all of whose
lifts have order at most \(a\). For example remove the closure of
the image of the order \(>a\) locus at level \(N\).
Set \(O_m=(\pi^X_{m,N})^{-1}O_N\) for \(m\ge N\), and put
\(A_m=h_m^{-1}(O_m)\). There is a description of the lift relation
on this entire open, even when the order jumps.

\begin{proposition}[The relation before stratification]\label{prop:relation}
Over \(A_N\), let \(K\) be the zero locus of \(H_a(v)\) in the
source vector bundle of \(H_a\), with reduction. For \(m=n+a\),
\(n\ge N\), there is an isomorphism of reduced varieties
\[
 A_m\times_{A_N} K \ \xrightarrow{\ \simeq\ }\
 A_m\times_{O_m} A_m,\qquad
 (y,v)\longmapsto (y,y+t^{n+1}v).
\]
The addition here is the torsor action on extensions.
\end{proposition}

\begin{proof}
The two lifts on the right agree through degree \(m-e\ge n\)
at every geometric point by the jet lemma. Their truncations to
degree \(n\) therefore agree as morphisms on the reduced product.
Taking their difference in the extension torsor is a regular map
to the tangent bundle on the length-\(a\) disk. Its image lies in
\(K\) because the difference of the target extensions is zero.
This map together with the first projection is the inverse.
\end{proof}

The rank can jump in this relation. The assertion gives no direct
images on all the simplicial terms across jumps. Even a regular
map constant on the lift relation can fail to descend to a regular
map on the target, as the center map in Section~\ref{sec:plane}
will show. This is the role of the proper models.

Choose a closed filtration of \(O_N\) with smooth affine strata
\(U_i\) subordinate to the pieces of Section~\ref{sec:local}. Such
a filtration is obtained by removing at each step a dense smooth
affine open of a component away from the other components and
inside one piece, and continuing on the closed remainder. Use
\(F_{i,m},U_{i,m}\) for the inverse images of the closed sets and
strata in \(O_m\), and \(V_{i,m}\) for the source over \(U_{i,m}\).

Put \(M=N+a\). By \cite[Tag 0F41]{St} choose a relative compactification
\(J_N(Y)\hookrightarrow \overline{J_N(Y)}\to J_N(X)\) of \(h_N\).
For each \(i\) form the reduced closure
\begin{equation}\label{eq:gamma}
 \Gamma_i=
 \overline{\operatorname{im}\bigl(
 V_{i,M}\xrightarrow{\,(\pi^Y_{M,N},h_M)\,}
 \overline{J_N(Y)}\times_{J_N(X)} F_{i,M}\bigr)}_{\mathrm{red}} .
\end{equation}
The image before closure is the quotient \(V_{i,M}/K_{h,i}\) of
Theorem~\ref{thm:local}, embedded as the graph of the lower lift on
\(U_{i,M}\). The graph is closed over that open by separatedness.
Hence \(\Gamma_i\to F_{i,M}\) is proper and an isomorphism there.
At every \(m\ge M\) use the pullback of this \emph{same} model.
Smooth truncation commutes with reduced closure here, since it is
open and the inverse image of a reduced variety is reduced.
On the open stratum the resulting graph is still the quotient of
\(V_{i,m}\), with its lower lift now recorded only through level \(N\).

\begin{theorem}[Categorical change of variables with gluing]\label{thm:global}
Let \(B\to O_M\) be any variety and \(B_m=B\times_{O_M}O_m\).
Form the intersections \(\Gamma_I\) over \(O_M\) from
\eqref{eq:gamma}. For each \(m\ge M\) the proper pullbacks give
\begin{equation}\label{eq:global}
 \mathrm{EKGL}_{c,k}^{\mathrm{desc}}(B_m)
  \xrightarrow{\ \simeq\ }
  \lim_{\varnothing\ne I\subseteq\{0,\ldots,s\}}
   \mathrm{EKGL}_{c,k}^{\mathrm{desc}}\bigl(B_m\times_{O_M}\Gamma_I\bigr).
\end{equation}
The limit on the right is the corrected integral of the marked
source data at level \(m\). As \(m\) varies, these maps give a
canonical equivalence of numbered towers compatible with proper
restrictions and extension by zero.
Its layer on \(U_{i,m}\) is the quotient of Theorem~\ref{thm:local}
with the indicated base change. For \(B\) a locally closed jet
condition, the left side is the categorical motivic integral of
the resulting cylinder.
\end{theorem}

\begin{proof}
Apply Lemma~\ref{lem:cube} to \(T=B_m\). Since each vertex at
level \(m+1\) is obtained by smooth affine base change along
\(B_{m+1}\to B_m\), the augmentation commutes with transitions
by proper base change. Applied to any inclusion of consecutive
closed sets in the filtration, localization computes the layer
as the fiber of the restriction between their two diagrams.
Limits preserve fibers. On \(U_{i,m}\) the \(i\)-th model is
the graph of the lower lift and later models are empty.
Adjoining index \(i\) to any earlier nonempty subset gives an
isomorphism on that restriction. Thus projection of the limit
to the \(i\)-th singleton is an equivalence there, identifying the
layer with the cochains of the actual quotient. The torsor and
its section pull back to the test. For the realization description
with singular parameters one can apply Lemma~\ref{lem:probe} over
\(B\times_{O_M} U_{i,M}\).
\end{proof}

\paragraph{Choices, markings and the omitted locus.}

The comparison is independent of compactifications and filtrations as
an augmented diagram of integrals. Indeed \eqref{eq:global} identifies
each output with the same tower by a natural equivalence. For any
finite collection of choices this gives a common cone of equivalences.
Inverses to equivalences with their inverse data have contractible
choice, so the comparisons are coherent. This assertion concerns the
limits. Individual boundary varieties can change. For fixed strata
one can compare two closures geometrically by closing the paired
graphs in the product of the two compactifications. The proper
projections induce the same comparison of limits by naturality.
For a composite map one can close the graphs with all intermediate
lower jets recorded. Forgetting intermediate coordinates is proper
and respects the augmentations. On the open strata it is the successive
quotient of Theorem~\ref{thm:chain}. This gives compatibility after
common refinement of bounded pieces.

For the integral of a cylinder the target geometry in this construction
can be recovered from the markings of Proposition~\ref{prop:marked}. For instance
when \(X\) is affine,
\[
        J_m(X)=\operatorname{Spec}\Gamma(J_m(Y),\mathcal{O}).
\]
For a saturated reduced closed source condition lying over a closed
target condition, the ideal downstairs is the kernel of restriction
of this ambient algebra to the source condition. This follows from
field-valued surjectivity and reducedness. One uses two closed conditions
for a locally closed set, and the marked affine charts with their
incidences in the nonaffine case. Consequently \eqref{eq:gamma} and
its fiber products can be built from the marked source. The right
hand side of \eqref{eq:global} does not require the unknown object
\(\mathrm{EKGL}_{c,k}^{\mathrm{desc}}(B_m)\) as an input. A general family over the target is supplied
with its structure map.

There are two ways to deal with high order.
\begin{enumerate}
\item For an exact diagram over \emph{all} target jets at a fixed
cutoff, take a closed filtration of \(J_N(X)\) adapted both to
\(O_N\) and to its complement. On the strata in the complement
choose sections of \(h_N\) after refinement. Such sections exist
by lifting each generic point over its own field, spreading out and
using Noetherian induction. Pull the sections to level \(M\) and
take their graph closures in the same compactification. Use
\eqref{eq:gamma} on the other strata, taking closures in the
corresponding closed sets of the full filtration.
Lemma~\ref{lem:cube} applies on the full space. On the extra strata
the description is proper descent only. No claim about a fixed finite
rank of the translation group is needed.
\item For a formula using only finite-order quotients at every
precision, take \(O_N\) to be the complement of the closure of the
image of the order \(>a\) locus. By
\eqref{eq:contactbound}, \(c_Y(E_{\ge b})\ge\beta b\) for some
\(\beta>0\). The complement
has codimension at least \(\beta(a+1)\). Indeed the defining jet
spaces have equal dimension and taking the closure of a constructible
image cannot increase its dimension beyond the source dimension.
Given precision \(p\), choose \(\beta(a+1)\ge p\). Then
\eqref{eq:global} holds on an allowed open and on every open
subcylinder. For a subcylinder defined at a later level use its
truncation pullbacks and restrict the numbered tower to that tail.
\end{enumerate}

In the second construction, intersecting allowed opens gives the
comparisons as \(p\) changes. In the notation of Section~\ref{sec:measure} this
is an equivalence in \(\mathcal{G}_X\), with the same assertion for
marked chains. More explicitly, take a cylinder approximation at each
precision and its alternating chain of closures. Apply the same cube
to the ambient term and every closed term. The naturality in
Theorem~\ref{thm:global} identifies the arrows as well as the objects.
On removing the closure of a symmetric difference of codimension
at least \(p\), two such approximations agree and their chains agree
on the remaining open. This proves the assertion for measurable sets
in the sense of that completion. It gives no preferred single tower
for an arbitrary measurable set before completion.

\subsection{The attaching map for the plane blowup}\label{sec:plane}

Let \(h:\operatorname{Bl}_0\mathbb{A}^2\to\mathbb{A}^2\) and take
the open \(W\subset J_m(\mathbb{A}^2)\) given by \(x_1\ne0\), with \(m\ge 3\).
Write \(F=\{x_0=y_0=0\}\cap W\). On \(W\setminus F\) the lift
is unique. On \(F\) it lies in the chart \(x=u,\ y=uv\).
Writing \(u=t u'\) with \(u'\) a unit determines \(v\bmod t^m\)
and leaves \(v_m\) free. Thus the action is
\[
        v(t)\longmapsto v(t)+c t^m,\qquad c\in\mathbb{G}_a.
\]
Truncation to level \(m-1\) kills this group coordinate.
Writing \(V=(h_m^{-1}F)_{\mathrm{red}}\) gives
\[
     \left|[q]\longmapsto \mathrm{EKGL}_{c,k}^{\mathrm{desc}}(V\times\mathbb{A}^q)\right|\simeq \mathrm{EKGL}_{c,k}^{\mathrm{desc}}(F).
\]

For the gluing one can retain only centers in the graph construction.
Indeed the center graph on each stratum still maps isomorphically
to it, and \(Y\to X\) is proper. The closure of the graph of
\([x_0:y_0]\) from \(W\setminus F\) is
\(\Gamma_0=\operatorname{Bl}_F W\). Over \(F\) the graph of
\([x_1:y_1]\) gives \(\Gamma_1\simeq F\). Their fiber product
\emph{over \(W\)} is \(F\times\mathbb{P}^1\). Lemma~\ref{lem:cube}
gives the pullback square
\begin{equation}\label{eq:plane}
 \begin{array}{ccc}
 \mathrm{EKGL}_{c,k}^{\mathrm{desc}}(W)&\longrightarrow&
 \mathrm{EKGL}_{c,k}^{\mathrm{desc}}(\operatorname{Bl}_F W)\\[3pt]
 \big\downarrow&&\big\downarrow\\[3pt]
 \displaystyle
 \left|[q]\longmapsto \mathrm{EKGL}_{c,k}^{\mathrm{desc}}
                  (V\times\mathbb{A}^q)\right|
 &\longrightarrow& \mathrm{EKGL}_{c,k}^{\mathrm{desc}}(F\times\mathbb{P}^1).
 \end{array}
\end{equation}
The lower horizontal map is the quotient augmentation followed by
proper pullback along \(F\times\mathbb{P}^1\to F\). All directions in
\(\mathbb{P}^1\) occur even though a jet in \(F\) has one liftable
center. In the family \(x=t,\ y=s\) the centers for \(s\ne0\)
specialize to \([0:1]\), whereas the lift of the special jet has
center \([1:0]\). This is why the lower right vertex of \eqref{eq:plane}
must retain the full exceptional divisor. In particular the center map, though
constant on the reduced lift relation over \(W\), cannot descend
to a morphism \(W\to Y\). The dual-number jet
\(x=t,\ y=\varepsilon\) has no lift in the required chart because
the constant coefficient of \(uv\) vanishes. Thus \eqref{eq:plane} recovers the missing boundary data
while the obstruction to the trace in Section~\ref{sec:measure}
persists.

\subsection{Birational pullback on stratified coefficient systems}\label{sec:inverse}

The preceding construction retains the attachment maps for a
target family and its pullback. For arbitrary source labels we can
invert pullback on strata. We describe exactly what is retained. Let \(\mathcal{D}\) be
a contravariant system of categories on varieties with coherent
pullbacks. Examples include geometric families \(P\to T\) under
reduced base change, and a fixed category of coefficients such as
\(\operatorname{CatSH}(k)\) with constant pullbacks. The argument also
applies to a system \(T\mapsto\operatorname{CatSH}(T)\) equipped
with its base-change functors.

Write \(c_X(A)\) for the codimension of the jet condition of a
cylinder \(A\) in its ambient jet space. This is independent of
the defining level by smooth truncation. For such a cylinder and fixed \(\mathcal{D}\) define
\[
 \operatorname{Strat}_{X,p}(A)=
 \operatorname*{colim}_{(n,U,\mathcal{P})}
          \prod_{S\in\mathcal{P}}\mathcal{D}(S),\qquad
 \operatorname{Strat}_X(A)=\lim_{p\ge1}\operatorname{Strat}_{X,p}(A).
\]
Here \(U\subset A\) is a subcylinder with \(c_X(A\setminus U)\ge p\),
\(n\) is a defining level of both cylinders, and \(\mathcal{P}\) is a
finite partition of \(\pi_n U\) by locally closed subvarieties.
The transition functors are pullback to higher levels, shrinking
\(U\) and refining the partition. These choices form a filtered
system since finite intersections and common refinements suffice.
All codimensions are in the ambient arc space. Write
\(\operatorname{Strat}_X\) for the full arc space. This is a completion by
codimension of the support. It is distinct from the filtration by
virtual dimension of families introduced in Section~\ref{sec:families}.

\begin{theorem}[Stratified coefficients]\label{thm:labels}
With the contact estimate above, pullback is an equivalence
\(h^*:\operatorname{Strat}_X\simeq\operatorname{Strat}_Y\). Its inverse on a piece is
pullback by the lower lift of \eqref{eq:jetquotient}. It is symmetric monoidal
if the coefficient system and its pullbacks are. The equivalences
respect composition.
\end{theorem}

\begin{proof}
Let \(E_e\) be the exact order \(e\) cylinder and \(S_e\) its arc
image. By Proposition~\ref{prop:distortion}, \(S_e\) is a cylinder, the map on this
locus is bijective on scheme points, and for every subcylinder
\(B\subset E_e\)
\[
                  c_X(J_\infty(h)(B))=c_Y(B)+e .
\]
Both images and preimages of subcylinders are subcylinders here.
At each precision all but finitely many exact orders can be dropped
simultaneously on both sides, since \(E_{\ge b}\) and its image
have codimension at least \(\beta b\). The complement downstairs
of the orders \(e<b\) is a cylinder by the finite-order assertion
and is contained in that image by surjectivity. A finite partition
of a cylinder gives a product of the categories at fixed precision,
by refining into the partition and taking the union of finitely
many exceptional sets. Passing to the limit therefore gives
\[
 \operatorname{Strat}_X\simeq\prod_{e\ge0}\operatorname{Strat}_X(S_e),\qquad
 \operatorname{Strat}_Y\simeq\prod_{e\ge0}\operatorname{Strat}_Y(E_e).
\]

Fix \(e\) and put \(a=\max(1,e)\). For a label on \(V_n\) use
the lower lift \(s_{m,n}:S_m\to V_n\) with \(m=n+a\), refining
pieces by preimages of the label partition. The geometric identities
\[
 s_{m,n} f_m=\pi^Y_{m,n}|_{V_m},\qquad
 f_n s_{m,n}=\pi^X_{m,n}|_{S_m}
\]
give the two inverse identities after passage to the colimit over
levels. Uniqueness of the lower lift makes them compatible with
further truncation and refinement. The codimension formula matches
precision \(p\) upstairs to precision \(p+e\) downstairs on this
order. These indices are cofinal. This proves the equivalence on
each factor, including on morphisms and higher coherences by
functoriality of pullback. Products give the result. The monoidal
assertion follows termwise, and composition follows by inverting
the functorial pullbacks.
\end{proof}

For a geometric label the inverse just obtained is precisely
\eqref{eq:family}. Its pieces do not in general carry an identification
on the intersections of the different graph closures. The two lower
source jets there can be different. In contrast, a family supplied on
the target pulls back to every such intersection with all compatibilities.
This is the distinction between Theorems~\ref{thm:global}
and~\ref{thm:labels}. In particular no integral on arbitrary abstract
coefficient labels is assumed.

\subsection{Bounded geometric families and virtual dimension}\label{sec:families}

The support filtration alone is insufficient for integration along a
smooth map. The constant-term condition \(x_0=0\) on the arcs of
\(\mathbb{A}^1\) has codimension one. Its projection to a point has
full support, but its normalized volume still has filtration one.
To keep this bound under projection we retain a family and an integer.

The structure map of a family matters as well. For \(m>1\)
invertible in \(k\), the map \(z\mapsto z^m\) on \(\mathbb{G}_m\)
and the disjoint union of \(m\) copies of the identity have the same
class on every geometric fiber. The classes of their total spaces
differ by \((m-1)[\mathbb{G}_m]\), which is nonzero by
Lemma~\ref{lem:topdim} applied to a disjoint union.

Let \(X\) be smooth of pure dimension \(d\).
At level \(n\) use finite disjoint unions of
families \(P\to X_n\), each with an integer \(j\). Finite constructible
partitions are allowed. The integer \(j\) can vary between the parts.
For each part require
\[
 \dim P_x\le j\quad\text{at every geometric point},\qquad
 \delta_X(P,j)=\dim P-j-D_X(n).
\]
The first inequality bounds the fibers. The number \(\delta_X(P,j)\)
measures the virtual dimension of the total family after normalization.
The dimension bound on a union is the maximum of the bounds on its
parts. The empty variety has bound \(-\infty\). Write
\(\langle P,j\rangle\) for such a presentation. Its scalar value is
\([P\to X_n]\mathbb{L}^{-j}\), with \(\mathbb{L}=[\mathbb{A}^1]\).

\begin{definition}[Normalized geometric families]\label{def:normalized}
For \(p\ge1\) take the category of these presentations with arrows
generated by the following actual piecewise maps over \(X_n\),
also allowing disjoint unions of arrows.
\begin{enumerate}
\item Piecewise isomorphisms preserving the integer.
\item Projections of vector bundle torsors of rank \(r\), with
integer \(j+r\) on the source and \(j\) on the target. Such projections
may be made on a finite partition of the target.
\item Inclusions adjoining a disjoint summand of bound at most \(-p\).
\end{enumerate}
A piecewise map is specified by regular maps on a finite locally
closed partition, with agreement on common refinements. Equal
composite maps are the same arrow. Invert these arrows in the sense
of infinity categories. Equivalently take the classifying space of
this category, regarded as an infinity groupoid. Denote the result
by \(\operatorname{Dens}^{\mathrm{geom}}_{n,p}(X)\). The index
\(n\) specifies the jet level and \(p\) the precision. First allow
the jet level to vary, then complete in the precision,
\[
 \begin{aligned}
  \operatorname{Dens}^{\mathrm{geom}}_p(X)
    &=\operatorname*{colim}_n\operatorname{Dens}^{\mathrm{geom}}_{n,p}(X),\\
  \operatorname{Dens}^{\mathrm{geom}}(X)
    &=\lim_{p\ge1}\operatorname{Dens}^{\mathrm{geom}}_p(X),
 \end{aligned}
\]
where the first maps are truncation pullbacks and the second allow
more summands to be discarded. A restriction to a cylinder uses
families over its defining sets, with dimensions still taken in
the ambient space.
\end{definition}

This definition keeps comparison paths and their higher relations.
Only specified geometric maps are inverted. For example, the
unordered set of generic components of bound zero defines a functor
to the groupoid of finite sets and bijections. Count the irreducible
components of dimension \(j+D_X(n)\) on each part of weight \(j\).
Subdivision preserves their generic points, affine bundles induce a
bijection on them, and small pieces contribute none. The functor is
compatible with passage to higher jets. On the union of two copies of
the unit over an irreducible \(X\) it detects their transposition.
Thus the underlying spaces need not be discrete.

One can retain noninvertible coefficient maps as well. On \(P\) use a
label in the category
\[
 \operatorname*{colim}_{\mathcal{P}}
       \prod_{U\in\mathcal{P}}\operatorname{CatSH}(k),
\]
over finite locally closed partitions. Over a geometric arrow \(u\)
allow a map from the source label to the pullback of the target
label. In the resulting category of pairs invert only arrows with
invertible label comparison. Restrictions of labels are defined by
preimages of partitions. The comparisons below use pulled-back
labels and apply to this version as well. On the unlabelled version
we give the full argument, without requiring auxiliary coefficients.

For a smooth map \(f:X\to S\) of pure relative dimension \(r\)
between smooth pure-dimensional varieties, use \(S_n=J_n(S)\)
and \(f_n=J_n(f)\) in the relative formulas.

\begin{proposition}[Smooth integration of geometric families]\label{prop:operations}
Disjoint union and fiber product, with addition of the two integers
in the product, make \(\operatorname{Dens}^{\mathrm{geom}}(X)\) a commutative semiring in
spaces. For \(f\) as above there
are pullback and integration functors. The latter is additive and is
given at level \(n\) by
\begin{equation}\label{eq:smooth}
        f_!\langle P\to X_n,j\rangle
       =\langle P\to S_n,j+(n+1)r\rangle .
\end{equation}
They satisfy composition, the projection formula and smooth base
change by natural equivalences. In particular iterated smooth
integration agrees with integration along the composite.
\end{proposition}

\begin{proof}
Tensoring a family of bound \(\delta\) with a bounded family of
integer \(l\) increases its dimension by at most \(l\), and its
integer by \(l\). This preserves the ideal of small summands.
Products preserve torsor projections by base change. Truncation
pullback increases dimension by exactly the increase of \(D_X\)
on a nonempty part. The semiring identities are the usual canonical
isomorphisms of families and respect all arrows.

Smooth pullback preserves both bounds, using the relative dimension
of \(f_n\). The fibers of the family in \eqref{eq:smooth} have
dimension at most \(j+(n+1)r\), and its bound is exactly the
original one. Composition of structure maps preserves all three
types of arrows. For adjacent indices the comparison
\[
 (f_{n+1})_!\,(\pi^X_{n+1,n})^*P
       \longrightarrow(\pi^S_{n+1,n})^*(f_n)_!P
\]
with the indicated normalizations is a rank-\(r\) torsor projection.
Indeed the extension of one jet coefficient with its image fixed
is a torsor under the relative tangent bundle. The two integers
differ by \(r\). These arrows become natural equivalences. For
successive indices the comparisons are the same forgetful maps
by composition. This gives the functor on the colimit.

At a common index the two sides of projection formula are the same
family \(P\times_{S_n}Q\) with the same integer. In a smooth
Cartesian square the base change comparison is the canonical
isomorphism of fiber products since jets preserve these products.
Relative dimensions add in a composite. Compatibility with changing
indices follows from the same projections. This proves the assertions
at every precision and hence on the limit.
\end{proof}

\paragraph{Realization by geometric classes.}
Recall that \(\mathcal{M}_S=K_0(\operatorname{Var}/S)[\mathbb{L}^{-1}]\).
For a map \(u\) of varieties, \(u_!\) on these groups means
composition of structure maps. In
\(\operatorname*{colim}_n\mathcal{M}_{X_n}\) under truncation pullbacks,
let \(\operatorname{Dens}^{\mathrm{scalar}}_{\mathrm{fin}}(X)\) be the subgroup spanned by the classes
\(a=[P\to X_n]\mathbb{L}^{-j}\) of the bounded presentations
above. We use \(\delta_X(a)\) for the dimension bound of the
displayed presentation. Write \(F^p\operatorname{Dens}^{\mathrm{scalar}}_{\mathrm{fin}}(X)\) for the subgroup
spanned by those with \(\delta_X(a)\le-p\), and set
\[
                       \operatorname{Dens}^{\mathrm{scalar}}(X)=\lim_{p\ge1}\operatorname{Dens}^{\mathrm{scalar}}_{\mathrm{fin}}(X)/F^p\operatorname{Dens}^{\mathrm{scalar}}_{\mathrm{fin}}(X).
\]
The product bound in Proposition~\ref{prop:operations} makes
\(\operatorname{Dens}^{\mathrm{scalar}}_{\mathrm{fin}}(X)\) a ring and these subgroups ideals. Each arrow of
Definition~\ref{def:normalized} preserves the class in the
corresponding quotient. For torsors this follows from Zariski
local triviality and scissors. Thus taking the class of a family gives a map of semirings in
spaces with discrete target,
\[
 \begin{aligned}
 \operatorname{Dens}^{\mathrm{geom}}(X)
   &\longrightarrow \operatorname{Dens}^{\mathrm{scalar}}(X),\\
 \langle P\to X_n,j\rangle
   &\longmapsto [P\to X_n]\mathbb{L}^{-j}.
 \end{aligned}
\]
The group \(\operatorname{Dens}^{\mathrm{scalar}}_{\mathrm{fin}}(X)\)
uses finite sums of classes represented at a common jet level.
Completion allows compatible classes at all precisions.
We write \(F^p\operatorname{Dens}^{\mathrm{scalar}}(X)\) for the kernel of the projection at precision
\(p\), and \(\int_X\) for integration to the point.

A measurable set \(A\) gives an indicator in \(\operatorname{Dens}^{\mathrm{geom}}(X)\).
Choose a cylinder at precision \(p\) and use integer zero. For any
finite set of such choices their intersection maps to each by
adjoining small pieces, since their differences have codimension at
least \(p\). Intersections indexed by finite subsets give the
comparison paths and all their coherences, also when precision is
lowered. The same argument proves that indicator products correspond
to intersections. For disjoint measurable pieces with measurable
union, the compactness argument in Theorem~\ref{thm:measure} leaves
only finitely many contributing pieces at each precision. Partition
their approximants after removing their small overlaps. This gives
the corresponding disjoint union comparison in \(\operatorname{Dens}^{\mathrm{geom}}(X)\).
Its scalar version takes a cylinder \(A\) to
\(1_A=[\pi_n(A)\to X_n]\) with bound \(-c_X(A)\), and extends
by the same approximations to measurable sets.

\subsection{Fubini for compactly supported cochains}\label{sec:support}

The normalization in \eqref{eq:smooth} keeps track of the relative
dimension. For the cochains themselves we impose
proper support over successive parameters. We first work with the
pair cochains \(\mathrm{EKGL}_{c,B}^{\mathrm{pair}}(W)\) of a
separated finite type scheme \(W\to B\).
On every smooth \(Q/B\) and at every Tate index their sections form
the core of the category of connective perfect complexes on
\(W\times_B Q\) with support proper over \(Q\), by
Theorem~\ref{thm:represent}. Here use the actual scheme fiber products
for complexes. For \(B\) of finite type over \(k\) put
\begin{equation}\label{eq:relative}
 \mathrm{EKGL}_{c,B}^{\mathrm{desc}/k}(W)=
 \lim_{(P\to W)\in\operatorname{Probe}_k(W)^{\mathrm{op}}}
                  \mathrm{EKGL}_{c,B}^{\mathrm{pair}}(P)
        \quad\text{in }\operatorname{CatSH}(B).
\end{equation}
Here \(\operatorname{Probe}_k(W)\) is the probe category of
Section~\ref{sec:probes}. Its maps \(P\to W\) are proper with
\(P\) smooth over \(k\).
The superscript \(\mathrm{desc}/k\) records that smoothness of
the probes is tested over \(k\), even when the coefficient is taken
over \(B\). The indexing category is unchanged when we vary the
intermediate base through which \(W\) maps.
At \(B=\operatorname{Spec}k\) this is exactly
\(\mathrm{EKGL}_{c,k}^{\mathrm{desc}}(W)\), by the smooth comparison.
There is no assumption of stability of \(\mathrm{EKGL}\) under a
singular change of base.

\begin{theorem}[Transitivity of compact support]\label{thm:proper}
Let \(W\to B\xrightarrow{u}T\) be separated maps of finite type over
\(k\). For each of the two theories just defined there is an operation
\(u_c\) on the full subcategory of \(\operatorname{CatSH}(B)\)
spanned by its cochain objects, characterized by
\[
 \begin{aligned}
 u_c\,\mathrm{EKGL}_{c,B}^{\mathrm{pair}}(W)
       &\simeq \mathrm{EKGL}_{c,T}^{\mathrm{pair}}(W),\\
 u_c\,\mathrm{EKGL}_{c,B}^{\mathrm{desc}/k}(W)
       &\simeq \mathrm{EKGL}_{c,T}^{\mathrm{desc}/k}(W).
 \end{aligned}
\]
For every further separated map \(v:T\to T'\) of finite type,
\((vu)_c\simeq v_c u_c\) on these objects. The assertion for descent
cochains uses proper surjections from smooth varieties.
\end{theorem}

\begin{proof}
For a smooth test \(Q/T\) start with a section of \(u_*H\), hence of
\(H\) on \(B_Q=B\times_T Q\). Select the union of components that
vanish on the complement of some closed subset \(Z\subset B_Q\)
proper over \(Q\). This is an intrinsic condition on the section,
formulated by restrictions to opens.

A section of \(\mathrm{EKGL}_{c,B}^{\mathrm{pair}}(W)\) on \(B_Q\)
has closed support \(D\) proper over \(B_Q\). If \(D\) is proper over \(Q\), it is proper over
\(B_Q\) by separatedness and its closed image there is proper over
\(Q\). Conversely, if the image is contained in such a \(Z\),
properness over \(Q\) follows by composition. Thus the selected
subobject is represented by \(\mathrm{EKGL}_{c,T}^{\mathrm{pair}}(W)\). More precisely
both objects are subobjects of the ordinary cochains obtained by
pushing \(\mathrm{EKGL}_W\) to \(T\), and the support implication
gives a canonical inclusion between them by the test criterion of
Lemma~\ref{lem:catcoeff}.

Taking the limit of these inclusions yields a monomorphism
\[
 \mathrm{EKGL}_{c,T}^{\mathrm{desc}/k}(W)
    \longrightarrow u_*\mathrm{EKGL}_{c,B}^{\mathrm{desc}/k}(W).
\]
To identify its image, a single \(Z\)
must work for all probes. Choose a proper surjection \(P_0\to W\)
with smooth source by resolving the components. For a section of
\(\mathrm{EKGL}_{c,T}^{\mathrm{desc}/k}(W)\), take the image in \(B_Q\) of its support on
\(P_0\times_T Q\). For any other probe \(P\), choose a proper
surjection with smooth source onto \((P\times_W P_0)_{\mathrm{red}}\).
Its composite to \(P\) is surjective, also after product with \(Q\)
over \(T\). Compatibility on this common probe and detection of
support by derived residue fibers put the support on \(P\) above
the same \(Z\). Conversely a common \(Z\) gives proper support over
\(Q\) on every probe by the first argument. Since the inclusions
are monomorphisms, a compatible family in their images lifts
coherently with contractible choice.

Any morphism of the geometric cochain objects preserves vanishing
on opens and thus the condition. Factoring through these subobjects
defines \(u_c\) on morphisms and higher maps, by testing the
pullback of the monomorphism on all smooth tests and Tate levels
as in Lemma~\ref{lem:catcoeff}. For a longer chain the two constructions
select the same subobject inside the total direct image. This proves
transitivity with its coherences.
\end{proof}

\paragraph{Numbered relative integrals.}
Let \(f:X\to S\) be as in Proposition~\ref{prop:operations}.
Given \(P_N\to X_N\), set \(P_n=P_N\times_{X_N}X_n\) for \(n\ge N\).
The term of the relative integral at level \(n\) is
\(\mathrm{EKGL}_{c,S_n}^{\mathrm{desc}/k}(P_n)\) in
\(\operatorname{CatSH}(S_n)\). Its transition from level \(n+1\)
first changes the base and then truncates the family. In formulas,
\[
 \begin{aligned}
  (\pi^S_{n+1,n})_c\,\mathrm{EKGL}_{c,S_{n+1}}^{\mathrm{desc}/k}(P_{n+1})
   &\simeq\mathrm{EKGL}_{c,S_n}^{\mathrm{desc}/k}(P_{n+1})\\
   &\longrightarrow\mathrm{EKGL}_{c,S_n}^{\mathrm{desc}/k}(P_n).
 \end{aligned}
\]
The first equivalence is transitivity of compact support.
The last arrow is smooth affine direct image. In \eqref{eq:relative}
one evaluates on a probe of \(P_n\), pulls it up by the smooth
affine map and uses the pair direct image of Lemma~\ref{lem:operations}.
This commutes with forgetting the intermediate support by the same
formula on complexes. Theorem~\ref{thm:proper} now identifies the
two-stage and one-stage integrations along \(X\to S\to T\) as
numbered diagrams. At the terminal base these are the original
descent cochain towers. This operation does not push arbitrary
connective complexes along a nonaffine smooth map.

For a family \(D_n\to S_n\) the projection formula with geometric
insertions is induced by
\[
       P_n\times_{X_n}(X_n\times_{S_n}D_n)
                              \simeq P_n\times_{S_n}D_n .
\]
Both sides can be evaluated after any further geometric test. For
a smooth change of the parameter scheme the resulting geometric
families are the same by Cartesian base change. On smooth tests the
pair formulas agree directly. For \eqref{eq:relative}, probes pulled
up by a smooth map are final by Lemma~\ref{lem:probe}. Thus one
obtains the same comparison on tests. These assertions use the
product of geometric insertions. They do not assert a general
K\"unneth equivalence for tensor products of cochain spectra.

\subsection{Evaluation on almost every fiber}\label{sec:fibers}

Let \(f:X\to S\) be smooth of relative dimension \(r\). For a point
\(\sigma\in |J_\infty S|\) with residue field \(K\), put
\[
    Z_{\sigma,n}=X_n\times_{S_n}\operatorname{Spec}K
\]
using its \(n\)-th truncation. These spaces form a tower with
affine extension torsors of rank \(r\). The field \(K\) need not be
perfect. For a geometric family \(P_n\) the finite-level fiber
operation evaluates on the actual test over \(\sigma_n\) and uses
\(\mathrm{EKGL}_{c,K}^{\mathrm{pair}}\) on the resulting scheme.
For a constructible condition take its reduced locally closed pieces
and build the marked chain of closures \emph{on the fiber}.
The closure of a condition need not commute with passage to a
fiber, as the example below shows.

\begin{theorem}[Fiberwise interpretation of the marked integral]\label{thm:catfiber}
Let \(A\subset |J_\infty X|\) be measurable. For almost every
\(\sigma\) its inverse image \(A_\sigma\) in the fiber tower is
measurable. Evaluation of any fixed sequence of cylinder
approximations to \(A\) of precisions \(2p\) gives the marked
categorical integral of \(A_\sigma\) in the completed fiber diagrams.
For two such sequences the comparison holds outside a common
negligible set. Its normalized geometric value is the almost-everywhere
evaluation of \(f_!1_A\), as in Proposition~\ref{prop:fubini} below.
\end{theorem}

\begin{proof}
At a finite stage this is the equality of the two fiber products
defining the evaluated family. Its relative normalization is
\((n+1)r\). For a cylinder error defined by \(D\subset X_n\) with
\(\dim D\le D_X(n)-2p\), the bad base locus
\[
    \{s\in S_n:\dim D_s>(n+1)r-p\}
\]
is constructible of codimension at least \(p\) by the dimension
of fibers. Cover each approximation error by countably many such
cylinders, allowing different levels. Write \(H_p\) for the union
of their bad base cylinders. The limsup of the \(H_p\) is negligible,
since for each \(b\) it is covered by all the indicated cylinders
for \(p\ge b\). Outside that limsup, for all sufficiently large
\(p\) the fiber error has codimension at least \(p\).

For any fixed precision \(l\), two sufficiently late fiber
approximations differ by a cylinder of codimension at least \(l\).
On removing its closure the two marked diagrams are identical,
including their maps. Common intersections give the higher
comparisons, as for measurable indicators. The construction works
over \(K\) using pair localization and smooth affine direct images.
The dimension and compactness arguments use the affine extension
torsors and require no resolution of singularities over \(K\).
Applying the argument to two sequences, or countably many prescribed
sequences, proves the asserted independence. Taking the geometric
class of the defining fiber sets with the indicated normalization
recovers the scalar statement.
\end{proof}

\begin{corollary}[Evaluation of normalized presentations]
Fix a countable system of finite presentations with specified comparison
zigzags at successively higher precisions, representing an object of
\(\operatorname{Dens}^{\mathrm{geom}}(S)\). For almost every \(\sigma\), taking fibers of the
presentations and of these comparisons gives an object of
\(\operatorname{Dens}^{\mathrm{geom}}(\operatorname{Spec}K)\). A prescribed equivalence given
by such data gives an equivalence almost everywhere.
\end{corollary}

\begin{proof}
Choose precision \(2p\) for the \(p\)-th stage, finite zigzags
between adjacent stages at the lower of their two precisions,
and finite comparisons of the initial data after pullback to common
levels. For an equivalence of two systems include the squares of
zigzags and the specified homotopies. This finite description at
each step is available for paths and homotopies in the classifying
spaces. Indeed maps of finite simplicial sets into a fibrant replacement of
a nerve require only finitely many simplices of the original nerve,
using iterated subdivision. Finite such diagrams in a filtered
colimit can also be taken at a common level. A sequence with paths
to the preceding restrictions specifies a point of the homotopy
limit of a tower.

Taking the reduced fiber preserves piecewise isomorphisms and
normalized torsor projections. It is compatible with changes of jet
level along the chosen arc. Each small addition of integer \(j\)
at precision \(2p\) satisfies
\(\dim P\le D_S(n)+j-2p\). Remove the base locus where
\(\dim P_x>j-p\), which has codimension at least \(p\).
Use the union of these loci for the finitely many arrows in the
comparisons at this step. Outside the limsup, every sufficiently
late comparison is valid on the fiber at precision \(p\), including
the indicated homotopies. This proves the claim by ignoring a
finite prefix. The same argument applies to a fixed countable
collection of these systems by taking the countable union of their
negligible sets.
\end{proof}

The exception set depends on the inputs. This is an almost-everywhere
evaluation of the geometric systems. We have neither specialized
a single absolute coefficient across an arbitrary singular map nor
defined simultaneous pointwise evaluation on the whole completion.
For example, take the identity map of a smooth irreducible
base and the open cylinder of arcs centered outside a nonempty
divisor. Its ambient closure is the whole arc space. Its fiber
over an arc centered on the divisor is empty. The locus of these
arcs has codimension one, so it cannot be discarded at every
precision.

\subsection{The velocity density and birational pullback}\label{sec:bir}

Return to the proper birational map \(h:Y\to X\). In the normalized category put \(\ell=\langle\operatorname{Spec}k,1\rangle\).
Its geometric value is \(\mathbb{L}^{-1}\). The same symbol denotes
the constant family on a jet base. Write \(L_n\) for the image of
\(dh_n\) in the pullback of the tangent bundle of \(X_n\), regarded
as a constructible family over \(Y_n\) by stratification by rank.
Write \(D=(n+1)d\) at level \(n\).
For the vector bundle projection \(\nu:h^*T_X\to Y\) define
\[
 \Delta_h^{\mathrm{geom}}=
          \nu_!1_{\operatorname{im}(J_\infty(dh))}.
\]
The liftable velocity locus and its cylinder approximations are as
in Proposition~\ref{prop:velocities}.

\begin{theorem}[Categorical change of variables for bounded families]\label{thm:catinverse}
In \(\operatorname{Dens}^{\mathrm{geom}}(Y)\) there are equivalences
\begin{equation}\label{eq:vel}
 \Delta_h^{\mathrm{geom}}
      \simeq \lim_{n\to\infty}\langle L_n\to Y_n,D\rangle
      \simeq \coprod_{e\ge0} \ell^e 1_{E_e}.
\end{equation}
Here and below a sum or a limiting family is specified by compatible
finite expressions at each precision. In particular the limit in
\eqref{eq:vel} denotes stabilization at each precision via the indicated
comparisons. Pullback induces a symmetric
monoidal equivalence
\[
               h^*:\operatorname{Dens}^{\mathrm{geom}}(X)\ \simeq\ \operatorname{Dens}^{\mathrm{geom}}(Y).
\]
Its inverse \(Q_h\) preserves precision. For a finite input
\(P\to Y_N\) of integer \(j\), write \(P_n=P\times_{Y_N}Y_n\).
At precision \(p\), whenever \(n\ge\max(2p,N+p)\), the inverse is
represented by
\begin{equation}\label{eq:inverse}
       \left\langle
         P_n\times_{Y_n} L_n\longrightarrow X_n,\ j+D
       \right\rangle .
\end{equation}
The map to \(X_n\) uses \(h_n\). For composable proper birational
maps \(Q_{hg}\simeq Q_h Q_g\). In particular there are natural
equivalences of normalized integrals
\[
 \int_X Q_h(a)\simeq\int_Y a\,\Delta_h^{\mathrm{geom}},
 \qquad
 \int_X b\simeq\int_Y h^*b\,\Delta_h^{\mathrm{geom}} .
\]
\end{theorem}

\begin{proof}
\emph{The velocity object.}
On a corank \(q\) stratum the projection of \(L_n\) has rank \(D-q\).
Its bundle projection gives an actual arrow to the stratum with
integer \(q\). For \(q\le n\) this is precisely order \(q\), by
Smith form. The remaining terms have bound at most \(-(n+1)\).
This proves \eqref{eq:vel} since the liftable velocity approximations
converge and smooth integration preserves precision. The finite
comparisons are the projections to the order loci.

\emph{Restriction to exact orders.}
A finite constructible partition of a base gives a product
decomposition of the category by restriction and disjoint union.
The comparisons are piecewise isomorphisms. At precision \(p\) a
cylinder of codimension at least \(p\) carries only small bounded
families, by the fiber dimension bound. The category there contracts
by the inclusion from the empty family. On both sides the complement
of the orders \(e<b\) has codimension at least \(\beta b\), by
Proposition~\ref{prop:distortion}. Hence after completion
\[
 \begin{aligned}
  \operatorname{Dens}^{\mathrm{geom}}(X)
    &\simeq\prod_{e\ge0}\operatorname{Dens}^{\mathrm{geom}}(X;S_e),\\
  \operatorname{Dens}^{\mathrm{geom}}(Y)
    &\simeq\prod_{e\ge0}\operatorname{Dens}^{\mathrm{geom}}(Y;E_e).
 \end{aligned}
\]
The second argument indicates restriction to a cylinder, and
\(S_e=J_\infty(h)(E_e)\) is the arc image of Section~\ref{sec:measure}.
The product description follows by taking the
limit of the finite decompositions, since a discarded tail gives
a contractible factor at the indicated precision.

On order \(e\), take a common high level \(n\) and a jet-lemma
partition. Over each target piece \(S\) the source \(V\) is
piecewise \(S\times\mathbb{A}^e\). Thus pullback of a family increases
its bound by exactly \(e\) on the order locus. The inverse is obtained
as follows. For a family at level \(N\) use \(n\ge\max(2e,N+e)\).
Every lift above \(S\) has the same source \(N\)-jet. It gives a
regular map \(s:S\to Y_N\) after finite refinement. Pull the family
back by \(s\), keeping \(j\). Its pullback to \(V\) is the original
family pulled to level \(n\), by agreement of lifts. Conversely,
a target family pulled in the two directions returns its truncation
pullback. The identities are identities of geometric maps on the
refined pieces and are natural in all arrows. The maps \(s\) agree
on higher levels by uniqueness. The inverse decreases the bound
by \(e\), since its pullback increases it by \(e\). Thus precision
\(p+e\) on the target matches precision \(p\) on the source for
this factor. These are cofinal indices. The product gives the
claimed equivalence. In particular the inverse respects precision,
and for pullback at precision \(p\) one need only control finitely
many \(e\). The sharper modulus of continuity follows from
\(\delta_Y\le\min(\delta_X+e,-\beta e)\) on the order pieces.
Composition follows from functoriality of pullback.

\emph{The finite formula.}
On a corank \(q\) stratum every fiber of \(h_n\) on the stratum
has dimension at most \(q\). Indeed the tangent space of the full
scheme fiber there has dimension \(q\). The fiber in
\eqref{eq:inverse} has dimension at most
\(j+q+(D-q)=j+D\). Its total dimension bound is at most
\(\delta_Y(P,j)-q\). Thus \eqref{eq:inverse} respects small pieces
and terms with \(q\ge p\) can be removed at precision \(p\).
For the remaining terms \(q=e<p\), the projection to \(s^*P\) factors
on each piece into two projections of ranks \(D-e\) and \(e\),
first forgetting the velocity and then forgetting the lift. The
combined normalization decreases by \(D\). This gives a natural
equivalence with the inverse already constructed. These comparisons
are coherent as \(n,N\) vary. Indeed on a fixed piece of order
\(e\), the map
\[
 L_{n+1}|_{V_{n+1}}\longrightarrow
 V_{n+1}\times_{V_n}(L_n|_{V_n})
\]
is a surjection of vector bundles with kernel of rank \(d\).
A source tangent vector on the shorter disk extends to the longer
one, and differentiation commutes with truncation. The rank
assertion follows by subtraction. Thus the two projections
commute with the relative truncation comparisons of
Proposition~\ref{prop:operations} and with the common lower lift.
The bound on \(n\) depends on the defining level \(N\) of the input.

\emph{Integration.}
After forgetting the target map, the family in \eqref{eq:inverse}
has integer \(j+2D\) under total integration. Multiplying by the
velocity family and integrating over \(Y\) gives exactly that same
presentation. The comparisons above commute with this identification.
One may check at precision \(p\) on the finitely many orders \(e<p\),
where the comparison is given by the two projections, and then take
the limit. This proves the two integral formulas.
\end{proof}

\begin{corollary}[Multiplication of the Jacobian densities]\label{cor:catjacchain}
For \(Z\xrightarrow{g}Y\xrightarrow{h}X\) as in Theorem~\ref{thm:chain},
\[
       \Delta_{hg}^{\mathrm{geom}}\simeq
       \Delta_g^{\mathrm{geom}}\cdot g^*\Delta_h^{\mathrm{geom}} .
\]
\end{corollary}
\begin{proof}
On a simultaneous order locus both sides project to the same
base with integer \(e_g+e_h\), by \eqref{eq:vel} and the determinant
chain rule. At precision \(p\) total order at least \(p\) contributes
only small families. The finite comparisons at the remaining orders
are compatible by refinement.
\end{proof}

\paragraph{Comparison with the action on lifts.}
On the piece of \eqref{eq:family}, put \(P_m=P\times_{V_N}V_m\).
The projections used in \eqref{eq:inverse} are
\[
 P_m\times_{V_m}L_m \longrightarrow P_m
              \longrightarrow P\times_{V_N,s_m}S_m,
\]
of ranks \(D_X(m)-e\) and \(e\). The second is the quotient by
\(K_h\), and the first forgets velocities. Their normalizations
add to \(D_X(m)\). The simplicial realization in \eqref{eq:bar}
implements the second comparison on cochains. The nerve of the
composite gives the same answer by the velocity calculation after
Lemma~\ref{lem:probe}. Across strata, \eqref{eq:global} retains the
attachments of a marked target family. Inverting the normalized
projections in the category of geometric densities retains the relative families on the
strata but forgets these attachments.

\subsection{Signed densities and the completed ring}

Additive group completion lets us treat signed inputs without choosing
a subtraction operation on compact cochains. For a commutative monoid \(M\) in spaces, write \(M^{\mathrm{gp}}\)
for its additive group completion. A
commutative semiring in spaces gives a commutative ring spectrum by
this construction, since each multilinear operation extends uniquely,
with its coherences, across additive group completion in each variable.
Use the connective version of the limit in
\[
     \operatorname{Dens}^{\mathrm{signed}}(X)=
     \lim_{p\ge1}\bigl(\operatorname{Dens}^{\mathrm{geom}}_p(X)\bigr)^{\mathrm{gp}}.
\]
Equivalently one can work with grouplike additive spaces throughout.

\begin{corollary}[Signed comparison]\label{cor:signed}
The smooth integral, projection formula, smooth base change and Fubini
extend to these signed systems. The equivalence \(h^*\), its inverse
and the integral formula of Theorem~\ref{thm:catinverse} extend as well. There is a
natural surjection of rings
\[
          \pi_0\operatorname{Dens}^{\mathrm{signed}}(X)\longrightarrow \operatorname{Dens}^{\mathrm{scalar}}(X)
\]
compatible with these formulas.
\end{corollary}

\begin{proof}
Smooth integrals are additive at every precision. For pullback by
\(h\), fix output precision \(p\), discard the tail of orders of
codimension at least \(p\), and take input precision at least
\(p+e\) for every remaining order. For the inverse input precision
\(p\) suffices. These are additive maps of systems with
the comparisons of Theorem~\ref{thm:catinverse} on common refinements. In particular
each inverse identity already holds after passing to a sufficiently
high input precision, by the geometric lower-lift identities on
the finitely many pieces. Apply group completion to these maps
and homotopies before taking limits. The projection formula is
bilinear, and the integral comparison is additive in its input.
Thus all the indicated comparisons extend. This argument uses no
commutation of group completion with inverse limits.

For surjectivity take finite representatives \(a_p\in \operatorname{Dens}^{\mathrm{scalar}}_{\mathrm{fin}}(X)\)
of a compatible sequence of scalar residues. Choose a signed
geometric presentation of \(a_1\). For each \(p\) present
\(a_{p+1}-a_p\) as a finite signed sum of bounded generators with
\(\delta_X\le-p\), possible by the definition of \(F^p\operatorname{Dens}^{\mathrm{scalar}}_{\mathrm{fin}}(X)\).
Add these successive presentations to the initial one. From
precision \(p+1\) to \(p\) the extra signed summands carry paths
to zero given by the inclusions of the empty family and additive
inversion. The partial sums with these paths define a point in the
limit mapping to the prescribed residues. This proves surjectivity
without identifying components of a limit with a limit of
components. Injectivity is not used or asserted.
\end{proof}

\subsection{A categorical binomial formula}\label{sec:exterior}

Work on a smooth source piece \(V\) at level \(n\) with order
\(e\le a\), \(a\ge1\), \(n\ge2a\), and fixed Smith type. Let
\[
 E=h_n^*T X_n|_V,\qquad L=\operatorname{im}(dh_n)|_V,\qquad
 D'=E/L,\qquad i:L\hookrightarrow E,\qquad p:E\to V .
\]
The rank of \(E\) is \(D=D_X(n)\) and that of \(D'\) is \(e\).

\begin{proposition}[A localization cube and its Koszul complex]\label{prop:catcube}
After a finite refinement trivializing \(D'\), there is an
\(e\)-dimensional cube of proper restrictions of compact cochains
with final vertex \(\mathrm{EKGL}_{c,k}^{\mathrm{desc}}(L)\). For \(I\subseteq\{1,\ldots,e\}\)
the total fiber of the initial subcube in directions \(I\) is
\(\mathrm{EKGL}_{c,k}^{\mathrm{desc}}(U_I)\), where \(U_I\subset E\) is the locus on which all
the indicated obstruction coordinates are nonzero. Its normalized
geometric class is
\[
    [U_I\to V]\mathbb{L}^{-D}
     =(1-\mathbb{L}^{-1})^{|I|}[V\to V].
\]
Without choosing a frame the operation \(i_*i^*\) on \(\mathrm{EKGL}_{c,k}^{\mathrm{desc}}(E)\)
is tensoring by the Koszul complex of the tautological obstruction
in \(p^*D'\).
\end{proposition}

\begin{proof}
Write \(z_i\) for the coordinates of the image of the universal
vector in \(D'\). At vertex \(J\) use the closed set
\(Z_J=\{z_j=0\text{ for }j\in J\}\). A fiber in one direction
restricts to the open where that coordinate is nonzero, by
localization. Proper pullback commutes with open extension in
the remaining directions. Induction, using that fibers commute
with fibers, gives the total fiber asserted, including \(I\)
empty with the convention \(\mathrm{EKGL}_{c,k}^{\mathrm{desc}}(U_\varnothing)=\mathrm{EKGL}_{c,k}^{\mathrm{desc}}(E)\).
Locally over \(V\), \(U_I\) is a product with
\(\mathbb{G}_m^{|I|}\times\mathbb{A}^{D-|I|}\), giving its class.
The section of \(p^*D'\) has regular zero locus \(L\), since
\(E\to D'\) is a surjection of vector bundles. Its Koszul complex
resolves \(i_*\mathcal{O}_L\). Derived projection formula proves
the assertion on every smooth parameter. Here \(i\) is a closed
immersion of smooth varieties, so the supported direct image exists.
\end{proof}

This cube can be taken at all high jet indices. Indeed reduction to
the length-\(a\) disk identifies \(D'\) with the pullback of the
cokernel of \(dh\bmod t^a\), by Smith form and constant rank.
Choose a frame once on a lower piece. All \(Z_J\) and \(U_I\) then
pull back under the velocity truncations. Proper base change gives
a cube of numbered towers.

To see the connection to the exterior-power kernels of
Section~\ref{sec:jac}, let \(H_a\) denote the tangent matrix on the
length-\(a\) disk. The pairing extracting the coefficient of
\(t^{a-1}\) identifies \(H^0 Q_{h,a}\) with \((\ker H_a)^\vee\).
On this piece the connecting homomorphism
\[
  v\longmapsto t^{-a}H_{2a}\widetilde v\bmod\operatorname{im}H_a
\]
identifies \(\ker H_a\) with \(D'\), by Lemma~\ref{lem:ker}.
Thus the Koszul terms in degree \(-s\) use
\(p^*H^0(\bigwedge^s Q_{h,a})\simeq p^*\bigwedge^s(D')^\vee\).
These are the multiplicities detected by Proposition~\ref{prop:exteriorweight}.
Here \(H^0\) is taken after restriction to the piece. The full
derived exterior power has additional homology in general.

Taking scissors in the cube gives
\[
 [L\to V]\mathbb{L}^{-D}
  =\sum_I(-1)^{|I|}[U_I\to V]\mathbb{L}^{-D}
  =\sum_{s=0}^e\binom es(\mathbb{L}^{-1}-1)^s[V\to V].
\]
Over a measurable source condition \(B\), collecting the terms
of size \(s\) gives the coefficient
\(\sum_{e\ge s}\binom es\mu_Y(B\cap E_e)\) in the expansion following \eqref{eq:scalar}.
The contact bound leaves finitely many relevant cubes at each
precision. The signs refer to scissors on the geometry. The cube
itself retains maps and fibers, with no claimed direct-sum splitting
in \(\operatorname{CatSH}(k)\).

\subsection{Integer weights and the exact convergence criterion}\label{sec:weight}

For \(j\in\mathbb{Z}\) use the auxiliary lattice
\[
 \Lambda_j=t^jk[[t]],\qquad
 \Lambda_{j,m}=t^jk[[t]]/t^{m+1}k[[t]]
       \simeq\mathbb{A}^{m+1-j}\qquad (m\ge\max(0,j)).
\]
The lattice is understood functorially over test algebras. Use \(\Lambda_\infty=\varnothing\) for
weight zero. For a locally closed cylinder \(A_j\) its weighted
tower has stages
\begin{equation}\label{eq:lattice}
        \mathrm{EKGL}_{c,k}^{\mathrm{desc}}
             \bigl(\pi_m(A_j)\times\Lambda_{j,m}\bigr).
\end{equation}
Use smooth affine direct images on both factors. The reference
exponent is \((m+1)(d+1)\). The normalized geometric value equals
\(\mathbb{L}^{-j}\mu_X(A_j)\), including \(j<0\). This realization
does not try to encode \(j\) by a Tate twist of a periodic spectrum.

\paragraph{Comparison of different lattices.}

For \(b\ge0\) use the ambient tower
\[
  W_{b,m}=X_m\times\Lambda_{-b,m},\qquad
  \dim W_{b,m}=(m+1)(d+1)+b.
\]
Its inverse limit has the cylinder geometry of the arcs of
\(X\times\mathbb{A}^1\), after multiplying the Laurent variable by
\(t^b\). The two usual jet orders are \(m\) and \(m+b\).
This cofinal choice gives the same codimensions and cylinder
topology. It also ensures that the embedding \(W_{b,m}\to W_{b+1,m}\)
is a closed immersion at the same index, defined by vanishing of the
new bottom coefficient. Changing both ordinary jet orders to \(m\)
after rescaling would lose a top coefficient.

At precision \(p\) use the marked chains of Section~\ref{sec:measure}
on \(W_b\) at precision \(p+b\), and take the filtered colimit
under the closed embeddings as \(b\) increases. Finally take the
limit over \(p\). Here is the transition on chains. For a chain on
an allowed open \(U\subset W_b\), use
\[
       U'=W_{b+1}\setminus(W_b\setminus U).
\]
The omitted codimension increases by one. Evaluate a subopen of
\(U'\) on its intersection with \(W_b\), replace the ambient term
by the new ambient tower, and precompose its first restriction with
restriction to \(W_b\). The closed terms are unchanged. This is
compatible with open extensions by base change and with the canonical
alternating closure chains because \(W_b\) is closed. Composition is
transitive by proper pullback.

For geometric chains on \(W_b\) the precision test says that two
sets agree at precision \(p\) exactly when their symmetric difference
has codimension at least \(p+b\) in \(W_b\). Indeed the proof of
Section~\ref{sec:measure} uses smooth affine truncations and Dirac
sections detecting the closed conditions, both available for the
mixed orders just described. Passing to a larger \(b\) raises both
bounds by the same amount. For measurable sets this test follows by
cylinder approximation. Thus the criterion remains exact in the
filtered colimit. In particular the construction measures virtual
codimension rather than ordinary support on the original \(X\).

\begin{theorem}[Weighted convergence and change of variables]\label{thm:catweighted}
Let \(A\subset |J_\infty(X)|\) be measurable. Let
\(\alpha:A\to\mathbb{Z}\cup\{\infty\}\) have measurable level sets
\(A_j\), including \(A_\infty\), and put
\(c_j=c_X(A_j)\). For finite \(J\subset\mathbb{Z}\) form the marked
chain of
\[
                \coprod_{j\in J} A_j\times\Lambda_j
\]
in a common \(W_b\), using \(b\ge\max(0,-\min J)\) for nonempty \(J\).
The net over finite \(J\) converges in the above precision sense
if and only if
\begin{equation}\label{eq:criterion}
                    c_j+j\longrightarrow+\infty
                    \quad\text{off finite subsets of }\mathbb{Z} .
\end{equation}
When it converges, the normalized geometric family of its integral
is equivalent to that of the weight
\(\alpha\circ J_\infty(h)+\operatorname{ord}_t\operatorname{Jac}_h\)
upstairs. In the marked cochain comparison the change of variables
is given by two torsors on each bounded piece and the proper graph
diagram for their common numerator.
\end{theorem}

\begin{proof}
On a cylinder the codimension in \(W_b\) of
\(A_j\times\Lambda_j\) is exactly \(c_j+j+b\) by counting
coefficients. For a measurable set the lower bound follows by taking
products of the covering cylinders. For finite \(c_j\) choose an
approximation at precision \(c_j+1\). It has codimension \(c_j\),
and the product error has codimension at least \(c_j+1+j+b\).
This proves the reverse bound using the union inequality.
For infinite \(c_j\) the lower bound suffices.

The sets for different \(j\) are disjoint. If \eqref{eq:criterion}
holds, at precision \(p\) all terms except finitely many have
codimension at least \(p+b\) in a common lattice for any two finite
partial unions. Hence the chains stabilize at that precision,
with coherent comparisons by common restrictions. Taking the
compatible residues gives the limit. If the criterion fails, for some
\(p\) one can always add another single term with \(c_j+j<p\).
The precision test distinguishes the two chains. This proves
necessity without any passage to scalar classes.

For the normalized integral at a point use the additive version of
\(\operatorname{Dens}^{\mathrm{geom}}_p(\operatorname{Spec}k)\) allowing all integers and
dropping the bound on the fibers. Only finite disjoint unions
and integer shifts are required here. Shifting the integer by \(j\)
decreases \(\delta\) by \(j\), hence uses input precision \(p-j\)
when positive. A bounded input with \(j\ge p\) is already negligible
after the shift. This convention also gives the class of
\eqref{eq:lattice} by projecting away its affine factor with the
corresponding change of integer.

Put \(B_{j,e}=J_\infty(h)^{-1}(A_j)\cap E_e\). The finite-order
codimension formula and the contact bound give
\[
 \begin{aligned}
 c_Y(B_{j,e})&\ge\max(c_j-e,\beta e),\\
 j+e+c_Y(B_{j,e})&\ge j+\max(c_j,(1+\beta)e).
 \end{aligned}
\]
At fixed precision the second inequality leaves only finitely many
\(j\), then finitely many \(e\) for each \(j\). For each \(j\)
apply the normalized comparison in Section~\ref{sec:bir}, shifted
by \(j\). This gives the equivalence with the disjoint union of the
source integrals with integers \(j+e\). For fixed \(j+e\), the
terms with \(e\) large have codimension at least \(\beta e\), so
their union is measurable by the same approximation argument.
They can be regrouped by their common integer. The infinite level
has weight zero, and infinite Jacobian order is negligible.

For the marked comparison consider one affine piece of order \(e\)
at a sufficiently high level \(m\), with target \(S_m\) and source
\(V_m\). There is a canonical span
\begin{equation}\label{eq:span}
 V_m\times\Lambda_{j+e,m}
 \ \xleftarrow{\ \mathrm{id}\times t^e\ }\
 V_m\times\Lambda_{j,m}
 \ \xrightarrow{\ h_m\times\mathrm{id}\ }\
 S_m\times\Lambda_{j,m}.
\end{equation}
The left map multiplies a truncated Laurent series by \(t^e\).
It is surjective with kernel
\(t^{m+1-e}k[[t]]/t^{m+1}k[[t]]\) for \(m\) large.
The right map is the jet torsor under \(K_h\). Both ranks are \(e\).
The maps commute with truncation. The two normalized projections
identify the endpoints in the normalized category, using integer
\((m+1)(d+1)+e\) on the middle term and \((m+1)(d+1)\) on each
endpoint for absolute integration.

For actual compact cochains, the two nerves of this span realize
to their respective endpoints by the split augmentation argument
of Theorem~\ref{thm:local}. The corrected operation keeps the common
numerator and uses the right action in place of the left action.
At a fixed \(j\) this right quotient, with all its attachments, is
computed by the proper graph diagram of Theorem~\ref{thm:global}
with the Laurent coordinate as an extra test factor. For finite
partial unions use that theorem on the entire target closure chain
in the common \(W_b\), so that different weights retain their
boundary maps. The extra Laurent coordinates have smooth affine
transitions and the models are pulled back from one fixed stage.
Indeed the formula of Lemma~\ref{lem:cube} applies to each test
over the bounded open, with the Laurent coordinates included, and
its augmentations commute with these smooth affine transitions.
At precision \(p\) one can remove the high-order target locus
at codimension \(p+b\) by increasing the order cutoff. Passing
to the limit gives the corrected marked comparison. It uses the
contraction and the numerator in \eqref{eq:span}. It is not an
assertion that the two bare cochain objects of the endpoints are
canonically equivalent over the target jets.
\end{proof}

\begin{corollary}[A direct comparison after forgetting the higher target maps]
On a further finite refinement of a fixed order piece, the two endpoints
of \eqref{eq:span} are noncanonically isomorphic as numbered towers of
varieties over a fixed lower target stage. Hence their compactly
supported cochain towers are equivalent with that lower marking.
\end{corollary}

\begin{proof}
Choose a level \(M\ge\max(2e,j+e,1)\) high enough for the chosen
piece. Refine its target into pieces \(S_M\) where
\(V_M\simeq S_M\times\mathbb{A}^e\). All lifts over a target jet
have the same center. Its dependence on the target is regular on
these pieces, by using any section of the trivialized bundle and
evaluating at zero. Refine again so the centers on each side lie in
fixed open coordinate charts admitting \'etale maps to affine
\(d\)-space. Choose the trivialization at \(M\) and identify the
\(e\) free source coordinates with the coefficients of degrees
\(j,\ldots,j+e-1\) in the Laurent variable. Together with the other
Laurent coefficients this gives
\[
       V_M\times\Lambda_{j+e,M}
                    \simeq S_M\times\Lambda_{j,M}.
\]
At every higher level formal \'etaleness identifies both towers
over their \(M\)-th stages with the projections adjoining
\((m-M)(d+1)\) coefficients. Order these new coordinates by degree.
Extending the chosen isomorphism by the identity on them commutes
with truncation. Functoriality gives the cochain comparison.
\end{proof}

\paragraph{Why the lower marking matters.}
For a plane blowup along the arc \(x=t,\ y=0\), a lift at level
\(m\) retains a free coefficient \(v_m\) in \(y=xv\).
A compatible section of the lift towers over all the target jets
would determine \(v_m\) from \(y\) through level \(m\). But two
extensions that differ in \(y_{m+1}\) force different \(v_m\).
An isomorphism of the towers in \eqref{eq:span} over all \(S_m\)
would give such a section by evaluating on the zero Laurent series
and then forgetting the source series. The two torsors record exactly
the extra data used in the comparison.

\subsection{Classical specialization}\label{sec:scalarintegration}

Take the relative geometric class of each presentation, retaining its
structure map and replacing its integer \(j\) by the factor
\(\mathbb{L}^{-j}\). Corollary~\ref{cor:signed} gives the comparison
on signed systems. We check the formulas on \(\operatorname{Dens}^{\mathrm{scalar}}(X)\) directly so
that they also respect relations involving auxiliary varieties of
unrestricted fiber dimension in the ambient Grothendieck group.

\paragraph{Smooth integration.}
Let \(f:X\to S\) be smooth between smooth varieties of pure dimensions
\(d,b\), and put \(r=d-b\). At a defining level \(n\) the class of
the integrated family is
\begin{equation}\label{eq:smoothrel}
             f_!a=(J_n(f))_!a\,\mathbb{L}^{-(n+1)r}.
\end{equation}
Composition of structure maps acts on the full relative group.
The rank-\(r\) affine bundle comparing consecutive levels contributes
\(\mathbb{L}^r\), cancelled by the change of exponent. Thus
\eqref{eq:smoothrel} descends to the direct limit. Both \(f_!\) and
\(f^*\) preserve the bounds on presentations. The fiber product
identities at a common level give the projection formula, smooth base
change and composition, hence Fubini, also after completion. Over
\(\operatorname{Spec}k\) we write \(\int_X\) for this operation,
with values in \(\widehat{\mathcal{M}}_k\). In particular
\(\int_X1_A=\mu_X(A)\) by Theorem~\ref{thm:measure}. For
\(0<c_X(A)=c<\infty\) it follows that
\(1_A\in F^c\operatorname{Dens}^{\mathrm{scalar}}(X)\setminus F^{c+1}\operatorname{Dens}^{\mathrm{scalar}}(X)\).
Its idempotence shows why the ideals need not satisfy
\(F^pF^q\subset F^{p+q}\).

\begin{proposition}[Fiberwise specialization]\label{prop:fubini}
For measurable \(A\subset |J_\infty(X)|\), the fiber \(A_\sigma\)
is measurable for almost every \(\sigma\in |J_\infty(S)|\), and
\[
          (f_!1_A)(\sigma)=\mu_\sigma(A_\sigma)
                \quad\text{in }\widehat{\mathcal{M}}_{\kappa(\sigma)} .
\]
The fiber volume uses the normalization \(\mathbb{L}^{-(n+1)r}\).
\end{proposition}

\begin{proof}
Theorem~\ref{thm:catfiber} gives fiber measurability and the comparison
on cylinder approximations. To see that evaluation depends only on the
completed scalar class, take successive finite representatives at
precisions \(2p\). Write their successive differences as finite signed
sums with bound at most \(-2p\). For a term
\([P\to J_n(S)]\mathbb{L}^{-j}\), the locus where
\(\dim P_s>j-p\) has codimension at least \(p\), by the dimension
of fibers. Outside the limsup of the resulting finite unions of bad
base cylinders, which is negligible, the evaluated differences lie in
\(F^p\) for all sufficiently large \(p\). The same argument for
differences between two choices proves independence almost everywhere.
For the approximations to \(f_!1_A\), \eqref{eq:smoothrel} gives
exactly the normalized classes of their fiber conditions.
\end{proof}

\paragraph{The Jacobian and the inverse.}
For \(h:Y\to X\) proper birational between smooth irreducible
varieties of dimension \(d\), put \(p:h^*T_X\to Y\) and
\(L_n=\operatorname{im}(dJ_n(h))\). The velocity comparison of
Theorem~\ref{thm:catinverse} gives
\begin{equation}\label{eq:delta}
\begin{aligned}
 \Delta_h
   &=p_!1_{\operatorname{im}(J_\infty(dh))}
     =\lim_{n\to\infty}[L_n\to J_n(Y)]\mathbb{L}^{-(n+1)d}\\
   &=\sum_{e\ge0}\mathbb{L}^{-e}1_{E_e}.
\end{aligned}
\end{equation}
Indeed on a corank \(q\) stratum the bundle has rank \((n+1)d-q\).
For \(q\le n\) this is the exact order \(e=q\) contribution.
The remaining terms on either side lie in \(F^{n+1}\).

\begin{theorem}[Change of variables for scalar densities]\label{thm:change}
Pullback \(h^*:\operatorname{Dens}^{\mathrm{scalar}}(X)\to \operatorname{Dens}^{\mathrm{scalar}}(Y)\) is an isomorphism of topological
rings with filtration-preserving inverse \(Q_h\). For \(a\in \operatorname{Dens}^{\mathrm{scalar}}_{\mathrm{fin}}(Y)\)
represented at level \(N\), let \(a_n\) be its truncation pullback
to level \(n\ge N\). Then
\begin{equation}\label{eq:Q}
 Q_h(a)=\lim_{n\to\infty}
    (J_n(h))_!\bigl(a_n[L_n\to J_n(Y)]\bigr)\mathbb{L}^{-(n+1)d}.
\end{equation}
For composable proper birational maps \(Q_{hg}=Q_hQ_g\), and
\begin{equation}\label{eq:change}
       \int_X b=\int_Y h^*b\,\Delta_h\qquad (b\in \operatorname{Dens}^{\mathrm{scalar}}(X)).
\end{equation}
\end{theorem}

\begin{proof}
At a common level \(n\ge2p\) the pullback of a bounded generator
of bound at most \(-p\) has bound at most
\(\min(-p+e,-\beta e)\) on order \(e<p\), by the jet lemma and
\eqref{eq:contactbound}. On orders at least \(p\) the bound is
\(-\beta p\). Thus the total bound is at most
\(-\beta p/(1+\beta)\), proving continuity. On measurable indicators
pullback agrees with preimage by Proposition~\ref{prop:distortion}.

Each finite expression in \eqref{eq:Q} acts on the full relative
Grothendieck group at that level. Its corank \(q\) part has bound
at most \(\delta_Y(a)-q\) on a bounded generator and remains bounded
by the fiber estimate of Theorem~\ref{thm:catinverse}.
For \(n\ge\max(2e,N+e)\) write
\(b_e=(J_n(h))_!(a_n1_{E_e})\mathbb{L}^{-e}\).
Over a jet-lemma piece \(S\subset\pi_n(S_e)\) the map to \(J_N(Y)\)
factors through the common lower lift \(s:S\to J_N(Y)\). The
rank-\(e\) projection then gives \(b_e|_S=s^*a\).
This formula is unchanged on further truncation pullbacks and
refinements. In the direct limit it gives
\begin{equation}\label{eq:fixedorder}
       h^*b_e=1_{E_e}a,\qquad
       b_e=1_{S_e}b\quad\text{if }a=h^*b .
\end{equation}

At precision \(p\), taking \(n\ge\max(2p,N+p)\) leaves only the
stabilized terms \(e<p\). Representatives equal in the direct limit
give equal finite expressions from a common level on. Consequently
\eqref{eq:Q} is well defined on \(\operatorname{Dens}^{\mathrm{scalar}}_{\mathrm{fin}}(Y)\) and the bound extends it
continuously to \(\operatorname{Dens}^{\mathrm{scalar}}(Y)\). The complements of the orders \(e<m\)
and of their images have codimension at least \(\beta m\) by
\eqref{eq:contactbound} and Proposition~\ref{prop:distortion}.
Summing \eqref{eq:fixedorder} gives both inverse identities, first
on finite classes and then by continuity. Multiplicativity and
composition follow by inversion. Integrating \eqref{eq:Q} forgets
the map to the target jets and introduces the same normalization as
integration over \(Y\). By \eqref{eq:delta} this gives
\(\int_XQ_h(a)=\int_Ya\,\Delta_h\) for all \(a\), proving
\eqref{eq:change}.
\end{proof}

For a measurable set \(A\) and \(B=J_\infty(h)^{-1}(A)\) this gives
the classical transformation rule \cite{DL}
\begin{equation}\label{eq:scalar}
           \mu_X(A)=\sum_{e\ge0}\mathbb{L}^{-e}\mu_Y(B\cap E_e).
\end{equation}
The localization cube of Proposition~\ref{prop:catcube} gives the
equivalent expansion
\[
 B_s=\sum_{e\ge s}\binom es\mu_Y(B\cap E_e),\qquad
 \mu_X(A)=\sum_{s\ge0}(\mathbb{L}^{-1}-1)^s B_s .
\]
Indeed only finitely many pairs \((e,s)\) contribute at each precision
since \(c_Y(E_e)\ge\beta e\) and \(\mathbb{L}^{-1}-1\in F^0\).

\begin{theorem}[Scalar integration with integer weights]\label{thm:weighted}
Let \(A\) be measurable and let
\(\alpha:A\to\mathbb{Z}\cup\{\infty\}\) have measurable level sets
\(A_j\), including \(A_\infty\). Put \(c_j=c_X(A_j)\) and give
infinity weight zero. The integral
\[
 \int_A\mathbb{L}^{-\alpha}\,d\mu_X
       =\sum_{j\in\mathbb{Z}}\mathbb{L}^{-j}\mu_X(A_j)
          \quad\text{in }\widehat{\mathcal{M}}_k
\]
converges over finite subsets exactly when \(c_j+j\to+\infty\)
off finite subsets. In that case
\[
 \int_A\mathbb{L}^{-\alpha}\,d\mu_X
   =\int_{J_\infty(h)^{-1}(A)}
      \mathbb{L}^{-\alpha\circ J_\infty(h)-\operatorname{ord}_t\operatorname{Jac}_h}
                 \,d\mu_Y .
\]
\end{theorem}

\begin{proof}
For finite \(c_j\), Theorem~\ref{thm:measure} and the invertible
filtration shift by \(\mathbb{L}^{-j}\) place the summand in
\(F^{c_j+j}\setminus F^{c_j+j+1}\). Infinite codimension gives zero.
Thus the scalar net is Cauchy precisely under the stated condition.
The lattice comparison of Theorem~\ref{thm:catweighted} now gives
the equality. Explicitly, applying \eqref{eq:scalar} to each \(A_j\)
gives terms on \(B_{j,e}=J_\infty(h)^{-1}(A_j)\cap E_e\)
of filtration at least \(j+\max(c_j,(1+\beta)e)\). Only finitely
many survive at any precision. For fixed \(j+e\), the sets in the
union have codimension at least \(\beta e\), giving a measurable
union and allowing regrouping by countable additivity. Infinite
order contributes zero.
\end{proof}

\chapter[Derived motivic integration]{Derived motivic integration and reconstruction}
\label{ch:spectral}

Over a perfect field we now deduce derived motivic integration from
the categorical theory of Chapter~\ref{part:fields}. We also call
this integral \emph{spectral} to indicate that its values lie in the
\(K\)-theory spectrum of varieties. We recover the varieties from
the traces, construct compatible normalizations for flags of affine
bundles and apply them to compositions of birational morphisms.
The last section recovers the classical integral by taking connected
components at each precision.

\section{Spectral densities from categorical traces}\label{sec:spectral}

Proposition~\ref{prop:scissors} extracts a class by imposing a relation
for each stratification. There is a second use for the same data.
A stratification specifies a path from the class of a variety to the
sum of the classes of its pieces. Refining the stratification compares
such paths. We retain these diagrams by applying scissors \(K\)-theory
to the geometry represented by the traces. In particular, the input
to this construction precedes the inversion of torsor projections in
Definition~\ref{def:normalized}.

\subsection{Relative scissors spectra}

Let \(T\) be a separated scheme of finite type over the perfect field
\(k\). The assembler \(\operatorname{Var}/T\) has objects \(P\to T\)
with \(P\) a reduced separated scheme of finite type over \(k\).
Arrows are locally closed immersions over \(T\). We use finite
disjoint covers, meaning families of such immersions whose images
partition the target. The empty family covers the empty variety.
These covers generate the usual scissors topology
\cite[\S5.1]{ZakAsm}. Indeed, any finite locally closed partition can
be refined by successive cuts into a closed subset and its open
complement, using the closures of the pieces and their boundaries.
Two partitions admit a common refinement by intersections.

Recall the construction of the connective spectrum
\(K(\operatorname{Var}/T)\) from \cite{ZakAsm}. Form the category of
finite lists of nonempty objects, including the empty list. An arrow
assigns each source entry to a target entry by an immersion so that
the entries assigned to any one target entry form a disjoint cover
of it. Composition substitutes covers, and concatenation gives the
symmetric monoidal structure. Group completion of the classifying
space under this operation gives the infinite loop space of the
spectrum. In particular
\[
 \pi_0 K(\operatorname{Var}/T)=K_0(\operatorname{Var}/T).
\]
An isomorphism of families gives a path, and an automorphism gives a
loop. Keeping the maps in a cover is essential even for a partition
into points.

For \(f:T\to S\), composition of structure maps and reduced base
change induce maps of spectra
\[
 \begin{aligned}
 f_! &: K(\operatorname{Var}/T)\longrightarrow K(\operatorname{Var}/S),\\
 f^* &: K(\operatorname{Var}/S)\longrightarrow K(\operatorname{Var}/T).
 \end{aligned}
\]
Neither operation requires properness. Both preserve disjoint covers,
with empty entries omitted. External product takes the list of all
pairwise products. Pulling back along the diagonal gives the product
over \(T\), with unit \(T_{\mathrm{red}}\to T\). These are the
pairings underlying the \(E_\infty\)-ring structure of
\cite[Theorem~7.13 and Example~7.14]{ZakMult}. We write
\(\mathbb{L}=[\mathbb{A}^1_k]\) and use its pullback over a base.

The projection formula comes from the isomorphism over \(S\)
\[
 f_!\bigl(P\times_T f^*Q\bigr)\simeq (f_!P)\times_S Q .
\]
Here all products are reduced, and \(f_!P\) means \(P\) with its
composite structure map. Likewise a Cartesian square gives base
change by identifying the two resulting families. These comparisons
are coherent on spectra. On lists, any pasting between the same
iterated pullbacks gives the unique isomorphism respecting every
projection. This applies also to maps of covering families, and
passing to nerves and group completion carries the resulting
commutative diagrams to the required homotopies and their higher
compatibilities.

\begin{lemma}[Restriction to a partition]\label{lem:spectralpartition}
For a finite locally closed partition \(T=\coprod_i T_i\), restriction
is an equivalence
\[
 K(\operatorname{Var}/T)\xrightarrow{\ \simeq\ }
             \prod_i K(\operatorname{Var}/T_i).
\]
The inverse sums the direct images along the inclusions. These
equivalences respect refinements and remain valid with upper bounds
on total dimension, on geometric fiber dimension, or on both.
\end{lemma}

\begin{proof}
Restriction after extension is the identity on the corresponding
piece and zero on every other piece. In the other direction the list
of restrictions of \(P\) extended to \(T\) maps to \(P\) by its
cover. This is a natural transformation of list functors.
For a refinement the transformation is the composite given by
substitution of covers. The dimension bounds persist on all pieces.
An empty piece contributes the zero spectrum.
\end{proof}

Thus relative spectra on constructible sets and the operations on
piecewise morphisms can be evaluated on finite locally closed
partitions. Common refinements compare the results. The poset of
such refinements is filtered, so this convention applies to whole
finite diagrams, including the homotopies between their maps.

\subsection{Reconstruction from represented unit fibers}

For every smooth affine \(W\) over \(k\) retain the trace
\[
 \epsilon_W:\mathrm{EKGL}_{c,k}(W)\longrightarrow\mathrm{EKGL}_k .
\]
On smooth affine tests \(B\) its fiber at the trivialized unit is
\[
 \operatorname{fib}_1(\epsilon_W)(B)=
 \operatorname{Map}_{\operatorname{CatSH}(k)_{/\mathrm{EKGL}_k}}
                         (\eta_B,\epsilon_W).
\]
Define \(\operatorname{Traces}_{\mathrm{EKGL}}(T)\) to have these
traces as objects, each equipped with a map of its represented unit
fiber to \(T\). An arrow is a map of unit fibers induced by a morphism
of traces over \(\mathrm{EKGL}_k\) and represented by a locally
closed immersion over \(T\). Two lifts inducing the same map of unit
fibers give one arrow. Covers are finite disjoint partitions on the
represented fibers. This defines an ordinary category retaining
the actual immersions and their compositions.

\begin{theorem}[Spectral reconstruction from traces]\label{thm:tracespectrum}
Passage to the represented unit fiber induces an equivalence of spectra
\[
 K\bigl(\operatorname{Traces}_{\mathrm{EKGL}}(T)\bigr)
      \xrightarrow{\ \simeq\ } K(\operatorname{Var}/T).
\]
The same assertion holds with any fixed upper bounds on total and
geometric fiber dimensions, separately or together. It respects the
inclusions obtained by enlarging the bounds.
\end{theorem}

\begin{proof}
Lemma~\ref{lem:unit} identifies the unit fiber with
\(B\mapsto\operatorname{Hom}_k(B,W)\). Yoneda recovers each map of
these functors as a morphism of smooth affines. Conversely, the
direct image of Proposition~\ref{prop:scissors} realizes every such
morphism on unit fibers, since it sends graphs to their composites.
We thus obtain the full subcategory of \(\operatorname{Var}/T\)
whose sources are smooth affine over \(k\). Smoothness here is
independent of the map to \(T\).

Every variety has a finite disjoint cover by such pieces. Over a
perfect field one can choose a dense smooth affine open in each
irreducible component away from the others and apply Noetherian
induction to the complement. Applying this argument to the
intersections of two partitions gives a common refinement within
the subcategory. Similarly the inverse image of a cover can be
refined there. A nonempty intersection contains a nonempty smooth
affine piece, so disjointness is detected in the subcategory.
It follows that we have a full subassembler. Every cut preserves
the two dimension bounds. The d\'evissage theorem
\cite[Theorem~B]{ZakAsm} therefore applies both to the unrestricted
assembler and to every bounded one. All comparison maps are
induced by the same inclusion.
\end{proof}

\paragraph{Operations and markings.}
Composition with a base map preserves the source of a trace.
An arbitrary fiber product, on the other hand, can be singular.
For pullbacks and products we use the operations on the relative
assemblers through Theorem~\ref{thm:tracespectrum}. Concretely,
one forms the reduced product of the represented varieties and
cuts it into smooth affine pieces. The cover of the product and
all its refinements give the comparisons in the list construction.
This also describes the operation if the base itself is given by
smooth affine strata, by Lemma~\ref{lem:spectralpartition}.

For a cylinder \(A\) in a smooth \(X\), retain the jet indices and
the traces of smooth affine pieces of \(\pi_n(A)\) with their
inclusions in the ambient jet schemes. Alternatively, in the known
ambient tower the maps \(\rho_F\) of Theorem~\ref{thm:reconstruct}
recover the constructible conditions by Lemma~\ref{lem:skyscraper}.
To recover maps between towers we retain their maps on charts and
the incidences, as in Proposition~\ref{prop:marked}. On smooth affine
pieces the direct image along truncation takes a graph to the graph
of its truncation. The represented map therefore recovers the
geometric projection, along which we can now pull back relative
families. The direction of this pullback is opposite to that of the
cochain transition in \eqref{eq:integralstage}.

The full system of traces with relative families recovers the
coefficient spectra and their operations. An individual marked
cylinder specifies an input to this system. Forgetting the numbering
even of a traced tower loses the normalization, as shown by
Proposition~\ref{prop:shift}.

\subsection{The spectrum of values and its filtration}\label{sec:values}

Write \(\operatorname{Var}_k^{\le a}\) for the full subassembler
of varieties of dimension at most \(a\). For \(a<0\) only the empty
variety occurs. Our target before completion is the localization of
the scissors spectrum at the affine line. We equip it with the
descending filtration
\begin{equation}\label{eq:spectralfiltration}
 F^p K(\operatorname{Var}_k)[\mathbb{L}^{-1}]
   =\operatorname*{colim}_{j\ge0}
           K(\operatorname{Var}_k^{\le j-p}),\qquad p\in\mathbb{Z} .
\end{equation}
At each step the functor takes the product with \(\mathbb{A}^1\).
The map to \(K(\operatorname{Var}_k)[\mathbb{L}^{-1}]\) at stage
\(j\) sends \(P\) to \([P]\mathbb{L}^{-j}\). Here and below a
bracket in a formula for spectra specifies a point of the infinite
loop space. We use the same formula on lists and on their covering
diagrams. We pass to components explicitly when calculating in a group.

A filtration in spectra consists of maps, which need not induce
injections on homotopy groups. We always take a quotient by a
filtration map to mean its cofiber. In particular,
\begin{equation}\label{eq:spectralcompletion}
 \widehat{K(\operatorname{Var}_k)[\mathbb{L}^{-1}]}
  =\lim_{p\ge1}\bigl(K(\operatorname{Var}_k)[\mathbb{L}^{-1}]/F^p\bigr).
\end{equation}
All limits and colimits of spectra are derived. The index \(p\)
will be called the precision. For bounded inputs we first integrate
into the completion of \(F^0\) and then use the canonical map to
\eqref{eq:spectralcompletion}. This distinction matters for products.
An arbitrary positive-dimensional variety can take a class out of
\(F^p\) by multiplication.

\paragraph{Complete filtered spectra.}
For a descending sequence \(F^\bullet M\) indexed by \(p\ge0\)
put
\[
 F^p\widehat M=\lim_{q>p}\operatorname{cofib}(F^qM\to F^pM).
\]
It is complete in the sense that \(\lim_p F^p\widehat M=0\).
Indeed the map from \(F^\bullet M\) removes the constant sequence
with value \(\lim_q F^q M\) by a cofiber. Maps from a constant
sequence into a complete one form a contractible space. Consequently
completion is left adjoint to the inclusion of complete sequences
\cite[\S2]{GP}. In particular, a map inducing equivalences at every
precision induces an equivalence on completions. The coproduct in
complete filtered spectra is the completion of the ordinary
coproduct. We denote it by \(\widehat{\bigoplus}\). These statements
concern mapping spaces, so they apply also to families of homotopies.

\subsection{Bounded families at a numbered level}\label{sec:spectralbounded}

Let \(X\) be smooth of pure dimension \(d\), put \(D_X(n)=(n+1)d\)
and take a constructible \(T\subseteq J_n(X)\). We always compute
the dimension bound relative to the ambient jet scheme, even if
\(T\) has smaller dimension. For \(p,j\ge0\) use the full
subassembler
\[
 \operatorname{Var}_{/T}^{\mathrm{bounded}}(X,n;j,p)
   \ \subseteq\ \operatorname{Var}/T
\]
of \(P\to T\) satisfying the two conditions
\begin{equation}\label{eq:spectralbounds}
 \dim P_t\le j\quad\text{for all geometric }t,\qquad
 \dim P-j-D_X(n)\le-p .
\end{equation}
For constructible bases the notation means the product over any
finite locally closed partition, as in Lemma~\ref{lem:spectralpartition}.
Both bounds are stable under taking locally closed pieces. Define
\begin{equation}\label{eq:spectrallevel}
 F^p\operatorname{Dens}^K_n(X;T)
 =
 \operatorname*{colim}_{j\ge0}
 K\bigl(\operatorname{Var}_{/T}^{\mathrm{bounded}}(X,n;j,p)\bigr).
\end{equation}
Increasing \(j\) takes the product with the affine line. Omitting
\(T\) means using all of \(J_n(X)\). At \(p=0\) the second bound
is automatic. Write \(\langle P\to T,j\rangle\) for the point
represented at stage \(j\). In \eqref{eq:spectrallevel} we stabilize
by a specified product. An arbitrary torsor projection is a map of
varieties and does not supply a covering arrow in the assembler.

For a cylinder \(A\) defined at level \(N\), use the filtration
\begin{equation}\label{eq:spectraldensity}
 F^p\operatorname{Dens}^K(X;A)=
   \operatorname*{colim}_{n\ge N}
           F^p\operatorname{Dens}^K_n(X;\pi_n(A)).
\end{equation}
Transition maps pull back along truncation. Each new coefficient
adds \(d\) to the dimension of a nonempty family and preserves the
fiber bound. Thus the two inequalities are preserved. Changing
\(N\) to a later defining level is cofinal. We write
\(\widehat{\operatorname{Dens}^K(X;A)}\) for its completion and
\(\widehat{\operatorname{Dens}^K(X)}\) for the case of the full
arc space. In particular the completion takes place after the
colimit over levels.

\begin{lemma}[Small supports]\label{lem:spectralsmall}
Restriction to a finite cylinder partition splits
\eqref{eq:spectraldensity} as the product of the corresponding
filtered spectra, with inverse given by extension by zero and sum.
If \(c_X(A)\ge p\), the quotient of its density spectrum at
precision \(p\) is zero.
\end{lemma}
\begin{proof}
Pass to a common defining level and apply
Lemma~\ref{lem:spectralpartition}. If \(c_X(A)\ge p\), then
\(\dim P\le j+\dim\pi_n(A)\le j+D_X(n)-p\).
The two assemblers defining \(F^p\) and \(F^0\) are identical at
each stage. This gives vanishing of the entire cofiber.
\end{proof}

At level \(n\) the total integral is induced by the functor which
forgets \(T\) and increases the denominator by \(D_X(n)\),
\begin{equation}\label{eq:stageK}
 \begin{aligned}
 \int^K_{X,n;T}\colon
 F^p\operatorname{Dens}^K_n(X;T)
   &\longrightarrow F^pK(\operatorname{Var}_k)[\mathbb{L}^{-1}],\\
 \langle P\to T,j\rangle
   &\longmapsto [P]\mathbb{L}^{-j-D_X(n)}.
 \end{aligned}
\end{equation}
The map exists on spectra by \eqref{eq:spectralbounds} and
composition of structure maps. To pass to the colimit in
\eqref{eq:spectraldensity} we need comparison paths for the
successive affine torsors. The comparison must persist when
those torsors occur in longer diagrams with the Jacobian
translations of Section~\ref{sec:local}.

\subsection{A relative coefficient acting on densities}\label{sec:fiberspectral}

We use a different filtration for this purpose. For every variety
\(T\) and \(p\ge0\) put
\begin{equation}\label{eq:uniformK}
 F^p K^{\mathrm{fib}}(\operatorname{Var}/T)
  =\operatorname*{colim}_{j\ge0}
        K(\operatorname{Var}^{\mathrm{fib}\le j-p}_{/T}),
\end{equation}
where every geometric fiber must have dimension at most \(j-p\).
The empty family is allowed for every bound. The transition is
again product with the affine line. Write
\(\widehat K^{\mathrm{fib}}(\operatorname{Var}/T)\) for the completion
of this bounded spectrum. This construction is contravariant in
all base maps. The absolute dimension condition in
\eqref{eq:spectralbounds} would not have this property.

\begin{lemma}[Actions and normalized transfers]\label{lem:uniformaction}
The spectrum \(\widehat K^{\mathrm{fib}}(\operatorname{Var}/T)\)
is a commutative ring spectrum. For \(T\subseteq J_n(X)\) it acts
on the completed filtered densities of \eqref{eq:spectrallevel}.
If \(f:V\to T\) has geometric fibers of dimension at most \(r\),
there is a filtration-preserving normalized transfer
\[
 f_!^{[r]}:\widehat K^{\mathrm{fib}}(\operatorname{Var}/V)
           \longrightarrow\widehat K^{\mathrm{fib}}(\operatorname{Var}/T),
 \qquad
 \langle P\to V,j\rangle\longmapsto\langle P\to T,j+r\rangle .
\]
These transfers satisfy base change, composition with addition of
the bounds, and the projection formula, coherently.
\end{lemma}

\begin{proof}
The product over \(T\) adds the two denominator indices. A
uniform fiber deficit of \(p\) multiplied by one of \(q\) gives
a deficit of at least \(p+q\). For \(P\to T\) of absolute bound
\(-q\) at index \(j\) and \(Q\to T\) of fiber bound \(l-p\),
\[
 \dim(P\times_T Q)-(j+l)-D_X(n)
      \le \dim P-j-D_X(n)-p\le -q-p .
\]
This proves the module estimate. Multiplication of two bounded
densities preserves either individual deficit, since the other
factor has the corresponding fiber bound at precision zero.
We make no additive assertion about two absolute deficits.

Here are details of the spectrum structures in these estimates.
Before stabilization retain the nonnegative grading by the allowed
denominator \(j\). Products of lists are multilinear under
concatenation and take grades \(j,l\) to grade \(j+l\). Their
associativity, unit and permutation maps are those of the products
of families. Applying the multiplicative scissors construction
\cite{ZakMult} with the grading retained gives the graded
commutative algebra and graded modules. Equivalently use the
assembler of graded lists, whose covers preserve the grade of each
entry, and separate the summands by grade. At every finite
collection of grades the list construction splits as a product,
so this description gives exactly the stated components.

Localize homogeneously at the affine line in grade one and take
degree zero. The degree-zero part of the localization of a graded
module is the telescope of its components along multiplication by
that line. Indeed the telescope in all degrees makes multiplication
by the line invertible, and mapping it to a module where the line
already acts invertibly has the universal property of localization
\cite[\S7.2.3]{HA}. This gives precisely the transition in
\eqref{eq:uniformK} and \eqref{eq:spectrallevel}. In particular we
keep the permutation isomorphisms when passing to the telescope.
Increasing \(j\) by \(a\) with \emph{unchanged} \(P\) is a different
operation. It multiplies by the \(a\)-th power of
\[
 \ell=\langle\operatorname{Spec}k,1\rangle ,
\]
the point in grade one divided by the affine line. It raises the
deficit by \(a\). Its image in the unrestricted localization is
\(\mathbb{L}^{-1}\).

For clarity, at a fixed precision the product on cofibers can be
constructed on the arrows \(F^p\to F^0\). In a product cube every
vertex having at least one \(F^p\) input maps to \(F^p\) in the
output. These are maps of the same diagrams of lists, also for
the module action. Taking the cofiber from the colimit of those
vertices to the final vertex gives the product of the cofibers,
since smash product preserves colimits separately. The same
description for all arities and their substitutions proves
coherence, including in \(p\). Taking limits gives the completed
structures. For the action on \(F^q\) of the completed module one
uses \(F^q/F^{q+p}\) in the same construction.

Finally \(\dim P_t\le r+\sup_{v\in V_t}\dim P_v\) gives the transfer.
It is homogeneous of degree \(r\) before division by the affine line
to that power. Base change and the projection formula are the
identifications of families above, now with the indicated grades.
Composition uses the literal sum of the indices. They therefore
pass to the telescopes, cofibers and limits with all coherences.
\end{proof}

\section{Coherent normalization of affine flags}\label{sec:affineflags}

An affine bundle of rank \(r\) has relative class \(\mathbb{L}^r\).
In a spectrum this equality of components gives the existence of
a path. To integrate on a tower we need paths compatible with
changes of coordinates, triangles of projections, and every longer
string. We construct them over variable bases, before choosing any
strata in a jet space.

\subsection{Flags, frames and their normalized classes}

An affine bundle here means a torsor under a vector bundle, with
its affine structure specified. For a tuple of nonnegative integers
\(\mathbf{r}=(r_1,\ldots,r_m)\), an affine flag of type \(\mathbf{r}\)
over \(T\) is a diagram
\begin{equation}\label{eq:flag}
 T=V_0\xleftarrow{f_1}V_1\xleftarrow{f_2}\cdots
               \xleftarrow{f_m}V_m
\end{equation}
of affine bundles over \(T\) in which every arrow is affine over
\(T\), with surjective linear part and relative rank \(r_i\).
For each \(i\) the rank of \(V_i\) over \(T\) is
\(s_i=r_1+\cdots+r_i\). The standard flag has \(V_i=\mathbb{A}^{s_i}\)
and drops the last block of coordinates at each step. For \(m=0\)
there is just the base.

Deleting an interior vertex of \eqref{eq:flag} adds consecutive
ranks. Deleting \(V_0\) gives the tail flag over \(V_1\), with
translations the kernels of the linear maps to the first
translation bundle. Inserting an identity inserts a zero block.
The canonical identifications for repeated deletions agree by
the universal properties of composition and kernels.

Let \(\operatorname{Fr}(V_\bullet/T)\to T\) be the scheme of
isomorphisms from the standard flag over \(T\) to the given flag.
It is locally trivial. In fact a local origin in \(V_m\) gives
origins at all earlier stages. Local splittings and bases for the
successive kernels then give adapted coordinates. The automorphism
group \(G_{\mathbf{r}}\) of the standard flag is the semidirect
product of translations in \(\mathbb{A}^{s_m}\) and the linear group
preserving the flag of kernels. With the ordered blocks above,
the latter consists of block triangular matrices whose diagonal
blocks are invertible.

\begin{lemma}[Invertibility of the frame class]\label{lem:frameunit}
Let \(q:\operatorname{Fr}(V_\bullet/T)\to T\) and
\(a=\dim G_{\mathbf{r}}\). The point
\(q_!^{[a]}1\) is a unit in
\(\widehat K^{\mathrm{fib}}(\operatorname{Var}/T)\). On components
its class is the pullback of
\[
 [G_{\mathbf{r}}]\mathbb{L}^{-a}
       =\prod_{i=1}^m\prod_{j=1}^{r_i}(1-\mathbb{L}^{-j}).
\]
\end{lemma}

\begin{proof}
The translations and free off-diagonal entries are affine spaces.
Choosing successive independent columns computes the remaining
factors. These cuts occur inside the given dimension bound.
Alternatively \(G_{\mathbf{r}}\) is open dense in the affine space
of dimension \(a\) obtained by allowing all diagonal blocks.
The complement has dimension at most \(a-1\). Partition \(T\) by
local trivializations. Scissors at denominator \(a\) and
Lemma~\ref{lem:spectralpartition} show that \(1-q_!^{[a]}1\) has
a representative in uniform deficit one. Its \(p\)-th power is
zero on components at precision \(p\), by Lemma~\ref{lem:uniformaction}.
Hence the point is a unit at every precision. Units in a limit of
commutative ring spectra are detected at the vertices, since the
spaces of inverse data for units are contractible. This proves the
assertion without taking a limit of chosen identities in \(K_0\).
\end{proof}

\subsection{Natural operations on flags}

Let \(\operatorname{Flag}_{\mathbf{r}}\) be the category of the flags
\eqref{eq:flag} over all varieties \(T\). An arrow over \(T'\to T\)
identifies the source flag with the pullback of the target flag by
affine isomorphisms. One can use a small skeleton in a fixed universe.
Set
\[
 \operatorname{Op}_{\mathbf{r}}
  =\lim_{(T,V_\bullet)\in\operatorname{Flag}_{\mathbf{r}}^{\mathrm{op}}}
            \widehat K^{\mathrm{fib}}(\operatorname{Var}/T).
\]
Thus a point is an assignment of coefficients to flags with
compatibilities for all Cartesian arrows. The limit includes the
action of each flag automorphism. For the empty tuple evaluation
at the point identifies this spectrum with the coefficient over \(k\).

\begin{lemma}[Evaluation on the standard flag]\label{lem:flagevaluation}
Evaluation induces an equivalence of spectra
\begin{equation}\label{eq:flagevaluation}
 \operatorname{Op}_{\mathbf{r}}
     \xrightarrow{\ \simeq\ }\widehat K^{\mathrm{fib}}(\operatorname{Var}/k).
\end{equation}
Its inverse pulls a coefficient back to each base.
\end{lemma}

\begin{proof}
Write \(u\) for constant extension by pullback and \(v\) for evaluation.
We have \(vu\simeq\operatorname{id}\). Consider the endofunctor on
flags which replaces \((T,V_\bullet)\) by its pullback to
\(\operatorname{Fr}(V_\bullet/T)\). It has natural arrows both to
the original flag and to the constant standard flag. The second
arrow uses the tautological adapted frame. These are natural
transformations on the category of flags, since adapted frames
commute with base change.

Let \(q\) and \(a\) be as in Lemma~\ref{lem:frameunit}. Applying
the two cone maps of a natural operation \(x\) to these arrows
gives a homotopy
\[
 q^*x(T,V_\bullet)\simeq q^*(uvx)(T,V_\bullet).
\]
More precisely these are two maps from \(\operatorname{Op}_{\mathbf{r}}\)
to the limit of the coefficient spectra over the frame schemes.
The natural transformations give a homotopy of those maps.
Normalized transfer along \(q\) defines a map out of that limit back
to \(\operatorname{Op}_{\mathbf{r}}\), by Cartesian base change.
By the projection formula the composite with pullback is
multiplication by the natural section with components \(q_!^{[a]}1\).
This multiplication is an equivalence objectwise and hence on
the limit. Cancelling it proves \(uv\simeq\operatorname{id}\).
\end{proof}

\paragraph{Symmetric powers of the normalization factors.}
Composing transfers along a flag uses ordered powers of the
affine line. In the projection formula below a transfer on a
coefficient and a shift on a density can occur on different
inputs. We give the comparisons for interchanging these powers,
including their compatibility with further products.

Retain all the integer grades in the homogeneous localization of
Lemma~\ref{lem:uniformaction}. Write \(R_d(T)\) for the complete
filtered spectrum obtained in grade \(d\). Before completion its
filtration term of index \(p\geq0\) is
\[
 \operatorname*{colim}_{j\geq0}
 K\bigl(\operatorname{Var}_{/T}^{\mathrm{fib}\leq j+d-p}\bigr).
\]
Here \(d\) is a grading index, independent of homotopy degree.
In particular \(R_0(T)=\widehat K^{\mathrm{fib}}(\operatorname{Var}/T)\).
When writing \(\Omega^\infty R_d(T)\) we use filtration zero.
Products add grades and filtration indices. The affine line in
grade one defines a point \(\lambda\) over \(k\), which we also
pull back to every \(T\). Multiplication by it identifies
\(R_d(T)\) with \(R_{d+1}(T)\) by the shift of the telescope, in
every filtration term. If \(f:V\to T\) has fiber dimension at most
\(r\), composition of structure maps gives the homogeneous transfer
\[
 f_\natural:R_d(V)\longrightarrow R_{d+r}(T).
\]
It satisfies base change and the projection formula before any
division by \(\lambda\).

We claim that the powers of \(\lambda\) admit a system of
multiplication and permutation comparisons indexed by the
discrete commutative group \(\mathbb{Z}\). Work in presheaves of
spaces on varieties, with the commutative monoids
\[
 B(T)=\coprod_{r\geq0}\operatorname{Vect}_r(T)^{\simeq},
 \qquad
 A(T)=\coprod_{d\in\mathbb{Z}}\Omega^\infty R_d(T).
\]
In \(B\) the rank is specified and constant, and the operation is
direct sum. In \(A\) the operation is multiplication. Sending a
bundle to its total space in its own grade gives a map of
commutative monoids \(B\to A\). Indeed the total space of a
direct sum is the fiber product of the total spaces, with the
same projections under every regrouping and permutation.

Put \(\mathbb{N}=\mathbb{Z}_{\geq0}\), viewed also as a constant
presheaf. For finite \(i,j\), precomposition by rank induces an
equivalence of mapping spaces of presheaves
\[
 \operatorname{Map}(\mathbb{N}^i,A^j)
       \xrightarrow{\ \simeq\ }\operatorname{Map}(B^i,A^j).
\]
To see this, fix an input rank tuple. All output grades are
constant on this tuple. In fact, pullback to the product of the
linear frame torsors gives arrows both to the given tuple and to
the standard tuple over \(k\). For a single output of fixed grade
\(d\), the space of assignments is the limit of
\(\Omega^\infty R_d(T)\) over tuples and their Cartesian
isomorphisms, with transition maps given by pullback.
Evaluation at the standard tuple is an equivalence by the argument
of Lemma~\ref{lem:flagevaluation}. Explicitly, if \(q\) is the
product frame torsor of relative dimension \(b\), the two arrows
identify the pullbacks of an assignment and its constant
extension from the standard tuple. Applying \(q_\natural\) gives
the comparison after multiplication by \(q_\natural 1\) in
grade \(b\). This multiplication is an equivalence. After the
ordered shift back by \(b\) its multiplier is the product of the
normalized general linear group classes of
Lemma~\ref{lem:frameunit}. This cancellation uses only a single
ordered shift. Taking products over the outputs and rank tuples
proves the assertion.

The same precomposition is therefore an equivalence
\[
 \operatorname{Map}_{\mathrm{CMon}}(\mathbb{N},A)
       \xrightarrow{\ \simeq\ }\operatorname{Map}_{\mathrm{CMon}}(B,A).
\]
Indeed, present commutative monoids by their Segal diagrams on
finite pointed sets. The mapping space of diagrams is the end
of the mapping spaces from source values to target values.
On an arrow from a set with \(i\) nonbasepoint elements to one
with \(j\), the comparison is precisely the equivalence above.
Taking the limit proves the assertion, also over the prescribed
grade map by taking fibers.

It follows that the total-space map factors through rank with a
specified identification, uniquely up to contractible choice.
At \(1\) its value is identified with \(\lambda\) by the trivial
line. All the values are homogeneous units, since multiplication
by \(\lambda\) shifts the telescope by an equivalence.
The map therefore extends to the group completion of
\(\mathbb{N}\), namely the discrete group
\(\mathbb{Z}\). Here \(\mathrm{B}\mathbb{N}\simeq S^1\), since the one-object
category is free on one loop. This supplies the claimed symmetric
powers. On forgetting symmetry their ordered products agree with
iteration of the given line, since the associative monoid
\(\mathbb{N}\) is free on \(1\). For inverse powers use the inverse
of the telescope shift with its structure homotopy. The space of
inverse data for this equivalence is contractible. Thus we retain
the given stabilization path on the standard line.

The point family in grade one has fiber dimension zero and hence
lies in filtration one. Its products give symmetric powers in
grade \(a\) and filtration \(a\), by the canonical identifications
of products of point families. Multiplying by \(\lambda^{-a}\)
gives the powers \(\ell^a\) in grade zero and filtration \(a\),
compatibly with the maps to filtration zero. These comparisons
apply also to the actions on the graded density modules.

\subsection{A single system of comparison simplices}\label{sec:flagtotal}

\begin{theorem}[Coherent affine normalization]\label{thm:flagorientation}
For affine bundles \(f:V\to T\) of rank \(r\) there are paths
\begin{equation}\label{eq:orient}
                 1\simeq f_!^{[r]}1
    \quad\text{in }\Omega^\infty\widehat K^{\mathrm{fib}}(\operatorname{Var}/T)
\end{equation}
natural for base change and affine isomorphisms. On each flag
\eqref{eq:flag} these are part of an \(m\)-simplex with vertices
\[
 1,\quad (f_1)_!^{[r_1]}1,\quad
 (f_1 f_2)_!^{[s_2]}1,\quad\ldots,\quad
 (f_1\cdots f_m)_!^{[s_m]}1 .
\]
The face opposite the first vertex is the normalized transfer
of the simplex of the tail. The other faces omit the corresponding
levels. Identities give the degeneracies. With the stabilization
path on the standard affine line specified as below, the space of
lifts of the standard comparison system is contractible.
\end{theorem}

\begin{proof}
Define a cosimplicial spectrum by
\[
 \operatorname{Op}^{m}_{\mathrm{flag}}
        =\prod_{\mathbf{r}\in\mathbb{Z}_{\ge0}^{\,m}}\operatorname{Op}_{\mathbf{r}}.
\]
For \(x\) in degree \(m-1\), define the cofaces at a flag of length
\(m\) by
\[
 \begin{aligned}
 (d^0x)(V_\bullet)
    &=(f_1)_!^{[r_1]}x(V_1\leftarrow\cdots\leftarrow V_m),\\
 (d^ix)(V_\bullet)
    &=x(V_0\leftarrow\cdots\leftarrow\widehat V_i
                 \leftarrow\cdots\leftarrow V_m),\qquad 0<i\le m .
 \end{aligned}
\]
The hat here omits a vertex, with the last arrow omitted when
\(i=m\). Codegeneracies insert identities. The map \(d^0\) is
well defined on the indicated limits by base change. Deleting two
successive initial vertices uses
\[
 (f_1)_!^{[r_1]}(f_2)_!^{[r_2]}
         \simeq(f_1f_2)_!^{[r_1+r_2]} .
\]
All other identities either delete vertices away from the initial
one, insert identities, or restrict the same transfers. The
coherences in Lemma~\ref{lem:uniformaction} thus make this a diagram
on the simplex category. Explicitly, for any increasing selection
of levels one transfers along the composite up to the first
selected level and evaluates on the selected subflag. Repetitions
insert identities. Successive selections have exactly the
comparison for composition of these transfers.

Evaluate on the ordered standard flags. The tail over the first
block is the pullback of the standard tail over the point, by
discarding those first coordinates. Interior deletions concatenate
adjacent blocks. These descriptions agree for every iterated
selection of levels. Thus Lemma~\ref{lem:flagevaluation} identifies
the cosimplicial spectrum degree by degree, and compatibly with
all operators, with the cosimplicial replacement for the action
of the additive monoid \(\mathbb{Z}_{\ge0}\) on
\(\widehat K^{\mathrm{fib}}(\operatorname{Var}/k)\) given by
\[
     a\longmapsto(\mathbb{A}^r\to\operatorname{Spec}k)_!^{[r]}
                     \operatorname{pr}^*a .
\]
For two ranks the action comparison comes from the ordered
identification \(\mathbb{A}^r\times\mathbb{A}^s=\mathbb{A}^{r+s}\).
In particular no equality between a coordinate permutation and
the identity has been imposed.

The one-object category of this monoid is free on one loop.
The limit of its action is the homotopy equalizer of the identity
and the action of \(1\). One can see this directly by resolving the
constant sphere diagram by the cofiber of identity minus shift on
the free diagram on one sphere. At the single object this is the
cofiber of identity minus shift on \(\bigvee_{i\ge0}\mathbb{S}\),
with the fold map to \(\mathbb{S}\). Mapping out of the resolution
gives the asserted equalizer. To choose a point above the unit it
therefore suffices to give the one path
\[
        \langle\operatorname{Spec}k,0\rangle
              \simeq\langle\mathbb{A}^1,1\rangle .
\]
Choose the comparison of consecutive stages in the telescope
\eqref{eq:uniformK}. This gives a point of the standard
totalization. An equivalence of cosimplicial spectra induces an
equivalence of totalizations, so the space of lifts of this point,
with its identification, is contractible.

Taking infinite loop spaces commutes with this limit. In the
simplex description of totalization its points are precisely the
compatible families of simplices stated in the theorem. Equivalently
one can use a fibrant cosimplicial model to read the face conditions
as identities of simplices. This proves the higher assertion.
\end{proof}

For example, on \(T\xleftarrow{f}V\xleftarrow{g}W\) the
two-simplex compares the edge for \(fg\) with the edge for \(f\)
followed by the transfer of the edge for \(g\). For three maps the
four resulting triangles bound the supplied three-simplex. These
fillers come from the same point of the totalization.

\paragraph{Passage to constructible bases.}
We will need to restrict a tail flag to a constructible subset
of its own base. We describe a model in which one can do this
without descending a partition of an intermediate variety to
the first vertex of the flag.

Use constructible sets with maps regular on a finite locally
closed partition, identifying presentations after common
refinement. All pieces are reduced. A piecewise isomorphism is
given by isomorphisms of matched pieces. For a variety \(T\)
send a list over \(T\) to its disjoint union in the groupoid of
constructible families over \(T\) and piecewise isomorphisms
over \(T\). A covering arrow induces such an isomorphism. This
functor induces an equivalence on classifying spaces, also with
any of the dimension bounds of Section~\ref{sec:spectralbounded}.

Indeed, for a family \(Q\) the comma category of lists with a
specified piecewise identification to \(Q\) is nonempty and
cofiltered. There is at most one arrow between two such lists.
The identifications determine the target entry of each nonempty
source entry and the map on geometric points, and the schemes
are reduced. For finitely many lists partition \(Q\) so that its
structure map is regular on each piece and all inverse
identifications carry each piece isomorphically to a locally
closed subpiece of a single entry. This gives a common incoming
list satisfying the bounds. Quillen's Theorem~A
\cite[Tag 02NX]{Kerodon} proves the equivalence.

The functor respects concatenation, so the equivalence passes
to group completion. Pullbacks, products and composition of
structure maps in this model agree with the earlier operations.
One checks the comparisons on partitions where the maps are
regular. Further cuts restrict the same projections, and all
pasting comparisons preserve those projections. For a
constructible \(T\) one uses a partition of \(T\) and
Lemma~\ref{lem:spectralpartition}. In particular a constructible
inclusion has extension by zero, and its pullback along a
piecewise regular map is extension from the inverse image.

A piecewise affine flag has adapted coordinates on a finite
partition of its base. Changes of coordinates must be affine
isomorphisms of flags on the \emph{whole fibers} after refinement
of the base partition. This condition also applies to Cartesian
arrows of flags. Deleting the first vertex treats the first
block of coordinates as parameters on the new base. Its
partition may subsequently be refined there.

The functor of adapted frames over such a base is represented
piecewise by the products of the base pieces with
\(G_{\mathbf{r}}\). Changes of charts act by composition, giving
a constructible frame family compatible with base change.
The tautological frame therefore gives the same two natural
arrows as in Lemma~\ref{lem:flagevaluation}. The proof of that
lemma applies in this category, since the normalized frame
class is a unit on every piece. Restriction from piecewise to
ordinary flags now gives an equivalence on operation spectra
for each rank tuple, by evaluating both at the same standard
flag. Restriction commutes with selection of levels and with
normalized transfers. It is thus an equivalence of the
cosimplicial spectra used in Theorem~\ref{thm:flagorientation}.
On totalizations this extends the specified comparison system
to piecewise flags with contractible choice of lift. In
particular refinement pulls back the entire comparison simplex.

\subsection{Spectral integration on the jet tower}\label{sec:spectralintegral}

Let \(T\subseteq J_n(X)\) and \(V\subseteq J_{n'}(Y)\) be constructible
and let \(f:V\to T\) be piecewise an affine bundle of rank \(r\).
Suppose that the integer
\[
        a=r-D_Y(n')+D_X(n)
\]
is nonnegative. A graded pullback on the bounded densities takes
\(\langle P\to T,j\rangle\) to
\(\langle P\times_T V\to V,j+a\rangle\). Denote it by
\(\ell^a f^*\), with the shift and the pullback taken together
when considering the filtration. It preserves the absolute
bound because
\[
     \dim(P\times_T V)-(j+a)-D_Y(n')
                        =\dim P-j-D_X(n)
\]
for a nonempty family. It respects the fiber bound since \(a\ge0\).
The formula extends by restriction and sum across a partition of
the base.

For \(u\in\Omega^\infty\widehat K^{\mathrm{fib}}(\operatorname{Var}/V)\)
and \(b\) in the density spectrum on \(T\), there is a natural
identification of operations on completed filtered spectra
\begin{equation}\label{eq:spectralprojection}
 \int^K_{Y,n';V} u\cdot(\ell^a f^* b)
        \ \simeq\ \int^K_{X,n;T} (f_!^{[r]}u)\cdot b .
\end{equation}
We verify the compatibility of this identification with
composition. Write \(D_T=D_X(n)\) and \(D_V=D_Y(n')\). Let
\(\mathcal{D}_s(T)\) be the completed grade \(s\) density module,
obtained by replacing \(j\) by \(j+s\) in both bounds of
\eqref{eq:spectralbounds} at telescope stage \(j\). Define
\(\mathcal{D}_s(V)\) in the same way. The action of \(R_l\)
carries grade \(s\) to grade \(s+l\). With the grades retained,
pullback of families and passage to total spaces give maps
\[
 U_f:\mathcal{D}_s(T)\longrightarrow\mathcal{D}_{s+a}(V),
 \qquad
 I_T:\mathcal{D}_s(T)\longrightarrow R_{s+D_T}(k).
\]
The bound for \(U_f\) is the dimension calculation above. The
bound for \(I_T\) is the absolute bound in \eqref{eq:spectralbounds}.
All these maps are linear over the graded scalars from \(k\),
by the projections of the products with an independent family.

For \(u\) of grade \(l\) and \(b\) of grade \(s\) the homogeneous
projection formula is
\[
 I_V(u\cdot U_f b)\simeq I_T((f_\natural u)\cdot b)
       \quad\text{in }R_{l+s+r+D_T}(k).
\]
Indeed, on representatives \(Q\to V\) and \(P\to T\) both
multilinear list functors give \(Q\times_T P\), and
\(a+D_V=r+D_T\). They agree with cuts and with the projections
in all iterated products. The estimates of
Lemma~\ref{lem:uniformaction} give the comparison on the
filtered modules, continuously in both inputs.

On grade-zero inputs the four operations \(U_f,I_V,f_\natural,I_T\)
are normalized by \(\lambda^{-a},\lambda^{-D_V},\lambda^{-r}\)
and \(\lambda^{-D_T}\), respectively. Moving the scalars to
the output leaves the comparisons
\[
 \lambda^{-a}\lambda^{-D_V}
     \simeq\lambda^{-(r+D_T)}
     \simeq\lambda^{-r}\lambda^{-D_T}.
\]
Use the symmetric powers of the normalization factors constructed
above. For example, for a second
arrow \(g:W\to V\) of rank \(r_g\) and a coefficient \(w\) on
\(W\), the intermediate product on \(V\) is
\[
                (\lambda^{-r_g}g_\natural w)
                   \cdot(\lambda^{-a}U_f b).
\]
Normalizing the two inputs in opposite orders uses the
permutation comparison between the two powers displayed here.
For any further subdivision the comparisons are the images of
the regroupings and permutations in the same commutative monoid
map out of \(\mathbb{Z}\). Together with the identifications
preserving the projections of the total spaces, these supply
\eqref{eq:spectralprojection} with all its substitution
compatibilities. Both sides first take values in the completed
bounded absolute spectrum \(R_0(k)\), with its filtration.

It follows that the coefficient simplices of
Theorem~\ref{thm:flagorientation} yield simplices in the mapping
spaces of complete filtered spectra. Namely, send a coefficient
\(v\) on \(T\) to the operation
\[
                       b\longmapsto\int^K_{X,n;T} v\cdot b .
\]
Formula~\eqref{eq:spectralprojection} identifies the first face
with precomposition by the graded pullback. The other faces
compose arrows or forget the final level. In particular the
edge gives
\begin{equation}\label{eq:Kedge}
          \int^K_{X,n;T}
            \simeq \int^K_{Y,n';V}\circ(\ell^a f^*).
\end{equation}

\begin{definition}[Spectral integral]\label{def:spectralintegral}
On the tower defining \eqref{eq:spectraldensity} apply
\eqref{eq:Kedge} to each consecutive truncation. Here \(r=d\),
\(n'=n+1\), and \(a=0\). Thus the maps
\eqref{eq:stageK} form a cone with the prescribed comparison on
each generating edge. We take the induced map
\begin{equation}\label{eq:Kint}
 \int^K_{X;A}:\widehat{\operatorname{Dens}^K(X;A)}
     \longrightarrow\widehat{K(\operatorname{Var}_k)[\mathbb{L}^{-1}]} .
\end{equation}
We omit \(A\) for the whole arc space. The spectral volume
\(\mu_X^K(A)\) is the image of the identity family on \(\pi_n(A)\)
at index zero, or equivalently the integral of its extension by
zero on the whole tower.
\end{definition}

For the cone assertion, the indexing category of the tower is
free on consecutive edges. The telescope description can also
be used directly. Mapping its colimit to a fixed spectrum is
the homotopy equalizer of the identity and the transition shift
on the product of the mapping spectra. The adjacent comparisons
are exactly the paths required there. Completion has the mapping
property described after \eqref{eq:spectralcompletion}. These
arguments also work with a parameter diagram. This will matter
when we take the colimit of a whole string of comparisons in the
next section.

\subsection{Relative spectral integration for smooth maps}

\begin{proposition}[Spectral Fubini]\label{prop:spectralFubini}
A smooth map \(f:X\to S\) of relative dimension \(r\) between
smooth varieties of pure dimensions defines a map
\[
 f_!^K:\widehat{\operatorname{Dens}^K(X)}
                  \longrightarrow\widehat{\operatorname{Dens}^K(S)} .
\]
These maps compose coherently. For \(S=\operatorname{Spec}k\),
composition with the map from bounded coefficients to the
completed localization gives \eqref{eq:Kint}.
\end{proposition}

\begin{proof}
At level \(n\) compose the structural map with \(J_n(f)\) and
raise the index by \((n+1)r\). The fibers of \(J_n(f)\) have
dimension \((n+1)r\) when nonempty, by smooth local coordinates.
The total space is unchanged and
\(D_X(n)-D_S(n)=(n+1)r\). This proves both bounds in
\eqref{eq:spectralbounds}. At a fixed level the operations compose
by addition of indices.

To compare levels \(n\) and \(n+1\), put
\[
 T=J_n(X)\times_{J_n(S)}J_{n+1}(S),\qquad
 \theta:J_{n+1}(X)\longrightarrow T .
\]
For a given lift of the image jet, the possible lifts of the
source jet form a torsor under the pullback of the relative
tangent bundle tensored with \((t^{n+1})/(t^{n+2})\).
This is the square-zero lifting property of smooth maps.
Thus \(\theta\) is an affine bundle of rank \(r\).

For a family \(P\to J_n(X)\), pushing forward and then passing
up one level gives \(P\times_{J_n(X)}T\) over \(J_{n+1}(S)\)
with index \(j+(n+1)r\). The other order pulls this family
back along \(\theta\) and adds \(r\) to that index. To compare
them, multiply the family over \(T\) by the path
\(1\simeq\theta_!^{[r]}1\) before composing to \(J_{n+1}(S)\).
This gives a path of filtered maps. Indeed \(T\to J_{n+1}(S)\)
is a base change of \(J_n(f)\), and a coefficient of uniform
deficit \(p\) lowers the total bound by at least \(p\) as in
Lemma~\ref{lem:uniformaction}. The telescope therefore gives
the indicated map after completion.

For a string \(X_0\to X_1\to\cdots\to X_m\) of smooth maps put
\[
 T_i=J_n(X_0)\times_{J_n(X_i)}J_{n+1}(X_i).
\]
Over \(J_n(X_0)\) these are affine bundles, with arrows
given on differences by the surjective differentials. Hence
\(T_m\leftarrow T_{m-1}\leftarrow\cdots\leftarrow T_0\)
is an affine flag over \(T_m\). The vertex for \(T_i\) represents
the operation of pushing to \(X_i\) at level \(n\), passing
up one level there and then pushing to \(X_m\). Its index is
\[
 j+(n+1)(\dim X_0-\dim X_m)+\dim X_i-\dim X_m .
\]
The last difference is exactly the rank of \(T_i\to T_m\).
Apply Theorem~\ref{thm:flagorientation} to this flag and multiply
as above. Deleting an interior variety composes the differentials.
Deleting \(X_0\) uses pullback of the shorter flag along
\(J_n(X_0)\to J_n(X_1)\), and deleting \(X_m\) uses normalized
transfer along \(T_{m-1}\to T_m\). Base change and the projection
formula identify these faces with precomposition at level \(n\)
and postcomposition at level \(n+1\), respectively. Repetitions
are identity steps. These are the simplices of the space of
natural transformations between the two level diagrams. Indeed
its cosimplicial replacement has one factor for each string,
the space of maps from the level \(n\) spectrum of \(X_0\) to
the level \(n+1\) spectrum of \(X_m\). We index its simplex
in reverse vertex order, from \(T_m\) to \(T_0\), so the two
outer faces are exactly the ones just computed.
The colimit of these diagrams, followed by completion, gives
coherent composition. For the map to the point the comparison
is precisely the one of Definition~\ref{def:spectralintegral}.
\end{proof}

\section{Spectral change of variables and composition}\label{sec:spectralchange}

Let \(\operatorname{BirSm}_k\) be the category of smooth irreducible
varieties over \(k\) with proper birational morphisms. We use the
birational jet lemma of Section~\ref{sec:jets} on each finite tuple
of orders. For completion we need a positive linear bound for
the codimension of large Jacobian orders. Lemma~\ref{lem:familytail},
proved in Chapter~\ref{part:arithmetic} by Weierstrass preparation,
gives this bound over \(S=\operatorname{Spec}k\). Thus the
spectral theorem below is independent of the resolution inputs
of Chapter~\ref{part:fields}.

For \(h:Y\to X\) let \(E_e\) be the cylinder of exact Jacobian
order \(e\) on \(Y\), and let \(S_e=J_\infty(h)(E_e)\). The
Jacobian density is the point
\begin{equation}\label{eq:spectraljacobian}
 \Delta_h^K=\sum_{e\ge0}\ell^e1_{E_e}
       \quad\text{of }\Omega^\infty\widehat{\operatorname{Dens}^K(Y)} .
\end{equation}
Here \(1_{E_e}\) is the identity family extended by zero. Every
term with \(e\ge p\) factors through deficit \(p\). Thus the
finite sums at successive precisions have specified comparisons
coming from the filtration, as detailed below. This convention
sets the contribution of infinite order equal to zero.

\begin{theorem}[Homotopy coherent change of variables]\label{thm:spectralchange}
There is a functor on the nerve of \(\operatorname{BirSm}_k^{\mathrm{op}}\)
with values in complete filtered spectra, given on objects and
arrows by
\[
 \begin{aligned}
 X&\longmapsto\widehat{\operatorname{Dens}^K(X)},\\
 (h:Y\to X)&\longmapsto h^\dagger,\qquad
                 h^\dagger b=\Delta_h^K\cdot h^* b .
 \end{aligned}
\]
The shifted pullback on \(E_e\) takes the two operations together,
as in \eqref{eq:Kedge}. Spectral integration \eqref{eq:Kint}
is a natural transformation from this functor to the constant
functor with value \(\widehat{K(\operatorname{Var}_k)[\mathbb{L}^{-1}]}\).
Here coefficient filtration zero may be taken to be the entire
localized spectrum before completion. In particular
\begin{equation}\label{eq:spectralcov}
                  \int_X^K\simeq \int_Y^K\circ h^\dagger .
\end{equation}
For \(Z\xrightarrow{g}Y\xrightarrow{h}X\) the comparisons
\begin{equation}\label{eq:spectralchain}
 \Delta_{hg}^K\simeq\Delta_g^K\cdot g^*\Delta_h^K,
 \qquad (hg)^\dagger\simeq g^\dagger h^\dagger
\end{equation}
identify the path for \(hg\) with the composite of the paths
for \(h\) and \(g\) by a specified two-simplex. The same assertion
in all degrees holds for arbitrary strings, including identities.
\end{theorem}

We first describe the geometry on which the simplices will be
constructed. The remainder of the proof constructs the functor
and then a point of the totalization expressing naturality.

\subsection{Affine flags of lifts at consecutive jet levels}\label{sec:jetflags}

The jet lemma gives affine fibers for a single map. For composition we
need an affine structure on the entire sequence of lifts, including the
maps between them. We construct it by taking all differences of lifts
in the same square-zero ideal.

Consider a string of proper birational morphisms of smooth irreducible
\(d\)-dimensional varieties
\[
 X_m\xrightarrow{h_m}X_{m-1}\longrightarrow\cdots
       \longrightarrow X_1\xrightarrow{h_1}X_0 .
\]
For \(0\le i\le j\le m\) write \(h_{j,i}:X_j\to X_i\) for the composite,
with \(h_{i,i}\) the identity. Fix finite orders \(e_1,\ldots,e_m\)
and set
\[
 e_{j,i}=\sum_{i<a\le j}e_a,\qquad e=e_{m,0}.
\]
An arc \(\gamma_m\) on \(X_m\) determines
\(\gamma_i=J_\infty(h_{m,i})(\gamma_m)\). Let \(A_m\) be the cylinder
on which \(\operatorname{ord}_{\gamma_i}(\operatorname{Jac}_{h_i})=e_i\)
for every \(1\le i\le m\), and put
\(A_i=J_\infty(h_{m,i})(A_m)\).

\begin{lemma}[Simultaneous order cylinders]\label{lem:jointcylinders}
The \(A_i\) are cylinders. For \(i\le j\) the map \(J_\infty(h_{j,i})\)
restricts to a bijection \(A_j\to A_i\) on scheme points, with full
inverse image \(A_j\). In particular
\[
 c_{X_i}(A_i)=c_{X_j}(A_j)+e_{j,i}.
\]
At each vertex the cylinders for distinct tuples are disjoint.
The complement of their union for \(e<b\) has codimension tending to
infinity with \(b\).
\end{lemma}

\begin{proof}
The determinant chain rule gives order \(e_{j,i}\) for \(h_{j,i}\)
on \(A_j\). Apply the finite-order cylinder argument preceding
Proposition~\ref{prop:distortion} first to
\(h_{m,i}\) on \(A_m\), then to \(h_{j,i}\) on \(A_j\). To see
disjointness at \(X_i\), two top arcs mapping to the same point there
would both lift it with finite order for \(h_{m,i}\). The saturation
and uniqueness assertions there force their equality.

For \(b\ge1\) the complement at \(X_m\) is the contact cylinder
\[
 \{\gamma_m\mid
       \operatorname{ord}_{\gamma_m}(\operatorname{Jac}_{h_{m,0}})\ge b\}.
\]
At every \(X_i\) the complement is contained in the image of this
cylinder, by surjectivity on arc scheme points. Images cannot
decrease codimension, by the jet dimension estimate in
Section~\ref{sec:measure}. The Jacobian of the
single composite \(h_{m,0}\) is a unit over a dense open that
meets every geometric component, since the composite is birational
between smooth irreducible varieties. Lemma~\ref{lem:familytail}
therefore gives the common lower bound \(\lceil b/M\rceil\)
at every vertex, with \(M\) depending only on this composite.
No optimal contact exponent is needed.
\end{proof}

Deleting an intermediate variety adds the two adjacent orders.
For a fixed resulting finite order the finer possibilities form a
finite disjoint partition by the chain rule. Dropping an endpoint
restricts the remaining string to the cylinders at its vertices.
Additional cylinder conditions at any vertices can be pulled to
\(X_m\) and imposed there. The image and saturation assertions
continue to hold for the resulting subcylinders.

\begin{lemma}[Affine flags of jets]\label{lem:jetflags}
Fix a nonempty simultaneous order cylinder. For \(n\ge 2e+3\),
consider the diagram with vertices \(\pi_b(A_i)\) for
\(b=n,n+1\). Its arrows are induced by the \(h_{j,i}\) and
truncation. After a finite partition of \(\pi_n(A_0)\), every chain
in this diagram is an affine flag over its target, piecewise on that
target. The arrow
\[
 \pi_{b'}(A_j)\longrightarrow\pi_b(A_i),
 \qquad j\ge i,\quad b'\ge b,
\]
has relative rank \(e_{j,i}+d(b'-b)\). The affine structures
agree on faces, on the common composites in the squares and under
refinement. The same statements hold for additional fixed cylinder
conditions once \(n\) is sufficiently large.
\end{lemma}

\begin{proof}
\emph{The common lower jets.}
The cylinder \(A_m\) is defined by level \(e\). If there are extra
conditions, let \(M\ge e\) be a common defining level on \(X_m\)
and require also \(n\ge M+e+1\). The image calculation preceding
Proposition~\ref{prop:distortion} shows that level \(n\) defines
every \(A_i\). Thus for \(b\ge n\)
\[
 \pi_b(A_i)=
 J_b(h_{i,0})^{-1}\bigl(\pi_b(A_0)\bigr)
\]
as constructible sets. Indeed every jet on \(X_i\) prolongs to an
arc and the inverse image of \(A_0\) is \(A_i\). All the arrows of
the diagram are surjective on geometric points. One first prolongs
the given jet to the required level and then applies
Lemma~\ref{lem:prolongfield} to the intervening composite. Saturation
puts the result in the prescribed cylinder.

Put \(N=n-e-1\). By Theorem~\ref{thm:jet} all \(n\)-jets above a
given target \(n\)-jet have the same truncation on \(X_i\) through
level \(n-e_{i,0}\), hence through level \(N\). The graph argument
in that theorem makes these common \(N\)-jets regular on a finite
partition of \(\pi_n(A_0)\). Take a common refinement for all \(i\)
and fix one reduced locally closed piece \(T\). The resulting maps
\(u_i:T\to J_N(X_i)\) commute with \(J_N(h_{j,i})\), since they do
so on geometric points of the reduced base.

\emph{The affine equations.}
Over \(T\), let \(V_{i,b}\) be the reduced inverse image of
\(T\) under the map \(J_b(X_i)\to J_n(X_0)\). In particular
\(V_{0,n}=T\). Every such inverse image lies in the space of
prolongations of \(u_i\), since the lower-jet identity holds on
its reduction. The ideal
\[
 I_b=(t^{N+1})/(t^{b+1}),\qquad b\in\{n,n+1\},
\]
has square zero, since \(2(N+1)\ge n+2\). Smoothness makes the
prolongations a torsor under the bundle of derivations along \(u_i\)
with values in \(I_b\), of rank \(d(b-N)\). Maps between
these torsors are affine linear. Their linear parts are the
differentials of the intervening maps followed by reduction of
the ideal. This follows from the rule for the difference of two
ring maps across a square-zero extension.

On the prolongation torsor of \(u_i\), impose the affine equation
that its image in \(J_n(X_0)\) be the given jet on \(T\). In
the linear part, reduction from \(I_b\) to \(I_n\) contributes
\(d(b-n)\) kernel dimensions. Identifying \(I_n\) with the
length-\((e+1)\) disk module by multiplication by \(t^{N+1}\),
the remaining kernel has dimension
\[
 \sum_a\min(e+1,\lambda_a)=e_{i,0},
\]
where the \(\lambda_a\) are the Smith exponents of \(dh_{i,0}\)
along any arc lifting the point. This uses \(e_{i,0}\le e\).
Thus the linear part has constant rank on \(T\). Its image and
kernel are vector bundles. The prescribed section belongs to the
affine image on every geometric fiber by surjectivity, hence belongs
to it over the reduced base. The solution is consequently a torsor
of rank \(e_{i,0}+d(b-n)\). It is reduced and has exactly the
points of \(V_{i,b}\), so identifies with it.

All arrows between these solution torsors are affine over \(T\)
and surjective on geometric fibers. Their linear parts are therefore
surjections of vector bundles. Subtracting the two ranks gives
\(e_{j,i}+d(b'-b)\). In particular both routes around a
square have the same affine composite, induced by the actual jet
map and truncation.

\emph{Compatibility on faces.}
Forgetting an intermediate vertex composes the maps of derivations
by the chain rule. If the target becomes \(V_{i,b}\), the
remaining spaces are affine over it with translations given by the
kernels of the maps to the translation bundle of \(V_{i,b}\).
One must check that computing these bundles afresh for the shorter
string gives the same actions. Locally on its target, both
calculations take differences of the same lifts. The allowed ideals
of differences are nested powers of \(t\). Agreement of the lifts
through the larger of the two lower levels puts every difference
in the smaller ideal. More precisely the two projections of the
fiber product of the solution torsor with itself over its new
target agree through that level on geometric points and hence as
maps, since this fiber product is smooth over a reduced base.
The inclusion of the smaller ideal into the larger one carries
the difference derivation to that same derivation. Scalar
multiplication and addition of differences therefore coincide.
This identifies the affine structures under every change of lower
level, compatibly with successive inclusions of ideals.

All the constructions restrict under refinement of \(T\). For a
shorter string starting at an intermediate target, compare on a
common partition of that target and pull the partition back along
the remaining arrows. This leaves the fibers of the shorter string
intact. Identity maps give rank-zero steps. These observations cover
all faces and degeneracies, including chains consisting entirely of
maps at a single level.
\end{proof}

\subsection{The diagram of corrected pullbacks}\label{sec:correcteddiagram}

We use two consequences of the order decomposition. The first
expresses the completed density spectrum as a coproduct over
the simultaneous order cylinders. We then use this coproduct
to construct the corrected functor and to keep track of the
initial vertex under every selection of a shorter string.

\begin{lemma}[Completion over simultaneous orders]\label{lem:completedorders}
For the string \(\sigma=(h_1,\ldots,h_m)\) write
\(A_i(\sigma,\mathbf{e})\) for the cylinder of
Lemma~\ref{lem:jointcylinders} associated to the tuple \(\mathbf{e}\).
Extension by zero gives an equivalence of complete filtered spectra
\begin{equation}\label{eq:completedsum}
 \widehat{\bigoplus}_{\mathbf{e}\in\mathbb{Z}_{\ge0}^{\,m}}
   \operatorname{Dens}^K(X_i;A_i(\sigma,\mathbf{e}))
       \xrightarrow{\ \simeq\ }\widehat{\operatorname{Dens}^K(X_i)} .
\end{equation}
It is compatible with refining the cylinder partition, including
the refinements induced by faces of the string.
\end{lemma}

\begin{proof}
At precision \(p\) choose \(b\) such that the complement of
the pieces with \(\sum e_i<b\) has codimension at least \(p\).
This is possible by Lemma~\ref{lem:jointcylinders}. Each remaining
summand and the complement itself have zero quotient by
Lemma~\ref{lem:spectralsmall}. The finite partition by the retained
pieces and the complement gives the equivalence at that precision.
The map in \eqref{eq:completedsum} was defined before making the
cutoff. We have proved it is an equivalence after completion.
All its refinement maps are induced by substitution of the covers
of Lemma~\ref{lem:spectralpartition}. The same reasoning works
after imposing a cylinder at any vertex. For a unit Jacobian no
positive orders occur.
\end{proof}

\begin{proposition}[The weight on a pullback]\label{prop:weightfunctor}
The rule for \(h^\dagger\) in Theorem~\ref{thm:spectralchange}
defines a functor of complete filtered spectra. On a fixed
tuple and on every sufficiently high common level it is given
by the geometric pullbacks with the denominator shifts \(e_i\).
\end{proposition}

\begin{proof}
\emph{Strings with prescribed orders.}
Put \(C=\operatorname{BirSm}_k^{\mathrm{op}}\), so a string
\(\sigma\) of the maps \(h_i\) gives a simplex of the nerve
\(N(C)\) starting at \(X_0\). Let \(S\) be the simplicial set
of pairs \(\alpha=(\sigma,\mathbf{e})\) with one nonnegative
integer on each arrow. Interior faces add neighboring orders,
outer faces drop the corresponding end order, and degeneracies
insert zero. In particular the markings are allowed even when
their order cylinders are empty. A vertex has the empty tuple
and the whole arc space as its cylinder.

For a simplicial set \(L\) write \(\Delta/L\) for its category
of simplices. There are functors
\[
 I=(\Delta/S)^{\mathrm{op}}\xrightarrow{\ u\ }
 J=(\Delta/N(C))^{\mathrm{op}}\xrightarrow{\ v\ } C
\]
forgetting the orders and taking the first vertex, respectively.
An arrow out of a marked \(m\)-simplex \(\alpha\) selects vertices
by an order-preserving map \(\phi:[l]\to[m]\). Its target
\(\beta\) has orders \(e_{\phi(k),\phi(k-1)}\) for \(1\leq k\leq l\).
Thus \(u\) is a discrete opfibration, since a selection has a
unique lift from each marking. The functor \(v\) sends this
selection to the arrow from \(X_0\) to \(X_{\phi(0)}\) in \(C\).

\emph{The diagram at finite levels.}
Put \(N_\alpha=2\sum_i e_i+3\). This bound can only decrease
under a selection. Let \(\mathcal{E}\) be the full subcategory of
\(I\times\mathbb{Z}_{\geq0}\) on pairs \((\alpha,n)\) with
\(n\geq N_\alpha\), the second factor ordered by increasing level.
For \(A_i(\alpha)=A_i(\sigma,\mathbf{e})\) put
\[
 T_{\alpha,n}=\pi_n(A_0(\alpha)),\qquad
 D_{\alpha,n}=
 \widehat{\operatorname{Dens}^K_n(X_0;T_{\alpha,n})}.
\]
The completion here is at the indicated level. All colimits of
these objects will be taken in complete filtered spectra. An
empty cylinder gives the zero object.

For \((\alpha,n)\to(\beta,n')\) with selection \(\phi\), let
\(i=\phi(0)\) and \(a=e_{i,0}\). The corresponding maps of bases
are
\[
 T_{\alpha,n}\xleftarrow{\ f\ }
 V=\pi_{n'}(A_i(\alpha))\xrightarrow{\ j\ }T_{\beta,n'} .
\]
Here \(f\) applies \(J_{n'}(h_{i,0})\) and truncates to level \(n\).
The inclusion \(j\) expresses the order conditions forgotten by
the selection. The map on densities is
\[
                   b\longmapsto j_!(\ell^a f^*b).
\]
The expression in parentheses is the single graded pullback of
Section~\ref{sec:spectralintegral}. At equal levels the rank of
\(f\) is \(a\) by Lemma~\ref{lem:jetflags}. Increasing the level
amounts to further truncation pullbacks on \(X_i\), since
\(A_i(\alpha)\) is already defined at \(n\). Thus the fiber
dimension is \(a+d(n'-n)\) and the required shift is exactly
\(a\). This proves preservation of the filtration also for
arbitrarily long changes of level.

\emph{Composition.}
For a further arrow \((\beta,n')\to(\gamma,n'')\) with selection
\(\psi\), put \(s=\psi(0)\), \(i'=\phi(s)\). Write \(f'\) for
the projection of this second arrow. The square
\[
 \begin{array}{ccc}
 \pi_{n''}(A_{i'}(\alpha))&\hookrightarrow&
                         \pi_{n''}(A_s(\beta))\\
 \big\downarrow &&\big\downarrow{\scriptstyle f'}\\
 \pi_{n'}(A_i(\alpha))&\xrightarrow{\ j\ }&T_{\beta,n'}
 \end{array}
\]
is Cartesian on constructible bases. Indeed prolong a jet in the
upper right to an arc. Its projection belongs to \(A_i(\alpha)\)
exactly when its projected \(n'\)-jet belongs to the lower left,
since \(n'\geq N_\alpha\). By the full inverse image assertion of
Lemma~\ref{lem:jointcylinders} this is equivalent to membership
of the arc in \(A_{i'}(\alpha)\), a condition determined at \(n''\).
This proves the assertion for the square of inclusions. The
square of the two jet maps with truncation itself need not be
Cartesian.

Base change across this inclusion moves the extension by zero
past the next pullback. The shifts add by
\(e_{i,0}+e_{i',i}=e_{i',0}\). For a chain of selections, successive
inverse images give the same subset at the last selected vertex,
and the isomorphisms of pulled-back families preserve every
projection. This proves the pasting identities in the piecewise
model of Section~\ref{sec:flagtotal}. Together with the ordered
products of the shifts these give a diagram \(D\) on \(\mathcal{E}\),
including selections with repetitions. In particular a vertical
arrow is ordinary truncation pullback.

\emph{Forgetting the markings.}
The projection \(\mathcal{E}\to I\) is a cocartesian fibration.
An arrow \(\alpha\to\beta\) transports an allowed level \(n\)
to that same level, since \(N_\beta\leq N_\alpha\). Left Kan
extension of \(D\) along this projection therefore gives the
diagram \(D_\bullet\) on \(I\) with values
\[
 D_\alpha=\operatorname*{colim}_{n\geq N_\alpha}D_{\alpha,n}
      \simeq\widehat{\operatorname{Dens}^K(X_0;A_0(\alpha))}.
\]
Here we used cofinality of the tail and the left adjoint
property of completion following \eqref{eq:spectralcompletion}.
This is the completion of the ordinary level colimit.

Left Kan extension of this last diagram along \(u\) gives at
\(\sigma\) the coproduct of the \(D_{(\sigma,\mathbf{e})}\)
over all markings. Indeed the discrete fiber is final in the
category computing this extension, by unique transport of a
marking along an arrow out of its underlying string.
Lemma~\ref{lem:completedorders} identifies this coproduct by
extension and sum with \(\widehat{\operatorname{Dens}^K(X_0)}\).
For a selection with \(\phi(0)=0\) the maps on the summands are
extensions by zero, and summing before or after them gives the
same map by substitution of partitions. Hence the left Kan
extension inverts all these arrows.

The functor \(v\) exhibits \(C\) as the localization of \(J\)
at these first-vertex-preserving arrows. This is the last-vertex
localization theorem \cite[Tag 01NC]{Kerodon} applied to
\(N(C^{\mathrm{op}})\), reversing the order of vertices and
taking opposites. We obtain a functor on \(C\), with its
identification after restriction to \(J\). To compute its edge
\(X\to Y\) corresponding to \(h:Y\to X\), use the two selections
from the one-simplex to its endpoints. The first gives the
equivalence summing over the \(S_e\). The second pulls back
from \(S_e\) to \(E_e\), increases the index by \(e\), and
extends by zero. Inverting the first equivalence and applying
the second gives exactly \(h^\dagger\).

\emph{The formula at a precision.}
Fix \(p\geq1\). Each order \(e\) is treated on its own tail
\(n\geq2e+3\). For \(e<p\) we may use the common level
\(n\geq2p+3\). On a family of index \(j\) over \(J_n(X)\) the
summand on \(\pi_n(E_e)\) is
\begin{equation}\label{eq:correctedfamily}
 \left\langle
 P\times_{J_n(X)}\pi_n(E_e)\longrightarrow\pi_n(E_e),\ j+e
 \right\rangle .
\end{equation}
For any string the pullback on a tuple of total order \(a\)
still has fiber dimension at most \(j\) over the last jet base
and its index is \(j+a\). Thus if \(a\geq p\) the entire output
has absolute deficit at least \(p\), even for inputs of deficit
zero. For \(0\leq q<p\) the induced map of filtration arrows
\(F^p\to F^q\) then factors through the receiving arrow
\[
                         F^p\xrightarrow{\operatorname{id}}F^p .
\]
The factorization uses the same list functor with the smaller
dimension bound. It commutes with cuts, their substitutions
and subsequent shifted pullbacks. Taking cofibers sends this
diagram of identity arrows to zero objects and supplies the
compatible nullhomotopies. Consequently at precision \(p\)
one sums \eqref{eq:correctedfamily} for \(e<p\) by extension
by zero. The same factorizations compare the formulas at
successive precisions. This calculation describes the functor
already obtained by localization, so no choice of a common
finite level for unbounded orders is required.
\end{proof}

The same computation gives \eqref{eq:spectralchain} for the
density points. On the common partition the product is the
identity family with the sum of the two denominator shifts.
The identification with the direct weight uses
\(\operatorname{Jac}_{hg}=\operatorname{Jac}_g\cdot g^*\operatorname{Jac}_h\)
as ideals of determinants. Every iterated multiplication uses
the same ordered product of identity families. The infinite
sums are compatible with these identifications by the preceding
factorizations through \(F^p\). Ordinary pullback of completed densities, used
in this notation, is made explicit below.

\subsection{The natural transformation in all degrees}\label{sec:allcoherence}

\begin{proof}[Proof of Theorem~\ref{thm:spectralchange}]
\emph{The comparison space.}
Use the diagram \(D\) on \(\mathcal{E}\) of
Proposition~\ref{prop:weightfunctor}. We first take the target
to be \(H=R_0(k)\), the completed bounded absolute spectrum,
and write \(\underline H\) for the constant diagram with that
value. Denote the functor on \(C\) of the proposition by \(F\).
There are natural equivalences
\begin{equation}\label{eq:coneK}
 \begin{aligned}
 \operatorname{Nat}_{C}(F,\underline H)
 &\simeq \operatorname{Nat}_{J}(v^*F,\underline H)\\
 &\simeq \operatorname{Nat}_{I}(D_\bullet,\underline H)\\
 &\simeq \operatorname{Map}_{\mathrm{fil}}
       \left(\operatorname*{colim}_{(\alpha,n)\in\mathcal{E}}
                       D_{\alpha,n},H\right).
 \end{aligned}
\end{equation}
Here \(\operatorname{Nat}\) denotes the space of natural
transformations and the last mapping space is in complete
filtered spectra. The first equivalence is full faithfulness of
restriction along the localization. The other two are the
adjunctions for the left Kan extensions used to construct \(F\)
and the universal property of the colimit.

Let \(I_n\) be the full subcategory of \(I\) on
\(N_\alpha\leq n\). The projection of \(\mathcal{E}\) to the
levels is also a cocartesian fibration, now with fibers \(I_n\)
and transport the inclusions \(I_n\subseteq I_{n+1}\).
Taking its left Kan extension first gives
\[
 \operatorname*{colim}_{(\alpha,n)\in\mathcal{E}}D_{\alpha,n}
    \simeq\operatorname*{colim}_n
          \operatorname*{colim}_{\alpha\in I_n}D_{\alpha,n}.
\]
Thus it suffices to give a cone at each fixed level and a
homotopy to the restriction of the next cone along the vertical
maps. This is the sequential homotopy equalizer of
Definition~\ref{def:spectralintegral}, now applied to the inner
colimits. A cone over \(I_n\times[1]\) supplies the homotopy,
with its two restrictions as endpoints.

\emph{Flags over the first base of a chain.}
Take \(G=I_n\) at level \(n\), or \(G=I_n\times[1]\) at levels
\(n,n+1\), and restrict \(D\) along the indicated functor to
\(\mathcal{E}\). A chain \(z_0\to\cdots\to z_m\) of \(G\) has
\(z_i=(\alpha_i,b_i)\) with base \(T_i=T_{\alpha_i,b_i}\).
Write \(D_{z_i}\) for its density spectrum. For the composite
from \(z_0\) to \(z_i\) write
\[
                 T_0\xleftarrow{f_i}V_i
                         \xrightarrow{j_i}T_i
\]
as in Proposition~\ref{prop:weightfunctor}, with
\(V_0=T_0\) and both maps identities at \(i=0\).
For \(i\leq k\), the piece \(V_k\) maps to \(V_i\) by the
intervening jet projection. In fact, if the arrow from \(z_i\)
to \(z_k\) is represented by
\(T_i\leftarrow W\to T_k\), then
\[
                         V_k\simeq V_i\times_{T_i}W .
\]
This is the Cartesian square for the inclusion \(j_i\) proved
above. It applies to every successive selection.

The \(V_i\) are the levels of the tuple \(\alpha_0\) at the
vertices selected by the initial composites, with levels
\(b_i\) in increasing order, allowing repetitions. Hence
\[
             T_0=V_0\longleftarrow V_1
                  \longleftarrow\cdots\longleftarrow V_m
\]
is a piecewise affine flag over \(T_0\) by
Lemma~\ref{lem:jetflags}. If the first level is \(n+1\) use the
same lemma at that level. Write \(r_i\) for the rank of \(f_i\).
The flag has successive ranks \(r_i-r_{i-1}\) and the initial
composite acts by
\[
 D(z_0\to z_i)(b)=(j_i)_!(\ell^{a_i}f_i^*b),
        \qquad a_i=r_i-d(b_i-b_0).
\]
In particular a purely vertical step has shift zero. On an
empty initial base the source spectrum is zero and the space
of coefficients is contractible.

\emph{The operators on coefficients.}
In degree \(m\) put
\[
 \begin{aligned}
 \mathcal{R}^m_G
   &=\prod_{z_0\to\cdots\to z_m}\Omega^\infty R_0(T_0),\\
 \mathcal{H}^m_G
   &=\prod_{z_0\to\cdots\to z_m}
                  \operatorname{Map}_{\mathrm{fil}}(D_{z_0},H).
 \end{aligned}
\]
The second is the cosimplicial space computing cones on \(D|_G\).
Indeed the simplicial replacement for its colimit has one
summand \(D_{z_0}\) per chain. Mapping the realization to \(H\)
gives this totalization \cite[\S4.2]{HTT}. For a selection
\(\theta:[l]\to[m]\) starting at \(i=\theta(0)\), the operator
takes the entry for the selected chain and precomposes it with
\(D(z_0\to z_i)\).

On \(\mathcal{R}^\bullet_G\) take the entry \(w\) for the same
selected chain and apply
\[
                          (f_i)_!^{[r_i]}j_i^*w .
\]
To check composition, let the next selection start at the
original vertex \(k\geq i\). In the notation for \(W\) above,
pulling the transfer from \(W\) back along \(j_i\) gives the
transfer from \(V_k\) to \(V_i\) by base change. Its rank is
\(r_k-r_i\), so transfer on to \(T_0\) gives exactly the
operator for the composite selection. For any string of
selections the iterated inverse images are identified by
the same projections, and the transfer comparisons are those
of Lemma~\ref{lem:uniformaction}. Repetitions use identity
maps. These operators therefore give a cosimplicial space.

There are maps of cosimplicial spaces
\[
 \Omega^\infty\operatorname{Op}^{\bullet}_{\mathrm{flag}}
       \longrightarrow\mathcal{R}^\bullet_G
       \longrightarrow\mathcal{H}^\bullet_G .
\]
For the first map invert the cosimplicial restriction
equivalence of Section~\ref{sec:flagtotal} and evaluate the
resulting piecewise operations on the flags just constructed. When the selection
starts at \(i\), the flag of the selected chain is based at
\(T_i\). Its pullback along \(j_i\) is the selected tail over
\(V_i\), by the Cartesian identifications above and the
agreement of affine structures in Lemma~\ref{lem:jetflags}.
Thus its coefficient is first restricted along \(j_i\) and
then transferred along \(f_i\), as required. In particular the
partition used on \(T_i\) is pulled back to \(V_i\). No
partition on \(T_0\) inducing that partition is required.

For the second map write \(\int_{T_i}^K\) for the level integral
with the ambient variety and level of \(z_i\). Send \(w\) over
\(T_0\) to \(b\mapsto\int_{T_0}^K w\cdot b\). Compatibility
with a selection starting at \(i\) is the identification
\[
 \int_{T_i}^K w\cdot (j_i)_!(\ell^{a_i} f_i^*b)
       \simeq
 \int_{T_0}^K \big((f_i)_!^{[r_i]}j_i^*w\big)\cdot b .
\]
Indeed extension by zero restricts \(w\) to \(V_i\), and
\eqref{eq:spectralprojection} applies there. For successive
selections the same base change for the inclusions and the
substitution compatibilities of \eqref{eq:spectralprojection}
give the comparison for the composite. This verifies the
operators in all degrees.

\emph{Passage to the tower.}
The point of the flag totalization in
Theorem~\ref{thm:flagorientation} now gives a cone for each
\(G\). The construction restricts along the two ends of
\(I_n\times[1]\). At the lower end one gets the level \(n\)
cone, and at the upper end the restriction of the level \(n+1\)
cone. The agreement at the upper end uses the independence of
the lower jets in Lemma~\ref{lem:jetflags}. Thus the adjacent
comparisons hold as homotopies of the entire cones. No affine
structure on a projection through an arbitrarily long interval
of levels is needed.

The sequential comparison and \eqref{eq:coneK} give a natural
transformation with target \(H\). On the empty string at \(X\)
the level maps and vertical comparisons are precisely those of
Definition~\ref{def:spectralintegral} before passage to the
unrestricted target. For a one-simplex the selections to its
two endpoints give the integral on the pieces \(S_e\) and the
integral of the shifted pullback on \(E_e\). Summing by
\eqref{eq:completedsum} and mapping \(H\) to the unrestricted
completion gives \eqref{eq:spectralcov}. The triangles for
\eqref{eq:spectralchain} and the higher comparisons come from
the same cone.
\end{proof}

\subsection{Ordinary pullback, the inverse and velocities}

\begin{corollary}\label{cor:Kspectralinverse}
Ordinary pullback induces an equivalence of the underlying completed
spectra
\[
 h^*:\widehat{\operatorname{Dens}^K(X)}
       \xrightarrow{\ \simeq\ }\widehat{\operatorname{Dens}^K(Y)} .
\]
It is continuous for the filtrations. Writing \(Q_h^K\) for its
inverse, there are coherent comparisons
\[
        Q_{hg}^K\simeq Q_h^K Q_g^K,\qquad
        \int_X^K Q_h^K(a)\simeq\int_Y^K a\cdot\Delta_h^K .
\]
\end{corollary}

\begin{proof}
On one order piece ordinary pullback increases virtual dimension
by \(e\). For a source family at level \(N\), the lower lift on the
target at level \(n\ge\max(2e,N+e)\) gives a piecewise map
\(\pi_n(S_e)\to\pi_N(E_e)\). Pull back the family along this map.
After pulling it further to \(\pi_n(E_e)\) one obtains its ordinary
truncation pullback. In the other order the two geometric maps
also compose to truncation. These statements hold on arrows of
lists by the same identities of projections. The inverse therefore
decreases the bound by \(e\). The two shifts in the precision
indices are cofinal on each piece.

By Lemma~\ref{lem:completedorders} the completed sums here are
also products of the completed order spectra. Indeed at every
precision all but finitely many factors have zero quotient.
For ordinary pullback at a fixed output precision one need only
choose input precision larger by the greatest order in those
finitely many factors. This proves continuity and the equivalence.
On common tuples the unshifted pullbacks compose by the fiber
product identities, and these comparison diagrams commute with
the cofinal changes of precision. Hence the equivalences compose
coherently. Inversion with its inverse data in an infinity category
has contractible choice, giving the comparison for \(Q_h^K\).
Precomposing \eqref{eq:spectralcov} with the inverse and using its
counit gives the last formula, with the corresponding coherences.
\end{proof}

\begin{proposition}[The velocity presentation]\label{prop:Kvelocity}
Let \(L_n=\operatorname{im}(dJ_n(h))\) as a family over \(J_n(Y)\)
on its rank strata. At precision \(p\), for \(n\ge 2p+3\) the
point
\[
                  \langle L_n\to J_n(Y),D_Y(n)\rangle
\]
represents \(\Delta_h^K\). These comparisons can be taken coherently
with the tower and with the product formula \eqref{eq:spectralchain}.
\end{proposition}

\begin{proof}
On a stratum of corank \(q\), the bundle has rank \(D_Y(n)-q\).
At \(q\ge p\) it gives a family of deficit at least \(p\).
For \(q<p\), Smith form identifies this stratum with order
\(e=q\). Apply \eqref{eq:orient} to the bundle and multiply by
\(\ell^e\). Its denominator becomes \(D_Y(n)\), yielding the
specified path to the velocity presentation from
\(\ell^e1_{E_e}\). For a higher level the velocity bundle
surjects onto the pullback of the lower one, by lifting a
tangent vector and applying the differential. On a fixed
finite-order stratum these are surjections of vector bundles
with ranks differing by \(d\) per level. Hence the comparisons
through successive levels agree with direct normalization by
the simplices for their flags.

For composition, transport the multiplicative comparisons of
\eqref{eq:spectralchain} along these paths. Explicitly, for a
string, the product of the pulled-back paths identifies the
product of its velocity presentations with the product of the
order weights. Apply the order comparison and then the path to
the velocity presentation of the composite. For a subdivision
the paths on intermediate presentations occur with their
inverses. This is transport of a coherent diagram along
objectwise equivalences, with the inverse data taken in the
space of points. It supplies the higher comparisons for these
presentations without choosing splittings of the bundles in
Theorem~\ref{thm:chain}. The restrictions to higher precision
agree by the same rank calculation and the deletion of small
summands. This proves the assertion at every precision.
\end{proof}

\begin{example}[An order-one contribution]\label{ex:spectralplane}
In the chart \((u,v)\mapsto (x,y)=(u,uv)\) of the plane blowup,
take the cylinder \(x_0=y_0=0,\ x_1\ne0\). The equations for a
lift determine \(v_0,\ldots,v_{n-1}\) and leave \(v_n\) free.
The correction multiplies by \(\ell\). Over this cylinder, pulling
back an arbitrary family and then forgetting the lift takes the
product with \(\mathbb{A}^1\). The edge in
\eqref{eq:spectralcov} is therefore the stabilization path on
that family. For two successive blowups in the example following
Theorem~\ref{thm:chain}, the two free directions can carry a
nonsplit \(t\)-action. The comparison triangle comes from the
flag of lifts and uses no \(k[t]\)-linear splitting.
\end{example}

\section{The two reconstruction theorems}\label{sec:spectralcomparison}

There are two passages from the compactly supported cochains
to ordinary volume. The construction in Section~\ref{sec:recovery}
takes geometric classes directly. We now compare it with the
construction through spectra. We keep the precision diagrams
throughout, since passage to components need not commute with a
homotopy inverse limit.

\subsection{From categorical integration to spectral integration}

\begin{theorem}[Reconstruction of the spectral integral]\label{thm:cattoK}
Over a perfect field, retain the smooth affine traces over
\(\mathrm{EKGL}_k\), their maps on trivialized unit fibers and the
relative structural maps of the families. For a smooth ambient
variety retain the numbered jet diagram, its chart incidences and
the cylinder markings of Theorem~\ref{thm:reconstruct}. For a
diagram of maps retain the corresponding maps on charts.

These data determine the filtered scissors coefficient spectrum,
the bounded spectral densities, and the spectral integral
\eqref{eq:Kint}. With the stabilization of the affine line as in
Theorem~\ref{thm:flagorientation}, they recover the natural
transformation of Theorem~\ref{thm:spectralchange} under its
hypotheses. In particular, if \(A\) is defined at \(n\) and
\(\pi_n(A)=\coprod_i W_i\) is a smooth affine partition, the spectral
volume is represented by the point
\begin{equation}\label{eq:catKvolume}
 \mu_X^K(A)\simeq
  \mathbb{L}^{-(n+1)d}\sum_i
        [\operatorname{fib}_1(\epsilon_{W_i})] .
\end{equation}
Brackets on a represented functor refer to its representing
variety in the scissors construction.
\end{theorem}

\begin{proof}
The marked trace of each piece is the arrow
\(\mathrm{EKGL}_{c,k}(W_i)\to\mathrm{EKGL}_k\).
Lemma~\ref{lem:unit} gives the pieces, their morphisms and hence
their products with \(\mathbb{A}^1\) by Yoneda. Alternatively
Lemma~\ref{lem:skyscraper} recovers the constructible support in the
specified ambient jet scheme, on which one then takes a smooth
affine partition. In both cases the index is part of the datum.
Theorem~\ref{thm:tracespectrum} applied with the total bounds
\(j-p\) reconstructs \eqref{eq:spectralfiltration}, and with
both bounds in \eqref{eq:spectralbounds} it reconstructs every
term of \eqref{eq:spectrallevel}. All these equivalences use the
same inclusions of assemblers. Products and maps of relative
families are recovered as explained after that theorem.
The specified line, its products and the inclusions of the
dimension bounds give the telescope and its structure paths.
The numbered maps supply truncation pullbacks and the
identifications of the ambient dimensions. Forgetting the
structural map with the index change in \eqref{eq:stageK} is
therefore recovered as a map on lists.

For the coherence data, one reconstructs the varieties and
geometric maps of the flags, including their affine structures.
Indeed on the recovered charts the square-zero differences in
Lemma~\ref{lem:jetflags} are derivations of the represented
coordinate rings. Thus the schemes of adapted frames and the
base changes used to construct \eqref{eq:flagevaluation} are
determined. The operation spectrum for each flag is recovered
by the same relative scissors construction. Given the standard
path, Theorem~\ref{thm:flagorientation} recovers the comparison
system with contractible choice of lift. The constructions by
cones, refinements and completion in
Section~\ref{sec:allcoherence} now give the stated natural
transformation. On the identity family, restriction to the
\(W_i\) gives their list and the cover to \(\pi_n(A)\). Applying
\eqref{eq:stageK} gives \eqref{eq:catKvolume}, with the paths
for further subdivisions supplied by cover composition.
\end{proof}

The theorem reconstructs an integration theory from a system
of marked cochains and operations. It does not assert that the
single unmarked object \(\mu_{X,\infty}^{\mathrm{cat}}(A)\)
determines its spectral volume. Even its classical volume would
then be recoverable, contradicting Proposition~\ref{prop:shift}.

\subsection{From spectral integration to classical integration}

\begin{theorem}[Reconstruction at each precision]\label{thm:Ktoclassical}
For every \(p\ge1\) there is a canonical identification
\begin{equation}\label{eq:pi0precision}
 \pi_0\bigl(K(\operatorname{Var}_k)[\mathbb{L}^{-1}]/F^p\bigr)
                    \simeq \mathcal{M}_k/F^p\mathcal{M}_k .
\end{equation}
Taking components at every precision and then the inverse limit
recovers the classical coefficient group \(\widehat{\mathcal{M}}_k\)
with its dimension filtration and the products with their
filtration shifts. The completed comparison of bounded densities
is surjective. Under these comparisons the diagram
\begin{equation}\label{eq:Ksquared}
 \begin{array}{ccc}
 \displaystyle\pi_0\widehat{\operatorname{Dens}^K(X)}
   &\xrightarrow{\ \pi_0\int_X^K\ }&
   \displaystyle\pi_0\widehat{K(\operatorname{Var}_k)[\mathbb{L}^{-1}]}\\[4pt]
 \big\downarrow&&\big\downarrow\\[4pt]
 \operatorname{Dens}^{\mathrm{scalar}}(X)
   &\xrightarrow{\ \int_X\ }&\widehat{\mathcal{M}}_k
 \end{array}
\end{equation}
commutes. It takes \(\mu_X^K(A)\) to the volume of
Theorem~\ref{thm:reconstruct} and the spectral change of variables
to the integral formula of Theorem~\ref{thm:change}.
\end{theorem}

\begin{proof}
\emph{The target.}
All spectra before completion in \eqref{eq:spectralfiltration}
are connective. Thus \(\pi_0\) of the cofiber is the cokernel
of the map on components. Filtered colimits commute with homotopy
groups, so the group being divided out is the image of the
classes \([P]\mathbb{L}^{-j}\) with \(\dim P-j\le-p\).
This is exactly the classical subgroup. We only need its image.
No injectivity of bounded scissors groups into the full group is
assumed. This proves \eqref{eq:pi0precision}. Products of
representatives of bounds \(a,b\) have bound \(a+b\). In
particular multiplication by any fixed finite class is continuous
with the indicated shift. Taking Cauchy representatives, which
have a common upper bound on virtual dimension, recovers the
usual product on the completion.

The Milnor exact sequence for the tower gives
\begin{equation}\label{eq:MilnorK}
 \begin{aligned}
 0&\longrightarrow
 \lim\nolimits_p^1\pi_1\bigl(K(\operatorname{Var}_k)[\mathbb{L}^{-1}]/F^p\bigr)\\
 &\longrightarrow
 \pi_0\widehat{K(\operatorname{Var}_k)[\mathbb{L}^{-1}]}
 \longrightarrow \widehat{\mathcal{M}}_k\longrightarrow0 .
 \end{aligned}
\end{equation}
One obtains it by taking the fiber of identity minus shift on
the product of the quotient spectra. Thus the right vertical map
of \eqref{eq:Ksquared} is surjective. The reconstruction makes
no vanishing assumption on the first term.

\emph{The source.}
Map the group \(\pi_0\operatorname{Dens}^K(X)\) to the ambient
group of relative classes
\[
 \operatorname*{colim}_n K_0(\operatorname{Var}/J_n(X))[\mathbb{L}^{-1}].
\]
The images of this map and of the filtration maps followed by
this map are, respectively,
\(\operatorname{Dens}^{\mathrm{scalar}}_{\mathrm{fin}}(X)\) and
\(F^p\operatorname{Dens}^{\mathrm{scalar}}_{\mathrm{fin}}(X)\)
by the definition in Section~\ref{sec:families}. In fact the
generators on the two sides have exactly the same fiber and
total dimension bounds, and increasing either index gives the
same relations in the ambient group. Taking the image allows
for additional relations in that group.

For detail, let \(N\) be the kernel of the displayed map on
components and \(H_p\) the image of
\(\pi_0 F^p\operatorname{Dens}^K(X)\) in
\(\pi_0\operatorname{Dens}^K(X)\). Connectivity gives exact rows
\[
 \begin{aligned}
 0\longrightarrow N/(N\cap H_p)
  &\longrightarrow\pi_0\bigl(\operatorname{Dens}^K(X)/F^p\bigr)\\
  &\longrightarrow
       \operatorname{Dens}^{\mathrm{scalar}}_{\mathrm{fin}}(X)/
       F^p\operatorname{Dens}^{\mathrm{scalar}}_{\mathrm{fin}}(X)
       \longrightarrow0 .
 \end{aligned}
\]
The left groups have surjective transitions. Their first derived
inverse limit vanishes, so the comparison of inverse limits is
surjective. The Milnor sequence on the source gives the same
surjectivity from the upper left group of \eqref{eq:Ksquared}.

\emph{The operations.}
On components \eqref{eq:stageK} is composition to the point
with exponent \(-j-D_X(n)\). This descends from the unrestricted
relative group, since scissors are respected by composition and
the affine torsor in truncation cancels the change in exponent.
It therefore kills \(N\). It respects \(H_p\) with the required
target precision. This proves commutativity at every precision
and hence after taking limits. For smooth relative integration
the index change in Proposition~\ref{prop:spectralFubini}
gives precisely \eqref{eq:smoothrel} on components.
The identity family on \(\pi_n(A)\)
gives \([\pi_n(A)]\mathbb{L}^{-(n+1)d}\).
Likewise \eqref{eq:correctedfamily} induces ordinary pullback
weighted by \(\mathbb{L}^{-e}\) on each exact order. Passing to
the scalar group in \eqref{eq:spectralcov} gives
\eqref{eq:change}, and for an indicator gives \eqref{eq:scalar}.
This calculation also proves that the composite reconstruction
agrees with the direct use of Proposition~\ref{prop:scissors}.
\end{proof}

\subsection{Measurable inputs and Laurent weights}\label{sec:Kmeasurable}

\begin{corollary}\label{cor:Kmeasurable}
For a measurable set \(A\) the cylinder approximation system gives
an indicator in \(\Omega^\infty\widehat{\operatorname{Dens}^K(X)}\)
and a spectral volume. Its classical value is \eqref{eq:approxvolume}.
For a measurable integer weight as in Theorem~\ref{thm:weighted}
the spectral sum
\begin{equation}\label{eq:Ksums}
       \sum_{j\in\mathbb{Z}}\mathbb{L}^{-j}\mu_X^K(A_j)
\end{equation}
converges by finite sums at each precision exactly when
\(c_X(A_j)+j\to+\infty\) off finite subsets. It has a comparison
path to the corresponding sum on \(Y\) with the additional
Jacobian weight. The path maps to the scalar equality in
Theorem~\ref{thm:weighted}.
\end{corollary}

\begin{proof}
For a precision \(p\) choose a cylinder approximating \(A\) with
error of codimension at least \(p\). For a finite family of choices
their intersection differs from each by a cylinder of codimension
at least \(p\). On the finite Boolean partition of all these
cylinders the extra summands lie in \(F^p\), and the remaining
identity families coincide. The covers and the natural contraction
of the image of \(F^p\) in the cofiber give paths for every
inclusion of these intersections. Their higher compatibilities
are those of substitution of covers and of the cofiber functor
on the arrows used in Proposition~\ref{prop:weightfunctor}.
The poset of finite nonempty sets of choices is filtered by union.
This gives a point at precision \(p\) independent of the chosen
approximation with the specified comparisons. Finer approximations
are also admissible at coarser precision, so the same construction
gives a point of the limit. It can equally be carried out in
filtration \(c\) when \(c_X(A)\ge c\), using approximations of
precision greater than \(c\). A negligible set can be represented
by the empty family at every precision.

For a disjoint measurable family with measurable union, the
compactness argument of Theorem~\ref{thm:measure} gives a finite
union with negligible remainder at any prescribed precision.
Choose approximations to those finitely many terms and remove their
small overlaps by the Boolean partition. The same covering
comparisons give the sum formula, compatible with enlargement of
the finite family and with refinement. This proves countable
additivity in the sense of compatible sums. Taking components
recovers the cylinder residues of \eqref{eq:approxvolume}.

Multiplication by \(\mathbb{L}^{-j}\) shifts the filtration of the
localized coefficient spectrum by \(j\) for every integer \(j\).
For \(j<0\) one uses input precision \(p-j\) for an output at
precision \(p\). Thus \eqref{eq:Ksums} can be formed at every
precision under the stated condition. Here convergence means that
all but finitely many summands have specified representatives in
\(F^p\) for each \(p\). Conversely even convergence of the
component sums would force the condition, by
Theorem~\ref{thm:weighted}. For a cylinder, the auxiliary lattice
of \eqref{eq:lattice} gives the same point. In fact its affine
factor of dimension \(m+1-j\) changes the denominator
\((m+1)(d+1)\) to \((m+1)d+j\).

For \(B_{j,e}=J_\infty(h)^{-1}(A_j)\cap E_e\), continuity of
pullback gives the comparison on the approximating systems.
Alternatively, at each fixed \(e\) pull back a cylinder of
precision increased by \(e\), then restore the deficit by the
Jacobian shift. Take \(\delta=1/M\) from Lemma~\ref{lem:familytail} for the
Jacobian of \(h\). The terms upstairs have bounds
\[
 \mathbb{L}^{-j-e}\mu_Y^K(B_{j,e})\ \in\
 F^{\,j+\max\{c_X(A_j),(1+\delta)e\}},
\]
where one rounds the exponent up and interprets membership as a
lift to that filtration term. Indeed
\(c_Y(B_{j,e})+e\ge c_X(A_j)\) and \(c_Y(B_{j,e})\ge\delta e\).
For a unit Jacobian only order zero occurs. Hence at each precision
only finitely many pairs contribute. Apply the natural transformation
of Theorem~\ref{thm:spectralchange} to the indicators, shift the
resulting paths by \(j\), and sum. Grouping the terms by \(j+e\)
uses countable additivity. The path is compatible with the
comparisons for successive precisions and with composition, since
the same construction on each simultaneous order tuple uses the
simplices of that theorem. Applying \eqref{eq:pi0precision} gives
the claimed scalar formula.
\end{proof}

\subsection{What affine projection localization forgets}

The geometric localization of Definition~\ref{def:normalized} and
the scissors construction agree on normalized scalar values. They
treat the symmetries of a fiber differently.

\begin{proposition}\label{prop:swap}
Over \(k=\mathbb{F}_q\) there is no map of spectra
\[
 \operatorname{Dens}^{\mathrm{signed}}(\operatorname{Spec}k)
 \longrightarrow \widehat{K(\operatorname{Var}_k)[\mathbb{L}^{-1}]}
\]
whose value on \(\langle\operatorname{Spec}k,1\rangle\) has classical
class \(\mathbb{L}^{-1}\). This obstruction already occurs in the
target at precision two.
\end{proposition}

\begin{proof}
Write \(\eta\in\pi_1\mathbb{S}\) for the stable Hopf element. In
additive group completion the symmetry exchanging two copies of
an object represents the action of \(\eta\) on its class. This
follows by mapping the free commutative monoid in spaces on one
generator to the given monoid. Its group completion is the infinite
loop space of the sphere, and the transposition represents the
generator of \(\pi_1\mathbb{S}\). See also \cite{ZakMult} for the
scissors description.

Exchange \(0\) and \(1\) in \(\mathbb{A}^1\), fixing the complement.
This piecewise isomorphism \(\sigma\) preserves the normalized
projection
\[
 u\colon\langle\mathbb{A}^1,1\rangle
       \longrightarrow\langle\operatorname{Spec}k,0\rangle.
\]
The relation \(u\sigma=u\) trivializes its loop after inverting \(u\).
Cutting off the two points identifies the loop with their
transposition plus the identity on the complement. Translation by
the latter summand is invertible after group completion. Thus
\[
 \eta[\langle\operatorname{Spec}k,1\rangle]=0
 \quad\text{in }\pi_1\operatorname{Dens}^{\mathrm{signed}}(\operatorname{Spec}k).
\]
The relation and the cut already hold in the presentation category
before adjoining the precision-dependent arrows. Their nullhomotopy
therefore passes compatibly to the limit.

In contrast, suppose \(\eta\mathbb{L}^{-1}\) vanished in
\(\pi_1(K(\operatorname{Var}_k)[\mathbb{L}^{-1}]/F^2)\).
Exactness of the cofiber sequence and commutation of homotopy
groups with filtered colimits would give, at some common
denominator \(j\ge2\),
\[
 \eta[\mathbb{A}^{j-1}]
   \in\operatorname{im}\bigl(
       K_1(\operatorname{Var}^{\le j-2}_k)
         \longrightarrow K_1(\operatorname{Var}_k)\bigr).
\]
We can test this assertion before localization.

Choose a prime \(\ell\) invertible in \(k\). Apply the compactly
supported \(\ell\)-adic realization of \cite[Theorem~1.1]{CWZ} with
rational coefficients. The comparison of \cite[Theorems~1.3 and~9.1]{CZ}
respects the dimension inclusions and the classes of varieties.
Indeed its zigzag uses the inclusions into the categories of
reduced schemes with the two choices of weak equivalences, and
the passage from tuples to disjoint unions
\cite[Proposition~9.13]{CZ}. All these constructions restrict to
each dimension bound and send a singleton to its underlying variety.
In the realization by compactifications one restricts the bound
to the open variety. The proof by common dominating compactifications
is unchanged since these refinements leave that open variety fixed.

Take the generalized \(q^{j-1}\)-eigenspace of geometric Frobenius.
This exact operation can be implemented by localizing the complex
of \(\mathbb{Q}_\ell[t,t^{-1}]\)-modules at \((t-q^{j-1})\), where
\(t\) acts by Frobenius, and then forgetting the action. The
cohomology is bounded and finite dimensional, so the result is
perfect over \(\mathbb{Q}_\ell\). For a variety of dimension at
most \(j-2\), compactly supported cohomology vanishes above degree
\(2j-4\) and its weights in degree \(i\) are at most \(i\)
\cite[Corollaire~3.3.4]{DeligneWeights}. The selected complex is therefore acyclic
on every such variety. The zero maps to these complexes are
natural quasi-isomorphisms, so the restricted realization vanishes
on the whole spectrum. On \(\mathbb{A}^{j-1}\) it gives a single
copy of \(\mathbb{Q}_\ell\) in even degree. Its transposition has
determinant \(-1\) in \(K_1(\mathbb{Q}_\ell)\), a contradiction.

A map of spectra commutes with the action of \(\eta\). Its prescribed
class at precision two would therefore violate the nonvanishing
just proved.
\end{proof}

The normalization of affine flags uses affine-linear coordinate
changes over each base stratum. The permutation in this proof cuts
the fiber itself into three pieces and rearranges two of them.
It is never an affine automorphism as a map of varieties, even
over a field with only two rational points.

\chapter[Relative integration]{Relative integration and arithmetic bases}
\label{part:arithmetic}
\section{Relative volume and a uniform Jacobian estimate}\label{sec:family}

The jet constructions of Section~\ref{sec:relativejets} work over a base with fibers of different characteristics. We ask which classical identities the resulting towers calculate. We keep the formal parameter \(t\) independent of every function on the base. The argument below also works over imperfect fields.

\subsection{The relative normalization}

Let \(S\) be a finite dimensional Noetherian scheme. For this section put
\[
 \mathbb{L}_S=[\mathbb{A}^1_S\to S],\qquad
 \mathcal{M}_S=K_0(\operatorname{Var}/S)[\mathbb{L}_S^{-1}].
\]
Here we take separated finite type schemes up to reduction, impose the usual closed-open scissors relations and multiply by reduced fiber product. The unit is \([S_{\mathrm{red}}\to S]\). We complete using the subgroups generated in filtration \(r\) by
\[
       [V\to S]\mathbb{L}_S^{-a},\qquad
       \sup_{\bar s\to S}\dim V_{\bar s}-a\le -r .
\]
The dimension of the empty fiber is \(-\infty\). The resulting completion is denoted by \(\widehat{\mathcal{M}}_S\). This uniform fiber dimension convention is different from absolute dimension on the jet spaces in Section~\ref{sec:relative}. A morphism of such bases gives a filtered pullback by fiber product. We will prove identities in the relative ring itself before drawing conclusions about geometric fibers.

Let \(X/S\) be smooth separated of pure relative dimension \(d\), of finite type. Write \(J_\infty(X/S)=\lim_n J_n(X/S)\) for its space of relative arcs. A point of \(J_\infty(X/S)\) over a field \(K\) gives a map \(\operatorname{Spec}K[[t]]\to X\) over the constant map to \(S\). Indeed one can work in an affine open about its center. We use cylinders given by constructible conditions on a finite truncation. For \(A=\pi_N^{-1}(U)\) and \(n\ge N\), smoothness gives \(\pi_n(A)=\pi_{n,N}^{-1}(U)\). Define
\begin{equation}\label{eq:familyvolume}
 \mu_{X/S}(A)=[\pi_n(A)\to S]\mathbb{L}_S^{-(n+1)d},
 \qquad
 c_{X/S}(A)=(n+1)d-\sup_{\bar s\to S}\dim (\pi_n(A))_{\bar s}.
\end{equation}
The class of a constructible set is obtained using any finite locally closed partition.

\begin{proposition}\label{prop:familyvolume}
The two expressions in \eqref{eq:familyvolume} are independent of \(n\) and the chosen cylinder presentation. Volume is finitely additive, commutes with change of base and lies in filtration \(c_{X/S}(A)\). For a fixed \(X/S\) the marked restrictions and Boolean expression for \(A\) determine its volume. If \(\pi_n(A)\) admits a finite disjoint partition into smooth affine \(S\)-schemes, their traces in \(\operatorname{CatSH}(S)\), together with \(n,d\), recover this class.
\end{proposition}
\begin{proof}
The projection to each level is surjective, since smoothness prolongs a jet over its own field. Two presentations have the same inverse image at a common level. Each successive projection is an affine space bundle of rank \(d\). A finite trivializing stratification multiplies the class by \(\mathbb{L}_S^d\) and increases each nonempty fiber dimension by \(d\). This proves independence. The remaining assertions about volume follow from the defining relations and the base change of jets. Theorem~\ref{thm:familysupport} recovers \(A\) as a subset. Its finite projections are constructible by projection from a common defining level. At any level where membership is constant on fibers the projection defines the cylinder, so the preceding formula computes its class. For a smooth affine piece \(V/S\), the fiber over the unit of the trace of Lemma~\ref{lem:operations} represents \(V\) on smooth \(S\)-tests. Since \(V\) is itself a test, Yoneda recovers its isomorphism class over \(S\). Sum these classes and apply the normalization.
\end{proof}

One may also work over a finite locally closed stratification of \(S\) on which the corresponding smooth partitions exist. Form the traces over each stratum and compose the resulting structure maps with the immersion into \(S\). This gives the same scalar answer by scissors and the projection formula for powers of the affine line. This procedure uses the coefficient defined over each stratum. It requires no exchange of a pullback with a limit of categorical spectra.

\subsection{Uniform control of large contact orders}

The next estimate supplies the convergence needed in families. For an ideal \(\mathfrak{b}\) write \(F_m(\mathfrak{b})\) for the cylinder of contact order at least \(m\) along the relative arcs.

\begin{lemma}\label{lem:familytail}
Suppose that the vanishing locus of a coherent ideal \(\mathfrak{b}\) on \(X\) contains no irreducible component of any geometric fiber. There is an integer \(M\ge1\) such that, for all \(m\ge1\),
\[
                   c_{X/S}\big(F_m(\mathfrak{b})\big)
                              \ge \lceil m/M\rceil .
\]
\end{lemma}
\begin{proof}
On a finite affine cover choose finitely many generators \(f\). The locus where \(f\) has order at most \(q\) in the smooth geometric fiber at a point is open. It is the nonvanishing locus of its relative principal part of order \(q\), a section of a vector bundle. In local relative coordinates this section is the expansion on the \(q\)-th infinitesimal neighborhood of the diagonal. Some generator has finite order at each geometric point, by the hypothesis and separation for the maximal ideal filtration in the regular local ring. Quasi-compactness gives a common bound \(M\) for the least order. Increase it to at least one.

Fix a geometric fiber over an algebraically closed field \(K\). Centers of contact at least one form a set of dimension at most \(d-1\). If it is empty there is nothing to prove. Fix a closed center and a generator with order \(1\le q\le M\) there. In formal coordinates a linear change makes it distinguished of order \(q\) in the last variable \(z\), since the initial form is nonzero in some direction over \(K\). By Weierstrass preparation it is a unit times a monic polynomial in \(z\) of degree \(q\) over \(K[[x_1,\ldots,x_{d-1}]]\).

At level \(m-1\) fix the first \(d-1\) series through degree \(m-1\), choosing polynomial lifts with zero constant term. Factor the resulting monic polynomial over an algebraic closure of \(K((t))\), with valuation normalized by \(v(t)=1\). For its value on \(z(t)\) to have order at least \(m\), one root \(\alpha\) must satisfy \(v(z(t)-\alpha)\ge m/q\). Two solutions associated to this root agree modulo \(t^{\lceil m/q\rceil}\). For each root the solution set therefore lies in an affine subspace of dimension at most \(m-\lceil m/q\rceil\). A finite union gives the same bound. This argument on closed points bounds the dimension of the constructible fiber. It uses neither separability of the roots nor division by \(q\) in \(K\).

Allowing the remaining coefficients and the center to vary, the dimension is at most
\[
     (d-1)+(d-1)(m-1)+m-\lceil m/M\rceil
                         =md-\lceil m/M\rceil .
\]
Here the dimension of fibers of a finite type map over \(K\) can be bounded on closed points by constructibility. The estimate holds uniformly on the geometric fibers, as required.
\end{proof}

\subsection{Relative change of variables}

Let \(h:Y\to X\) be proper over \(S\), with \(X,Y\) smooth separated of pure relative dimension \(d\). Assume that \(h\) is an isomorphism over an open \(O\subset X\) such that \(O\) and \(h^{-1}O\) are dense in every geometric fiber of \(X\) and \(Y\), respectively. Let \(\operatorname{Jac}_{h/S}\) be the ideal locally generated by the determinant of \(h^*\Omega^1_{X/S}\to\Omega^1_{Y/S}\). Write \(E_e\subset J_\infty(Y/S)\) for the locus of order \(e\) along this ideal and \(E_{\ge m}\) for the locus of order at least \(m\), allowing infinity.

\begin{lemma}\label{lem:familyjet}
For \(n\ge2e\), the image \(I_{e,n}=J_n(h/S)(\pi_n(E_e))\) is constructible, its full inverse image is \(\pi_n(E_e)\) as a set, and the map over it is piecewise a projection with fiber \(\mathbb{A}^e\) after reduction. The images for different \(e\le n/2\) are disjoint. For \(n'\ge n\), the inverse image of \(I_{e,n}\) at level \(n'\) equals \(I_{e,n'}\).
\end{lemma}
\begin{proof}
The prolongation and successive correction proofs in Lemma~\ref{lem:prolongfield} and Theorem~\ref{thm:jet} take place in formal coordinates at a rational point over the field of the jet. They apply over any residue field of \(S\) and its extensions. The density assumptions supply a nonzero local equation for the complement on each component. In particular every target jet lifts over its own residue field. Agreement through \(n-e\) and saturation are geometric statements, so they hold at every point. Constructibility follows from Chevalley's theorem. A prolongation of a target jet has a lift at the new level. By saturation its truncation has order \(e\). This proves the last assertion.

For the piecewise projection, argue over a reduced irreducible locally closed piece of the image. A lift over its generic residue field spreads to a section on a dense open. Shrink so its center has relative \'etale coordinates on both sides. Every geometric lift has the same \((n-e)\)-jet as the section. On the reduced inverse image this equality holds as morphisms, since the target is separated. The remaining \(e\) coefficients in each source coordinate vary by elements of \(t^{n+1-e}/t^{n+1}\). This ideal is square-zero for \(n\ge2e\). In these coordinates the equation is precisely the kernel of the differential on this space of variations. Its fiber dimension is \(e\) by the elementary divisors. After shrinking it is a trivial vector bundle, and translation by the section identifies its total space with the reduced inverse image. Noetherian induction finishes the partition. The strata need not be smooth over \(S\). The residue-field argument is what gives an equality in the ordinary relative Grothendieck ring.
\end{proof}

\begin{theorem}[Relative change of variables for cylinders]\label{thm:family}
Under the stated hypotheses on \(h\), every constructible cylinder \(A\subset J_\infty(X/S)\) of defining level \(N\) satisfies
\begin{equation}\label{eq:familychange}
 \boxed{\displaystyle
 \mu_{X/S}(A)=\sum_{e\ge0}\mathbb{L}_S^{-e}
            \mu_{Y/S}\big(J_\infty(h/S)^{-1}(A)\cap E_e\big)
                \quad\text{in }\widehat{\mathcal{M}}_S .}
\end{equation}
The error after the terms \(0\le e<m\) lies in filtration \(\lceil m/M\rceil\) for an \(M\) depending only on \(h\). The formula commutes with arbitrary change among the bases under consideration.
\end{theorem}
\begin{proof}
Use Lemma~\ref{lem:familytail} for the relative Jacobian ideal, which is a unit on \(h^{-1}O\). Take \(n\ge\max(N,2m)\). For \(e<m\), Lemma~\ref{lem:familyjet} gives
\[
 [\pi_n(A)\cap I_{e,n}\to S]\mathbb{L}_S^e
        =[J_n(h/S)^{-1}(\pi_n(A))\cap\pi_n(E_e)\to S].
\]
Subtract the disjoint target pieces from \(\pi_n(A)\). By surjectivity the remainder is contained in \(J_n(h/S)(\pi_n(E_{\ge m}))\). In every geometric fiber its dimension is bounded by the dimension of \(\pi_n(E_{\ge m})\) in that fiber. Normalize by \(\mathbb{L}_S^{-(n+1)d}\) and apply the uniform bound. This proves the error estimate, hence the formula. Jet spaces, the relative determinant and cylinder pullback commute with change of base, and pullback of relative classes is continuous for the chosen filtration.
\end{proof}

This proof neither assumes simultaneous resolution nor infers a relative identity from a collection of identities in residue fields. For schemes over a discrete valuation ring it compares relative \(t\)-arcs on both fibers with the same bound. It makes no identification of these arcs with points over the valuation ring.

\begin{corollary}[A simultaneous normal crossings model]\label{cor:familycontact}
Suppose \(\mathfrak{a}\) is a coherent ideal on \(X\) with fiberwise dense complement of its zero set. Assume \(h\) as above is an isomorphism on this complement and that
\[
 \mathfrak{a}\mathcal{O}_Y=\mathcal{O}_Y(-\textstyle\sum_i N_iD_i),
 \qquad
 \operatorname{Jac}_{h/S}=\mathcal{O}_Y(-\textstyle\sum_i(\nu_i-1)D_i)
\]
with \(N_i>0,\ \nu_i\ge1\). Suppose the \(D_i\) have relative simple normal crossings, so that the branches through each point are given by part of a system of relative \'etale coordinates. Then
\[
 \sum_{m\ge0}\mu_{X/S}\big(\operatorname{ord}_t\mathfrak{a}=m\big)T^m
 =\mathbb{L}_S^{-d}\sum_{J}[D_J^\circ\to S]
          \prod_{i\in J}
          \frac{(\mathbb{L}_S-1)\mathbb{L}_S^{-\nu_i}T^{N_i}}
               {1-\mathbb{L}_S^{-\nu_i}T^{N_i}}
          \quad\text{in }\mathcal{M}_S[[T]] .
\]
\end{corollary}
\begin{proof}
Over \(D_J^\circ\), orders \(a_i>0\) in the branches \(i\in J\) contribute the class of that stratum times
\(\mathbb{L}_S^{-d}\prod_{i\in J}(\mathbb{L}_S-1)\mathbb{L}_S^{-a_i}\).
Indeed the leading coefficient of each normal coordinate is nonzero and the later coefficients are free. Relative \'etale coordinates identify jets once the center has been chosen. A finite stratification therefore gives this calculation over the base. The Jacobian weight contributes the additional factor \(\mathbb{L}_S^{-\sum_{i\in J}(\nu_i-1)a_i}\). For a fixed finite order \(m\), the equation \(\sum_{i\in J}N_i a_i=m\) bounds all \(a_i\), hence bounds the Jacobian order. The finite-level proof of Theorem~\ref{thm:family} then has empty remainder for large enough cutoff. This proves equality before completion. Summing the geometric series gives the displayed expression.
\end{proof}

\subsection{Uniformly measurable subsets}\label{sec:uniformmeasure}

We can extend the scalar formula while retaining the restrictions used to compute every approximation. Write \(|J_\infty(X/S)|\) for the set of scheme points. For \(A\subset|J_\infty(X/S)|\) define \(c_{X/S}(A)\) by countable covers as in Section~\ref{sec:measure}, using the uniform cylinder codimension of \eqref{eq:familyvolume}. Thus \(c_{X/S}(A)\ge r\) means that \(A\) has a countable cover by cylinders of uniform codimension at least \(r\). Call \(A\) \emph{uniformly measurable} if, for every \(r\ge1\), there is a cylinder \(A^{(r)}\) with
\[
                    c_{X/S}(A\mathbin{\triangle} A^{(r)})\ge r .
\]
This is a uniform approximation by relative constructible conditions. Separate choices of approximations on individual fibers would give less information.

\begin{theorem}\label{thm:familymeasure}
The relative volume extends to uniformly measurable sets by
\[
               \mu_{X/S}(A)=\lim_{r\to\infty}\mu_{X/S}(A^{(r)}).
\]
It is countably additive on disjoint families with uniformly measurable union and commutes with change of base. For finite \(c=c_{X/S}(A)\) the volume has filtration exactly \(c\). In a fixed ambient \(X/S\), the Boolean expressions for the approximants and their marked closed restrictions on the ambient limit determine this volume.

Under the assumptions of Theorem~\ref{thm:family} the inverse image of a uniformly measurable set is uniformly measurable and \eqref{eq:familychange} holds for it.
\end{theorem}
\begin{proof}
The argument with the constructible topology in Lemma~\ref{lem:cover} gives a finite subcover for every cylinder covered by cylinders. Comparing the dimensions of a finite union at a common jet level on each fiber shows that the cover definition agrees with \eqref{eq:familyvolume}. Combining countable covers takes the infimum of the codimensions. Hence two approximants at precision \(r\) differ by a cylinder of codimension at least \(r\). Finite additivity shows that their volumes agree modulo filtration \(r\). This proves existence, independence and continuity. A base change pulls back cylinders to cylinders without decreasing codimension. Pulling back the error covers proves the assertion on change of base.

For a countable disjoint union, approximate it and all its parts at precision \(r\). The cylinder approximating the union is covered by the cylinders approximating the parts together with a countable cover of the errors. Take a finite subcover. Outside the full error family only the finitely many selected pieces are needed, and they are disjoint there. All omitted pieces have zero volume modulo filtration \(r\), and the selected ones give the volume of the union modulo that filtration. Varying \(r\) proves the assertion.

If \(c\) is finite, an approximation at precision \(c+1\) has uniform codimension \(c\). The supremum of the nonempty fiber dimensions at a defining level is an attained integer. Choose a geometric point realizing it. On that fiber Lemma~\ref{lem:topdim} detects a nonzero class in filtration \(c\) modulo filtration \(c+1\). Filtered pullback to this field proves the assertion over \(S\). Finally Proposition~\ref{prop:familyvolume} computes the residue of every approximant from its marked restrictions and the Boolean expression.

For continuity of birational pullback let \(B\) be a target cylinder of codimension at least \(r\). By the piecewise projections of Lemma~\ref{lem:familyjet}, for any \(e\ge0\),
\[
      c_{Y/S}(J_\infty(h/S)^{-1}(B)\cap E_e)\ge r-e.
\]
For any integer \(m\ge1\) take the union over \(e<m\) and bound the remaining part by Lemma~\ref{lem:familytail}. Applying the same calculation to each member of a countable cover gives, for every subset \(B\) of codimension at least \(r\),
\[
       c_{Y/S}(J_\infty(h/S)^{-1}(B))
                \ge \min\{r-m+1,\lceil m/M\rceil\}.
\]
Putting \(m=\lceil r/2\rceil\) for \(r\ge1\) gives a bound tending to infinity. Pullbacks of cylinder approximations thus prove measurability and convergence. Apply \eqref{eq:familychange} to the approximants. For a fixed finite range of orders the terms converge by the estimate just proved. The tail from order \(a\) on lies in filtration \(a\), uniformly in the approximants, since volume has nonnegative filtration and each term carries \(\mathbb{L}_S^{-e}\). This proves the formula.
\end{proof}

In this reconstruction the approximating restrictions remain maps in \(\operatorname{CatSH}(S)\). We used them to identify subsets and took the limit of their normalized classes in the relative ring. The proof does not identify the categorical diagrams modulo complements of large uniform codimension. A difficulty with that further step is explained in Section~\ref{sec:obstructions}.

\section{Vertical boundaries and arithmetic jets}\label{sec:obstructions}

The distinction between regular schemes and smooth morphisms governs several independent questions. We start with an obstruction that appears even before introducing arcs.

\subsection{A compactification over a singular base}

\begin{proposition}\label{prop:singularbase}
The comparison \eqref{eq:comparison} can fail for a smooth open in a smooth proper scheme over a singular Noetherian base, even after applying the internal Hom into \(\mathrm{EKGL}_S\).
\end{proposition}
\begin{proof}
For a prime \(p\) take
\[
 R=\big(\mathbb{Z}_p[x]/(x^2-p^3)\big)_{(p,x)},\quad
 S=P=\operatorname{Spec}R,\quad X=D(p),\quad Z=\operatorname{Spec}\mathbb{F}_p .
\]
Here \(Z\) is the reduced boundary. The polynomial is irreducible over \(\mathbb{Q}_p\) by the valuation of \(p^3\). Thus \(R\) is a one-dimensional local domain. The defining relation has no linear part in the maximal ideal, so the embedding dimension is two. In particular the residue field has infinite projective dimension over \(R\) by the regularity criterion \cite[Proposition 10.110.5]{St}.

We claim that \(\Pi_S^c(Z)=0\). Given a kernel \(B\leftarrow W\to Z\), the left leg is finite on truncations since \(Z\) is proper over \(S\). Work over a smooth affine open of \(B\). The resulting derived scheme \(W\) is affine. Its algebra has finite Tor-amplitude over the test by finite quasi-smoothness, hence over \(R\) by flatness of the test. To see the Tor assertion locally, present a quasi-smooth morphism by a derived zero locus in a smooth ambient scheme. Its Koszul complex has bounded length and flat terms over the test. A finite cover bounds the amplitude, which can be tested on the cohomology sheaves of the derived pullbacks.

The label \(W\to Z\) over \(S\) makes the algebra an \(\mathbb{F}_p\)-module in the derived sense. Every nonzero such complex admits a shift of the residue field as a retract, also after forgetting to \(R\). This contradicts finite Tor-amplitude, since the residue field is finite over the Noetherian local ring. Every support is therefore empty in every degree, proving the claim.

The proposed cofiber is now \(\mathbf{1}_S\), and the comparison is open restriction \(r:\mathbf{1}_S\to\Pi_S^c(X)\). The derived zero locus of \(p\) with its standard framing defines a map \(a:T^{-1}\to\mathbf{1}_S\). Its restriction is zero because \(p\) is invertible on \(X\). The composite with the unit \(\mathbf{1}_S\to \mathrm{EKGL}_S\) represents
\[
                         [R\xrightarrow{p}R]
\]
by \eqref{eq:kernelaction}, and this complex has nonzero cokernel. Consequently the unit cannot factor through \(r\). This proves both failures.
\end{proof}

The distinction in this example is between a label through the reduced boundary and a perfect complex supported there. The complex displayed in the proof restricts nontrivially to \(Z\) in the literal theory. Proposition~\ref{prop:support} continues to give the fiber formula for that theory. For the framed theory the regularity hypothesis in Corollary~\ref{cor:pair} supplies exactly the missing point tests. Proposition~\ref{prop:singularbase} makes no assertion against Conjecture~\ref{conj:compactification} over fields.

\subsection{Three limits of absolute resolution}

Even assuming the mixed-characteristic resolution statements of
\cite[Theorems~A and~K]{Res}, regularity of an absolute model does
not imply the relative properties needed here. The following examples
are independent of those statements.

\paragraph{Relative smoothness.}
On the affine line over \(\mathbb{Z}_p\), the blowup of the ideal \((p,x)\) has a chart
\[
             \operatorname{Spec}\mathbb{Z}_p[x,u]/(xu-p).
\]
The total space is regular. At the crossing the maximal ideal has parameters \(x,u\). Its special fiber has the equation \(xu=0\), so it is singular at that point. Even a regular center in a regular ambient scheme can lead outside the category of smooth \(S\)-schemes. The torsor calculation for jets and the proof of Theorem~\ref{thm:family} use smoothness over \(S\).

There is also an obstruction on the generic fiber of a family. Over \(S=\operatorname{Spec}\mathbb{F}_p[a]\) consider \(x^p-a\) on \(\mathbb{A}^1_S\). Its divisor is regular as an absolute scheme. Over \(\mathbb{F}_p(a)\) it is a closed point with purely inseparable residue field and is nowhere smooth there. A proper birational morphism between regular integral curves is an isomorphism, since it is quasi-finite and finite birational over a normal scheme. Thus a birational modification of the smooth generic curve cannot give the relative smooth branches required in Corollary~\ref{cor:familycontact}. Shrinking the base cannot repair this example.

\paragraph{Uniform smallness.}
For the ideal \((p)\) on \(\mathbb{A}^1_{\mathbb{Z}_p}\), every arc of the special fiber has infinite order, while all generic-fiber arcs have order zero. For each \(m\ge1\) the relative cylinder \(F_m\) contains the entire special-fiber arc space. Its relative codimension is zero. This explains why the fiberwise density assumption in Lemma~\ref{lem:familytail} is substantive, even for a principal ideal whose support is a regular divisor.

\paragraph{Closing a constructible error set.}
Over \(S=\operatorname{Spec}k[a,b]\), take the constructible subset
\[
       \{a\ne0,\ ax=b\}\subset\mathbb{A}^1_S .
\]
Every nonempty fiber is a point. The closure \(ax=b\) contains the entire line over \((0,0)\). Thus passage to the closure can lower uniform fiber codimension, already for center conditions. The argument using closed error sets in Section~\ref{sec:measure} would lose its precision here. The scalar argument in Theorem~\ref{thm:family} works directly with constructible remainders. To transport the marked diagrams one would need control of closed envelopes, for example on suitable strata with compatible restrictions.

\subsection{Change of coefficients and the disk}

A further issue is the comparison \(u^*\mathrm{EKGL}_S\to \mathrm{EKGL}_{S'}\) of \eqref{eq:coeffcomparison}. For regular morphisms of Noetherian schemes it is an equivalence by the comparison for \(D_S\) in \cite[Section 4]{CMS} and its periodic form \cite[Proposition 4.17]{CMS}. It can fail for nilpotent thickenings of a field. For \(R'=k[\varepsilon]/(\varepsilon^2)\) \cite[Theorem D.1]{CMS} exhibits the missing class
\[
          [R'\xrightarrow{\varepsilon}R'
                  \xrightarrow{\varepsilon}R']
                 \qquad\text{in degrees }-2,-1,0 .
\]
The obstruction holds for both \(\mathrm{EKGL}\) and \(\mathrm{CatKGL}\). Indeed, a lift before adjoining adjoints would yield a lift afterwards by compatibility of the two base change maps. This is why \eqref{eq:literal} uses the periodic coefficient on the actual scheme. The example does not settle the comparison at the closed point of a mixed characteristic trait.

Finally consider an affine scheme \(X\) over \(\mathbb{Z}_p\) and a perfect \(\mathbb{F}_p\)-algebra \(B\). The special fiber of the relative jet tower tests
\[
           X\big(B[t]/(t^{n+1})\big).
\]
An unramified arithmetic tower instead tests \(X(W_{n+1}(B))\), where \(W_{n+1}\) denotes the length \(n+1\) ring of \(p\)-typical Witt vectors. For \(B=\mathbb{F}_p\) the latter ring is \(\mathbb{Z}/p^{n+1}\mathbb{Z}\). At level one the equation \(p=0\) holds everywhere on the first disk and fails on the second. On the affine line the two orders of the constant \(p\) are respectively infinity and one. No reindexing of relative \(t\)-jets can implement this change.

Section~\ref{sec:greenberg} constructs the arithmetic tower and
its lifting strata. Its scalar comparison uses the modified
Grothendieck ring of Nicaise and Sebag \cite{NS} where appropriate.
The piecewise projection of Lemma~\ref{lem:familyjet} alone
supplies no such statement about Witt disks.

\subsection{Compactification and change of coefficients}

Conjecture~\ref{conj:compactification} asks for a compactification formula before taking cochains. On singular varieties it is also natural to ask whether the comparison
\(\Pi_k^{c,\mathrm{desc}}(X)\to\Pi_k^c(X)\) induces a localization on cochains and which infinitesimal data this discards. Example~\ref{ex:quartic} shows that the distinction already affects proper descent on curves.

A separate question arises from adjoining adjoints. Define
\[
     \mathrm{CatKGL}_{c,S}(X)=[\Pi_S^c(X),\mathrm{CatKGL}_S].
\]
Extension of the evaluation pairing along \(\mathrm{EKGL}_S\to\mathrm{CatKGL}_S\) gives a canonical comparison
\begin{equation}\label{eq:catkglcomparison}
 \mathrm{EKGL}_{c,S}(X)
       \otimes_{\mathrm{EKGL}_S}\mathrm{CatKGL}_S
       \longrightarrow\mathrm{CatKGL}_{c,S}(X).
\end{equation}
Under what hypotheses on \(X/S\) is \eqref{eq:catkglcomparison} an equivalence? On the left one extends the compactly supported cochains. On the right one first changes the coefficient and then takes the internal Hom. For example, dualizability of \(\Pi_S^c(X)\) is sufficient, since in that case both sides are its dual tensored with \(\mathrm{CatKGL}_S\). Neither dualizability in general nor commutation of extension of scalars with an inverse limit of jets is assumed here.

\section[Greenberg integration]{Greenberg integration and the relative arithmetic Jacobian}
\label{sec:greenberg}

Let \(R\) be a complete discrete valuation ring with uniformizer
\(\pi\), fraction field \(K\) and perfect residue field \(k\).
We count digits from one, so precision \(N\) corresponds to level
\(N-1\) in the ordinary jet convention. Write \(G_N(X)\) for the
Greenberg scheme of \(X\) modulo \(\pi^N\). All models are separated
and of finite type. In equal characteristic fix a coefficient field
and use \(R=k[[\pi]]\). In mixed characteristic use the Greenberg
ring schemes of \cite[\S\S4, 8]{GreenbergRevisited}. On perfect
\(k\)-algebras \(A\) their points are
\[
 R_N(A)=(R\otimes_{W(k)}W(A))/\pi^N,
 \qquad G_N(X)(A)=X(R_N(A)).
\]
In equal characteristic use \(A[\pi]/\pi^N\). For a perfect field
extension \(F/k\) let \(R_F=\lim_N R_N(F)\). This is a complete
discrete valuation ring with uniformizer \(\pi\). A disk over \(F\)
is an \(R_F\)-point.

\subsection{Parameters and the numbered cochains}

Let \(X\to S\) be smooth of pure relative dimension \(d\), where
\(S\) is an \(R\)-scheme. For a finite type \(k\)-scheme \(T\) and
compatible maps \(T\to G_N(S)\) put
\[
 X_{N,T}=T\times_{G_N(S)}G_N(X).
\]
This includes the absolute construction for \(S=\operatorname{Spec}R\)
and \(T=\operatorname{Spec}k\). We also allow the maps from \(T\)
to be given on perfections when working throughout with perfected
charts. All dimension statements then refer to finite type models.
A cylinder \(B\) of precision \(m\) is specified by a constructible
set \(B_m\subset X_{m,T}\). Its set \(B_N\) at \(N\ge m\) is the
full inverse image. Tests on disks for these sets use algebraically
closed residue extensions and the prescribed base disk.

The schemes \(X_{N,T}\) are smooth over \(T\) of relative dimension
\(Nd\). Each truncation by one digit is a torsor under a vector bundle
of rank \(d\). In fact, in an \'etale coordinate chart over
\(\mathbb A_S^d\) a lift is uniquely specified by the center and
the coordinate digits, by nilpotent lifting for \'etale maps.
In mixed characteristic put \(c=\operatorname{ord}_\pi(p)\), where
\(p=\operatorname{char}k\). In the basis of powers \(\pi^j\),
\(0\le j<c\), the length-\(N\) ring scheme has Witt blocks of lengths
\(\max(0,\lceil(N-j)/c\rceil)\). The sum of these lengths is \(N\).
The last square-zero digit at precision \(N>1\) is acted on by
the residue scalar through Frobenius to the power
\(\lceil N/c\rceil-1\). This gives the corresponding twist of the
relative tangent bundle in the torsor of lifts
\cite[(4.10), Theorem~12.13 and Example~12.14]{GreenbergRevisited}.
The same description follows by taking the difference of two
lifts as a derivation relative to \(S\), since their base digit
has already been fixed. In particular every jet over a geometric
point lifts to a disk.

On an affine piece \(V\) of \(B_N\) keep
\begin{equation}\label{eq:green-cochains}
 \bigl(\mathrm{EKGL}^{\mathrm{rel}}_{c,k}(V)
      \longrightarrow\mathrm{EKGL}_k,\quad V\to T,\quad Nd\bigr).
\end{equation}
Here and below the subscript \(c\) in a cochain denotes compact
support. Truncation acts by graph direct image. One can start with
a finite affine partition at precision \(m\) and lift it through
the affine truncations. We retain refinements and the maps of
the pieces. For affine \(T\) one can also take the relative cochains
of Definition~\ref{def:relperfect} over \(T\). We make no exchange
of coefficient pullback with a limit over the digits.

For instance on the line over \(W(k)\), multiplication by \(p\)
at precision \(N\) has coordinate map
\[
 (x_0,\ldots,x_{N-1})\longmapsto
                (0,x_0^p,\ldots,x_{N-2}^p).
\]
By \eqref{eq:relsections} it sends a perfect complex with commuting
endomorphisms \((M,T_0,\ldots,T_{N-1})\) to
\((M,0,T_0^p,\ldots,T_{N-2}^p)\). Multiplication by \(\pi\) on the
equal characteristic line gives the same shift without the powers.
The trace fiber over the trivialized unit on smooth tests detects
this distinction already for \(N=2\).

In positive residue characteristic we use the telescope of
Proposition~\ref{prop:frob-coeff} on the charts for the purely
inseparable comparisons. There is another available coefficient,
\(\mathrm{EKGL}^{\mathrm{rel}}_{c,k}(\operatorname{Spec}D^{\mathrm{perf}})\)
for \(V=\operatorname{Spec}D\), where \(D^{\mathrm{perf}}\) is the
perfection of the reduction. Definition~\ref{def:relperfect} allows
this algebra. A map of perfect affine schemes acts directly on it.
The split augmentations below apply to either coefficient.
We do not identify the limit over polynomial actions on this algebra
with the forward telescope. In characteristic zero the perfection
convention means reduction and the use of the original relative
cochains.

We take scalar values in \(\mathcal M_T^{\mathrm{mod}}\), defined
as in Section~\ref{sec:family} with the further relation
\([V\to T]=[U\to T]\) for a universal homeomorphism \(V\to U\)
over \(T\). In particular a presentation on perfections over \(T\)
can be evaluated by descending its finite equations and structure
map to a common finite inverse Frobenius twist of the source.
Further stages are related by universal homeomorphisms over \(T\).
Put
\begin{equation}\label{eq:green-mu}
 \mu_{X/T}(B)=[B_N\to T]\mathbb L_T^{-Nd},
 \qquad c_{X/T}(B)=Nd-\sup_{t\to T}\dim(B_N)_t ,
\end{equation}
with geometric points in the supremum. Both quantities are independent
of precision by the torsor description. The scalar value uses the
initial marked charts, recovered on smooth affine partitions by the
trivialized unit fibers of Theorem~\ref{thm:relperfect}. We retain
the structure maps to \(T\) even when the target is singular.

\subsection{Lifting and the arithmetic translation groups}

\begin{theorem}[Relative arithmetic Jacobian]\label{thm:green-jacobian}
Let \(h:Y\to X\) be a morphism between smooth \(S\)-schemes of the
same pure relative dimension \(d\). Let \(B\) be an \(m\)-digit
cylinder in \(Y\) over \(T\) on which the order of
\(\det(dh_{/S})\) is a fixed finite integer \(e\). Suppose \(h\) is
injective on the disks of \(B\) over every geometric point of \(T\).
For
\[
                    N>2e,\qquad N-e\ge m
\]
the image \(A=h(B)\) is the cylinder defined by
\(A_N=h_N(B_N)\), where \(h_N:Y_{N,T}\to X_{N,T}\) is induced by
\(h\). After a finite partition of \(A_N\), the map \(B_N\to A_N\)
on perfections is a product projection with fiber the perfection of
\(\mathbb A^e\).

On a matching affine piece \(V\to U\) there is an augmented
equivalence in \(\operatorname{CatSH}(k)\)
\begin{equation}\label{eq:green-augmentation}
 \operatorname*{colim}_{[q]\in\Delta^{\mathrm{op}}}
 \mathrm{EKGL}^{\mathrm{perf}}_{c,k}
       \bigl((V^{\times_U(q+1)})_{\mathrm{red}}\bigr)
       \xrightarrow{\ \simeq\ }
 \mathrm{EKGL}^{\mathrm{perf}}_{c,k}(U).
\end{equation}
The rank mark is \(e\). The augmentations commute with truncation on
common refinements, with traces and with the diagrams of successive
quotients. In the relative modified ring,
\[
             \mu_{X/T}(A)=\mathbb L_T^{-e}\mu_{Y/T}(B).
\]
\end{theorem}

\begin{proof}
Fix a geometric parameter with residue field \(F\) and work over
its base disk. Use relative \'etale coordinates at the source and
target centers. Suppose \(y\in B\) and a target disk \(x\) agrees
with \(h(y)\) modulo \(\pi^N\). For a current error of order
\(q\ge N\), multiplication by the inverse differential via its
adjugate gives an integral correction in \(\pi^{q-e}R_F^d\).
The new determinant order remains \(e\) since \(q-e>e\). Taylor
expansion gives error order at least \(2(q-e)>q\). Completeness
and \'etale lifting give a disk above \(x\) in \(B\) agreeing with
\(y\) modulo \(\pi^{N-e}\). This proves the cylinder assertion
by constructibility of the finite image. Taking \(x=h(y')\) and
using injectivity shows that two source disks in the same
precision-\(N\) fiber have identical lower \(N-e\) digits.

We use the following fact about reduced constructible graphs.
A constructible relation of finite type which is single-valued
and total on geometric points gives a piecewise morphism on
perfections. Indeed, partition its graph into locally closed pieces
and take the constructible images, which are disjoint. On a dense open
of each irreducible image the projection of the dominant piece is
finite by generic finiteness and shrinking, and radicial by geometric
injectivity. One can obtain finiteness by choosing an affine open at
the generic point, clearing the denominators of integral equations
for algebra generators, and removing the image of the complement.
The extension of function fields is purely inseparable. After
perfection a finite radicial surjection of reduced affine charts is
an isomorphism by the Frobenius factorization in
Proposition~\ref{prop:frob-coeff}. In characteristic zero the same
argument uses a birational isomorphism on a dense open.
Noetherian induction finishes the partition. Apply this to the graph
of the lower source jet against the target jet. We obtain
\begin{equation}\label{eq:green-recovery}
 r_N:A_N\longrightarrow B_{N-e},\qquad
 r_N h_N=\rho^Y_{N,N-e},\qquad
 h_{N-e}r_N=\rho^X_{N,N-e},
\end{equation}
where \(\rho\) denotes truncation. These maps agree at common lower
precision by uniqueness on geometric points of reduced charts.

If \(e=0\) this already gives the inverse. Otherwise put \(l=N-e\).
Choose coordinates and a lift \(y_0\) of the recovered jet through
precision \(N\), setting the remaining coordinate digits equal to
zero in a chart. Over a perfect parameter algebra multiplication by
\(\pi^l\) identifies the length-\(e\) ring with the kernel of
truncation from \(N\) to \(l\). Indeed \(\pi\) is regular in the
untruncated ring, by flatness over the coefficient discrete valuation
ring. The ideal is square-zero since \(2l\ge N\). The lift condition
is exactly
\[
 y=y_0+\pi^l w,\qquad
 dh(y_0)w=(x-h(y_0))/\pi^l\pmod {\pi^e}.
\]
The notation refers to the chosen relative coordinates.

Here are details of the family calculation. Compute the matrix through
precision \(e+1\), which is available since \(l>e\). On the locus
of divisibility by \(\pi^a\), division to the complementary precision
is regular on perfections. In mixed characteristic this follows
also from the Witt blocks by writing
\(\pi^{-a}=u\pi^{cb-a}/p^b\) with \(b=\lceil a/c\rceil\)
and a unit \(u\). Division by \(p\) on its image deletes the initial
Witt digit and applies inverse Frobenius. Equivalently one can use
the preceding kernel identification as an isomorphism of functors
on perfect algebras. At a pivot of smallest order \(a\), impose
the vanishing of the lower digits of all entries and invert the
leading digit of the chosen pivot. Divide its row and column entries
by the pivot and lift the quotients by appending zero digits.
Elementary operations clear the row and column. Iteration gives a
finite partition and invertible changes of coordinates with diagonal
\(\pi^{a_1},\ldots,\pi^{a_d}\). The determinant has order \(e\)
through precision \(e+1\), so \(\sum_i a_i=e\).

In the transformed equation the first \(e-a_i\) digits of the
\(i\)-th unknown are prescribed by division and the last \(a_i\)
are free. The divisibility conditions hold on the image, by testing
on geometric points. This proves the asserted product and provides
sections on the perfected charts. The translation group in each
fiber is the Greenberg group of
\(\bigoplus_i R_F/\pi^{a_i}\). Its addition may be Witt addition.
Only the underlying scheme and the projection are used for the rank.

One may arrange that the matching charts are affine. First partition
the lower source jets into affine locally closed pieces in the chosen
coordinate charts. The recovered lower jet then fixes the choice of
chart over each target piece. Refine the latter into affine locally
closed pieces on which recovery and elimination are regular on
perfections. Over such a piece the space of lifts is cut out by
the displayed linear equation over the perfected base, in an affine
space of digits. All its maps descend after finitely many twists.
In \eqref{eq:green-augmentation} one may use any such affine models
of the perfected projection. Perfection commutes with finite limits
of schemes, by its right adjoint property.

Apply Proposition~\ref{prop:affine-quotient} on the perfected charts,
using Proposition~\ref{prop:frob-coeff} to evaluate their maps.
The displayed colimit is computed by insertion of a section.
The actual comparison is the augmentation to \(U\), which is
independent of every diagonalization. A square of truncations
gives a map of the relations by applying truncation in each factor.
Here one refines the target partition by inverse images from the
lower precision and takes the full inverse images of these pieces
on the source. A cut of an individual fiber is a new presentation
and need not preserve a split projection.
For a composite the iterated relations of
Proposition~\ref{prop:affine-quotient} give the same augmentation
to the final target. One uses the split projections successively on
charts, pulling partitions back at each step and retaining the
intermediate families. The rank in such an iterated calculation adds,
as does the order of the determinant. This argument gives naturality
on the marked diagrams. It does not assert that splittings of the
free digits commute with truncation.

Lastly, a piecewise isomorphism on perfections identifies classes in
the modified ring by taking the reduced graph at a common Frobenius
stage and stratifying the two projections as above. Thus
\([B_N\to T]=[A_N\to T]\mathbb L_T^e\), giving the formula with
the sign in the statement. For the scalar comparison over a field
see \cite[Lemma~5.2]{NS}.
\end{proof}

\subsection{Relative densities and change of variables}

Use Definition~\ref{def:normalized} with \(X_{N,T}\) in place of
\(X_n\), finite constructible charts on perfections, and
\[
 \dim P_x\le j,\qquad
 \delta_{X/T}(P,j)=\sup_{t\to T}\dim P_t-j-Nd
\]
on a piece \(\langle P\to X_{N,T},j\rangle\). The maps inverted
are piecewise isomorphisms, piecewise affine space projections with
the rank added on the source, and adjunctions of pieces of bound
\(\le-b\) at precision \(b\). First take the colimit by truncation
pullback, then the limit over \(b\). Denote the resulting space by
\(\operatorname{Dens}^{\mathrm{Gr}}(X/T)\).
The normalized integral over \(T\) takes a presentation to
\[
                 \langle P\longrightarrow T,j+Nd\rangle .
\]
Its target uses the same definition over \(T\) with ambient dimension
zero. Smooth integration along \(X\to Z\) of relative dimension
\(r\), with \(Z/S\) smooth, uses \(P\to Z_{N,T}\) and integer
\(j+Nr\). This preserves the fiber bound and the virtual dimension.
The comparison under increase of precision is projection of the
lifts relative to the new base digits, of rank \(r\) per digit by
the coordinate calculation above. Composition, smooth base change
and the projection formula use, respectively, composition of the
structure maps, the Cartesian square of digit schemes and the same
fiber product at a common precision. These identifications respect
all further truncations. Optional pulled-back labels work as in
Section~\ref{sec:families}. The cochain augmentations realizing the
affine relations on charts are kept separately from this localization
of geometric presentations.

\begin{lemma}[Uniform arithmetic tail]\label{lem:green-tail}
Let \(g\) be a section of a line bundle on \(Y\), and assume that
on the generic fiber of every prescribed geometric base disk its
zero set contains no component. There exist \(b_0\ge0\) and
\(D\ge1\) independent of the disk such that for \(m>b_0\)
\[
 c_{Y/T}(\operatorname{ord}_\pi g\ge m)
              \ge \lceil(m-b_0)/D\rceil-1 .
\]
\end{lemma}

\begin{proof}
Use finitely many \'etale charts and trivializations. At a geometric
center over \(F\), lift the center by setting higher coordinate
digits to zero. In the completed relative coordinates about this
lift the section is a series in \(R_F[[z_1,\ldots,z_d]]\). It is
nonzero by the hypothesis and faithful flatness of local completion.
For any \(a,q\ge0\), the condition that some coefficient through
degree \(q\) has valuation at most \(a\) is open on the center chart
over \(T\). Indeed use the chosen lift through precision \(a+1\)
and the expansion on the relative diagonal neighborhood of order
\(q\). The coefficients there are obtained by evaluating the
relative Taylor coefficients at the lift. Their nonvanishing modulo
\(\pi^{a+1}\) is the union of open digit conditions. This calculation
also works on perfections, which preserve the underlying topology.
Increasing both bounds gives an open cover, so the least coefficient
valuation is bounded by some \(b_0\). For each \(0\le a\le b_0\)
the increasing opens as \(q\) grows stabilize by Noetherianity.
Thus the least valuation occurs through one common degree \(D\).

Divide the series by the corresponding power of \(\pi\).
If the reduction is a unit the fiber is empty. Otherwise a linear
change of parameters over the infinite residue field, lifted
invertibly over \(R_F\), makes the series distinguished in the
last coordinate of degree \(q\le D\). This change preserves digit
dimensions. By Weierstrass preparation it is a unit times a monic
polynomial in that coordinate. At precision \(m\) fix lifts of the
other \(d-1\) coordinates. Factoring over an algebraic closure of
the valued field, one root has distance of valuation at least
\((m-b_0)/q\) from every solution assigned to it. Such solutions
agree through \(\lceil(m-b_0)/q\rceil\) digits. This bounds the
dimension of the last-coordinate fiber by
\(m-\lceil(m-b_0)/D\rceil\), since it is contained in a finite
union of sets with fixed lower digits. Add at most \(d\) for the
center and \((d-1)(m-1)\) for the other digits. This gives the
claim, with empty high contact in relative dimension zero.
\end{proof}

\begin{theorem}[Arithmetic change of variables]\label{thm:green-change}
Let \(h:Y\to X\) be as in Theorem~\ref{thm:green-jacobian} with
the following hypotheses on every prescribed geometric base disk.
Either
\begin{enumerate}
\item the generic map is an isomorphism and the map on disks is
surjective, or
\item \(h\) is proper and the generic map is birational between
smooth integral varieties.
\end{enumerate}
Write \(E_e\) for the cylinder of order \(e\) of the relative
Jacobian determinant. Pullback is an equivalence
\[
 h^*:\operatorname{Dens}^{\mathrm{Gr}}(X/T)
      \xrightarrow{\ \simeq\ }
      \operatorname{Dens}^{\mathrm{Gr}}(Y/T).
\]
With \(h^\dagger\) given on \(E_e\) by pullback and increase of
the integer by \(e\), there are natural comparisons
\[
 \int_{X/T}P\simeq\int_{Y/T}h^\dagger P,\qquad
 \mu_{X/T}(A)=
 \sum_{e\ge0}\mathbb L_T^{-e}
        \mu_{Y/T}(h^{-1}A\cap E_e)
\]
for bounded densities and, in the scalar formula, cylinders \(A\).
The latter equality holds in the uniform completion. It holds
before completion if only bounded orders are needed and the
finite-order pieces exhaust the target. The comparisons commute
with change of the parameter \(T\) and with composition under the
same hypotheses.
\end{theorem}

\begin{proof}
On the first hypothesis generic uniqueness and separatedness give
injectivity. In the proper birational case the generic-fiber map is
an isomorphism near any point where its differential is invertible.
Indeed that point is isolated in its fiber, the fibers over the
normal target are geometrically connected by Stein factorization,
and properness gives finiteness near the resulting singleton fiber.
A finite birational map to a normal variety is an isomorphism.
Thus the entire finite-order locus is injective on disks.
By Theorem~\ref{thm:green-jacobian} the images \(A_e=h(E_e)\)
are disjoint cylinders.

In the proper case every target jet extends to a disk generically
in the isomorphism locus. In an affine neighborhood of its center
take a nonzero equation vanishing on the generic complement,
clearing denominators over the given disk. If all extensions lay
in that complement, its contact sets of every order would contain
the cylinder of the fixed jet. The proof of Lemma~\ref{lem:green-tail}
over this one parameter excludes this possibility. Properness
lifts the chosen disk. Under the first hypothesis every target
jet also has a lift. Thus, at a common sufficiently high precision
for \(e<m\), the complement of \(\bigcup_{e<m}A_e\) projects
into the image of the source jets of order at least \(m\).
Dimension of images on geometric fibers and
Lemma~\ref{lem:green-tail} show that both tails have codimension
tending uniformly to infinity. This argument only needs surjectivity
on jets, which can equivalently be checked for the finite type
constructible images on closed geometric points.

The fiber bound on presentations makes any family over a tail of
codimension at least \(b\) negligible at precision \(b\).
Finite partition and passage to the limit therefore decompose each
density space into the product of its restrictions to the exact
orders, using \(A_e\) on the target. On one such pair, pullback
along \(h_N\) increases virtual dimension by at most \(e\).
A quasi-inverse pulls a family at level \(N-e\) back by \(r_N\)
of \eqref{eq:green-recovery} after increasing \(N\) as necessary.
Indeed the two composites are truncation pullbacks by that equation.
These operations are continuous. The fibers of \(r_N\) have
dimension \(de-e\), since their inverse images under the rank
\(e\) projection \(h_N\) are the fibers of source truncation of
dimension \(de\). Thus the inverse does not increase the bound.
For the forward functor a precision loss of \(e\) on this factor
is harmless in the limit. On any prescribed finite set of factors
one uses their maximum loss. The product gives the asserted equivalence.

If \(P\to A_{e,N}\) has integer \(j\), the projection
\[
       P\times_{A_{e,N}}E_{e,N}\longrightarrow P
\]
is piecewise a perfected affine projection of rank \(e\).
Its two integers after integration are \(j+Nd+e\) and \(j+Nd\).
This is the comparison in the normalized category. On affine charts
it is implemented by \eqref{eq:green-augmentation} after base change.
The maps are the projections of the actual families. Composing them
gives the projection of the iterated fiber product, and determinant
orders add by the chain rule. The same projections for all subchains
supply the composition simplices. The comparisons commute with
truncation after applying the corresponding normalization maps and
with base change by the Cartesian descriptions. Finally the scalar
formula follows by applying \eqref{eq:green-mu} to the pieces and
using the tail bounds.
\end{proof}

The same argument applies to a sum of weighted cylinder presentations
when at each precision only finitely many terms of each integral
survive. This follows by comparing the finite families at that
precision. Formula~\eqref{eq:green-augmentation} gives a comparison
in categorical spectra on the specified charts. A comparison in
scissors \(K\)-theory retaining all symmetries would also have to
control the filtrations of the arithmetic translation groups.
Their Witt addition prevents a direct appeal to the vector bundle
argument for ordinary disks.

\addtocontents{toc}{\protect\clearpage}
\chapter{Applications}
\label{sec:applications}

The results in this chapter use three kinds of comparison.
An equivalence of diagrams includes the restriction and transition
maps. A comparison on pieces retains the cochains and their traces
after a specified subdivision. A comparison of realizations concerns
the indicated motives, classes or numerical integrals. These
distinctions matter even for a quadratic extension. Theorem~\ref{thm:transfer-node}
and Example~\ref{ex:endo-two} exhibit two different corrections to
the same point count.

\begin{center}
\small
\renewcommand{\arraystretch}{1.21}
\begin{tabular}{@{}p{0.35\linewidth}p{0.60\linewidth}@{}}
\toprule
\textbf{Sections} & \textbf{Main question}\\
\midrule
A\quad\S\S\ref{sec:examples}--\ref{sec:stable-specialization}\par Birational geometry &
How do contact orders detect crepancy and singularities? How can we recover the stable birational volume of a Newton degeneration?\\
B\quad\S\S\ref{sec:angularjets}--\ref{sec:KS}\par Monodromy &
How do the angular jets glue? Which Kummer classes persist and where does the integral identity apply?\\
C\quad\S\ref{sec:tame-disks}\par Tame quotients &
How do twisted jets determine the age? How do the two spaces of lifts of a quotient jet compare?\\
D\quad\S\S\ref{sec:wildcharts}--\ref{sec:frobfamilies}\par Wild ramification &
Which bounds yield summability? How do the conductor and the full sequence of elementary divisors change?\\
E\quad\S\S\ref{sec:green-applications}--\ref{sec:orbital-fourier}\par Harmonic analysis &
How do Greenberg parameters, phase cancellation and Fourier transforms control arithmetic integrals?\\
F\quad\S\S\ref{sec:local-endoscopy}--\ref{sec:hall-transfer}\par Local endoscopy &
What does a transfer identity say about attached cochains, flags, Frobenius orbits and Hecke correspondences?\\
G\quad\S\S\ref{sec:hitchin-stabilization}--\ref{sec:higgs-endoscopy}\par Global endoscopy &
What is the contribution of an auxiliary place? What is detected on a singular Hitchin fiber of a twisted sector?\\
\bottomrule
\end{tabular}
\end{center}

For the scope and limitations of the comparisons see
Section~\ref{sec:questions}.

\bigskip
\addtocontents{toc}{\protect\par\protect\addvspace{7pt}\protect\noindent{\protect\textbf{A\quad Birational geometry and specialization}}\protect\par\protect\nobreak\protect\vspace{2pt}}
\markboth{Birational geometry}{}
\noindent{\bfseries\large A\qquad Birational geometry and specialization}\par
\smallskip\noindent We use the perfect-field conventions of Chapter~\ref{part:fields}.
Formulas using monomial principalization have the geometric
hypotheses stated in that chapter.

\section{Contact orders and the blowup of the plane}\label{sec:examples}

\subsection{From restrictions to a series}

Let \(\mathfrak{a}\) be a nonzero coherent ideal on a smooth irreducible
variety \(X\) of dimension \(d\). For \(m\ge0\) put
\[
 F_m=\{\gamma\in |J_\infty(X)|\mid
           \operatorname{ord}_\gamma(\mathfrak{a})\ge m\},
 \qquad A_m=F_m\setminus F_{m+1}.
\]
Represent an arc by a morphism \(\operatorname{Spec}L[[t]]\to X\)
for a field extension \(L/k\). Choose local generators of the ideal at
its center. The arc
belongs to \(F_m\) when the pullback of each generator has vanishing
coefficients in degrees \(0,\ldots,m-1\). It belongs to \(A_m\) when,
in addition, some generator has nonzero coefficient of degree \(m\).
Thus the contact order \(m\) selects a cylinder, while the jet level
\(n\ge m\) specifies a stage of its tower.

Keep the closed restrictions
\[
 \mu_{X,\bullet}^{\mathrm{cat}}(J_\infty(X))=\mu_{X,\bullet}^{\mathrm{cat}}(F_0)\longrightarrow
 \mu_{X,\bullet}^{\mathrm{cat}}(F_1)\longrightarrow\mu_{X,\bullet}^{\mathrm{cat}}(F_2)\longrightarrow\cdots
\]
and their restrictions to open subcylinders. By localization, the fiber
of the arrow from \(F_m\) to \(F_{m+1}\) is \(\mu_{X,\bullet}^{\mathrm{cat}}(A_m)\).
The sequence of these fibers is a formal series with coefficients in
\(\operatorname{Tow}(\operatorname{CatSH}(k))\), that is, an object of
\(\prod_{m\ge0}\operatorname{Tow}(\operatorname{CatSH}(k))\).
The diagram also records how the pieces attach. Over \(k=\mathbb{C}\), the geometric motives
\(Z(A_m)\) of Section~\ref{sec:compactcomparison} give another way to
record the individual coefficients.

With the traces and ambient markings retained,
Theorem~\ref{thm:cattoK} gives the sequences of spectral volumes
of \(F_m\) and \(A_m\). The cut \(F_m=A_m\amalg F_{m+1}\)
gives a path
\[
 \mu_X^K(F_m)\simeq\mu_X^K(A_m)+\mu_X^K(F_{m+1}).
\]
Theorem~\ref{thm:Ktoclassical} recovers the coefficients of the
completed classical series from these points. To keep the
coefficients before completion, apply Theorem~\ref{thm:reconstruct}
directly to obtain the two classical series
in \(\mathcal{M}_k[[T]]\),
\[
 P_{\mathfrak{a}}(T)=\sum_{m\ge0}\mu_X(F_m)T^m,
 \qquad
 Z_{\mathfrak{a}}(T)=\sum_{m\ge0}\mu_X(A_m)T^m .
\]
We include order zero and forget any action by reparametrization.
The equality \(\mu_X(A_m)=\mu_X(F_m)-\mu_X(F_{m+1})\) gives
\[
 T Z_{\mathfrak{a}}(T)=(T-1)P_{\mathfrak{a}}(T)+[X]\mathbb{L}^{-d}.
\]

\subsection{The contribution of a divisor}

For the unit ideal only order zero contributes. Otherwise choose a
log resolution \(h\colon Y\to X\) of \(\mathfrak{a}\) that is an
isomorphism over \(X\setminus V(\mathfrak{a})\), as in the proof of
\eqref{eq:contactbound}. In characteristic zero such a model exists
by \cite[Theorem~1.0.1]{W}. In positive characteristic we assume
monomial principalization as in \cite[Theorem~J(i)]{Res}. The formula
uses only the resulting morphism and its normal crossings divisor. Write
\[
 \mathfrak{a}\mathcal{O}_Y=\mathcal{O}_Y\left(-\sum_{i\in I}N_iD_i\right),
 \qquad
 K_{Y/X}=\sum_{i\in I}(\nu_i-1)D_i .
\]
The divisors \(D_i\) have simple normal crossings, \(N_i>0\), and
\(\nu_i-1\ge0\) is the order of the Jacobian determinant along \(D_i\).
For \(J\subseteq I\) let \(D_J^\circ\) be the locus of points lying on
exactly the divisors indexed by \(J\). In particular,
\(D_\varnothing^\circ=Y\setminus\bigcup_i D_i\).

On \(J_\infty(Y)\), the inverse image of \(F_m\) is the closed condition
\(\sum_iN_i\operatorname{ord}_t D_i\ge m\).
One can express it as a finite union of intersections of lower bounds
on the orders, since truncating each order at \(m\) preserves the test.
The resulting union is the saturated source test for \(F_m\) in
Proposition~\ref{prop:marked}. Taking successive localization fibers
in the individual directions gives the towers for simultaneous exact
orders. On bounded Jacobian orders the ambient trace is available by
Lemma~\ref{lem:boundedpush}.

\begin{proposition}[Contact formula, cf.\ {\cite{DL}}]\label{prop:contacts}
In \(\mathcal{M}_k[[T]]\) one has
\begin{equation}\label{eq:resolution}
 Z_{\mathfrak{a}}(T)=
 \mathbb{L}^{-d}\sum_{J\subseteq I}[D_J^\circ]
 \prod_{i\in J}
 \frac{(\mathbb{L}-1)\mathbb{L}^{-\nu_i}T^{N_i}}
      {1-\mathbb{L}^{-\nu_i}T^{N_i}} .
\end{equation}
\end{proposition}

\begin{proof}
Fix a center stratum \(D_J^\circ\) and positive integers \(k_i\) for
\(i\in J\). The cylinder \(B\) with these centers and orders has
contact order \(m=\sum_{i\in J}N_i k_i\) with the pulled-back ideal
and Jacobian order \(e=\sum_{i\in J}(\nu_i-1)k_i\).
At every jet level \(n\ge m\) one has
\[
 [\pi_n(B)]=[D_J^\circ](\mathbb{L}-1)^{|J|}
                \mathbb{L}^{nd-\sum_{i\in J}k_i}.
\]
Indeed, in local \'etale coordinates adapted to the divisor, each normal
direction uses \(k_i-1\) zero coefficients and one nonzero coefficient
among the \(n\) coefficients after the center. All other coefficients
are free. A finite partition of the center stratum subordinate to these
charts gives the displayed class.

Every arc of finite contact order on \(X\) lifts uniquely over its own
field, by properness and the isomorphism away from \(V(\mathfrak{a})\). For fixed \(m\) only
finitely many choices of \(J\) and the \(k_i\) occur. Choose a common
level \(n\ge m\) with \(n\ge2e\) and \(n-e\ge m\) for each choice.
By Theorem~\ref{thm:jet} all lifts of the same target jet agree through
degree \(n-e\), which determines all the prescribed orders since
\(k_i\le m\). Every jet in \(\pi_n(A_m)\) prolongs over its residue field by smoothness,
so the images partition \(\pi_n(A_m)\). The piecewise trivial affine
fibrations of Theorem~\ref{thm:jet} on these images have relative
dimension \(e\). This uses actual trivializations on strata to compute
classes in the ordinary Grothendieck ring. The contribution
of \(B\) to \(\mu_X(A_m)\) is therefore
\[
 [\pi_n(B)]\mathbb{L}^{-(n+1)d-e}
   =\mathbb{L}^{-d}[D_J^\circ]
      \prod_{i\in J}\bigl((\mathbb{L}-1)\mathbb{L}^{-\nu_i k_i}\bigr).
\]
Multiplying by \(T^m\) and summing independently over each \(k_i\ge1\)
gives \eqref{eq:resolution}. The empty product gives the constant term. The count uses orders alone,
so it also applies when the characteristic divides some \(N_i\).
No extraction of roots of a leading coefficient is required.
\end{proof}

\subsection{Lifting a plane arc}

Section~\ref{sec:plane} described the attachment over jets with
\(x_1\ne0\). We now compute the scalar contribution of every
finite order and compare it with the differential obstruction.

Let \(X=\mathbb{A}^2\), \(\mathfrak{m}=(x,y)\), and
\(h\colon Y=\operatorname{Bl}_0X\to X\). Both
\(\mathfrak{m}\mathcal{O}_Y\) and the Jacobian ideal cut out
the exceptional curve \(E\simeq\mathbb{P}^1\) with multiplicity one.
Thus the Jacobian order loci of Section~\ref{sec:relative} satisfy
\[
 E_e=J_\infty(h)^{-1}(A_e),\qquad
 A_e=\{\min(\operatorname{ord}_t x,\operatorname{ord}_t y)=e\}.
\]

The two restrictions for \(F_e\) and \(F_{e+1}\) recover at level \(e\)
the pair of leading coefficients \((x_e,y_e)\ne(0,0)\).
The chart \(x_e\ne0\) gives \(\mathbb{G}_m\times\mathbb{A}^1\), and
the remaining locus gives \(\mathbb{G}_m\). The unit fibers of the two
traces give the class \((\mathbb{L}-1)\mathbb{L}+(\mathbb{L}-1)=\mathbb{L}^2-1\).
Consequently
\begin{equation}\label{eq:planevolume}
 \mu_X(A_e)=(\mathbb{L}^2-1)\mathbb{L}^{-2(e+1)}
            =(1-\mathbb{L}^{-2})\mathbb{L}^{-2e}.
\end{equation}

For \(e\ge1\) the center of a lift is the direction
\([x_e:y_e]\in E\). At level \(e\) on \(Y\), after choosing this
center, there is one nonzero normal coefficient and there are \(e\)
free tangential coefficients. Hence
\begin{equation}\label{eq:planelift}
 \mu_Y(E_e)=[\mathbb{P}^1](\mathbb{L}-1)\mathbb{L}^e\mathbb{L}^{-2(e+1)}
            =(1-\mathbb{L}^{-2})\mathbb{L}^{-e}.
\end{equation}
The last expression also holds for \(e=0\), since the centers then
range over \(Y\setminus E\simeq X\setminus\{0\}\).
Division of power series explains the extra \(e\) free coefficients.

On \(x_e\ne0\) use the chart \(x=u,\ y=uv\).
To recover \(v\) through degree \(n\) one computes
\[
 v=\frac{y/t^e}{x/t^e}\pmod{t^{n+1}}.
\]
The denominator is a unit, so target degree \(n+e\) suffices.
At target level \(e\) we know only \(v_0\), leaving
\(v_1,\ldots,v_e\) free in a lift at the same level.
For \(x=t^e\) and \(y=c\,t^{n+e}\), varying \(c\) changes the
coefficient \(v_n\) and leaves every lower target coefficient fixed.
This realizes the optimal delay of Theorem~\ref{thm:delay}.
The other chart exchanges \(x\) and \(y\).

In the same chart the differential has Smith exponents \(0,e\), since
\[
 dh=\begin{pmatrix}1&0\\ v&u\end{pmatrix}
       \sim\begin{pmatrix}1&0\\0&u\end{pmatrix}.
\]
The equations \(\dot x=\dot u\) and \(\dot y=v\dot u+u\dot v\)
show that over an extension field \(L\) a velocity lifts exactly when
\(\dot y-v\dot x\in t^e L[[t]]\).
For finite \(L/k\), Proposition~\ref{prop:dualtest} detects this
condition on dual numbers at jet levels \(n\ge 2e\). Over every \(L\)
the condition imposes \(e\) independent linear equations. Here the maximum Smith exponent and the sum of the exponents
coincide. Proposition~\ref{prop:velocities} gives normalized
class \(\mathbb{L}^{-e}\) for the liftable velocities, exactly the factor
in \(\mu_X(A_e)=\mathbb{L}^{-e}\mu_Y(E_e)\).

\subsection{Summing the orders}

The unique scheme point of infinite order is the constant arc at the origin.
It has codimension at least \(2m\) for every \(m\), since \(F_m\)
imposes \(2m\) zero coefficients. Give it weight zero and put
\[
 I_s=\int_{J_\infty(X)}\mathbb{L}^{-s\operatorname{ord}_t\mathfrak{m}}\,d\mu_X
 \qquad(s\in\mathbb{Z}).
\]
By \eqref{eq:planevolume} the term of order \(e\) has exact filtration
\((s+2)e\). The sum converges precisely for \(s>-2\), and then
\begin{equation}\label{eq:planeintegral}
 I_s=(1-\mathbb{L}^{-2})\sum_{e\ge0}\mathbb{L}^{-(s+2)e}
       =\frac{1-\mathbb{L}^{-2}}{1-\mathbb{L}^{-(s+2)}}.
\end{equation}
On \(Y\) we can recover each summand from the relative cotangent
complex. Fix \(e\), put \(r=\max(1,e)\) and take \(n\ge 2r\).
The Smith exponents \(0,e\) give \(d_r=e\) on \(\pi_n(E_e)\).
By Proposition~\ref{prop:exteriorweight} the \(i\)-th exterior
power gives multiplicity \(\binom{e}{i}\). Thus the contribution
of \(E_e\) is
\[
 \mu_Y(E_e)\mathbb{L}^{-se}
       \sum_{i=0}^e\binom{e}{i}(\mathbb{L}^{-1}-1)^i
   =\mu_Y(E_e)\mathbb{L}^{-(s+1)e}
   =(1-\mathbb{L}^{-2})\mathbb{L}^{-(s+2)e}.
\]

For \(s=-1\) the density with weight \(\mathbb{L}^e\) on \(A_e\)
is unbounded but integrable. Its ordinary pullback has divergent
integral. Indeed, by
\eqref{eq:planevolume} and \eqref{eq:planelift},
\[
 \mathbb{L}^e\mu_X(A_e)=(1-\mathbb{L}^{-2})\mathbb{L}^{-e},
 \qquad
 \mathbb{L}^e\mu_Y(E_e)=1-\mathbb{L}^{-2}.
\]
On \(X\) the terms tend to zero in the dimension filtration.
On \(Y\) they are constant and lie outside \(F^1\), so the sum
diverges. The Jacobian factor \(\mathbb{L}^{-e}\) cancels the
weight on each \(E_e\). Since the arcs contained in \(E\) have
measure zero, Theorem~\ref{thm:weighted} gives
\(I_{-1}=[Y]\mathbb{L}^{-2}=1+\mathbb{L}^{-1}\).

\section{Crepancy and preservation of integration}\label{sec:crepant}

Work over a perfect field \(k\). Fix a diagram
\begin{equation}\label{eq:crepantspan}
             X\xleftarrow{\ f\ } Z\xrightarrow{\ g\ }Y
\end{equation}
of proper birational morphisms between smooth irreducible \(d\)-folds.
We call this diagram \emph{crepant} if \(K_{Z/X}=K_{Z/Y}\) as divisors
on \(Z\). These are the effective divisors of the two Jacobian ideals,
or equivalently the differences computed using the same rational top
form on the common function field. Neither morphism need have zero
relative canonical divisor.

We work with the bounded densities of
Section~\ref{sec:spectralbounded}. By
Corollary~\ref{cor:Kspectralinverse}, ordinary pullback induces a
continuous equivalence of the underlying completed spectra
\[
       T_{f,g}=Q_g^K\circ f^*\colon\widehat{\operatorname{Dens}^K(X)}
                                \xrightarrow{\ \simeq\ }\widehat{\operatorname{Dens}^K(Y)}.
\]
In particular the transport is defined before making any assumption
about the two Jacobians. We compare maps with target
\(\widehat{K(\operatorname{Var}_k)[\mathbb{L}^{-1}]}\).

\begin{theorem}[Detecting crepancy by integration]\label{thm:crepanttransport}
For the fixed diagram \eqref{eq:crepantspan} the following are equivalent.
\begin{enumerate}
\item The diagram is crepant.
\item There is a homotopy of maps of spectra
\begin{equation}\label{eq:crepantintegrals}
                 \int_Y^K\circ T_{f,g}\simeq\int_X^K .
\end{equation}
\item For every cylinder \(B\) on \(X\), the points
\(\int_Y^K T_{f,g}(1_B)\) and \(\mu_X^K(B)\) have the same image
in \(\widehat{\mathcal{M}}_k\) under the comparison at each precision.
\end{enumerate}
For a crepant diagram the comparison in \eqref{eq:crepantintegrals}
is compatible with further proper birational refinements of \(Z\)
by smooth irreducible varieties.
\end{theorem}

\begin{proof}
Suppose first that the divisors agree. The Jacobian ideals are the
same invertible ideal on \(Z\). Thus the cylinders of every finite
order agree, and the two points \(\Delta_f^K,\Delta_g^K\) in
\eqref{eq:spectraljacobian} have the same presentations, including
the comparisons between precisions. For a density \(b\) on \(X\)
we obtain
\begin{equation}\label{eq:transportproof}
 \begin{aligned}
  \int_Y^K Q_g^K f^* b
     &\simeq \int_Z^K (f^*b)\,\Delta_g^K\\
     &\simeq \int_Z^K (f^*b)\,\Delta_f^K
      \simeq \int_X^K b .
 \end{aligned}
\end{equation}
The first and last comparisons are Corollary~\ref{cor:Kspectralinverse}
and Theorem~\ref{thm:spectralchange}. In the middle we identify
the two multiplication maps via the displayed presentations of the
densities. Hence these are homotopies of maps, including on higher
homotopy groups.

For a refinement \(u\colon W\to Z\), the determinant chain rule gives
\(K_{W/X}=K_{W/Z}+u^*K_{Z/X}\), and likewise over \(Y\). In particular
the refined diagram is crepant. Ordinary pullback and its inverse give
\[
 T_{fu,gu}\simeq Q_g^K Q_u^K u^* f^*\simeq T_{f,g}.
\]
To compare \eqref{eq:transportproof} with its refinement, first
precompose the inverse comparison for \(gu\) with
\((fu)^*\). The composition comparison of
Corollary~\ref{cor:Kspectralinverse} factors it through the one for
\(g\), using \(Q_u^K u^*\simeq\operatorname{id}\). On the common
model the next comparison is
\[
 \int_Z^K (f^*b)\,\Delta_g^K
 \simeq\int_W^K ((fu)^*b)\,(u^*\Delta_g^K)\,\Delta_u^K .
\]
Replacing \(g\) by \(f\) gives the same comparison here, since the
input on \(Z\) is the same. For either composite the identification
of weights in \eqref{eq:spectralchain} is given by the same partition
by the order on \(Z\) and the order of \(u\), with the same addition
of indices. The two composition triangles of
Theorem~\ref{thm:spectralchange} therefore identify the refined
comparison with \eqref{eq:transportproof}. For a string of refinements
the identical order partitions and shifts give the same identification
on every face, so the higher comparisons follow from the same theorem.

The second assertion implies the third by
Theorem~\ref{thm:Ktoclassical}. We take components at each precision
and then pass to the inverse limit, as in \eqref{eq:pi0precision}.

Conversely, let \(D\) be any prime component of the union of the two
Jacobian supports, and write
\[
         e_f=\operatorname{ord}_D K_{Z/X},\qquad
         e_g=\operatorname{ord}_D K_{Z/Y}.
\]
Either integer may be zero. Choose a nonempty smooth open
\(U\subset D\) disjoint from all other components of the union.
Such an open exists by perfectness. Let \(C\) be the cylinder of
arcs centered on \(U\) with contact exactly one with \(D\).
Its first jets form the complement of \(T_U\) in \(T_Z|_U\), of
dimension \(2d-1\). Thus \(c_Z(C)=1\). On this whole cylinder the
two Jacobian orders are \(e_f,e_g\).

Set \(B_f=J_\infty(f)(C)\) and \(B_g=J_\infty(g)(C)\). The cylinder
image calculation in Section~\ref{sec:measure} gives cylinders with
\[
 \begin{aligned}
 J_\infty(f)^{-1}(B_f)&=C,& c_X(B_f)&=1+e_f,\\
 J_\infty(g)^{-1}(B_g)&=C,& c_Y(B_g)&=1+e_g .
 \end{aligned}
\]
Indeed one uses level \(n\ge\max(2e,1+e)\) separately for each map.
At a common sufficiently high level the pullbacks of the indicator
families are both the indicator of \(C\), after reduction and the
usual constructible cuts. It follows that
\(T_{f,g}(1_{B_f})\simeq 1_{B_g}\). The third assertion gives
\(\mu_X(B_f)=\mu_Y(B_g)\). Applying
Lemma~\ref{lem:topdim} to the constructible sets at defining jet
levels shows that the two classes have exact filtration degrees \(1+e_f\) and \(1+e_g\).
Equality forces \(e_f=e_g\). This tests every possible coefficient
of the difference of divisors.
\end{proof}

The transport just used is on normalized densities. The comparison
does not reconstruct the attaching maps of the marked cochains
forgotten by the localization of Definition~\ref{def:normalized}.

\begin{corollary}[Classes and fibers]\label{cor:crepantfibers}
For a crepant diagram one has \([X]=[Y]\) in
\(\widehat{\mathcal{M}}_k\). Suppose in addition that
\(p\colon X\to V\) and \(q\colon Y\to V\) are morphisms to a
\(k\)-variety \(V\) with \(pf=qg\). For every constructible
\(C\subset V\), taking classes after reduction, one has
\[
                     [p^{-1}C]=[q^{-1}C]
                     \quad\text{in }\widehat{\mathcal{M}}_k .
\]
\end{corollary}
\begin{proof}
Ordinary pullback preserves the identity family. Thus the transport
takes \(1_X\) to \(1_Y\), and their integrals specialize to
\([X]\mathbb{L}^{-d}\) and \([Y]\mathbb{L}^{-d}\).
For the second assertion take the cylinders with centers in
\(p^{-1}C\) and \(q^{-1}C\). Their pullbacks to \(Z\) coincide
because taking the center commutes with a morphism. Consequently
the transport identifies their indicators. Apply
Theorem~\ref{thm:crepanttransport}, compute the scalar volumes at
level zero, and multiply by the unit \(\mathbb{L}^d\).
\end{proof}

We record the realization used both here and for stringy invariants.
For a complex variety \(P\) let
\[
 E(P;u,v)=\sum_{i,p,q}(-1)^i
 h^{p,q}\bigl(H_c^i(P,\mathbb{Q})\bigr)u^pv^q
\]
be its Hodge--Deligne polynomial, with Hodge numbers taken on the
weight graded pieces. The exact sequence for compact supports and
the K\"unneth isomorphism in mixed Hodge theory
\cite{DeligneHodge,BatyrevStringy} give additivity and multiplicativity.
In particular \(E(\mathbb{A}^1;u,v)=uv\).

\begin{lemma}\label{lem:completedHodge}
For every integer \(r\ge1\), the assignment
\([P]\mapsto E(P;U^r,V^r)\) extends to a ring map
\[
 \widehat{\mathcal{M}}_{\mathbb{C}}\longrightarrow
               \mathbb{Z}[[U^{-1},V^{-1}]][U,V].
\]
\end{lemma}
\begin{proof}
Every exponent of either variable in \(E(P;u,v)\) is at most
\(\dim P\). Indeed, stratify \(P\) into smooth affine pieces, take
smooth projective compactifications by resolution, and subtract the
lower-dimensional boundaries by induction. The bound on smooth
projective varieties follows from their Hodge decomposition.
A generator \([P]\mathbb{L}^{-j}\) of filtration \(p\) therefore has
both exponents at most \(-rp\) after substitution. For a Cauchy
sequence the two exponents are uniformly bounded above, and each
coefficient stabilizes. This gives a limit in the displayed ring,
unchanged on adding a sequence tending to zero. Each coefficient
of a product uses only finitely many pairs of exponents under the
uniform upper bounds. This proves multiplicativity.
\end{proof}

\begin{corollary}[Kontsevich, cf.\ {\cite[\S4.7]{LoeserNotes}}]
\label{cor:crepantHodge}
Smooth projective complex varieties admitting a crepant diagram
\eqref{eq:crepantspan} have equal Hodge numbers. In particular this
holds for birational smooth projective complex varieties with
trivial canonical bundles. For two crepant resolutions of a common
normal \(\mathbb{Q}\)-Gorenstein complex variety, the fibers over
each closed point have equal Hodge--Deligne polynomials.
\end{corollary}
\begin{proof}
Apply Lemma~\ref{lem:completedHodge} with \(r=1\) to
Corollary~\ref{cor:crepantfibers}. For a smooth projective variety
the coefficient of \(u^pv^q\) is \((-1)^{p+q}h^{p,q}\) by purity.

For the assertion about trivial canonical bundles, resolve the closure
of the graph of the birational map to obtain \(Z\). The effective
Jacobians \(K_{Z/X}\) and \(K_{Z/Y}\) are linearly equivalent since
both represent \(K_Z\). The former is exceptional over \(X\).
Indeed a proper birational morphism to a smooth variety is an
isomorphism near every codimension-one point of the target. Its
rational inverse extends over the local discrete valuation ring by
properness, hence over a neighborhood by finite presentation, and
the inverse identities extend there by separatedness. If
\(K_{Z/Y}-K_{Z/X}=\operatorname{div}_Z(a)\), pushing down to \(X\)
gives an effective principal divisor \(\operatorname{div}_X(a)\).
Normality and projectivity make \(a\) constant, as required.

For two crepant resolutions \(p,q\), resolve the closure of the
graph over their common base. On the resulting common model
\(f^*K_X=(pf)^*K_V=(qg)^*K_V=g^*K_Y\) for compatible choices of
canonical divisors. This gives the required crepant diagram, and the
fiber assertion follows by taking \(C\) to be the given point.
\end{proof}

\section[Log canonical thresholds from marked convergence]{The log canonical threshold from marked convergence}\label{sec:threshold}

Let \(X\) be smooth irreducible of dimension \(d\) over a perfect
field \(k\). A prime divisor \(P\) over \(X\) lies on a normal
integral variety \(M\) with a proper birational morphism
\(p\colon M\to X\). Its log discrepancy is
\[
               A_X(P)=1+\operatorname{ord}_P K_{M/X},
\]
where the relative canonical divisor is computed near the generic
point of \(P\). We first give a local estimate also used in the
stringy comparison.

\begin{lemma}[Divisorial estimate]\label{lem:sncdiscrepancy}
Let \(h\colon Y\to X\) be proper birational with \(Y\) smooth, and
let \(D_i\) be the components of a simple normal crossings divisor on
\(Y\). For a prime divisor \(P\) over \(X\), set
\(b_i=\operatorname{ord}_P D_i\) using its center on \(Y\). Then
\begin{equation}\label{eq:sncestimate}
 A_X(P)=A_Y(P)+\operatorname{ord}_P K_{Y/X},\qquad
 A_Y(P)\ge\max\left\{1,\sum_i b_i\right\}.
\end{equation}
Here \(A_Y(P)\) can be computed from the rational map to \(Y\)
near the generic point of \(P\).
\end{lemma}
\begin{proof}
Write \(P\subset M\) on a normal model over \(X\).
Properness of \(h\) extends the map from the function field to
\(\operatorname{Spec}\mathcal{O}_{M,P}\). Spreading out over a
neighborhood of the generic point of \(P\) gives a morphism to \(Y\).
Shrink this neighborhood to be smooth, using normality in
codimension one and perfectness of \(k\). The chain rule for the
two determinants gives the equality, and regularity of the
determinant for the map to \(Y\) gives \(A_Y(P)\ge1\).

Choose local equations \(z_i\) of the components through the center
on \(Y\). Their differentials extend to a basis of the differentials
on \(Y\) near that point. With \(t\) a uniformizer along \(P\), the
pullbacks are \(t^{b_i}u_i\) for units \(u_i\) and \(b_i>0\).
In the wedge of a pulled-back basis the factors in question are
\[
                   t^{b_i}du_i+b_i t^{b_i-1}u_i\,dt .
\]
At most one factor can contribute \(dt\). Thus the determinant
vanishes to order at least \(\sum_i b_i-1\). Vanishing of some
\(b_i\) in the field does not affect this lower bound.
\end{proof}

Let \(\mathfrak{a}\) be a nonzero proper coherent ideal on \(X\).
We use the divisorial definition
\[
 \operatorname{lct}_X(\mathfrak{a})
  =\inf_{\operatorname{ord}_P\mathfrak{a}>0}
             \frac{A_X(P)}{\operatorname{ord}_P\mathfrak{a}}.
\]
Suppose that \(\mathfrak{a}\) admits the simple normal crossings
model of Section~\ref{sec:examples}, with data \(h,Y,D_i,N_i,\nu_i\)
as there. In positive characteristic the following argument assumes
such a model. Denote by \(B\) the closed subscheme cut out by
\(\mathfrak{a}\), with its given scheme structure. Set
\(v(\gamma)=\operatorname{ord}_\gamma\mathfrak{a}\), and for each
real \(s\ge0\) consider the integer weight
\begin{equation}\label{eq:thresholdweight}
  \alpha_s(\gamma)=
  \begin{cases}
     -\lfloor s v(\gamma)\rfloor & v(\gamma)<\infty,\\
     \infty & v(\gamma)=\infty .
  \end{cases}
\end{equation}
The convention on the second line assigns zero contribution.
In particular no real power of \(\mathbb{L}\) is involved.

\Needspace{12\baselineskip}
\begin{theorem}[Threshold of marked convergence]\label{thm:markedthreshold}
The net of marked Laurent systems of
Theorem~\ref{thm:catweighted} for \(\alpha_s\) converges exactly for
\[
                     0\le s<\operatorname{lct}_X(\mathfrak{a}).
\]
The threshold is given by
\begin{equation}\label{eq:thresholdjets}
 \operatorname{lct}_X(\mathfrak{a})
 =\min_i\frac{\nu_i}{N_i}
 =\min_{m\ge1}\frac{c_X(F_m)}{m}
 =d-\max_{m\ge1}\frac{\dim J_{m-1}(B)}{m},
 \qquad F_m=\{v\ge m\}.
\end{equation}
At the threshold infinitely many individual weight levels are
visible at precision one. The same interval of convergence holds
for the compatible spectral sums and for the scalar integrals.
\end{theorem}

\begin{proof}
Put \(\lambda=\min_i\nu_i/N_i>0\). On the chosen model,
\(\operatorname{ord}_P\mathfrak{a}=\sum_iN_i b_i\). By
Lemma~\ref{lem:sncdiscrepancy},
\[
 A_X(P)\ge\sum_i b_i+\sum_i(\nu_i-1)b_i
          =\sum_i\nu_i b_i\ge\lambda\operatorname{ord}_P\mathfrak{a} .
\]
A minimizing \(D_i\) realizes equality in the ratio. This proves
the first equality of \eqref{eq:thresholdjets}.

Write \(A_m=\{v=m\}\) for \(m\ge0\). By
\eqref{eq:contactrays}, \(c_X(F_m)\ge m\lambda\) for \(m\ge1\), and
for a minimizing index \(i\)
\begin{equation}\label{eq:criticalorders}
        c_X(F_{qN_i})=c_X(A_{qN_i})=q\nu_i
                    \qquad(q\ge1).
\end{equation}
In particular \(\{v=\infty\}\) has infinite codimension and the
second minimum in \eqref{eq:thresholdjets} is attained.
The equations defining \(F_m\) require that the \((m-1)\)-jet factor
through \(B\). Every such jet extends to an arc on the smooth
ambient \(X\). Hence
\[
  F_m=\pi_{m-1}^{-1}\bigl(|J_{m-1}(B)|\bigr),\qquad
  c_X(F_m)=md-\dim J_{m-1}(B).
\]
The scheme \(B\) is used before taking jets. Reduction after
forming its jet scheme preserves the displayed dimension.
This proves the last equality.

For \(s>0\) and \(j\in\mathbb{Z}\), the level
\(B_j(s)=\{\alpha_s=j\}\) is the finite union of \(A_m\) for
\(-\lfloor sm\rfloor=j\). Thus it is a cylinder. For every such
\(m\), including \(m=0\),
\[
          c_X(A_m)+j\ge m\lambda-\lfloor sm\rfloor
                           \ge m(\lambda-s).
\]
If \(s<\lambda\), the minimum of the right side over each occupied
level tends to \(+\infty\) off finite sets of levels, since a bounded
set of orders meets only finitely many levels. Codimension of a
union is the infimum of the codimensions. Thus
\(c_X(B_j(s))+j\to+\infty\) off finite sets. For \(s=0\) there is
only one finite weight level, the complement of a negligible set.

Suppose now \(s\ge\lambda\) and take
\(j_q=-\lfloor s qN_i\rfloor\) for the same index as in
\eqref{eq:criticalorders}. Then \(j_q\to-\infty\), and
\[
           c_X(B_{j_q}(s))+j_q
               \le q\nu_i-\lfloor s qN_i\rfloor\le0 .
\]
At \(s=\lambda\) the lower bound already proved gives equality,
and \(j_q=-q\nu_i\) are distinct. Adding a previously unused such
level changes the marked union at precision one by the virtual
codimension test of Section~\ref{sec:weight}. The convergence
criterion of Theorem~\ref{thm:catweighted} gives both directions.
Corollary~\ref{cor:Kmeasurable} and Theorem~\ref{thm:weighted}
give the spectral and scalar assertions.
\end{proof}

The jet identity is Musta\c{t}\u{a}'s formula
\cite[Corollary~0.2]{MustataJets}. Ein, Lazarsfeld and
Musta\c{t}\u{a} \cite{ELM} give a proof using contact loci in
characteristic zero. Zhu \cite[Theorem~B]{Zhu} proves the infimum
formula over perfect fields without assuming resolution.
Here the specified model
gives the orders \eqref{eq:criticalorders} witnessing failure of
marked convergence already at the endpoint.

\subsection{Finite tests for minimal log discrepancies and irreducibility}
\label{sec:centered-jets}

Keeping the center of a contact cylinder gives a finite list of jet
levels that works simultaneously at all log canonical points of a
fixed local complete intersection. The list depends on the chosen
embedded resolution.

Work over \(\mathbb C\). Let \(B\subset X\) be an irreducible reduced
local complete intersection of positive dimension \(n\) and
codimension \(r>0\) in the smooth \(d\)-fold \(X\). Use the model of
Section~\ref{sec:examples} for its defining ideal. For a nonempty
proper closed subset \(W\subset B\), denote by \(J_{m-1}(B)_W\) the
inverse image of \(W\) under evaluation at the center, and put
\[
 \begin{aligned}
  a_i&=\nu_i-rN_i,\qquad
  c_J(W)=d-|J|-\dim(D_J^\circ\cap h^{-1}W),\\
  \mathcal S&=\left\{\sum_{i\in J}N_i\ \middle|\
                         \varnothing\ne J\subseteq I\right\}.
 \end{aligned}
\]
We put \(c_J(W)=+\infty\) for an empty intersection. A finite value
is the codimension of the allowed centers in the indicated stratum.

\begin{theorem}[A resolution-dependent jet bound]\label{thm:centered-mld}
Suppose \(B\) is normal and log canonical in a neighborhood of \(W\).
Let \(\operatorname{mld}_W(B)\) denote the infimum of log discrepancies
of divisors over \(B\) with center contained in \(W\). Then
\begin{equation}\label{eq:centered-mld}
 \begin{aligned}
 \operatorname{mld}_W(B)
    &=\min_{\varnothing\ne J\subseteq I}
                   \left(c_J(W)+\sum_{i\in J}a_i\right)\\
    &=\min_{m\in\mathcal S}\bigl(mn-\dim J_{m-1}(B)_W\bigr)
     =\inf_{m\ge1}\bigl(mn-\dim J_{m-1}(B)_W\bigr).
 \end{aligned}
\end{equation}
In particular, the minimum over \(1\le m\le\sum_iN_i\) suffices.
The function \(x\mapsto\operatorname{mld}_{\{x\}}(B)\) on closed
points of the log canonical locus is lower semicontinuous.
\end{theorem}

\begin{proof}
First compute the codimension marked by the two simultaneous
conditions \(\operatorname{ord}\mathcal I_B\ge m\) and center in
\(W\). They select precisely the inverse image of \(J_{m-1}(B)_W\)
in the arcs of \(X\). Every such ambient jet lifts by smoothness.
The two closed restrictions of Theorem~\ref{thm:reconstruct}
recover this cylinder. Alternatively its dimension at the specified
level is the maximum of the dimensions of the smooth affine pieces
recovered from their trace fibers.

In the proof of \eqref{eq:contactrays}, restricting the centers
on \(D_J^\circ\) to \(h^{-1}W\) adds exactly \(c_J(W)\) to the
codimension, since the free coefficients after the center have the
same ranks. The Jacobian correction is unchanged. Thus
\begin{equation}\label{eq:centered-contact}
 md-\dim J_{m-1}(B)_W
  =\min_{\substack{\varnothing\ne J\subseteq I,\ b_i\ge1\ (i\in J)\\
                     \sum_{i\in J}N_i b_i\ge m}}
       \left(c_J(W)+\sum_{i\in J}\nu_i b_i\right).
\end{equation}
Here the \(b_i\) are integers. Infinite contact has infinite
codimension by \eqref{eq:contactrays}. This calculation has used
neither normality nor log canonicity of \(B\).

By precise inversion of adjunction \cite[Corollary~3.2]{EMcenter},
\(\operatorname{mld}_W(B)\) equals the infimum of
\(A_X(P)-r\operatorname{ord}_P(\mathcal I_B)\) for divisors with
center in \(W\). Moreover \(a_i\ge0\) whenever \(h(D_i)\) meets
\(W\). Indeed if \(h(D_i)\) is proper in \(B\), apply the same
inversion on the log canonical neighborhood to its intersection
with that neighborhood. At the generic point of \(B\) the ideal
is generated by part of a regular coordinate system, and the wedge
estimate of Lemma~\ref{lem:sncdiscrepancy} gives the assertion for
divisors dominating \(B\).

Let the center of \(P\) on \(Y\) have generic point in \(D_J^\circ\),
and let its codimension there be \(c\ge c_J(W)\). At its generic
point supplement the \(|J|\) boundary parameters by \(c\) parameters
of this center in the stratum. Applying the wedge estimate to all
these parameters gives
\[
 A_X(P)-r\operatorname{ord}_P(\mathcal I_B)
       \ge c+\sum_{i\in J} a_i\operatorname{ord}_P D_i
       \ge c_J(W)+\sum_{i\in J}a_i .
\]
For equality at each admissible \(J\), take the closure of a
maximal-dimensional component of \(D_J^\circ\cap h^{-1}W\).
It is generically smooth of codimension \(|J|+c_J(W)\) in \(Y\).
The exceptional divisor over its generic point on the normalized
blowup has that log discrepancy over \(Y\) and order one along
each indicated branch, by the coordinate description of a smooth
blowup. In codimension one take the divisor itself. This proves
the first equality.

Subtracting \(rm\) in \eqref{eq:centered-contact} leaves the
expression
\[
 c_J(W)+\sum_{i\in J}a_i b_i
           +r\left(\sum_{i\in J}N_i b_i-m\right).
\]
It is bounded below by the first minimum, and taking all \(b_i=1\)
and \(m=\sum_{i\in J}N_i\) attains it for a minimizing \(J\).
This proves the jet bounds.

To see semicontinuity, every component of the jet fiber over \(x\)
contains the constant jet. Indeed the connected rotation torus
preserves each component and the action extends to dilation by zero.
Hence the dimension of the fiber equals its local dimension at the
constant section. Upper semicontinuity of the local fiber dimension
for a finite type morphism, applied along this section, gives upper
semicontinuity of \(\dim J_{m-1}(B)_x\). The finite minimum in
\eqref{eq:centered-mld} proves the assertion. This argument does
not require the center morphism to be proper.
\end{proof}

\begin{corollary}[Irreducibility of jet schemes]\label{cor:centered-jets}
In the same embedding, now without assuming normality or log
canonicity, the following are equivalent.
\begin{enumerate}
\item \(B\) has canonical singularities.
\item \(J_{m-1}(B)\) is irreducible for all \(m\ge1\).
\item \(J_{m-1}(B)\) is irreducible for \(m\in\mathcal S\cup\{2\}\).
\end{enumerate}
For normal \(B\) the extra test at \(m=2\) can be omitted.
This recovers the local complete intersection criterion of
\cite[Theorem~0.1]{MustataIrred}, with canonical singularities
equivalently expressed there as rational singularities.
\end{corollary}
\begin{proof}
The smooth case is immediate. Put \(W=B_{\mathrm{sing}}\).
The jets over the smooth open form an irreducible open of dimension
\(mn\). Locally \(mr\) coefficient equations cut out the jet scheme
in the smooth \(md\)-dimensional ambient jet space. Thus every
component has dimension at least \(mn\), and irreducibility is
equivalent to \(\dim J_{m-1}(B)_W<mn\). If \(B\) is canonical then
the log discrepancies over \(W\) are positive integers since \(B\)
is Gorenstein. Theorem~\ref{thm:centered-mld} proves all the strict
inequalities.

Conversely, if \(B\) is not normal, the complete intersection
condition gives Serre's condition \(S_2\), so \(W\) has a component
of codimension one. The tangent fibers there have dimension at least
\(n+1\), forcing \(\dim J_1(B)_W\ge2n\). This is excluded by the
extra test. For normal \(B\), any \(a_i<0\) forces \(h(D_i)\subset W\)
by the smooth coordinate estimate above. Then \(c_{\{i\}}(W)=0\)
and \eqref{eq:centered-contact} at \(m=N_i\) contradicts the
strict inequality. All \(a_i\) are therefore nonnegative.
Lemma~\ref{lem:sncdiscrepancy} and inversion of adjunction imply
log canonicity. The finite tests now give
\(\operatorname{mld}_W(B)>0\). Since the discrepancies are integral
and the complement is smooth, this is precisely canonicity.
\end{proof}

\section{Stringy integration by residue classes}\label{sec:stringy}

Let \(V\) be a normal irreducible complex variety of dimension \(d\)
and let \(r\ge1\) be an integer for which \(rK_V\) is Cartier. Choose
a nonzero rational top form on \(V\) and use it on every birational
model. For a log resolution \(f\colon Y\to V\) write
\begin{equation}\label{eq:discrepancydata}
 D_f=K_Y-\frac{1}{r}f^*(rK_V)=\sum_{i\in I}a_iD_i,
 \qquad r a_i\in\mathbb{Z} .
\end{equation}
Here \(Y\) is smooth, \(f\) is proper birational and the \(D_i\) form
a reduced simple normal crossings divisor containing the exceptional
locus. We allow additional components of coefficient zero.
Multiplying the form by a rational function adds the same principal
divisor to both terms defining \(D_f\). In particular the construction
is independent of the form.

For a prime divisor \(P\) on a normal birational model
\(p\colon M\to V\), put
\[
 A_V(P)=1+\operatorname{ord}_P\left(K_M-\frac1r p^*(rK_V)\right).
\]
We say \(V\) is \emph{Kawamata log terminal} (klt) if \(A_V(P)>0\)
for all such divisors on proper birational models. On the resolution
\eqref{eq:discrepancydata} this is equivalent to \(a_i>-1\) for all
\(i\). Indeed the \(D_i\) give necessity. For sufficiency use the map
to \(Y\) at the generic point of \(P\) as in
Lemma~\ref{lem:sncdiscrepancy}. With \(b_i=\operatorname{ord}_P D_i\)
one has
\[
 A_V(P)=A_Y(P)+\sum_i a_i b_i
 \ \ge\ \max\{1,\textstyle\sum_i b_i\}+\sum_i a_i b_i .
\]
This is at least one if all \(b_i\) vanish and is strictly positive
otherwise.

\paragraph{Orders with a fixed fractional part.}
Choose a dense smooth open \(U\subset V\) over which \(f\) is an
isomorphism and whose inverse image misses the \(D_i\). Let \(A_f(U)\)
be the arcs on \(Y\) whose generic point belongs to \(f^{-1}(U)\).
The complement consists of arcs contained in a proper closed subset.
It is negligible by Lemma~\ref{lem:familytail} over the field, applied
to an ideal of that subset with the order bound tending to infinity.
On \(A_f(U)\) define the signed order of the Cartier divisor \(rD_f\)
by
\begin{equation}\label{eq:residuedivision}
 w_f=\sum_i r a_i\,\operatorname{ord}_t D_i
       =r j_f+s_f,\qquad
 j_f=\left\lfloor w_f/r\right\rfloor,\qquad 0\le s_f<r .
\end{equation}
All orders here are finite. The indicated Euclidean division is used
also for negative \(w_f\). For \(0\le s<r\) define
\[
 A_{f,s,j}=\{\gamma\in A_f(U)\mid w_f(\gamma)=rj+s\},
 \qquad j\in\mathbb{Z} .
\]
Our weight for the residue \(s\) takes value \(j\) on \(A_{f,s,j}\)
and \(+\infty\) elsewhere. The last value gives zero contribution.

For \(D=\sum_i D_i\), write
\(\operatorname{Cont}^{\mathbf{m}}(D)\) for the cylinder
of orders \(m_i\in\mathbb{Z}_{\ge0}\) along all \(D_i\).
Put \(J=\{i\mid m_i>0\}\) and let \(D_J^\circ\) be the locus
on exactly those components. If \(D_J^\circ\ne\varnothing\), then
\(\operatorname{Cont}^{\mathbf{m}}(D)\) is nonempty of codimension \(\sum_i m_i\) by
the normal coordinate calculation in Section~\ref{sec:examples}.
Otherwise it is empty. Up to a negligible set \(A_{f,s,j}\) is the
disjoint union of the \(\operatorname{Cont}^{\mathbf{m}}(D)\) with
\(\sum_i r a_i m_i=rj+s\). Only finitely many tuples satisfy
\(\sum_i m_i<p\) at a fixed precision \(p\). Thus all levels are
measurable, including the infinite level by taking the complement
of the union for this residue. More explicitly, the union over \(j\)
is itself obtained by the same finite truncation on tuples. We have
\begin{equation}\label{eq:residuecodim}
 c_Y(A_{f,s,j})=
 \min_{\substack{\sum_i r a_i m_i=rj+s\\ \operatorname{Cont}^{\mathbf{m}}(D)\ne\varnothing}}
                 \sum_i m_i ,
\end{equation}
with empty minimum \(+\infty\). Shrinking \(U\) changes only a
negligible set, so the same cylinder representatives can be used at
every precision, also after any fixed integer shift.

Whenever the weighted sums converge, write
\begin{equation}\label{eq:stringypoints}
 \begin{aligned}
 I^K_{f,s}&=\sum_{j\in\mathbb{Z}}\mathbb{L}^{-j}
                           \mu_Y^K(A_{f,s,j}),\\
 I_{f,s}&=\sum_{j\in\mathbb{Z}}\mathbb{L}^{-j}
                           \mu_Y(A_{f,s,j}).
 \end{aligned}
\end{equation}
The first line denotes a point of
\(\Omega^\infty\widehat{K(\operatorname{Var}_{\mathbb{C}})[\mathbb{L}^{-1}]}\)
as in Corollary~\ref{cor:Kmeasurable}. The second is its image in
\(\widehat{\mathcal{M}}_{\mathbb{C}}\) by taking components at each
precision.

\begin{theorem}[Stringy comparison for each residue]\label{thm:stringyresidues}
The marked Laurent systems for all \(r\) residues converge if and
only if \(V\) is klt. The same criterion holds for convergence of
all the spectral sums, or of all the scalar sums, in
\eqref{eq:stringypoints}.

If \(V\) is klt and \(u\colon Z\to Y\) is proper birational with
\(fu\) another log resolution, there are comparison paths
\begin{equation}\label{eq:sectorpath}
                    I^K_{f,s}\simeq I^K_{fu,s}
                    \qquad(0\le s<r)
\end{equation}
compatible with composition of such refinements. Thus for each
residue two log resolutions give points joined by a path through
a common resolution, and \(I_{f,s}\) is independent of \(f\).
Replacing \(r\) by \(qr\), for \(q\ge1\), relabels residue \(s\)
as \(qs\) and gives zero at all other residues.
\end{theorem}

\begin{proof}
For a tuple contributing to \eqref{eq:residuecodim} the shifted
codimension is
\begin{equation}\label{eq:sectorbound}
          \sum_i m_i+j=\sum_i(1+a_i)m_i-\frac{s}{r}.
\end{equation}
In the klt case put
\(\epsilon=\min(\{1\}\cup\{1+a_i\mid i\in I\})>0\).
The right side is at least \(\epsilon\sum_i m_i-1\).
Only finitely many tuples can therefore have shifted codimension
less than any given \(p\). Each determines just one pair \((s,j)\),
so \eqref{eq:residuecodim} implies the convergence criterion of
Theorem~\ref{thm:catweighted} for every residue.

Conversely if \(a_i\le-1\), take \(m_i=rn\) and \(m_l=0\)
for \(l\ne i\), where \(n\ge1\). These cylinders are nonempty
over the open of \(D_i\) on no other component. They contribute
to \(s=0\) at distinct levels \(j_n=r a_i n\to-\infty\), with
\[
               c_Y(A_{f,0,j_n})+j_n\le rn(1+a_i)\le0 .
\]
Thus already residue zero fails the criterion. The assertions
about the other two sums follow from Corollary~\ref{cor:Kmeasurable}
and Theorem~\ref{thm:weighted}.

For a refinement choose \(U\) sufficiently small for both resolutions,
so that \(u\) is an isomorphism over \(f^{-1}(U)\).
Then \(A_{fu}(U)=J_\infty(u)^{-1}(A_f(U))\). On this set the
Jacobian order \(e_u=\operatorname{ord}_t\operatorname{Jac}_u\)
is finite. The Cartier divisor identity and its order formula are
\[
 \begin{aligned}
          rD_{fu}&=u^*(rD_f)+rK_{Z/Y},\\
          w_{fu}&=w_f\circ J_\infty(u)+r e_u .
 \end{aligned}
\]
In particular \(s_{fu}=s_f\circ J_\infty(u)\) and
\(j_{fu}=j_f\circ J_\infty(u)+e_u\).
For fixed \(s\) the weight on \(Z\) is exactly the pullback of
the weight on \(Y\) with the Jacobian order added, using
\(\infty+e=\infty\). Corollary~\ref{cor:Kmeasurable} gives
\eqref{eq:sectorpath}. Explicitly the intervening summands are
\[
   \mathbb{L}^{-j-e}\mu_Z^K
    \bigl(J_\infty(u)^{-1}(A_{f,s,j})\cap\{e_u=e\}\bigr).
\]
The convergence estimate in that corollary leaves only finitely
many pairs \((j,e)\) at each precision. Regrouping by \(j+e\)
therefore gives the point for \(fu\). On a string of refinements
one may choose a single \(U\), since only finitely many models
occur. The residue remains fixed and all Jacobian orders add.
The comparisons for simultaneous order tuples in
Corollary~\ref{cor:Kmeasurable} restrict to this residue and give
the asserted compatibility. Smaller opens give the same comparisons
by using common cylinder approximations off the negligible sets,
as in the proof of that corollary.

For \(f_i\colon Y_i\to V\), \(i=1,2\), take the closure of the graph
over a common isomorphism open in \(Y_1\times_V Y_2\). Its projections
are proper birational. Resolve this closure and principalize the
ideal of the complement of the open on the smooth model, preserving
the open. Characteristic-zero resolution and principalization
\cite{W} thus give a smooth \(Z\) and morphisms \(u_i\colon Z\to Y_i\)
such that \(f_1u_1=f_2u_2\) is a log resolution. The two paths
\eqref{eq:sectorpath}, the second traversed in reverse, compare the
points. Their scalar images coincide by
Theorem~\ref{thm:Ktoclassical}.

Finally, replacing \(r\) by \(qr\) multiplies the signed order by
\(q\). Division of \(q(rj+s)\) by \(qr\) gives quotient \(j\) and
remainder \(qs\). Thus the occupied level sets and their shifts are
literally the same after relabeling, also for every refinement.
\end{proof}

\paragraph{The classical stringy invariant.}
Only now introduce a fractional power of the affine line. Put
\[
 R_r=\widehat{\mathcal{M}}_{\mathbb{C}}[T]/(T^r-\mathbb{L}),
 \qquad
 M_{\mathrm{st}}(V)=
       \mathbb{L}^d\sum_{s=0}^{r-1} T^{-s} I_{f,s}
             \quad\text{for \(V\) klt}.
\]
Here \(T\) is a unit, with \(T^{-1}=\mathbb{L}^{-1}T^{r-1}\).
Use the product topology on the \(r\) coefficients in the basis
\(1,T,\ldots,T^{r-1}\). Multiplication is continuous since it
uses only finitely many products of coefficients and shifts by
\(\mathbb{L}\). The factor \(\mathbb{L}^d\) undoes our normalization
at jet level zero. Theorem~\ref{thm:stringyresidues} shows that
\(M_{\mathrm{st}}(V)\) is independent of the resolution. It is
compatible with the homomorphisms \(R_r\to R_{qr}\) sending the
chosen root to the \(q\)-th power of the new root.

\Needspace{24\baselineskip}
\begin{corollary}[Stringy formula]\label{cor:stringyformula}
Suppose that \(V\) is klt. In \(R_r\) one has
\begin{equation}\label{eq:stringyformula}
 M_{\mathrm{st}}(V)=
 \sum_{J\subseteq I}[D_J^\circ]
       \prod_{i\in J}\frac{\mathbb{L}-1}{T^{r(1+a_i)}-1}.
\end{equation}
The Hodge--Deligne realization gives Batyrev's resolution-independent
stringy \(E\)-function
\cite[Definition~3.1 and Theorem~3.4]{BatyrevStringy},
\begin{equation}\label{eq:stringyHodge}
 E_{\mathrm{st}}(V;u,v)=
 \sum_{J\subseteq I} E(D_J^\circ;u,v)
       \prod_{i\in J}\frac{uv-1}{(uv)^{1+a_i}-1},
\end{equation}
as a rational function of \(u^{1/r},v^{1/r}\).
If \(V\) admits a crepant resolution \(p\colon P\to V\), these
values are \([P]\) and \(E(P;u,v)\), respectively.
\end{corollary}

\begin{proof}
For a tuple \(\mathbf{m}\) with positive support \(J\), the normal
coordinates on the stratum give
\[
 \mathbb{L}^d\mu_Y(\operatorname{Cont}^{\mathbf{m}}(D))
       =[D_J^\circ]\prod_{i\in J}(\mathbb{L}-1)\mathbb{L}^{-m_i}
\]
by the count in Proposition~\ref{prop:contacts}. Its extra weight
is \(T^{-s}\mathbb{L}^{-j}=T^{-\sum_i r a_i m_i}\).
At any precision, \eqref{eq:sectorbound} bounds the sum of all the
orders that can contribute, allowing the fixed shifts in the
definition of \(M_{\mathrm{st}}(V)\). We may therefore expand each
level into its contact tuples and regroup by \(J\). For each
\(i\in J\) the resulting sum is
\[
   (\mathbb{L}-1)\sum_{m\ge1}T^{-r(1+a_i)m}
                 =\frac{\mathbb{L}-1}{T^{r(1+a_i)}-1}.
\]
Indeed \(r(1+a_i)\) is a positive integer and \(T^{-n}\) tends to
zero since \(T^{-r}=\mathbb{L}^{-1}\). This also explains the inverses
in \eqref{eq:stringyformula}. For \(J=\varnothing\) there is just the
zero tuple and the empty product is one.

Apply Lemma~\ref{lem:completedHodge} with variables \(x,y\) and
extend it by \(T\mapsto xy\). The relation is respected because
\(\mathbb{L}\) maps to \((xy)^r\). The resulting equality in
\(\mathbb{Z}[[x^{-1},y^{-1}]][x,y]\) is \eqref{eq:stringyHodge}
with \(u=x^r,\ v=y^r\). Clearing the finitely many denominators gives
an equality of Laurent polynomials since these embed in the series
ring. This proves independence as rational functions, without any
polynomiality assumption.

Finally choose a log resolution \(u\colon Z\to P\) of the complement
of a common isomorphism open, so \(pu\) is a log resolution of \(V\).
Crepancy gives \(D_{pu}=K_{Z/P}\). Only residue zero occurs and
its integer weight is \(\operatorname{ord}_t\operatorname{Jac}_u\)
outside a negligible set. Theorem~\ref{thm:change} applied to the
unit on \(P\) identifies the scalar integral with
\([P]\mathbb{L}^{-d}\). This proves both assertions.
\end{proof}

\section[Stable birational specialization]{Stable birational specialization from marked face diagrams}
\label{sec:stable-specialization}

In the preceding sections we normalized jet volumes by dividing
by powers of \(\mathbb L\). This precludes reduction modulo
\(\mathbb L\), a basic operation in the study of stable rationality.
For a Newton degeneration we can recover the stable birational
volume directly from the cochains of the face hypersurfaces.
We retain the traces on these cochains and on the cochains of
the deformations associated to inclusions of faces.

Let \(k\) be algebraically closed of characteristic zero, let
\(M\) be a lattice of rank \(n\) and let \(\Delta\subset M_{\mathbb R}\)
be a full-dimensional lattice polytope. Take a regular lattice
subdivision \(\mathcal P\) given by a convex piecewise affine
function \(\varphi\) with rational values on lattice points.
Choose \(c_m\in k\) for \(m\in M\cap\Delta\), nonzero on the
vertices of the subdivision. On \(T=\operatorname{Spec}k[M]\)
write
\[
 g_\sigma=\sum_{m\in\sigma\cap M} c_m x^m,\qquad
 W_\sigma=V_T(g_\sigma),\qquad \sigma\in\mathcal P .
\]
Assume that every \(W_\sigma\) is smooth, allowing the empty
scheme. The choice of the ambient torus is convenient. For a
proper face one can remove a monomial and use the saturated
lattice of differences of its affine span. Splitting off the
complement multiplies the resulting hypersurface by a split torus.

Attach to a face the arrow
\[
 \mathrm{EKGL}^{\mathrm{rel}}_{c,k}(W_\sigma)
          \longrightarrow \mathrm{EKGL}_k
             \quad\text{in }\operatorname{CatSH}(k).
\]
For each incidence \(\tau<\sigma\) use all integral affine
functions \(b\) nonnegative on \(\sigma\) and vanishing there
precisely along \(\tau\). For such a function form the affine scheme
\[
 H_{\sigma,b}=
 V_{\mathbb A^1\times T}
       \left(\sum_{m\in\sigma\cap M} c_m z^{b(m)}x^m\right).
\]
Retain its traced cochains, the direct images from the fibers at
\(1\) and \(0\), and projection to the parameter line. These two
fibers are \(W_\sigma\) and \(W_\tau\), respectively.
There are higher diagrams as well. For a chain
\(\sigma=\tau_0>\tau_1>\cdots>\tau_l\), take functions \(b_i\)
on \(\sigma\) exposing \(\tau_i\) and replace \(z^{b(m)}\)
by \(\prod_i z_i^{b_i(m)}\). Setting \(z_i=1\) deletes a
weight. Setting \(z_i=0\) restricts the polynomial to the indicated
face and restricts every remaining weight to it. Keep also the
resulting zero weights, which give product parameters.

\begin{proposition}\label{prop:marked-newton}
These prescriptions give compatible diagrams of traced cochains.
They are functorial for lattice isomorphisms preserving the
subdivision and coefficients. From this marked diagram one recovers
the stable birational volume
\begin{equation}\label{eq:marked-newton}
 \operatorname{Vol}_{\mathrm{sb}}\bigl([V_{T_K}(f)]_{\mathrm{sb}}\bigr)
  =\sum_{\substack{\sigma\in\mathcal P\\
                     \sigma\not\subset\partial\Delta}}
    (-1)^{n-\dim\sigma}[W_\sigma]_{\mathrm{sb}},
 \qquad
 f=\sum_m c_m t^{\varphi(m)}x^m ,
\end{equation}
where \(K=\bigcup_{r\geq1} k((t^{1/r}))\). The brackets sum the
stable birational classes of the irreducible components in the
free abelian group on stable birational classes.
\end{proposition}

\begin{proof}
After fixing which parameters vanish, the remaining invertible
parameters rescale the torus coordinates and the equation by
units, by affinity of the weights. Thus each geometric fiber is a
translate of the hypersurface for the smallest face selected by
a vanishing parameter, or of \(W_\sigma\) if none vanishes.
The Jacobian criterion in the torus variables shows smoothness
over parameter space. The fiber inclusions and projections are
actual affine maps. The identities between the face substitutions
hold on their coordinate algebras. Restriction of the algebra
action in Theorem~\ref{thm:relperfect} therefore supplies the
maps and the composition coherences, also after changing lattice
coordinates.

On smooth affine tests the fiber over the trivialized unit recovers
the functor of points of every scheme of the diagram, with its
maps. These schemes themselves are smooth affine, so Yoneda
recovers the diagram up to isomorphism. Consequently each
component function field is determined. Adjoining independent
variables to a function field preserves its stable birational
class, so the extra torus factors make no difference.
This step takes the class of a function field. Applying a
scissor relation to an open variety and then reducing modulo
\(\mathbb L\) would in general give a different answer.

The comparison with specialization uses the tropical volume
theorem of Nicaise and Ottem \cite[\S3.4 and Theorem~3.14]{NewtonVolume}.
The Newton subdivision of \(f\) is the specified one since its
vertex coefficients are nonzero. Its initial hypersurfaces are
the \(W_\sigma\), up to torus translation, so the smoothness
hypothesis is precisely the required nondegeneracy. The theorem
gives \eqref{eq:marked-newton}. In particular the extracted sum
is independent of any alternatives giving the same generic
stable birational class. The entire diagrams are retained for
fixed data. No invariance of these diagrams under arbitrary
changes of model is used.
\end{proof}

\clearpage
\addtocontents{toc}{\protect\par\protect\addvspace{7pt}\protect\noindent{\protect\textbf{B\quad Monodromy, nearby cycles and the integral identity}}\protect\par\protect\nobreak\protect\vspace{2pt}}
\markboth{Monodromy and nearby cycles}{}
\noindent{\bfseries\large B\qquad Monodromy, nearby cycles and the integral identity}\par
\smallskip\noindent Rotation is visible on the jets before any character is
taken. The transition from a rotating jet to an angular family
changes which equivariance statements can be made.

\section{Angular jets, rotation and monodromy}\label{sec:angularjets}

Take \(k\) algebraically closed of characteristic zero, \(X\) smooth
irreducible and quasi-projective of dimension \(d\), and \(f\) a
nonzero regular function on \(X\). Write \(X_0=V(f)_{\mathrm{red}}\).
For \(n\geq m\geq1\) define
\[
 A_{m,n}=\{\gamma\in J_n(X)\mid
       f(\gamma(t))=t^m\bmod t^{m+1}\}_{\mathrm{red}},
 \qquad G_m=\mu_m(k).
\]
Here \(G_m\) is the finite rotation group, distinguished from the
algebraic torus \(\mathbb{G}_m\). Its action is
\(\gamma(t)\mapsto\gamma(\zeta t)\). We use the center map to \(X_0\).
Form the numbered diagram
\[
 \mathcal{Z}_m(f)=
  \big(\mathrm{EKGL}^{\mathrm{desc}}_{c,k}(A_{m,n}),(\pi_{n+1,n})_*\big)_{n\geq m}
 \quad\text{in}\quad
 \operatorname{Fun}\big(BG_m,\operatorname{Tow}(\operatorname{CatSH}(k))\big).
\]
Here \(BG_m\) is the one-object groupoid of \(G_m\). Isomorphisms act
by direct image, equivalently by pullback along the inverse. Truncation
is a smooth affine map by base change from the smooth jet tower.
Lemma~\ref{lem:probeoperations} thus gives the displayed diagram.
We retain the traces on smooth affine pieces, with their center maps
and actions. The fixed leading term matters even when the contact
order has already been specified.

\subsection{Leading vectors and two split diagrams}

Choose a projective log resolution \(h:Y\to X\) that is an isomorphism
off \(X_0\). Write
\[
 \operatorname{div}(fh)=\sum_{i\in I}N_iD_i,\qquad
 K_{Y/X}=\sum_{i\in I}(\nu_i-1)D_i ,
\]
where \(fh=f\circ h\). For a nonempty \(J\subseteq I\) put
\(B=D_J^\circ\), \(r=|J|\), and let \(L_i\) be the conormal line of
\(D_i\) restricted to \(B\). The initial form of \(fh\) defines a
monomial \(F\) on \(\mathcal{N}=\bigoplus_{i\in J} L_i^\vee\).
On the product \(\mathcal{N}^\times\) of the punctured normal lines put
\[
 U_J=\{F=1\},\qquad
 H_J=\ker\left(\mathbb{G}_m^J\longrightarrow\mathbb{G}_m,\quad
                  (z_i)\longmapsto\prod_i z_i^{N_i}\right).
\]
In frames the equation is \(u(s)\prod_i v_i^{N_i}=1\). Hence \(U_J\)
is a smooth affine \(B\)-scheme and a torsor under \(H_J\) for the
\'etale topology.

Fix \(a=(a_i)_{i\in J}\) with \(a_i\geq1\) and
\(\sum_i N_i a_i=m\). In \(J_n(Y)\) let \(Y_{a,n}\) be the reduced
locus of jets centered in \(B\) with the prescribed orders along the
\(D_i\) and leading term \(t^m\) for \(fh\). Sending a jet to its
leading normal vectors defines
\[
 \rho_{a,n}:Y_{a,n}\longrightarrow U_J,\qquad
 \rho_{a,n}(\zeta\gamma)_i=\zeta^{a_i}\rho_{a,n}(\gamma)_i.
\]
Indeed a change of local equation by a unit multiplies the leading
coefficient by the value of that unit at the center. The action on
\(U_J\) is restriction by
\(\rho_a:G_m\to H_J(k),\ \zeta\mapsto(\zeta^{a_i})_i\).

\begin{theorem}[Normalization of angular jets]\label{thm:angular-normalized}
Let \(\mathcal{F}_B(W)\) denote either \(\Pi_B(W)\) with graph maps or
\(\mathrm{EKGL}_{c,B}(W)\) with graph direct images, on smooth affine
\(B\)-schemes. Write \(Y_{a,n}^{[q]}\) for the \((q+1)\)-fold fiber
product over \(U_J\). There is a canonical equivalence
\[
 \operatorname*{colim}_{[q]\in\Delta^{\mathrm{op}}}
            \mathcal{F}_B(Y_{a,n}^{[q]})\ \xrightarrow{\ \simeq\ }\ \mathcal{F}_B(U_J)
 \quad\text{in }\operatorname{Fun}(BG_m,\operatorname{CatSH}(B)).
\]
These maps commute with truncation and, for supported cochains, with
the trace. The original tower has \(nd-\sum_i a_i\) free coordinates
over \(U_J\) on each adapted chart.
\end{theorem}

\begin{proof}
Choose \'etale coordinates on an open of \(Y\) along \(B\), the first
\(r\) being equations of the branches. Formal \'etaleness identifies
jets with a specified center with their coordinate expansions. For
the first \(r\) coordinates the expansions are
\[
 x_i(t)=t^{a_i}v_i+\sum_{j=a_i+1}^n c_{ij}t^j.
\]
Each remaining coordinate has \(n\) free terms after the constant
term. Only the \(v_i\) and the center occur in the angular equation.
This proves the count and gives a product with affine space over
\(U_J\) locally on \(B\). Rotation acts on each free coefficient of
degree \(j\) by \(\zeta^j\).

The augmented \v{C}ech nerve is locally split by inserting a section
of \(\rho_{a,n}\) as the first factor. All maps are affine between
smooth affine \(B\)-schemes, including the repeated-coordinate maps.
For the second functor, Theorems~\ref{thm:kernels}
and~\ref{thm:relperfect} give the direct images and their composition
on affine charts. They restrict to the same operations on overlaps
since restriction of scalars commutes with localization. The
supported-section formula at all Tate levels identifies the restriction
to an open of the base with supported cochains there. Indeed a test
over that open computes the same product and support condition, and
open pullback is restriction on tests by the open adjunction of
\cite[Section~4]{CMS}. This also gives the assertion with the
categorical factor by Lemma~\ref{lem:catcoeff}.

Applying either functor preserves the extra degeneracy. The realization
therefore gives the augmentation target locally, hence globally by
descent in the base. The augmentation is equivariant and equivalences
of \(G_m\)-diagrams are detected on underlying objects. Truncation
induces a map of the augmented diagrams over \(U_J\), and composition
with the structure map gives the trace assertion.
\end{proof}

\begin{corollary}[A Kummer limit]\label{cor:angular-kummer}
For \(l\geq1\) let
\[
 \mathcal{V}_l=\{(x,z)\in\mathcal{N}^\times\times\mathbb{G}_m
                       \mid F(x)=z^l\}.
\]
In cosimplicial degree \(q\) take
\(\mathcal{V}_l\times\mathbb{G}_m^q\). On the \(q\) auxiliary units
the cofaces insert \(z\), repeat one unit or append \(1\), and the
codegeneracies omit a unit. In the category \(\mathcal{H}\) of
positive integers take arrows \(el\to l\), acting by \(e\)-th powers
on \(z\) and the auxiliary units and fixing \(x\). For either
covariant functor of Theorem~\ref{thm:angular-normalized} there is a
canonical equivalence
\[
 \mathcal{F}_B(U_J)\ \xrightarrow{\ \simeq\ }\
 \lim_{l\in\mathcal{H}}\lim_{[q]\in\Delta}
 \mathcal{F}_B(\mathcal{V}_l\times\mathbb{G}_m^q).
\]
Here \(H_J(k)\) acts on \(x\) and fixes every unit in the list.
\end{corollary}

\begin{proof}
The cone sets \(z\) and all auxiliary units equal to \(1\).
Multiples of \(m\) suffice for the limit since the common multiples
of \(m\) and any given index form a nonempty cofiltered category.
For \(l=km\) use \(x_i=v_i z^{ka_i}\) to identify the diagram
with \(U_J\times\mathbb{G}_m^{q+1}\). On the full list beginning
with \(z\), cofaces duplicate an entry or append \(1\).
Dropping the first entry is the extra codegeneracy splitting the
coaugmentation. Powers leave \(v\) fixed and commute with this
operation. Thus the inner limit is \(\mathcal{F}_B(U_J)\) and the remaining
diagram is constant up to the specified equivalences. This argument
works for the covariant graph operations. Section~\ref{sec:logcycles}
uses pullback on ordinary cochains and the corresponding simplicial
realization.
\end{proof}

\subsection{The operators on a marked coefficient}

Write \(g_J=\gcd_{i\in J}N_i\). The map on normal vectors
\(v\mapsto\bigotimes_i v_i^{\otimes N_i/g_J}\) has image the finite
\'etale cover \(\widetilde B\to B\) with local equation
\(w^{g_J}=u^{-1}\) in the corresponding line. In frames choose an
integral unimodular matrix with first row \((N_i/g_J)_i\), possible
by primitivity. Its monomials give coordinates
\[
 U_J\simeq\widetilde B\times\mathbb{G}_m^{r-1}.
\]
Rotation acts on \(w\) by \(\zeta^{m/g_J}\) and on the other
coordinates by the characters given by the remaining rows applied
to \(a\). The displayed product uses frames and need not hold globally.

\begin{proposition}\label{prop:angular-operators}
On an adapted affine chart of \(B\), take a smooth affine test \(P/B\)
and set \(\widetilde P=P\times_B\widetilde B\), \(s=nd-\sum_i a_i\).
There is a natural equivalence of spaces
\[
\begin{aligned}
 &\operatorname{Map}\big(\Pi_B(P),\mathrm{EKGL}_{c,B}(Y_{a,n})\big)\\
 &\qquad\simeq
 \operatorname{Fun}\big(B(\mathbb{Z}^{r-1}\times\mathbb{N}^{s}),
                  \operatorname{Perf}^{\leq0}(\widetilde P)\big)^\simeq .
\end{aligned}
\]
Here \(\mathbb{N}\) contains zero, and \(B(M)\) denotes the one-object
category of a monoid \(M\). The operator for each \(\mathbb{Z}\) is
invertible. The operators commute with all their coherences.
Truncation forgets the operators of the omitted coefficients. Direct
image to \(U_J\) forgets the \(\mathbb{N}^s\)-action.
\end{proposition}

\begin{proof}
The algebra on the chart over \(P\) is the monoid algebra of
\(\mathbb{Z}^{r-1}\times\mathbb{N}^{s}\) over
\(\Gamma(\widetilde P,\mathcal{O})\). Its derived modules are precisely
complexes with the indicated action, since the free action is the
direct sum indexed by the monoid with multiplication induced by
composition. A module perfect and connective over \(P\) has those
properties over \(\widetilde P\) by finite \'etale separability.
Indeed it is a summand of its induced module by the diagonal
idempotent. Conversely one can restrict scalars along the finite
locally free algebra. Now apply Theorem~\ref{thm:relperfect} to the
smooth affine schemes and to the projections.
\end{proof}

\begin{example}[The node]
For \(xy\) at the origin, \(U_J=\mathbb{G}_m\) with coordinate \(v_1\).
Normalized supported cochains classify pairs \((P,T)\) of a connective
perfect complex and an automorphism. Rotation sends this pair to
\((P,\zeta^{a_1}T)\) by restriction of scalars. For \(m=4\), the
element \(-1\) interchanges the rank-one operators \(1,-1\) at
contact \((1,3)\) and acts trivially at contact \((2,2)\). Thus
even these two actions on the normalized object are inequivalent.
The torsor with equation \(\lambda F(v)=1\) over
\(B\times\mathbb{G}_m\) records the varying angular parameter.
The substitution \(\lambda=z^{-m}\) trivializes it over the new
torus by \(v_i\mapsto v_i z^{a_i}\) from \(U_J\). For a second
contact vector \(a'\) of degree \(m\), changing the trivialization
multiplies \(v_i\) by \(z^{a_i-a'_i}\). These changes compose by
addition of their exponents.
\end{example}

\subsection{Change of variables with rotation}

\begin{proposition}[Blowing up a boundary stratum]\label{prop:angular-toroidal}
Blow up the intersection of the branches in \(K\subseteq J\).
Put \(b=\min_{i\in K}a_i\). The new angular scheme, with the
center upstairs allowed to vary over \(B\), is equivariantly
isomorphic to \(U_J\). On adapted charts the direct image on jets
forgets \((|K|-1)b\) commuting endomorphisms. This is the Jacobian
order of the blowup.
\end{proposition}
\begin{proof}
Choose \(\ell\in K\) with \(a_\ell=b\). In its chart the new
coordinates are \(x_\ell\) and \(y_i=x_i/x_\ell\) for
\(i\in K\setminus\{\ell\}\). The orders are \(b\) and \(a_i-b\).
Zero orders give units at the new center. The leading coordinates
are \(v_\ell\) and \(v_i/v_\ell\). The exceptional multiplicity
\(\sum_{i\in K}N_i\) makes the new angular equation identical to
the old one. Multiplication gives the inverse. The formulas
agree on tied pivot charts and preserve rotation weights. They
compose under successive such changes.
Division by \(x_\ell=t^b\) times a unit determines each \(y_i\)
through degree \(n-b\). Its remaining \(b\) coefficients are free.
Division here is regular since only the invertible leading coefficient
is inverted. Thus the jet map becomes a projection in these coordinates,
and Proposition~\ref{prop:angular-operators} applies. Its count
agrees with the order of the determinant \(x_\ell^{|K|-1}\).
\end{proof}

\begin{theorem}[Global equivariant angular integral]\label{thm:angular-global}
For fixed \(m\), set \(e(a)=\sum_i(\nu_i-1)a_i\), and let \(b\) be the
maximum of \(1\) and all \(e(a)\) at angular degree \(m\).
Choose \(N\geq\max(2b,m+b)\), \(M=N+b\).
The tail \(n\geq M\) of \(\mathcal{Z}_m(f)\) is recovered by a
finite equivariant diagram of proper models of the lower lifts.
On a stratum of contact \(a\) and fixed Smith type its layer is
the realization of the translation groupoid of rank \(e(a)\).
There is no exceptional locus of unbounded Jacobian order at this degree.
\end{theorem}

\begin{proof}
Every target jet prolongs over its residue field, and its generic
point lies off \(X_0\). The valuative criterion gives a lift.
Conversely every prolongation of any source lift has one of the
finitely many contact vectors of degree \(m\). Theorem~\ref{thm:jet}
identifies the lower jet through degree \(N-e(a)\geq m\) on each
fiber at level \(N\). Thus all lifts have the same contact data.
The Smith exponents are determined by the matrix modulo \(t^{b+1}\),
hence by these lower jets since \(N-e(a)\ge b\).

Choose a closed invariant filtration \(F_i\) of \(A_{m,N}\) with
successive differences \(S_i\) smooth affine, subordinate to the
jet lemma and to these data. To do so remove component intersections,
choose dense smooth affine opens where the required piecewise
descriptions hold, and intersect the union with all its translates.
Finite intersections of affine opens are affine by separatedness.
Continue by Noetherian induction. Disjoint components may be permuted.
Write \(S_{i,n},F_{i,n}\) for the inverse images at level \(n\)
and \(V_{i,n}\) for the reduced inverse image of \(S_{i,n}\) upstairs.

The proof of Theorem~\ref{thm:local} applies on these pieces.
Indeed all later conditions are pulled back from level \(N\).
The lower lift through degree \(n-b\) is regular and the translation
on \(V_{i,n}\) is \(y\mapsto y+t^{n-b+1}v\), with
\(v\in\ker(dh\bmod t^b)\). Give the kernel at this stage the action
\[
                 v(t)\longmapsto\zeta^{n-b+1}v(\zeta t).
\]
This follows by substituting \(\zeta t\) into the translation.
Multiplication by \(t\) from the next stage intertwines the actions.
The quotient is \(S_{i,n}\), and the augmented groupoid gives
its supported cochains equivariantly by Theorem~\ref{thm:local}.
A splitting on underlying objects suffices.

Compactify \(J_N(Y)\) over \(J_N(X)\) equivariantly by closing the
graph of all translates in the product of the translated
compactifications. The graph is open in its closure since over the
original open in the identity factor it is closed by separatedness.
Let \(\Gamma_i\) be the reduced closure over \(F_{i,M}\) of the
graph on \(S_{i,M}\) of its unique lift through level \(N\).
For a nonempty index set \(P\) take \(\Gamma_P\) to be the reduced
product of these models over \(A_{m,M}\). Lemma~\ref{lem:cube}
gives
\[
 \mathrm{EKGL}^{\mathrm{desc}}_{c,k}(A_{m,n})
 \simeq\lim_{P\ne\varnothing}\mathrm{EKGL}^{\mathrm{desc}}_{c,k}
       (A_{m,n}\times_{A_{m,M}}\Gamma_P).
\]
All augmentations are equivariant. Proper pullback commutes with
smooth affine truncation by Lemma~\ref{lem:probeoperations}.
Restriction to consecutive filtration terms and taking fibers gives
the quotient layers as in Theorem~\ref{thm:global}. The same
augmentation identifies limits for different choices. For a
composite one closes the joint graph of intermediate lower lifts
after common refinement. Its proper projections respect these
augmentations, giving the comparison on the common tail.
\end{proof}

\subsection{Monodromic coefficients and fixed disks}

The normalized terms on \(B\) are restrictions of the single
\(H_J(k)\)-object of Theorem~\ref{thm:angular-normalized} along
\(\rho_a\). Retain the two integers \(\sum_iN_i a_i\) and
\(\sum_i\nu_i a_i=\sum_i a_i+e(a)\). Increasing \(a_i\) by one
increments these integers by \(N_i,\nu_i\). This describes the
normalized pieces in finitely many families. The attachments are
supplied separately by Theorem~\ref{thm:angular-global}.

Use the monodromic Grothendieck ring over \(X_0\) with good finite
root-of-unity actions, inflation along the power maps, invariant
scissors, the affine-lift relation and \(\mathbb{L}\) inverted.
The affine relation identifies two affine lifts of the same action
on a trivial affine bundle. An equivariant affine torsor of rank
\(e\) thus contributes \(\mathbb{L}^e\) times its base. Indeed
one obtains invariant pieces with ordinary trivializations by
intersecting translates of dense trivializing opens and continuing
on the complement. For disjoint components use separate
trivializations before intersecting. The markings recover the
equivariant classes on such smooth affine pieces by the unit fiber
of Lemma~\ref{lem:unit}, functorially for isomorphisms.

\begin{theorem}[Monodromic series]\label{thm:angular-rational}
With the normalization of \cite[Theorem~3.3.1]{DLangular},
\[
 \sum_{m\ge1}[A_{m,m}]\mathbb{L}^{-md}T^m
 =
 \sum_{\varnothing\ne J\subseteq I}
 [\widetilde{D_J^\circ}](\mathbb{L}-1)^{|J|-1}
 \prod_{i\in J}\frac{\mathbb{L}^{-\nu_i}T^{N_i}}
                         {1-\mathbb{L}^{-\nu_i}T^{N_i}} .
\]
The cover is \(\widetilde B\) above with its natural \(\mu_{g_J}\)
action. The volume convention of Section~\ref{sec:coeff} multiplies
both sides by \(\mathbb{L}^{-d}\).
\end{theorem}
\begin{proof}
Increase the jet precision to \(n\ge M\), keeping angular degree
\(m\). The truncation torsors multiply the class by
\(\mathbb{L}^{(n-m)d}\). The rank \(e(a)\) translation torsors
and the free jet coefficients give the contribution
\[
 [U_J,\rho_a]\mathbb{L}^{nd-\sum_i a_i-e(a)}\mathbb{L}^{-nd}.
\]
In the monomial coordinates above, each punctured unit contributes
\(\mathbb{L}-1\) by extending its character to the line and removing
zero. The action on the cover is inflation by \(\zeta\mapsto
\zeta^{m/g_J}\). Partitioning \(B\) into trivializing pieces gives
the stated cover class globally. Sum the independent positive
orders. In particular minus the constant term at \(T=\infty\)
is \(\sum_J[\widetilde{D_J^\circ}](1-\mathbb{L})^{|J|-1}\), summed
over nonempty \(J\), since each fraction has constant term \(-1\).
\end{proof}

\begin{corollary}[Rotation marks]\label{cor:angular-marks}
For \(s\mid m\) there is an isomorphism
\[
 (A_{m,n}^{\mu_s})_{\mathrm{red}}
       \simeq A_{m/s,\lfloor n/s\rfloor}
\]
with residual action through \(\zeta\mapsto\zeta^s\).
Over \(\mathbb{C}\), fix \(x\in X_0\) and write \(A_{m,n,x}\) for
the center fiber. The element in the Burnside ring of \(G_m\)
whose subgroup marks are compactly supported Euler characteristics
of its fixed loci is
\[
 \sum_{N_i\mid m}
  \chi_c(D_i^\circ\cap h^{-1}(x))\,[G_m/\mu_{m/N_i}].
\]
The trivial-subgroup mark is the Lefschetz number of the \(m\)-th
power of local monodromy.
\end{corollary}
\begin{proof}
A fixed jet has only coefficients in degrees divisible by \(s\),
as one sees on an affine neighborhood of its center by taking
invariants in the truncated disk algebra. Substituting \(t^s\)
gives the asserted identification with its angular condition.
Take the nonequivariant Euler characteristic of the smaller
angular coefficient over \(x\). In Theorem~\ref{thm:angular-rational}
only singletons survive, and the finite \'etale cover contributes
its degree. Thus the answer is the sum of
\(N_i\chi_c(D_i^\circ\cap h^{-1}(x))\) over \(N_i\mid m/s\).
This is exactly the \(\mu_s\)-mark of the displayed orbit sum.
Marks are injective since on transitive sets the mark matrix for a
cyclic group is triangular in an order refining divisibility with
nonzero diagonal. At \(s=1\) apply A'Campo's formula
\cite{ACangular}, also \cite[Theorems~3.5.1--3.5.2]{DLangular}.
\end{proof}

The tower also gives transfers on finite \(G_m\)-sets \(P\) by
\(P\mapsto(\prod_{p\in P}\mathcal{Z}_m(f))^{hG_m}\), using the diagonal
action including permutation of the factors. A map of sets gives
restriction by reindexing and transfer by summing over each fiber.
Finite biproducts give these sums in the tower category. Iterated
sums agree coherently by the universal property of the biproduct,
and pullback squares give the same fiber sums. This is the Mackey
formula. These homotopy fixed points and the geometric fixed jet
schemes above are separate constructions.

\subsection{The oriented boundary and Betti monodromy}
\label{sec:betti-angular}

Suppose \(k=\mathbb C\) and use the resolution \(h:Y\to X\)
of this section. Write \(D=\bigcup_i D_i\) and work with analytic
spaces in the following comparison. Form the real oriented blowup
\(\beta:Y^{\mathrm{or}}\to Y\) along the components of \(D\).
In a polydisk with \(D\) given by the first \(r\) coordinates
replace \(x_i\) by \(s_i\theta_i\), with \(s_i\ge0\) and
\(\theta_i\in S^1\). All arguments of zero coordinates are
retained. Multiplication of a defining equation by a unit multiplies
the direction by the argument of that unit. These changes of charts
define a proper map, since locally the space is a closed subset of
the product with a compact torus. The function
\[
       \vartheta=\frac{u}{|u|}\prod_i\theta_i^{N_i},
       \qquad fh=u\prod_i x_i^{N_i},
\]
extends the argument of \(fh\). Put \(Z=\beta^{-1}(D)\) and
\(\widetilde Z=Z\times_{S^1}\mathbb R\), using
\(v\mapsto\exp(2\pi\sqrt{-1}\,v)\). Write \(b:\widetilde Z\to D\)
for the composite and \(h_0:D\to X_0\) for the restriction.

\begin{proposition}\label{prop:betti-angular}
With the universal-cover convention for Betti nearby cycles,
there is an equivalence with deck action
\[
 R\Psi_f\mathbb Q\simeq R h_{0,*} R b_*\mathbb Q.
\]
On \(D_J^\circ\) the complex \(Rb_*\mathbb Q\) restricts to
\(R(U_J\to D_J^\circ)_*\mathbb Q\).
For a positive order vector \(a\) with \(\sum N_i a_i=m\),
choose the deck generator \(v\mapsto v-1\). In the identification
below its map on the angular fiber is multiplication by
\((\exp(2\pi\sqrt{-1}\,a_i/m))_{i\in J}\).
The action on cochains is by pullback with this convention.
\end{proposition}

\begin{proof}
On \(Y^{\mathrm{or}}\) pull back the same cover by \(\vartheta\)
and denote its projection by \(p\). The complex \(Rp_*\mathbb Q\)
has just a degree-zero sheaf, locally the product of one copy of
\(\mathbb Q\) per sheet. Indeed arbitrarily small contractible
coordinate neighborhoods split the cover, and the cohomology of
their disjoint lifted copies is the product of the cohomologies.
The adjunction map from this sheaf to the derived direct image of
its restriction to the interior is an isomorphism. This follows
on the same neighborhoods since replacing their radii intervals
by the positive parts leaves them contractible and nonempty.
In the interior the pullback of the argument cover is the universal
cover in the definition of nearby cycles, the absolute value giving
the remaining real logarithm coordinate. As \(h\) is an isomorphism
on the complement of \(X_0\), composition of direct images and
proper base change for \(h\beta\) therefore give the first formula.
The sheaf restricts to the analogous product sheaf on \(Z\) by the
same evenly covered neighborhoods. This argument retains the
specialization maps at changes of stratum.

For the second assertion apply proper base change to
\(Z\to D\), retaining the product sheaf on \(Z\). Over the given
stratum directions are the circle quotients of the punctured
normal lines. On their lifted space subtract \(v\) from the
angle coordinate by multiplying the directions by
\(\exp(-2\pi\sqrt{-1}\,v a_i/m)\).
This gives the product of \(\mathbb R\) with the space of directions
of angular value one. The stated action follows by replacing
\(v\) by \(v-1\). The argument map of \(U_J\) to the latter
direction space has locally trivial contractible fibers. In
local norms the logarithms of the radii satisfy the single affine
equation \(\sum_i N_i\log |v_i|=-\log|u|\). Ordinary derived
direct image of the constant sheaf along either of these
projections is the constant sheaf, by the local product
description. The angular maps respect changes of normal frames
and the indicated rotations, proving the assertion with monodromy.
\end{proof}

The angular schemes here are recoverable on affine charts from
the marked cochains by Theorem~\ref{thm:relperfect}. The oriented
boundary supplies the topological gluing. This comparison takes
ordinary Betti cochains of the recovered schemes. It makes no
claim of faithfulness of Betti realization on categorical cochains.

\subsection{A transverse center and resolution independence}
\label{subsec:angular-transverse}

Consider a smooth blowup center \(Z\) in the boundary, having normal
crossings with it. On a piece of \(Z\cap D_J^\circ\) let \(K\subseteq J\)
index the branches containing the center locally. Use coordinates
\(x_i\) for the boundary and \(y_1,\ldots,y_c\) for the additional
equations of \(Z\). The normal bundle sequence on this piece is
\[
 0\longrightarrow V\longrightarrow N_{Z/Y}
 \longrightarrow\bigoplus_{i\in K}L_i^\vee\longrightarrow0 .
\]
Work on a trivializing piece with a splitting and write \(U\) for
the restricted angular scheme \(U_J\). Products with \(V\) below
are over this piece.

Fix the old positive orders \(a_i\) and put \(b=\min_{i\in K}a_i\).
The exceptional order \(l\) is the minimum of \(b\) and the orders
of the \(y_j\). Strict transforms for \(i\in K\) have order \(a_i-l\).
For \(0<l<b\) the angular scheme upstairs over the piece is
\(U\times(V\setminus0)\). At \(l=b\) it is \(U\times V\).
Indeed, in the first case the exceptional leading vector has
vanishing \(x_i\)-components for \(i\in K\) and a nonzero
\(y\)-component. In the second case its \(x_i\)-components are
the old \(v_i\) when \(a_i=b\) and zero otherwise. Its
\(y\)-component is arbitrary. Dividing the old leading coordinates
by any nonzero pivot of the exceptional vector recovers all strict
transform leading coefficients, including the units. Multiplication
by the pivot inverts this description on each chart. For \(V=0\)
only the endpoint remains, as in Proposition~\ref{prop:angular-toroidal}.

The underlying open inclusion of the two coefficients gives the
normal boundary
\[
 \operatorname{cofib}\big(
 \mathrm{EKGL}_{c,k}(U\times(V\setminus0))
 \longrightarrow\mathrm{EKGL}_{c,k}(U\times V)\big).
\]
The arrow is extension by zero. A splitting was used
in the coordinate description, and the formula is local. Already
for \(f=x\) on the plane blown up at the origin the two schemes are
\(\mathbb{G}_m\) and \(\mathbb{A}^1\). The resulting cofiber need not
map equivalently to the reduced zero-section cochains. In fact put
\(R=k[x]\) and \(M_b=R/(x^b)\), \(b\ge1\). All derived restrictions
to zero are \(k\oplus k[1]\). For \(j\ge1\) the kernel \(R/(x^j)\)
gives a supported operation to the point by tensor product and
direct image. It is admissible by Theorem~\ref{thm:kernels}, since
the kernel is perfect, connective and finite over the point.
It vanishes on extension from the puncture and hence factors
through the cofiber. On \(\bigoplus_b M_b^{\oplus n_b}\) it gives
zeroth cohomology of dimension \(d_j=\sum_b n_b\min(j,b)\).
Thus \(n_j=2d_j-d_{j-1}-d_{j+1}\) with \(d_0=0\). In particular
the cofiber distinguishes thicknesses lost on the reduced section.

\begin{proposition}[Comparison paths for angular specialization]
\label{prop:angular-paths}
In the localized relative scissors spectrum of Section~\ref{sec:values}
over \(X_0\), the points
\[
       \sum_{\varnothing\ne J}(-1)^{|J|-1}[U_J\to X_0]
\]
for any two projective log resolutions as above can be joined by
a path. Here the rotation action is forgotten. An equivariant
version holds after imposing paths for affine lifts.
\end{proposition}
\begin{proof}
At a fixed center piece the old cone of positive orders normalized
by \(\sum_i N_i a_i=1\) is an open simplex of dimension \(r-1\).
The coefficient sign is its compactly supported Euler characteristic.
An open simplex can be subdivided using actual scissors paths for
this convention. For a hyperplane cut through its interior the two
open sides have its sign and the intervening open face has opposite
sign. The inverse and addition paths in the infinite loop space
give the comparison. The same argument works for relatively open
convex polyhedra of the same dimension, and a finite list of
hyperplanes gives the required refinements by iteration.

Cut the old simplex by the comparisons of the \(a_i\) for \(i\in K\).
Over each resulting relatively open cell \(P\), the upper endpoint
\(l=b\) is a linear graph of dimension \(\dim P\). The region
\(0<l<b\) has dimension \(\dim P+1\). These are subdivisions of
the corresponding new contact cells: the linear inverse sends the
exceptional and strict orders to their sums for \(i\in K\), keeping
the others fixed. Equality of the normalizing equations follows
from the exceptional multiplicity \(\sum_{i\in K}N_i\). The same
cuts can therefore be made in the new cells. Partition the endpoint
coefficient \(U\times V\) by its zero section. The scissors path
splits off \(U\) and the remaining punctured coefficient cancels
with the interior one by the opposite signs. This gives a path over
each old piece, and the partitions of the center and its complement
give a path for the blowup. A common projective resolution followed
by relative weak factorization with boundary \cite{ATangular}
connects the two log resolutions by these comparisons. We claim
existence of paths, without a coherence assertion for different
factorizations.

For precision about actions, form the scissors spectrum of good
finite root-of-unity actions over \(X_0\) by invariant covers as in
Section~\ref{sec:spectral}, taking the filtered colimit under
inflation. Impose affine lifts by taking the cofiber of the
difference of the two forgetful maps from the scissors spectrum of
trivial affine bundles with two affine lifts of the same base action.
Here morphisms are restrictions to invariant locally closed subsets
of the base with bundle identifications preserving both lifts, and
covers partition the base. Include every rank and then invert
\(\mathbb{L}\) by the telescope. This gives a specified path between
the two lifts. For an angular coefficient choose an integral positive
order vector and its rotation as above. The resulting point in
this quotient admits comparison paths for all choices: in the
monomial coordinates on \(U_J\) the action on the cover is the
same after inflation, and the punctured characters can be changed
one at a time by extending to the line and subtracting its zero
section using scissors. Hence one may refine into rational cells
and use an integral multiple of a rational point of each cell.
The action on the extra \(V\)-coordinates is scalar of weight \(l\).
It too extends across zero, so the endpoint comparison just proved
applies after changing these characters. The argument would not
give a comparison of the original actions, as the node shows.
\end{proof}

\section[Angular specialization and categorical nearby cycles]{Angular specialization and nearby cycles at normal crossings}
\label{sec:logcycles}

Suppose that an arc has positive contact \(n_i\) with each of the
branches of a divisor. In local equations \(f=a\prod_i x_i^{N_i}\),
write \(x_i(t)=t^{n_i}(v_i+\cdots)\) with \(v_i\ne0\).
The order of \(f\) is \(\sum_iN_in_i\), and its leading coefficient is
\(a(0)\prod_i v_i^{N_i}\). The vectors \(v_i\) belong to the punctured
normal lines. We compare cochains of this angular equation with
specialization from the punctured family. The comparison retains the
normal bundles, and even a single smooth branch can contribute a derived
self-intersection before the angular realization.

\subsection{The pointed angular bar construction}

Let \(k\) be a field of characteristic zero, let \(X\) be separated of finite
type over \(k\), and let \(f:X\to\mathbb{A}^1\) be a function. Fix a
locally closed subscheme \(i:B\to X\) on which \(f=0\).
For \(h\geq1\) and \(q\geq0\) put
\[
 U_h=\{(x,z)\in X\times\mathbb{G}_m\mid z^h=f(x)\},
 \qquad U_{h,q}=U_h\times\mathbb{G}_m^q,
 \qquad a_{h,q}:U_{h,q}\to X .
\]
For a fixed endpoint \(c\in k^\times\), the schemes \(U_{h,q}\)
form a cosimplicial scheme over \(X\). On the list of \(q\) auxiliary
units the cofaces insert \(z\) at the beginning, repeat the \(j\)-th
unit for \(1\leq j\leq q\), or insert \(c\) at the end. The
codegeneracies omit one unit. These formulas satisfy the cosimplicial
identities since insertion of an endpoint followed by repetition
duplicates that endpoint.

\begin{definition}\label{def:log-bar}
The simplicial diagram of punctured specializations has term
\begin{equation}\label{eq:log-punctured}
 \Psi^{\mathrm{cat}}_{f,h,q}(B;c)
   = i^*(a_{h,q})_*\mathrm{EKGL}_{U_{h,q}}.
\end{equation}
Its maps are induced by derived pullback of complexes, using
\eqref{eq:coeffcomparison} and adjunction. Denote its geometric
realization in \(\operatorname{CatSH}(B)\) by
\(\Psi^{\mathrm{cat}}_{f,h}(B;c)\). For \(c=1\) define the
categorical nearby cycles of the periodic coefficient by
\[
 \Psi^{\mathrm{cat}}_{f}(B;\mathrm{EKGL})
   =\operatorname*{colim}_{h\geq1}
          \Psi^{\mathrm{cat}}_{f,h}(B;1),
\]
where the indexing set is the positive integers ordered by divisibility.
For \(h'=dh\), the transition is pullback by the \(d\)-th power on
\(z\) and on every auxiliary unit.
\end{definition}

The powers commute with the cofaces for endpoints \(c'\) and
\(c=(c')^d\). To retain the action of roots of unity on the bar
diagram, one may keep the endpoint as a variable over \(\mathbb{G}_m\).
Scaling \(z\), the auxiliary units and the endpoint by the same
\(\zeta\in\mu_h\) then gives equivariance, with
\(\mu_{dh}\to\mu_h\) acting by \(\zeta\mapsto\zeta^d\).
On a fixed endpoint this operation compares the diagrams at \(c\)
and \(\zeta c\). Scaling only \(z\) would fail to commute with the
first coface. We keep this distinction when using the pointed
realization.

Theorem~\ref{thm:punctured} applies since \(f\) is invertible on
\(U_{h,q}\) and \(i\) factors through \(V(f)\). In particular the target terms are grouplike and may
also be computed by applying \(i^*\) to
\(g_X((a_{h,q})_*\mathrm{EKGL}_{U_{h,q}})\).
The bar construction above specifies the coefficient and the indexing
maps. No comparison with a six-functor formalism for arbitrary
categorical coefficients is required.

\subsection{Descent from the universal chart}

Suppose now that \(X\) is smooth and that near \(B\) the divisor of
\(f\) has simple normal crossings with ordered branches \(D_1,\ldots,D_m\)
of multiplicities \(N_j>0\). Take \(B\) to be their intersection with
the other branches removed. Shrink \(X\) accordingly. Set
\[
 L_j=(I_{D_j}/I_{D_j}^2)|_B,\qquad
 \mathcal{N}=\bigoplus_{j=1}^m L_j^\vee .
\]
The initial form of \(f\) is a nowhere zero section of
\(\bigotimes_j L_j^{\otimes N_j}\). It defines a function
\(f_{\mathcal{N}}\) on the total space of \(\mathcal{N}\), by evaluation
on the indicated powers of the normal vectors. Write
\(\mathcal{N}^\times\) for the open where every vector is nonzero. Put
\[
 \mathcal{V}_h=
 \{(v,z)\in\mathcal{N}^\times\times\mathbb{G}_m
                  \mid z^h=f_{\mathcal{N}}(v)\},
 \qquad b_{h,q}:\mathcal{V}_h\times\mathbb{G}_m^q\to B.
\]
The angular cochains are the ordinary direct images
\[
 (b_{h,q})_*\mathrm{EKGL}_{\mathcal{V}_h\times\mathbb{G}_m^q}
\]
with the same bar maps. Direct image here records all complexes on
the punctured normal bundle as in \eqref{eq:ambient}.

\begin{theorem}[Comparison on a normal-crossings stratum]
\label{thm:log-normal}
There is a canonical morphism of simplicial objects in
\(\operatorname{CatSH}(B)\)
\begin{equation}\label{eq:log-angular}
 (b_{h,\bullet})_*\mathrm{EKGL}_{\mathcal{V}_h\times\mathbb{G}_m^\bullet}
 \longrightarrow \Psi^{\mathrm{cat}}_{f,h,\bullet}(B;c).
\end{equation}
The entire arrow is equivalent to the arrow for
\((\mathcal{N},f_{\mathcal{N}})\) along its zero section. The equivalences
commute with powers, permutations of the branches and simultaneous
scaling of the endpoint and the units.
\end{theorem}

\begin{proof}
We first verify the smooth exchange used below. For a smooth
\(p:S'\to S\) and a separated finite type \(a:Y\to S\), write
\(a':Y\times_SS'\to S'\). Then
\begin{equation}\label{eq:log-exchange}
 p^*a_*\mathrm{EKGL}_Y
       \longrightarrow a'_*\mathrm{EKGL}_{Y\times_SS'}
\end{equation}
is an equivalence. On raw framed presheaves smooth pullback is
restriction to \(S'\)-tests viewed over \(S\), by the adjunction on
framed labels used in Section~\ref{sec:framed}. This restriction
takes the raw Tate kernel to the corresponding kernel over \(S'\).
Apply it levelwise to the periodic system for the direct image in
\eqref{eq:ambient}. At \(W/S'\) its level is
\(\operatorname{Perf}^{\leq0}(W\times_SY)^\simeq\), with the same
external kernel action as for \(a'_*\). The restricted system is
therefore already local and satisfies the Tate loop equivalences.
Localizing this levelwise pullback computes the categorical pullback,
which proves \eqref{eq:log-exchange}. This verification is natural
in the maps of labelled schemes.

The universal chart is
\[
 \mathcal{X}=\mathbb{A}^m\times\mathbb{G}_m,\qquad
 F=a\prod_j x_j^{N_j},\qquad
 \pi:\mathcal{X}\to\mathbb{G}_m,\quad (x,a)\mapsto a.
\]
Write \(i_0\) for its zero section. The torus \(\mathbb{G}_m^m\)
acts by
\[
 (x_j,a)\longmapsto
 \left(u_jx_j,\ a\prod_j u_j^{-N_j}\right),
\]
where the first entry denotes the list of new coordinates. Give
the base of \(\pi\) the indicated action on \(a\). Then \(F\) is
invariant and both \(\pi\) and \(i_0\) are equivariant. On this
chart apply \(i_0^*\) to the counit
\(\pi^*\pi_*M\to M\) for
\(M=(a_{h,q})_*\mathrm{EKGL}_{U_{h,q}}\) formed with \(F\).
Since \(\pi i_0=\mathrm{id}\), this gives the desired angular arrow
on the universal chart.

Let \(P\to X\) be the product of the frame bundles of the invertible
ideals \(I_{D_j}\). The universal generators \(x_j\) on \(P\)
determine a unit \(a\) by \(f=a\prod_j x_j^{N_j}\).
This gives an equivariant morphism \(P\to\mathcal{X}\). It is smooth
near the inverse image of \(B\). Indeed, normal crossings provide
the independent differentials \(dx_j\) there. Along the torus
directions they vanish there, whereas \(d\log a\) restricts to
\(-\sum_j N_j\,d\log u_j\), which has rank one. The smoothness
criterion applies between smooth schemes. The inverse image of the
zero section is precisely \(P|_B\).

Pull back the universal comparison along this map and along the
successive overlaps \(P\times(\mathbb{G}_m^m)^n\). Smooth exchange
identifies the target with the pullback of \eqref{eq:log-punctured}
and the source with the cochains of the product of the punctured
normal lines in their given frames. The comparison is coherent on
the overlaps by naturality of the counit and the group action.
It suffices here to use the face maps of the action groupoid,
which are smooth. Restricting a cosimplicial limit to the injective
maps in \(\Delta\) preserves the limit. Indeed, over \([n]\) the
category of ordered strings in \([n]\) and subsequence inclusions
contracts by adjoining the terminal entry \(n\).

The torsor has Zariski local sections. Its descent diagram is split
on each such open, so Nisnevich descent for \(\operatorname{CatSH}\)
in the base \cite[Section 4]{CMS} gives the arrow on \(B\).
On the normal bundle the frame torsor over the zero section and
its map to the universal zero section coincide with these data.
This identifies the two arrows. All identifications were made
on the diagrams, which gives the stated compatibilities.
\end{proof}

\begin{corollary}[The angular fiber]\label{cor:log-angular-fiber}
Let \(F_1\subset\mathcal{N}^\times\) have equation \(f_{\mathcal{N}}=1\),
with projection \(b:F_1\to B\). Realization and passage to all
Kummer levels give a canonical arrow
\[
 b_*\mathrm{EKGL}_{F_1}
 \longrightarrow \Psi^{\mathrm{cat}}_f(B;\mathrm{EKGL}).
\]
\end{corollary}

\begin{proof}
At endpoint \(1\) there is an augmentation of the simplicial
angular cochains to \(b_*\mathrm{EKGL}_{F_1}\) obtained by setting
\(z\) and all the auxiliary units equal to \(1\).
Choose a branch \(j\) and take \(h\) divisible by \(N_j\). The map
\(F_1\times\mathbb{G}_m\to\mathcal{V}_h\) multiplying the \(j\)-th
vector by \(z^{h/N_j}\) and keeping \(z\) identifies the geometric
bar terms with \(F_1\times\mathbb{G}_m^{q+1}\). The cofaces repeat
an entry of the unit list or append \(1\). Deleting its first
entry gives the extra codegeneracy splitting the augmentation
after pullback on cochains. Hence the augmentation is an equivalence
on realization. Its definition is independent of \(j\) and is
compatible with powers. Such levels are cofinal. Applying
Theorem~\ref{thm:log-normal} gives the assertion without a tensor
product formula for cochains.
\end{proof}

\subsection{Arbitrary inputs and the comparison with classical nearby cycles}
\label{sec:nearby-general}

Write \(X_\eta=f^{-1}(\mathbb{G}_m)\),
\(j:X_\eta\hookrightarrow X\) and \(a_{h,q}=j r_{h,q}\).
For \(M\in\operatorname{CatSH}(X_\eta)\) form
\begin{equation}\label{eq:nearby-general}
 \Psi^{\mathrm{cat}}_f(B;M)=
 \operatorname*{colim}_{h\geq1}
 \left|[q]\longmapsto i^*(a_{h,q})_*r_{h,q}^*M\right|.
\end{equation}
Here the colimit is indexed by positive integers with arrows
\(h\to h'\) for \(h\mid h'\), and the endpoint is \(1\).
For a map of terms \(u\) over \(X_\eta\), the transition is the unit
of \(u^*\dashv u_*\) inside direct image. The adjunction for a
composite identifies these transformations coherently. Every
\(r_{h,q}\) is smooth in characteristic zero, so the comparison
\(r_{h,q}^*\mathrm{EKGL}_{X_\eta}\to\mathrm{EKGL}_{U_{h,q}}\)
is an equivalence by smooth change of base in \cite{CMS}.
This recovers Definition~\ref{def:log-bar}.
Over a field of positive characteristic the same prescription with
\(h\) prime to the characteristic defines the tame diagram.

\begin{proposition}\label{prop:nearby-general}
The object \eqref{eq:nearby-general} is grouplike. For geometric
coefficients \(M=b_*\mathrm{EKGL}_W\), with \(b:W\to X_\eta\)
separated of finite type, its map to
\(\Psi^{\mathrm{cat}}_f(B;g_{X_\eta}M)\) is an equivalence.
For every \(M\) there is a natural comparison
\begin{equation}\label{eq:nearby-loc}
 L_B\Psi^{\mathrm{cat}}_f(B;M)
     \longrightarrow \Psi^{\mathrm{SH}}_f(B;L_{X_\eta}M).
\end{equation}
On the right one restricts classical motivic nearby cycles to \(B\).
\end{proposition}

\begin{proof}
Each term is grouplike by Theorem~\ref{thm:punctured}, first taking
the closed zero locus and then restricting to \(B\). Colimits of
grouplike objects are grouplike since the shear map uses only finite
direct sums and commutes with colimits. For the second assertion use
smooth exchange \eqref{eq:log-exchange} for \(r_{h,q}\) and \(b\).
The pulled-back input is again geometric and pullback commutes with
group completion. Now apply \eqref{eq:punctured-comparison} at
every term.

For the last assertion apply \(L_B\) to the colimit. It commutes
with pullbacks. The mate of this commutation for \(a_{h,q}\)
gives a map to
\(i^*_{\mathrm{SH}}(a_{h,q})_{*,\mathrm{SH}}
r_{h,q,\mathrm{SH}}^* L_{X_\eta}M\).
Composition of mates gives compatibility with all units in the
diagram. The resulting colimit is the angular and power presentation
of nearby cycles \cite[Definitions 4.3 and 4.11]{AyoubNearby},
\cite[Definition 1.1 and Examples 1.2--1.4]{PhamNearby}.
In passing from the whole zero locus to \(B\) we use the
colimit-preserving pullback there. This constructs the comparison
without requiring that localization commute with an arbitrary
direct image.
\end{proof}

\begin{corollary}[Local inputs and the universal comparison]
\label{cor:local-input}
For \(H\in\mathrm{SH}(X_\eta)\) the natural comparison is an equivalence
\[
 L_B\Psi^{\mathrm{cat}}_f(B;\iota_{X_\eta} H)
       \simeq\Psi^{\mathrm{SH}}_f(B;H).
\]
In particular \(\Psi^{\mathrm{SH}}_f(B;-)\) is the pointwise left
Kan extension of \(L_B\Psi^{\mathrm{cat}}_f(B;-)\) along \(L_{X_\eta}\).
Likewise, using group completion in place of \(L\) and the inclusion
of grouplike objects in place of \(\iota\) gives the bar construction
in the grouplike subcategories.
\end{corollary}

\begin{proof}
For a smooth map \(r\), categorical pullback preserves local objects.
One way to see this is to restrict the affine-line tests of
\cite[\S1]{GMS} to smooth tests over the new base. They remain
smooth over the old base, the Tate twists restrict to the same
twists and the graph projections are the same projections.
Grouplikeness is preserved by pullback as well. Therefore
\(r^*\iota H\simeq\iota r^*_{\mathrm{SH}}H\). For every \(a\), the
identity \(La^*\simeq a^*_{\mathrm{SH}}L\) gives
\(a_*\iota\simeq\iota a_{*,\mathrm{SH}}\) by passage to right
adjoints. Use these identities with \(r=r_{h,q}\) and \(a=a_{h,q}\).
After \(i^*\) and localization every term of the comparison is an
equivalence. Colimits prove the first assertion. For the Kan
extension, the category of pairs \((M,L_{X_\eta}M\to H)\) is the
slice over \(\iota_{X_\eta}H\) and thus has terminal object
\((\iota_{X_\eta} H,\operatorname{id})\). The same adjunction argument
applies to the grouplike reflection.
\end{proof}

For \(E\in\operatorname{CatSH}(X)\), the units on all terms give a
specialization \(i^*E\to\Psi^{\mathrm{cat}}_f(B;j^*E)\).
We use its cofiber as the convention for vanishing cycles.
If the split zero acts invertibly on \(M\), then
\(\Psi^{\mathrm{cat}}_f(B;M)=0\). Indeed its action is invertible
on each term by the projection formula for the invertible Tate
coordinate. It is also null by the argument of
Theorem~\ref{thm:punctured} with \(t=f\). This applies to Boolean
modules by the split-zero normalization of \cite[\S7]{CMS}.
In particular one cannot impose the classical smooth normalization
on this construction for every categorical coefficient.

To keep the angular value, put
\(f^{\mathrm{mon}}(x,\lambda)=f(x)/\lambda\) on
\(X\times\mathbb G_m\), and pull the input back by projection from
\(X_\eta\times\mathbb G_m\). Denote \eqref{eq:nearby-general} for
these data on \(B\times\mathbb G_m\) by
\(\Psi^{\mathrm{cat,mon}}_f(B;M)\). The preceding corollary applies
to this version as well. Replacing \(\lambda\) by its inverse
exchanges the two conventions for the angular coordinate.

\begin{proposition}[Change of the ambient scheme]\label{prop:near-mates}
For a separated morphism \(u:X'\to X\) of finite type put
\(f'=fu\), \(B'=B\times_X X'\), and denote the induced morphisms
by \(u_B,u_\eta\). There are comparisons
\begin{align*}
 u_B^*\Psi^{\mathrm{cat}}_f(B;M)
   &\longrightarrow\Psi^{\mathrm{cat}}_{f'}(B';u_\eta^* M),\\
 \Psi^{\mathrm{cat}}_f(B;u_{\eta,*}N)
   &\longrightarrow u_{B,*}\Psi^{\mathrm{cat}}_{f'}(B';N).
\end{align*}
They are compatible with composition, with the variable angular
parameter and with specialization from the ambient scheme.
For \(u\) smooth the first arrow is an equivalence on the
geometric inputs of Proposition~\ref{prop:nearby-general}.
For \(u\) proper and \(N=\iota_{X'_\eta}H\), the composite of
the localized second arrow with the comparison to
\(u_{B,*,\mathrm{SH}}\Psi^{\mathrm{SH}}_{f'}(B';H)\)
is an equivalence.
\end{proposition}
\begin{proof}
For a term \(a=a_{h,q}\) in \eqref{eq:nearby-general}, write
\(a'\) for its pullback and \(u_{h,q}\) for the other projection.
Use the adjoint of the pulled-back counit
\[
              u^*a_*\longrightarrow a'_*u_{h,q}^*
\]
and then restrict to \(B'\). The two ways of passing across a
map of terms agree, since after adjunction both are the counit
for the composite. The same description on strings gives the
coherences. Pullback commutes with both colimits, giving the
first arrow. Its mate gives the second, without any interchange
of direct image and realization. This construction also works
with the angular coordinate present and commutes with units
from the ambient scheme.

For \(u\) smooth and \(M=b_*\mathrm{EKGL}_W\), apply
\eqref{eq:log-exchange} to \(b\) along \(r_{h,q}\), to the
resulting composite direct image along \(u\), and to \(b\)
along \(u_\eta\). The termwise maps are equivalences.
For the proper assertion use
\(u_{\eta,*}\iota H=\iota u_{\eta,*,\mathrm{SH}}H\)
and Corollary~\ref{cor:local-input}. By composition of mates the
indicated composite becomes the classical direct image comparison.
In \(\mathrm{SH}\), proper base change first along \(r_{h,q}\)
and then along \(i\) identifies the terms with the direct images
of the corresponding terms for \(f'\). Proper direct image preserves
colimits there by \cite[Proposition~6.6 and Corollary~6.7]{PhamNearby}.
This proves the assertion without assuming categorical proper base
change for arbitrary coefficients.
\end{proof}

There is a useful computation in the opposite direction. The
categorical motive of an angular fiber represents the classical
answer when tested against a local coefficient. This uses an
internal Hom and does not require inverting \eqref{eq:nearby-loc}.

\begin{theorem}[Classical tests of the normal model]
\label{thm:nearby-local-tests}
In the notation of Theorem~\ref{thm:log-normal} let
\(p:\mathcal{N}\to B\) be the projection, \(p_\eta\) its restriction
to \(\mathcal{N}^\times\), and \(H\in\mathrm{SH}(B)\). There is a
natural equivalence in \(\operatorname{CatSH}(B)\)
\[
 \underline{\operatorname{Hom}}\bigl(\Pi_B(F_1),\iota_B H\bigr)
  \simeq
 \iota_B\Psi^{\mathrm{SH}}_{f_{\mathcal N}}(B;p_\eta^*H).
\]
For \(H=\mathbf{1}\) the same answer computes the restriction to \(B\)
of the classical nearby cycles of the unit for \(f\) on \(X\).
\end{theorem}

\begin{proof}
First work entirely in \(\mathrm{SH}\) on \(\mathcal N\). Write \(s\)
for the zero section and \(a\) for one of the maps
\(\mathcal{V}_h\times\mathbb{G}_m^q\to\mathcal N\).
The object \(M=a_*a^*p^*H\) is equivariant under dilation of the
normal coordinates by \(u^h\). Indeed lift this dilation by
multiplying \(z\) by \(u^{\sum N_i}\) and keeping all auxiliary units
fixed. Smooth base change and the pullback description of the
coefficient supply the equivariance.

We prove that \(p_*M\to s^*M\) is an equivalence. The fiber
\(K=\operatorname{fib}(M\to s_*s^*M)\) is equivariant and \(s^*K=0\).
Let \(\alpha:\mathbb A^1\times\mathcal N\to\mathcal N\) be the
extended dilation, \(v\) the projection and \(j'\) the open over
\(\mathbb G_m\). Localization gives
\[
 \alpha^*K\simeq j'_!j'^*\alpha^*K
       \simeq j'_!j'^*v^*K\longrightarrow v^*K.
\]
This arrow restricts to the identity at \(1\) and to zero at \(0\).
For any \(A\in\mathrm{SH}(B)\), pull a morphism \(p^*A\to K\)
back by \(\alpha\) and compose with the arrow, using
\(\alpha^*p^*A=v^*p^*A\). Full faithfulness of \(v^*\) identifies
the two endpoint restrictions. Hence the identity of the mapping
space from \(p^*A\) to \(K\) is homotopic to zero. It follows that
\(p_*K=0\), proving the assertion.

The comparison \(p_*\to s^*\) itself is natural for all maps of the
diagram, even though the dilation used to prove invertibility varies
with \(h\). As \(pa\) is smooth, \(p_*M\) is the internal Hom from
the suspension spectrum of the angular term into \(H\).
The extra codegeneracy of Corollary~\ref{cor:log-angular-fiber}
now computes the colimit as the internal Hom from
\(\Sigma^\infty_+F_1\) into \(H\). Applying \(\iota_B\) gives the
displayed equivalence by the monoidal adjunction with \(L_B\), as
\(L_B\Pi_B(F_1)=\Sigma^\infty_+F_1\). We applied this right adjoint
only after computing the colimit.

Finally, for the unit, pull the ordinary nearby-cycle diagram on
the universal chart back to the frame bundle and its overlaps, as
in Theorem~\ref{thm:log-normal}. Smooth base change in \(\mathrm{SH}\)
compares each term and respects the units of the adjunctions. Both
normal models give the same diagram on this cover, and Zariski
descent proves the last assertion.
\end{proof}

\subsection{Logarithmic forms of the angular fiber}

The normal lines also determine the differential in a calculation
with differential forms. The character group of
\[
 H=\ker\left(\mathbb{G}_m^m\longrightarrow\mathbb{G}_m,\quad
                  (u_j)\longmapsto\prod_j u_j^{N_j}\right)
\]
is \(\mathbb{Z}^m/\mathbb{Z}(N_1,\ldots,N_m)\).
Use the convention that the monomial \(x^{\boldsymbol b}=\prod_j x_j^{b_j}\)
has character represented by \(\boldsymbol b\in\mathbb{Z}^m\).
In local equations write
\[
 \theta_j=d\log x_j,\qquad
 \ell=d\log f=d\log a+\sum_jN_j\theta_j,\qquad
 L_{\boldsymbol b}=\bigotimes_j L_j^{\otimes b_j}.
\]
Logarithmic differentials restrict as a complex to \(B\) since
\(dx_j=x_j\theta_j\). Put
\[
 \mathcal{E}_{\boldsymbol b}^\bullet=
   \Omega_{X/k}^\bullet(\log D)|_B\otimes L_{\boldsymbol b},
 \qquad D=\bigcup_jD_j .
\]
For \(l\in\mathbb{Z}\) the monomial \(z^l x^{\boldsymbol b}\) on
\(\mathcal{V}_h\) has logarithmic differential
\((l/h)\ell+\sum_j b_j\theta_j\). In normal coordinates this gives
the operators
\begin{equation}\label{eq:log-connection}
 \nabla=d+\left(\frac{l}{h}\ell+\sum_j b_j\theta_j\right)\wedge,
 \qquad \beta_h=\frac1h\ell\wedge
\end{equation}
on \(\mathcal{E}_{\boldsymbol b}^\bullet\). A change of generators
\(x_j'=u_jx_j\) adds \(d\log(\prod_j u_j^{b_j})\) to the connection
form, precisely the change of frame in \(L_{\boldsymbol b}\).
The form \(\ell\) is invariant. The forms are closed, so
\(\nabla^2=\beta_h^2=\nabla\beta_h+\beta_h\nabla=0\).
Under \(h\mapsto dh\), \(l\mapsto dl\) the connection is unchanged
and \(\beta_h=d\beta_{dh}\), with \(d\) here the positive integer
in the power map.

\begin{proposition}\label{prop:log-forms}
The character summand of \(b_*\Omega^\bullet_{F_1/k}\) indexed by
\(\boldsymbol b\) is canonically isomorphic to
\[
 \left(
 \mathcal{E}_{\boldsymbol b}^\bullet/
       (\ell\wedge\mathcal{E}_{\boldsymbol b}^{\bullet-1}),
 \ \overline{\nabla}
 \right).
\]
\end{proposition}
\begin{proof}
In a frame of the conormal lines the algebra of \(F_1\) is
\(\mathcal{O}_B[x_1^{\pm1},\ldots,x_m^{\pm1}]/(a\prod_jx_j^{N_j}-1)\),
where \(a\) is restricted to \(B\). Its given character space
is freely generated over \(\mathcal{O}_B\) by \(x^{\boldsymbol b}\).
Absolute forms are generated by forms of \(B\) and the \(\theta_j\)
with the additional relation \(\ell=0\). These generators are
exactly those of the restricted logarithmic algebra, as is seen
in local parameters extending the equations of the branches.
On multiplying a form by \(x^{\boldsymbol b}\), exterior differentiation
gives \eqref{eq:log-connection} modulo \(\ell\). The transformation
of the monomial on overlaps is the transition of
\(L_{\boldsymbol b}\). Changing the representative by the multiplicity
vector multiplies the generator by \(a^{-1}\), giving the same
identification under the initial form of \(f\).
\end{proof}

\begin{example}[A nonsplit angular fiber]\label{ex:log-nonsplit}
Take \(B=\mathbb{P}^1_k\), \(L=\mathcal{O}(1)\) and let
\(f\) be the pairing on the total space of \(L\oplus L^\vee\).
Then \(F_1=L^\times\). The extension
\[
 0\longrightarrow\Omega^1_{B/k}\longrightarrow
 \Omega^1_{X/k}(\log D)|_B/\mathcal{O}_B\ell
 \longrightarrow\mathcal{O}_B\longrightarrow0
\]
has transition cocycle \(d\log u_{\alpha\beta}\) for the local
generators of one conormal line. On the two affine charts of
\(\mathbb{P}^1\) this is \(\pm dx/x\), a generator of
\(H^1(B,\Omega^1_{B/k})\).

The failure of splitting can be detected on the angular cochains.
After group completion and direct image to \(k\), evaluate on the
point using Theorem~\ref{thm:geometric-completion}. Localization at
the zero section of \(L\), homotopy invariance over the regular
base and the Koszul resolution of that section give
\[
 K(L^\times)\simeq
 \operatorname{cofib}\big(
 K(B)\xrightarrow{\,1-[L^\vee]\,}K(B)\big).
\]
Here \(K\) denotes nonconnective algebraic \(K\)-theory. By the
projective bundle formula, \(1,\epsilon=1-[\mathcal{O}(-1)]\)
give a \(K(k)\)-basis with \(\epsilon^2=0\). Multiplication by
\(\epsilon\) carries the first basis vector to the second and the
second to zero. Hence \(K(L^\times)\simeq K(k)\oplus\Sigma K(k)\).
For the trivial line, the Euler operator is zero and the corresponding
spectrum is \(K(B)\oplus\Sigma K(B)\). The two zeroth groups have
ranks one and two. Thus replacing the normal bundles by trivial
bundles already changes the source of the angular comparison.
\end{example}

\subsection{A face diagram independent of the compactification}

Fix one term \(a:U\to X\) of the punctured diagram. Suppose it
admits a factorization \(U\hookrightarrow W\xrightarrow{p}X\) by an
open immersion into a smooth scheme and a proper morphism, with
simple normal-crossings complement \(\bigcup_{j=1}^s D_j\).
For \(I\subseteq\{1,\ldots,s\}\) put \(D_I=\bigcap_{j\in I}D_j\),
\(D_\varnothing=W\) and \(p_I=p|_{D_I}\). On the subsets ordered
by reverse inclusion use the cube
\[
 I\longmapsto g_X\big((p_I)_*\mathrm{EKGL}_{D_I}\big).
\]
Its maps are the direct images along closed immersions between the
faces. These are perfect pushforwards since the faces are regular.
The total cofiber means the cofiber of the colimit over nonempty
\(I\) mapping to the vertex \(\varnothing\). We use the stable
subcategory of grouplike objects.

\begin{theorem}[Specialization from the faces]\label{thm:log-faces}
There is a canonical equivalence
\begin{equation}\label{eq:log-face-comparison}
 \operatorname*{cofib}\left(
  \operatorname*{colim}_{I\ne\varnothing}
    i^*g_X\big((p_I)_*\mathrm{EKGL}_{D_I}\big)
       \longrightarrow i^*g_X(p_*\mathrm{EKGL}_W)
 \right)
 \simeq i^*a_*\mathrm{EKGL}_U .
\end{equation}
The augmented total objects for different choices of \(W\) are
canonically equivalent. For the Kummer and bar diagrams these
equivalences are coherent when the structure maps on the total
objects are transported from the open terms.
\end{theorem}

\begin{proof}
First omit \(i^*\). The inclusion of \(U\) in \(W\) gives a map
from the total cofiber to \(g_X(a_*\mathrm{EKGL}_U)\). The
nullhomotopies on the other vertices come from the empty pullbacks
to \(U\). By Theorem~\ref{thm:geometric-completion}, all these
objects are in the image of \(U_X\), which is fully faithful and
preserves finite limits and hence finite colimits between the
stable categories. On every smooth \(X\)-test \(T'\), all the
schemes \(T'\times_XD_I\) are regular, being smooth over \(D_I\).
The same holds for their open complements.

For one divisor, localization and d\'evissage identify the cofiber
of its direct image with \(K\)-theory of the open complement
\cite[Chapter V, \S6, Example 6.11]{WeibelTransfer}. In detail,
the supported coherent sheaves have a finite filtration by powers of
the ideal, with quotients on the divisor. Regularity identifies
coherent and perfect \(K\)-theory on the ambient scheme, the
divisor and the open. For more divisors, take the cofiber first in
the last direction at every remaining vertex. This deletes the
last divisor from each face. The localization maps commute with
the remaining closed pushforwards by open base change. Induction
gives \(K(T'\times_X U)\). This argument applies at every Tate
level and proves the equivalence before restriction to \(B\).
Exactness of \(i^*\) on grouplike objects and
Theorem~\ref{thm:punctured} now give \eqref{eq:log-face-comparison}.

For any two choices the augmentations identify the two total
objects over the same punctured specialization. The space of
equivalences over this fixed target is contractible, since each
augmentation is an equivalence. This also explains the assertion
for a diagram. Choose the augmented object at every vertex and
transport the diagram across the resulting objectwise equivalences.
The space of transports with these fixed equivalences is contractible.
One need not extend a bar map to a morphism of compactifications.
\end{proof}

The restriction \(i^*\) in \eqref{eq:log-face-comparison} acts on
the direct image. For a finite face morphism, Proposition~\ref{prop:finite-faces}
identifies that term with the cohomology object of the derived fiber
\(D_I\times_X^{\mathrm{L}} B\). Formula~\eqref{eq:log-face-comparison}
makes no assertion of this kind for an arbitrary proper face.
It gives independence of the total object. It does not identify
the filtrations by number of intersecting divisors for different
compactifications.

\subsection{The first derived contribution}

\begin{proposition}\label{prop:log-first-contribution}
For \(X=\mathbb{A}^1_k\), \(f=x\) and \(B=V(x)\), the cofiber of
the group-completed angular comparison at \(h=1\), \(q=0\) is
\begin{equation}\label{eq:log-contribution}
 \Sigma\operatorname{cofib}\left(
 U_k\mathrm{K}^{\mathrm{nc}}_{B/B}\longrightarrow
 U_k\mathrm{K}^{\mathrm{nc}}_{(B\times_X^{\mathrm{L}} B)/B}
 \right).
\end{equation}
It is nonzero in \(\operatorname{CatSH}(k)^{\mathrm{gp}}\) and
vanishes after affine-line localization.
\end{proposition}

\begin{proof}
Let \(\pi:X\to B\) be the projection and \(i:B\to X\) its zero
section. For the one-face localization triangle over \(X\), compare
\(i^*\pi^*\pi_*\) with \(i^*\) by the counit. These functors on
grouplike objects are exact. On the punctured term this is precisely
the group-completed angular comparison. Indeed, group completion
commutes here with direct image of geometric coefficients by
Theorem~\ref{thm:geometric-completion}, and smooth exchange identifies
the pullbacks. The equivariant construction of
Theorem~\ref{thm:log-normal} on a total normal bundle gives the
counit for its projection. This can be checked on the pulled-back
frame bundle, which is the vector bundle over the frames of the
base and maps to the universal chart by a Cartesian square over
the unit coordinate.

On the ambient term the comparison is restriction from the affine
line to the zero section over each smooth \(k\)-test. It is an
equivalence by homotopy invariance over regular schemes. On the closed
term it is the arrow inside \eqref{eq:log-contribution}, by
Proposition~\ref{prop:finite-faces} for the zero section. More
explicitly, the map from the constant coefficient on \(X\) to
the coefficient of the section by restriction is induced by
\(\mathcal{O}_X\to i_*\mathcal{O}_B\). After applying \(i^*\) the
algebra map becomes \(k\to k\otimes^{\mathrm{L}}_{k[x]}k\).
Taking cofibers of the three vertical arrows of the comparison of
triangles proves \eqref{eq:log-contribution}.

Put \(A=k\otimes^{\mathrm{L}}_{k[x]}k\). Its Koszul presentation
gives \(\pi_0 A=k\) and \(\pi_1 A=k\). The augmentation \(A\to k\)
splits the inclusion \(k\to A\). The kernel of
\(K_2(A)\to K_2(k)\) contains \(\pi_1 A\). To see this, compute
connective \(K\)-theory by group completion of finite projectives
\cite[Example A.0.6]{Cob}. They are free over this local animated
ring. The determinant on the general linear groups gives a map
from that group completion to graded lines, compatible with block
sum and with reduction to \(k\). One can compute determinants
degree by degree on invertible matrices in a simplicial commutative
ring model, or use the determinant morphism of the general linear
group schemes. The rank-one inclusion followed by determinant is
the identity on automorphisms of a line. On second homotopy groups
this splits off \(\pi_1\operatorname{GL}_1(A)=\pi_1 A\), whose
reduction to \(k\) is zero. Thus evaluation of the inner cofiber
in \eqref{eq:log-contribution} on the point is nonzero.

For the localization assertion, the endomorphism \(x\mapsto ux\)
of the line over \(\mathbb{A}^1_u\) preserves the zero section.
On the derived self-intersection this gives \(A\to A[u]\) with
endpoints the identity and the composite \(A\to k\to A\).
The latter factorization follows by functoriality of the derived
pushout, since at \(u=0\) the whole span factors through the span
of three copies of \(k\) with identity arrows. After tensoring
with each smooth test and applying \(K\)-theory, these operations
commute with the projective-line Bott maps. They give an
affine-line homotopy on the graph spectrum. By the identification
of affine-line localization in \cite{GMS}, the inclusion in
\eqref{eq:log-contribution} therefore becomes an equivalence.
\end{proof}

\subsection{A contribution surviving the angular realization}

Continue with \(f=x\) and \(B=\operatorname{Spec}k\). Denote by
\(\operatorname{Def}^{\mathrm{ang}}_{h,q}\) the cofiber of the
group completion of \eqref{eq:log-angular} at endpoint \(1\).
Let \(\operatorname{Def}^{\mathrm{ang}}_f\) be the cofiber of the
group completion of the arrow in Corollary~\ref{cor:log-angular-fiber}.
It is the filtered colimit over \(h\) of the geometric realizations
in \(q\), by preservation of colimits by group completion.
For \(M\in\operatorname{CatSH}(k)^{\mathrm{gp}}\) write
\[
 \pi_j^{\mathrm{cat}}(M)
   =\pi_j\operatorname{map}_{\operatorname{CatSH}(k)^{\mathrm{gp}}}
                            (\mathbf{1},M),\qquad
 \pi_j^{\mathrm{MS}}(M)
   =\pi_j\operatorname{map}_{\mathrm{MS}(k)}(\mathbf{1},\Theta_k M),
\]
using mapping spectra from the respective tensor units.

\begin{theorem}\label{thm:log-full-contribution}
The comparison induced by \(\Theta_k\) is an isomorphism
\[
 \pi_1^{\mathrm{cat}}(\operatorname{Def}^{\mathrm{ang}}_f)
 \longrightarrow
 \pi_1^{\mathrm{MS}}(\operatorname{Def}^{\mathrm{ang}}_f)
 \simeq \bigoplus_{\lambda\in\mathbb{Q},\ 0<\lambda<1} k .
\]
In particular the pointed angular morphism fails to be an equivalence
even after group completion and passage to all Kummer levels.
Its group-completed cofiber vanishes under affine-line localization.
\end{theorem}

\begin{proof}
For \(q=0\) compactify the puncture by the finite morphism
\(\mathbb{A}^1_z\to X\), \(x=z^h\), with boundary the reduced origin.
Write \(R_h=k[z]/(z^h)\) and retain \(A=k\otimes^{\mathrm{L}}_{k[x]}k\).
Repeat the comparison of triangles in
Proposition~\ref{prop:log-first-contribution}. The closed term still
gives the inclusion into the derived self-intersection. On the
ambient term the comparison on the point is
\[
 K(k[z])\longrightarrow K(R_h).
\]
Indeed the finite map is flat, and the restriction from the
constant coefficient factors through the counit. The map from
the constant coefficient is an equivalence on the source by
homotopy invariance on regular tests. On the target it is extension
of scalars by Proposition~\ref{prop:finite-faces}.
Writing \(K(D,k)=\operatorname{fib}(K(D)\to K(k))\) for an augmented
\(k\)-algebra \(D\), we obtain a cofiber sequence on evaluation
after \(\Theta_k\)
\begin{equation}\label{eq:log-low-degree}
 K(A,k)\longrightarrow K(R_h,k)\longrightarrow
 \operatorname{map}_{\mathrm{MS}(k)}
       (\mathbf{1},\Theta_k\operatorname{Def}^{\mathrm{ang}}_{h,0}).
\end{equation}
The vertical cofibers are the relative spectra since the augmentations
split the respective structure maps.

Truncation from \(A\) to \(k\) induces isomorphisms through \(K_1\),
and reduction from \(R_h\) to \(k\) induces isomorphisms through \(K_0\)
\cite[Propositions 2.23--2.24]{KhanLog}. The splittings therefore
give
\[
 \pi_j^{\mathrm{MS}}(\operatorname{Def}^{\mathrm{ang}}_{h,0})=0
 \quad(j\leq0),\qquad
 \pi_1^{\mathrm{MS}}(\operatorname{Def}^{\mathrm{ang}}_{h,0})
      \simeq 1+zR_h .
\]
Here we used the determinant computation of \(K_1\) of a commutative
local ring. The isomorphism comes from the ambient term in
\eqref{eq:log-low-degree}. Hence it is natural under \(h\mid dh\),
with \(z\mapsto w^d\) on principal units. Indeed the map of ambient
lines restricts to the power map of punctures. This avoids identifying
the transition on closed terms with a reduced pullback, which would
discard the multiplicity of the inverse image of the origin.

We next show that simplicial realization preserves these first groups.
Over \(X\), before applying \(i^*\), every smooth test pulled back to
\(U_h\) is regular. The fundamental theorem of \(K\)-theory for a
Laurent variable over a regular scheme gives the two summands
\(K(-)\) and \(\Sigma K(-)\), by constant pullback and multiplication
by the class of the variable
\cite[Chapter V, \S\S6, 8]{WeibelTransfer}. These maps commute with the
projective-line bonding maps. Thus we have this splitting on the
graph spectra and hence, by Theorem~\ref{thm:geometric-completion},
on the group-completed direct images over \(X\).
Apply the exact comparison functors \(i^*\pi^*\pi_*\) and \(i^*\)
and take the cofiber. For degeneracy maps this gives compatible
decompositions
\[
 \operatorname{Def}^{\mathrm{ang}}_{h,q}
 \simeq \bigoplus_{J\subseteq\{1,\ldots,q\}}
           \Sigma^{|J|}\operatorname{Def}^{\mathrm{ang}}_{h,0}.
\]
A degeneracy inserts the constant summand in the new position.
The latching cofiber is consequently the single summand for the
full subset. To see this at the level of colimits, the proper
surjections from \([q]\) are indexed by the proper subsets of its
\(q\) jumps. A summand for a proper \(J\) occurs over subsets
containing \(J\), a category with initial object \(J\).
The successive cofibers of the skeletal filtration of realization
are therefore
\(\Sigma^{2q}\operatorname{Def}^{\mathrm{ang}}_{h,0}\) for \(q>0\),
including the suspension by the simplicial dimension.

The functor \(\Theta_k\) preserves colimits and the graph unit of
\(\mathrm{MS}(k)\) is compact \cite{GMS}. Thus evaluation after
\(\Theta_k\) preserves the filtered colimits in this calculation.
Each positive skeletal layer has vanishing groups through degree
two, so degree zero of the simplicial object already computes
\(\pi_1^{\mathrm{MS}}\) of the realization. The finite logarithm
identifies \(1+zR_h\) with \(\bigoplus_{1\leq a<h}kz^a\) since
\(k\) has characteristic zero. Under \(z^a\mapsto w^{da}\) the
index \(a/h\) is preserved. The colimit gives the asserted sum.

Each \(\operatorname{Def}^{\mathrm{ang}}_{h,0}\) lies in the
essential image of \(U_k\), by the finite face formula and closure
under finite cofibers. The Laurent splitting gives the same
assertion in every simplicial degree. Lemma~\ref{lem:realized-colimits}
then applies to the realization and the directed system in \(h\).
The unit of \(\Theta_k\dashv U_k\) on the final cofiber is an
equivalence, giving the claimed comparison by adjunction.

Finally the two relative terms at level zero become zero under
affine-line localization. The homotopy for \(A\) was given in
Proposition~\ref{prop:log-first-contribution}, and \(z\mapsto uz\)
contracts \(R_h\) to \(k\) over \(\mathbb{A}^1_u\).
These homotopies work after tensoring with every smooth test.
The finite decompositions and preservation of colimits by localization
prove the last assertion.
\end{proof}

\begin{corollary}\label{cor:log-power}
For \(f=x^N\), \(N\geq1\), the same isomorphism has target
\[
 \pi_1^{\mathrm{MS}}(\operatorname{Def}^{\mathrm{ang}}_f)
 \simeq \bigoplus_{\lambda\in\mathbb{Q},\ 0<\lambda<1}
                  k[c]/(c^N-1).
\]
The correction again vanishes after affine-line localization.
\end{corollary}
\begin{proof}
Use the cofinal levels \(h=Nd\). The puncture is
\(\mu_N\times\mathbb{G}_m\) with \(x=cz^d\), \(c^N=1\).
Use its finite model \(\mu_N\times\mathbb{A}^1_z\) over \(X\) and
boundary \(\mu_N\times\{0\}\). Writing \(R=k[c]/(c^N-1)\), the closed
derived fiber has algebra \(R\otimes_k A\) and the ambient fiber has
algebra \(R[z]/(z^d)\). The two relative terms in
\eqref{eq:log-low-degree} are now taken over the finite product of
fields \(R\), so the same low-degree calculation applies factorwise.
For \(h\mid rh\) the map sends \(z\) to \(w^r\) and fixes \(c\).
The Laurent splitting, finite logarithm and contractions in the proof
of Theorem~\ref{thm:log-full-contribution} therefore apply with
coefficients in \(R\).
\end{proof}

\section{Gluing angular cochains and computing the defect}
\label{sec:angular-weights}

There are two gluing problems for the angular comparison. The frames
in Theorem~\ref{thm:log-normal} vary along one stratum. Moving from
one stratum to another changes the set of vanishing coordinates.
We give the attaching maps for the latter problem and then calculate
the rational groups of the comparison cofiber on an affine chart.
The calculation distinguishes the defects of the separate Kummer
levels from those that survive all the power maps.

\subsection{Attaching maps on the entire zero fiber}

Let \(T\) be smooth, separated and of finite type over a field
\(k\) of characteristic zero. Let
\(M_1,\ldots,M_m\) be line bundles with a trivialization of
\(\bigotimes_j M_j^{\otimes N_j}\), with \(N_j>0\).
It induces a monomial \(F\) on \(W=\bigoplus_j M_j\).
Write \(D=V(F)\), \(V_1=F^{-1}(1)\).
For \(J\subseteq\{1,\ldots,m\}\), let
\[
 W_J=\bigoplus_{j\notin J}M_j,\qquad
 p_J:W\longrightarrow W_J,\qquad
 r_J=p_J|_D,\qquad b_J=p_J|_{V_1}.
\]
For \(J\subseteq K\), write \(p_{KJ}:W_J\to W_K\) for the
projection. Use the counit to define
\[
 r_K^*(b_K)_*\mathrm{EKGL}_{V_1}
 \simeq r_J^*p_{KJ}^*(p_{KJ})_*(b_J)_*\mathrm{EKGL}_{V_1}
 \longrightarrow r_J^*(b_J)_*\mathrm{EKGL}_{V_1}.
\]
The adjunction for a composite gives the compatibilities for chains.
Define the angular object in \(\operatorname{CatSH}(D)\) by
\begin{equation}\label{eq:angular-union}
 \operatorname{Ang}_{F}(\mathrm{EKGL})=
 \operatorname*{colim}_{J\ne\varnothing}
            r_J^*(b_J)_*\mathrm{EKGL}_{V_1},
 \quad\text{in reverse inclusion order}.
\end{equation}
For two branches this is a pushout along the term for \(\{1,2\}\).
Both maps out of that term are part of the construction.

Use \(a_{h,q}\) of Definition~\ref{def:log-bar} for \(F\). Replace
\(b_J\) in the diagram by \(p_Ja_{h,q}\) and put the coefficient on
\(U_{h,q}\). Now the term for \(J=\varnothing\) is the punctured
specialization. For each \(J\ne\varnothing\), choose \(j\in J\)
and pass to levels divisible by \(N_j\). The splitting in
Corollary~\ref{cor:log-angular-fiber} works over \(W_J\), since
the rescaled vector is forgotten by \(p_J\). The augmentation is
independent of \(j\) and is compatible with all the projections.
Realizing and taking the colimit in \(h\) therefore gives an arrow
\begin{equation}\label{eq:angular-overall}
 \operatorname{Ang}_{F}(\mathrm{EKGL})
       \longrightarrow \Psi^{\mathrm{cat}}_{F}(D;\mathrm{EKGL}).
\end{equation}

Given a smooth separated scheme \(X/k\) of finite type with
\(\operatorname{div}(f)=\sum_j N_jD_j\) a strict normal-crossings
divisor with multiplicities, apply this construction over \(T=X\)
to \(M_j=\mathcal{O}_X(D_j)\). Use the trivialization taking the
product of the canonical sections with their multiplicities to \(f\).
Their direct sum is a section \(s:X\to W\) with \(Fs=f\).
Write \(s_0:X_0=V(f)\to D\) for its restriction. Set
\[
 \operatorname{Ang}_f(\mathrm{EKGL})=
    s_0^*\operatorname{Ang}_{F}(\mathrm{EKGL}).
\]
Pull back \eqref{eq:angular-overall} and use the exchange morphism
along \(s\) on the punctured terms. This defines the global angular
comparison for \(f\). In this construction the zero fiber can have
multiplicities.

\begin{theorem}\label{thm:angular-gluing}
For \(F\) and for \(f\) the global angular comparison becomes an
equivalence after affine-line localization. After group completion
its cofiber is rational. In particular the comparison after group
completion is an equivalence modulo every positive integer, including
integers sharing a factor with the Kummer degree.
\end{theorem}

\begin{proof}[Proof of the assertion after affine-line localization]
We check the assertion before the two colimits, using
\(p_Ja_{h,q}\) in the diagram. Its source scheme \(U_{h,q}\) is
smooth over \(k\). By Theorem~\ref{thm:geometric-completion} the
group-completed direct image over \(W_J\) is already affine-line
local. Indeed every smooth parameter over \(W_J\) pulls back to
a regular scheme over \(U_{h,q}\). Homotopy invariance of algebraic
\(K\)-theory on these schemes verifies the affine-line test at
every level. It follows by adjunction that the localized diagram
uses the ordinary \(\mathrm{SH}\) direct images of the local
\(K\)-theory coefficient. This assertion is made on \(W_J\)
before restriction to the zero fiber.

Stratify \(D\) by the nonempty sets \(I\) of coordinates which
vanish exactly. On the \(I\)-stratum, consider the arrow from
\(J\cup I\) to \(J\), allowing \(J=\varnothing\). It compares
projection along the coordinates of \(I\setminus J\) with restriction
to their zero section, followed by pullback to the stratum. Dilation
of these coordinates by \(u^h\) lifts to the punctured scheme by
multiplication of \(z\) by \(u^{\sum_{i\in I\setminus J}N_i}\),
keeping the auxiliary units fixed. This gives the equivariance
needed in the contraction argument of
Theorem~\ref{thm:nearby-local-tests}. The arrow is therefore an
equivalence there. The natural transformation \(J\cup I\to J\)
now replaces the indexing category by the subsets containing \(I\).
Indeed the replacement fixes this subcategory and factors through it.
Its terminal object is \(I\). The map from \(I\) to the empty-set
term is an equivalence by the same contraction. Localization in
\(\mathrm{SH}\) makes the strata jointly conservative, including
on nilpotent thickenings.

For \(f\), it remains to check exchange along \(s\) on each
stratum. Near the stratum indexed by \(I\), trivialize the line
bundles and invert the nonvanishing coordinates. Write
\(F=a\prod_{j\in I}v_j^{N_j}\) with \(a\) a unit there.
On the stratum neighborhood in \(X\) the same formula holds
with the coordinates and unit pulled back by \(s\).
Adjoin frames of the \(I\)-branches over both neighborhoods.
The resulting square over \(s\) commutes with the maps to the
universal chart of Theorem~\ref{thm:log-normal}. Both maps to
that chart are smooth near the relevant strata, by the independent
normal parameters and the derivative of the unit in the torus
directions. Their exchange morphisms, and those for the smooth
frame projections, are equivalences by smooth base change.
Composition of exchange morphisms gives the desired equivalence
after pullback to the frames, which have local sections. This
finishes the localized assertion.
\end{proof}

\begin{remark}[Coefficients and restriction to a stratum]
For the vector bundle \(W/T\), the same construction and localized
conclusion hold with the coefficient pulled back in
\(\mathrm{SH}\) from any \(H\in\mathrm{SH}(T)\), then included
in the categorical theory. Direct images of these coefficients
are already local by adjunction, and the dilation acts over \(T\).
For the assertion involving the graph of a section one can in
particular use a coefficient from \(\mathrm{SH}(k)\). The smooth
chart argument then compares pullbacks of the same coefficient.
On the stratum indexed by \(I\), the surviving \(I\)-term after
localization uses the angular fiber of the \(I\)-branches. Indeed
over the open where the other coordinates are nonzero, \(b_I\)
has that fiber with their product absorbed in its unit. For the
localized \(\mathrm{KGL}\) coefficient the base change to the
stratum can be checked directly. Reduce the exponent row in
the \(I\)-torus by a unimodular substitution. This presents \(b_I\) as a
split torus over a finite étale cover. Proper base change for
the cover and the Laurent splitting for the torus give the
claim. For arbitrary \(H\) the same argument uses the dualizable
suspension spectrum of a split torus, a finite sum of Tate spheres.
The contraction of the attaching diagram used here takes place
after localization. Before it, \eqref{eq:angular-union} retains
all its attaching maps.
\end{remark}

\subsection{Finite coefficients and graded finite faces}

Here are details for passing to finite coefficients. They avoid
taking invariants of a finite group by division by its order.

\begin{lemma}\label{lem:graded-face}
Let \(S\) be affine Noetherian of finite dimension and \(A\) a
finite algebra over \(\mathcal{O}(S)\), graded by a finite abelian
group. The smooth-test spectrum
\[
 P\longmapsto K^{\mathrm{nc}}\bigl(
       \operatorname{Perf}^{\mathrm{gr}}(A\otimes_{\mathcal{O}(S)}
                                  \mathcal{O}(P))\bigr)
\]
on affine tests, with exterior Tate operations, has a periodic
object in the image of \(U_S\). Its categorical pullback to an
affine \(S'\to S\) of the same kind is again in the image of
\(U_{S'}\), with \(A\) replaced by its derived base change.
The assertion holds for a finite cube of such objects with maps
given by perfect bimodules and derived base change.
\end{lemma}

\begin{proof}
The direct sum of all character shifts of \(A\) is a projective
generator for graded modules. Its endomorphism algebra, with the
opposite convention for left modules, is an ordinary finite
associative algebra \(\Gamma\). Its matrix entries are the graded
pieces of \(A\). The same description works after derived base
change since grading is a direct-sum decomposition.

We spell out the extension of Proposition~\ref{prop:finite-faces}.
On animated algebras \(P\) over the base ring the space of finite
projectives over \(\Gamma\otimes^{\mathrm L}P\) satisfies
\cite[Proposition A.0.1]{Cob}. It is finitary by the finite
idempotent description. For a henselian surjection, lift a matrix
representing an idempotent on \(\pi_0\). Its lift generates a
commutative finite subalgebra of the matrix ring over the central
base. In that subalgebra the kernel of reduction lies in the
radical of the extended henselian ideal. Indeed every element of
the kernel belongs to the extended ideal in the full matrix
algebra. Multiplication by it on that finite module has an
integral equation whose nonleading coefficients belong to the
base ideal, by the determinant trick. The finite algebra is
henselian along the extended ideal, hence also along its radical.
Lifting the residual idempotent gives the desired lift. Its
reduction in the image of the finite subalgebra agrees with the
given idempotent since there the remaining discrepancy is modulo
a nil ideal and idempotents in a commutative ring are unique
modulo nilpotents. Idempotents on \(\pi_0\) specify retracts
of finite free modules over a connective ring.

For the pullback of two henselian surjections, derived tensor
preserves the pullback of underlying modules by exactness.
Maps between finite projectives glue by taking retracts of the
corresponding matrix squares. On \(\pi_0\) the square is a Milnor
square. More precisely the map to the ordinary pullback of the
rings of components is surjective with square-zero kernel, by
the homotopy exact sequence and the product filtration for a
pullback. Patch projectives over the ordinary pullback, lift its
idempotent across this kernel and take the corresponding retract.
Equivalences of projectives can be represented by their components
up to a path, so this gives essential surjectivity.
Group completion now gives smooth left Kan extension for
connective \(K\)-theory, as in \cite[Lemma A.0.5]{Cob}.

For clarity, the remaining steps of the finite-face argument
also apply with \(\Gamma\). The degree-one scalar is still the
class of the underlying finite kernel on the test. Hence the
negative groups are removed by Lemma~\ref{lem:negative-geometric}
in passing from the connective to the nonconnective presentation.
For the graph spectrum, tensor the perfect-category localization
sequences for open complements with
\(\operatorname{Perf}(\Gamma)\) over the base. Exact sequences
remain exact since tensoring preserves Verdier quotients up to
idempotent completion. The equivalence on supported categories
in a Nisnevich square therefore persists. The projective bundle
and elementary blowup decompositions are split and linear over
the base, so tensoring preserves them as well. On affines the
tensor categories are exactly perfect modules over the derived
tensor algebras, and on the projective bundles and blowups this
follows from the same decompositions. Thus the graph spectrum
has the descent and Bott properties used in
Lemma~\ref{lem:geometric-rightlevels}. The marked operations in
its proof pull coefficients back and apply the finite pushforward
on the geometric factor. They commute with the algebra action and
with exterior products, giving that lemma's graph comparison.
All comparison maps are induced by extension of scalars, so they
commute with the indicated bimodule operations.
\end{proof}

\begin{proof}[Proof of the assertion about coefficients in
Theorem~\ref{thm:angular-gluing}]
We show that the completed terms, even after the restrictions in
the construction, locally belong to the essential image of \(U\).
This image is stable under finite colimits by exactness. Work in
trivializations with affine bases. For the terms over \(W_J\),
perform a unimodular change of the Laurent variables \(z,v_j\)
for \(j\in J\). Reducing the row \((h,(-N_j)_{j\in J})\) by
the Euclidean algorithm leaves a free torus and the punctured cover
\[
 w^d=a\prod_{i\notin J}v_i^{N_i},\qquad
 d=\gcd(h,(N_j)_{j\in J}),\qquad v_i\ne0 .
\]
This includes \(d=h\) for the empty set. Over \(X\) use the
corresponding local parameters of the branches through the point
and absorb the other factors into the unit \(a\). All free torus
factors give finite sums of suspensions, by the Laurent splitting
on regular tests before pullback as in
Theorem~\ref{thm:log-full-contribution}.

The remaining cover has a finite presentation with coordinates
\[
 y_i^d=v_i,\qquad \tau^d=a,\qquad
 w=\tau\prod_i y_i^{N_i}.
\]
On the puncture it is the quotient by \(\prod_i\mu_d\), acting on
\(y_i\) in the respective factors and on \(\tau\) by the inverse
product character with exponents \(N_i\). Indeed the choices of
the roots of the \(v_i\) constitute a torsor and determine \(\tau\).
Faithfully flat descent of perfect complexes identifies perfect
complexes downstairs with equivariant ones upstairs. Equivariance
is exactly the grading by the character group.

Compactify the root coordinates by allowing them to vanish. On
every smooth affine test before restriction, the resulting finite
scheme and all its coordinate faces are regular. Locally the
parameters are part of a smooth coordinate system, and adjoining
\(\tau\) is étale. The localization cube for deleting the
\(y_i=0\) now computes the punctured spectrum as a total cofiber of
graded finite faces, with arrows given by closed pushforward.
Indeed graded coherent modules have finite graded projective
resolutions on each affine face. Choose homogeneous generators
successively and use regularity for the last syzygy, whose
projectivity follows by taking the degree-zero component of a
splitting. Modules supported on a divisor have the finite
filtration by powers of its homogeneous ideal. Dévissage and
localization therefore give the asserted cofiber for one deletion,
and iteration gives the cube. The open quotient in localization
can also be seen by clearing homogeneous denominators on finite
presentations. All these sequences are compatible with smooth-test
pullbacks and exterior products because the faces are pulled back
transversally on the smooth tests. Consequently they compute the
periodic graph spectrum. By Theorem~\ref{thm:geometric-completion}
and exactness of \(U\) this computes the completed direct image
before restriction. Lemma~\ref{lem:graded-face} applies to every
vertex after restriction. No transfer divided by the degree is
used in this argument.

Apply this to the finite comparison diagrams at each \((h,q)\).
Locally their completed cofiber lies in the image of \(U\).
Its affine-line localization vanishes by the first part of the
proof. In \(\mathrm{MS}\) the kernel of affine-line localization
over a characteristic-zero field and its schemes consists of
rational objects, by the reduced affine-line lemma of \cite{GMS}.
The localization on completed categorical spectra factors through
\(\Theta\), and \(\Theta U\simeq\mathrm{id}\). Thus every positive
integer acts invertibly on this cofiber. The assertion is local by
Nisnevich descent and is preserved under both colimits.
\end{proof}

\subsection{The rational groups at a crossing}

Here we calculate the comparison of
Theorem~\ref{thm:log-normal} at the deepest stratum, with endpoint
\(1\). Let \(R\) be a smooth affine \(\mathbb Q\)-algebra and take
\[
 B=\operatorname{Spec}R,\qquad X=\mathbb A^m_B,\qquad
 f=a\prod_{i=1}^m x_i^{N_i},\qquad a\in R^\times .
\]
Extend the notation \(\operatorname{Def}^{\mathrm{ang}}_{h,q}\),
\(\operatorname{Def}^{\mathrm{ang}}_f\) and \(\pi_*^{\mathrm{MS}}\)
of Theorem~\ref{thm:log-full-contribution} to this comparison on
\(B\). The same formulas on a smooth affine test hold with \(R\)
replaced by its coordinate ring. The calculation uses the
categorical pullback and its finite derived faces. We specify
the groups detected by \(\Theta_B\) and the filtration they
inherit from realization.

Take \(h\) divisible by all \(N_i\), and put \(e_i=h/N_i\).
The indices for level \(h\) are
\begin{equation}\label{eq:kummer-weight-set}
 0\le l<h,\qquad
 \boldsymbol r\in\mathbb Z_{\ge0}^m\setminus\{0\},\qquad
 r_i\equiv l\pmod{e_i}\quad(1\le i\le m).
\end{equation}
For each such index use
\[
 b_i=(r_i-l)/e_i,\qquad
 A=\sum_i\lfloor r_i/e_i\rfloor,\qquad
 t=\#\{i:r_i>0,\ e_i\mid r_i\}.
\]
Write \(\mathcal E^\bullet_{\boldsymbol b},\ell,\nabla,\beta_h\)
as in \eqref{eq:log-connection}, now with global sections over
\(R\) and absolute forms over \(\mathbb Q\). In these coordinates
\(\mathcal E^\bullet_{\boldsymbol b}\) is
\(\Omega^\bullet_{R/\mathbb Q}\otimes\bigwedge(\theta_1,\ldots,\theta_m)\)
in the chosen frame. Write
\(\overline{\mathcal E}^\bullet_{\boldsymbol b}=
 \mathcal E^\bullet_{\boldsymbol b}/(\ell)\)
and \(\overline\nabla\) for the induced differential.

\begin{theorem}[Kummer weights of the angular defect]
\label{thm:angular-weights}
For the geometric realization at level \(h\), the rational
skeletal spectral sequence of \(\pi_*^{\mathrm{MS}}\) is the sum
over \eqref{eq:kummer-weight-set} on the first two pages. In
simplicial column \(s\ge0\) and form degree \(p\ge0\) the total
homotopy degree is
\[
                         1+2A+p+2s.
\]
The first page and its differential, with a choice of suspension
signs, are
\[
 E^1_{s,p}=
 \mathcal E^p_{\boldsymbol b}/\nabla\mathcal E^{p-1}_{\boldsymbol b},
 \qquad
 d^1=\beta_h:E^1_{s,p}\longrightarrow E^1_{s-1,p+1}
 \quad(s>0).
\]
The sequence converges and degenerates at
\begin{equation}\label{eq:angular-e2}
 E^2_{s,p}=
 \begin{cases}
 \overline{\mathcal E}^p_{\boldsymbol b}/
        \overline\nabla\overline{\mathcal E}^{p-1}_{\boldsymbol b}
       &s=0,\\
 H^p(\overline{\mathcal E}^{\bullet}_{\boldsymbol b},
                                \overline\nabla)&s>0 .
 \end{cases}
\end{equation}
The higher columns vanish unless all \(r_i\) agree. Passage
\(h\to dh\) takes \((l,\boldsymbol r)\) to
\((dl,d\boldsymbol r)\) and acts by \(d^{s+t}\) in these frames.
Consequently the same second page indexed by
\((l/h,\boldsymbol r/h)\) over all levels gives the associated
graded of \(\pi_*^{\mathrm{MS}}(\operatorname{Def}^{\mathrm{ang}}_f)
\otimes\mathbb Q\), with the indicated transition scalars.
\end{theorem}

\begin{proof}
We give the computation in steps. All spectra in this proof are
rationalized when taking groups.

\smallskip
\noindent\emph{The cube on the root coordinates.}
Put \(R'=R[\tau]/(\tau^h-a)\). Use
\[
 x_i=y_i^{e_i},\qquad z=\tau\prod_i y_i,\qquad
 G=\prod_i\mu_{e_i}.
\]
As above \(G\) scales the \(y_i\) separately and \(\tau\) by the
inverse product. On the puncture the quotient is a torsor
presentation. After a finite cyclotomic extension we may take
ordinary finite-group invariants of the rational spectrum upstairs.
Indeed on smooth tests pullback followed by transfer multiplies by
\(\prod_i e_i\) since the algebra has the root monomial basis.
The other composite sums the deck transformations by the torsor
identity. These identities pass to the pullback and comparison
by naturality. Extension and transfer along the cyclotomic field
extension give the same argument for Galois descent. Thus character
calculations after that extension descend.

Upstairs the target in simplicial degree zero, evaluated after
\(\Theta_B\), is the total cofiber of a cube indexed by sets
\(I\) of closed coordinates. Its vertices are \(K\)-theories of
\begin{equation}\label{eq:kummer-animated-cube}
 A_I=R'[\eta_i:i\in I][y_j:j\notin I]/
                            (y_j^{e_j}:j\notin I),
 \qquad |\eta_i|=1 .
\end{equation}
Here brackets on odd variables denote a free graded commutative
algebra in homological degrees. The differentials vanish.
Indeed regular localization before restriction uses exactly the
coordinate faces of the finite cover. Applying
Proposition~\ref{prop:finite-faces} gives the Koszul presentations
in \eqref{eq:kummer-animated-cube}, with pushforwards obtained by
derived base change. In particular a closed coordinate contributes
a derived self-intersection even for \(e_i=1\).
The angular source upstairs is
\(K(R'[y_1^{\pm1},\ldots,y_m^{\pm1}])\) by smoothness. Its map
is restriction of cochains from the whole puncture.

We explain a functoriality point needed for operations on these
groups. The evaluation of the target just computed can equivalently
be formed by ordinary smooth left Kan extension of the
\emph{connective} puncture functor in the \(X\)-algebra variable
to \(R\), where all \(x_i\) map to zero. On smooth tests regular
localization expresses this functor by the finite cube. Left Kan
extension commutes with finite cofibers, and the finite-face
calculation identifies each extended vertex with connective
\(K(A_I)\). This equals nonconnective \(K(A_I)\) since the
reduced ring is regular and the negative groups are invariant
under connective truncation and nilpotent reduction
\cite[Propositions 2.23--2.24]{KhanLog}. For clarity, the map from this left Kan extension to the evaluated
pullback is induced by the unit of pullback and direct image on
smooth tests, followed by evaluation on the given \(R\)-point.
It is natural in the original cochain spectrum. On a finite vertex
it is the comparison of Proposition~\ref{prop:finite-faces} induced
by extension to the derived fibers, hence an equivalence. Exactness
extends the equivalence to the total cofiber. Naturality on smooth
tests now applies even to operations on the puncture that were
not constructed from maps of finite vertices. For the
angular source the same assertion follows by forgetting the
\(x_i\)-algebra structure in the smooth indexing category over
\(R\). This forgetful functor is final, being right adjoint to
adjoining the variables \(x_i\) with prescribed value zero at
\(R\). The remaining indexing category of smooth \(R\)-algebras
over \(R\) has terminal object \(R\). These descriptions also
apply with extra Laurent variables by the regular Laurent
splitting. We can thus use operations on ordinary smooth-test
\(K\)-theory and extend them to this evaluated diagram without
assuming operations on arbitrary categorical transfers.

\smallskip
\noindent\emph{The two classes in each positive coordinate.}
Let \(y_i\) have weight one in coordinate \(i\), hence \(x_i\)
and \(\eta_i\) have weight \(e_i\). The scalings act on the
whole cube by also scaling the base coordinates, fixing the
zero section. Each vertex is augmented to \(R'\). On the fiber
of this augmentation the rational negative cyclic trace
\[
                  K(A_I,R')_{\mathbb Q}
                   \longrightarrow \mathrm{HC}^-(A_I,R')
\]
is an equivalence by nilpotent comparison. Here the map is
surjective on components with nilpotent kernel, the algebras are
connective, and they are over \(\mathbb Q\). These are the
hypotheses of the relative trace comparison, using the
Dundas--Goodwillie--McCarthy theorem and rational cyclic theory
as in \cite[\S3 and proof of Theorem~4.48]{EMWeights}. We use the homological
mixed complex, with Connes operator \(\mathsf B\) raising degree
by one. In a free commutative differential graded resolution over
\(\mathbb Q\) Hochschild chains are modeled by adjoining the
differentials of the generators with degree increased by one.
The operator \(\mathsf B\) is exterior differentiation and
anticommutes with the internal differential \(\partial\).
This is the mixed Hochschild--Kostant--Rosenberg comparison
\cite[Proposition 2.7]{HKRWeights}, extended from polynomial
algebras by simplicial resolution. Indeed Hochschild chains
commute with geometric realizations by the cyclic bar formula,
as do the direct sums of shifted derived exterior powers by
their free resolution construction. On a free differential graded
resolution the cotangent complex is computed by its ordinary
differentials. Equivalently the comparison on a free graded
algebra is given by the signed shuffle, with the factorial
normalization on the inverse map to forms. Filtering by internal
generator degree gives the same comparison with the resolution
differential present.

Consider one index, suppress its subscript and write \(e=e_i\).
For the ambient factor resolve the relation by \(\partial\xi=y^e\)
with \(|\xi|=1\). Put \(\epsilon=\mathsf B y\),
\(v=\mathsf B\xi\), so that \(\partial v=-ey^{e-1}\epsilon\).
For \(r=ne+b\) with \(0<b<e\), the weight-\(r\) mixed complex
has representatives
\[
 U=y^b v^n+en y^{b-1}\xi\epsilon v^{n-1},\qquad
 V=y^{b-1}\epsilon v^n,\qquad \mathsf B U=rV .
\]
Omit the second summand for \(n=0\). Both are internal cycles,
in degrees \(2n,2n+1\), and \(\mathsf B V=0\).
To verify that they suffice, project the internal complex by
killing \(\xi,y^e\). This is a quasi-isomorphism by the filtration
by powers of \(v\) of degree at most a given bound, finite in
each weight. On the associated graded it is the resolution of
\(y^e=0\). On the quotient the only nonzero differentials
between basis monomials send \(v^n\) to
\(-en y^{e-1}\epsilon v^{n-1}\) for \(n>0\).
Thus there is no positive multiple-of-\(e\) homology, and the
displayed representatives give a mixed subcomplex inducing
the whole homology in the other positive weights.

For the closed factor the variable \(\eta\) has degree one.
Its Hochschild complex is freely generated by \(\eta\) and
\(v=\mathsf B\eta\). Only weights \(r=ne>0\) occur above weight
zero. Include the suspension \(\sigma\) in forming a cofiber.
Here take
\[
        U=\sigma(\eta v^{n-1}),\qquad
        V=-\sigma(v^n)/r,\qquad \mathsf B U=rV .
\]
The minus sign is the suspension sign for \(\mathsf B\). Again
the degrees are \(2n,2n+1\).
In both formulas under \(y\mapsto uy\) for a unit of the base
the representatives transform by
\begin{equation}\label{eq:translation-weight}
 U\longmapsto u^r U,\qquad
 V\longmapsto u^r(V+d\log u\wedge U).
\end{equation}
For the ambient term substitute \(\xi\mapsto u^e\xi\).
The extra terms containing \(d\log u\) in \(U\) cancel by
graded commutativity. For the closed term substitute
\(\eta\mapsto u^e\eta\). The formula for \(V\) then follows
from \(\mathsf B U=rV\).

Suppose first that every \(r_i>0\). For each coordinate exactly
one of the two faces contributes. Thus in the total cofiber
filtration there is only one vertex at this weight. Concretely
one takes localization boundaries in the coordinates with
\(e_i\mid r_i\), and inverts the maps from the ambient terms
in the remaining coordinates, all on these weight groups.
To justify the weight separation, scale the \(y_i\) separately
by \(2\). On each vertex the commuting endomorphisms have
eigenvalues \(2^{r_i}\), with the constant \(K(R')\) at weight
zero. The mixed complex calculation below gives finite weight
support in each homotopy degree. In a finite filtration the
corresponding simultaneous generalized eigenspaces are exact
by relatively prime polynomial projection. The single-vertex
description therefore identifies the actual group canonically,
with ordinary scalar action in this weight.

Tensor the mixed representatives over \(\mathbb Q\) for the
separate coordinate algebras and include the absolute forms of
\(R'\). In the factor of coordinate \(i\) identify \(U_i\) with
the generator and \(V_i\) with its product by a formal exterior
generator \(\vartheta_i\) of degree one. Up to the shift \(2A\)
the resulting mixed complex has internal differential zero and
\[
 \mathsf B=D'=d+\Bigl(\sum_i r_i\vartheta_i\Bigr)\wedge
 \quad\text{on}\quad
 \Omega^\bullet_{R'/\mathbb Q}\otimes
                 \bigwedge(\vartheta_1,\ldots,\vartheta_m).
\]
This tensor calculation follows also by taking the tensor product
of the free resolutions. Contraction by any constant functional
on the exterior generators pairing to one with \(\boldsymbol r\)
contracts \(D'\). The negative cyclic complex has differential
\(uD'\) with \(|u|=-2\) and uses power series in \(u\).
Hence the projection to Hochschild homology is injective on
negative cyclic homology and its image is \(\ker D'\). Indeed
a cycle divisible by \(u\) has a primitive obtained by dividing
by \(u\) and applying the contraction. The contraction works
coefficient by coefficient on all nonzero weights, choosing
the first positive coordinate in each. At a fixed Hochschild
degree only finitely many weights occur, by the degree bounds
of the representatives. This proves the finiteness used above
and avoids an interchange of unrestricted products and sums.
By acyclicity, \(D'\) identifies the cokernel in form degree
\(p\) with this kernel in degree \(p+1\).

\smallskip
\noindent\emph{Zero coordinates.}
For \(r_j=0\) add the \(j\)-th puncture after the other deletions.
At weight zero in \(j\), the ambient and the unsuspended closed
term both recover the calculation omitting \(j\), via the
inclusion of constants in that factor. This follows vertex by
vertex from the mixed calculation with the augmentation split
off. The boundary to the suspended closed term is split on
groups by multiplying the pullback of the old classes by
\([y_j]\). Indeed before left Kan extension the boundary of
\([y_j]\) is the class of the divisor, and the projection formula
gives this identity for classes from the other factors, by the
two-term resolution of the divisor. The same natural identity
of maps of spectra passes to the evaluated diagram. In making
this argument, the functor omitting \(j\) can first be pulled
back along the projection forgetting \(x_j\). Its extension at
the origin is unchanged by the finality argument above.
The resulting summands are the old classes and their products
with \([y_j]\). For a nonzero old weight the latter correspond
to adjoining \(\vartheta_j\) with coefficient \(r_j=0\) in
\(D'\). Multiplication by base units acts by exterior product
with their logarithmic differentials on the trace image, by
multiplicativity and the Dennis trace of a unit. Thus
\(\vartheta_j\) transforms by addition of \(d\log u\) under
\(y_j\mapsto uy_j\), as in \eqref{eq:translation-weight}.
In particular scaling by \(2\) gives no off-diagonal term
there. When all weights vanish, the repeated splittings are
exactly the angular source by the regular Laurent theorem.
Its comparison identifies it with this generalized weight-zero
part since it maps the constants and all Laurent symbols to
the corresponding classes. This part cancels in the defect.

\smallskip
\noindent\emph{Multiplication by puncture units.}
We justify the angular operator on the positive weights.
Multiplication by \([y_i]\) is initially defined on the
punctured functor on smooth tests. It acts on the cofiber of
the angular comparison, which is linear for products by
classes from the whole puncture. Denote its action on the
Hochschild description \(\ker D'\) by \(T_i\). It preserves
the weights, since scaling \(y_j\) by \(2\) changes \([y_i]\)
at most by \([2]\), acting by \(d\log 2=0\) on the defect.
We claim that
\[
                         T_i=\vartheta_i\wedge .
\]
Here it would be insufficient to compute a unit on a closed
coordinate algebra where \(y_i\) has ceased to be invertible.

Both operations anticommute with multiplication by \(d\log u\)
for base units, and under a change of coordinates by units have
the same extra term \(d\log u_i\wedge\), by
\eqref{eq:translation-weight} and \([u_i y_i]=[y_i]+[u_i]\).
Consequently their difference \(P_i\) commutes with all changes
of frames, including the multiplication of the weight generator
by \(\prod u_j^{r_j}\). Work upstairs, where the puncture and
cube are independent of \(a\), over arbitrary smooth affine
\(\mathbb Q\)-algebras. The construction commutes with maps
between these bases, as is also seen from the natural comparison
on the finite vertices. We prove \(P_i=0\) on
\[
                  D'(b)\wedge\vartheta_J,\qquad
           \vartheta_J=\bigwedge_{j\in J}\vartheta_j
\]
by induction on \(|J|\), beginning with \(b\) the polynomial
variable over \(\mathbb Q\). Take a new Laurent variable \(s'\)
and scale \(y_j\) by \((s')^{c_j}\) with
\(\sum c_jr_j=0\). The input changes only by terms with shorter
exterior monomials times \(d\log s'\), which are killed by the
induction hypothesis. The output is therefore fixed by all
these translations. Comparing coefficients of \(d\log s'\)
says that it is annihilated by contraction by every such
\(\boldsymbol c\). The common kernel is generated as an
exterior algebra over \(\mathbb Q[b]\) by \(db\) and
\(\sum r_i\vartheta_i\), since the integer solutions span the
orthogonal hyperplane. The output has form degree \(|J|+2\),
so it is zero for nonempty \(J\).

For \(J=\varnothing\) first set \(b=1\) over \(\mathbb Q\).
Only one exterior generator remains in that common kernel,
so the output in degree two vanishes. Scale a coordinate with
\(r_j>0\) by \(s'\). The transformed input is \(D'((s')^{r_j})\).
The substitution \(b\mapsto(s')^{r_j}\) is injective on forms
of the polynomial line, proving the assertion for universal \(b\).
Now specialize \(b\) to any element of the base. Locally, ordinary
forms are sums of products of differentials of logarithms of
units with scalar coefficients, since a function or its translate
by one is locally a unit. Every element of \(\ker D'\) is in
the image of \(D'\), so the inputs just treated, multiplied by
such logarithmic forms, suffice. Vanishing can be checked locally
in the ambient module of forms. This proves the claim.

\smallskip
\noindent\emph{Descent and the first differential.}
The additional factor from \(R'\) has basis \(\tau^l\),
\(0\le l<h\), with
\(d\log\tau=(1/h)d\log a\). Formula
\eqref{eq:translation-weight} on roots of unity shows that the
invariant monomials satisfy exactly \eqref{eq:kummer-weight-set}.
Under \(\theta_i=e_i\vartheta_i\) the connection on this
summand is
\[
 d+\left(\frac lh d\log a+
                     \sum_i\frac{r_i}{e_i}\theta_i\right)\wedge
                         =\nabla .
\]
Indeed the formal weight monomial is \(\tau^l\prod y_i^{r_i}
=z^l\prod x_i^{b_i}\). This also verifies its line of coefficients
under frame changes. The operation \([z]=[\tau]+\sum_i[y_i]\)
is exterior product by
\(d\log\tau+\sum_i\vartheta_i=\ell/h\) on the kernel description.
The map \((-1)^p\nabla\) from the cokernel in degree \(p\) to
the kernel in degree \(p+1\) intertwines this operation.

By the latching calculation of
Theorem~\ref{thm:log-full-contribution}, normalization leaves
a product with each of the \(s\) auxiliary Laurent symbols, and
realization adds a further suspension by \(s\).
Interior faces on this summand multiply two identical odd
symbols, hence vanish rationally by graded commutativity.
The last face uses \([1]=0\) and the first uses \([z]\).
Ordering the symbols and choosing the suspension signs gives
the asserted first page. Its degree bounds also imply strong
convergence. The cofibers of the skeletal filtration are
\((2s+1)\)-connective since the degree-zero defect starts in
degree one, and evaluation after \(\Theta_B\) commutes with
filtered colimits by compactness of the smooth graph motives
\cite{GMS}.

Choose a contraction on the \(\theta_i\), vanishing on base forms,
which pairs to one with \(\ell/h\) and to a nonzero rational
number \(c\) with the connection form. For example take
\(e_i\) times contraction in any positive coordinate \(i\), so
\(c=r_i\). Its kernel identifies with the quotient by \(\ell\).
Writing \(\beta=\ell/h\), on this kernel \(\nabla\) is
\(\overline\nabla+c\beta\wedge\). Consequently
\[
 [v+\beta\wedge w]\longmapsto v-c^{-1}\overline\nabla w
\]
identifies the first-page cokernel with the quotient forms,
under which the bar differential becomes
\(-c^{-1}\overline\nabla\). This gives \eqref{eq:angular-e2}.
If the \(r_i\) are nonconstant, a functional on the logarithmic
generators annihilates \(\ell\) and pairs to one with the
connection form, since the two vectors of coefficients are then
independent. Its contraction descends and contracts
\(\overline\nabla\), proving the higher-column vanishing.

\smallskip
\noindent\emph{Separation of weights on higher pages.}
Coordinate scaling alone need not fix the pointed bar diagram.
For any positive integer \(n\), replace the first coface by
insertion of \(z^n\), keeping the last endpoint \(1\). Taking
\(n\)-th powers of all auxiliary units defines a map of the two
diagrams in the geometric direction. On cochains this is a
rational equivalence in every degree by the Laurent splitting,
and it acts on the normalized column by \(n^s\).
In the modified diagram the transformation \(y_i\mapsto\zeta y_i\)
for \(\zeta^n=1\), scaling \(x_i\) accordingly, fixes \(z^n\).
It commutes with the cover group and acts on the first two
pages by \(\zeta^{r_i}\) after adjoining the roots of unity.
These scalars are constants for the absolute de Rham differential.
Extension to the cyclotomic field is injective on the second page,
since the complexes of forms are obtained by tensoring with this
field over \(\mathbb Q\).
For different coordinate weights choose \(n\) equal to the larger
if both are positive, and strictly larger than the positive one
if one is zero. For a primitive root the action is the identity
on one summand and its difference from the identity is invertible
on the other. Hence the differential on the second page preserves
\(\boldsymbol r\), and the same argument works inductively on
each page on which the preceding differentials after \(d^1\)
have vanished. No identification of two different endpoint
augmentations by a homotopy has been used.

\smallskip
\noindent\emph{Adams operations.}
Fix an integer \(L>1\). Use the rational multiplicative Adams
operation \(\psi^L\) on smooth-test algebraic \(K\)-theory and
its compatibility with the trace to Hochschild chains
\cite[Appendix B, in particular Corollary B.19]{EMWeights}.
It acts by \(L\) on a Laurent symbol and by \(L^j\) on the
part of Hochschild chains of form degree \(j\). The latter
counts each \(\mathsf B\) of a generator once, independently
of its internal homological degree. Indeed the circle power map
has this action on forms of a polynomial algebra, and the
comparison extends through a simplicial polynomial resolution.
The connective \(K\)-theory operation and its trace extend too,
by smooth left Kan extension \cite[Appendix A]{Cob}.
In particular the action on the relative groups used here can
be read from their injection into Hochschild homology.
The use of these operations on the evaluated bar diagram is
justified by the smooth-test description following
\eqref{eq:kummer-animated-cube}. They commute with all its
pullbacks, so induce operations of the skeletal spectral sequence.

There is a correction in transporting an operation through
a localization boundary. We verify it before left Kan extension.
For one coordinate divisor the operation on the fiber of the
restriction to the puncture, transported by dévissage to the
divisor, is \(L\psi^L\). To see this on a smooth test of the
coordinate chart, deform the equation \(y=0\) by replacing
\(y\) by \(uw\) over \(\mathbb A^1_u\) and using \(w=0\) as
the divisor. The ambient deformation is smooth since the test
is smooth over the coordinate chart. Its divisor is the product
of the original divisor with \(\mathbb A^1_u\).
Restriction to \(u=1,0\) identifies the supported spectra by
dévissage and homotopy invariance on this regular divisor.
The identifications commute with the operations on the
restriction fibers by naturality, and with dévissage by
transversal base change. At \(u=0\) one has a trivial line,
where the boundary is split by the product with \([w]\).
Multiplicativity and \(\psi^L[w]=L[w]\) prove the assertion.
These maps are natural on the smooth tests, including with
other coordinates punctured. Equivalently, on the trivial line
the composite from divisor \(K\)-theory through the Laurent
summand to the supported fiber is the dévissage equivalence.
This proves the operation identity on the functors before
extension. Iterating gives one extra factor \(L\) for every
closed coordinate used in the single-vertex computation.

For an ambient factor \(U\) has form degree \(n\). For a closed
factor \(U\) has form degree \(n-1\), and the preceding boundary
supplies the missing factor \(L\). Replacing \(U\) by \(V\)
increases the form degree by one. The same increase holds for
a zero-coordinate Laurent symbol. The trace of the cokernel
in degree \(p\) lies in kernel degree \(p+1\), and there are
\(s\) further bar symbols. Thus the first and second pages
carry the scalar
\[
                               L^{A+1+p+s}.
\]
At fixed \(\boldsymbol r\) a differential of order \(j\ge2\)
would take \((s,p)\) to \((s-j,p+2j-1)\) by total degree.
The scalar changes by \(L^{j-1}\), excluding such a differential,
even between distinct allowable \(l\)'s. Together with weight
separation and induction this proves degeneration.

\smallskip
\noindent\emph{Power transitions.}
Use new variables \(w_i,\tau'\) at level \(dh\). The lift of
the power map sends \(y_i\mapsto w_i^d,\ \tau\mapsto(\tau')^d\).
On a nonmultiple weight the relation generator \(\xi_i\)
maps to the new relation generator, since both resolve \(x_i\).
Thus \(U_i\) goes to \(U_i'\) and \(V_i\) to \(dV_i'\).
For a positive multiple the closed coordinate has multiplicity
\(d\). More explicitly, before restriction the flat inverse
image of the divisor \(y_i=0\) is \(w_i^d=0\).
The filtration by powers of \(w_i\) has \(d\) quotients
identified by the chosen coordinate with the reduced pushforward.
Additivity gives \(d\) times that pushforward under dévissage.
This is an identity on the localization diagram, obtained by
filtering the pullback of complexes from the divisor, and
persists after extension to the origin. The reduced derived
self-intersection generator resolves \(x_i\) at both levels
and is unchanged. Consequently \(U_i\) goes to \(dU_i'\)
and \(V_i\) to \(d^2V_i'\), using the denominator \(r_i\)
in its definition. A zero-coordinate symbol goes to \(d\)
times the new symbol. Since \(e_i\) also becomes \(de_i\),
the exterior variables \(\theta_i=e_i\vartheta_i\) are
preserved in the logarithmic notation. The overall scalar
on the normalized column is \(d^t d^s\), the latter factor
coming from the auxiliary symbols. This commutes with the
differential since \(\beta_h=d\beta_{dh}\).
Filtered colimits of groups are exact and the bound on column
degrees is uniform in \(h\). This proves the limiting assertion.
\end{proof}

\subsection{Reading the surviving groups}

Put \(\lambda_i=r_i/h\), \(\lambda_0=l/h\). In the colimit the
\(\lambda_i\) are nonnegative rationals, not all zero, and
\(0\le\lambda_0<1\). The admissibility condition becomes
\(N_i(\lambda_i-\lambda_0)\in\mathbb Z\) for all \(i\).
Equivalently a character \(\lambda_0\) exists precisely when
\[
 \operatorname{lcm}(N_i,N_j)(\lambda_i-\lambda_j)\in\mathbb Z
                     \qquad\text{for all }i,j .
\]
Indeed clear denominators in a common multiple \(h\) of the
multiplicities. The congruences for \(l\) have moduli \(h/N_i\).
The ordinary two-modulus criterion applied successively gives the
pairwise test, since the gcd of one modulus with the lcm of
several is the lcm of their pairwise gcd's. The solutions form
one coset modulo \(h/\gcd_i N_i\). Hence there are exactly
\(\gcd_i N_i\) choices in the indicated interval.
The shift is \(A=\sum_i\lfloor N_i\lambda_i\rfloor\).

On a diagonal weight \(\lambda_i=\lambda>0\) the quotient
connection is
\[
               \overline\nabla=d+
                         (\lambda_0-\lambda)d\log a\wedge .
\]
In particular for \(a=1\) the positive columns are the de Rham
cohomology of \(R\) tensored with the exterior algebra of
\(\mathbb Q^m/\mathbb Q(N_1,\ldots,N_m)\), in total form
degree \(p\). For a varying unit the displayed connection keeps
the character dependence. Formula~\eqref{eq:translation-weight}
and Proposition~\ref{prop:log-forms} identify the logarithmic
complexes under frame changes. This calculation of a filtration
on affine tests does not supply a direct sum decomposition of
the categorical object.

\begin{example}[A smooth divisor]\label{ex:weight-smooth}
For \(f=x\), level \(h\) has one label \(l\) for each \(r>0\),
with \(l\) the residue of \(r\) modulo \(h\). The first page in
column \(s\) is \(\Omega^p_{R/\mathbb Q}\) in degree
\(1+2\lfloor r/h\rfloor+p+2s\), with outgoing differential
\(-d/r\) for \(s>0\) in the contraction convention of the proof.
Column zero on the second page is
\(\Omega^p_{R/\mathbb Q}/d\Omega^{p-1}_{R/\mathbb Q}\), and the
other columns are \(H^p_{\mathrm{dR}}(R/\mathbb Q)\).

In particular let \(R=\mathbb Q\). Before realization the
relative groups of \(\mathbb Q[y]/y^h\) have dimension \(h-1\)
in each positive odd degree and vanish otherwise. Those of
\(\mathbb Q[\eta]\), with \(|\eta|=1\), have dimension one
in each positive even degree and vanish otherwise. Indeed
the cyclic homology of each pair \(U,V\) above is the line
generated by \(U\), since the mixed differential maps \(U\)
isomorphically to \(V\). Negative cyclic homology retains
\(V\) one degree higher. For the closed term remove the
cofiber suspension when computing the relative groups themselves.
The pushforward in \eqref{eq:log-low-degree} is thus zero on
rational groups, by parity. The unnormalized degree-zero term
of the defect has zero even groups and dimension \(h-1\)
in degree one, then \(h\) in each higher odd degree. The extra
class in degree \(2n+1\) for \(n>0\) is the multiple \(r=nh\).

For the full comparison the even groups still vanish rationally.
For \(n\ge0\) the associated graded of the odd group is
\[
 \operatorname{gr}\bigl(
 \pi_{2n+1}^{\mathrm{MS}}(\operatorname{Def}^{\mathrm{ang}}_x)
                         \otimes\mathbb Q\bigr)
       \simeq\bigoplus_{\substack{\lambda\in\mathbb Q\\
                              0<\lambda<n+1}}\mathbb Q ,
 \qquad s=n-\lfloor\lambda\rfloor .
\]
One can identify each limiting line with \(\mathbb Q\) by
multiplying the coordinates at level \(h\) by \(h^{-s-t}\).
The positive integral labels come from the derived closed face.
\end{example}

\begin{example}[Two transverse branches]\label{ex:weight-node}
For \(f=x_1x_2\) and \(R=\mathbb Q\), a weight occurs exactly
when \(\lambda_1-\lambda_2\in\mathbb Z\), with unique
\(\lambda_0\). At unequal weights only column zero remains.
Its quotient complex has one exterior generator and nonzero
differential from degree zero to one, so the cokernel formula
leaves just the line in form degree zero. At equal positive
weights \(\lambda\) the quotient complex is the exterior
algebra on one generator with zero differential. In every
column \(s\ge0\) it gives one line each in degrees
\[
              1+4\lfloor\lambda\rfloor+p+2s,\qquad p=0,1 .
\]
The class of the angular torus alone has no such indexing by
positive integral and fractional weights.
\end{example}

\section[The Kontsevich--Soibelman integral identity]{The Kontsevich--Soibelman integral identity}
\label{sec:KS}

Let \(k\) be algebraically closed of characteristic zero. Let
\(x,y,z\) be coordinates on \(\mathbb A^a,\mathbb A^b,\mathbb A^c\)
respectively, where \(a,b>0\). Suppose
\[
 f(ux,u^{-1}y,z)=f(x,y,z),\qquad f(0,0,0)=0,\qquad
 g(z)=f(0,0,z).
\]
We integrate over centers with \(y(0)=z(0)=0\). Each monomial of
\(f\) has equal total degrees in \(x\) and \(y\). This gives an
exact finite-jet identity, followed by a contraction on normalized
contact cones. We specify how much equivariance each construction
retains.

\subsection{The finite radial calculation}

Write \(A_n\) for the jets modulo \(t^{n+1}\) with the above centers
and \(f=t^n\bmod t^{n+1}\). Use reduced structure throughout. The
closed piece \(y=0\) is \(\mathbb A^{a(n+1)}\) times the corresponding
angular jets for \(g\) centered at zero. If \(y\ne0\), put
\(j=\operatorname{ord} y\) and take the first index \(i\) attaining
this order. Write
\[
 \alpha=y_i=t^j u,\qquad \beta=y/\alpha,\qquad w=\alpha x.
\]
Initially \(\beta\) is defined only through degree \(n-j\). We
retain the choice of its remaining coefficients, with \(\beta_i=1\).
Put \(d=\min(n,\operatorname{ord} w)\), so \(1\le j\le d\le n\).
Write \(B_{n,d,i}\) for the full jets \((w,\beta,z)\) satisfying
\[
 \min(n,\operatorname{ord}w)=d,\quad
 \beta_i=1,\quad \beta_l(0)=0\ (l<i),\quad z(0)=0,\quad
 f(w,\beta,z)=t^n\bmod t^{n+1}.
\]
The integer \(d=n\) includes \(w=0\).

\begin{proposition}[Radial decomposition]\label{prop:KS-radial}
For the corresponding locally closed stratum \(Y_{n,d,i,j}\) of
\(A_n\) there is an isomorphism
\begin{equation}\label{eq:KS-radial}
 Y_{n,d,i,j}\times\mathbb A^{j(b-1)}
    \simeq B_{n,d,i}\times\mathbb G_m\times\mathbb A^{n-j+ja}.
\end{equation}
The two affine quotients therefore give the common coefficient
\(\mathrm{EKGL}^{\mathrm{rel}}_{c,k}(B_{n,d,i}\times\mathbb G_m)\)
with the indicated ranks, on affine pieces. The second factor on
the right carries the rotation character \(\zeta\mapsto\zeta^j\).
\end{proposition}
\begin{proof}
The left affine factor fills in the undetermined coefficients of
\(\beta_l\) for \(l\ne i\). All choices give the same equation
because a change starts in degree \(n-j+1\), and each occurrence
of a changed coordinate is paired with at least one \(w\) of
order at least \(j\). The leading unit \(u(0)\) is invertible and
\(u\) has \(n-j\) further coefficients. Dividing \(w\) by \(t^j u\)
determines \(x\) up to \(ja\) coefficients. Conversely these data
recover the original jets and the chosen completion of \(\beta\).
Inversion of a truncated unit is regular on this open, proving
the isomorphism. Rotation sends \(u(t)\) to \(\zeta^j u(\zeta t)\).
Now apply Proposition~\ref{prop:affine-quotient} on a common affine
partition. The rank difference is \(n+j(a-b)\).
\end{proof}

For a precise finite-difference identity let \(H\) be this common
coefficient with the \(\mathbb G_m\)-factor still allowed its
independent scaling action. Write \(Q^jH\) for a copy in grading
\(j\), recording the rank increment \(j(a-b)\) and restricting
rotation on that factor by the \(j\)-th character. With \(Q\)
incrementing all these data together and
\(D=\bigoplus_{j=1}^d Q^jH\) there is an equivalence
\[
       D\oplus Q^{d+1}H\simeq QH\oplus QD .
\]
It is the identity on every indexed copy. This identity holds
before additive group completion. After forgetting the characters
and normalizing by \(\mathbb L^{n(a+b+c)}\), the individual scalar
term is
\((\mathbb L-1)[B_{n,d,i}]\mathbb L^{j(a-b)-n(a+b+c-1)}\).

\subsection{Specialization of contact cones}

For a locally closed rational cone \(\sigma\) with integral height
\(N\) strictly positive on its closure away from the origin, put
\(P=\sigma\cap\{N=1\}\). For an object \(M\) of \(\operatorname{CatSH}(k)\)
put
\[
 \operatorname{Res}_{\sigma,N}(M)=P^+\otimes M,
\]
where \(P^+\) is the one-point compactification, with a disjoint
basepoint for a compact \(P\). The tensor denotes the pointed-space
action, obtained by taking the cofiber of the basepoint in the
ordinary space tensor. A positive orthant of dimension \(r\) gives
\(S^{r-1}\otimes M\). Triangulating the closure compatibly with
the deleted faces computes this operation by gluing the simplices
and collapsing the deleted subcomplex. Indeed inclusions of
subcomplexes are cofibrations, so these are homotopy pushouts,
preserved by the pointed tensor. In the uses below the deleted
faces are closed in the closure. The operation for
\(P=P_0\times[0,1)\) vanishes, by
\[
 P^+\simeq P_0^+\wedge([0,1],1),
 \qquad H(v,s)=(1-s)v+s.
\]
The latter map contracts the interval to its basepoint.

We use this specialization on a resolved presentation as follows.
On each fixed angular chart retain its coefficient with variable
nonzero angular value, and record the linear ranks of free jet
coefficients separately. Specialize the contact parameters by the
preceding pointed tensor on the coefficient, with its angular
map. In a product with a marked affine space we retain that space,
including its decomposition into its origin and its complement.
This operation does not identify the cochains of a closed union
with a direct sum. In the following comparison the charts on the
two surviving sides have identical restrictions.

\begin{theorem}[Cancellation on angular families]\label{thm:KS-cone}
For the action with weights \(1,-1,0\), after the affine quotients
and cone specialization above, the mixed angular charts with
\(\operatorname{ord}x+\operatorname{ord}y\le n\) are contractible.
The surviving family agrees with that of \(g\) at the origin with
the additional marked center \(\mathbb A^a\). The comparison holds
over the multiplicative angular parameter.
\end{theorem}

\begin{proof}
Write \(A=\operatorname{ord}x\), \(B=\operatorname{ord}y\), with
the zero jet of order infinity. Suppose first that \(A+B=l\le n\).
Pivot this time on the first \(x_i\) of order \(A\), and put
\[
 x_i=t^A v,\qquad x=t^A v w,\qquad Y=t^A v y.
\]
Then \(w_i=1,\ w_j(0)=0\) for \(j<i\), and
\(f(x,y,z)=f(w,Y,z)\), with \(\operatorname{ord}Y=l\).
The free choices are exactly as in \eqref{eq:KS-radial}, now with
\(A(a-1)\) completion coefficients on the left and
\(n-A+Ab\) free coefficients on the right. The leading unit \(v(0)\)
is retained. The remaining conditions on \(A\) are \(0\le A<l\).

Resolve simultaneously the function \(f(w,Y,z)\) and the ideal
\((Y)\) on this chart, partitioning the centers by the displayed
conditions on \(w,z\). If the function is zero there are no angular
jets. Otherwise the positive contacts \(k_i\) on a fixed stratum
give \(n=\sum N_i k_i,\ l=\sum M_i k_i\) with \(N_i,M_i\ge0\).
Use the principalization and angular calculations of
Sections~\ref{sec:examples} and~\ref{sec:angularjets}. The
directions and the leading unit are independent of \(A\) as an
angular family. The normalized parameter region is
\[
 \left\{k_i>0,\ \sum N_i k_i=1,\quad
     0<\sum M_i k_i\le1,\quad 0\le A<\sum M_i k_i\right\}.
\]
A divisor with \(N_i=M_i=0\) is not in the support of the two
principalized ideals and is omitted. Thus the slice is bounded.
Dividing \(A\) by \(\sum M_i k_i\) exhibits the half-open factor.
This proves the contraction, including for the same region defined
with \(g\).

For the assertion about the angular family, write in local frames
\(F=u\prod v_i^{N_i}\) for the leading monomial. On the fiber
\(F=1\) take the contracted product with the power cover
\(\lambda=z_1^n\), where \(\mu_n\) acts on \(z_1\) by inverse
multiplication and on \((v_i,v(0))\) with weights \((k_i,A)\).
The isomorphism to the variable fiber \(F=\lambda\), with its
independent radial unit, is
\[
 [(v_i,v(0),z_1)]\longmapsto
          ((v_i z_1^{k_i})_i,v(0)z_1^A,\lambda).
\]
It is invariant and becomes an isomorphism on the power cover
by division by the same powers. The formulas commute with changes
of frames. Hence the coefficient with its angular value is indeed
constant along the interval.

On \(A+B>n\) the functions \(f\) and \(g\) coincide modulo
\(t^{n+1}\) by the monomial observation. For \(A=0\) the jet \(y\)
vanishes and the remaining leading vector is a point of
\(\mathbb A^a\setminus0\). For \(0<A\le n\) the free rank is
\((n-A)a+Ab\), and \(0<A/n\le1\) is the other half-open interval.
For \(A>n\) the jet \(x\) is zero and the \(nb\) higher coefficients
of \(y\) are free. The first and last cases are the punctured
center and the origin. Equivalently, since the mixed terms for
\(g\) have the same contraction, use the uncut angular jets for
\(g\) with all \(x,y\). They are a product with the center
\(\mathbb A^a\) and \(n(a+b)\) free variables. This realizes the
claimed marking without any splitting of its localization diagram.
\end{proof}

For \(f=xy,\ n=2\), rotation by \(-1\) on the pivot unit is trivial
when \(A=0\) and free when \(A=1\). Thus the contraction cannot be
read as an identification of the original rotation actions.
In the equivariant scissors quotient of
Proposition~\ref{prop:angular-paths}, each character extends across
the zero of the line. The path comparing the two affine lifts,
together with subtraction of the identical zero section, compares
the punctured factors. The same subdivision and interval
cancellation therefore give a path in that quotient. In the
Grothendieck ring the resulting nearby-fiber identity is
\[
 \int_{\mathbb A^a}\mathcal S_f|_{\mathbb A^a\times\{0\}\times\{0\}}
    =\mathbb L^a\mathcal S_{g,0}.
\]
Indeed on each positive contact orthant the negative limit at
infinity of the height series is \((-1)^{r-1}\), the compactly
supported Euler characteristic of its slice. For a simplicial cone
with nonprimitive lattice generators, the half-open fundamental
parallelepiped with coefficients in \((0,1]\) gives the same
limit, since only the top vertex has maximal height. A disjoint
triangulation gives the general case. This argument also permits
linear powers of \(\mathbb L\) in the series, since the coefficient
at the top vertex cancels the leading coefficient of the denominator.

There is a separate comparison for intrinsic nearby cycles.
For an invariant function with arbitrary positive and negative
weights on these blocks in characteristic zero, let \(e\) include
the attracting zero fiber and let \(\pi\) project it to the
fixed zero fiber, extending both maps by the angular parameter.
In the full affine-line-invariant subcategory we have
\[
 \pi_! e^* \Psi_f^{\mathrm{SH,mon}}(\mathbf 1)
  \simeq \mathbf 1(-a)[-2a]\otimes
                      \Psi_g^{\mathrm{SH,mon}}(\mathbf 1)
\]
by \cite[Corollary 4.7]{PhamNearby}. Here the operations are those
of \(\mathrm{SH}\). By Corollary~\ref{cor:local-input} the nearby
terms can be obtained by localizing the categorical construction
on the included classical units. The contraction of the marked
presentation does not establish this six-operation assertion on
arbitrary unlocalized inputs.

\clearpage
\addtocontents{toc}{\protect\par\protect\addvspace{7pt}\protect\noindent{\protect\textbf{C\quad Tame quotients and the McKay correspondence}}\protect\par\protect\nobreak\protect\vspace{2pt}}
\markboth{Tame quotients}{}
\noindent{\bfseries\large C\qquad Tame quotients and the McKay correspondence}\par
\smallskip\noindent We study the age of a group element through its
action on twisted jets. Section~\ref{sec:higgs-endoscopy} applies
this construction to moduli spaces of Higgs bundles.

\section{Tame twisted disks and the McKay correspondence}
\label{sec:tame-main}\label{sec:tame-disks}

The shift in the transformation rule for twisted jets is a difference
of indices of two lattices of velocities. We compute the translations
on the jets and apply their quotient diagrams to supported cochains.
For a crepant resolution and a finite quotient this gives two
presentations of the coefficient of a common stratum. For diagonal
actions one can also sum the comparison in geometric densities.
The classical formulas are due to Denef--Loeser and Yasuda
\cite{DenefLoeserMcKay,YasudaTame}.

\subsection{The tower with its centralizer action}

Let \(Y\) be smooth quasi-projective of pure dimension \(d\) over an
algebraically closed field \(k\), with an action of a finite group
\(G\) of order invertible in \(k\). Fix compatible primitive roots
of unity of orders dividing \(|G|\). For \(g\in G\) of order \(\ell\)
use \(t=u^\ell\), write \(\zeta\) for the chosen root of order \(\ell\)
and put \(C_G(g)=\{a\in G:ag=ga\}\). Define the closed scheme
\(J_{n,g}Y\subset J_{n\ell}Y\) by the functor
\[
 B\longmapsto
 \left\{\gamma:\operatorname{Spec}B[u]/(u^{n\ell+1})\to Y
                \ \middle|\ \gamma(\zeta u)=g\gamma(u)\right\}
\]
on \(k\)-algebras. The corresponding sector of the twisted jet stack
is \([J_{n,g}Y/C_G(g)]\). Indeed a trivialization of the pulled-back
\(G\)-torsor on the disk gives the embedding of its rotation group
into \(G\), and changes of trivialization fixing that embedding
give the centralizer \cite[Proposition~2.8]{YasudaTame}.

\begin{proposition}\label{prop:tame-tower}
One has \(J_{0,g}Y=Y^g\), and each truncation from \(n+1\) to \(n\)
is a succession of equivariant vector bundle torsors of total rank
\(d\). In particular, over a connected component \(F\subset Y^g\)
the scheme \(J_{n,g}Y\) is smooth of dimension \(nd+\dim F\).
\end{proposition}
\begin{proof}
At a fixed closed point, lift an eigenbasis of the cotangent space
to parameters by applying the cyclic character projections. These
parameters linearize the action in the completed local ring. The
fixed locus is obtained by setting the moving parameters to zero,
so is smooth. Write \(T_Y|_F=\bigoplus_{a=0}^{\ell-1}E_a\), with
eigenvalue \(\zeta^a\) on \(E_a\). Lifting one coefficient of order
\(j>0\) is an affine lifting problem under the tangent bundle
pulled back from the center. Over the fixed base a local lift can
be averaged for the combined action of rotation and \(g^{-1}\).
The fixed lifts thus form a torsor under the pullback of
\(E_{j\bmod\ell}\). The centralizer preserves this construction,
permuting components when necessary. In a block of length \(\ell\)
each summand occurs once.
\end{proof}

The twisted integral retains, for each conjugacy class, the numbered
tower
\begin{equation}\label{eq:tame-tower}
 \left(\mathrm{EKGL}_{c,k}(J_{n,g}Y),
           (\pi_{n+1,n})_*\right)_{n\geq0}
 \quad\text{in}\quad
 \operatorname{Fun}(BC_G(g),\operatorname{CatSH}(k)).
\end{equation}
The arrows exist by Theorem~\ref{thm:kernels} and
Lemma~\ref{lem:operations}. On invariant affine charts we retain
the traces as well. Here Theorems~\ref{thm:relperfect}
and~\ref{thm:gerbe-descent} identify the homotopy fixed points
with the coefficient of the quotient stack. The action diagram
itself also permits character operations. For a representation \(V\),
write \(V_a\) for its \(\zeta^a\)-eigenspace. Its \(a\)-coordinate
is \(u^a y_a(t)\), with \(n+1\) coefficients for \(a=0\) and \(n\)
for \(a>0\). Thus \(J_{n,g}V\simeq V^g\times V^n\) equivariantly.
In \eqref{eq:relsections} truncation forgets the action of the last
block of polynomial generators.

Write
\[
 \operatorname{age}_Y(g)=\sum_{a=1}^{\ell-1}
                        \frac{a}{\ell}\operatorname{rank}E_a,
 \qquad
 s_Y=\operatorname{age}_Y(g^{-1})
     =d-\dim F-\operatorname{age}_Y(g).
\]
We keep these locally constant numbers as gradings. In the measure
of Chapter~\ref{part:fields} the denominator index for a shifted
sector is \((n+1)d-s_Y\). Undoing the common factor
\(\mathbb{L}^{-d}\) gives \(nd-s_Y\), the convention used below for
stringy motives. Only integral differences of indices occur in the
affine projections. Rational indices can be separated by residue as
in Section~\ref{sec:stringy}.

\paragraph{Recovering the age.}
For a linear representation \(V\), the first two terms of
\eqref{eq:tame-tower} already determine \(\operatorname{age}_V(g)\)
if we retain the traces, the truncation and the centralizer
action with \(g\) distinguished. Indeed, taking the fibers of the
traces over the trivialized unit recovers the equivariant map
\(J_{1,g}V\to V^g\) on smooth affine tests by
Theorem~\ref{thm:relperfect}. Both schemes are smooth affine,
so this determines the map by Yoneda. At any \(g\)-fixed jet
its relative tangent space is the \(g\)-representation
\[
             \bigoplus_{j=1}^{\ell}u^j V_{j\bmod\ell}.
\]
Each eigenspace of \(V\) occurs once, giving all the multiplicities
in the age formula. In particular, for a finite subgroup
\(G\subset\operatorname{SL}_d(\mathbb C)\) acting on \(V=\mathbb A^d\),
these data recover the grading in the cohomological McKay
correspondence for a crepant resolution of \(V/G\)
\cite[Theorem~8.4]{BatyrevMcKay}. Here we take
\(\zeta=\exp(2\pi i/\ell)\).

\subsection{Positive velocities and composition}

For an affine morphism \(V\to S\) of affine \(k\)-varieties write
\begin{equation}\label{eq:tame-quotient}
 \mathcal Q(V/S)=
 \operatorname*{colim}_{[j]\in\Delta^{\mathrm{op}}}
    \mathrm{EKGL}^{\mathrm{rel}}_{c,k}
                   (V^{\times_S(j+1)}).
\end{equation}
All maps use graph direct image. We give the augmentation the rank
mark of Proposition~\ref{prop:affine-quotient} when \(V\to S\) is a
vector bundle torsor.

\begin{theorem}[Twisted translations]\label{thm:tame-translations}
Let \(h:Y\to X\) be a \(G\)-equivariant proper birational morphism
of smooth irreducible \(d\)-folds as above. Fix the tangent
multiplicities at the two centers and
\(e=\operatorname{ord}_u\det(dh)<\infty\).
For \(n\ell\geq 2e\), the image of this order locus in
\(J_{n,g}X\) admits a finite smooth affine stratification on which
the reduced twisted lift space \(V\to S\) is a vector bundle torsor
of rank
\begin{equation}\label{eq:tame-rank}
                  \delta=e/\ell+s_X-s_Y .
\end{equation}
The augmentation
\(\mathcal Q(V/S)\to\mathrm{EKGL}_{c,k}(S)\) is an equivalence
over the trace. It respects the centralizer on a stable partition.
For composable maps the translation bundles on a common lift
stratum form an exact sequence and the rank marks add.
\end{theorem}

\begin{proof}
Let \(N=n\ell\). By Theorem~\ref{thm:jet}, lifts agree through
order \(N-e\) and that lower lift is regular after stratification.
On the twisted image it is equivariant by uniqueness. Intersect
the pieces with the specified image and refine by all their
centralizer translates. Smooth affine pieces permuted by the
centralizer can be obtained by taking smooth dense opens on the
irreducible components away from their intersections, shrinking to
affine opens, intersecting the translates for each stabilizer and
inducting on the complement. Finite intersections of affine opens
are affine by separatedness.

For \(e>0\) the last differences belong to the square-zero ideal
\((u^{N+1-e})/(u^{N+1})\). The Taylor map on the corresponding
torsors has linear part \(dh\). Its fixed solution space is a
torsor under the fixed kernel, by averaging over the cyclic group.
For \(e=0\) the common lower lift is already the whole jet.

To compute the kernel at a geometric point, prolong the twisted
jet to an arc using Proposition~\ref{prop:tame-tower}. Choose
equivariant bases along it by lifting eigenbases at the center and
averaging. For \(Z=Y,X\) write \(c_{Z,i}\in\{1,\ldots,\ell\}\)
for the positive representatives of the tangent weights, with
\(\ell\) for the trivial character. Over the residue field \(K\)
the equivariant velocities fixing the center have lattices
\[
 L_Z^+=\bigoplus_i u^{c_{Z,i}}K[[t]],
 \qquad
 \frac{1}{\ell}\sum_i c_{Z,i}=d-s_Z .
\]
Truncation at \(N\) gives \(L_Z^+/t^nL_Z^+\).
The matrix on the lattices is
\[
 H=\operatorname{diag}(u^{-c_{X,i}})\,dh\,
                     \operatorname{diag}(u^{c_{Y,i}}).
\]
It is integral over \(K[[t]]\) by equivariance and positivity.
The order of its determinant is \eqref{eq:tame-rank}. The adjugate
of \(dh\) shows that a kernel vector modulo \(u^{N+1}\) vanishes
modulo \(u^{N+1-e}\), so the kernel modulo \(t^n\) computes exactly
the last differences. Moreover \(t^{\lceil e/\ell\rceil}\) kills the
cokernel of \(H\). Indeed applying \((dh)^{-1}\) after this
multiplication preserves positive order, and the result is
equivariant by uniqueness. Thus the Smith exponents are at most
\(n\), and their sum is the dimension of the kernel modulo \(t^n\).
Constant rank on a reduced stratum gives a vector bundle. The
affine equations have local solutions since the target section
belongs to their image on every geometric point. This proves the
torsor assertion.

Proposition~\ref{prop:affine-quotient} gives the claimed
equivalence. The augmentation is equivariant and equivalences in
an action diagram are detected on the underlying objects. No
equivariant choice of splitting is necessary. The index comparison
is \(\delta+s_Y-e/\ell=s_X\).

For \(Z\xrightarrow{f}Y\xrightarrow{h}X\), work at a level
satisfying the bound for the composite, and refine by the orders of
both maps. The matrices multiply. Writing \(K_f,K_h,K_{hf}\)
for the kernels modulo \(t^n\) pulled to the common stratum, we get
\[
             0\longrightarrow K_f\longrightarrow K_{hf}
                    \xrightarrow{df} K_h\longrightarrow0 .
\]
Exactness at the first two terms follows directly, and surjectivity
follows fiberwise by additivity of determinant orders. These maps
are intrinsic on the velocity bundles. On pieces where the
successive torsor projections are taken, their augmentations
compose by the iterated fiber products of
Proposition~\ref{prop:affine-quotient}. This gives the comparisons
for flags of such projections.
\end{proof}

The rank agrees with the transformation rule of
\cite[Theorem~3.41 and Lemma~3.43]{YasudaTame}. The calculation
also retains the elementary divisors. If they are \(\lambda_i\),
the image of the kernel at level \(n+a\) in level \(n\) has
dimension \(\sum_i\max(\lambda_i-a,0)\), by reducing the kernel
of each multiplication by \(t^{\lambda_i}\) modulo \(t^n\).

\subsection{Two families of lifts of a quotient jet}

Assume now that \(\operatorname{char}k=0\) and let
\(G\subset\operatorname{SL}_d(k)\). Put \(Y=\mathbb{A}^d\),
\(X=Y/G\) and write \(\pi:Y\to X\) for the quotient. Choose invariant
generators embedding \(X\) into \(\mathbb{A}^D\). Suppose there is a
projective crepant resolution \(r:W\to X\). Choose a closed embedding
of \(W\) over \(X\) into \(X\times\mathbb{P}^m\). Then \(W\) is the
closure of the graph of a rational map represented by regular
functions \(f_0,\ldots,f_m\) on \(X\), after clearing denominators.
Put \(\mathfrak b=(f_0,\ldots,f_m)\). For a \(g\)-twisted arc \(y\)
with quotient \(x(t)\) put
\[
 e=\operatorname{ord}_u I_d(d\pi)(y),\qquad
 a=\operatorname{ord}_t\mathfrak b(x),
\]
where \(I_d\) denotes the ideal of maximal minors with respect to the
chosen ambient coordinates. Invariance makes \(\pi(y)\) a series
in \(t\), and this construction gives \(J_{n,g}Y\to J_nX\).

\begin{theorem}[Crepant comparison on bounded contacts]
\label{thm:tame-crepant}
Fix \(g\) and finite \(e,a\) as above on a nonempty locus. Then
\(b=e/\ell\) is an integer. Take
\[
 n\geq 2\max(a,b),\qquad n\ell+1>|G|e.
\]
On a finite stratification of the image by smooth affine \(S\subset
J_nX\), let \(Z\) be the reduced twisted lift space,
\(P=Z/C_G(g)\), and \(R=(J_nW\times_{J_nX}S)_{\mathrm{red}}\).
The centralizer acts freely on \(Z\). The morphisms \(P\to S\) and
\(R\to S\) are vector bundle torsors of ranks \(b-s_Y\) and \(b\),
respectively. There are traced equivalences in
\(\operatorname{CatSH}(k)\)
\[
            \mathcal Q(P/S)\ \xrightarrow{\ \simeq\ }\
   \mathrm{EKGL}_{c,k}(S)\
               \xleftarrow{\ \simeq\ }\ \mathcal Q(R/S).
\]
In particular \([R]=\mathbb{L}^{s_Y}[P]\) over \(S\).
\end{theorem}

\begin{proof}
There are no nonidentity pseudoreflections in \(G\). Off a subset
of codimension at least two the quotient is a finite \'etale torsor,
and the invariant volume form on \(Y\) descends to a generator there.
Normality and reflexive extension identify the canonical sheaf of
\(X\) with \(\mathcal O_X\) by this generator. Let \(\mathfrak n\)
be the image of \(\bigwedge^d\Omega_X\) in that copy of
\(\mathcal O_X\). Its pullback ideal on \(Y\) is \(I_d(d\pi)\),
since the generator pulls back to the volume form. On \(W\) the
pullback generator likewise has neither zeros nor poles by
crepancy. Hence \(\mathfrak n\mathcal O_W=I_d(dr)\).
Indeed the top wedges of the ambient differentials give exactly
the respective minors. It follows that
\(b=\operatorname{ord}_t\mathfrak n(x)\), an integer. Since \(n\ge b\),
this order is determined at level \(n\).

We first separate the lifts on \(Y\). Write \(N=n\ell\).
For two geometric twisted jets \(y,y'\) over the same quotient jet,
prolong them to twisted arcs. For a generic linear form \(L\) the
orbit polynomial
\[
                     \prod_{\gamma\in G}(T-L(\gamma y))
\]
has invariant coefficients. Evaluation at \(L(y')\) vanishes
modulo \(u^{N+1}\) by comparison with the polynomial of \(y'\).
Choosing \(L\) nonzero on the finitely many nonzero initial
differences gives
\[
           \sum_{\gamma\in G}\operatorname{ord}_u(y'-\gamma y)
                   \ge N+1 .
\]
Some term has order \(v>e\). At the corresponding translate choose
a maximal minor of order \(e\). Taylor expansion in its rows,
followed by multiplication by the adjugate, yields
\(e+v\ge\min(N+1,2v)\) for finite \(v\). Thus
\(v\ge N+1-e\). If two translates qualify, their difference has
order greater than \(e\) and their images are exactly equal.
The same inequality at every precision forces equality of the
translates as arcs. The stabilizer of the generic point of \(y\)
is trivial, since \(d\pi\) there is injective and the representation
is faithful. Thus the translate is unique. Rotation conjugates it
by \(g\), so it belongs to \(C_G(g)\).

The reduced constructible image of the paired map recording the
target jet and the lower lift through \(N-e\) therefore has geometric
fibers free and transitive under \(C_G(g)\). Here \(N-e\ge e\),
so distinct translates have distinct lower lifts. After
stratification this image is a finite \'etale centralizer torsor
over \(S\). To see this, partition the image into locally closed
pieces, refining by translates. Over a dense open of each target
component the dominating pieces become finite \'etale by generic
finiteness, separability and shrinking, and the other pieces
disappear. The torsor map between the resulting finite \'etale
schemes is an isomorphism on geometric fibers. Induction on the
complement proves the assertion.

Over this lower lift the last \(e\) ordinary coefficients again
satisfy a square-zero Taylor problem. In the positive lattices of
Theorem~\ref{thm:tame-translations} the matrix is now rectangular,
\[
                  u^{-\ell}\,d\pi\,
                         \operatorname{diag}(u^{c_{Y,i}}).
\]
Its maximal minors have minimum \(t\)-order
\(e/\ell-d+\sum_i c_{Y,i}/\ell=b-s_Y\).
The sum of the Smith exponents equals this number. They are
nonnegative and at most \(b\le n\). The same adjugate bound for a
minor of order \(e\) confines the kernel to the last \(e\)
coefficients. The equations have solutions on all geometric fibers
by construction. The constant rank argument thus gives a torsor of
rank \(b-s_Y\), with the zero rank case including \(e=0\).
The vector bundle and its torsor descend along the finite \'etale
centralizer torsor, giving \(P\to S\). In particular this step
uses descent for schemes. Theorem~\ref{thm:gerbe-descent} also gives
\[
 \mathrm{EKGL}^{\mathrm{rel}}_{c,k}(P)
       \simeq\mathrm{EKGL}^{\mathrm{rel}}_{c,k}(Z)^{hC_G(g)}
\]
by the free quotient atlas.

Every quotient jet under consideration extends to an arc on \(X\)
by the twisted prolongation. Its generic point is off the base
locus of the rational map, so it lifts to \(W\) by properness.
For \emph{any} jet lift to \(W\), the graph equations
\(f_i p_j=f_j p_i\) in homogeneous coordinates determine the
projective coordinate through order \(n-a\). Indeed, divide the
equations by \(t^a\) and use a chart where some \(t^{-a}f_i\)
is a unit. These formulas are regular on the resulting partition
of \(S\). Put \(c=\max(a,b)\). All lifts therefore agree through
order \(n-c\), and their remaining differences lie in the square-zero
ideal \((t^{n+1-c})/(t^{n+1})\) when \(c>0\).
The Taylor map for \(W\to\mathbb{A}^D\) on this ideal has kernel
of dimension \(b\), by the order of \(I_d(dr)\) and \(c\ge b\).
This gives the asserted torsor on the resolution side, with a
unique lift if \(c=0\). In both calculations the common lower
jet equations hold on the reduced lift space because they hold
on all geometric points.

Now apply Proposition~\ref{prop:affine-quotient} twice. The scalar
comparison follows by Zariski local triviality of the two torsors.
\end{proof}

\begin{corollary}[Truncation of the two presentations]
\label{cor:tame-tower}
Increase the starting level so that \(N+1\ge 2e+\ell\),
where \(N=n\ell\). Over each initial \(S\) the two presentations
extend to a comparison of numbered towers. At every step the
new target stratum projects to the preceding one by an affine
bundle of rank \(d\).
\end{corollary}

\begin{proof}
Take as next stratum the jets of level \(n+1\) obtained from
twisted lifts over \(S\). Work first over the finite \'etale
torsor of lower lifts in the proof. With the lower jet through
\(N-e\) fixed, the ideal
\((u^{N+1-e})/(u^{N+\ell+1})\) is square-zero. In this ideal
the solutions giving the prescribed target through \(N\) form
an affine bundle of rank \(b-s_Y+d\). Indeed there are
\(b-s_Y\) degrees of freedom through \(N\), and the added
block contributes \(d\) more. In local affine coordinates
the map to the coefficient of \(t^{n+1}\) in \(\mathbb A^D\)
is affine linear. Its kernel on translations has rank \(b-s_Y\)
by the same minor calculation at the new level. Its affine
image is therefore a rank \(d\) subbundle locally translated by
a section. The images agree under the centralizer, so descend
to an affine bundle over \(S\). This is the new stratum, with
reduced structure. In particular it is smooth and affine.

Over the pullback of the old lower-lift torsor, take a local
solution of these linear equations and truncate through
\(N+\ell-e\). The result is independent of the solution by the
adjugate bound. Thus the new lower-lift torsor is identified
with that pullback, since this construction and truncation are
inverse. The homogeneous coordinate calculation on \(W\)
still determines the lower lift with the same delay \(c\).
The two torsor descriptions now iterate. Truncations preserve
the equivalence relations and induce maps of their simplicial
diagrams. The augmentations commute with these maps by
functoriality of graph direct image, including the traces.
\end{proof}

The comparison uses the two full relations on lifts, with their
different ranks. It gives no identification of the unnormalized
cochains of \(P\) and \(R\). In particular, passing to a coarse
quotient here is justified by the separation argument on the
specified contact stratum.

\subsection{Summation for diagonal quotients}
\label{sec:tame-toric}

Let \(G\subset\operatorname{SL}_d(k)\) be diagonal, with order
invertible in \(k\). Write its eigenvalues by means of our roots of
unity as exponents \(\alpha_i(g)\in[0,1)\cap\mathbb{Q}\). Set
\[
 N=\mathbb{Z}^d+\sum_{g\in G}\mathbb{Z}\alpha(g),\qquad
 \sigma=\mathbb{R}_{\ge0}^d,\qquad
 \psi(v)=\sum_i v_i .
\]
The invariant monomials are precisely the nonnegative elements of
the dual lattice \(N^\vee\). Thus \(X=\mathbb{A}^d/G\) is the affine
toric variety of \(\sigma\) in \(N\), with dense torus
\(T_N=\mathbb{G}_m^d/G\). The function \(\psi\) is integral on \(N\)
since all determinants are one. Every coordinate ray has primitive
generator the corresponding standard basis vector, by integrality of
\(\psi\).

Use the additive completion at a point of Section~\ref{sec:weight},
where \(\langle V,j\rangle\) has value \([V]\mathbb{L}^{-j}\).
For the toric stringy integral use the convention of
Section~\ref{sec:stringy} with the factor \(\mathbb{L}^d\)
restored. Thus a jet piece on a smooth toric subdivision is given
the index \(nd\) plus its relative canonical order.

\begin{theorem}[Diagonal McKay decomposition]\label{thm:tame-toric}
The stringy integral on a smooth toric subdivision and the twisted
integral with the free diagonal quotient on the shells below admit
the same presentation in completed geometric densities,
\[
\begin{aligned}
 \coprod_{v\in N\cap\sigma}\langle T_N,\psi(v)\rangle
 &\simeq
 \coprod_{g\in G}\ \coprod_{m\in\mathbb{Z}_{\ge0}^d}
       \langle T_N,\operatorname{age}_Y(g)+\textstyle\sum_i m_i\rangle\\
 &\simeq
 \coprod_{g\in G}\langle\mathbb{A}^d,\operatorname{age}_Y(g)\rangle .
\end{aligned}
\]
The last comparison uses a choice of split coordinates on \(T_N\).
Each shell has traced quotient coefficient \(\mathrm{EKGL}_{c,k}(T_N)\).
For a crepant toric subdivision the first presentation computes
the ordinary integral on the resolution in the same convention.
\end{theorem}

\begin{proof}
An arc over a field \(K/k\) generically in the torus gives by
evaluation of characters a valuation \(v\in N\cap\sigma\). It has
unique form \(t^v z(t)\) with \(z(t)\in T_N(K[[t]])\).
Choose a maximal smooth cone of the subdivision containing \(v\),
with primitive basis \(w_i\), and write \(v=\sum_i a_i w_i\).
In the corresponding chart the coordinates have orders \(a_i\).
At \(n\ge\max_i a_i\) the leading coefficients give \(z(0)\in T_N\)
and the remaining affine coefficients have rank \(nd-\sum_i a_i\).
If \(v\) belongs to several cones, the center is in the orbit of
the smallest cone containing \(v\) in its relative interior.
The charts agree there, and the map to \(z(0)\) is intrinsic.

The relative canonical order is
\(\sum_i a_i(\psi(w_i)-1)\). Indeed a logarithmic volume form for a
basis of characters has a simple pole along each coordinate
boundary in a smooth toric chart. Multiplication by the character
\(\psi\) cancels those poles along the original rays and gives
order \(\psi(w_i)-1\) on each new ray. Subtracting the rank of the
affine projection from the denominator index now gives \(\psi(v)\).
For the cochains the same projection gives the traced equivalence
of Proposition~\ref{prop:affine-quotient}.

The map \(g\mapsto\alpha(g)\bmod\mathbb{Z}^d\) is a group
isomorphism onto \(N/\mathbb{Z}^d\) by faithfulness and the
definition of the lattice. Thus every \(v\) has a unique expression
\(v=\alpha(g)+m\) with \(m\in\mathbb{Z}_{\ge0}^d\).
On the twisted disk the \(i\)-th coordinate has the form
\[
           u^{\ell\alpha_i(g)} t^{m_i} z_i(t),\qquad z_i(0)\ne0.
\]
If \(q\) coordinates have nonzero \(\alpha_i(g)\), the number of
free coefficients beyond the leading ones at level
\(n>\max_i m_i\) is \(nd-\sum_i m_i-q\).
Dividing each unit by its constant term makes these remaining
coefficients \(G\)-invariant. On the leading torus the action is
free, and its quotient is \(T_N\). Evaluation on invariant
monomials identifies this quotient with the leading torus of the
valuation \(v\). Its affine projection has the same traced quotient
coefficient as above. The index \(nd-s_Y\) decreases by the rank
of this projection to \(\sum_i m_i+q-s_Y=\psi(v)\).

Only finitely many \(v\) have \(d-\psi(v)>-p\) at precision \(p\).
The omitted loci, including arcs contained in coordinate boundaries,
can be discarded at that precision by imposing sufficiently high
contact with one coordinate. On a smooth chart this costs at least
the prescribed number of coefficients, and all boundary
discrepancies are nonnegative. On the twisted side contact
\(m_i\ge M\) costs \(M\) coefficients, and a finite quotient
preserves dimension. Thus finite partitions and their truncations
give compatible paths in the completion. Finally partition ordinary
jets of \(\mathbb{A}^d\) by coordinate orders \(m\). Projecting off
their \(nd-\sum_i m_i\) higher coefficients gives the last comparison
after the shift by \(\operatorname{age}_Y(g)\). The same tail bound
applies.
\end{proof}

\clearpage
\addtocontents{toc}{\protect\par\protect\addvspace{7pt}\protect\noindent{\protect\textbf{D\quad Wild ramification and Frobenius}}\protect\par\protect\nobreak\protect\vspace{2pt}}
\markboth{Wild ramification}{}
\noindent{\bfseries\large D\qquad Wild ramification and Frobenius}\par
\smallskip\noindent The equations of the tuning lattice retain both the jumps
of the conductors and the maps between them. The examples below
distinguish dimension estimates, convergence on charts and
change of variables for a varying cover.

\section[Tuning lattices on ramification charts]{Tuning lattices on ramification charts}\label{sec:wildcharts}

Fix an algebraically closed field \(k\) of characteristic \(p>0\),
\(K=k((t))\), a finite constant group \(H\) of order \(n\), and
a \(d\)-dimensional representation \((V,\rho)\) over \(k\).
In the wild McKay formula a torsor on the punctured disk contributes
the weight \(\mathbb{L}^{d-v(A,V)}\)
\cite[\S\S14,16]{YasudaWild}. We first construct the spaces whose
normalized dimensions yield this weight, including the loci where
their dimensions jump. We then bound the dimensions of the spaces
of torsors contributing a given weight.

For a torsor algebra \(A/K\) the tuning module is
\[
 \Lambda(A,V)=(\mathcal{O}_A\otimes_k V)^H
   =\operatorname{Hom}_H(V^\vee,\mathcal{O}_A).
\]
Here \(\mathcal{O}_A\) is the integral closure of \(k[[t]]\) in \(A\),
and \(\operatorname{Hom}_H\) uses \(k\)-linear maps.
By descent the module has rank \(d\) over \(k[[t]]\). The valuation
of the determinant of a basis evaluated in a field factor of \(A\),
normalized by \(\nu(t)=1\), is \(v(A,V)\). The factors are permuted
transitively, so this value is independent of the factor. The
determinant character has order dividing \(n\), whence
\(v(A,V)\in\frac1n\mathbb{Z}_{\geq0}\).

\subsection{Finite equations before separating ranks}

Let \(S=\operatorname{Spec}R\) be reduced of finite type over \(k\)
and let \(A\) now be a torsor algebra over \(K_R=R((t))\).
Write \(D=(A\otimes_kV)^H\). This is a projective \(K_R\)-module
of rank \(d\) and commutes with scalar extension by torsor descent.
On geometric fibers take the minimum valuation over all components
and vector coordinates. We use the scalar extension
\(R((t))\to\Omega((t))\) at a geometric point with field \(\Omega\).

\begin{proposition}[Trace equations]\label{prop:tracepower}
Take a finite system of trace-dual generators \(a_i,b_i\in A\)
satisfying
\[
 x=\sum_i b_i\operatorname{Tr}_{A/K_R}(a_i x)\qquad(x\in A).
\]
Choose an integer \(B\geq0\) bounding the poles of all \(a_i,b_i\)
on every geometric fiber, and a power \(P\) of \(p\) with \(P>2nB\).
For \(z\) in a geometric fiber of \(A\),
\begin{equation}\label{eq:tracepower}
 \nu(z)\geq0\quad\Longleftrightarrow\quad
 [t^B\operatorname{Tr}(a_i z^P)]_{<0}=0\quad\text{for every }i ,
\end{equation}
where the bracket takes the negative Laurent coefficients.
\end{proposition}
\begin{proof}
The perfect trace pairing and projectivity give the chosen generators.
The monic characteristic polynomial of multiplication by each
generator supplies the pole bound after multiplying it by a sufficiently
large power of \(t\). Traces preserve integral elements, proving the
forward implication. Conversely the trace expansion of \(z^P\) gives
\(P\nu(z)\geq-2B\). The ramification indices of field factors divide
\(n\), so a negative valuation would be at most \(-1/n\).
\end{proof}

For any prescribed rational threshold \(c\), the same test with
\(\nu(z)\geq c\) is obtained by applying \eqref{eq:tracepower} to
\(t^{-a}z^l\) for \(c=a/l\), \(l>0\). One can keep equations
linear in \(P\)-th powers by first replacing \(c\) by
\(c'=\lceil nc\rceil/n\), then requiring
\(\nu(\operatorname{Tr}(a_i z^P))\geq Pc'-B\). The preceding
proof gives \(\nu(z)\geq c'-2B/P\), which suffices by discreteness.

View \(D\) as a Tate \(R\)-module, a topological direct summand of
a finite sum of copies of \(R((t))\). A coprojective lattice is a
bounded open \(R\)-submodule with projective quotient. By
\cite[Theorem~3.4]{DrinfeldTate} one exists Nisnevich locally.
Fix such a lattice locally. Its translates by powers of \(t\) are
cofinal in both directions among lattices. For nested coprojective
lattices their quotient is finite projective. Indeed the corresponding
map of projective discrete quotients splits, and the resulting
discrete bounded quotient is finitely generated. Equivalently this
is the relative rank calculation of \cite[\S3]{DrinfeldTate}.
Coprojective lattices here need not be \(R[[t]]\)-submodules.

Choose such lattices \(T\subset L\) with \(T\) contained in and \(L\)
containing all integral vectors on each geometric fiber. The choices
can be made uniformly. For the first inclusion use the pole bounds
on a finite free presentation of \(D\to A^d\). For the second,
the map \(D\to A^d=A\otimes_{K_R}D\) splits over \(K_R\) since the
unit \(K_R\to A\) splits as a module map. Indeed the unit is
unimodular on every fiber. Each coordinate of the retraction into
a free presentation is a sum of traces against fixed elements of
\(A\). The same pole bounds applied to these elements bound the
poles of the coordinates of integral vectors. These arguments
use the induced lattice on a fiber via completed scalar extension.

\begin{theorem}[Marked windows on a torsor chart]\label{thm:tracewindows}
There is a closed reduced scheme \(W_T\) in the vector bundle of
\(L/T\) whose geometric points on a fiber are
\(\Lambda(A_\Omega,V)/T_\Omega\). It is independent of enlargement
of \(L\). For \(T'\subset T\) the projection \(W_{T'}\to W_T\)
is an affine torsor under \(T/T'\). The marked localization diagrams
\begin{equation}\label{eq:wildwindowschart}
 \mathrm{EKGL}^{\mathrm{pair}}_{c,S}((L/T)\setminus W_T)
 \longrightarrow\mathrm{EKGL}_{c,S}(L/T)
 \longrightarrow\mathrm{EKGL}^{\mathrm{pair}}_{c,S}(W_T)
\end{equation}
recover the reduced solution loci when given the ambient traces.
The inverse system of right hand terms under supported direct image
is independent up to cofinal refinement of the chosen tails. It is
functorial for isomorphisms of the torsor, including its automorphisms.
\end{theorem}
\begin{proof}
Split the map \(L\to L/T\) over \(R\). Apply \eqref{eq:tracepower}
to each evaluated coordinate of the universal lift. The finitely many
input vectors have a common pole bound, so the negative parts give
finitely many equations, linear in \(P\)-th powers of fiber coordinates.
Changing the lift adds only integral vectors on geometric fibers.
Equality on all geometric points gives equality of the reductions.
This also proves independence of \(P\) and of the ambient lattice
by using an enlargement containing both choices.

For \(T'\subset T\), the inverse image of \(W_T\) in \(L/T'\)
has the required geometric points and is reduced, being locally a
product with the affine space of \(T/T'\). This proves the torsor
formula. For chains the translation bundles have the corresponding
flags of subbundles. All maps are smooth affine projections, so
Lemma~\ref{lem:operations} gives the supported direct images and
composition. A sufficiently deep translate of any fixed coprojective
lattice lies in any finite list of tails. Thus their comparison
categories are cofiltered, also after transporting by isomorphisms
of the torsor. This gives coherent identifications on common chart
restrictions. In particular one may compute the systems on
Nisnevich neighborhoods and on their overlaps using the same rule.

Proposition~\ref{prop:literalloc} gives \eqref{eq:wildwindowschart}.
On affine smooth tests the trivialized unit fiber of the ambient
trace represents \(L/T\). The part coming from the open extension
consists exactly of sections whose graphs miss \(W_T\). Testing the
identity on open affine charts of \(L/T\) recovers its open complement,
and hence the closed reduced subscheme. No trace on a singular
structural morphism is needed.
\end{proof}

For a numerical reading choose a Laurent basis \(w\) on a chart
where one exists, and use \(T=t^NwR[[t]]^d\) for large \(N\).
Write \(\Delta_w=\nu(\det w)\) in evaluation coordinates.
The ordinary lattice index gives
\begin{equation}\label{eq:tuning-normalization}
 \dim (W_T)_\Omega=Nd+\Delta_w-v(A_\Omega,V).
\end{equation}
For any other admissible tail replace \(Nd+\Delta_w\) by
\(r_T=Nd+\Delta_w-\operatorname{rank}(T/t^NwR[[t]]^d)\) after
taking \(N\) sufficiently large. The index formula makes this
independent of the auxiliary basis on every fiber. Equivalently,
one measures the relative dimension of \(T^{\oplus n}\) using the
determinant trivialization of \(D^{\oplus n}\) from a volume form
on \(V\), with sign chosen positive for shrinking the standard
lattice, then divides by \(n\). For the displayed free tail this
gives \(Nd+\Delta_w\) since the trivialized determinant has order
\(n\Delta_w\). The relative rank rule gives the formula for all
tails. A finite stratification providing Laurent bases suffices for
the numerical computation, as in Proposition~\ref{prop:frameindependence}.

After pulling the equations back by the appropriate Frobenius of
the parameter and reducing, they are ordinary linear equations.
On constant-rank strata their reduced kernels are vector bundles.
Consequently in scissors classes identifying finite purely inseparable
changes, with \(\mathbb{L}^{1/n}\) adjoined, the normalized class
of a chart on which \(r_T\) is constant is
\[
      [W_T]\mathbb{L}^{d-r_T}
       =\sum_b[\{v(A,V)=b\}]\mathbb{L}^{d-b}.
\]
All powers of Frobenius here refer to computing a class on strata.
The cochains in \eqref{eq:wildwindowschart} retain the original
equations on the original reduced parameter. For an integral tuning
basis and a quotient by \(t^{a+1}\Lambda\), the normalizing power
is \(-ad-v(A,V)\). The rank \(d\) projection to the preceding
quotient compensates exactly for increasing \(a\) by one. More
generally the flags for \(T'\subset T\) give the same compensation
by \(\operatorname{rank}(T/T')\) in the affine flag comparisons of
Section~\ref{sec:affineflags}.

\subsection{Computation from a single normal basis}

Here is a second explicit test using one frame for all representations.
On a geometric torsor choose a normal basis generator \(a\in A\),
so its \(H\)-translates form a \(K\)-basis. Such a generator follows
from the normal basis theorem on a field factor, extended by zero
on the others. Put \(u=\sum_{g\in H}g(a)g\in A[H]\). It is a unit.
After splitting the torsor, invertibility on one factor is the
invertibility of the matrix of all the translates of \(a\), up to
permutation of its rows and columns. For \(h\in H\) acting on
coefficients one has \(h(u)=h^{-1}u\). Thus \(\rho(u)\) is a
Laurent basis of \(D\) in evaluation coordinates.

Let \(F\) raise just the coefficients of the group algebra to their
\(p\)-th powers. Then \(c=u^{-1}F(u)\in K[H]^\times\).
Suppose the coefficients of \(c,c^{-1}\) have poles at most \(B\).
From \(F(u)=uc\) and \(F(u^{-1})=c^{-1}u^{-1}\), both \(u,u^{-1}\)
have minimum valuation at least \(-B/(p-1)\). In a perfect closure put
\[
 P=p^s,\qquad A_s=F^{-s}(c)F^{-(s-1)}(c)\cdots F^{-1}(c),
 \qquad \epsilon_s=\frac{B}{(p-1)P}.
\]
The order of factors follows from \(u=F^{-s}(u)A_s\).
The matrix \(\rho(F^{-s}u)\) and its inverse have minimum valuation
at least \(-\epsilon_s\). In particular, for \(x\in K^d\setminus0\),
\[
 |\nu(\rho(u)x)-\nu(\rho(A_s)x)|\leq\epsilon_s .
\]
Since the first valuation is in \(\frac1n\mathbb{Z}\), taking
\(2d\epsilon_s<1/n\) for \(d\geq1\) gives an exact test for
integrality, namely \(\nu(\rho(A_s)x)\geq-\epsilon_s\). Frobenius
acts on the group algebra before applying \(\rho\), so this works
for representations with arbitrary coefficients in \(k\).

Write \(\rho(A_s)=\sum_{j=0}^{P-1}t^{j/P}A_j(t)\) and stack
\(t^{\lfloor\epsilon_s+j/P\rfloor}A_j(t)\) vertically to make a
matrix \(M\) over \(K\). Distinct fractional exponents give
independent conditions. Thus the lattice in these coordinates is
\(\{x\mid Mx\in k[[t]]^{Pd}\}\). If \(\mu\) is the minimum order of
its maximal minors, the determinant order of that lattice is
\(-\mu\), by Smith reduction. Hence
\[
            v(A,V)=\nu(\det\rho(u))-\mu .
\]
The first term is the unique multiple of \(1/n\) within
\(d\epsilon_s\) of \(\nu(\det\rho(A_s))\). This too is a finite
calculation. The entries of \(\rho(A_s)\) and its inverse have poles
at most \(B/(p-1)\), by the geometric sum of the bounds on its
factors. For \(M_0\geq B/(p-1)\) integral, the lattice lies between
\(t^{M_0}k[[t]]^d\) and \(t^{-M_0}k[[t]]^d\). The determinant order
and the minimum minor order are therefore bounded in absolute value
by \(dM_0\), and computing through that order uses only finitely many
input coefficients. The negative terms of \(Mx\) on
\(t^{-M_0}k[[t]]^d/t^Nk[[t]]^d\), \(N\geq M_0\), present the
actual window over a chart with this frame after adjoining the
required coefficient roots. Replacing \(u\) by \(uh\) for
\(h\in K[H]^\times\) sends \(c\) to \(h^{-1}cF(h)\) and the
coordinates to \(\rho(h)^{-1}x\). These changes compose, with the
common tail comparison of Theorem~\ref{thm:tracewindows}.

\section[Cyclic wild disks]{Cyclic wild disks and the change of conductor}\label{sec:cyclicwild}

For \(H=\mathbb{Z}/p\) we can compare consecutive conductor charts
by explicit equivariant maps. We use the Jordan block calculation
of the cyclic McKay formula \cite{YasudaCyclic}.

\subsection{A basis over the whole conductor chart}

For \(j>0\) prime to \(p\), the covers of jump \(j\) are represented
over algebraically closed fields by
\[
 y^p-y=\sum_{\substack{1\leq i\leq j\\p\nmid i}} c_i t^{-i},
 \qquad c_j\ne0,\qquad \sigma(y)=y+1.
\]
Indeed the Artin--Schreier operator is surjective on the valuation
ring, and a leading polar term of order divisible by \(p\) can be
eliminated by subtracting an Artin--Schreier image. Uniqueness
follows by considering the largest pole of such an image. The
representative chart is
\(B_j=\mathbb{G}_m\times\mathbb{A}^{j-\lfloor j/p\rfloor-1}\).
We keep the deck action on it and on its tuning spaces.

Put \(w_q(j)=\lceil qj/p\rceil\) for \(0\leq q<p\) and write
\[
 b_q^{(j)}=t^{w_q(j)}\binom{y}{q}.
\]
The binomial polynomial makes sense since \(q!\) is a unit.
The values \(w_q(j)-qj/p\) are distinct in \([0,1)\). Thus these
elements are a basis of the integral closure on every geometric
fiber. They define a free integral algebra over the whole chart.
Indeed after re-expansion in this basis the negative coefficients
of every product vanish on geometric fibers and hence on the
reduced chart. The formulas for the deck action are
\begin{equation}\label{eq:asdeck}
 (\sigma-1)b_q^{(j)}=t^{w_q(j)-w_{q-1}(j)}b_{q-1}^{(j)}
 \quad(q>0),\qquad (\sigma-1)b_0^{(j)}=0.
\end{equation}

\begin{theorem}[Equivariant conductor recurrence]\label{thm:asrecurrence}
Let the Jordan block lengths of \(V^\vee\) be \(d_\lambda\leq p\).
Set \(D_V=\sum_\lambda d_\lambda(d_\lambda-1)/2\).
The tuning module \(\Lambda_j\) over \(B_j\) is free and has weight
\[
 v_j=\sum_\lambda\sum_{q=0}^{d_\lambda-1}w_q(j),\qquad
 v_{j+p}=v_j+D_V .
\]
For a block of length \(l\) the least extra precision for computing
liftable jets by reduction of solutions of the equivariance equations
is \(\max_{l\leq q<p}(w_q(j)-w_{q-l}(j))\), with empty maximum zero.
Under \(B_{j+p}\simeq B_j\times\mathbb{A}^{p-1}\) there is a
deck-equivariant inclusion
\(\Lambda_{j+p}\to\operatorname{pr}_1^*\Lambda_j\) of colength
\(D_V\). Reduction gives commuting maps on every truncation and
their supported graph transforms in \(\operatorname{CatSH}(k)\).
\end{theorem}
\begin{proof}
A block is cyclic on a vector killed by \((\sigma-1)^l\).
Its equivariant images form the kernel of this operator in the
integral algebra, freely spanned by \(b_0^{(j)},\ldots,b_{l-1}^{(j)}\)
by \eqref{eq:asdeck}. The evaluation rows are the successive
differences of these elements. Their matrix is triangular with
diagonal \(t^{w_q(j)}\), proving the weight formula. For \(q\geq l\)
the nonzero entries of the \(l\)-th difference are
\(t^{w_q(j)-w_{q-l}(j)}\) in distinct rows and columns.
An equation \(t^a x=0\bmod t^{N+c}\) forces \(x=0\bmod t^N\)
exactly when \(c\geq a\), for \(N\geq1\). This follows by comparing
coefficients over arbitrary parameter rings. If \(c<a\), take
\(x=t^{N-1}\). The free kernel coordinates lift without condition.

Shift the polar indices by \(p\) and retain the first \(p-1\)
coefficients as independent parameters to obtain the asserted
chart product. Since \(w_q(j+p)=w_q(j)+q\), the map on each block
\[
              b_q^{(j+p)}\longmapsto t^q b_q^{(j)}
\]
intertwines \eqref{eq:asdeck}, and the total colength is \(D_V\).
Modulo \(t^N\) this map forgets the last \(\min(q,N)\) coefficients
in coordinate \(q\), then inserts that many leading zeroes. Its
iterates use \(t^{aq}\) for a change \(j\mapsto j+ap\). These are
actual maps of smooth affine schemes, with admissible graph
transforms by Corollary~\ref{prop:transforms}. The actions and
compositions are those of the displayed maps, even though the
factors forgetting and inserting coordinates need not separately
have the original deck action.
\end{proof}

The increment \(D_V\) can thus be read from a single truncation.
For \(N\ge p-1\), the fibers of the traces over the trivialized unit
recover the map of truncated tuning spaces over \(B_{j+p}\)
by Theorem~\ref{thm:relperfect}. Each nonempty geometric fiber
of this map has dimension
\(\sum_\lambda\sum_{q=0}^{d_\lambda-1}\min(q,N)=D_V\).

\subsection{The marked convergence criterion on the line}

On the chart \(B_j\) the quotient \(\Lambda_j/t^N\Lambda_j\)
has \(Nd\) affine coordinates. Its normalization by
\(\mathbb{L}^{-(N-1)d-v_j}\) therefore gives the point represented
by \(B_j\) with factor \(\mathbb{L}^{d-v_j}\) in the spectral
construction. This calculation uses the representative charts,
retaining the equivariant diagrams before taking their classes.

For \(j=pa+s\), \(1\leq s<p\), let \(A_a\) be the cylinder
of exact order \(a\) for the ideal \((x)\) on the affine line,
as in Section~\ref{sec:examples}. Then
\(\mu_{\mathbb{A}^1}^K(A_a)\) is represented by
\(\mathbb{G}_m\) with factor \(\mathbb{L}^{-a-1}\). Put
\[
             \alpha_s(a)=(D_V-p)a+v_s-d-s .
\]
Identifying the leading nonzero coefficient with the
\(\mathbb{G}_m\)-coordinate and normalizing the remaining ordered
affine factors by Theorem~\ref{thm:flagorientation} gives paths
\[
 [B_{pa+s}]\mathbb{L}^{d-v_{pa+s}}
       \simeq\mathbb{L}^{-\alpha_s(a)}\mu_{\mathbb{A}^1}^K(A_a).
\]
The marked virtual codimension is
\((D_V-p+1)a+v_s-d-s\). Thus the sums converge exactly for
\(D_V>p-1\), by Theorem~\ref{thm:catweighted} and
Corollary~\ref{cor:Kmeasurable}. When \(D_V=p\) all orders in one
residue class have the same weight. In this case the omitted tail
has codimension tending to infinity by the order condition itself.

Including the trivial cover, the scalar sum in the convergent range is
\begin{equation}\label{eq:cyclicmass}
 \mathbb{L}^d+
 \frac{(\mathbb{L}-1)\displaystyle\sum_{s=1}^{p-1}\mathbb{L}^{s-1+d-v_s}}
      {1-\mathbb{L}^{p-1-D_V}} .
\end{equation}
Indeed the exponent changes by \(p-1-D_V\) on increasing \(a\) by
one. This is the scalar cyclic McKay sum in the coefficient ring of
\cite{YasudaCyclic,YasudaWild}, with the crepant boundary when
required. For the length-three block in characteristic three one
has \(D_V=3\), \(v_1=2\), \(v_2=3\), giving
\(\mathbb{L}^3+2\mathbb{L}^2\).

\begin{example}[A purely inseparable comparison]\label{ex:wildradicial}
In characteristic two take \(\sigma(x,z)=(x,z+x)\), with quotient
coordinates \(x,Y=z^2+xz\). On the varying jump-one chart
\(y^2+y=c/t\), \(c\ne0\), the tuned coordinates \(x=ta\),
\(z=b+xy\) give
\[
 Y=b^2+tab+ta^2c,\qquad Y_0=b_0^2,\qquad Y_1=a_0b_0+a_0^2c.
\]
Here subscripts are coefficients of \(t\). On \(a_0\ne0\), deck
translation fixes \(b_0\). At precision two it translates \(b_1\)
by \(a_0\), and every higher coefficient is absent from the displayed
target data. After forgetting the free coordinates one can replace
\(c\) by \(Y_1\). The remaining map is
\[
 (a_0,b_0,Y_1)\longmapsto(a_0,b_0^2,Y_1)
 \quad\text{over}\quad a_0\ne0,\quad Y_1^2\ne a_0^2Y_0 .
\]
It is a finite radicial surjection of smooth affine charts and
has purely inseparable function field degree two. By the unit
fiber of the trace its graph direct image cannot be an equivalence
of the original marked cochains. Keeping \(c\) fixed would instead
recover \(b_0\) from \(Y_1\), so variation of the cover is essential.
\end{example}

\subsection{A crepant resolution in characteristic two}

Take two blocks of length two in characteristic two, with
\(\sigma(x,y,u,v)=(x,y+x,u,v+u)\). Here \(D_V=2\),
\(v_{2a+1}=2a+2\). Thus the nontrivial representative charts
contribute \(\mathbb{L}^3\mu^K_{\mathbb{A}^1}(A_a)\).
The omitted zero arc has infinite codimension. Summing the paths
above and adding the trivial chart gives \(\mathbb{L}^4+\mathbb{L}^3\).

We compare this point with a resolution, as in
\cite[Example~6.24]{YasudaCyclic}. The invariant functions
\[
 x,\quad u,\quad a=y^2+xy,\quad b=v^2+uv,\quad c=xv+uy
\]
give the quotient hypersurface
\(c^2+xuc+x^2b+u^2a=0\). Indeed the equation is primitive linear
in \(b\) and irreducible. The source is finite over the displayed
subalgebra, and on \(x\ne0\) adjoining \(y\) recovers \(v\),
giving the full invariant function field. The hypersurface is
normal by the hypersurface criterion and the Jacobian test, since
its singular locus is the codimension-two plane \(x=u=c=0\).
This proves equality of rings.

Blow up that plane in the ambient affine five-space. In the \(x\)-chart
put \(u=xw,\ c=xz\). The strict transform has equation
\(z^2+xwz+b+w^2a=0\), giving an affine four-space. The symmetric
\(u\)-chart supplies the remaining affine three-space by setting
\(x/u=0\). These charts cover the strict transform since the
exceptional direction \([0:0:1]\) violates the initial equation.
The ambient discrepancy is two and the hypersurface multiplicity
is two, so adjunction makes this a crepant resolution \(Y\).
Its cut gives the path from \([Y]\) to the same spectral point
\(\mathbb{L}^4+\mathbb{L}^3\).

One can also see the attachments in compactly supported
\'etale cohomology. Take a prime \(\ell\ne2\), put
\(T_\ell=\mathbb{Q}_\ell(-1)[-2]\), and work in the derived category of
\(\mathbb{Q}_\ell\)-vector spaces over the algebraically closed point.
Tensor powers with negative exponents use the inverse of \(T_\ell\).
For \(U_N=\mathbb{A}^N\setminus\{0\}\) form
\[
 M_N=\mathrm R\Gamma_c(U_N,\mathbb{Q}_\ell)\otimes T_\ell^{3-N}.
\]
The open inclusion \(U_N\times\mathbb{A}^1\subset U_{N+1}\)
and the affine trace give \(M_N\to M_{N+1}\). The stratum with
first nonzero coordinate \(a+1\) contributes
\(\mathrm R\Gamma_c(\mathbb{G}_m,\mathbb{Q}_\ell)\otimes T_\ell^{2-a}\),
precisely the normalized jump \(2a+1\) term. Localization gives
compatible triangles
\[
 M_N\longrightarrow T_\ell^3\longrightarrow T_\ell^{3-N}
                       \longrightarrow M_N[1]
\]
with identity on the middle terms by the trace normalization.
The third terms have eventually zero cohomology in each fixed
degree, hence \(\operatorname{colim}_N M_N\simeq T_\ell^3\).
Adding \(T_\ell^4\) gives \(\mathrm R\Gamma_c(Y,\mathbb{Q}_\ell)\),
since the two-cell localization triangle splits by degree. This
attachment uses the chosen identification with order strata. The
direct sum of the isolated jump complexes would have unbounded
cohomology.

\section[Additive covers and an uncut mass calculation]{Additive covers and an uncut mass calculation}
\label{sec:additive-covers}

Let \(q=p^r,\ r\geq1\), and let the algebraically closed field
\(k\) contain \(\mathbb F_q\). On \(V=\mathbb A^{2m}\), \(m\geq1\),
let the additive group \(H=\mathbb F_q\) act in pairs of coordinates
by \((s_i,y_i)\mapsto(s_i,y_i+g s_i)\) for \(g\in H\). For \(r>1\)
this gives a noncyclic example. We compute all incidence maps across
the changes of pole order.

\subsection{Parameters and equations}

A torsor on a geometric punctured disk has equation
\[
 z^q-z=f,\qquad f=\sum_{j>0,\ q\nmid j}a_j t^{-j}
\]
with finitely many nonzero \(a_j\). Indeed the sequence with map
\(z\mapsto z^q-z\) on the additive group is exact for the \'etale
topology, with kernel \(H\). The first cohomology of the additive
group on a field vanishes. On positive powers the equation is solved
by the convergent negative sum of the successive \(q\)-powers.
Constants are removed over an algebraically closed field, and a term
of index divisible by \(q\) is replaced by one of index \(j/q\)
by extracting a \(q\)-th root. A nonzero reduced polar sum cannot
be a difference \(z^q-z\) in the Laurent series field, as the top
pole of such a difference is divisible by \(q\). Over perfect
parameter algebras the reduction of the polar part is functorial,
and removal of the constant is a finite \'etale torsor. The residual
translations of \(z\) are retained as the \(H\)-action.

Put \(U_b=\mathbb A^{(q-1)b}\), with the polar coordinates of index
at most \(qb\) and \(q\nmid j\). Include \(U_{b-1}\) by zero on the
new coordinates. Write \(U_b^\circ=U_b\setminus U_{b-1}\) with
\(U_0^\circ=U_0\). On the cover the equivariant coordinates are
\[
              s_i,\qquad y_i=u_i+s_i z
\]
for invariant \(s_i,u_i\in k((t))\), by subtracting \(s_i z\).
For a top pole \(j\), the valuation of \(z\) in every field factor
is \(-j/q\), which is nonintegral. Therefore no cancellation of
negative valuations with \(u_i\) is possible. On \(U_b^\circ\) the
integrality conditions are \(s_i\in t^bk[[t]],\ u_i\in k[[t]]\),
and the determinant valuation is \(mb\). The same statements with
\(b=0\) hold for the trivial cover by using the root zero in one
factor.

Take integers \(N>B\geq0\). In the affine space of all polar
parameters in \(U_B\) and all coefficients \(s_{i,h},u_{i,h}\)
for \(0\le h<N\), impose
\[
              a_j s_{i,h}=0 \qquad(j>qh).
\]
Denote this scheme by \(W_{B,N}\). It uses the common ambient
cutoff \(t^N\) in the invariant coordinates. In particular shifts
of the tuning lattice are still visible.

\begin{theorem}[Incidence and mass]\label{thm:additive-poles}
For nonempty \(I\subseteq\{0,\ldots,B\}\) let
\[
 L_{I,N}=U_{\min I}\times
    (t^{\max I}k[[t]]/t^N)^m\times(k[[t]]/t^N)^m ,
\]
viewing the last two factors as affine spaces. Then
\[
 \mathrm{EKGL}^{\mathrm{desc}}_{c,k}(W_{B,N})
   \simeq\lim_{\varnothing\ne I\subseteq\{0,\ldots,B\}}
                 \mathrm{EKGL}_{c,k}(L_{I,N})
\]
by the actual restriction maps. For \(B\ge2\) this also gives a
pullback with just three terms,
\[
\begin{aligned}
 &\mathrm{EKGL}^{\mathrm{desc}}_{c,k}(W_{B,N})\\
 &\ \simeq\mathrm{EKGL}^{\mathrm{desc}}_{c,k}(W_{B-1,N})
 \mathop{\times}\limits_{
   \mathrm{EKGL}^{\mathrm{desc}}_{c,k}(\mathbb A^{q-1+m}\times W_{B-2,N-1})}
   \mathrm{EKGL}^{\mathrm{desc}}_{c,k}
          (\mathbb A^{q-1+m}\times W_{B-1,N-1}).
\end{aligned}
\]
These equivalences respect truncation in \(N\) and deck translation.
The scalar mass in the convention assigning a representation of
dimension \(2m\) the factor \(\mathbb L^{2m}\) converges exactly for
\(m>q-1\), and in that range equals
\[
                \mathbb L^{2m}
                 \frac{1-\mathbb L^{-m}}{1-\mathbb L^{q-1-m}}.
\]
\end{theorem}

\begin{proof}
The ideal is generated by squarefree monomials and hence is radical.
For any point let \(b\) be the smallest pole bound of its polar
parameter. The equations impose exactly the stated vanishing
through degree \(b-1\). The scheme is therefore the union of
\(L_{\{b\},N}\), and intersections have the displayed coordinate
descriptions.

For clarity, in the colimit of \eqref{eq:descgeom} one can use only
connected smooth probes. Each smooth probe is the finite disjoint
union of its connected components, and its spectrum with compact
support is their direct sum. The left Kan extension from connected
probes has precisely these values, since a map from a connected
probe to a disjoint union chooses a unique component. For a connected
probe into \(W_{B,N}\), the generic point lands in at least one of
the closed coordinate pieces. The whole probe factors through that
piece by integrality and reducedness. The simultaneous factorizations
form the nonempty subsets of the admissible indices, with a largest
subset. Equivalently, in the category of connected probes the union
of the full subcategories factoring through the pieces is computed
by their intersections. Indeed every chain factors through any piece
containing its last object, and its indexing nerve of such choices
is contractible. Taking colimits and applying internal Hom proves
the first formula. This argument uses no resolution of singularities.

Cut the union into the part where the top \(q-1\) polar coordinates
vanish and the part where all \(s_{i,0}=0\). On the latter put
\(s_i=ts'_i,\ u_i=u_{i,0}+tu'_i\). The lowest \(q-1\) polar
coordinates are now free and the remaining indices decrease by
\(q\). The equation is exactly that of \(W_{B-1,N-1}\). On the
intersection the highest block is absent, giving \(W_{B-2,N-1}\).
The same closed-cover argument gives the pullback. Deck translation
acts by \(u'_i\mapsto u'_i+g s'_i\), fixing the free coordinates.
For \(N>B\) adjoining a digit is a product projection on the
whole union and on all intersections. Smooth affine direct image
therefore gives compatible truncations.

Finally, dividing the stratum classes by
\(\mathbb L^{2mN}\) gives \(1\) at \(b=0\) and
\[
   \big(\mathbb L^{(q-1)b}-\mathbb L^{(q-1)(b-1)}\big)
                      \mathbb L^{-mb}
\]
at \(b>0\). Their virtual dimensions tend to minus infinity
precisely as asserted, and the leading class of each nonempty
stratum has the stated dimension by the dimension test used in
Theorem~\ref{thm:weighted}. Summing the resulting geometric series
and restoring the factor \(\mathbb L^{2m}\) proves the formula.
This is a mass calculation. Its identification with a quotient
stringy motive uses the hypotheses of the wild McKay theorem in
\cite{YasudaWild}, in particular the appropriate boundary if there
is divisorial ramification.
\end{proof}

For example \(q=4,m=4\) gives
\(\mathbb L^8+\mathbb L^7+\mathbb L^6+\mathbb L^5\).
In contrast with its four scalar terms, the displayed limit has
a restriction from every pole interval to each intersection.

\section[Dimensions of wild torsor strata]{Bounds on torsor strata and convergence of wild masses}\label{sec:wildbounds}

Continue with \(k,K,H,V\) as in Section~\ref{sec:wildcharts}.
Assume \(\rho\) faithful. Write \(\Delta_H\) for the strong
\(P\)-moduli space of torsors on the punctured disk and
\(\Delta_H(b)\) for the locus \(v(A,V)=b\). We use
\cite[Lemma~4.7, Theorems~8.9 and~9.8]{ToniniYasuda}. The moduli
space is a countable disjoint union of affine varieties, maps induced
by torsor families have locally constructible graphs, and the
function \(v\) is locally constructible. On a finite type source
one uses a finite type surjective refinement representing the
\(P\)-morphism. Hence its image meets just finitely many components
of the target and is constructible there. Dimension estimates for
images and fibers follow by applying the ordinary dimension theorem
to the constructible graph, whose projection to the source has
one-point geometric fibers. We use this also for maps between
constructible pieces and after extending the algebraically closed
ground field.

\subsection{Bounding the discriminant by the tuning function}

Fix a connected image \(G\subseteq H\), a field factor \(L\) with
group \(G\), and put \(m=|G|\). Using \(G\)-torsors with this
marking changes the parameterization by at most finitely many
choices. Write \(\pi\) for a uniformizer and
\(i(g)=\operatorname{ord}_\pi(g\pi-\pi)\) for \(g\ne1\).
Let \(D_{L/K}\) denote the discriminant exponent. We use the
different formula, the tame quotient of inertia and upper numbering
as in \cite[Chapters~III--IV]{SerreFields}.

\begin{lemma}\label{lem:wilddiscriminant}
One has
\[
 D_{L/K}\leq m(m-1)b,\qquad
 D_{L/K}\leq m-1+mh_V
        \sum_{1\ne g\in P_G}\frac{1}{\operatorname{rank}(\rho(g)-1)},
\]
where \(P_G\) is wild inertia and \(h_V\) is defined in
\eqref{eq:wildheight}. Each \(\Delta_H(b)\) is constructible in a
finite type part of \(\Delta_H\).
\end{lemma}
\begin{proof}
For an integral tuning matrix \(U\), one has
\((g(U)-U)U^{-1}=\rho(g)^{-1}-1\). Entries of the first factor
have order at least \(i(g)\) by expansion in \(\pi\), and those
of \(U^{-1}\) have order at least \(-mb\). Faithfulness gives
\(i(g)\leq mb\). For the refinement divide every adapted column
\(w_i\) by \(\pi^{m\lambda_i}\) as in
Proposition~\ref{prop:wildheight}, obtaining \(U_0\). For
\(1\ne g\in P_G\) all entries of \((\rho(g)^{-1}-1)U_0\)
have order at least \(i(g)-1\), since the change of the normalizing
unit \((g\pi/\pi)^{m\lambda_i}\) from one has at least that order.
A constant change of basis therefore makes
\(\operatorname{rank}(\rho(g)-1)\) rows of \(U_0\) divisible by
\(\pi^{i(g)-1}\). Comparing determinants gives
\[
 mh_V\geq\operatorname{rank}(\rho(g)-1)(i(g)-1).
\]
Sum the bounds using \(D_{L/K}=\sum_{g\ne1}i(g)\) and
\(i(g)=1\) off \(P_G\).

We give the finite type argument explicitly. For fixed discriminant
exponent \(D_0\), choose \(M>2D_0+1\). Use a monic degree \(m\)
Eisenstein polynomial \(f\) with coefficients of degree \(<M\)
in \(t\), retaining discriminant order \(D_0\). In the algebra
\(R[[t]][x]/(f)\) over the coefficient chart use polynomial
representatives \(z_g\) in the basis \(1,x,\ldots,x^{m-1}\),
with coefficients modulo \(t^M\). Impose
\[
 f(z_g)=0,\qquad z_h(z_g)=z_{gh},\qquad z_1=x\pmod {t^M}.
\]
Here an automorphism \(g\) substitutes \(z_g\) for \(x\). Require
that the \(z_g\)'s be distinct modulo \(t^{D_0+1}\).
All are finite type conditions, with congruences computed modulo
\(f\). Work over the reduced parameter.

The approximate substitutions are automorphisms modulo \(t^M\).
Thus the determinant of multiplication by \(f'(z_g)\) has order
\(D_0\), as for \(f'(x)\), with leading coefficient a unit.
The adjugate bounds the inverse pole by \(D_0\). Newton correction
for an error in \(t^a\), \(a>2D_0\), changes the approximation
by an element of \(t^{a-D_0}\), preserving the inverse bound,
and puts the error in \(t^{2(a-D_0)}\). The sequence converges to
a root in the prescribed neighborhood modulo \(t^{M-D_0}\).
For uniqueness, two such roots differ by a vector killed by a divided difference
whose matrix differs from multiplication by \(f'(z_g)\) by
\(t^{M-D_0}\) and is invertible after inverting \(t\).
Uniqueness proves composition for the exact substitutions.
On geometric fibers Eisenstein irreducibility and separation give
the marked Galois extension. Over the chart itself the generic
algebra is finite \'etale since its discriminant is a Laurent unit.
The torsor map is an isomorphism as well. Indeed the product of
all conjugate differences squared, using unordered pairs, is the
discriminant up to sign by the factorization of \(f\) into its
translated roots. This factorization holds on geometric parameter
fibers and therefore coefficientwise over the reduced chart.
The differences are thus units after inverting \(t\), so the
Chinese remainder theorem gives the torsor identity.

Conversely every marked field extension supplies these finite data
by truncating a uniformizer equation and its translates. Separation
follows from \(i(g)\leq D_0\) for \(g\ne1\). The original algebra
and the one defined by the polynomial truncation are isomorphic.
Indeed apply the same Newton estimate in the original algebra to
lift its uniformizer to a root of the truncated polynomial. The
root remains a uniformizer and generates the field. The translated
roots agree by uniqueness since the coordinates agree modulo
\(t^{M-D_0}\). This proves coverage on geometric points.
Induction of torsors to \(H\), the finitely many possible images
and the first bound now put \(\Delta_H(b)\) in a finite union of
constructible chart images. Local constructibility finishes the proof.
\end{proof}

\subsection{Counting successive additive parameters}

Let \(P_H\) be a Sylow \(p\)-subgroup of \(H\).
For every connected image write \(G=P_G\rtimes C_e\), where
\(e\) is prime to \(p\). This splitting exists by the coprime
complement theorem. Choose a basis in which \(P_G\) is upper
unitriangular and \(C_e\) is diagonal. Indeed the space of
\(P_G\)-fixed vectors is nonzero for a nonzero representation and
is stable under \(C_e\), so it contains an eigenline. Continue
on the quotient.

Order the strictly upper coordinates \((i,j)\) by increasing
\(j-i\), breaking ties in any fixed order. Within \(P_G\) successively
require that each coordinate be zero, starting with the first.
These are normal subgroups of \(G\). At each step the kernel of
the passage from the new quotient to the preceding one is an
additive subgroup \(C_{ij}\subset k\) of order \(q_{ij}\),
central under \(P_G\) and scaled by a tame character.
These statements follow by multiplying unitriangular matrices,
since every cross term at a given distance involves shorter
distances. Put
\[
 c_G(V)=\max_{1\leq l\leq d}
        \sum_{i<l\leq j}(q_{ij}-1),\qquad
 c(V)=\max_G c_G(V)
\]
over the finitely many possible connected images, with these
choices of bases. A trivial layer has \(q_{ij}=1\).

\begin{theorem}[Dimension bound for arbitrary faithful representations]
\label{thm:wildmassbound}
For \(d\geq1\),
\[
 \dim\Delta_H(b)\leq c(V)b+d(d-1),
 \qquad c(V)\leq |P_H|-1.
\]
For \(V^{\oplus l}\) the mass with weight
\(\mathbb{L}^{ld-lv(A,V)}\) converges for \(l>c(V)\).
The sufficient condition \(l>|P_H|-1\) is sharp as a uniform
bound for groups of a given \(p\)-power order.
\end{theorem}
\begin{proof}
Pass to the tame field \(K_e=k((s))\), \(t=s^e\), with a fixed
identification of the tame quotient. There are only finitely many
choices. The old integral basis remains integral, so the new tuning
number for \(P_G\), measured in \(s\)-order, is at most \(eb\).
Use the invariant coordinate flag to choose an upper triangular
integral tuning matrix with diagonal \(s^{a_1},\ldots,s^{a_d}\).
Indeed at step \(i\) the image of the integral lattice on the
\(i\)-th coordinate is an ideal in \(k[[s]]\), since that coordinate
is invariant on this subspace. Choose a preimage of its generator.
Then \(a_i\geq0\) and \(\sum_i a_i\leq eb\). Fix this finite
profile. It is a constructible condition since the partial sums are
the tuning functions for the coordinate subrepresentations after
tame restriction. One may perform the restriction on the marked
charts of Lemma~\ref{lem:wilddiscriminant} and use the local
constructibility theorem there.

Consider the successive images of this locus in the quotient-torsor
spaces of the coordinate filtration. Fix a geometric fiber over
the preceding quotient and one lift in the image. Use geometric
base points to write torsors as Galois homomorphisms, with a
fixed identification of the preceding quotient. There are only
finitely many choices up to the finite group conjugacies.
For two lifts the difference in the current coordinate is a
crossed cocycle with values in \(C=C_{ij}\). Over \(K_e\) it is
an additive character \(\delta\). Restriction determines the
cohomology class since \(H^1(C_e,C)=0\) by averaging.
Differences by coboundaries give conjugate lifts.

Let \(U,U'\) be the two triangular tuning matrices of full
extensions projecting to these lifts, in a common separable closure,
and put \(Q=(U')^{-1}U\). For \(\sigma\) over \(K_e\), the
transformation formula gives
\[
 \sigma(Q_{ij})-Q_{ij}=s^{a_j-a_i}\delta(\sigma)
\]
after choosing the order of subtraction. Indeed the group
difference has zero entries at all smaller distances, so the
only contributing entry is multiplied by the two diagonal factors.
Triangular inversion gives
\(\operatorname{ord}_s Q_{ij}\geq-\sum_{i\leq h<j}a_h\).
For a column \(h<j\) the inverse has denominator bounded by
\(s^{a_i+\cdots+a_h}\), and the term with \(h=j\) has its factor
\(s^{a_j}\) canceled by the last diagonal entry of \(U\).
Hence \(z=s^{a_i-a_j}Q_{ij}\) has pole at most
\(b_{ij}=\sum_{i<h\leq j}a_h\) and \(\sigma z-z=\delta(\sigma)\).

Write \(q=q_{ij}>1\). The polynomial
\(P_C(X)=\prod_{c\in C}(X-c)\) is separable and additive.
For instance its additivity follows by induction on a flag of
\(\mathbb{F}_p\)-subspaces, adjoining one generator at a time by
composition with \(X^p-\lambda^{p-1}X\).
Thus \(P_C(z)\in K_e\) has pole at most \(qb_{ij}\).
Modulo \(P_C(K_e)\) it has a unique representative supported on
\[
                s^{-h},\quad 1\leq h\leq qb_{ij},\quad q\nmid h.
\]
Use surjectivity on the valuation ring by Hensel lifting and
eliminate successively the largest pole divisible by \(q\).
Uniqueness follows from the pole order of a nonintegral image.
These representatives classify the characters by the additive
exact sequence, or directly by adjoining a root and recording its
translations.

If a tame generator scales \(C\) by \(\beta\), then
\(\beta^{q-1}=1\) by its permutation of \(C\setminus\{0\}\) and
\(P_C(\beta X)=\beta P_C(X)\). Equivariance and uniqueness force
the allowed exponents into one residue class modulo \(e\), with
sign depending on the chosen generator. There are at most
\((q-1)b_{ij}/e+2\) such exponents. Count all terms in that
residue class and subtract the multiples of \(q\), using
\(\gcd(q,e)=1\).

This count bounds the dimension of the geometric fiber. To see
the parameterization explicitly, on this polar affine space adjoin
a root of \(P_C(X)=f\) over \(K_e\). If \(s\mapsto\zeta s\) then
\(f(\zeta s)=\gamma f(s)\) for the prescribed scalar \(\gamma\),
and \(X\mapsto\gamma X\) lifts the tame action. With the
corresponding inverse convention for the action on points this is
the descended torsor under the twisted additive group. Twist the
chosen lift by this family. Concretely take its product with the
lift over the fixed tame field and divide by the opposite diagonal
\(C\)-action, then descend the resulting finite \'etale algebra.
Centrality under \(P_G\) and the matching tame action make this
the usual multiplication of lift cocycles. This finite type family
therefore covers the required differences up to the finite choices
above. A trivial layer contributes zero.

Summing fiber dimensions over the coordinate filtration gives
\[
 \dim\Delta_H(b)\leq
 \max_{G,(a_i)}
 \frac1e\sum_{i<j}(q_{ij}-1)b_{ij}+d(d-1)
 \leq c(V)b+d(d-1).
\]
Finally \(\prod_{i<j}q_{ij}=|P_G|\), so
\(\sum_{i<j}(q_{ij}-1)\leq|P_G|-1\).
Tuning numbers add under direct sum. The virtual dimension of a
weight-\(b\) contribution is bounded by
\(ld+d(d-1)-(l-c(V))b\). The values \(b\) have bounded denominators
and the individual strata are constructible by
Lemma~\ref{lem:wilddiscriminant}. The convergence assertion follows
by \cite[Proposition~5.6]{ToniniYasuda}. For the same reason, after
separating the finitely many fractional parts, the corresponding
chosen finite type representatives give finite sums at every
dimension precision in the spectral construction. This last assertion
uses the representatives and does not identify different purely
inseparable presentations in the original spectrum.
The transvection action of the additive group of order \(q=p^r\)
in Theorem~\ref{thm:additive-poles} has a stratum of dimension
\((q-1)b\) at each positive integer \(b\), proving sharpness.
\end{proof}

\subsection{Permutation and monomial representations}

A different count gives a better criterion for a single
permutation representation. For comparison with the geometry of
permutation quotients see \cite{YasudaPermutation}.

\begin{lemma}\label{lem:wildupper}
Fix the marked upper ramification filtration \(G^u\) of a
connected image \(G\). The dimension of its torsor locus is at most
\[
       (1-1/p)\int_0^\infty\log_p |G^u|\,du+2\log_p|G|.
\]
\end{lemma}
\begin{proof}
A tame group gives finitely many choices. Otherwise write
\(B>0\) for the last upper break and \(P=G^B\).
This last group is elementary abelian and centralized by wild
inertia. Indeed, in lower numbering with last break \(a\), the
coefficient of \(\pi^{a+1}\) in \(g\pi-\pi\) embeds \(P\) in
the additive residue field. Conjugation by a power series with
linear coefficient one preserves this coefficient.
The action therefore factors through the tame quotient of order
\(e\). Quotient by \(P\) carries the upper filtration to its
image by Herbrand's theorem.

Over a fixed quotient torsor choose one lift when possible.
Differences are \(P\)-valued crossed cocycles, classified after
tame restriction by equivariant Artin--Schreier characters with
values in \(P\). Their break is at most \(eB\). Indeed both lifts
vanish on upper groups above \(B\) of the absolute Galois group
and tame restriction multiplies positive upper indices by \(e\)
\cite[Chapter~IV]{SerreFields}. A nonzero reduced Artin--Schreier
polynomial has break equal to its pole \(j\), prime to \(p\).
For a root \(y\) choose integers \(a',b'\) with
\(pa'-jb'=1\) and \(1\leq b'<p\). The uniformizer
\(s^{a'}y^{b'}\) changes under translation by an element of order
\(1+j\) in the extension valuation, giving that break.

The reduced polar coefficients at \(s^{-i}\) lie in
\(P\otimes_{\mathbb{F}_p} k\), with \(1\leq i\leq eB,\ p\nmid i\).
Each coefficient belongs to the eigenspace specified by \(i\bmod e\)
under the tame generator. Each residue class occurs at most
\((1-1/p)B+2\) times, by counting multiples of \(p\) separately.
For \(h=\dim_{\mathbb{F}_p}P\), summing over eigenspaces gives
fiber dimension at most \(h((1-1/p)B+2)\). The vector
Artin--Schreier equations in an \(\mathbb{F}_p\)-basis, with the
tame linear action on the root vector, give the twisting family
as in Theorem~\ref{thm:wildmassbound}. This applies even when the
group extension by \(P\) is nonsplit, since a lift was chosen and
its conjugation action on \(P\) factors through the quotient.
Quotienting subtracts \(h\) from the integrand for
\(0<u\leq B\). Induction proves the inequality. For fixed
filtration the discriminant is fixed by the different formula.
The order conditions on the translates of the uniformizer in
Lemma~\ref{lem:wilddiscriminant} give constructible parameter loci.
\end{proof}

\begin{corollary}\label{cor:wildpermutation}
Suppose \(V\) is a faithful permutation representation of
dimension \(d\geq1\). If \(p=2\), suppose also that the group
contains no transposition. Write \(D_0\) for the discriminant
exponent of the associated degree \(d\) \'etale algebra.
The corresponding mass converges, with contributions at \(D_0\)
of virtual dimension at most
\[
 d+2\log_p |H|-\varepsilon D_0,\qquad
 \varepsilon=
 \begin{cases}
  1/2-1/p,&p>2,\\
  1/(2d),&p=2 .
 \end{cases}
\]
The same estimate holds for a faithful monomial representation,
using the discriminant of the permutation of its coordinate lines
and excluding a wild element inducing a transposition when \(p=2\).
Convergence also holds for a representation containing such a
faithful subquotient.
\end{corollary}
\begin{proof}
For a subgroup \(P\subset G\) set
\(c(P)=d-\#\{\text{orbits of }P\}\).
A transitive orbit \(G/U\) contributes to the tuning matrix the
embedding matrix of an integral basis of \(L^U/K\). Its determinant
squared is the discriminant. Thus in the permutation case
\[
 2v(A,V)=D_0=\int_{-1}^\infty c(G^u)\,du.
\]
For the last equality, let \(G_i\) denote the lower groups.
On \(G/U\) the contribution of \(G_i\) is
\(|G|/|U|-|G||U\cap G_i|/(|U||G_i|)\) by normality.
Multiplying by \(|G_i|/|G|\) and summing over \(i\geq0\) gives
the different of \(L^U/K\) by transitivity of differents.
The change to upper numbering gives the integral.

For an orbit of coordinate lines in the monomial case, the first
coordinate now lies in a specified \(U\)-eigenspace in \(L\).
This is one-dimensional over \(L^U\) by descent. Its integral part
has a generator \(b\) of order \(0\leq\operatorname{ord}_\pi b<|U|\).
The other coordinates are its conjugates up to units. The tuning
contribution increases by \(\operatorname{ord}_\pi b/|U|\),
so \(v(A,V)\geq D_0/2\). The increase is less than \(d\) in total.
Hence bounded \(D_0\) gives bounded tuning and thus bounded
discriminant of the splitting field by Lemma~\ref{lem:wilddiscriminant}.
There are only finitely many lower filtrations for a fixed bound.

Every wild subgroup injects into the permutation group on the lines
because the finite diagonal kernel has order prime to \(p\).
For a \(p\)-group \(P\) with orbit sizes \(p^{a_i}\), the
\(p\)-parts of the factorials give
\(\log_p|P|\leq\sum_i(p^{a_i}-1)/(p-1)=c(P)/(p-1)\).
In characteristic two equality for a nontrivial group would give
a product of Sylow subgroups on its orbits, containing a transposition.
Thus \(\log_2|P|\leq(1-1/d)c(P)\) under the extra hypothesis.
Insert these bounds into Lemma~\ref{lem:wildupper} and subtract
\(v(A,V)\geq D_0/2\). This gives the claimed estimates.

Finally in a short exact sequence of representations the kernel
of the projection of tuning lattices is the tuning lattice of the
subrepresentation. The image is a full sublattice of the quotient
tuning lattice. A basis respecting the kernel makes the evaluation
matrix block triangular, proving superadditivity of \(v\).
For a larger representation the upper bound on virtual dimension
therefore changes by at most the fixed difference of dimensions.
\end{proof}

\section[Wild disks and the Jacobian comparison]{Wild disks and the Jacobian comparison}
\label{sec:wild-lifting}

The precision of a ramified disk will denote the number of retained
digits, so precision \(N\) means reduction modulo \(t^N\).
We first compare two integers on one cover. We then pass to
families on charts and to their measurable completions. In the latter
two assertions the coarse target and the liftable loci must be fixed.
The argument applies to finite-type charts of the untwisting
construction of \cite[\S\S6,10--11]{YasudaWild} with the properties
specified below.

\subsection{Delay of lifting and determinant length}

Use the notation of Section~\ref{sec:wildcharts}, put \(R=k[[t]]\),
\(L=\mathcal O_A\otimes_k V\) and write
\[
 D:L\longrightarrow\prod_{g\in H}L,\qquad x\longmapsto(gx-x)_g .
\]
Then \(\ker D=\Lambda(A,V)\). Let \(c\) be the largest valuation
of a nonzero Smith factor of \(D\), or zero if \(D=0\).

\begin{proposition}\label{prop:wild-delay}
At every precision \(N\ge1\) there is an equality
\[
 \operatorname{im}\big(\ker(D\bmod t^{N+c})\to L/t^NL\big)
     =\Lambda(A,V)/t^N\Lambda(A,V).
\]
It holds after any extension of the residue algebra. The bound \(c\) is the least uniform
nonnegative delay. On the other hand the evaluation
\[
 \alpha:\mathcal O_A\otimes_R\Lambda(A,V)\longrightarrow L
\]
has kernel and cokernel of dimension \(|H|v(A,V)\) after reduction
modulo \(t^N\) for \(N\) large enough. Over the image the reduced map
is a translation torsor of this rank.
\end{proposition}
\begin{proof}
In Smith coordinates an equation \(t^a x=0\bmod t^{N+c}\)
forces vanishing modulo \(t^N\). The free coordinates give exactly
the kernel lattice and this statement is unchanged over any
coefficient algebra. For a shorter delay \(c'<c\), use the coordinate
with \(a=c\), and \(x=t^{N+c'-c}\) for \(N>c\).
For the second assertion \(\alpha\) is injective by generic descent.
Its cokernel \(Q\) has length \(|H|v(A,V)\) by summing the determinant
length over the field factors, with the valuation normalized by
\(\nu(t)=1\). For \(t^N Q=0\) the two spaces in question are
\(Q[t^N]\) and \(Q/t^NQ\), by the exact sequence for reduction.
The claim follows by linear algebra. Proposition~\ref{prop:affine-quotient}
removes this many endomorphism coordinates on the image. In the
first assertion, instead, it is the largest Smith valuation which
controls the necessary extra precision.
\end{proof}

\subsection{A quotient with varying covers}

Let \(H\) act faithfully and linearly on \(V\), and choose generators
of the invariant algebra to write \(\pi:V\to V/H\subset\mathbb A^s\).
On a finite-type family of covers suppose the tuning lattices are
free in chosen frames, specialize to the actual lattices, and
the equations in these frames are defined over the parameter
ring. Assume that the parameters classify distinct geometric
isomorphism classes with their finite \'etale group of deck
automorphisms retained. These hypotheses can also be used after
refining into charts. For a point \(y\) of the cover over a
geometric disk put \(e=\nu I_d(d\pi_y)\), where \(I_d\) denotes the
ideal of maximal minors. Fix finite \(e\), fixed \(v(A,V)\) and
a cylinder of fixed finite level in the tuning coordinates,
invariant under isomorphisms.

\begin{theorem}[Bounded quotient comparison]\label{thm:wild-quotient}
Put \(b=e+v(A,V)\). Then \(b\) is a nonnegative integer. For all
large \(N\), after passing to the free quotient on lower lifts,
the map to the image of the precision-\(N\) quotient jets factors
piecewise as a vector-bundle torsor of rank \(b\) followed by a
finite radicial surjection. The resulting comparison of relative
coefficients uses the affine quotient and the Frobenius telescope,
with rank \(b\) retained.
\end{theorem}
\begin{proof}
Work over an algebraically closed residue extension and in an
algebraic closure of its Laurent series field. For two lifts with
the same image modulo \(t^N\), use the invariant polynomial
\(\prod_{g\in H}(T-\ell(gy))\) for a linear form \(\ell\).
Its coefficients are polynomials in the quotient coordinates.
Evaluation at \(\ell(y')\) and avoidance of finitely many leading
hyperplanes give
\[
                  \sum_{g\in H}\nu(y'-gy)\ge N .
\]
For \(N>|H|e\) some summand is greater than \(e\).
Writing \(r=\nu(y'-gy)>e\), Taylor expansion and the adjugate
of a minor of order \(e\) give
\(e+r\ge\min(N,2r)\), whence \(r\ge N-e\). No two distinct
translates can both satisfy the strict inequality. Indeed apply
the same argument to them with identical images and arbitrarily
large precision. They then coincide, and the stabilizer is trivial
since the injective differential of \(\pi\) at a fixed point forces
the corresponding linear transformation to be the identity.

The unique close match is equivariant for the absolute Galois
group. More explicitly, if the two chosen points describe the
torsors by cocycles \(\rho,\rho'\), uniqueness gives
\(\rho'(\sigma)g=g\rho(\sigma)\) in compatible conventions.
It therefore identifies the covers. In a tuning frame the matrix
of the untwisted map to \(V\) is integral with determinant valuation
\(v(A,V)\). By the chain rule every maximal minor of the map to the
quotient is multiplied by this determinant. The new matrix is
defined over the disk, so its minor order \(b\) is integral. Its
frame adjugate also shows that the two tuning vectors agree modulo
\(t^{N-b}\). The lower deck action is free once \(N-b>e\), by the
same uniqueness applied to a deck transformation.

For \(N>2b\) the last \(b\) digits form a square-zero ideal.
The lifts of the fixed lower vector to a prescribed image form,
when nonempty, a torsor under the kernel of the differential
modulo \(t^b\). Smith form gives dimension \(b\), since the
sum of the exponents is \(b\). For \(N-b\) exceeding the defining
level of all conditions the entire torsor is retained. The linear
equations and a rank stratification give vector bundles and affine
torsors, which descend through the free finite \'etale action.
The incidence of the lower orbit with the target jet now maps
geometrically bijectively to the constructible image. On reduced
finite-type affine pieces this is piecewise finite radicial.
Indeed it is quasi-finite, generically finite after restricting to
dense opens of the image, and universally injective by the geometric
point test. Shrink to make the map finite and repeat on the
complement. Propositions~\ref{prop:affine-quotient} and
\ref{prop:frob-coeff} give exactly the asserted operations.
\end{proof}

\subsection{Purification and the stabilizer of a lower jet}

For a Noetherian \(t\)-adically complete algebra \(A_0\) over a
parameter ring \(R_0\), put \(T=\ker(A_0\to A_0[1/t])\) and
\(B_0=A_0/T\). Suppose \(B_0/t^n\) is \(R_0\)-flat for every \(n\).
Then purification commutes with completed change of parameter.
Indeed \(t^cT=0\) for some \(c\). After tensoring each finite
quotient with an arbitrary \(R_0\)-algebra, the map from the
\(A_0\)-quotient to the \(B_0\)-quotient is surjective with kernel
the image of \(T\) tensored with that algebra. These kernels have
surjective transitions and are killed by \(t^c\). The resulting
limit on the \(B_0\)-side is torsion-free. Before base change the
image of multiplication by \(t\) in \(B_0/t^n\) is isomorphic
to \(B_0/t^{n-1}\), and the cokernel is \(B_0/t\). Flatness
therefore preserves the description of the kernel as the last
digit. Such elements vanish in the limit. This proves the assertion
without perfecting the disk variable.

Here are the precise local hypotheses for the stack calculation.
Work on a bounded chart of the purified untwisting with map \(a\)
to an algebraic-space target. Assume the liftable-jet and correction
hypotheses of \cite[Lemmas 10.12, 10.15, 10.16]{YasudaWild}, with
source and target of the same relative dimension \(d\).
Fix an injective stable cell on geometric arcs up to isomorphism,
with differential order \(e\) on the free lattices and bounds
\(g,g'\) on the orders of the source and target Jacobian ideals.
Use finite-type reduced liftable loci with an \'etale presentation,
in which an automorphism over the lower jet transports a lift
over the same parameter and the same target arc. We require
finite \'etale inertia and finite \'etale neutralizations on the
gerbe strata in use. In particular the target carries no residual
automorphisms. Choose \(L=N-e\) above the defining level with
\[
           L>e+g,\qquad 2L\ge N+g,\qquad N-1\ge2e+g'.
\]

\begin{proposition}\label{prop:wild-stabilizer}
On these charts the stabilizer of the lower jet acts trivially
on its liftable fiber over a fixed target jet. After stratification
the affine translation space has rank \(e\) on the coarse
incidence. The normalized comparison on each chart is obtained
by affine realization, gerbe descent and identification of the
remaining radicial map.
\end{proposition}
\begin{proof}
For a square system of formal functions with determinant order
\(b<\infty\) at an integral solution, no different solution of the
same equations agrees to order \(>b\). Otherwise the least order
\(r\) of the difference would satisfy \(r+b\ge2r\) by Taylor
expansion and the adjugate. On an ambient smooth chart of dimension
\(l\), use \(l-d\) source equations and \(d\) target coordinates.
Some such square minor has order at most \(g+e\). Indeed in Smith
coordinates the equation matrix contributes the product of its
nonzero factors, of order at most \(g\), and the restriction of the
remaining rows to the saturated tangent lattice contributes a minor
of order \(e\). Invertible row and column operations preserve the
ideal generated by these combined minors.

Transport an actual arc over the lower jet by its automorphism
and take the \'etale lift agreeing at precision \(L\). The two arcs
satisfy the same square system because the target is an algebraic
space. The preceding uniqueness identifies them. Uniqueness of
the arrow over the specified lower arrow follows from formal
unramifiedness of the diagonal. Hence every lower automorphism
fixes every liftable point of the fiber.

The correction lemma of \cite[Lemma 10.16]{YasudaWild} corrects
a lift of a target \(N\)-jet to a lift of the actual arc while
preserving its \(L\)-jet. Injectivity therefore fixes the lower
orbit. To compute differences above it, lift temporarily through
precision \(N+g\). Taylor expansion is linear since
\(2L\ge N+g\). In Smith coordinates every nonzero source factor
has order at most \(g\), so those difference coordinates vanish
upon projection to precision \(N\). The liftable-jet description
of \cite[Lemmas 10.12 and 10.15]{YasudaWild} gives all remaining
coordinates in the free tangent lattice tensored with
\(t^L/t^N\). Prescribing the target cuts out the kernel with
summands \(t^{N-e_i}/t^N\), where the \(e_i\) are the target
differential exponents and sum to \(e\).

On affine \'etale charts the calculation is a finite system of
linear equations on the last digits, with images obtained by
projection. Stratify by the ranks of the matrices and their
projections. The kernels and images are then subbundles and the
nonempty solution sets are torsors. Changes of coordinates on the
last digits are affine linear by the square-zero estimate.
Pointwise identity of the inertia action implies identity on the
reduced charts. Descent to the coarse incidence follows on a
neutralization, since a bundle or torsor with trivial inertia
descends there, and then by finite \'etale descent. The lower
orbit with its specified image maps geometrically bijectively
to the target locus, so the last map is piecewise radicial as in
Theorem~\ref{thm:wild-quotient}. Apply
Proposition~\ref{prop:affine-quotient} on affine charts, then
Theorem~\ref{thm:gerbe-descent} and Proposition~\ref{prop:frob-coeff}.
\end{proof}

\subsection{Injective approximation and completion}

Use virtual dimension \(\dim^*\) on a fixed stable chart with
\(dN\) subtracted at precision \(N\). Allow cylinder covers with
dimensions tending to minus infinity, and measure a small error by
an upper bound on the dimensions of the covering cylinders.
Consider cells as above on which injectivity is required only on
a measurable subset \(A\). Assume the coarse relation from a
target jet to lower source orbits is quasi-finite and that the
correction and close-lift statements hold uniformly on the cell.
These conditions retain possible multiple sheets before imposing
injectivity.

\begin{lemma}\label{lem:wild-injective}
If \(a\) is geometrically injective on \(A\), there are injective
cylinders approximating \(A\) with arbitrarily small errors.
\end{lemma}
\begin{proof}
For a cylinder \(D\) at sufficiently high precision form the
incidence of a lower source orbit and an image jet as above.
Its map to the target has finite fibers, and the high source
jets have dimension \(e\) over the incidence. The proof of
Proposition~\ref{prop:wild-stabilizer} only uses injectivity to
make the lower orbit unique over the target, so this dimension
calculation applies before that assertion. The correction lemma
ensures that every target arc with such a jet is attained with
the prescribed lower orbit. Hence
\[
  \dim^* a(D)=\dim^*D-e,\qquad
  \dim^* a^{-1}(D')\le\dim^*D'+e
\]
for target cylinders \(D'\), restricting to the cell. These
estimates apply to covers term by term.

Choose a cylinder \(D\) with \(A\triangle D\) covered in dimension
at most \(-h\). In the target form the constructible locus of jets
with two distinct lower orbits from \(D\), by projecting the
incidence fiber square minus its diagonal. Its inverse cylinder
on the target is contained in \(a(D\setminus A)\). Indeed the
correction gives an actual lift in each orbit for every such target
arc, and at most one lies in \(A\). The two estimates show that
removing its preimage from \(D\) costs at most \(-h\) in dimension.
The remaining cylinder is injective by close-lift uniqueness and
still approximates \(A\) within the stated bound.
\end{proof}

\begin{corollary}[Completed comparison on the given charts]
\label{cor:wild-completed}
Suppose the charts and their common refinements satisfy the preceding
hypotheses and the density is a disjoint union of injective measurable
pieces \(A_i\) of constant weights \(\mathbb L^{w_i}\) with
\(\dim^*A_i+w_i\to-\infty\) off finite sets. The chart comparisons
give an equivalence of the completed marked presentations with
corrected source weight \(\mathbb L^{w_i-e_i}\) when the target
has weight \(\mathbb L^{w_i}\) and \(e_i\) is the differential
order. For two such presentations over a common coarse target,
the relative correction is the difference of their orders.
\end{corollary}
\begin{proof}
Use the precision construction of Section~\ref{sec:measure}, on
these charts with the equivalences of Section~\ref{sec:affine-descent}
also allowed. At a fixed virtual-dimension bound retain only the
finitely many relevant pieces. Apply Lemma~\ref{lem:wild-injective}
with errors below that bound after weighting. Differences on the
target have the required bound by the dimension estimates.
The image of a piece of dimension \(D\) has dimension \(D-e_i\),
giving the sign of the label. Two approximations agree at that
precision after cutting into their intersections and the discarded
errors. For two surviving torsors \(P,Q\to S\) use the double
nerve with terms
\(P^{\times_S(l+1)}\times_S Q^{\times_S(m+1)}\).
Both realizations are augmented to the same base coefficient by
Proposition~\ref{prop:affine-quotient}. For strings of choices take
the corresponding multiple nerve. Perform these realizations on
each atlas term before totalizing finite \'etale descent. Thus no
infinite limit is interchanged with a realization. Common precision
and common refinements compare all finite choices, and the
comparisons pass to the inverse limit.
\end{proof}

For a proper birational stack morphism \(h:\mathcal Y\to\mathcal X\)
to which this chart comparison applies, the relation of the two
orders is \(e_{\mathcal Y}-e_{\mathcal X}
=j_h-s_{\mathcal Y}+s_{\mathcal X}\circ h_\infty\) off the exceptional
null set by \cite[Lemma 11.10]{YasudaWild}. Thus a target label
\(w+s_{\mathcal X}\) gives the source label
\(w\circ h_\infty-j_h+s_{\mathcal Y}\).
These labels record rational shifts. The result does not construct
uncut cochains of the entire stack of ramified covers.

\section[Wild ramification and the Frobenius tower]{Wild ramification and the Frobenius tower of tuning lattices}\label{sec:wild}

In the wild McKay correspondence the contribution of a torsor on the
punctured disk involves the colength of a tuning module
\cite[\S14]{YasudaWild}. We study the effect of replacing \(t\) by
\(s^{p^r}\) on that module. There are two ways to impose integrality.
One can impose it separately on each residue class of exponents of
\(s\), or impose it on their sum. Cancellation can enlarge the second
lattice. The resulting inclusion gives a tower of finite-dimensional
pairs, with a categorical localization sequence at every depth.
The transition on the closed term records the new equations that
vanish identically on the preceding pair.

\subsection{The two integral lattices}

Let \(k\) be algebraically closed of characteristic \(p>0\), let
\(K=k((t))\) and let \(A\) be a finite \'etale \(K\)-algebra whose
spectrum is a torsor under a finite constant group \(H\). Use a left
action of \(H\) on \(A\). Let \(\rho:H\to\operatorname{GL}(V)\)
be a representation over \(k\) of dimension \(d\). Put
\[
 D=(A\otimes_k V)^H,\qquad
 \Lambda=\Lambda(A,V)=(\mathcal{O}_A\otimes_k V)^H,
\]
where \(\mathcal{O}_A\) is the integral closure of \(k[[t]]\) in \(A\).
Equivalently, the tuning module uses equivariant maps from the
coordinate representation \(V^\vee\). Choose a field factor \(L\)
of \(A\) and let \(\Gamma\subset H\) be its stabilizer. Projection
identifies \(D\) with \((L\otimes_k V)^\Gamma\). The extension
\(L/K\) is totally ramified Galois of degree \(m=|\Gamma|\).
Normalize the valuation by \(\nu(t)=1\). For a vector or exterior
vector use the least valuation of its coordinates in a \(k\)-basis.
This is independent of that basis and, on invariants, of the field
factor. Write
\[
 \Lambda^{\geq c}=\{w\in D\mid \nu(w)\geq c\}.
\]
Galois descent identifies \(L\otimes_KD\) with \(L\otimes_k V\).
In particular \(\Lambda\) is a full lattice in the \(d\)-dimensional
space \(D\).

Choose a \(k[[t]]\)-basis \(w_1,\ldots,w_d\) of \(\Lambda\)
adapted to this filtration. More explicitly, filter
\(\Lambda/t\Lambda\) by the images of \(\Lambda^{\geq a/m}\)
for \(0\leq a\leq m\), choose a basis of each successive quotient,
and lift it at that step. Then \(\lambda_i=\nu(w_i)\in[0,1)\) and
\begin{equation}\label{eq:wildorthogonal}
 \nu\left(\sum_i f_i w_i\right)
   =\min_i\bigl(\operatorname{ord}_t f_i+\lambda_i\bigr),
       \qquad f_i\in K .
\end{equation}
Indeed all terms of least order have the same fractional valuation.
Their leading coefficients are independent in the corresponding
successive quotient after dividing by a common power of \(t\).

For the matrix of these columns in \(L\otimes_k V\) set
\begin{equation}\label{eq:wildheight}
 v(A,V)=\nu\bigl(\det(w_1,\ldots,w_d)\bigr),\qquad
 h_V=v(A,V)-\sum_i\lambda_i.
\end{equation}
The first quantity is the length of
\((\mathcal{O}_L\otimes_kV)/\mathcal{O}_L\Lambda\) over
\(\mathcal{O}_L\), divided by \(m\). The filtration determines the
multiset of the \(\lambda_i\), so both quantities are intrinsic.

\begin{proposition}\label{prop:wildheight}
One has \(h_V\geq0\), with equality exactly when the wild inertia
subgroup of \(\Gamma\) acts trivially on \(V\).
\end{proposition}
\begin{proof}
Let \(\pi\) be a uniformizer of \(L\) and put
\(\chi(\gamma)=(\gamma(\pi)/\pi)\bmod \pi\).
The kernel \(P\) of this character is wild inertia. Dividing column
\(i\) by \(\pi^{m\lambda_i}\) gives an integral matrix with determinant
of valuation \(h_V\). If \(h_V=0\), its reductions are a basis of
\(V\). Invariance of the original columns makes each reduction an
eigenvector of character \(\chi^{-m\lambda_i}\), proving the claim
in this direction.

Conversely suppose \(P\) acts trivially. The cyclic group
\(\Gamma/P\) has order \(q=m/|P|\) prime to \(p\). The element
\(\pi_P=\prod_{\gamma\in P}\gamma(\pi)\) is a uniformizer of
\(L^P\) with leading character \(\eta=\chi^{|P|}\), a generator
of the character group of \(\Gamma/P\). Project \(\pi_P\) to its
\(\eta\)-eigenspace by averaging against \(\eta^{-1}\) over
\(\Gamma/P\). The result \(z\) has the same leading term as
\(\pi_P\). For an eigenbasis \(v_i\) of \(V\) with characters
\(\eta^{-a_i}\), \(0\leq a_i<q\), the invariant vectors
\(z^{a_i}v_i\) form an adapted basis. Indeed their coordinates
lie on independent lines and have valuations \(a_i/q\in[0,1)\).
Their determinant has precisely the sum of those valuations.
\end{proof}

For \(r\geq0\) put \(e_r=p^r\), take \(t=s_r^{e_r}\), and write
\(A_{e_r}=A\otimes_K k((s_r))\). The tuning space after extension
is \(D\otimes_K k((s_r))\). Inside it set
\begin{equation}\label{eq:wildsource}
 \begin{aligned}
 Z_r&=\Lambda(A_{e_r},V),\\
 Y_r&=\bigoplus_{b=0}^{e_r-1}s_r^b\Lambda^{\geq-b/e_r}
     =\bigoplus_{i=1}^d k[[s_r]]\,s_r^{-\lfloor e_r\lambda_i\rfloor}w_i .
 \end{aligned}
\end{equation}
The direct sum over \(b\) is over \(k[[t]]\).
For the second equality, the exponent \(j\) of \(s_r^j w_i\) is
allowed precisely when \(j/e_r+\lambda_i\geq0\), by
\eqref{eq:wildorthogonal} applied to each residue block.
Every such block is integral, so \(Y_r\subseteq Z_r\). Define
\[
 Q_r=Z_r/Y_r,\qquad \delta_r=\dim_k Q_r.
\]

Write \(V^{[e]}\) for the representation obtained by raising all
matrix entries of \(\rho\) to the \(e\)-th power in a fixed basis.
Raising elements of \(A_{e_r}\) to the power \(e_r\) identifies it
with \(A\) by a semilinear isomorphism, sending \(s_r\) to \(t\)
and scalars in \(k\) to their \(e_r\)-th powers. In fact
\(k((s_r))^{e_r}=K\) and \(L^{e_r}K=L\) by separability.
The map carries integral elements to integral elements and reflects
integrality. Applied entrywise it takes \(Z_r\) to
\(\Lambda(A,V^{[e_r]})\). Computing the determinant of the image
of the displayed \(Y_r\)-basis therefore gives
\begin{equation}\label{eq:wilddelta}
 \delta_r=e_r h_V+
   \sum_i\bigl(e_r\lambda_i-\lfloor e_r\lambda_i\rfloor\bigr)
      -v(A,V^{[e_r]}).
\end{equation}
For two full lattices over \(k[[t]]\), the difference of the
determinant valuations in the common \(L\)-coordinates is their
relative colength. This accounts for the normalization in this formula.

\subsection{The elementary divisors under Frobenius}

\begin{theorem}\label{thm:wildsmith}
Write
\[
 Q_r\simeq\bigoplus_{i=1}^d k[[s_r]]/(s_r^{\alpha_{i,r}}),
 \qquad 0\leq\alpha_{1,r}\leq\cdots\leq\alpha_{d,r}.
\]
There exist nonnegative rational numbers \(h_i\) and eventually
periodic rational sequences \(c_{i,r}\) such that for all sufficiently
large \(r\)
\[
 \alpha_{i,r}=p^r h_i+c_{i,r},\qquad \sum_i h_i=h_V .
\]
In particular \(\delta_r-p^r h_V\) is eventually periodic.
\end{theorem}

We first isolate the two finiteness arguments in the proof.

\begin{lemma}\label{lem:wildorbit}
For \(x\in k^a\) and a constructible subset \(B\subseteq\mathbb{A}_k^a\),
the truth of \(x^{[p^r]}\in B\) is eventually periodic in \(r\).
\end{lemma}
\begin{proof}
It suffices to test a polynomial equation
\(\sum_{\nu=1}^b c_\nu z_\nu^{p^r}=0\), where \(z_\nu\) are
monomials in the coordinates of \(x\). Let \(F\subset k\) be
finitely generated over \(\mathbb{F}_p\) and contain all \(c_\nu,z_\nu\).
The dimension of the span of the \(c_\nu\) over \(F^{p^r}\) increases
weakly and is bounded by \(b\). Choose a basis among the \(c_\nu\)
when it stabilizes. This remains a basis as the subfields decrease.
Uniqueness forces all expansion coefficients in this basis to lie
in \(\bigcap_r F^{p^r}\), a finite field. Indeed a nonzero element
of the intersection has order divisible by every \(p^r\) at each
prime divisor on a normal projective model of \(F\), hence is a
global unit there. The ring of global functions is finite over
\(\mathbb{F}_p\). In each basis coordinate take the \(p^r\)-th root
of the equation. The coefficients vary periodically by the inverse
Frobenius on this finite field. Finite Boolean combinations preserve
eventual periodicity.
\end{proof}

\begin{lemma}\label{lem:wildjets}
For any \(d\)-dimensional representation \(\rho'\) of \(H\) on
\(k^d\), put \(\Lambda'=(\mathcal{O}_L\otimes_k k^d)^\Gamma\)
with this action. There is an integer \(C\geq0\), independent of
\(\rho'\), such that
\[
 t^C\mathcal{O}_L^d\subseteq\mathcal{O}_L\Lambda'\subseteq\mathcal{O}_L^d.
\]
For invariant \(v\in\bigwedge^j L^d\) with \(0\leq\nu(v)<1\),
the largest \(b\) with \(v\in t^b\bigwedge^j_{k[[t]]}\Lambda'\)
belongs to \([-jC,0]\). Each of its possible values is a constructible
condition on \(\rho'\) and a fixed finite jet of \(v\).
\end{lemma}
\begin{proof}
Take an integral \(K\)-basis \(a_1,\ldots,a_m\) of \(L\), meaning
that each \(a_i\) is integral. Separability makes the matrix
\((\gamma(a_i))_{\gamma,i}\) invertible. Choose \(c_i\in L\) with
\(\sum_i c_i\gamma(a_i)=1\) for \(\gamma=1\) and zero otherwise.
The matrices
\[
 M_i=\sum_{\gamma\in\Gamma}\gamma(a_i)\rho'(\gamma)
\]
have columns in \(\Lambda'\) and \(\sum_i c_iM_i=1\). Choose \(C\)
with \(t^Cc_i\) integral for every \(i\). This proves the inclusions.
Taking exterior powers gives the bound \(jC\). Here membership of an
invariant vector in the extended lattice implies membership in the
original lattice, by writing it in a \(k[[t]]\)-basis of that lattice
and using \(\mathcal{O}_L^\Gamma=k[[t]]\).

Choose \(J>jC\). To test \(b=-a\) with \(0\leq a\leq jC\), test
whether \(t^a v\) belongs to the exterior lattice modulo
\(t^J\mathcal{O}_L^{\binom{d}{j}}\). This detects actual membership
because the error is invariant and lies in the extended lattice.
The reductions of \(\Lambda'\) modulo \(t^J\) are constructible
uniformly in \(\rho'\). Indeed choose \(u\in L\) of trace one and
\(c\geq0\) with \(t^c u\) integral. The operator
\[
 z\longmapsto
  \sum_{\gamma\in\Gamma}\gamma(u)\rho'(\gamma)\gamma(z)
\]
projects onto the invariants. Apply it to integral vectors modulo
\(t^{J+c}\), retain outputs with no negative terms and reduce them
modulo \(t^J\). Every retained vector lifts to an integral invariant,
and every integral invariant occurs by taking itself as input.
These are polynomial operations and linear conditions on finite
\(k\)-spaces, followed by projection. The exterior lattice modulo
\(t^J\) is the \(k\)-span of the wedges of these reductions, since
powers of \(t\) can be absorbed in the first factor. A bounded number
of summands suffices by the dimension of the ambient jet space.
Constructibility follows by elimination of the finitely many
parameters, and taking differences gives the exact order.
\end{proof}

\begin{proof}[Proof of Theorem~\ref{thm:wildsmith}]
Let \(I\subseteq\{1,\ldots,d\}\) have size \(j\), write
\(w_I=\bigwedge_{i\in I}w_i\) in increasing order, and put
\(\eta_I=\nu(w_I)\). With \(e=e_r\), consider
\[
 v_{I,r}=t^{-\lfloor e\eta_I\rfloor}w_I^{[e]}.
\]
It is invariant for the action on \(\bigwedge^j V^{[e]}\), and
\(0\leq\nu(v_{I,r})<1\). Let \(b_{I,r}\) be its order in the
exterior power of \(\Lambda(A,V^{[e]})\) as in
Lemma~\ref{lem:wildjets}. By the determinantal description of the
Smith invariants,
\begin{equation}\label{eq:wildminors}
 \sum_{i=1}^j\alpha_{i,r}
 =
 \min_{|I|=j}
 \left(
 \lfloor e\eta_I\rfloor-\sum_{i\in I}\lfloor e\lambda_i\rfloor+b_{I,r}
 \right).
\end{equation}
Indeed the order of an exterior column in a lattice basis is the
least order of its coordinates, which are precisely the minors on
those columns. The semilinear isomorphism preceding
\eqref{eq:wilddelta} preserves these orders for the two uniformizers.

Write \(t=\pi^m u_0\) with \(u_0\) a unit, and
\(w_I=\pi^\ell z\) with least coordinate order zero in \(\pi\).
Then \(\eta_I=\ell/m\). For \(e\geq mJ\), the reduction of
\(v_{I,r}\) modulo \(\pi^{mJ}\), up to a nonzero scalar in \(k\),
is
\[
 \pi^{e\ell-m\lfloor e\ell/m\rfloor}
 \left(\frac{u_0}{u_0(0)}\right)^{-\lfloor e\ell/m\rfloor}
 z(0)^{[e]},
\]
where evaluation at zero uses \(L=k((\pi))\). The first factor is
eventually periodic. For \(p^q\geq mJ\) every principal unit has
\(p^q\)-th power one modulo \(\pi^{mJ}\). Thus the second factor
depends only on \(e\ell\bmod mp^q\), also eventually periodic.
Orders are unchanged by the discarded scalar. Along each residue
class of a common period, Lemma~\ref{lem:wildorbit} applied to the
coordinates of \(z(0)\) and the matrices of \(\rho\) now shows that
\(b_{I,r}\) is eventually periodic, by Lemma~\ref{lem:wildjets}.

Each expression in the minimum \eqref{eq:wildminors} is consequently
\(p^r\) times a rational slope plus an eventually periodic term.
Only the terms of least slope attain the minimum for all sufficiently
large \(r\). Taking successive differences of these minima proves the
assertion for the individual \(\alpha_{i,r}\), whose nonnegativity
forces nonnegative slopes. For \(j=d\) the unique slope is
\(\eta_{\{1,\ldots,d\}}-\sum_i\lambda_i=h_V\).
\end{proof}

The elementary divisors retain the action of the uniformizer on a
single quotient. For maps between levels we use the given lattice
inclusions, since choices of Smith bases need not commute with them.

\subsection{A recursion with the maps of the pairs}

Under \(s_r\mapsto s_{r+1}^p\), the inclusion \(Z_r\to Z_{r+1}\)
preserves the integral vectors. Moreover
\begin{equation}\label{eq:wildintersection}
 Z_r\cap Y_{r+1}=Y_r .
\end{equation}
In fact, a coefficient of \(s_r^a w_i\) is permitted by the new
source lattice exactly when \(pa\geq-\lfloor pe_r\lambda_i\rfloor\).
For integer \(a\) this is equivalent to
\(a\geq-\lfloor e_r\lambda_i\rfloor\). Consequently the maps
\(Q_r\to Q_{r+1}\) are injective.

For depth \(N\geq0\) define
\[
 T_{r,N}=t^N\Lambda\otimes_{k[[t]]}k[[s_r]],\qquad
 Z_{r,N}=Z_r/T_{r,N},\qquad
 Y_{r,N}=Y_r/T_{r,N}.
\]
We also use the vector spaces as affine \(k\)-schemes. Projection in
\(N\) commutes with inclusion in \(r\). The latter is injective on the
windows since \(Z_r\cap T_{r+1,N}=T_{r,N}\).
Both kinds of arrows have the indicated source subspace as the
inverse image of the target subspace, by \eqref{eq:wildintersection}
and \(T_{r,N}\subseteq Y_r\).

\begin{theorem}[Recursion for the marked windows]\label{thm:wildtower}
The diagram of pairs \((Z_{r,N},Y_{r,N})\), with its maps in both
indices, has a simultaneous presentation
\begin{equation}\label{eq:wildwindows}
 (Z_{r,N},Y_{r,N})\simeq
 \bigl(Y_{r,N}\times Q_r,\ Y_{r,N}\times\{0\}\bigr).
\end{equation}
After finitely many levels in \(r\) it is generated by direct sums,
coordinate projections and coordinate inclusions with finitely many
periodic choices of block sizes as in \eqref{eq:wildblocks} below.
These rules give a diagram of fiber sequences in
\(\operatorname{CatSH}(k)\)
\begin{equation}\label{eq:wildlocal}
 \mathrm{EKGL}_{c,k}(Z_{r,N}\setminus Y_{r,N})
 \longrightarrow
 \mathrm{EKGL}_{c,k}(Z_{r,N})
 \longrightarrow
 \mathrm{EKGL}_{c,k}(Y_{r,N}).
\end{equation}
For the arrow from \(r\) to \(r+1\), put
\(W_r=Q_{r+1}/Q_r\). In the chosen coordinates the closed term uses
the graph pushforward weighted by the complex
\begin{equation}\label{eq:wildexcess}
 \bigoplus_{j=0}^{\dim W_r}\bigwedge^j W_r^\vee[j]
\end{equation}
with zero differential. The depth projections use unweighted graph
pushforward.
\end{theorem}
\begin{proof}
Choose a basis of \(Q_0\) and lift it to \(Z_0\). Extend these bases
successively along the injections of the quotients, retaining the
previous lifts and lifting the new vectors to \(Z_{r+1}\). These
compatible \(k\)-linear sections of \(Z_r\to Q_r\) give
\eqref{eq:wildwindows} simultaneously for all \(N\).

The source coordinates are indexed by
\[
 (i,a),\qquad -\lfloor e_r\lambda_i\rfloor\leq a<Ne_r.
\]
Projection in \(N\) forgets the highest exponents and inclusion in
\(r\) sends \(a\) to \(pa\). The new interval consists of the
exponents \(pa+b\) from the old interval, \(0\leq b<p\), and
\(\lfloor p(e_r\lambda_i-\lfloor e_r\lambda_i\rfloor)\rfloor\)
additional exponents at the lower end. The latter counts are
eventually periodic.

Write \(\Delta_r=\delta_{r+1}-\delta_r\geq0\).
If \(h_V=0\), Theorem~\ref{thm:wildsmith} gives a bounded
nondecreasing sequence of quotient dimensions, so the inclusions
eventually become isomorphisms. If \(h_V>0\), then
\(\Delta_r\to\infty\) and \(\Delta_{r+1}-p\Delta_r\) is eventually
periodic. Choose an integer \(c\geq0\) large enough that
\(\varepsilon_r=\Delta_{r+1}-p\Delta_r+(p-1)c\) is eventually
nonnegative. Starting where these inequalities and \(\Delta_r\geq c\)
hold, identify the new basis vectors at each step by
\begin{equation}\label{eq:wildblocks}
 Q_{r+1}=Q_r\oplus k^c\oplus B_r,\qquad
 B_{r+1}=B_r^{\oplus p}\oplus k^{\varepsilon_r},
 \qquad \dim B_r=\Delta_r-c .
\end{equation}
The equations of dimensions hold by construction, and the first
inclusion retains the old basis. This proves the recursive assertion
for the vector spaces with their two directions of maps.

Apply Proposition~\ref{prop:literalloc} and
Theorem~\ref{thm:framed} to obtain \eqref{eq:wildlocal}. In the open
and ambient terms use the graph transforms of
Corollary~\ref{prop:transforms}. The inclusions are closed immersions
of smooth spaces and the projections are products with affine spaces.
They give admissible transforms, also on the open terms by restriction.
For the depth projections the squares with the closed subspaces are
flat base changes.

For a level inclusion \(f:Z_{r,N}\to Z_{r+1,N}\), choose
\(Q_{r+1}=Q_r\oplus W_r\) by \eqref{eq:wildblocks} or by a basis
extension in the initial levels. The equations of \(Y_{r+1,N}\)
pull back to those of \(Y_{r,N}\) followed by \(\dim W_r\)
zero functions. For the closed embeddings \(i_r,i_{r+1}\) and
the induced \(f_Y\) on the subspaces, the Koszul resolution yields
\[
 \mathrm{L} i_{r+1}^*\,\mathrm{R} f_* P
 \simeq
 \mathrm{R} f_{Y*}
 \left(\mathrm{L} i_r^*P\otimes_k
       \bigoplus_j\bigwedge^j W_r^\vee[j]\right).
\]
This calculation also applies after a product with any smooth
parameter. It identifies the composites of the weighted graph kernels
by convolution in Theorem~\ref{thm:kernels}. For a string of
inclusions, the Koszul complexes for consecutive new coordinate
blocks tensor to the complex of their ordered union. These
identifications are associative and commute with forgetting higher
source exponents in the depth direction. They give the required
coherence of the diagram, including the maps on the open fibers.
\end{proof}

For example, if \(\dim W_r=1\), the weight on the closed term is
\(k\oplus W_r^\vee[1]\). Its Euler characteristic is zero. Its
categorical transform sends a point complex to a nonzero complex
with two cohomology groups. The unweighted pushforward would miss
this attachment. The recursion describes the actual marked windows
before taking any classes. It makes no assertion of ordinary
rationality in a generating variable indexed by \(r\).

\subsection{Moving jumps in a family}

\begin{example}\label{ex:wildjump}
Let \(k\) contain an element \(a\) transcendental over \(\mathbb{F}_p\).
For \(H=(\mathbb{Z}/p)^2\) take the representation
\[
 \rho_a(i,j)=
 \begin{pmatrix}1&i+aj\\0&1\end{pmatrix}.
\]
Over \(b\in\mathbb{A}^1_k\setminus\mathbb{F}_p\) take the torsor \(A_b\)
given by
\[
 y_1^p-y_1=t^{-(p+1)},\qquad
 y_2^p-y_2=b\,t^{-(p+1)}
\]
with translation by \((i,j)\). The two Artin--Schreier classes are
independent over \(\mathbb{F}_p\), since a nonzero linear combination
has pole order \(p+1\), prime to \(p\). We apply the bicyclic tuning
calculation of \cite[Theorem~1.1]{YamamotoWild} along a Frobenius
orbit and include the computation to track where the jumps occur.

At the \(r\)-th twist put \(c=a^{p^r}\) and \(z=y_1+cy_2\). Then
\[
 z^p-z=(1+c^pb)t^{-(p+1)}+(c^p-c)y_2.
\]
The first summand dominates unless \(b=b_r=-a^{-p^{r+1}}\).
At that point \(c^p-c\neq0\) and
\(\nu(y_2)=-(p+1)/p\). Thus
\[
 \nu(z)=
 \begin{cases}
 -(p+1)/p^2,& b=b_r,\\
 -(p+1)/p,& b\neq b_r .
 \end{cases}
\]
The invariant vectors \((1,0)\) and \((-z,1)\) have distinct
fractional valuations. Consequently \((1,0)\) and \(t^v(-z,1)\)
are an adapted integral basis for \(v=\lceil-\nu(z)\rceil\).
The tuning number \(v(A_b,V^{[p^r]})\) equals \(1\) at \(b_r\)
and \(2\) elsewhere.

After deleting \(b_0\), the initial filtration has weights
\(0,1-1/p\) and \(h_V=1+1/p\). Formula~\eqref{eq:wilddelta} gives
for \(r\geq1\)
\[
 \delta_r(b)=p^r+p^{r-1}-2+\mathbf{1}_{\{b_r\}}(b).
\]
The points \(b_r\) are pairwise distinct. A finite partition on which
all these ranks were constant would need a separate part for each
\(b_r\). The equation \(1+bc^p=0\) and the transition \(c\mapsto c^p\)
still describe their entire sequence.
\end{example}

\subsection{A convergence threshold and a dilation equation}

The tower of one torsor gives a summability test for the source
lattices. Choose a \(k[[s_r]]\)-basis of \(Z_r\) at each level,
and rename \(s_r\) as \(u\) in these coordinates. The condition
\(x\in Y_r\) then defines a cylinder on \(\mathbb{A}^d_k\).
Indeed \(u^nZ_r\subseteq Y_r\) for \(n\geq\alpha_{d,r}\).
For \(n\geq\max(1,\alpha_{d,r})\) the defining linear subspace
modulo \(u^n\) has codimension \(\delta_r\). This reads the same
closed condition as the windows of \eqref{eq:wildlocal}, since the
two systems of tails are cofinal in the lattice topology. A basis
change acts by compatible linear automorphisms of the finite jets.

To place the levels in one arc space take \(X=\mathbb{A}^d_k\times
\mathbb{A}^1_k\) and use the last coordinate \(\eta\) to record the
level. For a real number \(\theta\geq0\) set
\[
 \begin{aligned}
 B_r&=\{(x,\eta)\mid x\in Y_r,\ 
              \eta\equiv u^r\bmod u^{r+1}\},\qquad
 B=\coprod_{r\geq0} B_r,\\
 \alpha_\theta|_{B_r}&=-r-1-\lfloor\theta p^r\rfloor .
 \end{aligned}
\]
The summand \(-r-1\) compensates for the \(r+1\) prescribed
coefficients of \(\eta\).

\begin{theorem}[Summability at a fixed torsor]\label{thm:wildthreshold}
The marked Laurent systems for \(\alpha_\theta\), their spectral
sums and their scalar integrals converge exactly when
\(\theta<h_V\). In this range
\[
  \int_B\mathbb{L}^{-\alpha_\theta}\,d\mu_X
   =\sum_{r\geq0}\mathbb{L}^{\lfloor\theta p^r\rfloor-\delta_r}.
\]
In particular the sum of the source volumes at \(\theta=0\)
converges exactly when wild inertia acts nontrivially on \(V\).
\end{theorem}
\begin{proof}
The tail starting at \(r=R\) is contained in the cylinder
\(\eta\equiv0\bmod u^R\), of codimension \(R\). Thus finite partial
unions approximate \(B\) at every precision. The weights are strictly
decreasing in \(r\), so each occupied level is one cylinder. It has
codimension \(\delta_r+r+1\) and volume
\(\mathbb{L}^{-\delta_r-r-1}\) by the linear equations. Its virtual
codimension is
\[
     \delta_r-\lfloor\theta p^r\rfloor
         = p^r(h_V-\theta)+O(1)
\]
by Theorem~\ref{thm:wildsmith}. In particular the sequence remains
bounded at the endpoint. Theorem~\ref{thm:catweighted},
Corollary~\ref{cor:Kmeasurable} and Theorem~\ref{thm:weighted}
give the criterion and formula. The last assertion follows from
Proposition~\ref{prop:wildheight}.
\end{proof}

At any depth \(N\) the open term of \eqref{eq:wildlocal} has
two natural scalar normalizations. Dividing its recovered class by
the class of the source or of the target respectively gives
\[
 \frac{[Z_{r,N}\setminus Y_{r,N}]}{\mathbb{L}^{\dim Y_{r,N}}}
   =\mathbb{L}^{\delta_r}-1,\qquad
 \frac{[Z_{r,N}\setminus Y_{r,N}]}{\mathbb{L}^{\dim Z_{r,N}}}
   =1-\mathbb{L}^{-\delta_r}.
\]
The following distinguishes the recursion of
Theorem~\ref{thm:wildtower} from a linear recurrence in the level.

\begin{proposition}\label{prop:wilddilation}
The two ordinary generating series of these normalized classes in
the level \(r\) are rational over \(\widehat{\mathcal{M}}_k\) exactly
when \(h_V=0\), where rationality means a polynomial quotient with
invertible constant denominator coefficient. In all cases the series
are recovered from finitely many initial terms and a finite list of
dilation equations.
\end{proposition}
\begin{proof}
If \(h_V=0\), the integer sequence \(\delta_r\) is nondecreasing
and bounded, so eventually constant. Otherwise
\(\delta_{r+1}-\delta_r\to+\infty\).
Adding or subtracting the constant sequence reduces rationality to
that of the sequences \(x_r=\mathbb{L}^{\pm\delta_r}\). A polynomial
denominator would give
\[
        x_r+a_1x_{r-1}+\cdots+a_mx_{r-m}=0
\]
for large \(r\), with \(a_m\ne0\) if \(m>0\). The completion is
nonzero by Lemma~\ref{lem:topdim} applied to a point, and all \(x_r\)
are units, so \(m>0\). For the positive exponent divide by \(x_r\)
and pass to the limit in the dimension filtration. All ratios with
earlier indices tend to zero, giving \(1=0\). For the negative
exponent divide by \(x_{r-m}\). The ratios with later indices tend
to zero, giving \(a_m=0\).

Choose a period \(q\) of \(\delta_r-p^r h_V\) from level \(r_0\)
onwards, and put \(P=p^q\). For \(r_0\leq j<r_0+q\) let
\(b_j=\delta_{j+q}-P\delta_j\). Then
\(\delta_{j+(n+1)q}=P\delta_{j+nq}+b_j\). With an independent
Laurent variable \(X_0\) define
\[
 D_j(X_0,T)=\sum_{n\geq0}X_0^{\delta_{j+nq}}T^n,\qquad
 D_j(X_0,T)=X_0^{\delta_j}+T X_0^{b_j}D_j(X_0^P,T).
\]
The second equality follows by separating the first term. Replace
\(T\) by \(T^q\), multiply by \(T^j\) and sum over \(j\) to obtain
the tail of the level series. Substitution of \(\mathbb{L}\) or
\(\mathbb{L}^{-1}\) for \(X_0\) and the constant sequence correction
give the two stated series. This argument requires no power
operation on the completed coefficient ring.
\end{proof}

\subsection{Tame base change and detection on categorical towers}

Let \(e\geq1\) be prime to \(p\), \(s^e=t\).
Write \(A_e=A\otimes_K k((s))\) with valuations on \(A_e\)
normalized by \(\nu(t)=1\) for the thresholds and by
\(\operatorname{ord}_s(s)=1\) for the tuning number.

\begin{proposition}\label{prop:wildtame}
On actual torsor charts the tame substitution gives
\[
 \Lambda(A_e,V)=\bigoplus_{j=0}^{e-1}s^j\Lambda^{\geq-j/e}
\]
on geometric fibers. For a common pair of windows \(T\subset L\)
covering these finitely many thresholds as in
Theorem~\ref{thm:tracewindows}, write \(W_T^{\geq c}\) for the
reduced threshold locus. There is an isomorphism
\[
 W_{\oplus_j s^jT}(A_e,V)
   \simeq\left(\prod_{j=0}^{e-1}W_T^{\geq-j/e}(A,V)\right)_{\mathrm{red}}
\]
with product over the parameter. The induced equivalences on
\(\mathrm{EKGL}^{\mathrm{pair}}_{c,S}\) respect the depth projections
and successive tame substitutions. On a geometric torsor,
\begin{equation}\label{eq:wildtame}
 v(A_e,V)=e\,v(A,V)-\sum_i\lfloor e\lambda_i\rfloor
         =e h_V+\sum_i(e\lambda_i-\lfloor e\lambda_i\rfloor).
\end{equation}
\end{proposition}
\begin{proof}
Scaling \(s\) by an \(e\)-th root of unity preserves the integral
closure. The projector onto the \(j\)-th summand is the average
of these operators weighted by the inverse \(j\)-th character.
It preserves integrality since \(e\) is a unit. On an element
\(s^j w\) the condition is precisely \(\nu(w)\geq-j/e\).
This proves the lattice formula. The direct sum of the block maps
identifies the ambient bundles, and equality of geometric points
gives the stated isomorphism of reduced subschemes.
For \(s=z^f\), two successive decompositions have indices
\(fj+i\), \(0\leq i<f\), and thresholds
\(-j/e-i/(ef)\). This agrees with the single decomposition
for \(ef\). The same identities hold for the projections of
windows. We take cochains after forming the geometric product.
Finally \eqref{eq:wildorthogonal} gives the basis
\(s^{-\lfloor e\lambda_i\rfloor}w_i\), proving
\eqref{eq:wildtame} by determinants.
\end{proof}

Thus \(h_V=\lim_{e\to\infty,\,(e,p)=1}v(A_e,V)/e\).
For permutation representations the formula for the discriminant
in Corollary~\ref{cor:wildpermutation} gives
\(2h_V=\operatorname{Sw}(V)\), where the Swan conductor is the
positive-upper-numbering integral of the orbit codimension.
Indeed tame restriction multiplies the positive upper indices by
\(e\), and the contribution in \([-1,0]\) is bounded by \(d\).
The \(\lambda_i\) themselves are read off from differences of
the dimensions of successive marked threshold loci between zero
and one, by \eqref{eq:wildorthogonal}.

\begin{corollary}\label{cor:wilddetector}
Wild inertia acts trivially on \(V\) if and only if for every
\(r\) the map
\[
 \lim_N\mathrm{EKGL}_{c,k}(Z_{r,N})\longrightarrow
 \lim_N\mathrm{EKGL}_{c,k}(Y_{r,N})
\]
is an equivalence. In this case all the individual window maps
are equivalences. For faithful \(V\) this tests tameness of the torsor.
\end{corollary}
\begin{proof}
In the tame-action case the basis in Proposition~\ref{prop:wildheight}
consists of multiples of independent constant vectors. This still
prevents cancellation after every purely inseparable substitution.
Applying the integral condition to each coordinate gives \(Z_r=Y_r\).
Otherwise \(h_V>0\), so \(\delta_r>0\) for all sufficiently large
\(r\). Choose a vector of \(Z_r\setminus Y_r\). Its reductions stay
in the open term of \eqref{eq:wildlocal} since \(T_{r,N}\subseteq Y_r\).
Their point complexes give compatible sections under all depth
projections. This section of the inverse limit is nonzero by
evaluation at any depth. Limits preserve fibers, so the indicated
map has nonzero fiber.
\end{proof}

For the two-dimensional transvection and \(y^p-y=t^{-j}\),
\(p\nmid j>0\), the weights are \(0\) and
\(\lceil j/p\rceil-j/p\). The representation is defined over
\(\mathbb{F}_p\), so \eqref{eq:wilddelta} gives
\(\delta_r=p^{r-1}j-\lceil j/p\rceil\) for \(r\geq1\).
For \(p=2,j=1\) these lengths start with \(0,1,3,7\).
The first Frobenius test alone misses this wild torsor.

While the normalized class series in Proposition~\ref{prop:wilddilation}
can fail rationality, the length series
\(\sum_{r\geq0}\delta_r T^r\) is rational with denominator dividing
\((1-pT)(1-T^q)\) by Theorem~\ref{thm:wildsmith}, where \(q\)
is an eventual period of the correction. The two summations here
are over the substitution degrees of a fixed torsor. The sum in
Theorem~\ref{thm:wildmassbound} instead ranges over varying torsors.

\section[Frobenius in families with varying lattice ranks]{Frobenius in families with varying lattice ranks}
\label{sec:frobfamilies}

A single choice of ranks for the full tower can fail even on a parameter
curve, as in Example~\ref{ex:wildjump}. We give a recursion on equations
that keeps the entire parameter scheme. At any fixed depth the recursion
uses one polynomial map for integrality and a finite list of equations
for the source lattice. The number of copies of the map changes with
the Frobenius level. We then use graph kernels and
Section~\ref{sec:relmodules} to construct the cochain diagram, including
the maps on the closed terms.

\subsection{Uniform bounds in an arbitrary frame}

Let \(S=\operatorname{Spec}R\) be reduced of finite type over the field
\(k\) of Section~\ref{sec:wild}. Write \(K_R=R((t))\). Let \(A\)
be a finite \'etale \(K_R\)-algebra defining an \(H\)-torsor, with
\(n=|H|\). Fix the representation \(V\) of dimension \(d\) and put
\(D=(A\otimes_k V)^H\). Descent along the torsor gives a projective
\(K_R\)-module \(D\) of rank \(d\) and identifies \(A\otimes_{K_R}D\)
with \(A^d\) in a basis of \(V\). The formation of \(D\) commutes with
base change by this descent description.

For now choose a \(K_R\)-basis of \(D\), giving a matrix of columns
\(w:K_R^d\to A^d\). It need not be an integral or adapted basis.
The calculation will require only a splitting
\[
     A^d\xrightarrow{\ \iota\ }K_R^h
            \xrightarrow{\ q\ }A^d,\qquad q\iota=1 ,
\]
which exists by projectivity. When \(H\) is a \(p\)-group,
\(D\) always has a basis over this affine parameter. Indeed a
representation in characteristic \(p\) has a filtration with trivial
one-dimensional quotients. To see this, a central element of order \(p\)
has nonzero fixed space on any nonzero representation. Induction
on the quotient group yields a fixed vector there, and one iterates on
the quotient representation. Torsor descent carries such a filtration
to one with free rank-one quotients, and each extension splits over
\(K_R\).

At a geometric point with residue field \(\Omega\) use the map
\(K_R\to\Omega((t))\) taken coefficient by coefficient. All valuations
are normalized by \(\nu(t)=1\), taking the minimum over the field factors
and vector coordinates. Put \(e=e_r=p^r\) and \(s=s_r\), so \(s^e=t\).
For \(c,N\geq0\) use the affine space of \(d\)-vector Laurent polynomials
\[
 x(s)=\sum_{b=0}^{e-1}s^b X_b(t),\qquad
 X_b(t)=\sum_{\ell=-c}^{N-1}x_{b,\ell}t^\ell .
\]
The ambient scheme of these coordinates is denoted by \(W_{r,N}\).
The conditions on geometric points are
\begin{equation}\label{eq:tunedconditions}
 \begin{aligned}
 Z_{r,N}:\ &\nu(w x(s))\geq0,\\
 Y_{r,N}:\ &\nu(w X_b(t))\geq-b/e\quad(0\leq b<e).
 \end{aligned}
\end{equation}
The second implies the first by the valuation inequality.

\begin{lemma}\label{lem:framebounds}
There are \(c,N_0\) independent of the geometric point and \(r\)
such that for all \(N\geq N_0\), \eqref{eq:tunedconditions} describes
the quotients of the two lattices in \eqref{eq:wildsource} by the
common tail \(w(t^N\Omega[[s]]^d)\). These tails are cofinal with the
tails in any integral lattice basis at a fixed geometric point.
\end{lemma}
\begin{proof}
Each fixed element of \(A\) becomes integral in every geometric fiber
after multiplication by a common power of \(t\). This follows by
clearing the poles of its monic characteristic polynomial for
multiplication on \(A\). The same bound works under \(t=s^e\) in
the indicated normalization. Apply this first to the entries of \(w\)
to find \(N_0\). The map \(w\) admits a \(K_R\)-linear left inverse,
by the isomorphism after tensoring with \(A\) and a \(K_R\)-linear
retraction \(A\to K_R\) of the unit. Such a retraction exists since
the unit is nonzero on every residue fiber and \(A\) is finite
projective. By the perfect trace pairing, each coordinate of the left
inverse is a sum of traces against finitely many elements of \(A\).
Clear their poles as above. Traces of integral elements are integral,
so integrality of \(w x(s)\) bounds each exponent of \(x(s)\) below
by \(-ec\) for a uniform \(c\). Finally any two bases over
\(\Omega((t))\) differ by a matrix and inverse with finite pole orders.
These give both inclusions of tails after increasing the depths.
\end{proof}

\subsection{One polynomial map for all Frobenius levels}

To avoid changing the representation in the recursion, we first compute
integrality in the ambient algebra \(A^d\). In its chosen free
presentation there is a Laurent matrix \(M(t)\) satisfying
\[
              \iota((qv)^{[p]})=M(t)v^{[p]}.
\]
Here the power on the left is taken in each copy of \(A\).
The columns of \(M\) are obtained by applying the left hand operation
to the standard basis. Choose \(b_0\geq0\) bounding the poles of \(M\).
For the fixed depth \(N_0\) choose integers \(C,J\geq0\) with the
following properties.
\begin{enumerate}
\item If \(z\in A^d\) in a geometric fiber after \(t=s^e\) is integral,
then \(\iota(z)\) has exponents at least \(-eC\). Also
\(\iota w x(s)\) has this bound for every \(x(s)\in W_{r,N_0}\).
\item The image under \(q\) of the tail \(t^J\Omega[[s]]^h\)
is integral and \((p-1)J\geq b_0\).
\end{enumerate}
These choices follow from the trace and characteristic polynomial
bounds in Lemma~\ref{lem:framebounds}, applied also to \(\iota,q\).
Let \(W\) denote the affine space of \(h\)-vector polynomials with
exponents in \([-C,J)\) in \(t\). Let \(I_r\subset W^e\) be the
reduced integrality locus
\[
        \nu\left(q\left(\sum_{b=0}^{e-1}s^b X_b(t)\right)\right)
             \geq0 .
\]
Here and below powers of an affine space over \(S\) use products
over \(S\). For \(r=0\) take the characteristic polynomial of
multiplication by each component of \(qX_0(t)\) on \(A\).
Vanishing of the negative Laurent coefficients of its coefficients
is equivalent to integrality. Only finitely many polynomial equations
over \(R\) occur. Their reduced zero locus is \(I_0\).

Define \(\Phi:W^p\to W_{\mathrm{low}}\times W\), where
\(W_{\mathrm{low}}\) records exponents in \([-pC-b_0,-C)\), by
\begin{equation}\label{eq:familyphi}
 \Phi(X_0,\ldots,X_{p-1})=
 M(t)\sum_{i=0}^{p-1}\sum_{\ell=-C}^{J-1}
                    x_{i,\ell}^{[p]}t^{p\ell+i}\pmod {t^J},
 \qquad X_i=\sum_\ell x_{i,\ell}t^\ell .
\end{equation}
Only terms of \(M(t)\) of exponent \(<J+pC\) enter this polynomial.

\begin{theorem}[Recursion with moving rank loci]\label{thm:familyphi}
For the transition from \(e\) to \(pe\), group the input blocks by
\((b,b+e,\ldots,b+(p-1)e)\), \(0\leq b<e\). Permute the outputs
to put the low terms first. With these conventions
\begin{equation}\label{eq:integralrecursion}
 I_{r+1}=
 \left((\Phi^{\times e})^{-1}
        \bigl(\{0\}^{e}\times I_r\bigr)\right)_{\mathrm{red}} .
\end{equation}
The target \(Z_{r,N_0}\) is the reduced inverse image of \(I_r\)
by the blockwise map \(X_b\mapsto\iota w X_b\bmod t^J\).
The source \(Y_{r,N_0}\) is a reduced product of blocks chosen by a
finite rule. Both are closed subschemes of \(W_{r,N_0}\). For
\(N\geq N_0\) their defining equations may be pulled back by the
coordinate projection to depth \(N_0\).
\end{theorem}
\begin{proof}
Let \(s'=s_{r+1}\), so \((s')^p=s\). For input \(v\) at the next
level, \(z=qv\) is integral exactly when \(z^{[p]}\) is integral.
The latter lies in the preceding algebra. In \(\iota(z^{[p]})\)
the block \(b+ie\) contributes \(s^bt^i M(t)\sum_\ell
x_{b+ie,\ell}^{[p]}t^{p\ell}\). This gives \eqref{eq:familyphi}.
Integrality forces the low coordinates to vanish by the bound on
\(\iota\). Once they vanish, terms of order at least \(J\) in each
output block can be discarded since their images under \(q\) are
integral. Changes in the input above the cutoff have output order
at least \(pJ-b_0\geq J\). This proves \eqref{eq:integralrecursion}
on geometric points and hence on reduced schemes. The same cutoff
argument and \(q\iota=1\) give the target formula.

For the source the valuations of the field factors lie in
\(\frac1n\mathbb{Z}\), since the factor degrees divide \(n\). Put
\(a=\lfloor nb/e\rfloor\). The block condition is
\(\nu(wX_b)\geq-a/n\). For each component take the characteristic
polynomial of multiplication, say
\(T^n+c_1T^{n-1}+\cdots+c_n\). The condition is equivalent to
\[
             \operatorname{ord}_t c_j\geq-ja/n
                  \qquad(1\leq j\leq n).
\]
Indeed the coefficients are elementary symmetric functions of the
roots. Conversely a root of valuation below the threshold would give
a unique term of least valuation in the monic equation. This gives
one fixed tuple of polynomial equations for each \(0\leq a<n\).
Every tuple vanishes at the zero vector.

Here is a finite rule assigning the tuples to the blocks. Start at
the first \(e\geq n\), storing
\[
       (a,d_0)=\bigl(\lfloor nb/e\rfloor,\,
                    \min(n,(a+1)e-nb)\bigr).
\]
For the child \(pb+i\), \(0\leq i<p\), put \(v=pd_0-ni\).
Its state is
\[
  \begin{cases}
    (a,\min(n,v)),&v>0,\\
    (a+1,n),&v\leq0.
  \end{cases}
\]
Before capping, the distance to the old threshold changes by the
displayed formula for \(v\). A distance at least \(n\) stays at
least \(n\). If the threshold is crossed, the distance to the next
one is \(pe+v\geq n\), which proves the rule. The finitely many
earlier levels use the original floor formula. The assertion on
depths follows from Lemma~\ref{lem:framebounds}, since the tail
satisfies both conditions.
\end{proof}

\subsection{The diagram of categorical defects}

Let \(G_{r,N}\) be the ordered list of the source equations in the
proof, pulled up from depth \(N_0\). Write \(Z_{r,N}\) and \(Y_{r,N}\)
for the reduced schemes of Theorem~\ref{thm:familyphi}. Each is
formed over the full parameter scheme. A geometric fiber of either
may require a further reduction to recover the corresponding vector
space of Section~\ref{sec:wild}.

\begin{corollary}\label{cor:familydefects}
In \(\operatorname{CatSH}(S)\) the fiber sequences
\begin{equation}\label{eq:familydefects}
\begin{aligned}
 \mathrm{EKGL}^{\mathrm{rel}}_{c,S}(Z_{r,N}\setminus Y_{r,N})
 &\longrightarrow \mathrm{EKGL}^{\mathrm{rel}}_{c,S}(Z_{r,N})\\
 &\longrightarrow
  \mathrm{EKGL}^{\mathrm{rel}}_{c,S}
       \bigl(Z^{\mathrm{der}}_{Z_{r,N}}(G_{r,N})\bigr)
\end{aligned}
\end{equation}
form a diagram covariant in \(r\) and contravariant in \(N\).
It is determined by the initial polynomial equations, the fixed
maps in \eqref{eq:familyphi} and Theorem~\ref{thm:familyphi}, and
the graph and limit constructions of Section~\ref{sec:relmodules}.
The trivialized unit fiber of the trace on the first term represents
the open defect on smooth tests.
\end{corollary}
\begin{proof}
Composition of graph kernels gives the substitution in
\eqref{eq:integralrecursion}. One can keep the full lists of substituted
equations through the iteration and take the radical only when forming
the final diagram of Lemma~\ref{lem:radicalgraph}. Indeed reduction
after any intermediate inverse image leaves the common geometric
zero set unchanged. The lemma gives the full polynomial diagram of
\(Z_{r,N}\), including direct images for ambient maps preserving the
conditions. Proposition~\ref{prop:relrestriction} now gives
\eqref{eq:familydefects}.

Under \(s_r\mapsto s_{r+1}^p\) the old block \(b\) occupies position
\(pb\) and all other blocks are zero. The order condition on the
sum is preserved and reflected by extension of valued fields.
The block at \(pb\) receives exactly the old list of equations
since \(\lfloor npb/(pe)\rfloor=\lfloor nb/e\rfloor\).
Thus the pullback of the new source equations is, after permutation,
\((G_{r,N},0,\ldots,0)\). This literal identity of lists gives the
free Koszul extension of Proposition~\ref{prop:relrestriction} on the
last term. Projection in depth leaves the lists unchanged. The block
inclusions commute with the projections and the induced comparisons
compose by the same proposition. The unit fiber assertion follows
there as well.
\end{proof}

The derived closed term in \eqref{eq:familydefects} remembers the
chosen equations. Even on a stratum of constant rank the characteristic
polynomial equations may be redundant. The open subobject depends
only on the closed subset they define. Over a fixed geometric point,
constructing the sequence anew for the reduced lattice pair and a
system of independent linear equations gives the ordinary smooth
localization sequence of Section~\ref{sec:wild}. No commutation of
pullback with the limit in \eqref{eq:relperfect} is required.

\begin{proposition}[Independence of the frame at infinite depth]
\label{prop:frameindependence}
For each \(r\) the inverse limits in \(N\) of the open and ambient
terms in \eqref{eq:familydefects}, with their map, are independent
of the chosen Laurent basis. These identifications commute with
the inclusions in \(r\). Even when \(D\) is projective, a single
finite stratification of \(S\) by reduced affine schemes suffices
to choose such bases, independently of \(r\).
\end{proposition}
\begin{proof}
Index all frame and depth choices \((w,N)\) together, restricting
each frame to its permitted depths. For \(w'=wP(t)\) allow a
transition from \((w',N')\) to \((w,N)\) if \(N'\geq N\) and
\(t^{N'-N}P(t)\) has integral entries in \(R[[t]]\). These conditions
compose and any finite family has a common refinement using any one
fixed frame at sufficiently large depth. Each fixed-frame tower
therefore computes the same limits over this cofiltered preorder.

Indeed the transition on windows multiplies by \(P(t)\) and truncates
at the target depth. On the integral locus the omitted terms below
the target lower bound vanish by Lemma~\ref{lem:framebounds}. The
source tail maps into the target tail, so the map preserves and
reflects the blockwise condition on this locus. The polynomial maps
on the reduced integral schemes compose and commute with substitution
\(s_r=s_{r+1}^p\), as can be checked on geometric points. For relative
cochains use affine direct image. It carries the open subobject into
the next open subobject since the support of a module finite over
the parameter maps onto the support of its restriction of scalars.
This equality follows by localizing its cohomology, whose support is
finite over the parameter. The monomorphisms of
Proposition~\ref{prop:relrestriction} give compatibility of the open
maps with composition.

Finally on any integral affine piece write \(D\) as the image of an
idempotent Laurent matrix. Over the Laurent series field of the
generic point, choose a nonzero minor of size \(d\). Its leading
coefficient becomes invertible on a dense principal open, where the
minor is then a Laurent unit. The corresponding columns form a
basis there, by projectivity and the rank. Taking disjoint dense affine
opens of the irreducible components and continuing on the reduced
complement gives the finite stratification. It trivializes the
ambient module and imposes no constancy on the ranks in
Example~\ref{ex:wildjump}.
\end{proof}

\begin{remark}[When the invariant module has no chosen basis]
One can still give a presentation on geometric points over \(S\).
Choose a splitting \(D\xrightarrow{j}K_R^l\xrightarrow{v}D\)
with \(vj=1\). Use free Laurent coordinates \(x\) and test \(vx\)
for integrality and blockwise integrality by the preceding formulas,
with \(w\) replaced by the composite of \(v\) with \(D\to A^d\).
Use a lower bound \(-ec\) for \(j\) of integral elements and take
the upper cutoff \(e(N+B)\), where \(B\) bounds the poles of \(jv\)
and the depth \(N\) is sufficiently large. Identify two retained
vectors when \(jv(x-x')=0\bmod t^N\). This is a finite system of
linear equations. The quotient on geometric points is the pair modulo
the common tail \(D_{\Omega((s))}\cap t^N\Omega[[s]]^l\) in the
embedding \(j\). Indeed every integral vector has a representative
by truncating its image under \(j\), and the discarded part maps
under \(jv\) into \(t^N\Omega[[s]]^l\). That tail is blockwise
integral by the pole bounds for \(v\). The same argument works for
the source. This describes an affine scheme of representatives and
a relation, without asserting the existence of an affine quotient
of constant rank over \(S\).
\end{remark}

\clearpage
\addtocontents{toc}{\protect\clearpage}
\addtocontents{toc}{\protect\par\protect\addvspace{7pt}\protect\noindent{\protect\textbf{E\quad Arithmetic integration and harmonic analysis}}\protect\par\protect\nobreak\protect\vspace{2pt}}
\markboth{Arithmetic and harmonic analysis}{}
\noindent{\bfseries\large E\qquad Arithmetic integration and harmonic analysis}\par
\smallskip\noindent We first compare integrals over two discrete
valuation rings with the same residue field. When this field is
finite, we can also count points over its extensions and study
Fourier transforms before choosing an additive character.

\section{Transfer by angular components}\label{sec:green-applications}

Let \(f_1,\ldots,f_s\in\mathbb Z[x_1,\ldots,x_d]\) be nonzero.
Over \(\mathbb Q\) resolve the divisor of their product by
smooth blowups supported over it \cite{W}. Include the exceptional
divisors. After inverting a single integer the sequence of blowups,
smooth charts, relative strict normal crossings, unit factors and
the isomorphism away from the product all spread out. Indeed the
data and their equations have finite presentation, and the loci
where the required smoothness, incidence or invertibility fails
have constructible images missing the generic point of
\(\operatorname{Spec}\mathbb Z\). Shrink the base to avoid them.
Write \(h\) for this common resolution.

Take two complete discrete valuation rings with the same perfect
residue field \(k\) of positive characteristic in this open base,
one of equal and the other of mixed characteristic. Choose a
uniformizer in each. Impose finite orders \(m_j\ge0\) and a
constructible condition \(D\subset\mathbb G_{m,k}^s\) on the tuple
of angular components \(\overline{\pi^{-m_j}f_j}\). On a stratum
\(S\) of the common special fiber with active divisors indexed by
\(J\), choose adapted coordinates \(z_i\). Write
\[
 f_j\circ h=u_j\prod_{i\in J}z_i^{N_{ij}},\qquad
 \det dh=u\prod_{i\in J}z_i^{\nu_i-1}.
\]
For \(a_i>0\) put
\[
 U_{S,a}=\left\{(s,b_i)\in S\times\mathbb G_m^J:
      \left(\bar u_j(s)\prod_{i\in J} b_i^{N_{ij}}\right)_j
                 \in D\right\}.
\]
Globally the \(b_i\) are nonzero vectors in the normal lines.
Changes of local equations rescale these vectors and the units
by compensating factors. We include the empty active set, with
empty sums zero.

\begin{theorem}[Transfer for resolved angular integrals]\label{thm:green-angular}
For both rings the resolved integrals have a common normalized
presentation on affine pieces of \(U_{S,a}\). It consists of the
same categorical cochains
\(\mathrm{EKGL}^{\mathrm{perf}}_{c,k}(U)\) for each such piece \(U\),
with marks
\[
 m_j=\sum_{i\in J}N_{ij}a_i,\qquad
 \sum_{i\in J}(\nu_i-1)a_i,\qquad
 d+\sum_{i\in J}\nu_i a_i
\]
for the orders, Jacobian and final normalization, respectively.
The comparison respects refinements of the angular partition
and restriction of the angular condition. The common scalar volume is
\[
   \sum_{S,a}[U_{S,a}]\mathbb L^{-d-\sum_{i\in J}\nu_i a_i}
       \quad\text{in }\mathcal M_k^{\mathrm{mod}} .
\]
\end{theorem}
\begin{proof}
Every active divisor occurs in the product, so the displayed
equations bound all \(a_i\). A disk with the prescribed orders has
generic point in the isomorphism locus. Properness supplies its
unique lift. On the resolution use
\(b_i=\overline{\pi^{-a_i}z_i}\). In equal characteristic these
are ordinary leading coefficients. In mixed characteristic division
on the divisibility locus is regular on perfections by the digit
calculation in Theorem~\ref{thm:green-jacobian}. The unit is
evaluated at the center. Thus the residue equations agree over
the two rings, including their dependence on the point of \(S\).

At a common sufficiently high precision \(N\), fixing the center
leaves \(N-1\) digits per tangential variable. Fixing the order and
the leading digit leaves \(N-1-a_i\) digits for the corresponding
normal variable. The map to the common angular variety therefore
has free rank \((N-1)d-\sum_i a_i\) on the chosen perfected
charts. It has a section by zero higher coordinates.
Propositions~\ref{prop:affine-quotient} and~\ref{prop:frob-coeff}
identify the realization of its relation with the asserted
cochains. The normalization \(Nd\) decreases by the free rank
and increases by the Jacobian order, giving the last mark.
Apply Theorem~\ref{thm:green-jacobian} to the finitely many
disjoint images. The maps in the comparison are the augmentations
to the common angular charts. They restrict to the same maps on
further partitions and inverse images of angular conditions.
Taking classes proves the formula.
\end{proof}

The comparison uses a common good reduction and finite angular
conditions. It leaves the two original numbered towers in place.
For a finite residue field of cardinality \(q\), counting points
sends \(\mathbb L\) to \(q\) and gives equality of the corresponding
Haar measures with the unit polydisk of measure one. Conditions
on higher residue rings require additional data, as the map given
by multiplication by \(p\) illustrates.

\section{Valuation charts and finite graphs}\label{sec:valued-charts}

There are two different parameters in a residue calculation. The
precision specifies a finite ring on which the equations can be
tested. In an arithmetic integral one also specifies the extension
of the residue field in which a quantified formula is to be read.
We first treat geometric residue parameters. We treat the second
index in Section~\ref{sec:arith-prep}.

\subsection{Geometric presentations}

Let \(R\) be a complete discrete valuation ring with fraction field
of characteristic zero, uniformizer \(\pi\), perfect residue field
\(k\) and normalized valuation \(v\). In mixed characteristic fix
the absolute ramification index and a Cohen presentation. Work over
algebraically closed extensions \(K/k\), using \(K[[\pi]]\) in
equal characteristic and unramified extension of the fixed ring in
mixed characteristic. Write \(R_K\) for this ring. Here the length
\(N\) means reduction modulo \(\pi^N\), corresponding to jet index
\(N-1\). Write \(G_N^d\) for the parameter space of
\((R_K/\pi^N)^d\), with perfection understood in mixed
characteristic. Its digit projections of length \(N+1\) to length
\(N\) have \(d\) free coordinates. Dimension of a perfect chart
means dimension in a finite type model.

We use the generalized Denef--Pas language with angular components
for the higher residue rings and Presburger value group. The
functions in the valued field are in the ring language with fixed
parameters. By \cite[Theorem~5.1.4]{CHintegration}, membership and
the graph of an integer weight on a bounded set are tested by
valuations and higher angular components of finitely many
polynomials, together with residue and Presburger conditions.
Cross maps to a fixed residue ring have finite range at fixed
ramification, by truncation. In the geometric interpretation
a formula on fixed residue rings gives a constructible locus.
Indeed the ring operations are algebraic in the digit charts,
allowing inverse Frobenius in mixed characteristic, and projection
and complement preserve constructibility over algebraically
closed fields.

After a fixed scaling take the domain inside \(R_K^d\). Clear
denominators, recording the changes of valuation and angular
component. Omit identically zero polynomials after evaluating
their tests. Off the remaining zero loci fix the order tuple
\(\lambda\) and the weight \(w\), taking disjoint pieces throughout.
For a test on \(P_i\) using \(b_i\) digits of its unit part, take
\(N\geq\max_i(v(P_i)+b_i)\), increasing \(N\) to at least one.
The resulting datum is
\[
       \langle X_\lambda,dN+w\rangle,\qquad
       X_\lambda\subset G_N^d,\qquad
       \delta_\lambda=\dim X_\lambda-dN-w .
\]
We include \(w\) in the index when necessary. A positive weight
\(w\) gives the factor \(\mathbb L^{-w}\).

Here and below a normalized presentation retains the integer and a
finite stratification into smooth affine charts, with their graph
maps and the marked traces of \(\mathrm{EKGL}_{c,k}\). In mixed
characteristic use \(\mathrm{EKGL}^{\mathrm{perf}}_{c,k}\) of
Proposition~\ref{prop:frob-coeff} and keep the finite type models
of the marks. We compare presentations by refinement, isomorphism
of charts after passage to the indicated digit coordinates, and
removal of an affine projection of rank \(l\) with decrease of the
denominator by \(l\). In the last operation the augmentation is
marked by the realization of the supported cochains of the
relative \v{C}ech nerve as in Proposition~\ref{prop:affine-quotient}.
One works on trivializing charts, where the split augmentation
persists under the Frobenius colimit. Thus an affine comparison
specifies a diagram in categorical motivic spectra. It does not
identify the cochains of its degree zero term with the augmentation.

At dimension precision \(B\) discard terms of virtual dimension
\(\leq -B\). We require finitely many remaining terms for every
\(B\), and take the compatible system of these finite presentations.
Comparisons in this completion allow refinement to a common
precision, including cutting off a remainder contained in cylinders
of virtual dimension \(\leq-B\) at that precision. A family with
two countable indices satisfying this finiteness condition can be
integrated in either order. At every precision this is reassociation
of the same finite disjoint family, compatibly with discarding terms.

\begin{lemma}[Polynomial tails]\label{lem:vp-tail}
For a nonconstant integral polynomial \(P\) of total degree \(D\)
there is a constant \(c\) such that, at length \(N\geq m\geq1\),
the locus \(v(P)\geq m\) has dimension at most
\[
             dN-\max(0,\lceil (m-c)/D\rceil).
\]
In particular the completed presentation is independent of
refining a convergent presentation by a finite list of polynomial
tests. Proper algebraic subsets have measure zero in the ambient
dimension.
\end{lemma}

\begin{proof}
Choose the last axis after residue extension so the leading
coefficient in the last variable is a nonzero constant of
valuation \(c\). The change of variables is integral with unit
determinant. Fix the other \(d-1\) variables modulo \(\pi^N\)
and lift them. Factor the remaining polynomial in an algebraic
closure. At least one root has distance of valuation at least
\((m-c)/D\) from an allowed last coordinate. Two coordinates
near the same root agree to the indicated integral length by
the ultrametric inequality. Each geometric fiber is thus covered by
at most \(D\) balls with that many initial digits prescribed.
The fiber dimension bound proves the assertion. Constant nonzero
tests have eventually empty tails.

Fix \(B\). First retain only the finitely many old terms above
precision \(-B\). In each one, the fixed weight shifts the bound
by a constant, so the order of every extra polynomial can be cut
off at a finite value. Refinements of previously discarded terms
remain discarded by the dimension bound for digit projections.
This proves independence by taking the union of the two lists of
tests. It also proves the assertion on zero loci by enclosing each
in arbitrarily deep order conditions.
\end{proof}

\subsection{Change of variables on the graph}

\begin{theorem}[Finite graph comparison]\label{thm:finite-vgraph}
Let \(f:X\to Y\) be a definable bijection of bounded sets in
\(d\) valued-field variables, uniform on the geometric extensions
above. For a definable integer weight \(w\) on \(Y\) the completed
normalized presentations of \(Y\) with weight \(w\) and of \(X\)
with weight
\[
                    w\circ f+v(\det df)
\]
agree whenever the two presentations converge absolutely.
The derivative is taken on full-dimensional smooth charts.
The comparisons can be made through the joint graph of any finite
string of such bijections.
\end{theorem}

\begin{proof}
Apply elimination to the graph. Partition by the vanishing
polynomials and stratify their zero loci into smooth locally closed
varieties on which both projections have constant rank and are
smooth onto smooth locally closed images. Such a finite
stratification follows by generic smoothness and induction in
characteristic zero. Nonvanishing valuation and angular conditions
are open locally in the valued-field topology. A positive
dimensional smooth fiber through an allowed point would therefore
give infinitely many points of the graph above one coordinate,
by the implicit function theorem. This contradicts injectivity
of the projection. Images of dimension less than \(d\) are
negligible by Lemma~\ref{lem:vp-tail}. Both projections on the
remaining charts are \'etale.

Locally the graph is an open piece of
\(G(x,y)=0\) for \(d\) integral equations. By the conormal
criterion both square Jacobians are nonsingular over the fraction
field. Refine by the orders
\[
 r=v(\det G_y),\qquad s=v(\det G_x),\qquad
 a=\min v(\text{maximal minors of }(G_y\ G_x)).
\]
The derivative is \(-G_y^{-1}G_x\). Choose \(N>3\max(r,s)\)
so large that agreement through \(N-\max(r,s)\) preserves the
chart and all fixed order, weight and angular conditions on
solutions. This is possible after fixing the orders of the
nonvanishing tests. Write \(\Gamma_N\) for the reductions of
actual solutions. It is constructible. For example, solve the
equations modulo \(\pi^{N+2r+1}\) and project, keeping the stated
tests. Multivariable Hensel lifting in \(y\) changes no digit
through length \(N\). Necessity follows by reducing actual points.

Fix a solution \((x,y)\). For every \(u\in R_K^d\), Hensel lifting
at \(x+\pi^Nu\) gives a solution with \(y'-y\) divisible by
\(\pi^{N-r}\). It is in the same piece and is the only allowable
solution by the graph condition. Taylor expansion gives
\[
    y'-y\equiv -\pi^N G_y^{-1}G_x u \pmod{\pi^N},
\]
since the quadratic error after applying \(G_y^{-1}\) has
valuation at least \(2(N-r)-r\). Consequently the first
projection has fiber a translate of the module
\[
 \frac{G_y^{-1}G_xR_K^d+R_K^d}{R_K^d}
       \simeq \frac{G_xR_K^d+G_yR_K^d}{G_yR_K^d}.
\]
The multiplication by \(\pi^N\) in the digit realization is
understood. Its length is \(r-a\), by elementary divisors. The
second projection has length \(s-a\). The same lifting argument
shows that the two projected sets are cylinders at level \(N\)
on these pieces.

To make the comparisons geometric, project a coset successively
to its digit coordinates, one ring variable at a time. Given
the preceding ring variables, the possible next ones form a
coset of an ideal modulo \(\pi^N\). The number of free final
digits is constructible, by testing the possible lengths in the
difference set of the fiber. The remaining initial digits are
uniquely specified. Their graphs are constructible and become
morphisms after stratification and, in mixed characteristic,
perfection. Indeed on irreducible dense charts a single-valued
constructible graph gives a generically purely inseparable
extension, which is killed by a finite Frobenius power. Shrink
and use noetherian induction on the complement. This gives an
affine tower with the stated total rank. Writing \(X_N,Y_N\)
for the two images, the comparisons on a piece of weight \(w\)
are
\[
\begin{aligned}
 \langle Y_N,dN+w\rangle
 &\simeq\langle\Gamma_N,dN+w+s-a\rangle\\
 &\simeq\langle X_N,dN+w+s-r\rangle .
\end{aligned}
\]
They use the affine augmentations specified above.

The projected pieces are definable. To see that a subdivision by
orders on the graph is harmless on either side, apply elimination
to the projection with those orders as free integer parameters.
Each point gives a unique tuple of orders on a disjoint partition.
Away from zero loci it is determined by finitely many polynomial
orders and finite residue tests on that side. At fixed orders the
remaining cross terms have finite range, so the tuple takes only
finitely many values there. Lemma~\ref{lem:vp-tail} permits this
common refinement at every precision.

For a joint graph let \(f_0=\mathrm{id}\), let \(D_i=df_i\)
in the common source coordinates, and put
\(\Lambda_I=\bigcap_{i\in I}D_i^{-1}R_K^d\) for nonempty \(I\).
In a sufficiently small chart agreement in the coordinates
indexed by \(I\) through length \(N\) is precisely displacement
by \(\pi^N\Lambda_I\). Indeed the inverse function estimate
for one selected projection bounds the displacement below in
valuation by \(N-C\), with \(C\) bounded on the fixed charts.
The Taylor errors of the other coordinates then vanish modulo
\(\pi^N\) for \(N\) sufficiently large, as above. Conversely
every such displacement gives agreement by the same estimates.
For \(I\subset J\subset K'\) the fibers of the forgetful maps
therefore have the translation flag
\[
 0\longrightarrow\Lambda_J/\Lambda_{K'}
 \longrightarrow\Lambda_I/\Lambda_{K'}
 \longrightarrow\Lambda_I/\Lambda_J\longrightarrow0 .
\]
Use the actual projections of the joint graph. Their iterated
\v{C}ech comparisons agree with the single comparison by the
common bisimplicial refinement, since on the split charts each
realization augments equivalently to its base. For longer strings
the same argument uses the multisimplicial refinement. Finitely
many chart subdivisions admit a common subdivision. This proves
the assertion about compositions at every retained precision.
\end{proof}

\begin{proposition}[A finite test of convergence]\label{prop:vp-rational}
For a bounded domain and the polynomial tests above, with
Presburger weights, there is a presentation by finitely many families
\[
      \big(\langle A_i,c_i+\textstyle\sum_{j=1}^{s_i}
        r_{ij}m_j\rangle\big)_{m\in\mathbb N^{s_i}}.
\]
Here \(\mathbb N\) includes zero. For every nonempty family,
absolute geometric convergence is equivalent to all \(r_{ij}>0\).
After taking scalar classes the corresponding series are rational.
\end{proposition}

\begin{proof}
Resolve the product of the nonzero tests over the fraction field
by a projective log resolution \cite{W}. Include the Jacobian
divisor. On a finite cover one has \'etale parameters \(z_i\),
and the tests and the Jacobian determinant are monomials in the
\(z_i\) times units. We explain why the coordinate charts give
uniform digit calculations even if the integral model has bad
reduction.

Take a projective closure over the affine integral base. Properness
lifts the integral points off the exceptional image uniquely.
Use finitely many affine model charts and on each cover its
generic fiber by principal opens \(D(g_j)\) carrying the stated
coordinates. One can include in \(g_j\) all denominators of
the functions, their unit inverses and an invertible minor for
an implicit presentation of the \'etale chart. The functions
\(g_j\) may be taken integral, and generate an ideal containing
some \(\pi^C\), since they generate the unit ideal after inverting
\(\pi\). Select the first open where \(v(g_j)\leq C\).
Selection of the affine model chart can itself be made on the
special point. On the selected pieces denominators, unit valuations
and inverse differential losses are bounded. After fixed scalings
the parameters are integral.

More explicitly, present the graph of the coordinates on each
such open by integral implicit equations in \(z\) and auxiliary
coordinates \(y\) with an invertible \(y\)-minor of order at most
\(c\), including the open conditions by shrinking the principal
opens. Take a length \(L\) larger than \(2c\) and all the bounded
precision tests just listed. Remember \(y\bmod\pi^L\) and
\(z\bmod\pi^{L+c}\) on the image. For every continuation of the
\(z\)-digits, Hensel lifting gives a unique \(y\) in the retained
ball. The set of initial data is constructible by the approximate
solution test in Theorem~\ref{thm:finite-vgraph}. The finite graph
comparison with the initial digits retained as parameters now
uses \(z\) as the independent variables.

For a \(z_i\) vanishing to the fixed initial length, separate its
order \(a_i\) and finitely many unit digits. For the other \(z_i\)
only finitely many further digits are needed. The residue tests on
the units and cross maps are now finite in number, and all
remaining tests are Presburger in the orders. At a common
sufficiently large precision the free digits are an affine tower.
Subtracting its rank leaves an affine function of the orders,
including the monomial Jacobian and the weight. Disjoint
Presburger rectilinearization and piecewise linearity
\cite[Section~5.2]{CHintegration} give the displayed families.
The change of variables here may first be used on each bounded
order piece, where it involves finite charts only. In a given
valuation presentation the resolution comparison is at fixed
orders of the original tests. Each varying normal parameter on
the resolution divides at least one of those tests with positive
multiplicity, so only finitely many orders lie over a fixed tuple,
after removing extraneous divisors and taking the resolution
isomorphic off the product. Thus one can test convergence before
passing to the completed comparison.

If some slope is nonpositive, the ray in its coordinate gives
infinitely many terms of virtual dimension bounded below. Positive
slopes give a finite set above each bound. In the convergent case
the scalar sum for the family is
\([A_i]\mathbb L^{-c_i}\prod_j(1-\mathbb L^{-r_{ij}})^{-1}\).
\end{proof}

\section{Arithmetic preparation and extension degrees}\label{sec:arith-prep}

Fix a local field \(F\) with residue field \(k=\mathbb F_q\) of
characteristic \(p\), uniformizer \(\pi\) and unramified extensions
\(F_b/F\) of degree \(b\). Write \(\mathcal O_b\) for the ring
of integers, \(k_b\) for its residue field and
\(G_b=\langle\sigma\rangle=\operatorname{Gal}(k_b/k)\) for the
cyclic group generated by \(q\)-power Frobenius. Definable data
are over \(F\). Use characteristic zero for the cell preparation
results invoking \cite{CHintegration}. All finite span calculations
below also work in positive characteristic.

\subsection{Residue coefficients and normalization}

For a residue formula \(\phi\) take its solution set in the
specified finite rings of \(F_b\), with all quantifiers interpreted
there. This is a finite \(G_b\)-set \(A_b(\phi)\), hence a finite
\'etale \(k\)-scheme. We retain
\[
 \Pi_k(A_b(\phi)),\qquad
 \mathrm{EKGL}_{c,k}(A_b(\phi))
       \xrightarrow{\epsilon}\mathrm{EKGL}_k .
\]
The finite scheme is recovered from the second arrow by
Lemma~\ref{lem:unit}. Projection of a finite relation gives the
image with its actual \(G_b\)-action. For a surjection \(D\to A\)
of these sets one may recover the second coefficient on \(A\) by
totalizing pullbacks on the \v{C}ech nerve. Indeed finite \'etale
descent of perfect complexes on every test respects connectivity,
all the supports are finite over the test and the descent maps
commute with the framed actions. The supported section formula
and detection on geometric Tate levels give the equivalence.
Complements are open and closed summands. A witness to a
quantified formula need not be selected equivariantly.

Write \(U_b=k_b\) as a \(G_b\)-set and
\(D_{b,r}=U_b^r\setminus\{0\}\) for \(r>0\). Here multiplication
is Cartesian product. In this subsection normalization means
retaining a numerator and a denominator built from these sets.
We compare two fractions by equivariant bijection after clearing
the denominators, allowing additional common factors. These
comparisons are actual isomorphisms of the corresponding finite
\'etale schemes and yield equivalences of their marked traces.
No tensor inverse for their supported cochains is assumed.

\begin{theorem}[Positive preparation]\label{thm:arith-positive}
At each \(b\), a bounded definable domain with integer weight
\(w\) and absolutely integrable density \((q^b)^{-w}\) has a
normalized finite presentation with denominators \(U_b,D_{b,r}\).
Two equivariant preparations give equivalent normalized marked
traces. The comparison need not be unique.
\end{theorem}

\begin{proof}
Normalize the volume of the integer ring to one. A presented
one-cell with center \(c\), fixed \(a=v(x-c)\) and prescribed
angular component modulo \(n\pi\) is one ball of radius exponent
\(a+1+v(n)\). Record \(U_b^{-a-1-v(n)}\). A zero-cell is negligible
for integration in that variable. The reparameterizations of
\cite[Theorem~5.3.1 and Section~5.2]{CHintegration} are
bijections onto their graphs with auxiliary residue labels.
One can include the weight as a graph variable in the value group.
Apply this procedure one valued-field variable at a time. The
remaining integer conditions separate from the residue conditions
after the finitely many cross values are specified. Disjoint
rectilinearization gives terms
\[
 A\times U_b^{-c}\prod_{j=1}^s
                  \left(\sum_{l\geq0} U_b^{-r_jl}\right).
\]
For a nonempty term absolute convergence implies \(r_j>0\).
The positive presentation for each series is \(U_b^{r_j}/D_{b,r_j}\).
In fact partition successive \(r_j\)-digit blocks by the first
nonzero block. Multiplication of the series by
\(D_{b,r_j}/U_b^{r_j}\) then gives one, with the infinite zero
tail negligible. This assertion also holds on every fixed field.

For \(d\mid b\) let \(m_d(A)=|A^{\sigma^d}|\). Thus
\(m_d(U_b)=q^d\) and \(m_d(D_{b,r})=q^{dr}-1\).
An equivariant reparameterization remains a bijection on fixed
sets. Fixed ball parameters give a center in \(F_d\) and fixed
unit digits. The intersection with \(F_d\) is exactly the ball
of the same radius exponent there. Hence the mark of the
presentation computes the integral over the fixed subset, with
\((q^d)^{-w}\) and Haar measure on \(F_d\). In this calculation
the defining quantifiers are still interpreted in \(F_b\).
The positivity just proved gives convergence for every mark.

After clearing denominators two preparations thus give finite
\(G_b\)-sets with equal marks. If \(c_e\) counts orbits of size
\(e\), then \(m_d=\sum_{e\mid d}e c_e\). Inversion on divisors
recovers every \(c_e\), yielding an equivariant bijection.
\end{proof}

\subsection{Unbounded phases and independence of preparation}

Use the finite phase groups
\[
       P_h=\pi^{-h}\mathcal O_b/\pi\mathcal O_b\quad(h\geq0),
       \qquad K=k_b\subset P_h,\qquad
       \rho:P_h\longrightarrow P_h/K .
\]
A complete packet is the pullback of a finite labeled set over
\(P_h/K\) along \(\rho\). It contains each element of the indicated
coset once for each parameter. For this comparison permit adding
a complete packet on either side. Section~\ref{sec:internal-fourier}
constructs an object with a specified nullhomotopy for the
corresponding transfer.

\begin{proposition}[Preparation with a phase]\label{prop:arith-exp}
Under the assumptions of Theorem~\ref{thm:arith-positive} let
\(h:X\to F_b\) be a definable phase, with no boundedness assumption
on its values. For the class of additive characters trivial on
\(\pi\mathcal O_b\) and nontrivial on \(\mathcal O_b\), one obtains
a finite labeled presentation with the same types of positive
denominators. At fixed \(b\), two such preparations agree after
clearing denominators and adjoining complete packets.
\end{proposition}

\begin{proof}
For each one-variable integration prepare the phase with the
Jacobian property, keeping the integer and residue labels as
parameters. On each ball the phase is constant or maps the ball
bijectively to a ball with constant valuation of the derivative
and the corresponding distance scaling. In the latter case an
image radius exponent at most zero gives whole packets. The
preimages of their digits have equal measure by the distance
scaling. This argument works on every fixed field. Indeed the
image of a fixed ball contains a fixed center, and uniqueness of
the inverse gives surjectivity on fixed points. One may discard
these packets before bounding the phase.

On a remaining ball the phase is constant modulo \(\pi\).
Include the ball label and the order among the parameters.
The approximation lemma \cite[Lemma~4.6.2]{CHintegration}
provides additional residue parameters, a function \(h'\) on the
parameters and a positive integer \(m\) with
\(v(h-h')\geq-v(m)\). Retain also the residue
\(\eta=m(h-h')\bmod m\pi\). The phase modulo \(\pi\) is then
\(h'+\widetilde\eta/m\) for any lift \(\widetilde\eta\).
Partition again to integrate the residue labels. This accounts
for the extra precision when \(p\mid m\). Iteration leaves
bounded residue corrections and valued-field functions of
auxiliary variables alone. For the latter apply elimination to
the graph in the sole valued-field output variable. Away from
the zeros of the resulting finite list of nonzero polynomials,
the tests are locally constant, contradicting uniqueness.
Thus the possible outputs lie among a finite list of roots
over the fixed parameters. There is a common lower valuation
bound. The phase now lies in some \(P_H\), and its label can
be included in the finite residue calculation. Absolute
integrability of the original positive majorant justifies the
successive disjoint sums.

Enlarge \(H\) to a common bound and clear the positive
denominators. Call the labeled sets \(A,B\) and write \(P=P_H\).
For \(d\mid b\), consider the difference of their fixed fiber
cardinalities on \(P^{\sigma^d}\). Its Fourier coefficients vanish
for all characters nontrivial on \(K^{\sigma^d}\). Indeed such
a character extends to the additive quotient of \(F_d\) by
\(\pi\mathcal O_d\), by divisibility of the circle group.
The fixed-ball argument computes the same integral for both
preparations. Finite Fourier inversion says precisely that this
difference is constant on cosets of \(K^{\sigma^d}\).

Choose the equivariant section \(s\) of \(\rho\) with final
digit zero, using Teichm\"uller representatives. The labeled sets
\[
         A\amalg\rho^*s^*B,\qquad B\amalg\rho^*s^*A
\]
have identical fixed fiber cardinalities at every fixed label
for every subgroup. For one label in each orbit apply the orbit
count in Theorem~\ref{thm:arith-positive} to its cyclic stabilizer.
Transport the resulting fiber bijections along the orbit. This
proves the required relative equivariant bijection.
\end{proof}

\begin{corollary}[Bounded transfer]\label{cor:bounded-arith}
A common preparation over two fields transfers whenever the
finite residue-ring systems in the preparation, the coefficient
data, uniformizers, integer conditions and phase labels match.
For preparations with a fixed length bound over the ground
rings this comparison extends to every unramified degree \(b\).
\end{corollary}

\begin{proof}
An identification of the necessary truncated rings extends to
the unramified rings with chosen residue identification by the
equivalence of finite \'etale algebras across nilpotent ideals.
Uniqueness makes the lifts compatible with Frobenius and
truncation. Now all numerator sets, labels, denominators and
packet projections agree. The corollary presupposes the common
preparation. An isomorphism of short truncations alone need
not preserve arbitrary valued-field formulas.
\end{proof}

\section{Primitive phases and internal Fourier inversion}
\label{sec:internal-fourier}

Here the residue-field index \(b\) is fixed. All finite sets
carry the \(G_b\)-action, including the variables in the kernels.
An equation in those variables below specifies an equivariant
correspondence. Individual points need not be rational over \(k\).

\subsection{The primitive phase coefficient}

A span of finite \(G_b\)-sets defines a span of finite \'etale
\(k\)-schemes. The left arrow has zero cotangent complex with its
canonical framing. The resulting functor
\[
 \operatorname{Span}(\operatorname{Fin}_{G_b})
           \longrightarrow \operatorname{CatSH}(k),
 \qquad A\longmapsto\Pi_k(A)
\]
is additive and symmetric monoidal into the central geometric
factor. Composition uses the actual pullback square of finite
\'etale schemes. The identifications for iterated pullbacks and
the zero framings supply the coherences. In particular every
calculation with a finite phase correspondence below is internal.

Let \(j:\Pi_k(P_h/K)\to\Pi_k(P_h)\) be the reverse span of
\(\rho\), and \(q_\rho\) its forward span in the opposite direction.
Define in the original category
\[
                      Q_h=\operatorname{cofib}(j).
\]

\begin{theorem}[Primitive phases force group completion]
\label{thm:primitive-completion}
The object \(Q_h\) is grouplike integrally. In
\(\operatorname{CatSH}(k)^{\mathrm{gp}}[1/p]\) its image is
canonically the primitive summand of the phase algebra. The
stable unit is a retract of that summand.
\end{theorem}

\begin{proof}
The diagonal and its complement in \(P_h\times_{P_h/K}P_h\)
give \(j q_\rho=\mathrm{id}+\nu\). A point in
\(\operatorname{Map}(Q_h,E)\) is a map \(f:\Pi_k(P_h)\to E\)
with a path \(fj\simeq0\). In particular
\(f+f\nu\simeq0\). Thus the mapping fiber agrees with the
fiber on the subspaces of additively invertible components.
Indeed the latter subspaces are unions of components and contain
all the paths under consideration. It follows that the mapping
fiber is grouplike. Applied to \(E=Q_h\) this gives an additive
inverse to the identity, hence by composition to every map into
\(Q_h\). The same argument applies to any coefficient on which
the complete translation norm acts by zero, since the identity
translation is a summand.

Write \(\mathbf1[A]\) for the group-completed graph motive of
a finite \(G_b\)-set \(A\) with \(p\) inverted. Denote by \(U\)
the scalar on the stable unit represented by the span through
\(U_b\), as distinct from the object \(\mathbf1[U_b]\).
The Burnside ring maps to endomorphisms of the unit by the span
functor. Its injective mark map, proved by the orbit calculation
above, gives
\[
                   \prod_{d\mid b}(U-q^d)=0 .
\]
The constant coefficient is a signed power of \(p\), so \(U\)
is invertible. The digit section trivializes the fibers of \(\rho\)
equivariantly. Consequently \(q_\rho j=U\,\mathrm{id}\), and
\(j q_\rho\) is multiplication in \(\mathbf1[P_h]\) by the
sum over the last digit. In particular
\[
       e=U^{-1}\sum_{a\in K}[a],\qquad
       \mathcal A_h=\mathbf1[P_h][(1-e)^{-1}]
\]
give a central idempotent and the complementary algebra factor.
The sum denotes the transfer of the full set \(K\).
The cofiber of \(j\) after stabilization and inversion of \(p\)
is \(\mathcal A_h\), since \(U^{-1}q_\rho\) splits \(j\).
Alternatively the reverse span of the chosen section retracts
\(j\). With respect to this splitting the cofiber is
\(\mathbf1[P_h\setminus s(P_h/K)]\) as an object.
The element \(1\) in the final digit is a fixed point of this
complement, giving the claimed retract.
\end{proof}

No affine-line localization was used. In particular let \(H\)
be the grouplike detector obtained by the fully faithful right
adjoint from rational crystalline cohomology as in
\cite[Section on detection by Hochschild and crystalline cohomology]{GMS}.
Then \(\mathcal A_h\otimes H\) has \(H\) as a retract and so
fails the affine-line test. This proves that the phase modules
can retain such information, without requiring failure of the
test for the unit itself.
The inclusions \(P_h\subset P_{h+1}\) preserve the last digit
and hence the idempotent. Write
\[
 P_\infty=F_b/\pi\mathcal O_b,\qquad
 \mathcal A=\operatorname*{colim}_h\mathcal A_h,\qquad
 \mathcal A[D]=\mathcal A\otimes\mathbf1[D].
\]
The same section can be used compatibly in \(h\).
Write \(\chi(t)=[\pi t]\) in the primitive factor. This is
a formal phase, trivial for \(t\in\mathcal O_b\). Its use with
variables means the phase map to \(P_\infty\), followed by
multiplication in \(\mathcal A\).

\subsection{Finite kernels}

A span \(D\xleftarrow{l}Z\xrightarrow{r}D'\) with phase
\(a:Z\to P_h\) acts on free \(\mathcal A\)-modules by reverse
transfer along \(l\), multiplication by the phase and forward
image along \(r\). Before taking the primitive summand this
sends \((z,t)\) on the right to \((r(z),t+a(z))\).
Translation commutes with the projector. Fiber product and
addition of labels compute composition. A full packet over
arbitrary parameters acts by zero, with the nullhomotopy
given by factoring the last-digit transfer through \(j\).
Here a packet must vary over a fixed pair of endpoints.

Put \(D=(\mathcal O_b/\pi^m)^n\) for \(m\geq1\).
The Fourier correspondence \(\mathcal F_m\) is the pair of
projections from \(D\times D\) with phase
\[
                  \pi^{1-m}x\cdot y\pmod{\pi\mathcal O_b}.
\]
For \(m=0\) take the identity on the one-point module.

\begin{theorem}[Finite Fourier inversion]\label{thm:arith-fourier}
There is an equivalence of module morphisms
\[
             \mathcal F_m^2\simeq U^{mn}(-1)_* .
\]
Here \((-1)_*\) is induced by additive inversion.
\end{theorem}

\begin{proof}
The composite has variables \((x,y,z)\) and label
\(\theta(w,y)=\pi^{1-m}w\cdot y\), \(w=x+z\).
If \(w=0\), all \(mn\) intermediate digits are free, giving
\(U^{mn}\) over the graph of additive inversion. Otherwise
choose the first coordinate \(i\) attaining the least valuation
\(a<m\). Put \(c=\overline{\pi^{-a}w_i}\) and
\[
      D_w(u)=\pi^{m-1-a}[u/c]_{\mathrm{Teich}}\,e_i
              \qquad (u\in k_b).
\]
Its phase is \(u\) in the final digit. Write
\(u(y)=\theta(w,y)-s\rho\theta(w,y)\).
The map
\[
                 y\longmapsto (y-D_w(u(y)),u(y))
\]
identifies this fiber with the product of the zero-final-digit
phase locus and \(K\), with inverse \((y',u)\mapsto y'+D_w(u)\).
It is equivariant, including in \(w\). This is a decomposition
into full packets. Their maps vanish on the primitive summand.
\end{proof}

\subsection{Schwartz functions and Haar integration}

For \(A,B\geq0\) set
\[
 D_{A,B}=(\pi^{-A}\mathcal O_b/\pi^B\mathcal O_b)^n,\qquad
 \mathcal S_{A,B}=\mathcal A[D_{A,B}] .
\]
Increasing \(A\) uses extension by zero and increasing \(B\)
uses reverse transfer along reduction, or inflation. The two
squares commute by pullback. The Haar integral is \(U^{-Bn}\)
times forward image to the point. It is compatible with both
transitions, since the extra precision contributes \(U^n\).
The transform to \(\mathcal S_{B,A}\) is
\[
     (\mathcal F_{A,B}v)(y)
             =U^{-Bn}\sum_{x\in D_{A,B}}\chi(x\cdot y)v(x).
\]
This notation describes the span over the output variable.
Scaling the two coordinates identifies the pairing with that of
length \(A+B\) in Theorem~\ref{thm:arith-fourier}.

\begin{theorem}[Schwartz inversion]\label{thm:arith-schwartz}
The cofinal symmetric windows give an object
\(\mathcal S=\operatorname*{colim}_{m}\mathcal S_{m,m}\)
with an equivalence \(\mathcal F:\mathcal S\to\mathcal S\)
whose square is additive inversion. Normalized additive
convolution is carried to pointwise multiplication.
\end{theorem}

\begin{proof}
Support enlargement on the input makes the phase on the output
factor through reduction. For inflation on the input the extra
digit contributes the sum of the phases of its pairing with the
leading output digit. A nonzero leading digit gives a full
packet by solving in the first nonzero coordinate. Otherwise
the \(n\) free digits cancel the extra \(U^{-n}\), giving the
old transform extended by zero. Compose these comparisons on
the successive symmetric windows. The indexing chain is free
on its consecutive arrows, so these paths define the colimit
operator. At each level its square is inversion by the finite
calculation.

For clarity, equality of the restrictions suffices here. Every
transition retracts by restriction to the old support followed
by \(U^{-n}\) times the sum in the extra digit. In the stable
category this splits the colimit as the initial module and the
coproduct of the successive complements, each a retract of a
finite stage. Paths on these summands give a path on the
coproduct. Finally normalized convolution is forward image
along addition times \(U^{-Bn}\) on a common window. In the
Fourier kernel use \(x=x_1+x_2\) and the equality of phases
\(\chi((x_1+x_2)\cdot y)=\chi(x_1\cdot y)\chi(x_2\cdot y)\).
The resulting change of variables identifies the two spans
including both normalization factors. The support and
inflation comparisons use the same addition and digit sums.
\end{proof}

\begin{example}[Closeness and its limit]
In mixed characteristic with \(v(p)=e\), for \(l\leq e\) the
truncation of a Cohen presentation gives
\(\mathcal O_b/\pi^l\simeq k_b[t]/t^l\) by \(t\mapsto\pi\).
Indeed \(p=0\) in the quotient and the chosen coefficient ring
maps through its residue field. The digit expansion proves
bijectivity. This also identifies the perfected ring charts
on perfect residue algebras. All the finite correspondences
with \(A+B\leq e\) therefore agree with the equal-characteristic
ones, using the common finite phase algebra at the maximal
length. At length two for an unramified mixed-characteristic
field the additive exponent is \(p^2\), whereas it is \(p\)
for the equal-characteristic ring. A bijection of the point
bases respecting the additive convolution law cannot exist
at that length.
\end{example}

\section{The Weil action and the metaplectic extension}
\label{sec:weil-extension}

All groups of linear transformations below act as discrete
groups. We take matrices over the ground field \(F\), so they
commute with \(G_b\). We use the phase algebra of
Section~\ref{sec:internal-fourier}. The construction keeps the
space of identifications of a distinguished object, including its
higher homotopies.

\subsection{The integral quadratic action}

Suppose \(Q_0\) is an integral quadratic form on \(\mathcal O_F^n\)
with unimodular polar form \(B_0\). The Fourier pairing in this
paragraph is \(B_0\), which amounts to an invertible integral
coordinate change. Put \(D=D_{m,m}\), \(L=(\mathcal O_b/\pi^m)^n\)
as a subgroup of \(D\). Write the span operators in basis notation
\[
 W(u,v)|x\rangle=\chi(B_0(v,x))|x+u\rangle,\quad
 \eta=\sum_{x\in L}|x\rangle,\quad e_w=W(w)\eta .
\]
For \(w=(u,v)\) and \(w'=(u',v')\) put \(c(w,w')=B_0(v,u')\).
The operators satisfy
\[
            W(w)W(w')=\chi(c(w,w'))W(w+w').
\]
The vector \(\eta\) is fixed by \(W(l)\) for \(l\in L^2\), so
\[
                e_{w+l}=\chi(-c(w,l))e_w .
\]
Use equivariant digit representatives of \(D^2/L^2\).
The \(e_w\) give a basis in the sense of an isomorphism of
free \(\mathcal A\)-modules on finite \(G_b\)-sets. For each
fixed \(u\bmod L\) their matrix on \(u+L\) is the Fourier
matrix pairing \(L\) with \(D/L\), up to unit factors from
representatives. It is invertible by
Theorem~\ref{thm:arith-fourier} and unimodularity.

\begin{proposition}\label{prop:integral-weil}
There is an action of \(\mathrm{SL}_2(\mathcal O_F)\) on these
windows and on \(\mathcal S\). The matrix
\(\left(\begin{smallmatrix}0&-1\\1&0\end{smallmatrix}\right)\)
acts by the normalized Fourier transform and the lower
unipotent with entry \(t\) acts by the multiplier \(\chi(tQ_0(x))\).
\end{proposition}

\begin{proof}
For \(g=\left(\begin{smallmatrix}a&b'\\c'&d\end{smallmatrix}\right)\)
put
\[
 f_g(u,v)=ac'Q_0(u)+b'c'B_0(u,v)+b'dQ_0(v).
\]
Its polarization is \(c(gw,gw')-c(w,w')\).
Substitution of \(hw\) and use of the determinant identity
give \(f_{gh}=f_h+f_g\circ h\). For instance these polynomial
identities follow over the rationals from
\(2f_g(w)=c(gw,gw)-c(w,w)\) and then integrally in the universal
torsion-free coordinate ring of two determinant-one matrices
and the quadratic coefficients. They hold also at \(2\).
The formula
\[
                  e_w\longmapsto\chi(f_g(w))e_{gw}
\]
respects the relation for \(w+l\), since \(f_g(l)\) is integral.
Changing a lift by \(\pi^m\) times an integral vector changes the
phase by an integral element. The cocycle identity proves the
group law. It holds on the set of basis representatives with
phase labels, before applying spans. Thus the action is coherent
by functoriality, or equivalently by using the quotient of the
set of pairs \((w,\text{phase})\) by the displayed relation
for \(w+l\).

For the Fourier matrix apply the transform to
\(\sum_{x\in L}\chi(B_0(v,x))|x+u\rangle\). The sum over \(L\)
forces \(y+v\in L\), and on this coset the output is
\(\chi(B_0(u,y))\). This is
\(\chi(-B_0(u,v))e_{(-v,u)}\). For the unipotent element expand
\(Q_0(u+x)\) and use integrality of \(Q_0(x)\).
The transition to the next window carries \(\eta\) to the new
\(\eta\) and \(e_w\) to \(e_w\) for any lift in the old support,
since its pairing with the extra input digits is integral.
Hence the actions pass to the colimit.
\end{proof}

\subsection{Lattices and their comparison bimodules}

Assume \(2\in\mathcal O_F^\times\). Equip \(W=F_b^n\oplus (F_b^n)^*\)
with the symplectic form
\(\omega((u,v),(u',v'))=v(u')-v'(u)\).
Put \(L_0=\mathcal O_b^n\oplus(\mathcal O_b^n)^*\).
The Heisenberg group \(\mathcal H\) has underlying set
\(W\times P_\infty\) and product
\[
 (w,a)(w',a')=
 (w+w',a+a'+\pi\omega(w,w')/2).
\]
The last component is read modulo \(\pi\mathcal O_b\).
Let \(U_0\) range over full \(\mathcal O_b\)-lattices defined over
\(F\) with \(\omega(U_0,U_0)\subseteq\mathcal O_b\).
Then \(u\mapsto(u,0)\) splits \(U_0\). Write
\(U_0^\perp=\{w:\omega(w,U_0)\subseteq\mathcal O_b\}\).
The preimage of \(U_0^\perp\) centralizes the splitting and
its quotient by it is a group \(H_{U_0}\), a central extension of
\(U_0^\perp/U_0\) by \(P_\infty\). Form
\[
 \mathcal B_{U_0}=\mathcal A\otimes_{\mathbf1[P_\infty]}
                         \mathbf1[H_{U_0}] .
\]
The group algebras here use unions of finite invariant subsets
with multiplication induced by the group law. The quotients have
equivariant representatives by a choice of lattice bases over
\(\mathcal O_F\) and finite digits. Thus this algebra is free as
an \(\mathcal A\)-module on the finite quotient, with the indicated
twisted multiplication.

For \(V_0\subset U_0\) let \(J=U_0/V_0\) with its splitting in
\(H_{V_0}\). Its order scalar is \(U^l\), where
\(l=\operatorname{length}_{\mathcal O_b}(J)\), by elementary
divisors. Put
\[
 e_J=U^{-l}\sum_{j\in J}[j],\qquad
 \mathcal M_{V_0,U_0}=\mathcal B_{V_0}e_J .
\]
The image of the averaging idempotent is equivalently the
module on right cosets, by the normalized sum on a coset.
For a free right translation action the fibers are equivariantly
trivialized by digit lifts. The right action of
\(\mathcal B_{U_0}\) comes from the centralizer of \(J\).

\begin{lemma}[Comparison of lattices]\label{lem:weil-corners}
The corner \(e_J\mathcal B_{V_0}e_J\) identifies with
\(\mathcal B_{U_0}\). The comparison bimodules give Morita
equivalences. For \(T_0\subset V_0\subset U_0\) multiplication
induces associative equivalences
\[
 \mathcal M_{T_0,V_0}\otimes_{\mathcal B_{V_0}}\mathcal M_{V_0,U_0}
                         \simeq\mathcal M_{T_0,U_0}.
\]
\end{lemma}

\begin{proof}
For a variable \(w\in V_0^\perp/V_0\), commuting its lift
through the average over \(J\) introduces the character
\(j\mapsto\chi(\omega(j,w))\).
Outside \(U_0^\perp/V_0\) its image in the phase group contains
the entire final digit, because the values of the pairing on
\(U_0\) form a fractional ideal. In an integral basis choose the
first pairing coordinate of smallest valuation and use exactly
the final-digit translation of
Theorem~\ref{thm:arith-fourier}, which descends modulo \(V_0\).
The averaged map on this locus is zero. Inside the annihilator
the lifts commute with the average, and averaging identifies
each coset of \(J\) with one copy of the coefficient. Multiplication
there is the one induced from \(H_{U_0}\). This proves the
corner identification by the coset action. For three lattices
the smaller averaging idempotent, followed by the average on
the quotient, is the full average. Thus the tensor product is
\(\mathcal B_{T_0}e_{V_0/T_0}e_{U_0/T_0}
=\mathcal B_{T_0}e_{U_0/T_0}\). Equivalently the comparison
uses multiplication of cosets with the centralizer on the right.
Associativity, including its higher compatibilities, follows
from multiplication and successive quotients of the same group.

We verify fullness of the corners. For \(V_0=\pi^m L_0\)
the algebra acts on \(\mathcal S_{m,m}\) by
\[
 (u,v,a)\longmapsto [a]\,\chi(v(u)/2)\,W(u,v),
 \qquad W(u,v)|x\rangle=\chi(v(x))|x+u\rangle .
\]
The half pairing changes the multiplier \(v(u')\) to
\(\omega(w,w')/2\). Triviality on the split lattice makes
this well defined. Its map to the endomorphism algebra is an
equivalence. In fact the finite free module is self-dual on
its basis by diagonal and trace. On matrix entries with fixed
displacement \(u\), the map is finite Fourier transformation
in \(v\) followed by an invertible change of phases. This
argument computes the map on the full internal endomorphism
object, including the equivariance.

The module \(\mathcal S_{m,m}\) contains \(\mathcal A\) as a
summand at zero. Its endomorphism algebra is therefore Morita
equivalent to \(\mathcal A\) by duality and the generator
criterion. More explicitly the evaluation tensor over the
endomorphism algebra is an equivalence by the retract of the
unit, using the matrix idempotent at zero. If the larger
lattice is also standard, the image of the averaging operator
is its smaller window by the digit orthogonality calculation.
For an arbitrary \(U_0\) containing \(\pi^m L_0\), use a
symplectic lattice basis to write \(U_0\) as a sum of pairs of
ideals \(\pi^{a_i}\mathcal O_b,\pi^{b_i}\mathcal O_b\)
with \(a_i+b_i\geq0\). Such a basis is obtained by splitting
off a pair of minimal pairing valuation in the alternating
matrix on \(U_0\), clearing its two rows by integral operations
and iterating over the ground ring. Take a still smaller
standard lattice in this new basis. In its matrix model
averaging first over the pure modulations cuts the support
down to \(\prod_i\pi^{-b_i}\mathcal O_b\) modulo the small
lattice. Averaging the translations then gives the inflated
module on
\(\prod_i\pi^{-b_i}\mathcal O_b/\pi^{a_i}\mathcal O_b\).
It contains the unit as a summand and is dualizable.
Thus the corresponding corner is full. For any nested pair,
take a common smaller lattice standard in a basis adapted to
the larger one. Fullness of an idempotent passes
to any intermediate corner containing it: the two-sided
ideal generated by the idempotent in that corner is the
corner of the original ideal. Equivalently, apply the corner
functor to the expression of the regular module as a retract
of modules generated by the idempotent. This proves fullness
for the given pair.
\end{proof}

\begin{theorem}[The higher central extension]\label{thm:weil-higher}
Assume that the residue characteristic is odd and let
\(G=\mathrm{Sp}_{2n}(F)\). There is a central extension of
group spaces acting on \(\mathcal S\)
\[
 \mathrm{GL}_1\operatorname{map}(\mathbf1,\mathcal A)
 \longrightarrow\widetilde G\longrightarrow G .
\]
It splits over \(\mathrm{Sp}_{2n}(\mathcal O_F)\). It also splits
on subgroups preserving a polarization for which the standard
self-dual lattice decomposes as the direct sum of dual lattices.
\end{theorem}

\begin{proof}
Use the diagram of left module categories with arrows toward
smaller lattices given by \(\mathcal M_{V_0,U_0}\otimes_{\mathcal B_{U_0}}-\).
The indexing poset is filtered by intersection, and all arrows
are equivalences by Lemma~\ref{lem:weil-corners}. Its colimit
\(\mathcal D\) is equivalent by the \(L_0\)-term to
\(\operatorname{Mod}_{\mathcal A}\). The symplectic group acts
by transporting the diagram and fixes the central phase algebra.
Let \(v_0\) be the object given by the regular module at \(L_0\).
Every \(gv_0\) is equivalent to \(v_0\). Indeed the two self-dual
lattices admit simultaneous symplectic elementary divisors,
so in a common small matrix model their averages have image a
free module on one point. To see the simultaneous decomposition,
for self-dual \(L,L'\) take minimal \(a\geq0\) with
\(\pi^aL'\subset L\), whence \(\pi^aL\subset L'\) by duality.
Pick \(e\in L\) primitive in \(\pi^aL'\) and primitive in \(L\)
and pair it with \(f\in L\) to value one. The pairs \(e,f\)
and \(\pi^{-a}e,\pi^af\) split both lattices, leaving the
same orthogonal space for induction. The choices may be made
over the ground ring.

Take the space of pairs \((g,\phi:gv_0\simeq v_0)\), with
multiplication \((g,\phi)(h,\psi)=(gh,\phi\circ g\psi)\).
The kernel is the automorphism space of the regular
\(\mathcal A\)-module. Centrality follows from
\(\mathcal A\)-linearity: scalar automorphisms commute coherently
with transport and intertwiners. To obtain the action on the
Schwartz object, represent an object of \(\mathcal D\) by the
compatible modules \(M_{U_0}\). Take the colimit of their
underlying modules along
\(M_{U_0}\simeq e_J M_{V_0}\to M_{V_0}\).
This functor is invariant under transport of the indexing system.
For \(v_0\) the standard cofinal lattices give precisely the
windows with inflation and extension by zero, by the matrix
calculation. The stabilizer of \(L_0\) fixes the regular
module with its canonical identifications, giving the first
splitting.

For a preserved polarization \(W=X\oplus X^*\), use the cofinal
invariant system of lattices \(M\oplus N\) with
\(M\subset N^\perp\subset X\). The Schr\"odinger modules
\(\mathcal A[N^\perp/M]\), with the half-pairing action above,
form a compatible object. For a smaller lattice, invariance
under the old modulations is the support condition in
\(N^\perp\), and invariance under the old translations is
inflation from the quotient by \(M\). These identifications
compose by ordinary inclusion and reduction. Transport acts
by the linear bijections of the quotient sets. At the standard
self-dual lattice this object is the regular module, which
gives the splitting after the stated identification.
\end{proof}

For example the action on the tensor product of a symplectic
space with a split hyperbolic quadratic space preserves the
polarization obtained from the two isotropic halves of the
quadratic space. With compatible integral lattices the last
splitting applies, in particular to a unimodular quadratic
form summed with its negative. The theorem describes the
extension by the whole space of scalar units. It does not
identify a smallest discrete central cover.

\section{Fourier kernels on Greenberg parameter spaces}
\label{sec:geometric-fourier}

There is also a transform that allows the residue coordinates
themselves to vary in a scheme. We describe the original marked
families and then the operation with a character coefficient.
The distinction is visible already on the second transform of a
point.

Let \(R=\mathcal O_F\) and use the ring schemes
\(R_l=G_l(\mathbb A^1_R)\) of Section~\ref{sec:greenberg}.
At length zero use the one-point scheme \(R_0\) with the trivial character.
Write \(D_l=R_l^n\) in this section. Choose digits with
perfection allowed. For a smooth affine \(k\)-scheme \(X\)
and maps \((u,h):X\to D_l\times R_l\), retain the arrow
\[
 \mathrm{EKGL}_{c,k}(X)\xrightarrow{(u,h)_*}
 \mathrm{EKGL}_{c,k}(D_l\times R_l)
\]
together with the two traces and a denominator integer \(c\).
Use finite models and the Frobenius comparison for perfected
coordinates. The arrow on the original unit fibers recovers
\((u,h)\) by Lemma~\ref{lem:unit}, since graph direct image takes
a trivialized graph to the composite graph. At the window
\((A,B)\), \(l=A+B\), form the new marked family
\[
  X\times D_l\longrightarrow D_l\times R_l,\qquad
  (x,y)\longmapsto(y,h(x)+u(x)\cdot y),\qquad c'=c+Bn .
\]
The new parameter space and its graph give the operation on
marked traces. By Theorem~\ref{thm:relperfect}, on smooth affine tests
the extra digit coordinates act by commuting endomorphisms of the
underlying perfect complex. The construction involves no
pullback of an individual properly supported complex along
a nonproper projection.

After a second transform the phase on \(X\times D_l^2\) reads
\(h(x)+(u(x)+z)\cdot y\). Over \(z=-u(x)\) there are \(ln\)
free digits, matching the increase in \(c\). On the complement
put \(v=u(x)+z\), and stratify by a coordinate \(v_i\) of
order \(j<l\). Separate the digit \(w\) at \(l-1-j\) by writing
\(y_i=y'_i+\pi^{l-1-j}[w]_{\mathrm{Teich}}\) with this digit of
\(y_i'\) zero. The change and its inverse are triangular in
the digits, regular on perfections by the division calculation
in Theorem~\ref{thm:green-jacobian}. The additional phase is
\(\pi^{l-1}[a w]_{\mathrm{Teich}}\) with \(a\) an invertible
residue coordinate. In ordinary unramified Witt coordinates
the corresponding multiplication is
\[
 v_i V^{l-1-j}[w]
       =V^{l-1}[v_{i,j}^{\,p^{l-1-j}} w^{p^j}],
\]
where \(V\) denotes Verschiebung and \(v_{i,j}\) the first
nonzero Witt digit. This follows from
\(xV^s(y)=V^s(F^s(x)y)\) and multiplication by a Teichm\"uller
vector. The off-graph pieces are retained by the original
marked families. For instance the second transform of the
point with \(u=h=0\) projects onto every output \(z\) before
character cancellation.

\subsection{Character motives and inversion}

Work with constructible rational Beilinson motives with
coefficients in a field \(\Lambda\) containing the \(p\)-power
roots of unity. This means coefficient modules in the rational
plus part of the affine-line-invariant subcategory of
\(\operatorname{CatSH}\), using \cite{GMS,DFJKFourier}.
We use the six operations, invariance under finite radicial
surjections and descent of \cite[Theorem~2.10]{RSFourier}.
One can extend the coefficient field at finite levels before
forming the union. Put \(M\langle d\rangle=M(d)[2d]\).

Choose an additive character of \(F\) trivial on \(\pi R\)
and nontrivial on \(R\). Let \(\mathcal L_l\) be the character
summand of the direct image of the unit along
\(\operatorname{Frob}_q-1:R_l\to R_l\) for
\(x\mapsto\psi(\pi^{1-l}x)\) on \(R_l(k)\).
This is a finite \'etale torsor with that additive kernel:
in successive coordinates one solves \(t^q-t=b\) with \(b\)
depending on earlier coordinates. Use the deck action convention
giving this character for geometric Frobenius trace. Addition of
torsors gives a multiplicative structure trivialized at zero.
Pullback by multiplication by \(\pi\) from length \(l\) to
length \(l+1\) gives \(\mathcal L_l\), since the map on the
Lang kernels intertwines the characters. In particular its
restriction to the final digit is a nontrivial Artin--Schreier
character. A marked phase family gives
\[
                         u_!h^*\mathcal L_l\langle c\rangle .
\]
This operation uses the recovered family and the marking.

\begin{theorem}[Geometric Schwartz inversion]\label{thm:geom-schwartz}
With \(p_1,p_2\) the projections of \(D_l^2\) and
\(\beta(x,y)=x\cdot y\), put
\[
 \mathcal T_{A,B}(M)=(p_2)_!
   (p_1^*M\otimes\beta^*\mathcal L_l)\langle Bn\rangle .
\]
This takes the character realization of a marked family to that
of the transformed family. It gives an equivalence from the
\((A,B)\) window to the \((B,A)\) window, with
\(\mathcal T_{B,A}\mathcal T_{A,B}\simeq(-1)^*\).
These functors give an autoequivalence on the filtered colimit
of the constructible categories, with transitions extension by
zero in support and pullback in precision.
\end{theorem}

\begin{proof}
The first assertion is base change, the projection formula and
multiplicativity of the character. For the second the convolution
kernel before twists is the compactly supported integral in \(y\)
of the character of \((x+z)\cdot y\). Its restriction away from
\(x+z=0\) vanishes by the digit separation above. Indeed the
integral of the nontrivial last-digit character is a nontrivial
character summand of the compactly supported motive of the affine
line, on which deck translations act trivially by the affine
trace. Scaling by a unit and finite Frobenius powers preserves
the vanishing. On \(x+z=0\) the integral is
\(\mathbf1\langle-ln\rangle\). Localization gives extension by
zero from this graph and the twists cancel.

At increasing support the embedding in coordinates is
multiplication by \(\pi\); the kernel restricts to the old
kernel pulled back by truncation in the other coordinate.
For increasing precision the free last input digits give
vanishing off that embedded dual support. On it they contribute
\(\mathbf1\langle-n\rangle\), canceled by the extra twist.
These are equivalences of kernels and hence of functors.
Use the cofinal chain \(A=B\), with consecutive transition the
composite of the two comparisons. This gives a map of chains
which is an equivalence at each stage, so also on the colimit.
To choose compatible square identifications, the two paths
through a consecutive transition differ by an automorphism
of its reflected kernel. That kernel is extension by zero
of the unit on the graph
\(t\mapsto(-r(t),\pi t)\), where \(r\) truncates length
\(2A+1\) to \(2A\). Its endomorphisms in degree zero are
\(\Lambda\) by affine invariance and weight-zero motivic
cohomology. Thus the discrepancy is an invertible scalar.
Normalize the square at length zero. At each succeeding window
multiply the identification of the square by the inverse discrepancy
scalar, keeping the transition map fixed. This supplies
compatible paths on the generating arrows of the chain.
\end{proof}

The Haar functor on this chain is the structure direct image
with compact support and twist \(\langle Bn\rangle\).
An extra free digit in each coordinate cancels the extra twist.
Over \(k_b\), geometric Frobenius trace sends this twist to
\(q^{-bBn}\). The character is the original character composed
with the additive trace, as follows by telescoping
\(\operatorname{Frob}_q-1\) over \(b\) iterates. Thus the
normalization agrees with the finite arithmetic one. The
internal primitive construction of
Theorem~\ref{thm:arith-schwartz} required neither these rational
coefficients nor the choice of a character.

\section[Fourier transforms of orbital integrals]{Fourier transforms of orbital integrals and local integrability}
\label{sec:orbital-fourier}

An orbital integral need not have compact support. Its Fourier
transform on a bounded set of regular directions nevertheless has
a finite description. We prove this for matrix orbits by partitioning
the tails into complete phase packets. In dimension two an incidence
map also controls the approach to the discriminant. In higher
rank we use local integrability to prove convergence in a norm
that takes all primitive characters into account.

\subsection{Orbital functionals on finite windows}

Use Section~\ref{sec:internal-fourier} with \(b=1\). Write
\(\mathcal O=\mathcal O_F\), \(q=\#k\),
\(v(\pi)=1\), \(|z|=q^{-v(z)}\), and give \(\mathcal O\) volume
one. Set \(V=\operatorname{Mat}_n(F)\),
\(L=\operatorname{Mat}_n(\mathcal O)\), and \(N=n^2\).
The pairing \(\operatorname{tr}(ZY)\) identifies \(L\) with its
dual for the formal phase \(\chi(t)=[\pi t]\).
Write \(D(Y)\) for the discriminant of the characteristic polynomial.
The regular semisimple set is \(D(Y)\ne0\).

We keep the labels of a presentation in the ordinary ring
\[
 R_{\mathrm{ph}}=
 \mathbb Z[1/p][F/\pi\mathcal O]\Big/
       \left(\sum_{u\in\mathcal O/\pi\mathcal O}[u]\right).
\]
This record has two uses. Each label acts by multiplication on
the primitive phase module \(\mathcal A\). Thus matrices over
\(R_{\mathrm{ph}}\) give homotopy classes of morphisms between
finite free \(\mathcal A\)-modules in
\(\operatorname{CatSH}(k)^{\mathrm{gp}}[1/p]\).
For a complete packet the factorization in
Theorem~\ref{thm:primitive-completion} supplies a nullhomotopy.
Alternatively, given a continuous additive character \(\psi\) of
\(F\) trivial on \(\mathcal O\) and nontrivial on
\(\pi^{-1}\mathcal O\), the rule
\([t]\mapsto\psi(t/\pi)\) defines evaluation of the record.
We do not need a character evaluation functor on arbitrary
categorical spectra.

Let \(X\in V\) be regular semisimple. Give its rational conjugacy
orbit \(\mathcal O_X\) the measure \(\mu_X\) of an invariant
nowhere vanishing algebraic top form. Such a form exists because
the centralizer torus acts on the tangent space with determinant
one, as seen by pairing opposite roots over a splitting field.
The orbit is the closed set with the specified characteristic
polynomial by rational canonical form. It is smooth, as can also
be seen over a splitting field by varying the diagonal entries
at the diagonal representative.

For each compact open ball \(B\subset V\), the intersection with
the orbit is compact and open in the orbit. Its mass is in
\(\mathbb Z[1/p]\). Indeed cover it by finitely many coordinate
balls on which the absolute value of the density is a fixed power
of \(q\). Cutting successively by the earlier balls leaves compact
open sets in coordinates, hence finite disjoint unions of balls.
Each term has mass a power of \(q\). On common refinements the
weights add by the local change of variables formula. Concretely,
a change of analytic coordinates on sufficiently small balls is a
translation followed by its linear derivative and an isometry
preserving the smaller ball partitions. This follows by composing
with the inverse derivative and shrinking until the nonlinear
remainder is strictly contracting. The linear change multiplies
volume by the absolute determinant, which is absorbed by the
density.

Assign the mass of each coset to its basis vector on the window
\(\mathcal S_{A,B}\) of Section~\ref{sec:internal-fourier}, now
in \(N\) coordinates. The result is a functional to \(\mathcal A\).
At increasing support it restricts to the earlier functional.
At increasing precision it composes with inflation to the earlier
one by the mass decomposition. These equalities of classes give
a functional on the categorical Schwartz object. Indeed on the
cofinal chain choose paths for consecutive maps, which suffice
since the chain is freely generated by these arrows. Its class
is independent of the paths by the split transition argument in
Theorem~\ref{thm:arith-schwartz}. Precomposing by the Fourier
equivalence gives the transformed orbital functional.

For \(r\geq0\) define
\begin{equation}\label{eq:orbital-cut}
 H_{X,r}(Y)=\int_{\mathcal O_X\cap\pi^{-r}L}
             \chi(\operatorname{tr}(ZY))\,d\mu_X(Z).
\end{equation}
On \(Y\in\pi^{-C}L\), \(C\ge0\), this is a finite matrix
calculation. The phase uses \(Z\) modulo \(\pi^CL\) and \(Y\)
modulo \(\pi^r L\). The integral is the sum of the masses with
these labels. On any test \(f\) supported in \(\pi^{-C}L\)
and constant modulo \(\pi^r L\), the transformed functional is
\[
                        \int_V f(Y)H_{X,r}(Y)\,dY .
\]
Indeed the transform of the test is supported in \(\pi^{-r}L\)
by packet cancellation, and exchanging two finite sums gives
the formula. This also proves the identity on the corresponding
free modules.

\subsection{A uniform bound for the vanishing of the shells}

\begin{theorem}[Cancellation by conjugation]\label{thm:orbital-cut}
Choose \(C_X\ge0\) with \(X\in\pi^{-C_X}L\).
For integers \(C,s\ge0\) consider the compact open set
\[
 W_{C,s}=\{Y\in\pi^{-C}L:v(D(\pi^C Y))\le s\}.
\]
On this set every shell
\(\mathcal O_X\cap(\pi^{-r}L\setminus\pi^{1-r}L)\) with
\[
                    r\ge C_X+2(n+2)(s+1)
\]
contributes complete packets. Thus \eqref{eq:orbital-cut}
stabilizes on \(W_{C,s}\) already in the primitive phase
presentation. The resulting functions on the regular semisimple
set represent the categorical Fourier functional on tests
supported there.
\end{theorem}

\begin{proof}
Put \(M=(n+2)(s+1)\), \(A=\pi^CY\), \(B=\pi^r Z\).
Then \(B\) is integral with at least one unit entry. The \(i\)-th
nonleading characteristic coefficient of \(B\) has valuation at
least \(i(r-C_X)\) by homogeneity and conjugacy. We claim that
some entry of \(BA-AB\) has valuation less than \(M\).

Extend the valuation to a splitting field for \(A\), keeping
\(v(\pi)=1\). With eigenvalues \(\lambda_i\) the spectral projectors
are
\[
       P_i=\prod_{j\ne i}
            \frac{A-\lambda_j}{\lambda_i-\lambda_j}.
\]
All eigenvalues are integral. The entries of \(P_i\) have valuation
at least \(-s/2\), since the sum of valuations of all pairwise
differences is at most \(s/2\). If the claim fails, the identity
\[
 (\lambda_j-\lambda_i)P_iBP_j=P_i(BA-AB)P_j
\]
bounds every off-diagonal block below in valuation by
\(M-3s/2\ge n(s+1)\). Hence \(B_0=\sum_iP_iBP_i\) is integral
and its characteristic coefficients of positive index have
valuation at least \(n(s+1)\), by congruence to \(B\).
All its eigenvalues have valuation at least \(s+1\), as is seen
by scaling its characteristic polynomial. Since \(P_i\) has
rank one, \(B_0\) is a sum of these eigenvalues times the respective
\(P_i\). All its entries have positive valuation. The same holds
for \(B\), a contradiction.

Let \(b_0<M\) be the minimum valuation of the entries of \(BA-AB\).
Partition by this integer, the first minimizing entry \((j,i)\)
in a fixed order, and its leading residue \(c\in k^\times\).
Put \(a=r+C-b_0-1\), so \(a>b_0\) and \(2a\ge r+C\).
For \(u\in k\) choose a lift \(w\in\mathcal O\) of \(u/c\).
Conjugate \(Z\) by \(g=1+\pi^a w E_{ij}\).
This preserves the partition, since \(gBg^{-1}\equiv B\bmod\pi^a\),
and preserves the measure. Expansion of the inverse matrix gives
\[
 \operatorname{tr}((gZg^{-1}-Z)Y)
   \equiv \pi^{a-r-C}w(BA-AB)_{ji}
                              \pmod{\mathcal O}.
\]
The right side is \(\pi^{-1}\) times a lift of \(u\), modulo
\(\mathcal O\). Thus for fixed \(Y\) the phase fibers in each
coset of the final digit are carried bijectively to one another,
with equal weight. Choosing one starting digit and these maps
produces the complete packets. All partitions may be made over
a finite quotient of \(W_{C,s}\), since the tests of valuations,
leading digits and phases have bounded precision. Clearing powers
of \(q\) gives the corresponding sums of finite labeled spans,
whose maps vanish on \(\mathcal A\).

The sets \(W_{C,s}\) exhaust the regular semisimple locus, and
every compact subset of it lies in one such set. Stabilization
therefore defines a locally constant function \(H_X\) on this
locus. Taking precision large enough for both the test and
stabilization in \eqref{eq:orbital-cut} proves the assertion.
\end{proof}

\subsection{An incidence proof in dimension two}

\begin{theorem}[Split matrix orbits]\label{thm:orbital-split}
Let \(n=2\) and \(X=\operatorname{diag}(\alpha,\beta)\) with
\(\alpha\ne\beta\) in \(F\). With the invariant measure specified
below, the stabilized function is zero on nonsplit regular
semisimple \(Y\). At split regular semisimple \(Y\) it is
\begin{equation}\label{eq:split-orbit}
 H_X(Y)=|\lambda_1-\lambda_2|^{-1}
 \left(\chi(\alpha\lambda_1+\beta\lambda_2)
             +\chi(\alpha\lambda_2+\beta\lambda_1)\right),
\end{equation}
where \(\lambda_1,\lambda_2\) are the eigenvalues of \(Y\).
Following any character evaluation this function extended by zero
represents the full transformed distribution. Its absolute value
times \(|D(Y)|^{1/2}\) is at most two. On \(\pi^{-C}L\) the integral
of its absolute value over \(v(D(\pi^C Y))\ge s\) is at most
\[
                     (1+q^{-1})q^{3C-\lceil s/2\rceil}.
\]
The same statements hold for the noncentral Jordan orbit with
\(\alpha=\beta\).
\end{theorem}

\begin{proof}
Choose the eigenline with eigenvalue \(\alpha\). Use the disjoint
charts \((1,x)\), \(x\in\mathcal O\), and \((x,1)\),
\(x\in\pi\mathcal O\). Let \(g_x\) be the matrix with first
column this vector and second column the other coordinate vector,
respectively \((0,1)\) and \((1,0)\). Orbit coordinates are
\[
 Z=g_x\begin{pmatrix}\alpha&z\\0&\beta\end{pmatrix}g_x^{-1},
 \qquad z\in F .
\]
In the Jordan case omit \(z=0\), a null set. There is a unique
chosen line also in that case. The measure \(dx\,dz\) is invariant.
Indeed if an element \(h\) acts on lines by \(x\mapsto x'\),
then \(g_{x'}^{-1}h g_x\) is upper triangular with diagonal
\(d_1,d_2\). The absolute derivative of the projective coordinate
is \(|d_2/d_1|\), by the fractional linear formula. The fiber
coordinate changes affinely with slope \(d_1/d_2\). Thus their
product Jacobian has absolute value one. In the Jordan case the
same finite mass construction on balls applies by restoring
\(z=0\) for integration. The two charts are integral, so for
large \(r\) the cutoff in \eqref{eq:orbital-cut} is just
\(z\in\pi^{-r}\mathcal O\).

Write \(g_x^{-1}Yg_x=\left(\begin{smallmatrix}
 \lambda&u\\v_0&\nu\end{smallmatrix}\right)\).
The phase in the fiber is \(\chi(zv_0)\). Integration over \(z\)
gives \(q^r\mathbf1_{\pi^r\mathcal O}(v_0)\) by finite packet
cancellation. In the first chart
\[
 v_0=Y_{21}+(Y_{22}-Y_{11})x-Y_{12}x^2 .
\]
The second chart interchanges the two coordinate indices.
The roots in the two charts are exactly the rational eigenlines.
At each root the derivative is \(\nu-\lambda\), as follows by
differentiating the displayed polynomial. For regular semisimple
\(Y\) these roots are simple. Outside small neighborhoods of them
the valuation of \(v_0\) is bounded by compactness. Inside such
a neighborhood \(v_0\) is a local coordinate with absolute
Jacobian \(|\nu-\lambda|\) at the root, constant after shrinking.
The remaining phase \(\chi(\alpha\lambda+\beta\nu)\) is constant
there as well. This proves \eqref{eq:split-orbit} and the bound
with the discriminant.

It remains to exclude a distribution supported on the singular
set. Take a compactly supported locally constant test \(f\).
In the integral against \(H_{X,r}\), change the four entries of
\(Y\) to \(\lambda,u,v_0,\nu\) for each \(x\). Conjugation has
absolute determinant one. Since \(g_x\) is integral unimodular,
the precision of \(f\) works uniformly in \(x\). Consequently
integration against \(q^r\mathbf1_{\pi^r\mathcal O}(v_0)\)
sets \(v_0=0\) exactly for all sufficiently large \(r\). The
functional is thus the pushforward, summed over the two charts,
of
\[
 \chi(\alpha\lambda+\beta\nu)\,dx\,d\lambda\,du\,d\nu
 \quad\text{by}\quad
 (x,\lambda,u,\nu)\longmapsto
 g_x\begin{pmatrix}\lambda&u\\0&\nu\end{pmatrix}g_x^{-1}.
\]
On \(\lambda\ne\nu\) the absolute Jacobian is
\(|\lambda-\nu|\). Indeed in the moving basis the three triangular
variations are the coordinate vectors and the derivative in \(x\)
has lower-left entry \(\lambda-\nu\). Apply change of variables
on a countable disjoint partition into coordinate balls of local
invertibility. The excluded hyperplane has measure zero.
Over \(\pi^{-C}L\) all three triangular entries lie in
\(\pi^{-C}\mathcal O\), and the discriminant condition restricts
\(\lambda-\nu\) to \(\pi^{\lceil s/2\rceil-C}\mathcal O\).
The volume of this parameter set gives exactly the asserted
upper bound, since the two base charts have total volume
\(1+q^{-1}\). This justifies absolute summation after evaluation
and identifies the density on every test, including those meeting
the singular set.
\end{proof}

\begin{corollary}[Transfer on a bounded regular set]
\label{cor:orbital-bounded-transfer}
For the split orbits with distinct eigenvalues in
Theorem~\ref{thm:orbital-split}, take
\[
 r=C_X+8(s+1),\qquad l=r+C .
\]
Identify the residue fields of two local fields and suppose their
length-\(l\) truncated valuation rings are identified compatibly
with the uniformizers and with the classes of \(\pi^r\alpha\)
and \(\pi^r\beta\). The two kernels on \(W_{C,s}\) modulo
\(\pi^r L\) then have isomorphic finite phase presentations.
In particular they induce the same morphism on the identified
modules over \(\mathcal A_{l-1}\).
\end{corollary}

\begin{proof}
Theorem~\ref{thm:orbital-cut} permits the cutoff \(r\) in both
fields. Put \(Y'=\pi^C Y\), \(z'=\pi^r z\).
On each line chart take \(x,z'\) modulo \(\pi^l\) with the same
first-digit constraint on \(x\) as before. A pair contributes
\(q^{-l-C}\) times the label
\[
 \left[\pi^{1-l}\operatorname{tr}
    \left(g_x
     \begin{pmatrix}\pi^r\alpha&z'\\0&\pi^r\beta\end{pmatrix}
     g_x^{-1}Y'\right)\right].
\]
Indeed the \(x\)-ball has mass \(q^{-l}\) and the \(z\)-ball
has mass \(q^{-C}\). All operations use the truncated ring,
including the test \(v(D(Y'))\le s\) since \(l>s\).
Multiplication by \(\pi^{l-1}\) identifies \(P_{l-1}\) with
that ring additively and takes the final digit to its last
nonzero ideal. This identifies the labeled spans and their
primitive projectors before choosing a character.
\end{proof}

\subsection{Convergence in the norm defined by primitive characters}

Return to a regular semisimple matrix \(X\) of arbitrary size.
Write \(H_X\) for the stabilized function of
Theorem~\ref{thm:orbital-cut}. To pass from \(W_{C,s}\) to
\(K_C=\pi^{-C}L\), we use Harish-Chandra's theorem in characteristic
zero and the theorem of Cluckers, Gordon and Halupczok in sufficiently
large positive characteristic \cite[Theorem~2.1 and Appendix~A.2]{CGHorbital}.
The Fourier transform of the orbital integral has a locally
integrable density, locally constant on the regular semisimple
locus and locally bounded after multiplication by \(|D|^{1/2}\).

For a locally constant function \(f:K_C\to R_{\mathrm{ph}}\) set
\[
 \|f\|_{1,C}=\sup_{a\in\mathcal O^\times}
     \int_{K_C}|\operatorname{ev}_{\psi(a\,\cdot)} f(Y)|\,dY.
\]
This is a norm on the additive group. Indeed, compactness gives
a common finite level \(P_h\) for all values of \(f\). Every
character of \(P_h\) nontrivial on the final digit occurs
under unit scaling of the fixed character. The pairing
\((a,t)\mapsto\psi(at/\pi)\) of
\(\mathcal O/\pi^{h+1}\mathcal O\) with \(P_h\) is perfect,
as one checks by valuations. Finite Fourier inversion then says
that a record killed by all the indicated characters has constant
coefficients on each coset of the final digit. Such a record is
a sum of packet relations over \(\mathbb Z[1/p]\) itself.

\begin{corollary}\label{cor:orbital-integrability}
Suppose \(F\) has characteristic zero or sufficiently large
positive characteristic. The functions \(\mathbf1_{W_{C,s}}H_X\),
extended by zero to \(K_C\), are Cauchy for \(\|\cdot\|_{1,C}\)
as \(s\to\infty\). At each primitive character their limit in
\(L^1(K_C)\) is the density of the corresponding Fourier transform.
After multiplication by \(|D|^{1/2}\) the evaluations are bounded
uniformly in \(s\) and in the character on \(K_C\).
\end{corollary}

\begin{proof}
By Theorem~\ref{thm:orbital-cut}, on regular semisimple tests each
evaluation represents the orbital Fourier transform. Its locally
constant density is unique there by integration on small balls.
For matrices the trace pairing and any other invariant
nondegenerate pairing differ by an invertible equivariant linear
map on the orbit variable. It transports the orbit and its invariant
measure to another orbit with an invariant measure, so the input
applies to the trace pairing as well. The product over the roots
of \(\mathrm{GL}_n\) is the discriminant \(D\) up to sign.
Write \(H^\psi_X\) for the evaluation at \(\psi\). Evaluation at
\(\psi(a\,\cdot)\) gives \(H^\psi_X(aY)\) by
\eqref{eq:orbital-cut}. Each window and its discriminant weight
are invariant under unit scaling. Thus for \(s'>s\) the norm
of the difference is exactly
\[
           \int_{W_{C,s'}\setminus W_{C,s}} |H_X^\psi(Y)|\,dY .
\]
This tends to zero uniformly in \(s'>s\) by local integrability.
The omitted discriminant locus has measure zero, giving the stated
\(L^1\) limit. Unit invariance and local boundedness of
\(|D|^{1/2}H^\psi_X\) give the uniform bound on \(K_C\).
\end{proof}

We complete the labels in this norm. The mapping spectra in
\(\operatorname{CatSH}(k)\) retain their original meaning. On each
\(W_{C,s}\) the packet decomposition gives identities of module maps
before evaluation. The scalar bounds alone do not yield an equivalence
of categorical Schwartz objects across fields. The additive exponents in
Section~\ref{sec:internal-fourier} obstruct any convolution comparison
preserving the point bases.

\clearpage
\addtocontents{toc}{\protect\par\protect\addvspace{7pt}\protect\noindent{\protect\textbf{F\quad Categorical endoscopy over local fields}}\protect\par\protect\nobreak\protect\vspace{2pt}}
\markboth{Local endoscopy}{}
\noindent{\bfseries\large F\qquad Categorical endoscopy over local fields}\par
\smallskip\noindent The split calculation isolates a discriminant factor. In the
elliptic calculation a finite incidence diagram also records the
character and the boundary maps. The last three sections of this
group give complementary comparisons using arithmetic points,
geometric flags and symmetric functions.

\section[Local endoscopy and orbital integrals]{Local endoscopy and the geometry of orbital integrals}
\label{sec:local-endoscopy}

There are two independent operations in a comparison of orbital
integrals. One divides out directions transverse to a centralizer.
One also weights the remaining rational orbits inside a stable class.
The first operation can already be seen with a split centralizer.
For the second, consider an elliptic element of
\(\operatorname{SL}_2\). A single stable class can give two rational
classes, and it is their \emph{difference} that has to be compared
with the integral on a torus. We shall keep the closed restrictions
giving rise to this difference.

Here is the order of the constructions.
We begin with spaces of integral conjugates and the equivalence
relations used to parametrize them. We then pass to cochains, with
the action permuting the different labels still present.
A character projection requires an idempotent-complete additive
target where the order of the group is invertible and the character
values act centrally. One can group-complete and extend scalars
for this purpose. For a finite group \(D\)
and a one-dimensional character \(\chi\) it uses
\[
          \frac{1}{|D|}\sum_{a\in D}\chi(a)^{-1}a .
\]
Neither subtraction nor division by \(|D|\) is implicit in the
first two constructions. Even when a weighted point count is one,
the character component of the cochains can have a nonzero additional
summand. Theorem~\ref{thm:transfer-node} will exhibit one.

\subsection{A split orbital integral}

Use the complete discrete valuation ring \(R\), field \(K\),
uniformizer \(\pi\) and perfect residue field \(k\) of
Section~\ref{sec:greenberg}, with \(v(\pi)=1\). For \(a,b\in R\)
distinct put \(r=v(a-b)\). Then
\[
 \begin{pmatrix}1&-x\\0&1\end{pmatrix}
 \begin{pmatrix}a&0\\0&b\end{pmatrix}
 \begin{pmatrix}1&x\\0&1\end{pmatrix}
       =\begin{pmatrix}a&(a-b)x\\0&b\end{pmatrix}.
\]
The allowed \(x\)'s form \(\pi^{-r}R\). The integral translation
group acts freely, and the quotient by \(R\) is the space of the
first \(r\) digits of \(\pi^rx\). This is \(\mathbb A^r_k\) with
the Greenberg coordinates, including the point for \(r=0\).
At precision \(N\) for \(x\) the extra \(N\) digits form the
successive affine projections to this quotient. Each projection
has its augmented relation as in Proposition~\ref{prop:affine-quotient}.
The Haar normalization removes these \(N\) digits. The remaining
coefficient with its trace is
\[
 \mathrm{EKGL}^{\mathrm{rel}}_{c,k}(\mathbb A^r_k)
                           \longrightarrow\mathrm{EKGL}_k .
\]
In positive residue characteristic one uses the Frobenius convention
of Section~\ref{sec:greenberg} when comparing perfected charts.
The discriminant on the two off-diagonal matrix entries has valuation
\(2r\). Normalization by its absolute square root prescribes the
additional mark \(r\). The augmented relation for the projection
\(\mathbb A^r_k\to\operatorname{Spec}k\) now gives the point coefficient
with mark zero. This explains the sense in which the normalized
answer is the unit. The unquotiented cochain still classifies a
complex with \(r\) commuting endomorphisms in the ordinary affine
chart by Theorem~\ref{thm:relperfect}.

\subsection{Block conjugation and descent to a Levi subgroup}

We give a relative form of the calculation which allows singular
integral reductions of the diagonal blocks. Let
\(A_i\in\operatorname{Mat}_{n_i}(R)\), \(1\le i\le s\), have
pairwise coprime characteristic polynomials over \(K\). Put
\(A=\operatorname{diag}(A_1,\ldots,A_s)\) and let \(U\) be the group
of upper block unitriangular matrices. For \(i<j\) write
\[
 \begin{split}
 D_{ij}:\operatorname{Mat}_{n_i,n_j}(R)&\longrightarrow
                   \operatorname{Mat}_{n_i,n_j}(R),\\
 Z&\longmapsto A_iZ-ZA_j,\\
 r_{ij}&=v(\det D_{ij}),\qquad r=\sum_{i<j}r_{ij}.
 \end{split}
\]
The determinant is a resultant up to sign. Indeed upper triangularize
the two matrices independently over a splitting field and use the
eigenvalues on the tensor product with the dual of the second
space. In particular these lengths are finite, and their sum is
half the valuation of the determinant on the off-Levi blocks.

\begin{theorem}[Unipotent fibers of the orbital integral]
\label{thm:split-fibers}
The quotient
\[
 \left\{u\in U(K):u^{-1}Au\in\operatorname{Mat}_{\sum n_i}(R)\right\}
                  /U(R)
\]
on extension disks has an affine chart of dimension \(r\). More
precisely it is a tower in order of increasing \(j-i\), with
\(r_{ij}\) free digits for block \((i,j)\). Use perfected affine
charts for mixed characteristic. The same description holds
after a finite partition of a finite type parameter scheme into
reduced locally closed affine strata, for families with bounded
\(r_{ij}\) and regular digit maps for the blocks. On each such
stratum \(T\) the normalized quotient, formed by the augmented
relations with total mark \(r\), gives the coefficient of \(T\) in
\(\operatorname{CatSH}(k)\), compatibly with trace. In mixed
characteristic this means the chosen coefficient on perfected
charts on both sides.
\end{theorem}

\begin{proof}
Use Laurent series digits, with Teichm\"uller representatives in
mixed characteristic. On perfect residue algebras these are unique.
For shortness let \(R'\) denote the corresponding complete disk
ring and write \(K'=R'[1/\pi]\). Truncation to the negative digits
is a section of \(K'\to K'/R'\) as sets, entry by entry.
Every right \(U(R')\)-coset has a unique representative \(u\)
with strictly negative digits only in each off-diagonal entry.
In fact right multiplication by \(1+Y\), with \(Y\) strictly
upper block triangular, changes \(u_{ij}\) by
\(Y_{ij}+\sum_{i<l<j}u_{il}Y_{lj}\).
After the smaller gaps have been treated, this determines the
integral \(Y_{ij}\) uniquely. Integrality of the conjugate is
unchanged by this operation.

Write \(u^{-1}Au=A+B\). The identity \(Au=u(A+B)\) gives
\begin{equation}\label{eq:orbital-block}
 B_{ij}=D_{ij}u_{ij}-P_{ij},\qquad
 P_{ij}=\sum_{i<l<j}u_{il}B_{lj}.
\end{equation}
After the earlier choices the second term is known. For
\(B_{ij}\) to be integral the allowed classes of \(u_{ij}\) are
\[
 D_{ij}^{-1}(P_{ij}+z)\pmod{\operatorname{Mat}_{n_i,n_j}(R')},
 \qquad
 z\in\operatorname{coker}(D_{ij}\otimes_R R').
\]
Here one takes any integral lift of \(z\), then the negative-digit
representative. Conversely \(B_{ij}\) modulo the image of \(D_{ij}\)
recovers \(z\). In Smith bases an exponent \(a\) contributes exactly
\(a\) digits of \(z\), including no digit for \(a=0\).
This proves the asserted bijection on disks.

To see that the construction is geometric, suppose that every
\(r_{ij}\le H\). The entries of \(D_{ij}^{-1}\) have poles of order
at most \(H\). Induction in \eqref{eq:orbital-block} bounds the
poles of \(u_{ij}\) by \((j-i)H\), since the \(B_{lj}\) are integral.
Every step therefore requires finitely many digits. More explicitly,
multiplication by an entry of pole order \(a\) to precision \(b\)
uses at most precision \(a+b\) in the other factor. Starting from
the last required residues of \(B_{ij}\) and working backwards in
the finite triangular computation gives a common finite precision.
At these precisions addition, multiplication, extraction of the
indicated digits and inversion of units are morphisms in the
chosen charts. In mixed characteristic this follows by writing
Witt digits and using inverse Frobenius on the perfections.

For a family, at each step of matrix elimination stratify by the
position and valuation of a pivot of smallest valuation. Divide
by its unit part, eliminate its row and column using integral
quotients and proceed on the smaller matrix. The sum of valuations
is bounded, so the number of choices is finite. The same finite
digit argument gives regular forward and inverse maps on a common
affine refinement. This proves the chart assertion, without any
choice of bases over a rank jump.

Finally the maps forgetting the successive blocks are split
projections on these charts. Proposition~\ref{prop:affine-quotient}
gives the comparison at each stage and the compatibility for their
composites. For perfected charts one applies the proposition on
polynomial models and then takes the Frobenius colimit, using
Proposition~\ref{prop:frob-coeff}. Alternatively one uses the actual
perfect affine algebras throughout. The maps are the augmentations
of the relations and commute with trace. Different choices of chart
are compared on their common refinements by the same quotient
of integral conjugates.
\end{proof}

\begin{corollary}\label{cor:orbit-desc}
Over \(k=\mathbb F_q\), with \(U(R)\) of volume one, the integral
of the indicator of integral matrices along these conjugates is
\(q^r\). For distinct scalars \(\lambda_i\in R\) the normalized
split Lie algebra orbital integral for \(\operatorname{GL}_n\)
is one, with the diagonal maximal compact subgroup and
\(\operatorname{GL}_n(R)\) of volume one.
\end{corollary}

\begin{proof}
The first assertion counts right cosets. For the second write
\(G=\operatorname{GL}_n(K)\), \(T\) for the diagonal subgroup
and \(K_0=\operatorname{GL}_n(R)\). Column operations over \(R\)
first put the final row in its last position, by taking a generator
of its fractional ideal. Continue upwards to give \(G=TU(K)K_0\).
The map from the upper triangular subgroup to \(G/K_0\) has fibers
the right cosets of \(T(R)U(R)\). In the order \(tu\) the measure
\(dt\,du\) is left invariant, since left translation by \(t_0u_0\)
translates \(t\) by \(t_0\) and \(u\) by \(t^{-1}u_0t\) for fixed
\(t\). The compact intersection has volume one. Thus integration
of a right \(K_0\)-invariant function uses \(dt\,du\), first for
compactly supported functions by counting cosets, then on
\(T\backslash G\) by disintegration. The remaining integral is
the one just computed with
\(r=\sum_{i<j}v(\lambda_i-\lambda_j)\).
Multiplication by \(q^{-r}\) gives the assertion.
\end{proof}

For instance, with three scalar blocks the third congruence is
\[
  (\lambda_1-\lambda_3)u_{13}
          \equiv u_{12}(\lambda_2-\lambda_3)u_{23}\pmod{R}.
\]
Thus independently truncating all off-diagonal entries at the
corresponding root valuations would fail in general. The successive
quotient in the theorem keeps the translation by the preceding
digits.

\subsection{From a split slice to endoscopic characters}

The preceding calculation supplies the discriminant contribution
on a split slice. In the elliptic case we must also retain the
rational orbit. Here is the rank-one parametrization.
Let \(E/K\) be an unramified quadratic extension of local fields
and let \(\gamma\in E^\times\) have norm one and generate \(E\).
Multiplication on \(E\) identifies its centralizer in
\(\operatorname{GL}_2(K)\) with \(E^\times\), whose determinant is
the norm. Two conjugating matrices give the same
\(\operatorname{SL}_2(K)\)-orbit precisely when their determinant
ratio is a norm. This follows by multiplying one of them by a
centralizing matrix to match determinants. The norm on residue
units is surjective by cyclicity. At each positive depth its
linearization is the residue trace, also surjective, so completeness
gives surjectivity on integral units. Valuations of norms are even.
There are exactly two orbits and their nontrivial character is
determinant parity.

For residue characteristic different from two put
\(\gamma=a+b\theta\) with \(1,\theta\) an integral basis,
\(c=v(b)\). The difference of the two eigenvalues has valuation
\(c\), since the two residues of \(\theta\) are distinct. With the
standard vertex assigned sign \(+1\), the shell computation in
Section~\ref{sec:rank-one-endo} gives the unnormalized signed
integral \((-1)^c q^c\). In the normalization with the same sign
on the hyperspecial class at depth zero and the unramified
quadratic character on the eigenvalue-difference coordinate, the
factor is \((-1)^cq^{-c}\). The product is one, the unit integral
on the compact norm-one torus. This description specifies the
normalization used here. It does not prescribe a normalization
of transfer factors for other groups.

The geometric comparison requires more care. The finite shells
compute the rational fixed vertices. After splitting the torus the
fixed locus changes, and the intersections of the lattice charts
must also be considered. We first compute such an intersection, then
return to the finite shells and the general flag calculation.

\section[Ramified transfer and the nodal correction]{Ramified transfer and the contribution of a node}\label{sec:ramified}

A signed lattice count can be a pure power of the residue cardinality
even when the corresponding signed cochains have a singular summand.
For two branches we compute the count at every contact, identify
the whole sign component at contact one and exhibit a common
summand at higher contact. The construction first takes a limit of
proper cochains in
\(\operatorname{CatSH}(k)\). The sign projector is applied only after
group completion. The order of these operations affects the answer.

\subsection{The lattice integral}

Let \(k\) be a field of characteristic different from two. Put
\[
 O=k[[u]]\oplus k[[u]],\qquad
 R_r=\{(a,b)\in O\mid a-b\in u^rk[[u]]\},\qquad r\geq1 .
\]
The dimension of \(O/R_r\) is \(r\). Write \(X_d\) for the reduced
projective variety of colength-\(d\) \(k[[u]]\)-sublattices of \(O\).
For \(d>0\) this is the reduced closed locus of \(u\)-stable
\(d\)-planes in \(O/u^dO\), since \(u^d\) kills any length-\(d\)
quotient. We have \(X_0=\operatorname{Spec}k\) and
\(X_1=\mathbb{P}^1\). For \(d\leq r\) every such lattice \(M\) is
\(R_r\)-stable by the inclusion \(u^rO\subset M\).

Write \(X_d^{\mathrm{sat}}\) for the open locus on which \(OM=O\).
It consists of lattices whose two projections are surjective. The
closed immersions
\[
 D_0,D_1:X_{d-1}\longrightarrow X_d,\qquad
 D_0M=(u,1)M,\qquad D_1M=(1,u)M
\]
cover its complement. Indeed, the condition of lying in
\((u,1)O\), respectively \((1,u)O\), is closed, and division in
that fixed sublattice supplies the inverse on its reduced locus.
The two operations commute.

\begin{proposition}[An alternating lattice integral]\label{prop:transfer-count}
Let \(k_0=\mathbb{F}_q\) and \(k_2=\mathbb{F}_{q^2}\). Descend the two
branches by interchanging them under Frobenius. In the resulting
order \(k_0[[u]]+u^rk_2[[u]]\), with normalization \(k_2[[u]]\),
the saturated lattices satisfy
\begin{equation}\label{eq:transfer-count}
 \sum_{d=0}^r(-1)^{r-d}\#X_d^{\mathrm{sat}}(k_0)=q^r .
\end{equation}
Here \(k_0\)-points are taken for the indicated descent.
\end{proposition}
\begin{proof}
A saturated lattice contains a unit. Its multiples by \(u^rk_2[[u]]\)
give the conductor, and its image modulo the conductor contains
a free cyclic copy of \(k_0[[u]]/(u^r)\). Its colength is at most \(r\).

Choose a \(k_0[[u]]\)-basis of \(k_2[[u]]\). A colength-\(d\) lattice
has intersection \(u^ak_0[[u]]\) with the first coordinate and image
\(u^{d-a}k_0[[u]]\) on the second. A lift of the second generator has
first coordinate arbitrary modulo \(u^a\), giving
\(1+q+\cdots+q^d\) lattices. Over \(k_0\), failure of saturation means
containment in \(uk_2[[u]]\). Division by \(u\) then reduces the
colength by two. Thus the saturated count is \(1\) at \(d=0\) and
\(q^d+q^{d-1}\) at \(d\geq1\). The alternating sum telescopes.
\end{proof}

\begin{example}[Arbitrary ramification index]\label{ex:transfer-field}
Fix \(e\geq1\) and \(\alpha\in k_2\setminus k_0\), and take
\[
 F=k_0((t)),\qquad E=k_2((u)),\qquad t=\alpha u^e(1+u),\qquad
 \gamma=u .
\]
The ramification index is \(e\) and the residue degree is two. The
derivative of \(\alpha u^e(1+u)\) is nonzero even when the
characteristic divides \(e\). Also \(t/(u^e(1+u))=\alpha\), so
\(F(\gamma)=E\). The finite order \(\mathcal{O}_F[\gamma]\) is complete
and contains \(k_0[[u]]\) and \(\alpha u^e\). Conversely \(t\) belongs
to \(k_0[[u]]+u^ek_2[[u]]\), proving equality of the two orders.
After splitting the residue extension we get \(R_e\). Adjoining the
residue field to the order gives the normalization, with just one
saturated lattice.

For the orbital integral interpretation, choose an \(\mathcal{O}_F\)-basis
of \(\mathcal{O}_E\). In \(G=\operatorname{GL}_{2e}(F)\) the centralizer
of multiplication by \(\gamma\) is \(E^\times\). Normalize the measures
of \(\operatorname{GL}_{2e}(\mathcal{O}_F)\) and \(\mathcal{O}_E^\times\)
to one. Then
\[
 \int_{E^\times\backslash G}
 \mathbf{1}_{\operatorname{Mat}_{2e}(\mathcal{O}_F)}
       (g^{-1}\gamma g)\,(-1)^{e+\operatorname{ord}_t\det g}\,dg
       =q^e .
\]
Indeed the norm of \(u\) has valuation two, so the sign descends.
The integrand selects stable lattices. Multiplication by powers of
\(u\) normalizes their minimum valuation to zero. Each remaining
\(\mathcal{O}_E^\times\)-orbit contributes its cardinality times the
sign, because the reciprocal volume of the stabilizer is its index.
The resulting sum is \eqref{eq:transfer-count} for \(r=e\).
\end{example}

\subsection{The finite incidence diagram}

Work on the split branches. For \(0\leq s\leq r\) and
\(j\in\mathbb{Z}/2\) place a copy of \(X_{r-s}\) at \((s,j)\).
For each pair \(a,b\geq0\) with \(a+b\leq s\) put an arrow
\[
 (s,j)\longrightarrow (s-a-b,j-b)
 \quad\text{acting by}\quad D_0^aD_1^b .
\]
Composition adds pairs of exponents. The involution \(\sigma\)
increments \(j\). In the nonsplit example Frobenius exchanges the
branches and sends \(j\) to \(j+s\). This preserves the arrows since
\(j-b+s-a-b=j+s-a\) modulo two. On saturated points at level \(s\)
the permutation of the two labels acts on the sign line by
\((-1)^s\), giving exactly the signs in \eqref{eq:transfer-count}.

Denote the indexing category by \(\mathcal{J}_r\). Define the
\emph{lattice incidence cochains} by
\begin{equation}\label{eq:transfer-incidence}
 \mathcal{I}_r^{\mathrm{lat}}
   =\lim_{\mathcal{J}_r^{\mathrm{op}}}
          \mathrm{EKGL}_{c,k}^{\mathrm{pair}}(X_{r-s})
       \quad\text{in }\operatorname{CatSH}(k).
\end{equation}
All maps in this diagram are derived pullbacks of perfect complexes.
Use the notation
\[
 (g_k\mathcal{I}_r^{\mathrm{lat}})^-
 =\operatorname{im}\left(\frac{1-\sigma}{2}:
   g_k\mathcal{I}_r^{\mathrm{lat}}\longrightarrow
   g_k\mathcal{I}_r^{\mathrm{lat}}\right)
\]
in \(\operatorname{CatSH}(k)^{\mathrm{gp}}[1/2]\). The idempotent
splits since this stable category is presentable. Before group
completion, every mapping space into \(\mathcal{I}_r^{\mathrm{lat}}\)
has contractible additive units by Lemma~\ref{lem:catcoeff} and
\eqref{eq:ambient}. In particular \(f+\sigma f=0\) for a morphism
into this object forces \(f=0\).

\begin{lemma}\label{lem:transfer-final}
The levels \(s=0,1\) suffice to compute \eqref{eq:transfer-incidence}.
\end{lemma}
\begin{proof}
For \(s\geq1\), the category of arrows from \((s,j)\) to these
levels has \(s+1\) objects indexed by \(a+b=s\) and \(s\) objects
indexed by \(a+b=s-1\). Each of the latter maps to its two neighbors
by increasing one exponent. The nerve is a subdivided interval. For
\(s=0\) it is a point. The inclusion is final, hence initial on
opposites.
\end{proof}

\subsection{The correction at contact one}

Let \(Q=\operatorname{Spec}k[x,y]/(xy)\) with structure map \(p_Q\)
and origin \(o\). Define the reduced cochains at the node by
\begin{equation}\label{eq:transfer-node-defect}
 \mathcal{N}_Q=
 \operatorname{fib}\left(
 g_k(p_{Q*}\mathrm{EKGL}_Q)
   \xrightarrow{o^*}g_k\mathrm{EKGL}_k\right).
\end{equation}
These are ordinary cochains on the affine node. The proper charts
in \eqref{eq:transfer-incidence} instead admit their full supports.

\begin{theorem}[Nodal correction]\label{thm:transfer-node}
In \(\operatorname{CatSH}(k)^{\mathrm{gp}}[1/2]\) there are equivalences
\begin{equation}\label{eq:transfer-node}
 (g_k\mathcal{I}_1^{\mathrm{lat}})^-
 \simeq g_k(p_{Q*}\mathrm{EKGL}_Q)
 \simeq g_k\mathrm{EKGL}_k\oplus\mathcal{N}_Q .
\end{equation}
The summand \(\mathcal{N}_Q\) is nonzero and its affine-line
localization vanishes.
\end{theorem}

\begin{proof}
Let \(C\) be the curve formed from two copies of \(\mathbb{P}^1\) by
identifying \(0\) on either with \(\infty\) on the other. Write
\(p_C:C\to\operatorname{Spec}k\). The involution interchanges the
components and the nodes. First we claim
\[
 \mathcal{I}_1^{\mathrm{lat}}\simeq p_{C*}\mathrm{EKGL}_C .
\]
For a smooth parameter \(B\), the incidence limit asks for perfect
complexes on the two components over \(B\) with identifications on the
nodes. Locally at a node the ring is a pullback
\(A_1\times_{A_0} A_2\) with both maps surjective. Tensoring the
pullback square with \(P^\vee\otimes P'\) for two perfect complexes
proves full faithfulness of restriction. To patch, take bounded
complexes of finite free modules locally at the point. Cancel unit
entries in the differentials until the complexes on residue fields
have zero differential. Represent the given identification over
\(A_0\) by a chain map. It is then invertible in each degree at the
point, hence on a neighborhood. Its matrices lift to invertible
matrices on one branch after shrinking. In the resulting bases the
differentials agree over \(A_0\), so their matrices patch over the
pullback. The upper Tor bound is detected on residue fibers.
Zariski descent gives the claim on \(B\). Restriction respects all
framed operations and Tate levels, so Lemma~\ref{lem:catcoeff}
gives the asserted equivalence.

We now construct a map in the stated category. Let \(U\) and
\(\sigma U\) be the complements of the two nodes, with \(U\simeq Q\).
Let \(F\) denote restriction to the first component followed by
\(R\pi_*[1]\) for \(\pi:\mathbb{P}^1\to\operatorname{Spec}k\), and
write \(p_Q^*\) for constant pullback. Use the map
\begin{equation}\label{eq:transfer-comparison}
     p_Q^*g_kF+(1-p_Q^*o^*)\,g_k\operatorname{res}_U
       : (g_k\mathcal{I}_1^{\mathrm{lat}})^-
          \longrightarrow g_k(p_{Q*}\mathrm{EKGL}_Q).
\end{equation}
The shift in \(F\) preserves the upper Tor bound, as in
Corollary~\ref{prop:transforms}. The operations on complexes define
maps on the right levels by \eqref{eq:ambient}, since they commute
with parameter pullbacks and with exterior kernel actions.

By Theorem~\ref{thm:geometric-completion}, we may test this map on
nonconnective \(K\)-theory spectra over smooth affine parameters
\(B\), in every Tate degree. In this proof \(K\) denotes nonconnective
algebraic \(K\)-theory, and subscripts \(B\) denote products with
\(B\). The two opens meet in two copies of \(\mathbb{G}_m\).
The sign summand of the Mayer--Vietoris fiber for \(C_B\) is
\[
 \operatorname{fib}\left(
 K(Q_B)\xrightarrow{\partial}K(\mathbb{G}_{m,B})\right).
\]
Indeed a pair of values on the two opens is \((v,-\sigma^*v)\).
The differential is the difference of their restrictions to the
first overlap component. The involution reverses the order of the
two opens, so the value on the second overlap is determined by the
first with the corresponding \v Cech sign. Thus \(\partial\) is
the sum of the two branch restrictions, identifying the coordinates
on the overlap by inversion when needed.

Each restriction factors through \(K(\mathbb{A}^1_B)\). Regularity
of \(B\) identifies this spectrum with \(K(B)\) via evaluation at
zero, so \(\partial\) identifies with \(2j^*o^*\) for the projection
\(j:\mathbb{G}_{m,B}\to B\). Here we use homotopy invariance for
regular schemes, as in \cite[Chapter V, Theorem 6.13]{WeibelTransfer}.
The projection of the fiber onto the reduced part of \(K(Q_B)\)
is split surjective, with fiber \(\operatorname{fib}(2j^*)\).
The second term of \eqref{eq:transfer-comparison} is this projection.

To check the first term on that fiber, restrict the two-open diagram
to the first projective line. The map on the two affine charts
sends \(v\in K(B)\) to \((v,-v)\), and the map on the overlap
is the identity. The ordinary \v Cech arrow for the line is
\[
 K(B)^2\longrightarrow K(\mathbb{G}_{m,B}),\qquad
 (v,w)\longmapsto j^*(v-w).
\]
Its diagonal summand gives the constant classes and its
antidiagonal summand has fiber \(\operatorname{fib}(2j^*)\).
The latter is the reduced projective-line summand, since evaluation
at \(0\) and \(\infty\) agrees by the projective bundle formula.
The generator \([\mathcal{O}]-[\mathcal{O}(-1)]\) identifies it with
\(K(B)\), and \(R\pi_*[1]\) acts on this generator by \(-1\).
This proves that \eqref{eq:transfer-comparison} is an equivalence.
Constant pullback splits \(o^*\), giving the second equivalence
in \eqref{eq:transfer-node}.

For nonvanishing set \(A=k[x,y,s]/(xy)\). The elementary matrices
\(a=1+sxE_{12}\) and \(b=1+yE_{21}\) commute. The bar cycle
\([a\mid b]-[b\mid a]\) defines a class in
\(H_2(E(A),\mathbb{Z})=K_2(A)\), where \(E(A)\) is the stable
elementary group \cite[Chapter III, Theorem 5.5]{WeibelTransfer}.
It vanishes at \(s=0\) and on restriction to the node. To detect it,
write \(\overline v\) for evaluation at \(x=y=0,\ s=1\) and set
\[
 d_x(v)=\overline{\partial_x v}\,\overline v^{-1},\qquad
 d_y(v)=\overline{\partial_y v}\,\overline v^{-1}.
\]
Differentiation followed by evaluation kills the ideal \((xy)\).
Both functions are crossed homomorphisms for conjugation by
\(\overline v\). Invariance of the trace pairing gives the
two-cocycle with values in \((k,+)\)
\[
 (v,w)\longmapsto
 \operatorname{tr}\big(d_x(v)\overline v\,d_y(w)\overline v^{-1}\big).
\]
It pairs with the displayed cycle to give \(1\). The class therefore
survives inversion of two, and in characteristic zero it also
survives rationalization. In particular the reduced summand has a
nonconstant class on the affine-line parameter. Finally the morphism
\((s,x,y)\mapsto(sx,sy)\) on \(\mathbb{A}^1\times Q\) gives a homotopy
between the identity and constant pullback after restriction to the
node. Its pullback on cochains contracts \(\mathcal{N}_Q\) after
affine-line localization.
\end{proof}

\subsection{Persistence under increasing contact}

\begin{theorem}\label{thm:transfer-contact}
For every \(r\geq1\), \(g_k\mathcal{I}_1^{\mathrm{lat}}\) is a
deck-equivariant retract of \(g_k\mathcal{I}_r^{\mathrm{lat}}\).
In particular \(\mathcal{N}_Q\) is a direct summand of
\((g_k\mathcal{I}_r^{\mathrm{lat}})^-\) after inversion of two.
\end{theorem}

\begin{proof}
Use Lemma~\ref{lem:transfer-final}. In the upper lattice chart
\(X_r\), let \(X_r^{\mathrm{cyc}}\) be the open set of lattices whose
image modulo \(u\) is a line. Such a lattice is generated modulo
\(u^rO\) by a primitive vector. On the open where the first coordinate
is a unit we can write the vector uniquely as \((1,z)\) for
\(z\in k[u]/(u^r)\). The second chart interchanges the coordinates.
These are scheme charts, obtained by requiring the projection of
the universal subspace to one factor of \(O/u^rO\) to be an
isomorphism and taking the graph of a \(u\)-linear map. In particular
\(X_r^{\mathrm{cyc}}\to\mathbb{P}^1\), recording the residue line, is
smooth with fibers \(\mathbb{A}^{r-1}\).

Consider the point \(N\) and the section \(s\) given by
\[
 \begin{aligned}
 N&=k[[u]](1,1)+u^{r-1}O\in X_{r-1},\\
 s([a:b])&=k[[u]](a+ub,b+ua)+u^rO\in X_r .
 \end{aligned}
\]
For \(r=1\) take \(N=O\). The section is closed in \(X_r\) by
properness. In the cyclic open, \(D_0X_{r-1}\) and \(D_1X_{r-1}\)
are the fibers over \([0:1]\) and \([1:0]\), respectively. The section
meets these fibers at \(D_0N\) and \(D_1N\). Both intersections are
Tor-independent, since the parameter of the point on the base pulls
back to a local parameter on the section. The point \(N\) is smooth
on its chart, and \(s\) is a regular immersion into the smooth open.
Consequently the pushforwards along \(s\) and along \(N\) preserve
perfect complexes. Derived base change at the two points assembles
them into a morphism
\[
       J:\mathcal{I}_1^{\mathrm{lat}}\longrightarrow
                  \mathcal{I}_r^{\mathrm{lat}} .
\]

For the reverse morphism use the projective incidence variety
\[
 H_r=\{M\subset L\subset O\mid
       \dim_k(O/L)=1,\ \dim_k(L/M)=r-1\}
\]
with its reduced structure and maps
\(h:H_r\to X_r\), \(p:H_r\to\mathbb{P}^1\) forgetting \(L\) and \(M\),
respectively. The universal lattice \(L\) has a basis locally on the
line. For instance over residue lines \([1:z]\), take \((1,z)\)
and \((0,u)\). Thus \(p\) is locally a product with \(X_{r-1}\).
Its two coordinate fibers map by \(h\) to the two branch
immersions. Over \(X_r^{\mathrm{cyc}}\) the unique intermediate lattice
is the inverse image of the residue line, so \(h\) is an isomorphism
there.

For clarity, \(\dim X_d=d\). In fact a surjective projective
tower onto \(X_d\) is obtained by choosing \(d\) successive
colength-one sublattices, each parametrized by a projective line.
Every finite-length quotient admits a composition series over
\(k[[u]]\), and the cyclic chart has dimension \(d\). It follows
that the functors on the two levels
\[
        Rp_*Lh^*[r-1],\qquad R\Gamma(X_{r-1},-)[r-1]
\]
preserve the upper Tor bound zero. Indeed on a smooth parameter the
pushforwards are perfect and commute with base change by proper
flatness \cite[Lemma 36.30.4]{St}, and fiber cohomology has upper
bound \(r-1\) before the shift. On a parameter the second functor
means the corresponding relative direct image. The projection
formula and base change make both functors compatible with the
external kernels in \eqref{eq:ambient}. Base change for \(p\) at the
coordinate points gives the required comparison along each arrow.
We get a morphism
\[
        R:\mathcal{I}_r^{\mathrm{lat}}\longrightarrow
                    \mathcal{I}_1^{\mathrm{lat}} .
\]
All operations are identical on the two deck copies.

Since the lift of \(s\) to \(H_r\) is a section of \(p\), the upper
component of \(RJ\) is shift by \(r-1\). The lower component is the
same shift by evaluation of the skyscraper at \(N\). These identifications
agree on the two arrows by the composition law for base change, so
\(RJ\) is the common shift on the glued complexes on \(C\).
After \(g_k\) it acts by \((-1)^{r-1}\) by additivity. Multiplying
\(g_kR\) by that sign gives the asserted retraction.
\end{proof}

In Example~\ref{ex:transfer-field} this applies with \(r=e\), including
wild indices. The group-completed coefficient \(g_k\mathrm{EKGL}_k\)
is affine-line invariant by the geometric comparison and regularity
of the smooth tests. The same holds for its Tate twists. An
affine-line invariant object cannot have a nonzero retract killed by
affine-line localization. Thus a formula identifying the sign
cochains with a Tate twist of the normalization coefficient would
fail already on split branches. The calculation proves this after
inverting \(2\) in odd characteristic and rationally in characteristic
zero. The cocycle above does not detect a rational obstruction in
positive characteristic. At contact one, \eqref{eq:transfer-node}
describes the whole correction. At higher contact the retraction
detects a summand and leaves open the calculation of its complement.

\subsection{A geometric obstruction for flags}

Let \(k\) now be algebraically closed, \(\mathcal{O}=k[[t]]\), and
\[
 \widetilde R=\prod_{i=0}^{f-1}k[[u_i]]
\]
a finite free \(\mathcal{O}\)-algebra of rank \(n\), with \(t\)
of positive order in every factor. Assume \(R=\mathcal{O}[\gamma]\)
is an order in \(\widetilde R\), i.e.\ the inclusion becomes an
isomorphism after inverting \(t\). Let
\(\delta=\dim_k(\widetilde R/R)\) and let \(m>1\) divide \(f\).
Fix a composition \(\alpha=(\alpha_1,\ldots,\alpha_l)\) of \(n\).

For \(0\leq d\leq\delta\), define \(X_{d,\alpha}\) to be the
reduced variety of \(R\)-stable \(\mathcal{O}\)-lattices
\(M\subset\widetilde R\) of colength \(d\) with a \(\gamma\)-stable
flag in \(M/tM\) of successive dimensions \(\alpha_1,\ldots,\alpha_l\).
These varieties are projective. Indeed one first imposes stability
under \(t\) and \(\gamma\) in the Grassmannian of subspaces modulo
\(t^d\widetilde R\). The universal lattice modulo \(t^{d+1}\widetilde R\)
is the inverse image of the universal subspace. Its endomorphism
\(t\) has constant rank since \(M/tM\) has dimension \(n\). On the
reduced base its cokernel is a vector bundle, so the flag conditions
cut out a closed locus in a relative flag variety.

For \(\boldsymbol b=(b_0,\ldots,b_{f-1})\in\mathbb{N}^f\) let
\(D_{\boldsymbol b}\) multiply the \(i\)-th branch by \(u_i^{b_i}\).
It identifies \(M\) with its image as an \(R\)-module and transports
the flag under this identification. The resulting maps are morphisms
of the reduced varieties. In the finite windows they are obtained
by taking the preimage of the universal subspace at the larger
cutoff, then the image of the fixed multiplication map. These images
have constant rank, and the induced maps on the flag bundles compose
by multiplication. Put
\[
 |\boldsymbol b|=\sum_i b_i,\qquad
 \chi(\boldsymbol b)=\sum_i i b_i\pmod m .
\]
Place \(X_{\delta-s,\alpha}\) at \((s,j)\) for
\(0\leq s\leq\delta\), \(j\in\mathbb{Z}/m\). The arrows are
\[
 (s,j)\longrightarrow (s-|\boldsymbol b|,j-\chi(\boldsymbol b))
 \qquad (|\boldsymbol b|\leq s),
\]
acting by \(D_{\boldsymbol b}\), with composition by addition. Define
\(\mathcal{I}_{m,\alpha}^{\mathrm{flag}}\) as the limit of the proper
pair cochains on the opposite of this finite category. The cyclic
group \(C_m\) acts by translation on \(j\).

\begin{proposition}[The regular representation in the flag diagram]
\label{prop:transfer-flags}
The object \(g_k\mathcal{I}_{m,\alpha}^{\mathrm{flag}}\) admits a
\(C_m\)-equivariant retract isomorphic to
\[
              \bigoplus_{j\in\mathbb{Z}/m} g_k\mathrm{EKGL}_k
\]
with the regular permutation action. In particular, after rational
scalar extension to a splitting field of \(C_m\), every primitive
character summand is nonzero, even after affine-line localization.
\end{proposition}
\begin{proof}
The locus \(\widetilde R M=\widetilde R\) in \(X_{\delta,\alpha}\)
is open, as each branch must have nonzero image in its residue field.
It contains \(R\) with a flag obtained by grouping an invariant full
flag of \(\gamma\) on \(R/tR\). Such a full flag exists by triangularization
over \(k\). The variety is reduced, so this nonempty open has a smooth
\(k\)-point \(v\). Every nonidentity arrow arriving at level \(s=0\)
has image disjoint from this open, since at least one exponent
\(b_i\) is positive.

For each label \(j\), push the coefficient along \(v\) on its level
zero chart and use zero at all other vertices. The skyscraper is
perfect because \(v\) is smooth. All required restrictions along
nonidentity arrows are zero with a contractible space of zero
identifications, giving a coherent map to the limit. Summing over
\(j\) produces an equivariant map from the regular permutation object
before group completion. For the reverse map evaluate at the level
zero vertices and use proper pushforward shifted by
\(\dim X_{\delta,\alpha}\). The same perfectness and base change
argument as in Theorem~\ref{thm:transfer-contact} applies. The
composite is the indicated common shift on the diagonal with zero
off-diagonal entries. After \(g_k\) the corresponding sign gives the
inverse correction. Each character of the regular representation
contains a copy of the extended coefficient, which remains nonzero
by its rank on the point and its affine-line invariance.
\end{proof}

For example, a substitution \(x_i\mapsto x_i^m\) in a polynomial
has zero coefficient at \(x_1^{\alpha_1}\cdots x_l^{\alpha_l}\) if
one part of \(\alpha\) is indivisible by \(m\). The proposition rules
out interpreting such a coefficientwise zero as geometric vanishing
of the primitive incidence cochains. In descending a split diagram,
permutations of the flag data can instead give zero trace on a
nonzero object.

\section[Character transfer and lattice filtrations]{Character transfer and the filtration by normalized colength}
\label{sec:character-transfer}

We now compute the character weights in the preceding diagram over
the residue field. We first identify its successive fibers in
\(\operatorname{CatSH}\). For the arithmetic identity we use the
spherical fundamental lemma for automorphic induction and a
spanning argument for compact traces. This makes the normalization
independent of a choice of conventions for symmetric-function
operators.

\subsection{The arithmetic data and the categorical filtration}

Let \(F\) be a nonarchimedean local field with residue field
\(k=\mathbb F_q\), uniformizer \(t\), and let \(E/F\) be a finite
separable field extension of degree \(n\) and residue degree \(f\).
Fix \(\gamma\in\mathcal O_E\) with \(F[\gamma]=E\). For \(m\mid f\)
let \(F_m\subset E\) be the unramified extension of \(F\) of degree
\(m\), and put
\[
 R_m=\mathcal O_{F_m}[\gamma],\qquad
 \delta_m=\operatorname{length}_{\mathcal O_{F_m}}(\mathcal O_E/R_m),
 \qquad R=R_1,\quad \delta=\delta_1 .
\]
In this section the subscript on \(R_m\) specifies the field of
scalars. We use the term \emph{normalized} for \(R\)-lattices
\(M\subset\mathcal O_E\) satisfying \(\mathcal O_E M=\mathcal O_E\).
Write \(d(M)=\operatorname{length}_{\mathcal O_F}(\mathcal O_E/M)\).
Every such \(M\) contains a unit, hence a unit multiple of \(R\).
It follows that \(d(M)\leq\delta\). Over a geometric residue field
one chooses a linear combination avoiding the finitely many proper
subspaces given by zero projection to a residue factor. This proves
the same bound there.

Suppose first that \(F=k((t))\). Use the split varieties
\(X_{d,\alpha}\) of Section~\ref{sec:ramified}, with their natural
descent to \(k\), and write \(X_{d,\alpha}^{\mathrm{sat}}\) for the
open of normalized lattices with the indicated flags. Choose the
branch coordinates from a single uniformizer of \(E\). Order the
branches so that the \(q\)-power Frobenius sends \(i\) to \(i+1\).
For the incidence diagram take the action on vertices
\[
       (s,j)\longmapsto (s,j+s)\quad\bmod m .
\]
Indeed \(\chi(\operatorname{Frob}\boldsymbol b)=
\chi(\boldsymbol b)+|\boldsymbol b|\) modulo \(m\), since \(m\mid f\).
This gives descent of the simplicial scheme whose degree \(a\)
is the disjoint union of the initial charts of the strings of
\(a\) composable arrows. In degree zero these are the vertex charts.
The first face applies the first arrow, and the others compose or
forget arrows. This is finite Galois descent of projective schemes
with permuted components, and there are no nondegenerate strings
above degree \(\delta\). Apply \(\mathrm{EKGL}_{c,k}^{\mathrm{pair}}\)
contravariantly and take the limit. This defines
\(\mathcal I_{m,\alpha}^{\mathrm{flag}}\) over \(k\) directly. We
make no general \'etale descent assumption on categorical spectra.

On a split chart put \(c_i(M)=\min\operatorname{ord}_{u_i}\operatorname{pr}_i(M)\).
Dividing by \((u_i^{c_i(M)})_i\) gives a normalized lattice of colength
\[
 d_{\mathrm{sat}}(M)=d(M)-\sum_i c_i(M).
\]
The condition \(d_{\mathrm{sat}}(M)\leq d\) is closed. It is a finite
union of conditions that the projections lie in prescribed powers
of the maximal ideals. It is preserved and reflected by every arrow.
Use its reduced closed subdiagrams to define
\(\mathcal I_{m,\alpha,\leq d}^{\mathrm{flag}}\), with the term at
\(-1\) equal to zero. Write \(T_{m,s}\) for the finite \'etale
\(k\)-scheme with geometric set \(\mathbb Z/m\) and Frobenius
translation by \(s\).

\begin{proposition}[The normalized layers]\label{prop:transfer-layers}
There are deck-equivariant fiber sequences in \(\operatorname{CatSH}(k)\)
\begin{equation}\label{eq:transfer-layers}
 \mathrm{EKGL}_{c,k}^{\mathrm{pair}}
   (X_{d,\alpha}^{\mathrm{sat}}\times T_{m,\delta-d})
 \longrightarrow\mathcal I_{m,\alpha,\leq d}^{\mathrm{flag}}
 \longrightarrow\mathcal I_{m,\alpha,\leq d-1}^{\mathrm{flag}} .
\end{equation}
\end{proposition}
\begin{proof}
On the exact stratum the vector \(\boldsymbol c=(c_i)\) is locally
constant on each chart. The lower bounds on each \(c_i\) are closed
conditions and their sum is fixed. Division by the branch powers
identifies each piece with \(X_{d,\alpha}^{\mathrm{sat}}\), transporting
the flag as well. The adjusted label \(j+\chi(\boldsymbol c)\) is
invariant along the arrows. Under Frobenius it increases by
\(s+|\boldsymbol c|=\delta-d\). Once the adjusted label is fixed,
the remaining diagram is indexed by
\[
 \{\boldsymbol c\in\mathbb N^f:\ |\boldsymbol c|\leq\delta-d\}
\]
with coordinatewise increasing arrows, all acting as the identity
in the normalized coordinates. Prepending the zero vector gives
a simplicial contraction over the normalized chart and its label.
This contraction commutes with Frobenius, so descends with the
diagram. The exact-stratum cochains therefore totalize to the
left term of \eqref{eq:transfer-layers}. Apply
Proposition~\ref{prop:literalloc} at each simplicial degree and use
commutation of limits with fibers.
\end{proof}

On the finite permutation module of the label set choose the
character line on which translation by one acts as \(\zeta^{-1}\).
The Frobenius scalar on that line is \(\zeta^{d-\delta}\).
This calculation concerns the geometric labels of the layers.
Replacing the limit defining the incidence cochains by a limit
after group completion could lose the term of
Theorem~\ref{thm:transfer-node}.

\subsection{The flag-valued fundamental lemma}

For an endomorphism \(A\) over a finite field define
\[
 \Phi_A(X)=\sum_\alpha \#\operatorname{Flag}_\alpha(A)\,X^\alpha
\]
by taking all weak compositions of its dimension in any given
number of variables, with zero steps allowed. The flags are
invariant under \(A\). This polynomial is symmetric and compatible
with appending a zero variable. To interchange two adjacent
increments, fix the remaining flag. On the relevant subquotient,
duality exchanges the two complementary dimensions and replaces the
operator by its transpose, which is similar to the original operator.
Define the homogeneous symmetric function
\[
 P_{\gamma,F}(X;z)
   =\sum_{M\ \mathrm{normalized}}z^{d(M)}
        \Phi_{\gamma\mid M/tM}(X).
\]
The sum is finite by the colength bound. Over \(F_m\) use normalized
\(R_m\)-lattices, \(\mathcal O_{F_m}\)-length and \(\mathbb F_{q^m}\)-flags.
Let \(\psi_m\) denote the substitution \(X_i\mapsto X_i^m\).

\begin{theorem}[Character transfer with invariant flags]
\label{thm:transfer-character}
If \(\zeta\) has exact order \(m\mid f\), then
\begin{equation}\label{eq:transfer-character}
 \boxed{\displaystyle
 \zeta^{-\delta}P_{\gamma,F}(X;\zeta)
       = q^{\delta-m\delta_m}\,\psi_m P_{\gamma,F_m}(X;1).}
\end{equation}
In particular the coefficient of \(X^\alpha\) vanishes unless
\(m\) divides every part. In one variable at \(X_1=1\), the right
side counts normalized \(R_m\)-lattices with the displayed factor.
For \(E/F\) unramified and \(m=n\) this gives \(q^\delta\), in the
charge convention opposite to size in \cite{DrinfeldLattice}.
\end{theorem}

\begin{proof}
The case \(m=1\) is immediate. Replacing \(\gamma\) by
\(\gamma+c\) for \(c\in\mathcal O_F\) leaves the data unchanged.
Choose \(c\) so that \(\gamma\) becomes a unit. Write \(h=n/m\).

\paragraph{The vanishing.}
View a flag as an ascending chain from \(tM\) to \(M\) of
successive lengths \(\alpha_i\). Extend it periodically by
multiplication by \(t^{-1}\). Rotating the first step to the end
replaces \(M\) by \(t^{-1}M_1\), where \(M_1\) is the first step
above \(tM\). This decreases the colength by \(\alpha_1\).
Normalization by a power of a uniformizer of \(E\) changes colength
by a multiple of \(f\). Rotation is a bijection on chains modulo
these translations and preserves stability. Since the count is
symmetric in the increments, multiplication by
\(\zeta^{-\alpha_1}\) fixes the coefficient. Permuting the increments
proves the assertion.

\paragraph{From spherical functions to parahoric functions.}
First take \(F\) of characteristic zero. Put \(G=\operatorname{GL}_n(F)\)
and \(H=\operatorname{GL}_h(F_m)\), using integral bases compatible
with \(\mathcal O_E\). Give each standard maximal compact subgroup
and \(\mathcal O_E^\times\) volume one. Use the character
\(\varepsilon(g)=\zeta^{\operatorname{ord}_t\det g}\) on \(G\).
It is trivial on the common centralizer \(E^\times\), since norm
valuations are multiples of \(f\). Denote the orbital integrals of
\(\gamma\) with measure on \(E^\times\backslash G\) weighted by
\(\varepsilon\), and on \(E^\times\backslash H\) with no weight,
by \(I_G^\varepsilon\) and \(I_H\), respectively.

For a composition \(\beta\) of \(h\), let \(e_\beta\) be the
indicator of the standard parahoric stabilizing the flag of
type \(\beta\) modulo \(t\), divided by its volume. We claim that
\begin{equation}\label{eq:transfer-parahoric}
  \Delta(\gamma) I_G^\varepsilon(e_{m\beta})=I_H(e_\beta).
\end{equation}
Here \(\Delta\) is the transfer factor in
\cite[\S II.4]{WaldTransfer}. We detail the passage to parahorics,
since the spherical fundamental lemma by itself concerns different
test functions.

For a partition \(\lambda\vdash h\) write \(L_{G,\lambda}\) and
\(L_{H,\lambda}\) for the compact determinant-valuation-zero traces
of the twisted and ordinary induced Steinberg representations of
\cite[\S\S III.3--4]{WaldTransfer}. In that notation the extension
degree is our \(m\) and the smaller rank is our \(h\).
The following are the precise inputs.
\begin{enumerate}
\item Proposition III.4 there, with determinant valuation zero,
expresses \(I_G^\varepsilon\) and \(I_H\) on Iwahori-biinvariant
functions as linear combinations of the respective \(L_\lambda\),
with coefficients depending on \(\gamma\). It applies to our compact
regular element. No tame germ recurrence is required here.
\item Corollary VIII.3 gives
\(L_{G,\lambda}(v)=L_{H,\lambda}(bv)\) for spherical \(v\) and the
Satake homomorphism \(b\) of \S II.3. Lemma V.11 with parameters
\(d=0,e=1\) gives
\(L_{G,\lambda}(e_{m\beta})=L_{H,\lambda}(e_\beta)\).
Indeed both traces there are the same symmetric-function pairing.
\item The spherical fundamental lemma for automorphic induction
gives \(\Delta(\gamma) I_G^\varepsilon(v)=I_H(bv)\)
\cite[Theorem 3.2.1]{HLOrbital}, \cite{HLCharacter}.
Here \(F_m/F\) is unramified and \(\gamma\) is absolutely regular
semisimple in \(G\), by separability and \(F[\gamma]=E\).
This input allows wild ramification of \(E/F_m\).
\end{enumerate}

We check that the vectors \((L_{H,\lambda}(bv))_{\lambda\vdash h}\)
span. On symmetric Laurent polynomials the map \(b\) sends the
power sum of exponent \(mi\) to \(m\) times the power sum of exponent
\(i\), for every nonzero integer \(i\). Hence it is onto.
For each partition \(\mu\vdash h\) take the orbit sum of the
monomial whose exponents, for each part \(c\) of \(\mu\), are
\[
                  c-1,\ \underbrace{-1,\ldots,-1}_{c-1}.
\]
This has total exponent zero. Apply Lemma VIII.2 and the truncation
in \S I.11 of \cite{WaldTransfer} to \(H\) with trivial character.
For trace \(\lambda\) retain exactly those permutations of the
exponents for which partial sums vanish at the block ends of
\(\lambda\) and are strictly positive elsewhere. Evaluate at the
positive entries \( (q^m)^{i-(c+1)/2}\), \(1\leq i\leq c\), in
each block of size \(c\) of \(\lambda\), and multiply by
\((-1)^{h-\ell(\lambda)}\), where \(\ell(\lambda)\) counts its parts.
Each zero-sum block must use \(c-1\) negative entries for every
positive entry \(c-1\) that it contains. Every zero exponent
accounts for a part of size one. Thus \(\lambda\) is a coarsening
of \(\mu\). On the diagonal the displayed ordering in each block
contributes, and all contributions have the same sign. The matrix
is triangular with nonzero diagonal. This proves spanning.
The coefficients in the two trace expansions must therefore agree
after multiplying those for \(G\) by \(\Delta(\gamma)\). Evaluation
at the parahorics proves \eqref{eq:transfer-parahoric}.

\paragraph{Normalization of the factor.}
Let \(P\) be the characteristic polynomial of \(\gamma\) over \(F_m\).
For distinct embeddings \(\sigma,\tau\) of \(F_m/F\) put
\[
       r_{\sigma,\tau}=
       \operatorname{ord}_t\operatorname{Res}(\sigma P,\tau P).
\]
Comparing the discriminants of the power bases and integral bases
gives
\[
       \sum_{\{\sigma,\tau\}}r_{\sigma,\tau}=\delta-m\delta_m .
\]
Indeed the power-basis index contributes twice its length to the
discriminant valuation. The integral discriminants cancel by the
tower formula since \(F_m/F\) is unramified. The discriminant of
\(\prod_\sigma\sigma P\) contributes twice each unordered resultant
valuation. By \cite[\S 3.2]{HLOrbital}, the absolute-value part of
\(\Delta\) is \(q^{-(\delta-m\delta_m)}\) since \(\gamma\) is a
unit. The sign is one for odd \(m\), and for even \(m\) is
\((-1)^{r_{1,\sigma_+}}\) with \(\sigma_+\) the element of order two.
The Galois orbits of unordered pairs have size \(m\) except for
the antipodal orbit of size \(m/2\) when \(m\) is even. Thus the
sign is exactly \(\zeta^{-\delta}\).

Finally the orbital integral of the normalized parahoric counts
stable lattice flags. In fact each double coset for \(E^\times\)
and the parahoric contributes the reciprocal volume of its
stabilizer in \(E^\times\), times its character weight. Normalizing
the lattice reduces this to the size of its
\(\mathcal O_E^\times\)-orbit times \(\zeta^{d(M)}\) on the \(G\)-side,
and to its orbit size on the \(H\)-side. Stability under the unit
\(\gamma\) gives equality of the corresponding lattices under
multiplication by \(\gamma\), since its determinant is a unit.
Substituting in \eqref{eq:transfer-parahoric} proves the coefficient
of \(X^{m\beta}\).

\paragraph{Equal characteristic.}
Suppose \(F=k((t))\). Choose \(N>\delta+1\).
The characteristic-zero field obtained by adjoining a root \(\pi\)
of \(Z^N-p\) to \(\operatorname{Frac}W(k)\), where \(p=\operatorname{char}k\),
has truncated integer ring \(k[t]/t^N\) modulo \(\pi^N\).
The same holds compatibly over each unramified subfield. Write the
totally ramified extension \(E/F_f\) by an Eisenstein polynomial,
lift its coefficients modulo \(t^N\) to the corresponding unramified
degree-\(f\) extension in characteristic zero, and lift \(\gamma\)
in the resulting integral power basis. The truncated integer rings
of the extensions agree with all scalar actions. The determinant
of the power basis of \(\gamma\) has valuation \(\delta<N\), so
the lift is again a generator with the same index. The same argument
applies over \(F_m\), since \(m\delta_m\leq\delta\).
All contributing lattices contain \(t^\delta\mathcal O_E\), and
their flags and operators are determined modulo
\(t^{\delta+1}\mathcal O_E\). Saturation is detected by reduction
modulo the maximal ideal of the extension. Consequently the two
finite counts, including every flag and its weight, are unchanged
by the lift. This proves \eqref{eq:transfer-character}.
\end{proof}

\subsection{Elliptic endoscopy for the norm-one torus}
\label{sec:rank-one-endo}

Suppose \(E/F\) is unramified quadratic. Choose
\(\mathcal O_E=\mathcal O_F[\theta]\) with irreducible residue
polynomial of degree two, and write \(\gamma=a+b\theta\),
\(c=\operatorname{ord}_t b\). By elementary divisors the normalized
lattices are
\[
        M=\mathcal O_F v+t^d\mathcal O_E,\qquad v\in\mathcal O_E^\times.
\]
The vectors \(v,\theta v\) form an integral basis, so stability is
equivalent to \(0\leq d\leq c\). These are the vertices in the ball
of radius \(c\) about the standard vertex in the tree of homothety
classes. For a regular element of the unramified norm-one torus
in \(\operatorname{SL}_2(F)\), the two determinant parities are the
two vertex types. With the norm-one torus and the standard maximal
compact of volume one, their signed fixed-vertex count is the
difference of the two conjugate orbital integrals of the maximal
compact indicator. Indeed \(\operatorname{SL}_2(F)\) is transitive
on each type, the odd type is obtained by conjugation by
\(\operatorname{diag}(t,1)\), and an orbit contributes the index
of the vertex stabilizer in the torus.

Let \(P_0=\operatorname{Spec}k\) and let \(P_d\) for \(d>0\) be the
Greenberg scheme of free lines with free quotient over
\(\mathcal O_F/t^d\). Thus \(P_d(k)\) parametrizes the above shell.
There is an open chart \((1,z)\) isomorphic to \(\mathbb A^d_k\)
and a reduced closed complement \(D_d\) given in the chart \((w,1)\)
by \(\bar w=0\), isomorphic to \(\mathbb A^{d-1}_k\).
In mixed characteristic use integral power coordinates in a
uniformizer over \(W(k)\). Modulo \(t^d\) these coordinates are
truncated Witt vectors of lengths summing to \(d\), and the residue
is the first coordinate of the constant term. Thus the assertion
uses an ordinary affine chart even in mixed characteristic.

\begin{proposition}[Categorical cancellation on the elliptic shells]
\label{prop:elliptic-shells}
Starting with \(\mathcal B_0=\mathrm{EKGL}_k\), form in
\(\operatorname{CatSH}(k)\)
\[
 \mathcal B_d=\operatorname{fib}\big(
 \mathrm{EKGL}_{c,k}^{\mathrm{pair}}(P_d)
       \longrightarrow
 \mathrm{EKGL}_{c,k}^{\mathrm{pair}}(D_d)
                  \simeq\mathcal B_{d-1}\big).
\]
The arrow is restriction and the last identification is inductive
in the chosen coordinates. Then
\(\mathcal B_d\simeq\mathrm{EKGL}_{c,k}^{\mathrm{pair}}(\mathbb A^d_k)\)
for every \(d\), with the restriction maps in the displayed fibers.
\end{proposition}
\begin{proof}
The degree-zero assertion is the point calculation. At degree \(d>0\)
the closed complement is the affine chart of dimension \(d-1\)
identified with the preceding fiber by induction. Its open complement
has dimension \(d\) and is affine space. Apply
Proposition~\ref{prop:literalloc} to this pair.
The corresponding recurrence for cardinalities gives
\(\sum_{d=0}^c(-1)^d\#P_d(k)=(-1)^c q^c\). This is a categorical
calculation for the arithmetic shells. After splitting the torus
the full geometric lattice locus has additional vertices, as in
Section~\ref{sec:ramified}.
\end{proof}

\subsection{Integral lattices at a single depth}

For comparison suppose \(E/F\) is unramified of degree \(n\) and
\(\gamma=a+t^c\beta\), where \(\bar\beta\) has degree \(n\) over
\(k\). The power basis shows \(\delta=c\binom n2\).
For a nondecreasing tuple of elementary divisors
\(0=\lambda_1\leq\cdots\leq\lambda_n\) put
\[
 \begin{split}
 \operatorname{Hess}_\lambda(\bar\beta)
   &=\{(F_i)_{i\geq0}:
       F_i\subseteq F_{i+1},\
       \dim F_i=\#\{j:\lambda_j\leq i\},\
       \bar\beta F_i\subseteq F_{i+c}\},\\
 a_\lambda&=\sum_{i<j}
          \min\{c,\max(\lambda_j-\lambda_i-1,0)\}.
 \end{split}
\]
The shell has \(q^{a_\lambda}\#\operatorname{Hess}_\lambda(\bar\beta)(k)\)
points. A gap greater than \(c\) forces a nontrivial invariant
subspace, so only tuples with successive gaps at most \(c\) occur
in the rational count.

Indeed, write the lattice in a moving integral basis with generators
\(t^{\lambda_i}v_i\). Reduction of the basis gives the displayed flag.
At positive digit \(s\) a basis change \(1+t^s Z\) has free entries
\(Z_{ji}\) with \(\lambda_j-\lambda_i>s\), modulo changes preserving
the lattice. Stability prescribes the entries of
\([\bar\beta,Z]\) in positions with
\(\lambda_j-\lambda_i>s+c\), in the reduced moving basis.
Discarded variables do not affect the equations by the flag condition.
The linear map is surjective. A functional annihilating the image
is represented under the trace pairing by a strictly triangular
matrix centralizing \(\bar\beta\), hence zero by regular semisimplicity.
Summing the dimension differences gives \(a_\lambda\).

In equal characteristic these digit choices form successive affine
bundles locally on the flag base, by choosing bases on flag charts
and splitting the constant-rank linear maps. The same calculation
in mixed characteristic computes points by successive lifts over
the residue field. The argument for surjectivity at digit zero gives
smoothness of the projective flag base by the tangent criterion.
Over \(k_f=\mathbb F_{q^f}\), a one-parameter subgroup with distinct
weights in an eigenbasis has isolated fixed points there. The
Bia\l ynicki-Birula decomposition therefore gives an affine paving
after this extension \cite[Theorem 3.5]{BrosnanTransfer}. On any
bounded union of whole shells one obtains a finite filtration by
these pieces, ordering elementary divisors by the rank conditions
on reduction modulo powers of \(t\). Open conditions of saturation
on the individual geometric branches may cut the pieces. We treat
such open varieties separately below.

\subsection{The recursive operator at a ramified slope}

We give a finite construction of the operator, including the
equations used to calculate its coefficients. We work first with
rational points. Whenever varieties of lattices or relative flags
are used in the geometric assertions about the recursion we take
equal characteristic and reduced strata.

If \([k(\bar\gamma):k]=d\), the order contains
\(\mathcal O_{F_d}\). Indeed Hensel lifting of the residue generator
in the complete order gives the unramified coefficient extension.
An invariant flag is then a flag over \(k_d=\mathbb F_{q^d}\),
since the lifted generator belongs to the algebra of \(\gamma\)
over \(\mathcal O_F\). Hence
\[
 P_{\gamma,F}(X;z)=\psi_d P_{\gamma,F_d}(X;z^d),\qquad
 \delta=d\delta_d .
\]
Subtracting the lifted residue reduces to positive valuation.

In a recursive step work with the full order
\(R=C_k[[x,y]]\subset\mathcal O_E\), meaning the closed subring
generated by two elements of positive valuation and the coefficient
ring \(C_k=k\) or \(W(k)\), with residue field \(k\). In mixed
characteristic require \(p=x^B V\) for some \(B>0\) and \(V\in R^\times\).
This holds initially for \(x=t\). Put
\[
 n=f\,\operatorname{ord}_E(x),\qquad
 \delta(R)=\operatorname{length}_R(\mathcal O_E/R),
\]
\[
 P_{R;x,y}(X;z)=\sum_M z^{\operatorname{length}_R(\mathcal O_E/M)}
                         \Phi_{y\mid M/xM}(X),
\]
using the current residue degree \(f\), valuation of a uniformizer
equal to one, and normalized \(R\)-lattices. The quotient \(M/xM\)
has dimension \(n\) by comparison with \(\mathcal O_E\) and
cancellation of kernel and cokernel lengths on \(\mathcal O_E/M\).
For \(R=\mathcal O_E\) there is one lattice and \(R/xR\) is
generated by the nilpotent \(y\) over \(k\), hence is \(k[Y]/Y^n\).
The initial value is the complete symmetric function \(h_n\).
If \(y=0\), the full order is already normal, since its maximal
ideal is generated by \(x\).

Write \(\operatorname{ord}_E(y)/\operatorname{ord}_E(x)=a/e\)
in lowest terms and \(n=eh\). Choose \(b>0,\ c\geq0\) with
\(ab-ec=1\). Set
\[
 u=y^e/x^a,\quad \rho=y^b/x^c,\quad
 x=\rho^e u^{-b},\quad y=\rho^a u^{-c},\qquad
 R'=R[\rho,u].
\]
The new residue field is \(k'=k(\bar u)\) of degree \(d\) over \(k\).
Let \(\eta\) be the coefficient lift of \(\bar u\) in \(R'\).
Indeed this finite complete local order contains \(C_{k'}\) by
Hensel lifting. The inverse of \(u\) is in the order, so
\(R'=C_{k'}[[\rho,u-\eta]]\), and in mixed characteristic
\(p=\rho^{eB}\) times a unit.

\begin{lemma}[The normalization exponent]\label{lem:slope-index}
With \(D_{a,e}(h)=ae\binom h2+h(a-1)(e-1)/2\), one has
\[
          \delta(R)=D_{a,e}(h)+d\delta(R').
\]
\end{lemma}
\begin{proof}
As above \(R/xR=k[Y]/Y^n\). Also \(R'/\rho R'\) has dimension
\(h\) over \(k\) and is generated by \(u\), since \(x,y\) vanish
in this quotient. Hence \(1,u,\ldots,u^{h-1}\) is a basis there.
Expand elements of \(R\) in successive \(x\)-digits using the
basis \(1,y,\ldots,y^{n-1}\). The leading \(\rho\)-grades of
\(x^j y^i\) are \(ej+ai\), \(j\geq0,\ 0\leq i<n\).
At each grade the leading terms are consecutive powers of \(u\)
times a common unit, with at most \(h\) terms. Thus leading
coefficients cannot cancel. In the residue class \(ai\bmod e\),
\(0\leq i<e\), the \(h\) strings indexed by \(i+er\),
\(0\leq r<h\), miss respectively
\(\lfloor ai/e\rfloor+ar\) digits before their first terms.
The sum is \(D_{a,e}(h)\), since multiplication by \(a\)
permutes residues modulo \(e\). This calculates
\(\operatorname{length}_R(R'/R)\) and proves the formula.
\end{proof}

\paragraph{Leading flags.}
Fix \(N=R'M\). On the graded spaces
\[
 V_g=\rho^g N/\rho^{g+1}N,\qquad g\in\mathbb Z,
\]
of dimension \(h\) over \(k\), multiplication by \(x\) identifies
grades \(g,g+e\). Multiplication by \(y\) gives isomorphisms
\(Y:V_g\longrightarrow V_{g+a}\) with monodromy
\(T=x^{-a}Y^e=u\) on \(V_0\). Choose a flag with \(l\) increments
on \(M/xM\) and let \(M_j\) be its inverse images. Denote by
\(F_{g,j}\) the image of \(M_j\cap\rho^g N\) in \(V_g\).
Write \(F_g=F_{g,l}\). The leading data consist of the flags
\begin{equation}\label{eq:leading-flags}
 x F_{g-e}=F_{g,0}\subseteq\cdots\subseteq F_{g,l}=F_g,\qquad
 YF_{g,j}\subseteq F_{g+a,j},\qquad k[T]F_0=V_0 .
\end{equation}
Here \(F_g=0\) for \(g<0\). The last condition is Nakayama's
lemma for \(R'M=N\) modulo \(\rho\).
These flags are full by grade \(a(eh-1)\). Indeed the first
\(eh\) powers of \(Y\) on \(F_0\), transported by periodicity,
supply \(h\) consecutive powers of the monodromy in each residue
class, and \(xF_g\subset F_{g+e}\).

Record each increment \(\dim F_{g,j}-\dim F_{g,j-1}\) by that
many pairs \((b_i,l_i)=(g,j)\). There are \(h\) pairs per
residue class modulo \(e\), and \(\alpha_j=\#\{i:l_i=j\}\).
The relative colength of \(M\) in \(N\) is
\(L=\sum_i\lfloor b_i/e\rfloor\), by counting the missing
digits in each periodic string. For \(s>0\) put
\[
 v_s=\#\{(i,j): b_i+s\equiv b_j\bmod e,\quad
       b_i+s<b_j\ \text{or}\ (b_i+s=b_j,\ l_i<l_j)\},
\]
\[
 r=\sum_{s>0}(v_s-v_{s+a}).
\]
In the count the congruence applies to both alternatives.

\begin{lemma}[Lifting the leading data]\label{lem:slope-lifts}
For fixed \(N\) and leading flags \eqref{eq:leading-flags}
there are \(q^r\) lifts. In equal characteristic the lifts are
obtained locally over the incidence variety by successive affine
bundles of ranks \(v_s-v_{s+a}\).
\end{lemma}
\begin{proof}
Choose bases for the leading increments and lift the basis vectors
to generators \(w_i\) of grades \(b_i\). Together the
\(x^j w_i\), \(j\in\mathbb Z,\ b_i+ej\geq0\), give successive
digit bases of \(N\). For an actual lattice use \(j\geq0\)
and, for its \(k\)-th flag step, retain the terms with \(j>0\)
or \(j=0,\ l_i\leq k\). These expansions follow by reducing
successive leading digits. Conversely stability is exactly the
requirement that \(yw_i\) have no terms with \(j<0\) or with
\(j=0\) of color larger than \(l_i\).

Here is the detail about carries in mixed characteristic. Use
Teichm\"uller digits throughout. If the stated expansions for
\(yw_i\) hold, they involve only terms of grade at least \(b_i+a\).
To normalize any sum with coefficients in \(W(k)\), a carry is
a multiple of \(p=x^BV\). Expand \(V\) in \(x,y\) with integral
coefficients and apply the expansions for \(yw_i\) repeatedly.
Every carry raises the grade by at least \(eB\) and introduces
a positive power of \(x\). Thus reduction to any finite grade
terminates and preserves every prescribed flag step. The allowed
expansions form additive subgroups stable under \(x,y\), and
define the required lattice and flag by completeness. All such
digit expansions are unique by independence at the first differing
grade.

At grade increment \(s>0\) change the lifts by a periodic
endomorphism \(Z\) of degree \(s\) on \(\bigoplus_g V_g\).
Changes by the allowed digits in the corresponding flag step
give the same generators up to triangular replacement. Equivalently
one sets those digits to zero successively, subtracting allowed
terms of strictly higher grade. This gives a unique normal form
for the generators and leaves \(v_s\) variables. The equations
at increment \(s\) are the forbidden entries of
\[
                         YZ-ZY
\]
in degree \(s+a\), with a prescribed right side from earlier
digits. This follows by changing the generators and the basis
in which \(yw_i\) is expanded. Products of two changes and carries
involving a new digit affect only higher grades. The leading
incidence ensures that discarded variables map to zero in the
forbidden entries.

The resulting map onto the \(v_{s+a}\) equations is surjective.
Under the trace pairing summed over one period, a dual obstruction
is a periodic map of degree \(-s-a\) supported on the transposed
forbidden entries and commuting with \(Y\). It kills \(F_0\),
since a forbidden target has basis grade at least \(s+a>0\).
Periodicity and commutation give commutation with \(T\), so
generation forces vanishing on \(V_0\) and then on every grade.
This proves the ranks. Only finitely many increments occur.
In equal characteristic one can choose the bases and the complements
on open charts and solve the surjective linear systems there.
For varying \(N\) these constructions use truncated lattice bundles,
stratified by constant ranks of the finitely many images and
intersections. This gives the asserted geometric calculation.
\end{proof}

\paragraph{The operator on symmetric functions.}
Let \(\operatorname{Inc}_{\boldsymbol b,\boldsymbol l}(T)\)
be the incidence variety \eqref{eq:leading-flags} for the specified
multiset of pairs. For a size-\(h\) invertible matrix \(T\) define
\begin{equation}\label{eq:operator-def}
 [X^\alpha] B_{a,e,h}(q,z)\Phi_T
   =\sum_{(\boldsymbol b,\boldsymbol l)}
        z^L q^r\#\operatorname{Inc}_{\boldsymbol b,\boldsymbol l}(T)(k).
\end{equation}
The sum is over multisets with the indicated color multiplicities,
residue multiplicities and grade bounds. We explain why this defines
a linear operator of degrees \(h\) to \(eh\) with coefficients
rational in \(q\), polynomial in \(z\) and regular for \(q>1\).

We use rational motives with compact support in the convention
\(M_c(\mathbb A^1)=\mathbb Q(1)[2]\). In a family one can
equivalently use the exceptional direct image of the rational
motivic cohomology unit, and dualize over a field to obtain this
convention. In the next lemma, generation means membership in
the thick subcategory closed under Tate twists. All spaces in a
family are pushed to its base. Such rational motives can be taken
in modules over the rational motivic cohomology spectrum in
\(\operatorname{SH}\), hence have underlying objects in the
\(\mathbb A^1\)-invariant part of \(\operatorname{CatSH}\).

\begin{lemma}[Reduction to invariant flags]\label{lem:cyclic-reduction}
For a vector bundle with automorphism \(T\), relative compact
motives of the above incidences are generated by the relative
motives of ordinary \(T\)-invariant flag varieties. For point
counts the same reductions give linear combinations of the
numbers of invariant flags, with coefficients in
\(\mathbb Z[q,(\prod_{i=1}^h(1+q+\cdots+q^{i-1}))^{-1}]\).
\end{lemma}
\begin{proof}
First omit generation in \eqref{eq:leading-flags}. Periodicity
organizes all the steps into one partial flag in each of the
\(e\) spaces. The conditions on consecutive flags in the order
given by \(Y\) are unions of relative positions. Identify the
spaces along this cycle, leaving \(T\) on the closing arrow.
Refining each flag to a complete flag gives a flag bundle, so
the original motive is a summand by the projective bundle formula.
For counts divide by the corresponding flag cardinalities. Stratify
by the relative permutations of the complete flags.

A step of permutation \(w\) can be replaced by its gallery of
simple steps along any reduced expression, with unique intermediate
flags. More generally adjoining a simple step \(s\) to position
\(w\) gives just \(ws\) if length increases. If it decreases the
endpoint has position \(ws\) with affine-line fibers or \(w\)
with multiplicative-group fibers. Indeed the intermediate flag
varies in the projective line obtained by forgetting the changing
dimension. One completion has the shorter position, determined
by intersection with the initial flag, and the previous and next
completions must differ. These descriptions are locally trivial
in the endpoints, using the distinguished line sections. For
motives the open fibers can also be treated by removing these
sections from a projective bundle. It remains to treat
\[
                  \{H:\operatorname{rel}(H,TH)=w\}.
\]

By the minimal-length reduction for finite Weyl groups
\cite[Theorem 3.1]{HeNieTransfer}, conjugations \(w\mapsto sws\)
of nonincreasing length lead to a shortest conjugate. At unchanged
length a nontrivial step is cyclic rotation of a reduced expression,
by the exchange condition. Rotating a gallery is an isomorphism,
applying \(T\) to the part moved past the end. At a drop in length,
write \(w=sw's\) reduced, rotate the first step to the end and
reduce the two consecutive \(s\)'s by the projective-line rule.
Both resulting lengths are smaller.

For a shortest permutation each simple generator occurs at most
once in a reduced expression. Indeed the shortest length is the
size of the set minus the number of cycles, attained on consecutive
blocks. Thus every transposition must merge cycles, precluding a
repeated edge. The block boundaries give a \(T\)-invariant partial
flag. On each block we can arrange the simple steps in increasing
order by commuting disjoint steps and rotating. To see this, the
order of neighboring steps orients a path, and moving a source
to the end reverses its incident edges. To correct a backward
edge after an already forward initial segment, move its right
endpoint to the end after first moving any predecessors farther
to the right, in source order. This fixes that edge without
disturbing the initial segment.

On a block of dimension \(s\) the increasing Coxeter position,
with the convention \(H_i+TH_i=H_{i+1}\) for \(i<s\), specifies
a cyclic line \(L\), with
\(H_i=\sum_{j=0}^{i-1}T^j L\). The converse follows from the
successive bases of these sums. In the projective bundle of all
lines stratify by the rank of the invariant span. On a proper
span the line is cyclic in that smaller invariant subbundle.
Induction on dimension and localization now treat the open of
cyclic lines. Applied successively on the blocks, the additional
invariant flags refine the partial flag. This argument is relative
in the base, so that intervening bundles and quotient operators
are allowed.

Finally stratify by the dimension of \(W=k[T]F_0\). The span is
a subbundle on each rank stratum and is transported around the
cycle by \(Y\). Fix the intersection flags on \(W\) and the image
flags on the quotient \(Q\), stratifying also by their dimensions.
On \(W\) the flags satisfy generation, on \(Q\) the grade-zero
step is zero. The choices of lifted flags form an affine bundle
over these data. Here are details. After choosing local splittings,
a lift at each vertex is a graph map \(Z_i:Q_i\to W_i\) modulo
maps preserving the two flags. The equations are the forbidden
entries, for the prescribed inclusions along each arrow, of
\[
             Y_W Z_i-Z_{i+a}Y_Q+C_i ,
\]
where \(C_i\) is the off-diagonal entry of the arrow.
The discarded maps have zero image there. Under trace duality
an obstruction is a collection of reverse maps
\(D_i:W_{i+a}\to Q_i\) supported on the transposed forbidden
entries and satisfying \(D_iY_W=Y_QD_{i-a}\).
It kills the incoming grade-zero step of \(W\). In fact the
source grades corresponding to a target step of grade at most
zero are negative and their quotient flags vanish. Equivalently
every allowed source basis vector starts in grade at least zero
and is sent to a step containing \(F_0\) whenever the target
vertex is zero. Generation and transport force \(D=0\).
This proves surjectivity and constant fiber dimension.
The strata with proper \(W\) are thus treated by smaller generated
incidences and unrestricted quotient incidences, including \(W=0\).
The two reductions concatenate invariant flags through \(W\).
Removing these strata proves the lemma by induction. All
stratifications used here are finite rank or relative-position
stratifications and can be ordered by closed unions.
\end{proof}

Consequently the right side of \eqref{eq:operator-def} is linear
in the coefficients of \(\Phi_T\), with the asserted denominators.
For all sufficiently large finite fields such functions span the
degree-\(h\) symmetric functions. A regular semisimple automorphism
with distinct irreducible factors of degrees \(\lambda_i\) gives
the power-sum product \(p_\lambda=\prod_i\sum_j X_j^{\lambda_i}\),
by assigning each summand to a flag step. To check symmetry of the
output on this basis, take the product of the discrete valuation
rings \(k_{\lambda_i}[[\rho]]\), put \(u_i=\beta_i+\rho\) with
the chosen residue generators \(\beta_i\ne0\), and use the preceding
formulas for \(x,y\). Then \(R'\) is the entire product by
\(\beta_i=u_i-\rho\) and the Chinese remainder theorem. The
leading and lifting calculations apply verbatim with \(N\)
equal to that product, using componentwise normalization.
Thus the right side counts actual invariant flags with a colength
weight and is symmetric. Rational interpolation proves symmetry
identically, as well as compatibility with zero increments.
This proves the existence and uniqueness of \(B_{a,e,h}\).

\begin{theorem}[Flag recursion and cyclotomic specialization]
\label{thm:cyclotomic-recursion}
For the full local order above,
\begin{equation}\label{eq:slope-recursion}
 P_{R;x,y}(X;z)=B_{a,e,h}(q,z)\,
              \psi_d P_{R';\rho,u-\eta}(X;z^d).
\end{equation}
For \(m\mid h\) and every primitive \(m\)-th root \(\zeta\),
as operators on symmetric functions of degree \(h/m\) one has
\begin{align}\label{eq:operator-intertwining}
 B_{a,e,h}(q,\zeta)\psi_m
  &=
 \zeta^{D_{a,e}(h)}
 q^{D_{a,e}(h)-mD_{a,e}(h/m)}
 \psi_m B_{a,e,h/m}(q^m,1).
\end{align}
\end{theorem}
\begin{proof}
Partition the lattices by \(R'M=N\). Lengths add, with multiplier
\(d\) on the length of \(\mathcal O_E/N\) over \(R'\).
The \(T\)-invariant flags are flags over \(k'\) for \(u-\eta\),
since the coefficient field \(k'\) acts through the algebra
generated by \(u\) modulo \(\rho\). This proves
\eqref{eq:slope-recursion} by Lemma~\ref{lem:slope-lifts}.
The degree decreases from \(eh\) to \(h/d\), unless \(e=d=1\).
In that case the index decreases by \(a\binom h2\) if \(h>1\),
and \(h=1\) gives a normal order. Thus the recursion terminates.

For \eqref{eq:operator-intertwining} we use the product version
of Theorem~\ref{thm:transfer-character} for
\(\prod E_i/F\) with \(m\) dividing every residue degree and
\(\gamma\) of zero residue in each factor, generating the product.
We spell out the changes. Add one to make \(\gamma\) a unit.
The regular semisimple centralizer is \(\prod E_i^\times\),
and the compact-trace formulas and spherical transfer used above
apply to regular semisimple elements with this centralizer.
The norm valuations remain multiples of \(m\). Normalize by the
individual uniformizers, and replace the unit group by its product
in the orbit calculation. The length bound follows after a large
unramified scalar extension by choosing a simultaneous unit in the
lattice, since the union of finitely many proper linear subspaces
does not cover the enlarged residue vector space. The index and
length are unchanged under this flat scalar extension. The
discriminant computation uses the product trace form, and the
truncated lifts use a separate Eisenstein polynomial for each
field. These changes give exactly the same formula.

Take a partition \(\lambda\) of \(h/m\) and the product model
above with residue degrees \(m\lambda_i\). Use \(F=k((x))\)
and the unique unramified degree-\(m\) subextension in each
factor with compatible embeddings. Each factor is separable
over \(F\). Indeed \(x=\rho^e(\beta_i+\rho)^{-b}\) has nonzero
derivative even if the characteristic divides \(e\), since
\(ab-ec=1\). The element \(y\) generates the product over \(F\)
because \(u,\rho\) are rational expressions in \(x,y\), and
the elements \(\beta_i\) distinguish the factors. Over \(k_m\)
the selected \(\beta_i\) have degrees \(\lambda_i\) and still
have distinct minimal polynomials. Thus Lemma~\ref{lem:slope-index}
applied to the two orders gives indices \(D_{a,e}(h)\) and
\(D_{a,e}(h/m)\), since the enlarged orders are normal.
The two input flag functions are \(\psi_m p_\lambda\) and
\(p_\lambda\). Substitution in the product transfer formula proves
\eqref{eq:operator-intertwining} on \(p_\lambda\) for arbitrarily
large \(q\). Interpolation proves the identity of operators.
\end{proof}

The exponent difference in \eqref{eq:operator-intertwining}
equals \(ae\,h^2(1-1/m)/2\). Keeping the factor
\(\zeta^{D_{a,e}(h)}\) is essential even for \(e=1\). The
construction specifies the operator directly on invariant-flag
functions, without an identification with a representation of
a Hecke algebra.

\begin{proposition}[Independent factors at \(z=1\)]
\label{prop:slope-product}
For homogeneous \(A_1,A_2\) of degrees \(h_1,h_2\) one has
\[
 B_{a,e,h_1+h_2}(q,1)(A_1 A_2)=
 q^{ae h_1 h_2}
 B_{a,e,h_1}(q,1)(A_1)B_{a,e,h_2}(q,1)(A_2).
\]
Consequently \(q^{-D_{a,e}(h)}B_{a,e,h}(q,1)\) is multiplicative
when assembled over all degrees.
\end{proposition}
\begin{proof}
Again use power sums and product models with all residue factors
distinct. Write \(E^{(1)},E^{(2)}\) for the two product algebras
and \(y_1,y_2\) for the actions. Count lattices up to translations
by the individual uniformizers. Project to \(E^{(1)}\) and
intersect with \(E^{(2)}\), obtaining lattices \(N_1,N_2\) with
induced flags modulo \(x\). These operations give a short exact
sequence of lattices, hence also one modulo \(x\), as the quotient
is free. Normalize \(N_1,N_2\) by the translations. This gives a
unique representative of each orbit, equally valid for the
unweighted count as normalizing the original lattice.

For fixed induced flags let \(H\) be the lattice of integral maps
\(N_1\to N_2\) preserving the flags modulo \(x\). All extensions
with the given flags are graphs of \(F\)-linear maps
\(Z:E^{(1)}\to E^{(2)}\), with \(N_2\) added, modulo \(H\).
Indeed choose a splitting of the reduction adapted to the flags
and lift it on a basis of \(N_1\). Changing the splitting changes
\(Z\) by \(H\). Stability of both lattice and flag says
\(y_2 Z-Zy_1\in H\). The indicated linear map is invertible by
disjoint spectra, preserves \(H\), and its determinant is up to
sign the resultant of the two characteristic polynomials.
Its valuation is the difference of the three power-basis indices,
hence \(ae h_1 h_2\) by Lemma~\ref{lem:slope-index}. Thus every
pair contributes \(q^{ae h_1 h_2}\) lifts. Flag increments add.
This proves the identity by interpolation.
\end{proof}

\paragraph{Strict flags.}
For \(A\) nilpotent a strict flag satisfies
\(A H_i\subseteq H_{i-1}\). With \(\omega\) the involution
interchanging elementary and complete symmetric functions,
\[
       [X^\alpha]\omega\Phi_A
       =q^{\sum_i\binom{\alpha_i}2}
                         \#\operatorname{Flag}^{\mathrm{strict}}_\alpha(A).
\]
Indeed, multiply functions of nilpotent modules by counting
submodules with prescribed submodule and quotient. The indicators
of all modules of fixed dimension commute by transpose duality,
and their ordered products count invariant flags. Sending \(h_j\)
to the dimension-\(j\) indicator therefore sends \(e_j\) to
\(q^{\binom j2}\) times the indicator of the zero operator in
dimension \(j\). The inverse-series relation for elementary and
complete functions amounts, on a nonzero module with kernel of
dimension \(s\), to
\(\sum_{i=0}^s(-1)^i q^{\binom i2}\genfrac{[}{]}{0pt}{}{s}{i}_q=0\),
by expanding \(\prod_{j=0}^{s-1}(1-q^j)\). Pairing with \(h_\alpha\)
in the Hall inner product proves the formula.

For a direct geometric construction replace the leading incidence
on each positive step \(j\) by
\(YF_{g,j}\subseteq F_{g+a,j-1}\). Retain the same variables and
replace \(l_i<l_j\) by \(l_i\leq l_j\) in the count of equations
only. Lemma~\ref{lem:slope-lifts} applies with precisely these
forbidden entries, since the degree of the transposed obstruction
remains \(-s-a\). Lemma~\ref{lem:cyclic-reduction} applies as well,
since every positive-grade step at vertex zero contains \(F_0\)
when its grade is a positive multiple of \(e\), even for the
initial step of that grade.

\subsection{The categorical recursion and Artin--Tate correction}

In equal characteristic, the recursion provides the following
diagrams before any numerical evaluation. Specify the colength
of the lattice, the colength of its saturation in the next order
on each factor, and the jump and color multiplicities. Denote
these discrete data collectively by \(\tau\). There is a tower
\[
 \mathcal L_\tau\longrightarrow
 \operatorname{Inc}_{\boldsymbol b,\boldsymbol l}
                 (u\mid N/\rho N)
             \longrightarrow \mathcal N_\tau .
\]
Here \(\mathcal N_\tau\) is the variety of normalized \(R'\)-lattices
of the given colengths, \(N\) is its universal lattice and
\(\mathcal L_\tau\) is the stratum of lattices with flags. To
construct the maps use finite truncations, which suffice by the
index bound for normalized lattices. The image \(R'M\) is the
image of a finite sum of copies of the universal subbundle under
multiplication by generators of \(R'\) over \(R\). Fixing ranks
on each factor gives a morphism into the relevant Grassmannians.
The leading flags are obtained in the same way by intersections
and images of fixed rank. The inverse charts are the digit
constructions of Lemma~\ref{lem:slope-lifts}. Thus the first map
is the tower of affine bundles calculated there. If factors are
permuted by Frobenius, group conjugate data into one stratum.

The saturation ranks, followed on each stratum by the ranks
of the leading intersections, give filtrations by closed subsets
using the determinantal inequalities. Assign to each closed
stage \(Z\) the object
\(\mathrm{EKGL}_{c,k}^{\mathrm{pair}}(Z)\) with its restriction
maps. The fibers are the pair cochains of the corresponding
\(\mathcal L_\tau\), by Proposition~\ref{prop:literalloc}.
This refines \eqref{eq:transfer-layers} in
\(\operatorname{CatSH}(k)\). In particular the torsors and
attaching maps are part of the construction. Counting an affine
bundle of rank \(r\) by \(q^r\) does not identify its pair
cochains with a scalar multiple of the base cochains. In mixed
characteristic the digit proof above asserts a count. It makes
no invariance assertion for pair cochains under perfection.

\begin{theorem}[Mixed Artin--Tate lattices]\label{thm:transfer-tate}
In equal characteristic the rational compactly supported motives
of \(X_{j,\alpha}^{\mathrm{sat}}\), and also of their strict-flag
versions at a nilpotent residue operator, become mixed Tate over
\(k_f\). Over \(k\) they are mixed Artin--Tate split by \(k_f\).
\end{theorem}
\begin{proof}
Induct on the degree and the index as in
Theorem~\ref{thm:cyclotomic-recursion}. The normal local case
with residue \(k\) has the point as normalized lattice and a
single invariant flag of each type. A strict flag in this case
is either absent or that invariant flag. On extending scalars to
\(k_f\), any residue coefficient extension of degree \(d\)
splits into its \(d\) factors. Lattices stable under this algebra
and their invariant flags decompose by the idempotents. The
possible colengths and flag dimensions on the factors give finite
disjoint unions of products, with prescribed sums.

For a slope step use the preceding strata and the affine bundle
formula. By Lemma~\ref{lem:cyclic-reduction} the motives over
\(\mathcal N_\tau\) are generated by the relative motives of
\(u\)-invariant flags on \(N/\rho N\). Pushing to the field thus
reduces to ordinary invariant-flag varieties for \(R'\).
Indeed the idempotents for \(k'\) act through \(u\) modulo
\(\rho\), and on each factor we subtract the scalar \(\eta\).
These are precisely the smaller problems. We fix only the colength
on each full idempotent factor of the split residue algebra obtained
from \(k'\), allowing all flag dimensions with the prescribed totals. Their splitting
fields lie in \(k_f\). This proves the split assertion by
localization. Pullback to \(k_f\) followed by finite \'etale
transfer has composite \(f\) on motives, so rationally the
original motive is a retract of the direct image of its pullback.
\end{proof}

For example, over a splitting field the normalized colength-one
shell in the quadratic example at depth at least one is
\(\mathbb P^1\) with the two eigenlines removed. This explains
the need to retain odd shifts. Write \(C_f=\operatorname{Gal}(k_f/k)\).
Each motive in Theorem~\ref{thm:transfer-tate} is a finite direct
sum
\begin{equation}\label{eq:transfer-decomp}
       \bigoplus_{j,s}\mathbb Q(j)[2j+s]\otimes V_{j,s},
            \qquad V_{j,s}\in\operatorname{Rep}_{\mathbb Q}(C_f).
\end{equation}
Indeed rational higher \(K\)-groups of finite fields vanish,
giving the split graded description of rational Tate motives
\cite[\S 2.5]{EberhardtTransfer}. Applying finite \'etale
adjunction to the direct images of the Tate generators gives
the same vanishing between different bidegrees. The endomorphisms
of the direct image of the unit are the group algebra of \(C_f\),
and its summands and finite sums give precisely the rational
representations. This proves \eqref{eq:transfer-decomp} by
semisimplicity.

Fix \(\alpha\) and \(m\mid f\). Let \(Y\) be the union of
normalized lattice spaces over \(k_m\) for \(R_m\) with flags of
type \(\alpha/m\), empty when this is not integral. Put
\[
 Z=\mathbb A_k^{\delta-m\delta_m}
                  \times\operatorname{Res}_{k_m/k}Y .
\]
The Weil restriction exists for these quasi-projective varieties
and becomes a product over \(k_f\), so its motive has the same
description. Formally divide the following expression by the
monic cyclotomic polynomial of order \(m\), keeping the remainder
in the split Grothendieck group, with shifts independent.
\begin{equation}\label{eq:transfer-remainder}
   \sum_{d=0}^{\delta} z^d M_c(X_{d,\alpha}^{\mathrm{sat}})
                         -z^\delta M_c(Z).
\end{equation}
At each coefficient write the remainder as \(A_+-A_-\) by
moving negative multiplicities to the second sum.

\begin{corollary}[The two corrections]\label{cor:transfer-corrections}
For each such coefficient there is an equivalence
\[
 A_+\oplus E_+\oplus U\oplus U[1]
       \simeq A_-\oplus E_-\oplus V\oplus V[1].
\]
Here \(E_\pm\) are sums of \(M_c(\operatorname{Spec} k_d)(j)[2j]\)
with \(1<d\mid f\), and \(U,V\) are finite sums as in
\eqref{eq:transfer-decomp}. The multiplicities are obtained by
the algorithm in the proof. The equivalence holds in rational
motives and hence on their underlying objects in
\(\operatorname{CatSH}(k)\).
\end{corollary}
\begin{proof}
Over every \(k_b\) with \(b\equiv1\bmod f\) the extension remains
a field of the same residue degree, by disjointness. Indices are
unchanged. Also \(k_b\otimes_k k_m=k_{bm}\). Thus
Theorem~\ref{thm:transfer-character} shows that the point-count
remainder of \eqref{eq:transfer-remainder} vanishes, since evaluation
at a primitive root kills the count polynomial. By the trace
formula each coefficient of that remainder has count
\[
     \sum_j q^{bj}\operatorname{Tr}(\sigma\mid W_j),\qquad
 W_j=\sum_s(-1)^s(V^+_{j,s}-V^-_{j,s}),
\]
where \(\sigma\) generates \(C_f\) and \(V^\pm\) are the
representations of \(A_\pm\). One may use either inverse choice
of Frobenius on rational cyclic characters. Infinitely many
values of \(q^b\) force every trace to vanish.

The rational representation ring has integral basis
\(P_d=\mathbb Q[\operatorname{Gal}(k_d/k)]\), inflated to
\(C_f\), for \(d\mid f\). Indeed \(P_d\) is the sum of the
cyclotomic irreducibles of orders dividing \(d\), so the change
of basis is inverted by M\"obius inversion. Since
\(\operatorname{Tr}(\sigma\mid P_d)\) is zero except at \(d=1\),
the coefficient of \(P_1\) vanishes in every \(W_j\).
Move positive coefficients of the other \(P_d\)'s to \(E_-\)
and negative ones with opposite sign to \(E_+\), in twist \(j\)
and shift \(2j\). The remaining difference, written as a Laurent
polynomial in a shift variable \(v\) for each twist and each
irreducible, vanishes at \(v=-1\). Divide by \(1+v\) and move
the positive and negative coefficients to the opposite sides
in the same way, obtaining \(V\) and \(U\). The multiplicities
now agree separately in every bidegree and representation.
Choosing isomorphisms proves the assertion.
\end{proof}

The equivalence depends on choices of decompositions. Its two
corrections distinguish finite-extension contributions from
cancellation between adjacent shifts. Neither the numerical
identity nor this rational refinement eliminates the integral
nodal summand of Theorem~\ref{thm:transfer-node}.

\subsection{Two computations with the recursion}

Here are two calculations at \(q=2\). They illustrate the role
of a nonsemisimple intermediate operator and of a slope denominator
divisible by the characteristic. Use a single flag increment and
set \(X_1=1\).

\begin{example}[Two depths]
Take \(E=\mathbb F_{16}((t))\), \(F=\mathbb F_2((t))\),
\(\gamma=t(\xi+t\beta)\), with \(\xi\) generating \(\mathbb F_4\)
and \(\beta\) generating \(\mathbb F_{16}\) over \(\mathbb F_2\).
The first enlarged order is \(\mathbb F_4[[t]][t\beta]\).
It has one normalized lattice of colength zero and five of
colength one over \(\mathbb F_4\), by the quadratic calculation.
On the first the residue operator \(\xi+t\beta\) acts as the
scalar \(\xi\). On each other lattice it has one Jordan block
of size two over \(\mathbb F_4\), since \(t\beta\) sends the
first basis vector \(v\) to the second \(t\beta v\), and the
latter to zero modulo \(tN\).

In both cases \(a=e=1,\ h=4\) for the first slope operator.
For transparency the entries below list
\(\sum_r n_{L,r} w^r\), where \(n_{L,r}\) counts leading flags
of relative colength \(L\) and rank \(r\).
\[
\begin{array}{c|rrrrrrr}
 L&0&1&2&3&4&5&6\\ \hline
 \text{scalar over }\mathbb F_4 &1&15&30&0&0&0&0\\
 \text{Jordan over }\mathbb F_4 &1&15&34&12+12w^2&36w&12w^2&12w^3
\end{array}
\]
For the scalar case \(F_0\) must span over \(\mathbb F_4\),
and \(F_1\) is full. Of the 35 binary planes, five are excluded
as \(\mathbb F_4\)-lines. For the Jordan case \(F_0\) must have
nonzero projection to the top of the block. There are 15
hyperplanes, 34 planes and 12 lines satisfying this. A plane
has \(\dim(F_0+TF_0)=3\) precisely when it is spanned by
\(v,Tv\) for a cyclic vector \(v\). These give 12 distinct planes,
since equality of two such spans forces the coefficient of
\(Tv\) in the second generator to vanish by independence of
\(v,Tv,T^2v\). Thus there are 12 additional flags of dimensions
\(2,3,4\). Starting at a cyclic line gives successive dimension
lists \(1,4\), \(1,3,4\), \(1,2,4\), \(1,2,3,4\), with respectively
\(1,3,1,1\) choices per line. Substituting the grades into
\(r=v_1\) gives the table. Evaluating at \(w=2\), weighting the
second row by \(5z^2\) and summing by colength gives
\[
 P_{\gamma,F}(1;z)=1+15z+35z^2+75z^3+170z^4
                       +300z^5+360z^6+240z^7+480z^8 .
\]
The index is eight, and at \(-1\) and a primitive fourth root
one gets respectively \(416=2^4(1+5+5\cdot4)\) and \(256=2^8\).
\end{example}

\begin{example}[Slope \(3/2\)]
In the product model with one factor take \(a=3,e=2,h=2\) and
\(u=\xi+\rho\). The derivative criterion in
Theorem~\ref{thm:cyclotomic-recursion} applies. The index is eight.
Writing the entries in the preceding convention gives
\[
\begin{array}{c|l@{\qquad}c|l}
 L&\sum_r n_{L,r}w^r&L&\sum_r n_{L,r}w^r\\ \hline
 0&1&1&3+3w^2\\
 2&9w+3w^3+w^4&3&3w^2+9w^3+3w^4\\
 4&3w^3+3w^4+6w^5&5&3w^4+3w^5+3w^6\\
 6&3w^5+3w^6&7&3w^6\\
 8&3w^7&&
\end{array}
\]
Here is a short recurrence to reproduce every entry. At grade
\(g=0,\ldots,9\) append to each existing list every subspace
\(H\) of \(\mathbb F_2^2\) containing
\(F_{g-2}+Y_{g-3}F_{g-3}\), taking negative terms to be zero,
\(Y_i=1\) for even \(i\) and \(Y_i=\xi\) for odd \(i\).
Exclude zero at grade zero and require the full space at grades
eight and nine. This traverses the five subspaces at each step
and imposes exactly \eqref{eq:leading-flags}, since every line
generates under \(\xi\). For each surviving list repeat \(g\)
with multiplicity \(\dim F_g-\dim F_{g-2}\), and add
\(w^{v_1+v_2+v_3}\) in column \(L\). This is the telescoped
lifting formula. Substitution gives
\[
 P(1;z)=1+15z+58z^2+132z^3+264z^4+
              336z^5+288z^6+192z^7+384z^8 .
\]
Thus \(P(1;-1)=320=2^6(1+2^2)\). Over \(\mathbb F_4\) the
smaller order has index one, hence contains all terms of
valuation at least two and has four normalized lattices of
colength one, the lines transverse to the maximal ideal modulo
its square.
\end{example}

\section[Endoscopic transfer of arithmetic coefficients]{Endoscopic transfer of arithmetic coefficients over all finite extensions}
\label{sec:arithmetic-endoscopy}

An equality at a single residue field gives no control over
the action of Frobenius on a parameter space. In the situation
of Theorem~\ref{thm:transfer-character} we can nevertheless retain
the finite arithmetic coefficients of Section~\ref{sec:arith-prep},
including the maps between extension degrees. The additional terms
can be confined to orbits of specified degrees. We describe the
construction before any character projector is applied.

\subsection{A positive comparison with orbit corrections}

Fix \(m\mid f\) and one flag type \(\alpha\) of size \(n\).
Let \(k_b=\mathbb F_{q^b}\) in a fixed algebraic closure and
\(F_b/F\) the corresponding unramified extension.
For every \(b\geq1\) let \(L_{b,d}\) be the finite set of normalized
\(\gamma\)-stable lattices of colength \(d\) with an invariant flag
of type \(\alpha\), after extension of the integral data to
\(\mathcal O_{F_b}\). Normalization here means generation of the
whole extended normalization as a module over it. Use total length
over \(\mathcal O_{F_b}\) even when the algebra splits.

For the other side put
\[
 e_m=\delta-m\delta_m
     =\operatorname{length}_{\mathcal O_F}(R_m/R)\geq0.
\]
If any part of \(\alpha\) is not divisible by \(m\), put \(H_b=\varnothing\).
Otherwise take the lower rank normalized lattices and invariant
flags of type \(\alpha/m\) for the \(R_m\)-problem after tensoring
over \(\mathcal O_F\) with \(\mathcal O_{F_b}\). Impose this flag
type on every factor of the extended ring of scalars
\(\mathcal O_{F_m}\otimes_{\mathcal O_F}\mathcal O_{F_b}\).
Take the product of this set with \(k_b^{e_m}\) to define \(H_b\).
Thus the lower rank parameters are taken by restriction of scalars,
not by choosing one embedding of \(k_m\). Write \(\sigma\) for
\(q\)-power Frobenius acting on the extension parameter.

All sets here are finite and compatible with extension of scalars.
Indeed the inclusion \(t^\delta\mathcal O_E\subset R\) remains true
after tensoring. Multiplying it by a normalized lattice shows that
the lattice contains the extended \(t^\delta\mathcal O_E\).
The analogous assertion holds for \(R_m\). Hence one additional
digit beyond the conductor bound suffices for the flag data too.
The bound \(d\le\delta\) follows after extension to an algebraic
closure of the residue field by choosing a vector which is a unit
on every branch. It generates a copy of the extended order inside
the lattice. For \(a\mid b\) we have
\begin{equation}\label{eq:orbital-fixed}
 L_{b,d}^{\sigma^a}=L_{a,d},\qquad H_b^{\sigma^a}=H_a .
\end{equation}
These are actual identifications by scalar extension. An invariant
submodule of the given ambient module descends by finite \'etale
descent, since the action already supplies its descent datum.
Generation, lengths and ranks of flags are checked after faithfully
flat extension. This proof works in either characteristic.

Take the remainder of
\begin{equation}\label{eq:endo-formal}
             \sum_{d=0}^{\delta} z^d L_{b,d}-z^\delta H_b
             \quad\text{modulo }\Phi_m(z)
\end{equation}
by ordinary integral polynomial division on the labels, where
\(\Phi_m\) is the cyclotomic polynomial. In each coefficient,
separate the positive and negative copies with their multiplicities
to give finite sets \(P_b^+\) and \(P_b^-\). This is a rule for
making two disjoint unions. It requires no negative cochain.
Write \(J_b^\pm\subset P_b^\pm\) for the union of orbits
of length \(l\) with \(\gcd(l,f)>1\). Regard all these finite
Frobenius sets as finite \'etale schemes over \(k\).

\begin{theorem}[Compatible arithmetic transfer]
\label{thm:endo-finite}
For every coefficient of \eqref{eq:endo-formal} there are
Frobenius-equivariant isomorphisms
\[
                P_b^+\amalg J_b^-\ \simeq\ P_b^-\amalg J_b^+
                     \qquad (b\geq1)
\]
compatible with all extension inclusions, simultaneously in \(b\).
The corrections have no \(k\)-point and are empty for
\(\gcd(b,f)=1\). In particular there are equivalences of diagrams
in \(\operatorname{CatSH}(k)\)
\[
 \left\{\mathrm{EKGL}^{\mathrm{rel}}_{c,k}(P_b^+\amalg J_b^-)
                  \longrightarrow \mathrm{EKGL}_k\right\}_{b\mid b'}
 \ \simeq\
 \left\{\mathrm{EKGL}^{\mathrm{rel}}_{c,k}(P_b^-\amalg J_b^+)
                  \longrightarrow \mathrm{EKGL}_k\right\}_{b\mid b'} .
\]
One may retain both direct images and restrictions for the extension
inclusions. The isomorphisms need not be unique.
\end{theorem}

\begin{proof}
Suppose \(\gcd(a,f)=1\). Then \(E\otimes_F F_a\) is a field
with the same residue degree over \(F_a\). In fact its maximal
unramified subextension arises by composing the two unramified
fields of relatively prime degrees, and a totally ramified
extension stays totally ramified under unramified base change
by an Eisenstein equation. The normalization is obtained by
tensoring and the order indices are unchanged. The lower field
of scalars is \(F_{ma}\). Applying Theorem~\ref{thm:transfer-character}
over \(F_a\) and taking the coefficient of \(X^\alpha\) gives
\[
              \sum_d\zeta^d\# L_{a,d}
                    =\zeta^\delta\#H_a
\]
for a primitive \(m\)-th root \(\zeta\).
The factor \(q^{ae_m}\) is precisely the cardinality of the
affine factor in \(H_a\). The minimal polynomial over
\(\mathbb Q\) is \(\Phi_m\), hence every coefficient of the
numerical remainder vanishes. Thus \(\#P_a^+=\#P_a^-\).

Take the union of each system along the inclusions of
\eqref{eq:orbital-fixed}. Every point has finite orbit, and
the points fixed by \(\sigma^a\) form exactly \(P_a^\pm\).
For the latter assertion take a common multiple of the field of
definition and \(a\) and apply \eqref{eq:orbital-fixed} there.
The number of orbits of exact length \(l\) is
\[
                  \frac1l\sum_{a\mid l}\mu(l/a)\#P_a^\pm ,
\]
where \(\mu\) is the arithmetic M\"obius function. The numbers
agree whenever \(\gcd(l,f)=1\). For each such \(l\) match the
orbits once and choose an equivariant bijection on each matched
pair. For the remaining lengths use the identical copies on
opposite sides provided by \(J^\pm\). Restricting this single
bijection to \(\sigma^b\)-fixed sets gives all the asserted
isomorphisms and proves compatibility. The point assertion follows
since every orbit in a correction has length greater than one.

Apply Definition~\ref{def:relperfect} to the resulting diagram
of affine schemes. Its arrows are preserved by the isomorphisms
of schemes, including the maps to the point. An inclusion here is
open and closed, so restriction retains the corresponding direct
factor of the algebra action. The same isomorphisms therefore also
respect restriction.
\end{proof}

\begin{example}[A correction of exact degree two]
\label{ex:endo-two}
Let \(E/F\) be unramified quadratic with
\(\gamma=a+t\theta\) as in Section~\ref{sec:rank-one-endo}.
Take \(m=2\) and no proper flag step. There is one normalized
lattice of colength zero. Colength one is parametrized by
\(\mathbb P^1_k\) with the two conjugate eigenlines removed,
since over the split residue field generation means nonzero
projection to both branches. The lower side is \(\mathbb A^1_k\).
Thus the comparison of the two signs asks to match the points
of the punctured projective line with those of
\(\operatorname{Spec}k\amalg\mathbb A^1_k\).
Over \(k_b\) their counts differ by zero for \(b\) odd and by
\(-2\) for \(b\) even. Here one can improve the correction of
Theorem~\ref{thm:endo-finite} by matching all common orbits.
Exactly one orbit of length two remains. In fact adjoining the
two eigenlines gives the full projective line, with its usual
two-piece presentation. This comparison holds on pieces over
\(k\) itself.
\end{example}

Neither the passage to finite sets nor the piecewise comparison
determines how cochains on the closed boundary attach. At this
same contact the sign part of the uncut incidence object has
the extra reduced node cochains of Theorem~\ref{thm:transfer-node}.
The degree-two orbit and the node measure different losses of
information. One is detected by changing the extension degree,
the other by evaluating on a smooth affine parameter.

\section[Hessenberg flags and stabilized endoscopic transfer]{Hessenberg flags and stabilized endoscopic transfer}
\label{sec:endo-modular}

There are two different geometric questions about the flag counts
in Section~\ref{sec:character-transfer}. Can their recursions be
performed on varieties over the residue field? Which comparisons
of supported cochains survive those recursions? We answer both for
the single-depth shells. In particular, a correction with no
rational points can be kept as an actual finite family of schemes.
The comparison uses subdivisions of the shells. For the information
lost by a subdivision see Theorem~\ref{thm:transfer-node}.

\subsection{The modular law over a base}

Let \(S\) be a separated scheme of finite type over a field \(k\),
\(V\) a vector bundle of rank \(n\) and \(T\) an endomorphism of
\(V\). Use reduced loci for all subdivisions. For a weakly
increasing \(h:\{1,\ldots,n\}\to\{1,\ldots,n\}\) with \(h(i)\geq i\),
write
\[
 \operatorname{Hess}_h(T)=
 \{0=F_0\subset F_1\subset\cdots\subset F_n=V:
    \operatorname{rk}F_i=i,\ TF_i\subseteq F_{h(i)}\}.
\]
We put \(h(0)=0\). A piecewise isomorphism over \(S\), denoted
\(\simeq_{\mathrm{pw}}\), consists of isomorphisms on matching finite
locally closed partitions over \(S\). It gives equivalences of the
marked cochains of the resulting pieces in \(\operatorname{CatSH}(S)\).
Indeed an isomorphism identifies the complexes with proper support
in \eqref{eq:represented} and their framed operations at every Tate
level. It also identifies their underlying proper supports and the
direct images of the complexes on those supports. One can retain
all further restrictions on corresponding pieces. This construction
gives no identification of attaching maps across the cuts.

\begin{proposition}[Geometric modular law]\label{prop:endo-modular}
Write \(H_a=\operatorname{Hess}_{h_a}(T)\) for \(0\leq a\leq2\).
Consider either of the following modifications, leaving all other
entries unchanged.
\begin{enumerate}
\item Suppose \(h_1(i-1)<L=h_1(i)<h_1(i+1)\) and
\(h_1(L)=h_1(L+1)\). Put \(h_a(i)=L-1+a\).
\item Suppose \(h_1(i)=L,\ h_1(i+1)=L+1\) and \(i\) is not a
value of \(h_1\). Put \(h_0(i)=h_0(i+1)=L\) and
\(h_2(i)=h_2(i+1)=L+1\).
\end{enumerate}
Then over \(S\)
\begin{equation}\label{eq:endo-modular}
 H_1\times\mathbb P^1
 \simeq_{\mathrm{pw}} (H_0\times\mathbb A^1)\amalg H_2 .
\end{equation}
\end{proposition}

\begin{proof}
In the first case \(L>i\) since \(h_1(L)=h_1(L+1)\).
Forget \(F_L\) in \(H_2\). The conditions on its source are
implied by those on \(F_{L+1}\), and it is no longer a target.
Over the remaining partial flags, the map
\[
                F_i/F_{i-1}\longrightarrow F_{L+1}/F_{L-1}
\]
induced by \(T\) has rank zero or one. In the second case \(L>i\)
because \(i\) is not a value. Forget \(F_i\) in \(H_2\), and use
the map
\[
                F_{i+1}/F_{i-1}\longrightarrow F_{L+1}/F_L .
\]
These maps are defined by the unchanged incidence conditions.
In both cases \(H_2\) is the projective line bundle of completions,
and \(H_0\) is the whole bundle over the zero locus of the map.
On the rank-one locus \(H_1\) prescribes the image line in the
first case and the kernel line in the second. Hence \(H_1\)
is a section there. These assertions hold in families by the
constant-rank criterion. Trivialize the projective bundle on a
finite partition of the rank-one locus. Over the zero locus
split the extra \(\mathbb P^1\) into its affine chart and one point.
These isomorphisms give \eqref{eq:endo-modular}.
\end{proof}

\subsection{Reducing to invariant flags without cancelling a factor}

Write \([a]_u=1+u+\cdots+u^{a-1}\) for \(a>0\). In expressions for
piecewise isomorphisms the indeterminate \(u\) means product with
\(\mathbb A^1_k\), and addition means disjoint union. A polynomial
with nonnegative integral coefficients then acts by a specified
finite disjoint union of products. Let
\(\operatorname{Flag}_{\alpha}(T)\) denote ordinary \(T\)-invariant
partial flags of successive ranks \(\alpha\). For flag conditions
on a partial flag \(0=F_0\subseteq\cdots\subseteq F_l=V\) we also
use \(h\) on the step indices, with \(h(s)\geq s\). Repetitions of
dimensions are allowed. The generated locus is the open condition
\(\sum_{a=0}^{n-1}T^a F_1=V\).

\begin{theorem}[Relative reduction]\label{thm:endo-reduction}
Let \(H\) be a full or partial Hessenberg variety, or its generated
locus. There is a piecewise isomorphism over \(S\)
\begin{equation}\label{eq:endo-effective}
 D(u)H\ \amalg\ \coprod_\alpha B_\alpha(u)
                   \operatorname{Flag}_\alpha(T)
 \simeq_{\mathrm{pw}}
             \coprod_\alpha C_\alpha(u)\operatorname{Flag}_\alpha(T)
\end{equation}
with \(D\) a product of polynomials \([a]_u\), and \(B_\alpha,C_\alpha\)
polynomials with nonnegative integral coefficients. Moreover the
relative compact motive of \(H\) is generated by the relative
compact motives of the invariant flags, in the sense of
Lemma~\ref{lem:cyclic-reduction}.
\end{theorem}

\begin{proof}
We first treat full flags. The reduction of
\cite[Proposition~2.4, Algorithm~2.7 and Theorem~2.13]{AbreuNigroModular}
gives a finite tree with the following steps. Write \(h=h_1\),
choose \(i<j\) and \(b\geq1\) with
\[
 h(i-1)<L=h(i)=\cdots=h(j-1),\quad j-1<L,\quad L+b\leq h(j),
\]
\[
 h^{-1}(\{i,\ldots,j-2\})=\varnothing,\qquad
 h(L)=\cdots=h(L+b).
\]
For \(h_0\) lower all \(j-i\) entries of the indicated plateau by
one. For \(h_2\) lower all but the last by one and set the last
to \(L+b\). Continue with \(h_0,h_2\). We use only the existence
of such a terminating tree. Its leaves are concatenations of
complete blocks, meaning that each entry is the right endpoint
of its block.

Put \(s=j-i\). In both \(H_1,H_2\) forget dimensions \(i,\ldots,j-2\)
and \(L,\ldots,L+b-1\). In the partial flag base impose the
unchanged conditions, using only the last source of the constant
run \(L,\ldots,L+b\). Impose also \(TF_{j-1}\subseteq F_{L+b}\).
These conditions involve only retained subbundles. Indeed all
targets strictly between \(i-1\) and \(j-1\) are excluded, and
outside the changed plateau every positive target is at most
\(L-1\) or at least \(L+b\). The induced map
\[
              F_{j-1}/F_{i-1}\longrightarrow F_{L+b}/F_{L-1}
\]
has ranks of source and target \(s,b+1\). A point admitting either
completion has map of rank at most one. Over rank zero the two
varieties have the common closed part \(H_0\). Over the rank-one
base \(P\), \(H_1\) prescribes the first target line as the image,
and \(H_2\) prescribes the last proper source space as the kernel.
All other completion flags are free.

The complete flag bundle of a rank-\(a\) bundle is piecewise the
product with a complete flag variety. Choosing its first line
successively gives the polynomial \(\prod_{v=1}^a[v]_u\), including
the empty product in rank zero. Consequently for
\(U_1=H_1\setminus H_0,\ U_2=H_2\setminus H_0\) we have
\[
 [b+1]_u U_1\simeq_{\mathrm{pw}}[s]_u U_2
\]
over \(P\). Over \(H_0\) put the positive and negative parts of
\([b+1]_u-[s]_u\) on opposite sides. This gives a relation with
\([b+1]_u H_1\) on the left and the remaining terms multiples
of \(H_0,H_2\). At a leaf, the block endpoints are invariant
subspaces and the internal flags are independent flag bundles.
This proves \eqref{eq:endo-effective} by multiplying through by
the factors of the two children. Explicitly, an occurrence of a
child on either side can be removed by adding its auxiliary terms
to both sides and using its piecewise isomorphism. No cancellation
in the monoid of varieties is needed.

For compact motives assume by induction that \(H_0,H_2\) have
the asserted property. Localization gives it for \(U_2\). Both
\(U_1,U_2\) are towers of flag bundles over \(P\). The projective
bundle formula makes the motive of \(P\) a summand of that of
\(U_2\), and the motive of \(U_1\) a finite sum of shifts and
twists of that of \(P\). Localization gives the result for \(H_1\).
The same flag bundle argument works at the leaves.

For a partial flag of cumulative ranks \(d_i\), repeat the value
\(d_{h(i)}\) at every dimension in \((d_{i-1},d_i]\). Zero
increments give redundant conditions. The full locus is exactly
the complete refinement bundle of the partial locus, so the same
arguments apply, adding the flag factors to \(D\).

Finally stratify the partial locus by the rank of
\(W=\sum_{a=0}^{n-1}T^aF_1\), and by the ranks of the intersections
with \(W\). This span is invariant by Cayley--Hamilton. On a
proper-span stratum fix the invariant \(W\), the intersection flag
\(A_i\) there and the image flag \(B_i\) in \(Q=V/W\). The first
flag is generated and the second satisfies \(B_1=0\). Both have
the indicated Hessenberg conditions. The possible lifts are a
torsor for a vector bundle of rank determined by the ranks just
fixed. To prove this, locally split \(V=W\oplus Q\) with upper
off-diagonal block \(C\) for \(T\). Lifts are graphs of maps
\(Z:Q\to W\) modulo maps taking each \(B_i\) into \(A_i\), and
the equations are
\[
            (T_W Z-ZT_Q+C)B_i\subseteq A_{h(i)} .
\]
The linear part is well defined in the quotient by the allowed
entries. Under the trace pairing an obstruction to surjectivity
is a map \(J:W\to Q\) with \(JT_W=T_QJ\) annihilating the space
of allowed entries. This space contains every map \(Q\to A_1\),
so \(J A_1=0\). Generation forces \(J=0\). Surjectivity on each
fiber and constant ranks prove the torsor assertion.

Over the invariant Grassmannian apply induction in the smaller
rank to the generated problem on \(W\) and the ordinary result to
\(Q\). Their products concatenate invariant flags through \(W\).
For \(W=0\) the first problem is trivial and the second uses only
the ordinary result. For motives use relative exterior products,
base change and the projection formula, then push to \(S\).
The rank partitions can be ordered successively by closed rank
bounds. Localization removes all proper spans. For
\eqref{eq:endo-effective}, if \(H=U\amalg Z\) by subdivision and
we have
\[
 D H\amalg B_H\simeq_{\mathrm{pw}} C_H,\qquad
 D Z\amalg B_Z\simeq_{\mathrm{pw}} C_Z
\]
after taking a common multiplier, then
\[
 D U\amalg C_Z\amalg B_H\simeq_{\mathrm{pw}} C_H\amalg B_Z .
\]
This removes the proper spans by actual isomorphisms on the
refined pieces and completes the induction.
\end{proof}

\begin{corollary}[Strict refinements]\label{cor:endo-strict}
For nilpotent \(T\), ordinary invariant flags in
Theorem~\ref{thm:endo-reduction} can be replaced by strict flags,
with \(TF_i\subseteq F_{i-1}\), for both conclusions.
\end{corollary}
\begin{proof}
First recover the base from strict flags by induction on the rank,
starting with the empty flag in rank zero. On the incidence scheme
of rank-\(r\) subspaces \(W\) killed by \(T\), \(r>0\), apply
induction to \(V/W\). After composition with the map to the base,
the resulting flags are strict flags starting with \(W\). Over
the locus \(\dim\ker T=s\) this incidence is the Grassmannian bundle
of \(r\)-planes in a rank-\(s\) vector bundle. Starting with the
largest \(s\) and working down, take \(r=s\) and remove all bigger
kernel strata. Their Grassmannians have affine Schubert cells on
local trivializations, and the relative Grassmannian motive is
generated by its base by the flag bundle formula applied to complete
refinements. The remaining incidence is isomorphic to the kernel
stratum in question. Since a positive-rank nilpotent has a nonzero
kernel on every fiber, this recovers the entire base. For an
ordinary invariant flag apply the base assertion on each successive
quotient over its flag space. Taking the products over this space
amounts to refining each step by a strict flag. The refinements
concatenate to strict flags of \(T\).
\end{proof}

\subsection{A stabilized comparison of the bounded shells}

Continue over \(k=\mathbb F_q\). Fix \(n\) and write
\(k_d=\mathbb F_{q^d}\) for \(d\mid n\). In the next lemma all
varieties are quasi-projective. Over \(k_a\), \(a\mid n\), consider
finite disjoint unions of
\[
            \mathbb A^j_{k_d}\quad(a\mid d\mid n,\ j\geq0)
\]
as \(k_a\)-schemes. The empty union is allowed. We say that \(X\)
admits a presentation over \(k_a\) of the following form if
\begin{equation}\label{eq:endo-presentation}
        (D\times X)\amalg B\simeq_{\mathrm{pw}} C,
\end{equation}
where \(D,B,C\) are such unions and \(D\) has a \(k_a\)-point.
All products in this formula are over \(k_a\).

\begin{lemma}\label{lem:endo-norm}
Presentations \eqref{eq:endo-presentation} are preserved by finite
disjoint union, product, extension of scalars among the \(k_a\),
and Weil restriction along \(k_b/k_a\) for \(a\mid b\mid n\).
\end{lemma}
\begin{proof}
For addition use the product of the two multipliers. For products
write \(D_i X_i+B_i=C_i\) for the piecewise identifications.
Expanding the right sides verifies
\[
 D_1 D_2 X_1 X_2+C_1 B_2+B_1 C_2=C_1 C_2+B_1 B_2 .
\]
Extension of scalars follows from the decomposition of a tensor
product of finite fields.

Write \(N\) for Weil restriction from \(k_b\) to \(k_a\).
After base change to \(k_b\) it is the product of the conjugates,
with the cyclic descent action. In particular \(N\) carries the
displayed finite unions of affine spaces to unions of the same
form. Indeed, over \(k_n\) the component choices form a finite
permutation set. The stabilizer of any choice acts on its affine
space by semilinear permutation of coordinates, which descends
to a vector space over the corresponding intermediate field.
A rational point stays rational. Also \(N\) preserves piecewise
isomorphisms. Indeed the disjoint union of matching pieces maps
to each original variety by a morphism that is an isomorphism over
each stratum. For each of the two maps separately refine its target
strata to successive closed differences. After extending scalars,
filter the product of conjugate targets by the sum of their
filtration indices. On each layer the different index tuples
are open and closed, and the product map is an isomorphism
over each tuple. The filtration and the isomorphisms on the
layers descend. This gives the required two comparisons with
the Weil restriction of the disjoint union.

Merely viewing a \(k_b\)-variety with \eqref{eq:endo-presentation}
as a \(k_a\)-variety also preserves this property. Use \(N(D)\)
as multiplier. Over \(k_b\) this has \(D\) as a product factor,
and the remaining factors are conjugate finite unions as above.
Multiply the given comparison by them and forget to \(k_a\).

Now induct on \(b/a\) to treat \(N(X)\). Apply \(N\) to
\eqref{eq:endo-presentation}. On the left the constant choices
give \(N(D)N(X)\) and \(N(B)\). For a nonconstant choice of
factors from \(D X\) and \(B\), its stabilizer is a proper subgroup
of \(\operatorname{Gal}(k_b/k_a)\). Over the fixed field its term
is a product of Weil restrictions of conjugate factors along
extensions of smaller degree, one for each orbit of the stabilizer
on the embeddings. Thus its whole orbit term admits a presentation
by induction and the preceding paragraph. Combine the mixed terms
as \(M\), say \(D'M+B'=C'\). Multiplying the comparison by \(D'\)
and adjoining \(B'\) gives
\[
 D'N(D)N(X)+D'N(B)+C'=D'N(C)+B',
\]
as required.
\end{proof}

Let \(F=k((t))\), \(E=k_n((t))\), and
\(\gamma=a+t^c\beta\) with \(a\in k[[t]],\ c\geq0\) and
\(\bar\beta\) of degree \(n\). For \(0\leq j<n\) choose
\(D_j\equiv j\bmod n\) with \(D_j\geq c\binom n2=\delta\).
Let \(Y_j\) be the reduced projective scheme of
\(\gamma\)-stable sublattices of \(\mathcal O_E\) of colength
\(D_j\). These are finite Grassmannian conditions since each
lattice contains \(t^{D_j}\mathcal O_E\). For \(m\mid n\) let
\(Y^{(m)}\) be the disjoint union of the analogous \(n/m\)
schemes over \(k_m\) for \(E/F_m\), using representatives at
least \(\delta_m=c\binom{n/m}2\). Put
\[
 Z_m=\mathbb A_k^{\delta-m\delta_m}
              \times\operatorname{Res}_{k_m/k}Y^{(m)} .
\]
We use determinant classes here, so the unweighted union over
\(k_m\) includes every determinant class exactly once.

\begin{theorem}[Single-depth comparison on pieces]
\label{thm:endo-stabilized}
Form the remainder modulo the monic cyclotomic polynomial
\(\Phi_m(z)\) of the formal expression
\[
                  \sum_{j=0}^{n-1} z^j Y_j-z^\delta Z_m .
\]
For each coefficient write its positive and negative parts as
disjoint unions \(Y_+,Y_-\) by performing the division in the
free abelian group on the indicated symbols. There are finite
unions \(D,E_+,E_-,B\) of affine spaces over the \(k_d\) as in
\eqref{eq:endo-presentation}, with \(D(k)\ne\varnothing\)
and \(E_+(k)=E_-(k)=\varnothing\), and a piecewise isomorphism
\begin{equation}\label{eq:endo-pw-transfer}
 (D\times Y_+)\amalg E_+\amalg B
 \simeq_{\mathrm{pw}}
 (D\times Y_-)\amalg E_-\amalg B .
\end{equation}
In particular one gets an equivalence of the marked supported
cochains of the resulting finite pieces in
\(\operatorname{CatSH}(k)\) before group completion.
\end{theorem}
\begin{proof}
First each \(Y_j\) has a presentation
\eqref{eq:endo-presentation}. Partition by elementary divisors
\(\lambda_1\leq\cdots\leq\lambda_n\). Subtracting \(\lambda_1\)
is a fixed lattice translation on the piece. By the single-depth
calculation of Section~\ref{sec:character-transfer}, this piece
is a tower of affine bundles over the partial Hessenberg locus
for \(\bar\beta\) with \(F_i\) sent into \(F_{i+c}\), where
\(F_i\) is indexed by valuation. In applying that calculation
keep even the pieces without rational points. The digit
surjectivity uses regular semisimplicity and remains valid over
every extension. Remove repeated flag dimensions, imposing the
strongest target at each distinct source, to obtain the partial
flag problem of Theorem~\ref{thm:endo-reduction}. Every invariant
partial flag scheme for \(\bar\beta\) is finite \'etale split over
\(k_n\). Indeed over that field the distinct eigenvalues give
projectors by interpolation and a flag is a choice of nested
subsets of the eigenlines, also in families. Trivializing the
affine bundles on finite partitions now gives the assertion.
The same reasoning and Lemma~\ref{lem:endo-norm} apply to \(Z_m\).

For every \(b\equiv1\bmod n\), \(E\) remains a field after the
unramified extension of degree \(b\). Its normalized rational
lattices of colength \(d\equiv j\bmod n\) correspond bijectively to
\(Y_j(k_b)\) by multiplication by \(t^{(D_j-d)/n}\). Indeed
\(d\leq\delta\), and dividing a lattice by its largest common
power of \(t\) is the inverse, since the extension is unramified
and still a field. The same argument applies over \(k_{bm}\),
and \(k_b\otimes_k k_m=k_{bm}\). Thus the one-variable case of
Theorem~\ref{thm:transfer-character} at every primitive
\(m\)-th root shows that the count of the remainder is zero.
In particular \(Y_+\) and \(Y_-\) have equal counts over all
these fields.

Use a common multiplier and write \(D Y_\pm+B_\pm=C_\pm\).
Consider the two explicit unions
\(A_+=C_++B_-\) and \(A_-=C_-+B_+\).
Their counts are equal over every \(k_b\) above. Only the
\(k\)-components contribute to those counts, since \(d\mid n\)
and \(d\mid b\) imply \(d=1\). Equality at infinitely many
\(q^b\) gives equality of the multiplicities of each dimension
among these \(k\)-components by polynomial interpolation.
Let \(E_+\) consist of the remaining components of \(A_-\),
and \(E_-\) of the remaining components of \(A_+\).
There is now an isomorphism \(A_++E_+\simeq A_-+E_-\)
by matching components. Take \(B=B_++B_-\) and use the two
presentations to obtain \eqref{eq:endo-pw-transfer}. Apply
\eqref{eq:represented} on the matching pieces as in the proof
of the geometric modular law.
\end{proof}

The extra summands and multiplier are part of the conclusion.
The proof localizes no categorical coefficient and makes no
cancellation of these factors in \(\operatorname{CatSH}(k)\).
In particular it leaves open a comparison respecting every
attachment of the original incidence filtration. The arithmetic
input remains Theorem~\ref{thm:transfer-character}.

\section[Hecke correspondences and the elliptic Hall algebra]{Hecke correspondences, cyclic parking functions and the elliptic Hall algebra}
\label{sec:hall-transfer}

We identify the numerical operator extracted from the categorical
lattice filtration of Section~\ref{sec:character-transfer}. The
comparison uses the symmetric-function theorem of Kim and Oh
\cite[Theorem~A]{KimOhCyclic}. We give a finite-field argument for
the input to their theorem. In particular we need no identification
of complex monodromy traces with arithmetic Frobenius traces.
At integral slopes the resulting Macdonald formula gives a separate
proof of character transfer for unramified field extensions at
arbitrary depth.

\subsection{Finite Hecke correspondences}

Let \(V=k^h\), \(k=\mathbb F_q\), and let \(\mathcal F\) be the
variety of complete ascending flags of \(V\). For a weakly
increasing function \(m:\{1,\ldots,h\}\to\{1,\ldots,h\}\)
with \(m(j)\ge j\), take the closed correspondence
\[
 \mathcal H_m=\{(F,G)\in\mathcal F^2:G_j\subseteq F_{m(j)}
                                    \text{ for all }j\}.
\]
For an ordered tuple \(\boldsymbol m=(m_0,\ldots,m_{e-1})\)
and an automorphism \(S\) of \(V\), impose these conditions
successively with \(F_e=SF_0\). Denote the resulting projective
scheme by \(Z_{\boldsymbol m}(S)\), using its reduction for
geometric strata.

There are two categorical constructions here. In the geometric
one we keep the closed incidence conditions, the partial flags
and the rank strata with all their restriction maps. For the
finite arithmetic one take \(k\)-points. For a finite set \(P\)
put a copy of \(\mathrm{EKGL}_k\) at each element and take their
direct sum in \(\operatorname{CatSH}(k)\). A span \(P\leftarrow D
\to P'\) acts by copying to the indices of \(D\) and adding over
each output index. These maps compose by fiber product since
addition is the fold map for a finite biproduct. Equivalently,
use the finite constant schemes on these sets, with pullback and
finite direct image of their complexes. In this description
composition and its coherences are induced by the canonical
bijections of iterated fiber products.

For instance the correspondence changing just the \(i\)-plane to a
different one, keeping its neighbors, composed with itself has
\(q\) choices of intermediate plane over the diagonal and \(q-1\)
over each off-diagonal pair with the indicated neighbors. Indeed
the possible planes form a projective line. Thus the two terms
of the quadratic Hecke relation are realized by disjoint pieces
of the correspondence. Closing the composite of the
\(\mathcal H_{m_\ell}(k)\) by \(S\) gives the finite indexing
set \(Z_{\boldsymbol m}(S)(k)\). This use of finite sets retains
the coefficient on every point. It forgets the boundary maps of
the geometric incidence varieties.

\subsection{The character of a cyclic incidence}

Write \(A_m(F,G)=\mathbf 1_{\{G_j\subseteq F_{m(j)}\ \forall j\}}\)
for the corresponding matrix on functions on \(\mathcal F(k)\),
and \(A=A_{m_0}\cdots A_{m_{e-1}}\). All these matrices commute
with the permutation representation \(\rho\) of
\(\operatorname{GL}(V)\). We use the ordinary Hall pairing on
symmetric functions, with \(h_\lambda\) and \(m_\lambda\) dual,
and \(\omega h_i=e_i\). Here \(h_i,e_i,m_\lambda\) denote the
complete, elementary and monomial symmetric functions.

At each height \(\ell\) modulo \(e\) choose a permutation
\(p_\ell\) of the positions \(1,\ldots,h\). An ordered loop
decomposition is such a list of permutations satisfying
\[
 p_\ell(r)\le m_\ell(p_{\ell+1}(r)).
\]
For a composition \(\beta\) of \(h\), call the decomposition
colorable of type \(\beta\) if at each adjacent pair \(r,r+1\)
internal to a consecutive block of lengths \(\beta\) one has
\[
             p_\ell(r)>m_\ell(p_{\ell+1}(r+1))
             \quad\text{for every }\ell.
\]
Its ascent number \(b\) counts the triples \((\ell,r,s)\) with
\(r<s\) and
\(p_\ell(r)<p_\ell(s)\le m_\ell(p_{\ell+1}(r))\).
In the conventions of \cite[\S5, Lemma~5.2]{KimOhCyclic},
the cyclic chromatic symmetric function
\(\Xi_{\boldsymbol m}(Y;u)\) is characterized by
\[
  [Y^\beta]\,\omega\Xi_{\boldsymbol m}(Y;u)
       =\sum_{\text{colorable of type }\beta}u^b.
\]

\begin{proposition}[Finite Hecke trace]\label{prop:hall-trace}
Put \(D_{\boldsymbol m}=\sum_{\ell,j}(m_\ell(j)-j)\).
For every \(S\in\operatorname{GL}(V)\),
\[
 \#Z_{\boldsymbol m}(S)(k)=
 q^{D_{\boldsymbol m}}
 \big\langle\Xi_{\boldsymbol m}(Y;q^{-1}),\Phi_S(Y)\big\rangle .
\]
\end{proposition}
\begin{proof}
The left side is \(\operatorname{Tr}(A\rho(S))\). By the
complete-flag reduction in Lemma~\ref{lem:cyclic-reduction},
before imposing generation, there exists a homogeneous symmetric
function \(H=\sum_{\lambda\vdash h}c_\lambda h_\lambda\) such that
this trace is \(\langle H,\Phi_S\rangle\) for every \(S\).
Indeed the reduction expresses the count by invariant partial
flags using coefficients independent of \(S\). We calculate \(H\)
by averaging this equality.

Let \(U\) be the upper unitriangular group and take a nontrivial
additive character of \(k\). Apply it to the sum of \(u_{r,r+1}\)
over the internal positions of \(\beta\) to get a character
\(\chi_\beta\) of \(U\). Project to functions satisfying
\(f(uF)=\chi_\beta(u)f(F)\) by averaging. On flags of type
\(\lambda\) the dimension of this space is
\(\langle e_\beta,h_\lambda\rangle\). Indeed the \(U\)-orbits
are indexed by assignments of the coordinate vectors to the flag
increments of sizes \(\lambda_i\), by row reduction. For a
coordinate flag the character is trivial on its stabilizer
precisely when the assigned increment indices strictly decrease
within every \(\beta\)-block. This is the choice of a zero-one
matrix with row sums \(\beta\) and column sums \(\lambda\),
counted by \([Y^\lambda]e_\beta\). Thus the trace of \(A\)
on the indicated character space of complete flags is
\(\langle H,e_\beta\rangle\).

For a permutation \(p\) let the \(j\)-plane of its coordinate flag
be spanned by the basis vectors with \(p(r)\le j\). Use the
orbit functions equal to one at the chosen coordinate flags of
the admissible orbits. In the entry of \(A_{m_\ell}\) from a
flag of positions \(p'\) to one of positions \(p\), sum
\(\chi_\beta(u)\) over those \(u\) taking the former flag into
the incidence with the latter, and divide by the stabilizer size
of the former. The diagonal entries require
\(p(s)\le m_\ell(p'(s))\). The variable \(u_{rs}\), \(r<s\),
is free precisely when \(p(r)\le m_\ell(p'(s))\) and otherwise
is zero. Orthogonality eliminates a term if any internal
\(u_{r,r+1}\) is free. The surviving conditions imply admissibility
of both flags by monotonicity, and the entry is \(q\) to the power
\[
 \#\{r<s:p(r)\le m_\ell(p'(s))\}
                  -\#\{r<s:p'(r)<p'(s)\}.
\]
In the cyclic sum of these exponents replace \(p'\) by \(p\)
in the subtracted terms. For each \(s\) the positions strictly
above \(p(s)\) and at most \(m_\ell(p'(s))\) contribute to this
difference if their indices are smaller than \(s\). Those whose
indices are larger contribute to the ascent number. The two
counts sum over the cycle to \(D_{\boldsymbol m}\). The trace
is therefore \(\sum q^{D_{\boldsymbol m}-b}\) over the indicated
colorable decompositions. Comparing the pairings with all
\(e_\beta\) proves the formula.
\end{proof}

\subsection{From leading jumps to cyclic parking functions}

Keep the coprime positive integers \(a,e\) of
\eqref{eq:operator-def}. First work with an invertible regular
semisimple \(T\) on \(V\), of irreducible-factor degrees \(\lambda\).
Use the product of the rings \(k_{\lambda_i}[[\rho]]\) with
\(u_i=\beta_i+\rho\) as in the construction preceding
Theorem~\ref{thm:cyclotomic-recursion}. Sum over all finite-colength
stable lattices inside this product, including those whose projection
to a factor lies in its maximal ideal. Denote the generating function
with the same flags and colength variable by \(P^+(X;z)\).
Dividing out the minimum powers of \(\rho\) on the separate factors
preserves the flag operator. Since \(\Phi_T=p_\lambda\), this gives
\begin{equation}\label{eq:hall-saturation}
 P^+(X;z)=
 \frac{B_{a,e,h}(q,z)p_\lambda}{\prod_i(1-z^{\lambda_i})}.
\end{equation}

To calculate this series keep the fixed ambient product in
\eqref{eq:leading-flags} and drop the generation condition and
the accompanying upper bound on grades. At fixed colength there
are still finitely many types. Lemma~\ref{lem:slope-lifts} continues
to give \(q^r\) lifts here. In its dual calculation a putative
obstruction is a periodic operator decreasing the basis grades
by at least \(s+a\), hence nilpotent on the sum of the \(e\)
residue spaces after identification by \(x\). It commutes with
\(Y\) and with \(T=x^{-a}Y^e\). Over a splitting field each
\(T\)-eigenspace has one line in each residue space. The isomorphism
\(Y\) transports these lines around a single cycle. A homogeneous
operator commuting with \(Y\) that is nonzero on one line of the
cycle must be nonzero on each line, and permutes them up to nonzero
scalars. Nilpotence excludes this possibility.

For a fixed monomial in \(X_1,\ldots,X_l\), place the jumps
\((b_i,l_i)\) with \(b_i\equiv a\ell\bmod e\) in row
\(\ell\), \(0\le\ell<e\), sorting each row increasingly by
\((b_i,l_i)\). The \(h\) positions are called sheets. At a jump
put a north step with lower endpoint and label
\[
      \left(\frac{a\ell-b_i}{e},\ell\right),
                   \qquad c_i=l+1-l_i .
\]
Join successive steps in each sheet by east steps, translating the
initial step by \((a,e)\) at the end. An old jump \(i\) can
be followed by a jump \(j\) in the next row precisely when
\[
 b_j<b_i+a,\qquad\text{or}\qquad
 b_j=b_i+a\ \text{ and }\ l_j\le l_i .
\]
This is the weak extension rule for the reversed labels \(c_i\).
By \eqref{eq:leading-flags} the image of the initial segment
through \(i\) must fit in the space spanned by the permitted
initial segment of the next row. The resulting dimension bounds
are exactly the extension inequalities for equal sheet indices.
If one fails the incidence is empty. Otherwise the construction
gives a dominant tuple of weak cyclic parking functions in the
order of \cite[(3.1) and \S5]{KimOhCyclic}. In reverse, the
coordinates and labels recover the multiset at every row. The
area is \(L=\sum_i\lfloor b_i/e\rfloor\). Reversing the variables
recovers the original monomial. Since the final series is symmetric
by \eqref{eq:hall-saturation}, it suffices to choose the original
exponents in reverse partition order. Then the new label
multiplicities form a partition, as in \cite[(1.2)]{KimOhCyclic}.

At row \(\ell+1\) number the steps in reverse sheet order.
Let \(m_\ell(j)\) be the number of old steps which can be extended
to step \(j\). They constitute an initial segment in reverse
order, and \(m_\ell(j)\ge j\). This gives precisely the tuple
\(\boldsymbol m\) used in \cite[\S5]{KimOhCyclic}. To see the
correspondence with the incidence, refine the flags to full flags.
If exactly \(v\) old steps are forbidden for a given next step in
the original order, the space of the first \(v\) old steps must
map into the span strictly preceding that next step. Taking
annihilators gives the inclusion of the \(j\)-th dual space of
the next flag in the \((h-v)\)-th dual space of the old flag.
Here \(h-v=m_\ell(j)\). These conditions are unchanged inside
the groups of equal types, so forgetting the refinements has
fiber a product of complete flag varieties. Transport along the
isomorphisms in the cycle gives the closing operator \(T^\vee\)
on the dual, whose invariant-flag function is \(p_\lambda\).
Writing \(d_1,d_2,\ldots\) for the multiplicities of identical
pairs and \([d]_u!=\prod_{j=1}^d(1+u+\cdots+u^{j-1})\), we have
proved that the contribution of this multiset to the indicated
coefficient is
\begin{equation}\label{eq:hall-piece}
 z^L q^{r+D_{\boldsymbol m}}
 \frac{\langle\Xi_{\boldsymbol m}(Y;q^{-1}),p_\lambda(Y)\rangle}
      {\prod_j[d_j]_q!}.
\end{equation}

\begin{lemma}[The grading]\label{lem:hall-grading}
With the weak parking statistic of \cite[\S3]{KimOhCyclic},
\[
   r+D_{\boldsymbol m}-\sum_j\binom{d_j}{2}
       =D_{a,e}(h)-\overline{\operatorname{stat}}.
\]
\end{lemma}
\begin{proof}
Extend \(v_s\) from Lemma~\ref{lem:slope-lifts} to \(s=0\)
by the same rule. Then \(v_0=e\binom h2-\sum_j\binom{d_j}2\).
The forbidden pairs of consecutive rows number \(v_a\), so
\(D_{\boldsymbol m}=e\binom h2-v_a\). Telescoping gives
\[
 \begin{aligned}
 r+D_{\boldsymbol m}-\sum_j\binom{d_j}2
   &=\sum_{s=0}^{a-1}v_s\\
   &=\#\{(i,j,u):u\ge1,\ 0\le b_j-b_i-eu<a\}\\
   &\quad+\#\{(i,j):0\le b_j-b_i<a,\ l_i<l_j\}.
 \end{aligned}
\]
Indeed, in a counted pair either \(b_j-b_i-s\) is a positive
multiple of \(e\) or it vanishes and the colors are strictly ordered.

If \(t_i\) is the sheet of step \(i\), its content is
\(C_i=hb_i+t_i-1\). For each north step \(j\) with successor
\(j'\), the following east steps have contents
\(C_j-heu\) for \(1\le u\le(b_j+a-b_{j'})/e\).
Thus counting pairs consisting of a north step of lower content
and an east step of higher content gives
\[
 \sum_{i,j}\sum_{u\ge1}
     \mathbf 1_{\{0<C_j-C_i-heu\le ha\}} ,
\]
where \(i,j\) run through the north steps. In fact extend the
east strings indefinitely and subtract the tails, which begin
at \(C_{j'}-ha-he\), then reindex by the successors.
If \(b_j-b_i-eu=0\), step \(j\) is strictly later in the
same row, so \(t_j>t_i\). If the difference is \(a\), then
\(b_j>b_i+a\) and \(j\) is strictly later than the successor
of \(i\) in its row, so again \(t_j>t_i\). Consequently this
sum equals the first count in the preceding display.

A weak labeled inversion has \(0<C_j-C_i<ha\) and
\(c_i>c_j\), equivalently \(l_i<l_j\). At equal grades this
color inequality puts \(j\) strictly later. At \(b_j=b_i+a\),
the successor of \(i\) either has smaller grade than \(j\) or
has the same grade with color at most \(l_i\). Thus \(j\)
again has a strictly larger sheet index. This proves that the
second count is the weak labeled inversion number. Their sum
is the complement of the weak statistic in
\(((ah-1)(eh-1)+h-1)/2=D_{a,e}(h)\), as claimed.
\end{proof}

\subsection{The normalization and its cyclotomic specialization}

Write \(Q=q^{-1}\) and use the elliptic Hall representation with
parameters \(Q,z\) of \cite[\S2.1]{KimOhCyclic}. In this paragraph
\(X^{a,e}\) denotes the alphabet of the commuting copy of the
symmetric functions of slope \(a/e\) in that algebra. Evaluation
on \(1\) means applying the resulting operator to the vacuum.
Put \(M=(1-Q)(1-z)\). In plethystic notation
\(p_j[-M]=-(1-Q^j)(1-z^j)\).

\begin{theorem}[The saturation operator]\label{thm:hall-normalization}
For every symmetric function \(f\) homogeneous of degree \(h\),
\begin{equation}\label{eq:hall-normalization}
  q^{-D_{a,e}(h)} B_{a,e,h}(q,z) f
     =\omega_X\left((\omega f)[-M X^{a,e}]\cdot1\right).
\end{equation}
At integral slope this specializes to
\[
  B_{a,1,h}(q,z)=q^{a\binom h2}\omega\nabla_{Q,z}^{\,a}\omega,
\]
where \(\nabla_{Q,z}\) acts on the modified Macdonald polynomial
\(\widetilde H_\nu\) by \(Q^{n(\nu')}z^{n(\nu)}\), with
\(n(\nu)=\sum_i(i-1)\nu_i\).
\end{theorem}
\begin{proof}
For the regular semisimple calculation above set
\[
 \mathcal F(X,Y)=\omega_X\big(e_h[-X^{a,e}Y]\cdot1\big).
\]
By \cite[Theorem~A, (1.2) and \S5]{KimOhCyclic}, the coefficient
of the monomial symmetric function of a given label type is the
sum over the dominant weak tuples of that type of
\[
 z^{L} Q^{\overline{\operatorname{stat}}}
 \frac{\Xi_{\boldsymbol m}[Y/(1-Q);Q]}{\prod_j[d_j]_Q!}.
\]
Use \([d]_q!=q^{\binom d2}[d]_Q!\) and
Lemma~\ref{lem:hall-grading} in \eqref{eq:hall-piece}. Summation
over all grades, coefficientwise in \(z\), gives
\[
 q^{-D_{a,e}(h)}P^+(X;z)
    =\langle\mathcal F(X,(1-Q)Y),p_\lambda(Y)\rangle_Y ,
\]
with plethystic substitution in the second alphabet. The
saturation factor in \eqref{eq:hall-saturation} further replaces
\((1-Q)Y\) by \(M Y\). The power-sum expansion of \(e_h\)
therefore gives
\[
 \langle\mathcal F(X,MY),p_\lambda(Y)\rangle_Y
   =(-1)^h\omega_X\big(p_\lambda[M X^{a,e}]\cdot1\big)
   =\omega_X\big((\omega p_\lambda)[-M X^{a,e}]\cdot1\big).
\]
The sign uses \(\omega p_\lambda=(-1)^{h-\ell(\lambda)}p_\lambda\).
Every partition occurs for all sufficiently large finite fields.
Interpolation in \(q\) and the power-sum basis prove
\eqref{eq:hall-normalization}. In particular the formula applies
to \(\Phi_T\) for the nonsemisimple \(T\) occurring at intermediate
steps by Lemma~\ref{lem:cyclic-reduction}. The integral-slope
assertion follows from the vertical action and conjugation by
\(\nabla\), as in \cite[(2.4)]{KimOhCyclic}.
\end{proof}

The operator on the right of \eqref{eq:hall-normalization} is
regular at every \(z\) over \(\mathbb Q(q)\), by its polynomial
description on the left. Hence \eqref{eq:operator-intertwining}
gives a cyclotomic relation for these vacuum values. More
explicitly, write \(\mathcal V_{a,e,h}(Q,z)\) for the right
side acting on degree \(h\). For \(m\mid h\) and \(\zeta\)
of exact order \(m\),
\begin{equation}\label{eq:hall-frob}
 \mathcal V_{a,e,h}(Q,\zeta)\psi_m
   =\zeta^{D_{a,e}(h)}
         \psi_m\mathcal V_{a,e,h/m}(Q^m,1).
\end{equation}
This identity uses the character-transfer theorem of
Section~\ref{sec:character-transfer}. It specializes the normalized operator as a whole.
No specialization of the individual generators of a double
affine Hecke algebra is required.

\begin{proposition}[An independent unramified calculation]
\label{prop:hall-unramified}
For \(e=1\), \eqref{eq:hall-frob} follows from the Macdonald
formula alone. Consequently \eqref{eq:transfer-character} for
unramified \(E/F\) follows from the lattice filtration and the
symmetric-function identities without spherical transfer.
\end{proposition}
\begin{proof}
For a partition \(\nu\) of \(h_0=h/m\), let \(\nu^{[m]}\)
repeat each part \(m\) times. By the root-of-unity factorization
of Descouens and Morita \cite[Corollary~5.2]{DescouensMorita},
\(\widetilde H_{\nu^{[m]}}(X;Q,\zeta)\) is a nonzero scalar
multiple over \(\mathbb Q(Q,\zeta)\) of
\[
              \psi_m\big(h_\nu[X/(1-Q^m)]\big),
\]
where \(\psi_m\) acts on the variables alone. Indeed the
plethysm with \(p_m\) in that factorization, evaluated at
\(X/(1-Q)\), replaces \(p_j\) by \(p_{mj}/(1-Q^{mj})\).
The case of order one identifies
\(\widetilde H_\nu(X;Q^m,1)\) with a nonzero multiple of
\(h_\nu[X/(1-Q^m)]\). These latter vectors form a basis,
since the indicated alphabet substitution is invertible.

The Macdonald eigenvector equations can be specialized since
\(\nabla\) in each fixed degree is regular in \(z\) by
Theorem~\ref{thm:hall-normalization} with \(a=e=1\).
We have
\[
 n((\nu^{[m]})')=m n(\nu'),\qquad
 n(\nu^{[m]})=m^2n(\nu)+\binom m2 h_0 .
\]
The first equality follows by summing \(\binom{\nu_i}2\)
with repetitions, and the second by summing the row indices of
each block. Thus
\[
 \nabla_{Q,\zeta}^{\,a}\psi_m
     =\zeta^{a\binom m2 h_0}\psi_m\nabla_{Q^m,1}^{\,a}.
\]
The two signs obtained by commuting \(\omega\) through \(\psi_m\)
cancel, since on degree \(h_0\) each is
\((-1)^{(m-1)h_0}\). The exponent differs from
\(a\binom h2\) by a multiple of \(m\). This proves the integral
case of \eqref{eq:hall-frob}.

We spell out the induction for unramified \(E/F\) of degree \(n\).
The case \(n=1\) is immediate. At a residue degree \(d>1\)
of \(\bar\gamma\), set \(g=\gcd(m,d)\) and \(l=\operatorname{lcm}(m,d)\).
The order contains \(\mathcal O_{F_d}\), so the residue step
above \eqref{eq:leading-flags} gives
\[
 P_{\gamma,F}(X;z)=\psi_d P_{\gamma,F_d}(X;z^d),
 \qquad \delta=d\delta_d .
\]
Over \(F_m\) the analogous degree is \(d/g\), the new field
is \(F_l\), and \(\delta_m=(d/g)\delta_l\).
Use induction over \(F_d\) at \(\zeta^d\) of order \(m/g\).
The substitutions agree since
\(\psi_d\psi_{m/g}=\psi_m\psi_{d/g}\), and
\(m\delta_m=d(m/g)\delta_l\). This gives
\eqref{eq:transfer-character}.

At residue degree one subtract a scalar lift and write
\(\gamma=c+t^a\beta\) with \(\beta\) a unit and \(a>0\).
The saturation step is over \(\mathcal O_F[\beta]\). The first
identity of Theorem~\ref{thm:cyclotomic-recursion}, which follows
from the digit calculation, gives
\(P_{\gamma,F}=B_{a,1,n}(q,z)P_{\beta,F}\).
Equivalently, fix the saturation \(N=\mathcal O_F[\beta]M\)
and apply \eqref{eq:operator-def} to the action of \(\beta\)
on \(N/tN\). Indeed \(\rho=t\beta^b\) differs from \(t\)
by a unit of the enlarged order, so \(N/\rho N=N/tN\) and the
induced operator \(u\) is \(\beta\).
This argument also applies over \(F_m\).
The indices drop by \(a\binom n2\) and \(a\binom{n/m}2\),
respectively, by the power bases. Now use induction on the
index for \(\beta\), then the integral-slope identity just proved.
Its phase and powers of \(q\) are precisely the changes of the
two index factors in \eqref{eq:transfer-character}. This finishes
the induction on degree and index.
\end{proof}

\begin{example}[The quadratic slope-one operator]
In degree two the modified Macdonald eigenvectors are
\(s_2+Q s_{11}\) and \(s_2+z s_{11}\), with eigenvalues
\(Q,z\). Here \(s_\nu\) denotes a Schur function. Solving the
two eigenvector equations gives
\(\nabla s_{11}=s_2+(Q+z)s_{11}\) and
\(\nabla s_2=-Qz s_{11}\).
An irreducible quadratic residue operator has invariant-flag
function \(p_2=s_2-s_{11}\). Therefore
\[
  B_{1,1,2}(q,z)p_2=(1+(q+1)z)s_2+q s_{11}.
\]
At \(z=-1\) this is \(-q p_2\), including the sign from
the index one. The coefficient of \(X_1 X_2\) vanishes, while
the one-variable specialization at \(X_1=1\) equals \(-q\).
This recovers the two vertex types and the missing invariant
line in the signed calculation.
\end{example}

\begin{example}[A ramified slope with a moving family]
\label{ex:hall-cusp}
Take \(k\) finite of characteristic different from three,
\(x=\rho^3,\ y=\rho^2\) in \(O=k[[\rho]]\), so
\(R=k[[\rho^2,\rho^3]]\). The index is one. Each normalized
lattice contains a unit and hence the conductor \(\rho^2O\).
Besides \(O\) itself the possibilities are exactly
\[
                 k(1+c\rho)+\rho^2O,\qquad c\in k .
\]
Indeed the colength-one locus is the open chart of lines in
\(O/\rho^2O\) transverse to the residue-zero line. On this chart
multiplication by \(1+c\rho\) identifies the universal lattice
with the constant family of copies of \(R\), compatibly with
\(x\) and \(y\). Thus the marked stratum is an affine line
with the flag problem for the cyclic module
\(R/xR=k[y]/(y^3)\), whose flag function is \(h_3\).

On \(O/xO\), multiplication by \(y\) has type \((2,1)\).
There are \(q+1\) stable lines in the kernel and \(q+1\) stable
planes containing the image. The image line allows all these
planes, and every other stable line forces the kernel plane.
Thus the complete flags number \(2q+1\). These coefficients
give \(s_3+q s_{21}\) in the Schur basis. We obtain
\[
 B_{2,3,1}(q,z)p_1=(1+qz)s_3+q s_{21},
 \qquad
 e_1[-M X^{2,3}]\cdot1=(Q+z)s_{111}+s_{21}
\]
by \eqref{eq:hall-normalization}. The unweighted lattice count
alone would lose the \(s_{21}\) term.
\end{example}

The Hecke correspondences above have categorical coefficients.
The elliptic Hall and Macdonald identification concerns their
arithmetic operators. An action on the entire filtered categorical
lattice object would also have to intertwine restriction to the
closures of the saturation strata. Neither the finite-set
construction nor the symmetric-function identity supplies these
additional maps.

\clearpage
\addtocontents{toc}{\protect\par\protect\addvspace{7pt}\protect\noindent{\protect\textbf{G\quad Global endoscopy, Hitchin fibers and mirror symmetry}}\protect\par\protect\nobreak\protect\vspace{2pt}}
\markboth{Global endoscopy}{}
\noindent{\bfseries\large G\qquad Global endoscopy, Hitchin fibers and mirror symmetry}\par
\smallskip\noindent We study two contributions to the cochains
of singular fibers that disappear under affine-line localization.
One comes from nodes at auxiliary places, the other from the
scheme structure of a twisted sector over the origin of the
Hitchin base.

\section{Auxiliary places in the Hitchin product formula}
\label{sec:hitchin-stabilization}

In their proof of the motivic fundamental lemma, Forey, Loeser and
Wyss use a product formula to separate the orbital integral at a
distinguished place from factors at auxiliary places of the curve
\cite[(6.2.3), (6.3.2) and (6.4.1)]{FLWEndoscopy}. In the
third case of \cite[\S6.4]{FLWEndoscopy}, an auxiliary place
of degree \(d\) contributes \(\mathbb L^d\) to the character
component. Here the quotient of the affine Springer fiber is
a Weil restriction. After splitting, each factor is a rational
nodal curve or a pair of projective lines meeting at two points.
In the second case an involution exchanges the lines and the nodes.

We compute the cochains of these curves before taking the global
Picard quotient. For a product of pairs of lines, the simultaneous
sign component contains a summand for each nonempty subset of
the factors. The parameter scheme at the distinguished place
may be singular. If it has a rational point, every such summand
is nonzero. This calculation does not require a categorical version
of the product formula.

\subsection{Auxiliary places with a singular parameter}

Let \(k\) be a field of characteristic different from two.
Take the curve \(C\) with involution \(\sigma\) of
Theorem~\ref{thm:transfer-node}, with the two copies of
\(\mathbb P^1\) given the same coordinate and \(0\) glued to
\(\infty\) on the other copy. Its quotient \(C/\langle\sigma\rangle\)
is the split rational nodal curve obtained by identifying \(0\)
and \(\infty\) on one line. Put \(Q=\operatorname{Spec}k[x,y]/(xy)\).
For a separated scheme \(W\) of finite type over \(k\) with
structure map \(p_W\), write
\[
 \mathrm K^{\mathrm{cat}}(W/k)=
    g_k\bigl(p_{W,*}\mathrm{EKGL}_W\bigr)[1/2]
       \quad\text{in }\operatorname{CatSH}(k)^{\mathrm{gp}}[1/2].
\]
Thus we use ordinary cochains on \(W\), with group completion
applied after direct image. By Theorem~\ref{thm:geometric-completion}
these have nonconnective \(K\)-theory on smooth test schemes in
every Tate degree, with two inverted. In this assertion one can
invert two on the evaluations by Lemma~\ref{lem:realized-colimits}
and compactness of smooth graph motives.

For a finite set \(I\), put coordinates \(x_i,y_i\) on the copies
of \(Q\). Let \(r_{x_i}\) set \(x_i\) equal to zero while preserving
all other coordinates, and define \(r_{y_i}\) similarly.
Define the summand reduced on all branches by
\begin{equation}\label{eq:branch-reduced}
 \mathrm K^{\mathrm{cat}}_{\mathrm{node}}(W;I)
 =
 \operatorname{im}\left(
 \prod_{i\in I}(1-r_{x_i}^*)(1-r_{y_i}^*)\
 \text{ on }\ \mathrm K^{\mathrm{cat}}\bigl((W\times Q^I)/k\bigr)
 \right).
\end{equation}
The endomorphisms are commuting idempotents. Their images exist in
the indicated presentable stable category. For \(I=\varnothing\)
this is \(\mathrm K^{\mathrm{cat}}(W/k)\).
The use of both branches is essential for singular \(W\). Even
pullback from \(W\) to \(W\times\mathbb A^1\) can then have a
nonzero complementary summand.

\begin{theorem}[Split auxiliary places]\label{thm:auxiliary-places}
Let \(S\) be a finite ordered set of places. On \(C^S\) use one
copy of \(\sigma\) for each place. Write the superscript
\((-,\ldots,-)\) for the image of the product of the projectors
\((1-\sigma_i^*)/2\). There is an equivalence natural in \(W\)
\begin{equation}\label{eq:auxiliary-product}
 \mathrm K^{\mathrm{cat}}\bigl((W\times C^S)/k\bigr)^{(-,\ldots,-)}
 \ \simeq\
 \bigoplus_{I\subseteq S}\mathrm K^{\mathrm{cat}}_{\mathrm{node}}(W;I).
\end{equation}
For one place with the trivial character one has
\begin{align}
 \mathrm K^{\mathrm{cat}}\bigl((W\times(C/\langle\sigma\rangle))/k\bigr)
 &\simeq
 \mathrm K^{\mathrm{cat}}\bigl((W\times C)/k\bigr)^+
 \notag\\
 &\simeq
 \mathrm K^{\mathrm{cat}}(W/k)^{\oplus 2}
 \oplus\Omega\mathrm K^{\mathrm{cat}}(W/k)
 \notag\\[-2pt]
 &\hspace{12mm}\oplus
       \mathrm K^{\mathrm{cat}}_{\mathrm{node}}(W;\{1\}).
 \label{eq:auxiliary-trivial}
\end{align}
Every term in \eqref{eq:branch-reduced} with \(I\ne\varnothing\)
vanishes under affine-line localization.
\end{theorem}

\begin{proof}
First consider one copy of \(C\). For this proof abbreviate
\(A=\mathrm K^{\mathrm{cat}}(W/k)\) and let
\[
 N_x=\operatorname{fib}\left(
 \mathrm K^{\mathrm{cat}}\bigl((W\times\mathbb A^1_x)/k\bigr)
          \xrightarrow{0^*} A\right),
\]
with the analogous definition for \(N_y\).
Write \(B=\mathrm K^{\mathrm{cat}}_{\mathrm{node}}(W;\{1\})\).
The two branch retractions and their common composite at the
origin split the cochains of \(W\times Q\) into
\[
                   A\oplus N_x\oplus N_y\oplus B.
\]
In fact the projector setting both coordinates to zero has image
\(A\). The projector setting only \(y\) to zero and then removing
the constant term has image \(N_x\) by projection onto the
\(x\)-axis and its section. Interchanging the axes gives \(N_y\).
The last projector is \eqref{eq:branch-reduced}.

Cover the projective line by its two affine charts with coordinates
\(x,y=x^{-1}\). Zariski descent gives a triangle
\[
 \mathrm K^{\mathrm{cat}}\bigl((W\times\mathbb P^1)/k\bigr)
 \longrightarrow (A\oplus N_x)\oplus(A\oplus N_y)
 \xrightarrow{\,j_x^*-j_y^*\,}
 \mathrm K^{\mathrm{cat}}\bigl((W\times\mathbb G_m)/k\bigr),
\]
where \(j_x,j_y\) include the overlap. This follows from
Theorem~\ref{thm:geometric-completion} by testing the square
on smooth parameters. On the left the projective bundle formula
gives \(A\oplus A\) by constant pullback and multiplication by
\([\mathcal O]-[\mathcal O(-1)]\). The standard trivializations
on the two charts make the first arrow diagonal on the first
summand and zero on the second. These operations on labels commute
with transfers in the parameter, by exterior product. Taking the
cofiber gives
\[
 \mathrm K^{\mathrm{cat}}\bigl((W\times\mathbb G_m)/k\bigr)
       \simeq A\oplus N_x\oplus N_y\oplus\Sigma A.
\]
The map from the two charts sends
\((v,n,w,m)\) to \((v-w,n,-m,0)\), choosing the sign of the
\(N_y\) coordinate accordingly. The splittings are natural in \(W\).

Cover \(C\) by the complements of the two nodes. Each open is
isomorphic to \(Q\), and their intersection is a pair of punctured
lines. Use coordinates on the two branches of the first open so that
on the first overlap component the two charts have coordinates
\(x\) and \(y=x^{-1}\) after the second open is identified with
the first by \(\sigma\). For \(\epsilon=1,-1\), a pair of values
in the \(\epsilon\)-summand of the two opens is determined by
\((u,\epsilon\sigma^*u)\). The target of the difference of
restrictions carries the negative of the swap of the overlap
components, because the order of the two opens is reversed.
Projection onto the first overlap component therefore identifies
the \(\epsilon\)-part of the difference map with
\[
 \begin{aligned}
 A\oplus N_x\oplus N_y\oplus B&
          \longrightarrow A\oplus N_x\oplus N_y\oplus\Sigma A,\\
 (v,n,m,b)&\longmapsto ((1-\epsilon)v,n,-\epsilon m,0).
 \end{aligned}
\]
Indeed the two restrictions factor through the two full affine
branches. This calculation of the equivariant fiber can also be made
with the two-term alternating \v Cech diagram, whose difference
map has exactly the indicated sign on the overlap.
For \(\epsilon=-1\) the constant map is multiplication by two, hence
invertible. The fiber is \(B\oplus A\). For \(\epsilon=1\) it is
\(B\oplus A^{\oplus 2}\oplus\Omega A\). The two affine-line
remainders have canceled in both cases. If \(W=\operatorname{Spec}k\)
they were already zero, and the negative case recovers the
decomposition in Theorem~\ref{thm:transfer-node}.

For the quotient, \(C\to C/\langle\sigma\rangle\) is a finite
\'etale double cover. The two components map by the same
normalization away from the nodes, and at each node the map
identifies the two branches with those of the quotient, inducing
an isomorphism on completed local rings. Its direct image of the
structure sheaf is \(\mathcal O\oplus L\) with \(L^{\otimes2}\simeq
\mathcal O\). The class \([L]-1\) has square zero. Indeed \(L\)
is trivial off the node since that open is \(\mathbb G_m\), and
trivial on a neighborhood of the node. By localization its class
minus one lifts to classes supported on the two respective
complements. The tensor product has empty support. Thus
\(2([L]-1)=0\), and the direct image class is two after inversion
of two. These identities pull back to the product with \(W\) and
any smooth test. By the projection formula the composite of
pullback and then transfer is multiplication by two there. In the
other order it is \(1+\sigma^*\) by the torsor square. Hence pullback
identifies the quotient cochains with the positive summand.

For several places, apply the one-place result with the other
factors included in \(W\). Naturality permits taking their sign
projectors and the branch projectors from earlier steps. At each
step there is a choice between the constant contribution and the
summand reduced on both branches of the new node. This gives
\eqref{eq:auxiliary-product} by induction, without a tensor product
formula for cochains of singular schemes. Finally the homotopy
\((x_i,y_i)\mapsto (u x_i,u y_i)\), parameterized by
\(u\in\mathbb A^1\), contracts one chosen node and commutes with
all the retractions. At zero it factors through the common origin,
which is killed by \eqref{eq:branch-reduced}. The induced homotopy
after affine-line localization proves the vanishing.
\end{proof}

\subsection{A class depending on every auxiliary place}

The summands involving several nodes can be detected simultaneously.
This gives a test which would be lost by applying homotopy invariance
on the auxiliary charts.

\begin{proposition}\label{prop:multiple-node-class}
If \(W\) has a \(k\)-point and \(I\ne\varnothing\), the summand
\(\mathrm K^{\mathrm{cat}}_{\mathrm{node}}(W;I)\) is nonzero.
For \(n=|I|\) there is a class in degree \(2n\) on the smooth
parameter \(\mathbb A^1_s\) which restricts to zero at \(s=0\)
and is nonzero at \(s=1\). In characteristic zero it remains
nonzero with rational coefficients.
\end{proposition}

\begin{proof}
The structure map and the chosen section reduce the claim to
\(W=\operatorname{Spec}k\). Order \(I\) and write
\[
 R=k[s,x_1,y_1,\ldots,x_n,y_n]/(x_1y_1,\ldots,x_ny_n).
\]
We construct the class before inverting two. On
\((R^2)^{\otimes_R n}\) take \(2n\) automorphisms, with the \(i\)-th
pair acting just on the \(i\)-th tensor factor by
\[
  1+u_i x_i E_{12},\qquad 1+y_i E_{21},
  \qquad u_1=s,\quad u_i=1\ \ (i>1).
\]
These commute since \(x_i y_i=0\). They give a based map from
the topological torus \((S^1)^{2n}=B\mathbb Z^{2n}\) to
\(B\mathrm{GL}(R)\) and then to its plus construction, the
zero component of the algebraic \(K\)-theory space
\cite[Chapter IV]{WeibelTransfer}.

Let \(e_j\) set the \(j\)-th circle coordinate to its basepoint.
Apply \(\prod_{j=1}^{2n}(1-e_j^*)\) to the reduced \(K\)-cohomology
class of this map with coefficient spectrum \(K(R)\).
The splitting of \(\Sigma^\infty_+ S^1\) into the sphere spectrum
and its suspension identifies the resulting summand with
\(K_{2n}(R)\). In particular the projected class is zero if
any automorphism is the identity. It thus vanishes at \(s=0\)
and when any one of \(x_i,y_i\) is set to zero. It belongs to
the required summand by Theorem~\ref{thm:geometric-completion}.

Here is a detection argument which avoids any assumption on products
of classes in the \(K\)-theory of singular rings. Specialize \(s=1\)
and denote the ring by \(R_1\). For a matrix \(v\) over \(R_1\)
write \(\bar v\) for its value at the common origin. For each of
the variables \(z=x_1,y_1,\ldots,x_n,y_n\), define
\[
 d_z(v)=\overline{\partial_z v}\,\bar v^{-1}
       \qquad(v\in\mathrm{GL}(R_1)).
\]
Differentiation followed by evaluation kills the ideal of relations.
These are crossed homomorphisms into the additive group of finite
matrices, with the action by conjugation by \(\bar v\). The ordered
cup product of the \(2n\) classes followed by matrix multiplication
and trace defines a class
\[
 \alpha\in H^{2n}(B\mathrm{GL}(R_1),k).
\]
All formulas are unchanged by stabilization with identity blocks.
By the homology equivalence of the plus construction the class
extends uniquely in cohomology to \(B\mathrm{GL}(R_1)^+\).
It is primitive for block sum. Indeed, on block diagonal matrices
the trace of the product is the sum of the traces on the blocks,
and the product of two plus maps is again a homology equivalence.
Consequently evaluation on the fundamental class of the torus is
additive on homotopy classes of the based maps under consideration.

For the commuting matrices above every constant matrix is the
identity. The cup product pulled back to the torus uses, in order,
the \(2n\) distinct standard degree-one classes of the torus.
Their matrix coefficient has trace
\[
             \operatorname{tr}\bigl(
                       (E_{12}E_{21})^{\otimes n}\bigr)=1.
\]
Thus the pairing is one for the product orientation. Every term
factoring through an \(e_j\) has pairing zero for dimension reasons.
Primitivity gives the same pairing of one after applying the
projector. This proves nonvanishing in \(K_{2n}(R_1)\). The
additive group of \(k\) is a \(\mathbb Z[1/2]\)-module and is
a rational vector space in characteristic zero, giving the
asserted coefficient statements.
\end{proof}

For instance, with two negative characters there are two copies
of the one-node correction and a further summand detected in degree
four, in addition to the constant contribution. Even for a point at
the distinguished place, the full sign component cannot be
equivalent to the constant contribution alone. The latter is
affine-line invariant on smooth tests and the former fails that
test by Proposition~\ref{prop:multiple-node-class}. The same
failure holds for any smooth \(W\) with a rational point.

\begin{corollary}[Auxiliary places of higher degree]
\label{cor:auxiliary-weil}
Let \(Y\) have an action of a finite \'etale group scheme \(\Gamma\)
over \(k\) with character \(\chi:\Gamma\to\{1,-1\}\).
Suppose that over a finite separable extension \(l/k\) this datum
becomes \(C^n\) with its \(n\) independent involutions and the
product of their signs, where \(n>0\). Take \(W\) smooth with a
\(k\)-point. The character projector exists on
\(\mathrm K^{\mathrm{cat}}((W\times Y)/k)\) over \(k\), and its image
fails affine-line invariance. Inverting two suffices even
if the degree of \(l/k\) has odd factors.
\end{corollary}

\begin{proof}
Let \(a,p:\Gamma\times W\times Y\to W\times Y\) be action and
projection. On the source cochains let \(m_\chi\) act by the
indicated scalar on each of the two open and closed parts defined
by the character. Define
\[
             e_\chi=2^{-n}p_*m_\chi a^* .
\]
The operations exist by Theorem~\ref{thm:geometric-completion},
since \(p\) is finite \'etale. In the square of the numerator,
finite flat base change gives the two successive actions with
weight \(\chi(g)\chi(h)\). Changing variables
\((g,h)\mapsto(gh,h)\) leaves a single action with weight
\(\chi(gh)\) and an independent copy of \(\Gamma\). Pullback and
pushforward on that copy act by \(2^n\) by the projection formula,
since the coordinate algebra of \(\Gamma\) has dimension \(2^n\)
over \(k\). Thus \(e_\chi\) is idempotent.

On the smooth \(k\)-tests \(\operatorname{Spec}l\) and
\(\mathbb A^1_l\), the formula evaluates to the product of the
ordinary sign projectors over \(l\), by finite flat base change.
Theorem~\ref{thm:auxiliary-places} and
Proposition~\ref{prop:multiple-node-class} over \(l\) show that
the map on these tests cannot be an equivalence.
\end{proof}

For a separable residue extension \(k'/k\) of degree \(n\), take
\(Y=\operatorname{Res}_{k'/k} C_{k'}\) and
\(\Gamma=\operatorname{Res}_{k'/k}(\mathbb Z/2)_{k'}\).
The product character is invariant under permutation of the
embeddings, so it descends. A normal closure splits the datum,
as required in the corollary. The calculation concerns these
auxiliary factors. Comparing them with the distinguished affine
Springer fiber and passing through the global Picard quotient
remain separate requirements for a general categorical
stabilization theorem.

\section[Higgs bundles and categorical endoscopy]{Higgs bundles, categorical endoscopy and orbifold mirror symmetry}
\label{sec:higgs-endoscopy}

A cyclic cover of the curve describes a twisted sector in terms
of Higgs bundles of lower rank. We use this description to compute
the action of torsion line bundles on the cochains of twisted jets
over the Hitchin base. In rank two, the scheme structure of the
fiber over zero gives a character on automorphisms of the structure
sheaf that disappears on passage to the reduced fiber.

\subsection{Cyclic covers and the action at every jet level}

Work over \(k=\mathbb C\). Let \(C\) be a smooth projective connected
curve of genus \(g\geq2\), let \(n\geq2\) and let \(L\) be a line
bundle of degree \(d\) prime to \(n\). Let \(\mathcal M_L\) be the
smooth moduli space of stable Higgs bundles of rank \(n\), determinant
\(L\) and trace zero, with Higgs field valued in the canonical line
bundle \(K_C\). The Hitchin morphism
\[
 h:\mathcal M_L\longrightarrow
 \mathcal A=\bigoplus_{i=2}^n H^0(C,K_C^{\otimes i})
\]
records the coefficients of the characteristic polynomial. The
group \(\Gamma=\operatorname{Pic}^0(C)[n]\) acts by tensor product
and preserves \(h\). The orbifold on the dual side is
\([\mathcal M_L/\Gamma]\). For \(\gamma\in\Gamma\), write
\(F_\gamma=\mathcal M_L^\gamma\),
\(\kappa_\gamma(b)=\langle\gamma,b\rangle_n\) for the Weil character
and \(m=\operatorname{ord}(\gamma)\). Put
\(n_\gamma=n/m\). We take the fixed locus in the moduli space.
Its image \(\mathcal A_\gamma=h(F_\gamma)\) is the endoscopic
locus. The action on the whole base is trivial.

Let \(\pi:C_\gamma\to C\) be the connected cyclic \'etale cover
specified by \(\gamma\), with group \(G_\pi\). Define
\(\mathcal M_\pi\) to be the space of stable rank \(n_\gamma\),
degree \(d\) Higgs bundles \((E,\phi)\) on \(C_\gamma\) with
\[
 \det(\pi_*E)\simeq L,\qquad
 \operatorname{tr}(\pi_*\phi)=0.
\]
The \(\Gamma\)-action upstairs is tensoring by \(\pi^*b\). It
commutes with the deck action. We use the following geometric
inputs from \cite[Propositions 1.1 and 1.3, Lemma 1.5 and
\S1.5]{MSHiggs} and \cite[Proposition 5.5 and Lemma 5.6]{HPLHiggs}.
Pushforward gives a \(\Gamma\)-equivariant geometric quotient
\(p_\gamma:\mathcal M_\pi\to F_\gamma\) by the free \(G_\pi\)-action.
There are \(m\) connected components upstairs, with transitive
\(\Gamma\)-action, and \(F_\gamma\) is connected. Write \(D=\dim\mathcal M_L=2(n^2-1)(g-1)\).
The dimensions give
\begin{equation}\label{eq:higgs-shift}
 d_\gamma=\operatorname{codim}_{\mathcal A}\mathcal A_\gamma
   =n(n-n_\gamma)(g-1)
   =\tfrac12\operatorname{codim}_{\mathcal M_L}F_\gamma .
\end{equation}
This number is the mark \(s_{\mathcal M_L}\) of
Section~\ref{sec:tame-disks}. Indeed tensoring identifies the
endomorphism deformation complexes and preserves their trace and
Serre duality pairings, hence preserves the symplectic form.
Moving eigenvalues therefore come in reciprocal pairs, with even
multiplicity for \(-1\). The inverse age of a pair is one.

For a locally closed subscheme \(S\subset\mathcal A\), form
ordinary fiber products
\[
 X_{\gamma,r}(S)=J_{r,\gamma}\mathcal M_L
                    \times_{\mathcal A}S,\qquad
 \widetilde X_{\gamma,r}(S)
       =X_{\gamma,r}(S)\times_{F_\gamma}\mathcal M_\pi ,
\]
where the map to the base applies \(h\) to the center of the jet.
Only the center is constrained. In particular the scheme structure
of the central fiber is part of the construction.

\begin{theorem}[Cyclic descent of sector cochains]\label{thm:higgs-descent}
In \(\operatorname{Fun}(B\Gamma,\operatorname{CatSH}(k))\) there
are equivalences of numbered towers
\[
 \big(\mathrm{EKGL}^{\mathrm{pair}}_{c,k}(X_{\gamma,r}(S))\big)_r
 \simeq
 \big(\mathrm{EKGL}^{\mathrm{pair}}_{c,k}
                 (\widetilde X_{\gamma,r}(S))^{hG_\pi}\big)_r .
\]
They respect closed restrictions and extension from open complements
in \(S\). Equivalently, choose one component \(P\subset\mathcal M_\pi\)
and replace the right side by the tower over \(P\) with action
\[
 b\cdot(x,y)=(b x,\sigma_b^{-1} b y),\qquad
 \sigma_b P=bP,\qquad
 \ker(b\mapsto\sigma_b)=\ker\kappa_\gamma .
\]
For an invariant affine chart \(U\) of \(P\times_{\mathcal A}S\),
the quotient of the level \(r\) lifts by equality of centers,
in the sense of \eqref{eq:tame-quotient}, is
\(\mathrm{EKGL}^{\mathrm{rel}}_{c,k}(U)\) with rank mark \(rD\).
\end{theorem}
\begin{proof}
Since \(F_\gamma\) is connected, the components upstairs form
a single deck orbit. Its cardinality is the order of \(G_\pi\);
thus each component maps isomorphically to the quotient. In fact
\(\mathcal M_\pi\) is the disjoint union of the translates of \(P\)
and projection to \(P\) by the inverse translations is a quotient
map. Commutation with \(\Gamma\) and commutativity of \(G_\pi\)
give \(\sigma_{bb'}=\sigma_b\sigma_{b'}\). The kernel of the Weil
character preserves each component by the cited description of
the Prym component group. Both subgroups have index \(m\), giving
equality. The indicated action is precisely the transport of the
action on \(F_\gamma\) to \(P\).

After the indicated base changes the deck translates still give
a disjoint union. On cochains it is a product by
Theorem~\ref{thm:represent}. Taking homotopy fixed points of a
product indexed by a free transitive group set with the permutation
action returns one factor. Indeed this product is right Kan extension
from the trivial subgroup, and taking the limit composes the two
right Kan extensions. The canonical pullback from the quotient
gives the equivalence, so is equivariant also before any choice
of component. All truncations are smooth affine by
Proposition~\ref{prop:tame-tower}. Lemma~\ref{lem:operations}
and Proposition~\ref{prop:literalloc} give the stated compatibilities.
Over \(U\) the tower is a succession of vector bundle torsors over
affines. Proposition~\ref{prop:affine-quotient} computes its quotient.
The augmentation is equivariant independently of the sections
used to check the equivalence. The ranks add to \(rD\).
\end{proof}

\subsection{Character projectors and the motives of twisted jets}

Use \(\Lambda=\mathbb Q(\zeta_n)\). For a \(\Gamma\)-action with
these coefficients let the subscript \(\chi\) denote the image of
\[
 e_\chi=|\Gamma|^{-1}\sum_{b\in\Gamma}\chi(b)^{-1}b .
\]
The idempotents \(e_\chi\) are pairwise orthogonal and sum to one.
After group completion and extension of scalars to \(\Lambda\),
they act on the towers of Theorem~\ref{thm:higgs-descent} and on
the diagrams obtained from the localization sequences of
Proposition~\ref{prop:literalloc}, since all the maps are
\(\Gamma\)-equivariant. Taking the \(\chi\)-summand preserves
fiber sequences in the resulting stable category. Group completion,
however, need not preserve the original localization fiber sequences.
Example~\ref{ex:higgs-localization} shows that this failure persists
even on the rational \(\kappa_\gamma\)-summand. The original tower
carries the \(\Gamma\)-action without division by \(|\Gamma|\).

There is a second construction using the marked schemes themselves.
Write \(M\) for the ordinary geometric motive and \(M_c\) for the
compactly supported motive, with \(M_c(\mathbb A^1)=\Lambda(1)[2]\).
These rational motives can be viewed as motivic cohomology modules
and hence have underlying objects of the affine-line-invariant
subcategory of \(\operatorname{CatSH}(k)\). We use the covariant
action on motives. For the gerbe \(\delta_L\) of
\cite[\S5.4, Definition 5.9]{HPLHiggs} the specified character
of the \(\gamma\)-sector in the ordinary motive convention is
\(\kappa_\gamma\).

\begin{corollary}[Mirror sectors at finite level]\label{cor:higgs-mirror}
For every \(r\geq0\) there are isomorphisms in
\(\operatorname{DM}(k,\Lambda)\)
\begin{align}
 M(J_{r,\gamma}\mathcal M_L)_{\kappa_\gamma}
        (d_\gamma)[2d_\gamma]
   &\simeq M(\mathcal M_L)_{\kappa_\gamma},\label{eq:higgs-ordinary}\\
 M_c(J_{r,\gamma}\mathcal M_L)_{\kappa_\gamma^{-1}}
        (d_\gamma-rD)[2d_\gamma-2rD]
   &\simeq M_c(\mathcal M_L)_{\kappa_\gamma^{-1}} .
 \label{eq:higgs-compact}
\end{align}
Summing the first isomorphism over \(\gamma\) identifies the
orbifold motive with \(M(\mathcal M_L)\).
\end{corollary}
\begin{proof}
The center map induces an equivariant equivalence of ordinary
motives with \(M(F_\gamma)\) by affine-line invariance and descent
for the vector bundle torsors. Apply the motivic mirror theorem
of Hoskins and Pepin Lehalleur \cite[Theorem 6.20(i)]{HPLHiggs}
with the canonical divisor. This is the endoscopic input in
\eqref{eq:higgs-ordinary}. Perfectness of the Weil pairing gives
the assertion on summing. For a smooth \(a\)-fold, duality identifies
\(M_c\) with \(M^\vee(a)[2a]\), with contragredient action. The jet
space has dimension \(D-2d_\gamma+rD\). Dualizing the first formula
and twisting by \((D)[2D]\) gives the second, explaining the
inverse character and the normalization at the same time.
\end{proof}

Loeser and Wyss used integration on Hitchin fibers to prove the
corresponding equality of virtual motives \cite[Theorem~5.3.3]{LWHiggs}.
Maulik and Shen compared the direct images of
constant sheaves over the Hitchin base \cite[Theorem~0.3]{MSHiggs}.
We now consider what the supported cochains detect on a single
fiber, where passing to the reduction leaves both of these
invariants unchanged.

\subsection{An infinitesimal character on the zero Hitchin fiber}

Take \(n=2\), \(\gamma\ne0\), and write \(\iota\) for the involution
of the double cover. Let \(A\) be the identity component of the
kernel of the norm on Jacobians, and put
\[
 V=H^0(C_\gamma,K_{C_\gamma})^-
   =H^0(C,K_C\otimes\gamma),\qquad \dim V=g-1 .
\]
Here the equality uses the eigensheaf decomposition on \(C\)
and the dimension follows by Riemann--Roch. The lower-rank moduli
space parametrizes line bundles and a trace-free one-form. A
component is \(P=T\times V\), where \(T\) is a torsor under \(A\),
since fixing \(\det\pi_*E\) fixes the norm of \(E\).
In the action of Theorem~\ref{thm:higgs-descent} the kernel of
\(\kappa_\gamma\) acts by translations by two-torsion points on \(T\)
and trivially on \(V\). An element of the other coset acts, after
choosing an origin, by
\((x,v)\mapsto(a-x,-v)\) for some \(a\in A\). Indeed the deck
involution acts as inversion on \(A\), since the product of a
bundle and its conjugate is the pullback of its norm.

For example, write \(M(A)^-\) for the summand cut out by
\((1-M([-1]))/2\). Then \eqref{eq:higgs-ordinary} gives
\[
 M(\mathcal M_L)_{\kappa_\gamma}\simeq
                       M(A)^-(2g-2)[4g-4].
\]
To see this, choose a half of \(a\) as origin for one element of
the second coset. A translation by a two-torsion point induces the
identity on \(M(A)\), since it fixes the map \([2]\) by
postcomposition with \([2]\), and \(M([2])\) is invertible by
the rational decomposition of Deninger and Murre
\cite[\S3]{DMAbelian}. The action on the ordinary motive of \(P\)
therefore factors through the two cosets, with inversion on the
nontrivial one. Choose \(b\in\ker\kappa_\gamma\) outside
\(\{0,\gamma\}\), possible since the kernel has order \(2^{2g-1}\).
Then \(\pi^*b\ne0\), since
\(H^0(C_\gamma,\pi^*b)=H^0(C,b)\oplus H^0(C,b\otimes\gamma)=0\).
This element moves the skyscraper complex of each point of \(P\),
detected already by \eqref{eq:represented}.

For the scheme-theoretic zero fiber the characteristic polynomial
of the pushforward has roots \(v,-v\) on the cover. Its constant
term is \(-v^2\), regarded as a section downstairs. Thus, writing
\(Z=F_\gamma\times_{\mathcal A}\{0\}\), we obtain
\[
 Z=T\times\operatorname{Spec}B,\qquad
 B=\operatorname{Sym}(V^\vee)/
   \big(\lambda(v^2):\lambda\in H^0(C,K_C^{\otimes2})^\vee\big).
\]
Only \(v=0\) has square zero as a global form. Hence \(B\) is a
finite local graded algebra whose maximal ideal is nilpotent.
The equations are quadratic, so \(B_1=V^\vee\).

\begin{theorem}[A character lost on reduction]\label{thm:higgs-zero}
On sections from the unit of
\(\mathrm{EKGL}^{\mathrm{pair}}_{c,k}(Z)\), the kernel on fundamental
groups at \(\mathcal O_Z\) of restriction to \(Z_{\mathrm{red}}\)
contains the additive group of \(V^\vee\) with action
\(\kappa_\gamma\). It survives group completion and lifts compatibly
to every level of the supported tower with center \(Z\).
The restriction at level zero becomes an equivalence upon
affine-line localization.
\end{theorem}
\begin{proof}
The scheme \(Z\) is proper and \(T\) is connected and projective.
The automorphism group of \(\mathcal O_Z\) in
\eqref{eq:represented} is therefore \(B^\times\). The finite
exponential and logarithm give an injection
\(\ell\mapsto\exp(\ell)\) from \(B_1\) into the units restricting
to \(1\) on the reduction. The action on the linear forms is the
indicated sign. After group completion the class map gives the
corresponding automorphisms in \(K_1(Z)\) by
Theorem~\ref{thm:geometric-completion}, since the coefficient is an
ordinary direct image for a proper scheme. Restricting at a point of
\(T\) and taking the determinant over \(B\) recovers \(\exp(\ell)\).

The constant twisted jets give a section of the smooth center
projection \(X_{\gamma,r}(\{0\})\to Z\). This is a regular closed
immersion, so the direct image of \(\mathcal O_Z\) is perfect
with proper support. Push the automorphisms forward on these
complexes. Their images under each truncation are the preceding
ones, by composition on the constant section. They restrict to
the identity over \(Z_{\mathrm{red}}\) by derived base change,
since the structure sheaf of the section is flat over \(Z\).
Projection to level zero still detects each element.

Finally the grading defines a scaling by \(s\in\mathbb A^1\)
fixing \(T\) and sending a homogeneous function of degree \(j\)
to \(s^j\) times itself. On ordinary cochains the resulting
pullbacks give an affine-line homotopy from the identity to
restriction followed by pullback from \(T\). Indeed, pullback along
\(\mathbb A^1\times Z\to Z\) maps the ordinary cochains to
their internal Hom from \(\Pi_k(\mathbb A^1)\). On a smooth test
\(W\) the latter evaluates the same cochains on
\(W\times\mathbb A^1\), by \eqref{eq:ambient} and tensor
adjunction. The adjoint homotopy therefore identifies the two
endpoints upon localization. The other composite is the identity.
\end{proof}

\Needspace{28\baselineskip}
\begin{example}[Failure of localization under group completion]\label{ex:higgs-localization}
Take \(n=g=2\) and \(\gamma\ne0\). Let \(\mathfrak m_0\) be the
ideal of the origin in \(\mathcal A\), and let \(S_1\subset S_2\)
be the origin and its first infinitesimal neighborhood, defined by
\(\mathfrak m_0\) and \(\mathfrak m_0^2\), respectively.
Choose a basis \(\omega\) of the one-dimensional space \(V\)
and write \(v=t\omega\). On \(P=T\times V\simeq F_\gamma\)
the Hitchin map is \((x,t)\mapsto -t^2\omega^2\). Since
\(\omega^2\ne0\), the two ideals pull back to \((t^2)\) and
\((t^4)\). Thus at jet level zero the inclusion \(S_1\subset S_2\)
induces the closed immersion
\[
 Z_2\hookrightarrow Z_4,\qquad
 Z_j=T\times\operatorname{Spec}R_j,\qquad
 R_j=\mathbb C[t]/(t^j).
\]

The open complement is empty. Hence Proposition~\ref{prop:literalloc}
gives a fiber sequence
\[
 0\longrightarrow \mathrm{EKGL}^{\mathrm{pair}}_{c,k}(Z_4)
   \longrightarrow \mathrm{EKGL}^{\mathrm{pair}}_{c,k}(Z_2).
\]
If this sequence remained a fiber sequence after group completion,
the restriction would become an equivalence in the stable category.
Since \(T\) is projective, both \(Z_2\) and \(Z_4\) are proper.
By Theorem~\ref{thm:geometric-completion}, taking sections from
the unit after group completion identifies the map on fundamental
groups with the restriction \(K_1(Z_4)\to K_1(Z_2)\).

This restriction has a nonzero kernel. In fact there is an injection
\[
 (\mathbb C,+)\longrightarrow
 \ker\bigl(K_1(Z_4)\longrightarrow K_1(Z_2)\bigr),
 \qquad c\longmapsto [1+ct^3].
\]
Indeed \(t^6=0\) in \(R_4\), so multiplication of these units adds
their coefficients, and each unit restricts to \(1\) in \(R_2\).
Pullback along \(\{x\}\times\operatorname{Spec}R_4\) for any
\(x\in T(\mathbb C)\), followed by the determinant, recovers
\(1+ct^3\). This proves injectivity.

The kernel of \(\kappa_\gamma\) fixes \(t\), and every element of
the other coset sends \(t\) to \(-t\). Since
\(1-ct^3=(1+ct^3)^{-1}\), the subgroup above has character
\(\kappa_\gamma\). The injection survives rationalization since
\((\mathbb C,+)\) is a \(\mathbb Q\)-vector space. For these
group-completed cochains, taking the mapping spectrum from the
unit commutes with rationalization by
Lemma~\ref{lem:realized-colimits} and compactness of the smooth
graph motive of the point.
Thus even on the rational \(\kappa_\gamma\)-summand the restriction
has nonzero fiber, although the cochains of the open complement
vanish.
\end{example}

\clearpage
\addtocontents{toc}{\protect\par\protect\addvspace{7pt}\protect\noindent{\protect\textbf{Conclusions}}\protect\par\protect\nobreak\protect\vspace{2pt}}
\markboth{Scope of the comparisons}{}
\section{Scope of the comparisons and open questions}\label{sec:questions}

The conclusions of this chapter occur at several distinct stages.
The angular attachment maps are defined over the whole divisor.
The weight calculation on affine tests describes a filtration after
realization. It supplies no canonical splitting of the original
categorical diagram. Likewise the argument with mixed jets keeps
the angular parameter variable. An unrestricted integral identity
for arbitrary categorical inputs before affine-line localization
would need a further compatibility with direct image.

\subsection*{Endoscopic transfer}

The construction of the incidence diagram and its filtration in
Proposition~\ref{prop:transfer-layers} is geometric in equal
characteristic. Theorem~\ref{thm:transfer-character} uses the
spherical fundamental lemma and compact trace formulas.
Proposition~\ref{prop:hall-unramified} gives a second argument
in the unramified case. Theorem~\ref{thm:hall-normalization}
identifies the symmetric-function operator obtained from flags.
Constructing an elliptic Hall action on the filtered categorical
object would require compatible maps on the closures of these
strata, including their intersections.

The conclusions of Theorems~\ref{thm:endo-finite}
and~\ref{thm:endo-stabilized} apply to arithmetic orbits and to
geometric pieces, respectively. The rational comparison of
Corollary~\ref{cor:transfer-corrections} includes both Artin and
cohomological corrections. A comparison of the character summand
with the lower rank incidence object before localization would
have to account for the node of Theorem~\ref{thm:transfer-node}.

The auxiliary products in Theorem~\ref{thm:auxiliary-places} come
before taking a general Picard quotient. Passing from these split
models to the twisted global product with its descent data is a
further problem. Theorem~\ref{thm:higgs-zero} detects an obstruction
to replacing an individual sector by its reduction. A relative
categorical comparison would need to retain both this structure and
the variation with the point of the Hitchin base.

\subsection*{Arithmetic and analytic conclusions}

The arithmetic preparation of Section~\ref{sec:arith-prep} keeps
the extension degree and the permitted normalization factors.
The proof of Theorem~\ref{thm:orbital-cut} gives an actual bound
beyond which a regular matrix test sees complete packets.
Theorem~\ref{thm:orbital-split} also treats the approach to the
discriminant in dimension two.
Corollary~\ref{cor:orbital-integrability} uses classical local
integrability to obtain convergence uniformly over primitive
characters. A bound on the absolute
values of evaluated characters alone cannot specify homotopies
of cancellation in the category. A theory of general signed
oscillatory integration uniform in all arithmetic parameters would
need such a comparison or a different notion of completion.

\subsection*{Specialization and completion}

Several extension problems depend on the order of the operations.
Theorem~\ref{thm:punctured} gives exchange with group completion
for geometric direct images. Proposition~\ref{prop:doubled-puncture}
uses a nonseparated map. Whether the exchange holds for every
coefficient under a principal open immersion alone remains open.
For a resolution, Theorem~\ref{thm:log-faces} compares total
face diagrams. Identifying a single projective face with the
cochains of its derived fiber before projective-line realization
requires more than the finite case of Proposition~\ref{prop:finite-faces}.

For the two-branch order the first contact gives a direct sum
decomposition, whereas higher contact gives a retract.
Computing the complement of this retract and its Frobenius action
would give a more precise comparison with the signed point count.
For wild torsors the recursion is proved at fixed depth. Descent
of all depths over the moduli of torsors, together with a convergence
theorem for integration over that moduli problem, would be needed
for a general wild change of variables formula.

These questions differ from rationality of the scalar contact
series. The proof of Proposition~\ref{prop:contacts} sums geometric
series after applying scissors. The recursion in
Theorem~\ref{thm:familyphi} specifies maps of pairs, and its step
multiplies the number of residue blocks by \(p\). For a fixed
torsor with \(h_V>0\), the leading term \(p^r h_V\) of the defect
length grows exponentially in \(r\). Proposition~\ref{prop:wilddilation}
distinguishes the dimension series from the two normalized volume
series. It remains to find a finite
description for general contact towers that respects localization
and truncation and recovers the scalar contact series. Over an
arithmetic base the choice of disk is part of the question.

\subsection*{Which data must an extension preserve?}

Three tests arise from the computations above.
First, stable birational specialization in
Proposition~\ref{prop:marked-newton} requires the faces before
inverting the affine line. Second, an equality of counts over a
single field overlooks entire Frobenius orbits. In
Example~\ref{ex:endo-two} one extension of degree two suffices
to expose the discrepancy. Third, passing to all finite fields
still does not record the infinitesimal structure of a scheme.
The graded algebra in Theorem~\ref{thm:higgs-zero} and its
reduction have the same field-valued points over every extension,
but restriction kills a nontrivial group of automorphisms.
Thus the relevant input for a further comparison depends on the
invariant to be recovered. The marked schemes, their finite
orbit diagrams and the maps on families of perfect complexes
serve different purposes.

\clearpage
\bookmarksetup{startatroot}
\phantomsection

\end{document}